\documentclass[a4paper,10pt]{extarticle}
 
\usepackage[utf8]{inputenc}
\usepackage[T1]{fontenc}
\usepackage[english]{babel}
\usepackage{lmodern}
\usepackage{url,xspace}
\usepackage{amsmath,amssymb,stmaryrd,spalign,bbm,mathtools,mathrsfs,dsfont,thmtools}
\usepackage{float}
\usepackage{xfrac}
\usepackage[thmmarks,amsmath,framed,thref,hyperref]{ntheorem}
\usepackage{comment}
\usepackage[hypertexnames=false,colorlinks=true,citecolor=teal,linkcolor=blue]{hyperref}
\usepackage{upgreek}
\usepackage{array}
\usepackage{enumitem}
\usepackage{changepage}
\usepackage[nottoc]{tocbibind} 
\usepackage{euscript}
\usepackage{cite}
\usepackage{graphicx}
\usepackage[toc,page]{appendix}
\usepackage{etoolbox}
\usepackage{pgfplots}
\pgfplotsset{width=10cm,compat=1.9}

\usepackage[scale=0.7]{geometry}

\usepackage{tikz, xcolor, float}
\usetikzlibrary{arrows.meta,patterns,calc}

\usepackage{makecell}
\usepackage{tikz-cd}

\usepgfplotslibrary{external}

\newtheorem{theorem}{Theorem}[section]
    \newtheorem{corollary}[theorem]{Corollary}
    \newtheorem{lemma}[theorem]{Lemma}
    \newtheorem{proposition}[theorem]{Proposition}

    \theorembodyfont{\upshape}
    \newtheorem{definition}[theorem]{Definition}
    
    \newtheorem{remark}[theorem]{Remark}

\theoremstyle{nonumberplain}
\theoremheaderfont{\itshape}
\theorembodyfont{\normalfont}
\theoremseparator{.\,—}
\theoremsymbol{}
\newtheorem{proof-wo}{Proof}
\theoremsymbol{\ensuremath{\blacksquare}}
\newtheorem{proof}{Proof}

\renewcommand{\AA}{\mathbb{A}}
\newcommand{\B}{\mathrm{B}}
\newcommand{\C}{\mathrm{C}}
\renewcommand{\cal}{\mathcal}
\newcommand{\car}{\mathbbm{1}}
\newcommand{\CC}{\mathbb{C}}
\newcommand{\Ccinfty}{\mathrm{C}^\infty_c}
\newcommand{\Ccinftydiv}{\mathrm{C}^\infty_{c,\sigma}}
\newcommand{\D}{\mathrm{D}}
\renewcommand{\d}{\mathrm{d}}
\newcommand{\DD}{\mathbb{D}}
\let\div\undefined
\DeclareMathOperator{\div}{div\,}
\DeclareMathOperator{\divsurf}{div_{\partial\Omega}}
\newcommand{\E}{\mathrm{E}}
\newcommand{\EE}{\mathbb{E}}
\newcommand{\FF}{\mathbf{F}}
\newcommand{\ff}{\mathbf{f}}
\renewcommand{\H}{\mathrm{H}}
\newcommand{\hh}{\mathbf{h}}
\newcommand{\I}{\mathrm{I}}
\renewcommand{\L}{\mathrm{L}}
\newcommand{\less}{\lesssim}
\newcommand{\llb}{\llbracket}
\newcommand{\NN}{\mathbb{N}}
\newcommand{\nn}{\mathbf{n}}
\renewcommand{\P}{\mathrm{P}}
\newcommand{\PP}{\mathbb{P}}
\newcommand{\R}{\mathrm{R}}
\newcommand{\RR}{\mathbb{R}}
\newcommand{\rrb}{\rrbracket}
\renewcommand{\S}{{\cal S}}
\DeclareMathOperator{\sgn}{sgn\,}
\DeclareMathOperator{\supp}{supp\,}
\newcommand{\TT}{\mathbb{T}}
\newcommand{\uu}{\mathbf{u}}
\newcommand{\vv}{\mathbf{v}}
\newcommand{\W}{\mathrm{W}}
\newcommand{\ww}{\mathbf{w}}
\newcommand{\X}{\mathrm{X}}
\newcommand{\Y}{\mathrm{Y}}
\newcommand{\Z}{\mathrm{Z}}
\newcommand{\ZZ}{\mathbb{Z}}

\counterwithin{equation}{section}

\setlist[enumerate,1]{label={\textit{(\roman*)}}}

\title{Fluid-Structure interaction for a fully deformable Viscoelastic Shell: Well-posedness in critical Besov spaces.\thanks{{\textbf{MSC 2020:} (Primary) 74F10, 35Q30, 76D07 (Secondary)  35B65, 42B35, 35R37}\\
\textbf{keywords:} \textit{Fluid Structure Interactions, Resolvent Estimates, $\L^1$ Maximal Regularity, Critical spaces, Besov boundaries}}}
\author{
 Dominic \textsc{Breit}\thanks{Universität Duisburg-Essen, Fakultät für Mathematik, \textbf{e-mail:} dominic.breit@uni-due.de} 
  \and
  Anatole \textsc{Gaudin}\thanks{Universität Duisburg-Essen, Fakultät für Mathematik, \textbf{e-mail:} anatole.gaudin@uni-due.de}
}
\date{}

\begin{document}

\maketitle

 \begin{abstract}
We develop a functional framework in $\mathrm{L}^p$-based (Besov) spaces for the interaction between a three-dimensional incompressible viscous fluid and a viscoelastic shell forming the entire boundary of the fluid domain. The system couples the Navier–Stokes equations in a moving domain with a structurally damped fourth-order shell equation driven by the normal fluid traction. We establish resolvent estimates for an extended linearized Stokes–shell operator in Sobolev and Besov scales, first in the half-space and then in  bounded Lipschitz domains whose local boundary parametrizations belong to suitable Besov multiplier classes. This work improves substantially previous results for the linear $\mathrm{L}^p$-theory. It relies on sharp trace and localization estimates on rough domains, together with a precise identification of the interpolation scales associated with the coupled bulk–surface operator.

Combined with the Da Prato–Grisvard theory, these estimates yield endpoint $\mathrm{L}^1$-in-time maximal regularity for the complete linear fluid–shell system, including nonhomogeneous divergence and boundary data. We then prove global well-posedness for sufficiently small initial data in scaling-critical Besov spaces. Our analysis allows reference geometries of class $\mathrm{B}^{2/p+2+\alpha}_{p,1}$, $0<\alpha<1$, with initial boundary deformations in $\mathrm{B}^{2/p+1}_{p,1}$, $2<p<\min(6,\frac{2}{1-\alpha})$, and shows that this regularity is preserved by the evolution.

Since $\mathrm{B}^{2/p+1}_{p,1}$ is strictly rougher than $\mathrm{C}^{1,1}$ and embeds critically into $\mathrm{C}^{1}$, and $\mathrm{B}^{2/p+2+\alpha}_{p,1}$ is strictly rougher than $\mathrm{C}^{3,\alpha}$ and  embeds critically in $\mathrm{C}^{2,\alpha}$, our results substantially lower the initial and reference geometry regularities required in comparison with the existing literature for strong solutions for similar problems.

The resulting theory provides a critical, non-Hilbertian framework for fluid–structure interactions on fully deformable domains with low-regularity boundaries.

\end{abstract}

\tableofcontents

\section{Introduction}

Fluid--structure interaction systems describing the coupling of a viscous incompressible fluid with an elastic body are among the fundamental models of continuum mechanics. They arise, for instance, in hydro- and aeroelasticity \cite{Chakrabarti2002,Dowell2015}, biomechanics~\cite{BodnarGaldiNecasova2014}, and hemodynamics~\cite{FormaggiaGerbeauNobileQuarteroni2001}. Although the equations governing the fluid and the structure are classical when considered separately, their coupling creates a genuinely nonlinear problem: the fluid forces deform the structure, while the structural displacement determines the unknown fluid domain. Depending on the geometry of the reference configuration and on the functional analytic framework, several questions concerning existence, uniqueness, and regularity remain open.

In this paper, we are interested in the study of the following Fluid-Structure Interaction problem, for times $T\in(0,\infty]$

\begin{align}\label{eq:FSIFullIntro}
    \left\{\begin{array}{rlc}
        \partial_t\uu + (\uu\cdot\nabla) \uu - \Delta\uu+\nabla\pi &= 0& \text{ in }(0,T)\times\Omega_{\eta(\cdot)}  \\
     \div \uu &= 0& \text{ in }(0,T)\times\Omega_{\eta(\cdot)}\\
     \uu|_{\partial\Omega_{\eta(t)}}\circ\boldsymbol{\varphi}_{\eta(t)} &= \partial_t\eta \nn& \text{ on }(0,T)\times\partial\Omega^\ast\\
     \multicolumn{2}{l}{\partial_t^2\eta - \alpha\Delta_{\partial\Omega^\ast}\partial_t \eta + \Delta_{\partial\Omega^\ast}^2\eta} &\\
     \multicolumn{2}{r}{= - |\mathrm{Jac}_{\partial}(\boldsymbol{\varphi}_{\eta(t)})|\nn^\top[(\TT(\uu,\pi)|_{\partial\Omega_{\eta(t)}}\nn_{\eta(t)})\circ\boldsymbol{\varphi}_{\eta(t)}]}& \text{ on }(0,T)\times\partial\Omega^\ast\\
     \uu(0) &= \uu_0& \text{ in }\Omega_{\eta(0)}\\
     (\eta, \partial_t\eta)(0) &= ({\eta}_0,\dot{\eta}_0)& \text{ on }\partial\Omega^\ast
    \end{array}\right.\tag{$\mathrm{FSI}$}
\end{align}

Here, $\TT(\uu,\pi)=2\mu\DD \uu-\pi\boldsymbol{\I}_{n}=\mu(\nabla \uu+(\nabla\uu)^\top)-\pi\boldsymbol{\I}_{n}$ is the Cauchy Stress Tensor, $\Omega^\ast$ is the reference domain, the unknown $\eta$ measure the deformation the moving domain, changing $\Omega^\ast$ into $\Omega_{\eta}$, in the normal direction $\nn$, the outward unit normal of $\Omega^\ast$. $\Delta_{\partial\Omega^\ast}$ stands for the intrinsic Laplace-Beltrami operator on $\partial\Omega^\ast$, and $\mathrm{Jac}_{\partial}$ denotes the (absolute value of the)  intrinsic surface jacobian determinant. In \eqref{eq:FSIFullIntro} and in the sequel, except in the description of the model below, we take $\varrho_f=\varrho_s=\mu=\beta=1$ and vanishing external forces.

We aim for local-in-time well-posedness results for arbitrary initial data and  global-in-time well-posedness for small initial data within critical function spaces.

\subsection{The fluid--shell model and first motivations}\label{sec:intro-model}

Let $I=(0,T)$. We consider a viscous incompressible fluid interacting with a flexible elastic shell. Let $\Omega^\ast\subset\RR^3$ be a reference domain whose entire boundary is a flexible shell depending on a function $\eta$ defined on $\partial\Omega^\ast$.\footnote{The precise geometric assumptions are specified below.} At time $t$, a \emph{normal} displacement deforms $\Omega^\ast$ into a moving domain $\Omega_{\eta(t)}$ through a coordinate transformation
\begin{align*}
    \boldsymbol{\varphi}_{\eta(t)}:\Omega^\ast\longrightarrow\Omega_{\eta(t)},
\end{align*}
given, for any $t\geqslant 0$, a function
\begin{align*}
    \eta(t)\,:\,\partial\Omega^\ast\longrightarrow\RR.
\end{align*}
The corresponding parametrization of the moving interface is again denoted by
\begin{align*}
    \boldsymbol{\varphi}_{\eta(t)}:\partial\Omega^\ast\longrightarrow\partial\Omega_{\eta(t)},
\end{align*}
constructed via the so-called Hanzawa transform, see Section~\ref{sec:Hanzawa} for more details. We write $\nn$ for the unit normal to the reference configuration $\Omega^\ast$ and $\nn_{\eta}=\nn_{\eta(\cdot)}$ for the unit normal to the deformed boundary, more precisely : $\nn_{\eta(t)}$ at time $t\geqslant 0$.

The shell is governed by a linear fourth-order equation forced by the external load and by the normal component of the fluid stress:
\begin{equation}\label{1}
\left\{
\begin{aligned}
 &\varrho_s\partial_t^2\eta-\alpha\Delta_{\partial\Omega^\ast}\partial_t\eta+\beta\Delta^2_{\partial\Omega^\ast}\eta\\
    &\qquad = g- |\mathrm{Jac}_{\partial}(\boldsymbol{\varphi}_{\eta(t)})|\nn^\top[(\TT(\uu,\pi)|_{\partial\Omega_{\eta(t)}}\nn_{\eta(t)})\circ\boldsymbol{\varphi}_{\eta(t)}] &&\text{in }I\times\partial\Omega^\ast,\\
 &\eta(0,\cdot)=\eta_0, \qquad\partial_t\eta(0,\cdot)=\dot{\eta}_0 &&\text{on }\partial\Omega^\ast.
\end{aligned}
\right.
\end{equation}
Here $\varrho_s>0$ is the surface density of the shell, $\alpha>0$ is the structural damping coefficient, $\beta>0$ the modulus of elasticity, and $g:I\times\partial\Omega^\ast\to\RR$ is a prescribed force.

The fluid velocity $\uu:I\times\Omega_{\eta(\cdot)}\to\RR^3$ and the hydrodynamic pressure $\pi:I\times\Omega_{\eta(\cdot)}\to\RR$ satisfy the Navier--Stokes equations in the moving space--time cylinder:
\begin{equation}\label{2}
\left\{\begin{aligned}
 \varrho_f(\partial_t\uu+(\uu\cdot\nabla)\uu) &= \mu\Delta\uu-\nabla\pi+\varrho_f\ff &&\text{in }I\times\Omega_{\eta(\cdot)},\\
 \div\uu&=0 &&\text{in }I\times\Omega_{\eta(\cdot)},\\
 \uu(0,\cdot)&=\uu_0 &&\text{in }\Omega_{\eta(0)}.
\end{aligned}\right.
\end{equation}
The constants $\varrho_f,\mu>0$ denote the fluid density and viscosity, respectively, while $\ff\,:\,I\times\Omega_{\eta(\cdot)}\to\RR^3$ is a prescribed volume force. The Cauchy stress tensor is given by Newton's law
\begin{align*}
 \TT(\uu,\pi):=\mu(\nabla \uu+(\nabla\uu)^\top)-\pi\boldsymbol{\I}_{n}=:\mu2\DD \uu-\pi\boldsymbol{\I}_{n}.
\end{align*}
Above, for $I\subset\RR$ an interval, $I\times\Omega_{\eta(\cdot)}\subset\RR^{1+n}$ is the non-cylindrical open set
\begin{align*}
    I\times\Omega_{\eta(\cdot)}=\bigcup_{t\in I} \,\{t\}\times\Omega_{\eta(t)}.
\end{align*}

\noindent The two subsystems are coupled through the kinematic condition
\begin{align}\label{interfaceCond}
 \uu|_{\partial\Omega_{\eta(t)}}\circ\boldsymbol{\varphi}_{\eta(t)} =\partial_t\eta\nn\qquad\text{on }I\times\partial\Omega^\ast,
\end{align}
which expresses the continuity of velocity across the fluid--structure interface. Thus, the shell equation determines the moving boundary through the fluid traction, and the moving boundary simultaneously enters the fluid equations through the domain $\Omega_{\eta(\cdot)}$. Models of the form \eqref{1}--\eqref{interfaceCond} have been proposed, in particular, for the description of blood vessels; see \cite{FormaggiaGerbeauNobileQuarteroni2001}.

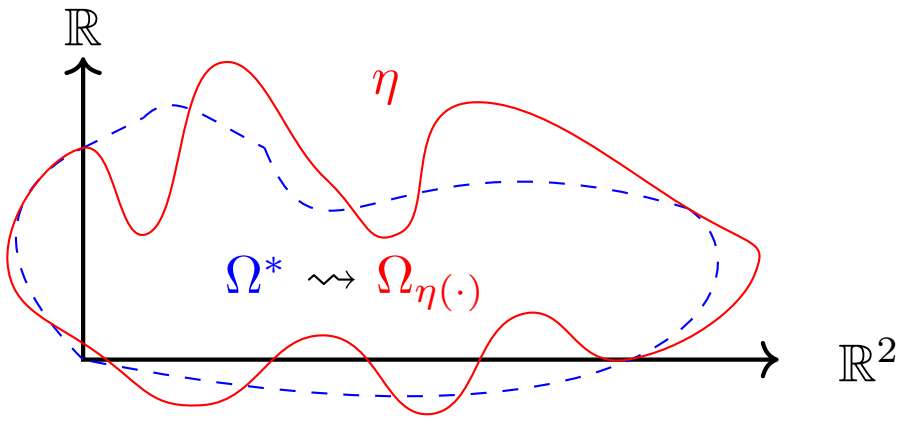
\begin{figure}[H]
\begin{center}
\begin{tikzpicture}[scale=2]
  \begin{scope}
        \draw [thick, <->] (4.5,0.5) -- (4.5,-0.5) -- (6.8,-0.5);
        \node at (4.5,0.6) {$\RR$};
        \node at (7.1,-0.5) {$\RR^2$};
        \draw[blue,dashed] (4.5,-0.5) .. controls (4,0) and (4.5,0.2) .. (4.5,0.2);
        \draw [blue,dashed] (6.5,0) .. controls (6.8,-0.2) and (6.5,-0.9) .. (4.5,-0.5);
        \draw [blue,dashed] (4.5,0.2) .. controls (4.7,0.3) and (4.7,0.3) .. (4.7,0.3);
        \draw [blue,dashed] (4.7,0.3) .. controls (4.8,0.4) and (4.9,0.3) .. (5.1,0.2);
        \draw [blue,dashed] (5.1,0.2) .. controls (5.3,-0.3) and (5.5,0.3) .. (6.5,0);
                
        \draw[red] plot[ smooth cycle, tension=0.85] coordinates { (4.5, 0.2)  (4.72,-0.08)  (4.95, 0.48)  (5.3, 0.1)     (5.55,-0.08)  (5.78, 0.35)  (6.5, 0)  (6.72,-0.22)  (6.3,-0.5)  (5.95,-0.35)  (5.65,-0.68)  (5.30,-0.42)  (4.90,-0.65)  (4.55,-0.48) (4.25,-0.18)};
        
            \node at (5.4,-0.25) {\textcolor{blue}{$\Omega^\ast$} $\rightsquigarrow$ \textcolor{red}{$\Omega_{\eta(\cdot)}$}};
            \node [red] at (5.5,0.4) {$\eta$};
  \end{scope}
\end{tikzpicture}
\caption{Domain transformation of a completely deformable shell.}
\label{fig:2}
\end{center}
\end{figure}

\subsection{Historical overview of fluid-structure interaction, and the critical Besov framework for free boundary problems}\label{sec:intro-history}

 Most well-posedness results are  obtained when the reference interface is flat, the rest of the boundary is fixed, corresponding to the case of an elastic plate. Local existence in spaces of smooth functions, i.e., strong solutions, was established in several cases. We perform a short review on a wide part of the current state of the art on related problems in order to enlighten, later on, the novelty of our type of main results, which are presented in the next subsection.
 
\paragraph*{Strong solutions for non-fully deformable shell problems in the Hilbert setting.} Fluid-structure interactions are mostly  to be studied with a partially fixed and partially moving boundary via energy-type methods in various contexts. In \cite{BeiraoDaVeiga2004}, Beirão da Veiga proved local existence of strong solutions for sufficiently small initial data for a $2\D$ incompressible Navier--Stokes fluid coupled to a $1\D$ damped elastic beam on a moving boundary. In \cite{Raymond2010}, Raymond proved local exponential feedback stabilization with any prescribed decay rate for a $2\D$ Navier--Stokes fluid coupled through a moving interface to a damped Euler--Bernoulli beam, using a control force in the beam equation. In \cite{Lequeurre2011}, Lequeurre proved local well-posedness  for the damped beam-fluid model  in $2\D$  for any initial data $u_0\in\H^{1,2}(\Omega_{\eta(0)})$, $(\eta_0,\dot{\eta}_0)\in\H^{3,2}(0,L)\times \H^{1,2}(0,L)$. Several years later, Grandmont and Hillairet obtained, in \cite{GrHi2016},  global well-posedness for the beam-fluid model in $2\D$ for any initial data $u_0\in\H^{1,2}(\Omega_{\eta(0)})$, $(\eta_0,\dot{\eta}_0)\in\H^{3,2}(0,L)\times \H^{1,2}(0,L)$. In \cite{GraHilLeq2019}, Grandmont, Hillairet and Lequeurre proved local strong well-posedness and a blow-up alternative for two-dimensional Navier--Stokes fluid--beam systems, including damped beams  with non-zero initial displacement and undamped beams ($\alpha =0$) with rotational inertia. In \cite{BadraTakahashi2019}, Badra and Takahashi proved local existence and uniqueness of strong solutions in an $\L^2$-based Sobolev framework for a $2\D$ incompressible fluid coupled to a $1\D$ undamped beam ($\alpha=0$) with small initial deformation, proving that the arising semigroup is of Gevrey class. In \cite{MaityRaymondRoy2020}, Maity, Raymond and Roy proved maximal-in-time existence and uniqueness of strong solutions for a $3\D$ incompressible Navier--Stokes fluid coupled to a $2\D$ damped shell on the lateral boundary of a cylindrical domain. In \cite{BadraTakahashi2022}, Badra and Takahashi proved local strong solvability and local uniqueness in an $\L^2$-based Sobolev framework for a $2\D$ incompressible fluid coupled to a $1\D$ undamped beam ($\alpha=0$) with arbitrary $\W^{7,\infty}$ initial deformation $\eta_0$ satisfying non-contact and compatibility conditions.

\medbreak
 
\paragraph*{Strong solutions for fully deformable boundaries in the Hilbert setting.}However, we are interested here in the case of a fully deformable viscoelastic shell, which has been far less studied over the past years. In \cite{ChengCoutandShkoller2007}, Cheng, Coutand and Shkoller proved local existence and uniqueness of Sobolev solutions for a $3\D$ incompressible Navier--Stokes fluid enclosed by a fully deformable nonlinear biofluid shell with Willmore bending and membrane energies, neglecting shell inertia. For high regularity in $\L^2$ and $\H^s$-based spaces,  Cheng and Shkoller, in  \cite{Shkoller2010}, obtained local-in-time well-posedness for the full Koiter--Shell model including shell inertia in $3\D$. In \cite{Breit2024FSI2D}, the first author proved existence and uniqueness of strong solutions for a $2\D$ incompressible fluid coupled to a $1\D$ viscoelastic structure that may occupy the entire curved boundary, up to possible self-intersection or geometric degeneration. In \cite{BreitMensahSchwarzacherSu2026},  Mensah, Schwarzacher, Su and the first author proved local strong well-posedness for a $3\D/2\D$ incompressible fluid--perfectly elastic shell system with normal displacement, and continuation in $2\D/1\D$ up to possible self-intersection.

\medbreak

\paragraph*{Weak solutions to related problems.}Although our work focuses on strong solutions, for groundwork concerning weak solutions to similar problems, one can consult for instance the work by  Chambolle, Desjardins, Esteban and Grandmont, \cite{ChambolleDesjardinsEstebanGrandmont2005}, Grandmont \cite{Grandmont2008}, Muha and Cani{\'c} \cite{MuhaCanic2013}, Lengeler \cite{Lengeler2014Generalized},  Lengeler and R{\r u}{\v z}i{\v c}ka \cite{LengelerRuzicka2014}, Casanova, Grandmont and Hillairet \cite{CasanovaGrandmontHillairet2021}, Muha  and Schwarzacher \cite{MuhaSchwarzacher2022}, and the references therein.

\medbreak
 
Recently, Mensah, Schwarzacher, Su and the first author proved in \cite{BreitMensahSchwarzacherSu2023}, could it be either for Kirschoff plates or a viscoelastic shell,  a three-dimensional Ladyzenskaya--Prodi--Serrin conditional result, i.e. if
\begin{align}
    \eta \in \L^\infty(0,T;\C^1(\partial\Omega^\ast))\quad\text{ and }\quad\uu \in \L^r(0,T;\L^s(\Omega_{\eta(\cdot)})),\quad \frac{2}{r}+\frac{3}{s}\leqslant 1,\quad 3<s\leqslant\infty,\label{eq:3DLadyzenskaya--Prodi--Serrin}
\end{align}
then, under the assumptions of \cite{BreitMensahSchwarzacherSu2023}, the weak solution $(\uu,\eta)$ must be, in this case, a strong solution on $(0,T)$ and is \emph{the} unique weak solution, giving therefore weak-strong uniqueness.

\medbreak

\paragraph*{Non-Hilbertian framework and the $\L^q(\L^p)$-type setting.}The theories and studies mentioned above are essentially Hilbertian: the underlying spaces are mostly $\L^2$-based. A genuinely non-Hilbertian $\L^p$-theory was developed later for elastic plates via  $\L^q$-maximal regularity techniques. The topic is fairly recent, and became an active research area over the past few years. The $\L^p$-analysis, beyond its own interest to simplify nonlinear estimates, can also be motivated by \eqref{eq:3DLadyzenskaya--Prodi--Serrin}. In \cite{DenkSaal2020}, Denk and Saal established maximal regularity for the linearized interaction of an $n$-dimensional incompressible fluid with a structurally damped Kirchhoff plate in a perturbed half-space, and proved nonlinear strong well-posedness on any prescribed finite time interval for sufficiently small compatible data in the $\L^q(\L^p)$ setting. In \cite{MaityTakahashi2021Compressible}, Maity and Takahashi proved local strong well-posedness and global strong well-posedness for small perturbations of equilibrium in an $\L^q(\L^p)$ framework for a three-dimensional compressible Navier--Stokes--Fourier fluid coupled to a two-dimensional structurally damped plate, using maximal regularity of the associated linear problems. In \cite{MaityTakahashi2021}, the same authors established maximal $\L^q(\L^p)$-regularity of the coupled linear Stokes--damped-plate operator through $\mathcal{R}$-sectoriality, and proved nonlinear strong existence and uniqueness for small times or small data for an incompressible fluid coupled to a damped plate occupying part of its boundary. In \cite{CelikKyed2021}, Celik and Kyed established time-periodic maximal $\L^p$-regularity for the linearized interaction of a $3\D$ incompressible fluid with a structurally damped Kirchhoff--Love plate in a horizontally periodic cell, and constructed strong nonlinear periodic solutions for sufficiently small forcing in the diagonal $\L^p(\L^p)$ setting, with $p>2$. In \cite{BrandtMindrilaRoy2026}, Brandt, M\^{i}ndril\u{a} and Roy constructed strong time-periodic solutions for small forcing for a $3\D$ incompressible fluid coupled to a $2\D$ damped plate and a three-dimensional viscoelastic layer, using periodic maximal regularity and $\mathcal{R}$-sectoriality of the linearized multilayered operator. In \cite{BhandariDjebourNecasova2026}, Bhandari, Djebour and Ne\v{c}asov\'{a} proved local strong existence and uniqueness in an $\L^q(\L^p)$ framework for a three-dimensional compressible fluid coupled to a damped plate, with Navier-slip conditions on both the moving interface and the fixed boundary, for $q>2$, $p>3$, and $1/q+1/(2p)<1/2$. In \cite{BinzHieberRoy2026}, Binz, Hieber and Roy established local strong well-posedness for arbitrary initial data and global strong well-posedness for small initial data via weighted-in-time $\L^r_\mu(\L^p)$-maximal regularity, for a $3\D$ incompressible Navier--Stokes fluid coupled to a volumetric Kelvin--Voigt poroviscoelastic Biot medium across a fixed interface with Beavers--Joseph--Saffman conditions. Their framework includes critical Besov spaces  for the solvability of Navier--Stokes part of the system and a continuation criterion involving the coupled variables.

These results show that suitable spatial integrability of the data can be propagated to the solution, but, except the recent preprint by Binz, Hieber and Roy \cite{BinzHieberRoy2026}, no results for Fluid Structure Interaction seem to reach the critical low-regularity scale that is now standard for the Navier--Stokes and many related fluid equations in fixed domains. Yet, this is achieved for a system which is really different in nature: The model couples a free Navier–Stokes fluid with a fluid-saturated poroviscoelastic medium across a fixed interface; consequently, both domains remain stationary.

\medbreak

\paragraph*{Critical function spaces.}To explain what we mean by ``critical'' and to further motivate the functional framework of the present paper, it turns out that investigating the well-posedness of such a non-linear system, the notion of a \emph{scaling--invariant space} plays a fundamental role, as it reflects the balance between nonlinearity and dissipation (or the lack thereof). The fluid equation has a natural (parabolic) scaling law: if $\Omega=\RR^n_+$, $T=\infty$, and $(\uu(t,x),\pi(t,x))$ is a solution to the fluid part of \eqref{eq:FSIFullIntro}, then for any $\lambda>0$
\begin{align}\label{eq:scaling}
    \uu_\lambda(t,x)=\lambda \uu(\lambda^2 t,\lambda x),\qquad \pi_\lambda(t,x)=\lambda^2 \pi(\lambda^2 t,\lambda x),
\end{align}
is also a solution of the fluid part. A function space $\X$ is called critical for the Navier--Stokes part of \eqref{eq:FSIFullIntro} when $$\|\uu_\lambda\|_{\X(\RR_+\times\RR^n_+)}=\|\uu\|_{\X(\RR_+\times\RR^n_+)},$$ so that its norm is unchanged under the rescaling \eqref{eq:scaling}. Criticality, in this precise sense, identifies the regularity threshold suggested by the scaling of the equation: subcritical spaces favour dissipation at small scales, whereas supercritical spaces allow nonlinear effects to concentrate. Working in scaling--invariant spaces therefore provides a natural framework for existence, uniqueness, and stability results consistent with the scaling of the system, and often highlights the main analytical difficulties of the problem.

The homogeneous Lebesgue--Besov space $\L^\infty(\RR_+;\dot{\B}^{n/p-1}_{p,1}(\RR^n_+))$ is critical\footnote{Other function spaces are obviously admissible, such as $\L^r(\RR_+;\dot{\W}^{\tau,s}(\RR^{n}_+))$, $\frac{2}{r}+\frac{n}{s}=1+\tau$, $1\leqslant s,r\leqslant \infty$, $\tau\in\RR$.} for the velocity, in the sense of \eqref{eq:scaling} with
\begin{align*}
 \sup_{t\geqslant 0} \,\lVert \uu_\lambda(t)\rVert_{\dot{\B}^{n/p-1}_{p,1}(\RR^n_+)}\sim\sup_{t\geqslant 0} \,\lVert \uu(t)\rVert_{\dot{\B}^{n/p-1}_{p,1}(\RR^n_+)},\qquad \lambda>0.
\end{align*}
When a function space is dilation invariant and bounded in-time, we say that the inner space variable Banach space, here $\dot{\B}^{n/p-1}_{p,1}$, is critical for the initial data. Likewise, the maximal regularity quantities
\begin{align}
 \partial_t\uu,\ \nabla^2\uu,\ \nabla\pi\in\L^1(\RR_+;\dot{\B}^{n/p-1}_{p,1}(\RR^n_+))\label{eq:CriticalSpacesL1BesovIntro}
\end{align}
are also invariant under the same scaling, after the corresponding rescaling of the time interval. Although a bounded moving domain is not itself invariant under dilations, these indices identify the natural local regularity of the fluid variables. Indeed, assuming the boundary is locally identifiable with $\partial\RR^n_+=\RR^{n-1}$, the critical scaling for the fluid equation, by \eqref{eq:FSIFullIntro}${}_{(3)}$, forces us to consider the scaled unknown
\begin{align*}
    \eta_\lambda(t,x'):=\frac{1}{\lambda}\eta(\lambda^2t,\lambda x'),
\end{align*}
which, plugged with $(\uu_\lambda(t,x),\pi_\lambda(t,x))$ in \eqref{eq:FSIFullIntro}${}_{(4)}$, yields
\begin{align}
    &\lambda^3(\partial_t^2\eta - \alpha\Delta'\partial_t \eta + \Delta'^2\eta)(\lambda^2t,\lambda x') + \lambda^2(\mathfrak{e}_n^\top \TT(\uu,\pi)|_{\partial\RR^n_+}\mathfrak{e}_n)(\lambda^2t,\lambda x')\nonumber\\ &= (\lambda^2-\lambda^3)(\mathfrak{e}_n^\top \TT(\uu,\pi)|_{\partial\RR^n_+}\mathfrak{e}_n)(\lambda^2t,\lambda x').\label{eq:ScalingDefaultBoudnaryIntro}
\end{align}
One should notice the scaling gap with the traction term, so that the scaling invariance for the full system is violated. This also indicates that, morally speaking, one regularizes the boundary unknown by one more derivative than the fluid, in terms localization-integrability. Moreover, it actually shows that the elastic shell dominates in the regime of high frequencies, while being dominated by the traction term at the low frequency regime. However, in a bounded domain with compact boundary, functions we consider are already fully localized, this means one only has essentially one type of low frequency mode related to the mean value. Consequently, the latter boundary equation is necessarily always in a sub-critical regime, with regard to the scaling regime of the traction term when the fluid equation is in a critical regime. Thus, it completely smooths out and  should drive the regularity dynamics on the boundary.

\paragraph*{$\L^1$-in-time maximal regularity in the critical framework for moving/free boundary problems.}The Besov spaces $\B^{s}_{p,1}$ are also particularly well suited to nonlinear analysis: the summability index $1$ provides the endpoint product, trace, and composition estimates needed to control the transformed equations. This point of view is consistent with the critical $\L^1$-in-time theory developed for free-boundary and related fluid problems; see, for instance, \cite{DanchinMucha2009,DanchinMucha2015,DanchinHieberMuchaTolk2020},  \cite{OgawaShimizu2016,OgawaShimizu2021,OgawaShimizu2022,OgawaShimizu2024,OgawaShimizu2026} as well as \cite{ShibataWatanabe2025}. More precisely $\L^1$-in-time control for this type of problem is almost unavoidable as it appears naturally, even in the elementary analysis.

It turns out that for free-boundary problems the regularity requirement \[
    \uu\in\W^{1,1}(0,T;\B^{n/p-1}_{p,1})\cap\L^{1}(0,T;\B^{n/p+1}_{p,1}),
\] according to \eqref{eq:CriticalSpacesL1BesovIntro} and a \emph{critical} Sobolev embedding, implies 
\begin{align*}
    \uu\in\L^{1}(0,T;\B^{n/p+1}_{p,1})\hookrightarrow\L^{1}(0,T;\W^{1,\infty}),
\end{align*}
which means
\begin{align}
    \int_{0}^T \lVert \nabla\uu(\tau,\cdot)\rVert_{\L^\infty(\Omega_{\eta(\tau)})} \d\tau \lesssim_{p,n}\int_{0}^T \lVert \nabla\uu(\tau,\cdot)\rVert_{\B^{n/p}_{p,1}(\Omega_{\eta(\tau)})} \d\tau<\infty.\label{eq:IntroL1LipschitzControl}
\end{align}
This is exactly the amount of regularity one needs to control the Lagrangian change of variable for any $0\leqslant t< T$, say the material flow following the fluid particles,
\begin{align*}
    \X_{\mathbf{u}}(t,y) = y+\int_{0}^t\uu(\tau, \X_{\mathbf{u}}(\tau,y)) \d \tau,\quad y\in\Omega_{\eta(0)},\quad0\leqslant  t <T
\end{align*}
which pulls back the fluid equation to $\Omega_{\eta(0)}$ and turns the material derivative into $\partial_t(\uu\circ\X_\uu)$, where $\X_\uu(0,\cdot)=\mathrm{Id}_{\Omega_{\eta(0)}}$. Indeed, it is classical to derive from Gronwall's inequality that
\begin{align}
    &\max\{\lVert \D\X_\uu(t,\cdot)-\mathbf{I}_n \rVert_{\L^\infty(\Omega_{\eta(0)})},\lVert [\D\X_\uu(t,\cdot)]^{-1}-\mathbf{I}_n \rVert_{\L^\infty(\Omega_{\eta(0)})}\}\notag\\
    &\qquad \leqslant \exp\left(\int_{0}^t \lVert \nabla\uu(\tau,\cdot)\rVert_{\L^\infty(\Omega_{\eta(\tau)})} \d\tau\right)-1.\label{eq:IntroL1LipschitzBlowUpFlow}
\end{align}
Therefore, a small integral on $(0,\infty)$ keeps both matrices close to the identity and the given flow remains well-defined  uniformly in time. At a finite continuation time, the integral over a shrinking terminal interval tends to zero, giving small distortion for the flow restarted on that interval.

\medbreak

Regarding other uniqueness or continuation criteria, it is also remarkable that by interpolation inequalities, one has the critical embedding
\begin{align*}
    \W^{1,1}(0,T;\B^{n/p-1}_{p,1})\cap\L^{1}(0,T;\B^{n/p+1}_{p,1})\hookrightarrow \L^r(0,T;\L^q),\quad \frac{2}{r}+\frac{n}{q}=1,\quad \max(p,n)\leqslant q \leqslant \infty.
\end{align*}
Therefore, the fluid part  of the Prodi--Serrin-Ladyzenskaya criterion \eqref{eq:3DLadyzenskaya--Prodi--Serrin} is automatically fulfilled for a solution $\uu\in\W^{1,1}(0,T;\B^{3/p-1}_{p,1})\cap\L^{1}(0,T;\B^{3/p+1}_{p,1})$, in dimension $n=3$, taking $q>\max(p,3)$.\footnote{Notice that this part also applies to standard Navier--Stokes equations, without any coupling.}

\medbreak

However, at the first glance, the moving geometry introduces an additional difficulty. The normal trace of the fluid stress acts as the forcing term in the shell equation and therefore costs $1/p$ of a derivative at the interface. At the same time, the fourth-order elastic operator provides the spatial smoothing needed to recover the regularity of the displacement. The functional spaces for $\eta$ must consequently be chosen together with those for $(\uu,\pi)$ rather than independently.

\noindent The scaling analysis \eqref{eq:ScalingDefaultBoudnaryIntro} and the trace theory indicates for a boundary solution
\begin{align*}
    \eta\in\W^{2,1}(0,T;\B^{\frac{n-1}{p}-1}_{p,1})\cap \L^1(0,T;\B^{\frac{n-1}{p}+3}_{p,1}).
\end{align*}
By interpolation inequalities, one obtains the \emph{critical} embedding
\begin{align*}
    \eta\in\W^{2,1}(0,T;\B^{\frac{n-1}{p}-1}_{p,1})\cap \L^1(0,T;\B^{\frac{n-1}{p}+3}_{p,1})\hookrightarrow \W^{1,1}(0,T;\B^{\frac{n-1}{p}+1}_{p,1}) \hookrightarrow \C^0([0,T];\C^1).
\end{align*}
So that, now, this is the shell part of the Prodi--Serrin-Ladyzenskaya criterion \eqref{eq:3DLadyzenskaya--Prodi--Serrin} which is automatically fulfilled for a solution $\eta\in\W^{2,1}(0,T;\B^{2/p-1}_{p,1})\cap\L^{1}(0,T;\B^{2/p+3}_{p,1})$, in dimension $n=3$.

\medbreak

Thus, one should look for a solution in the (maximal) regularity class
\begin{align*}
    &\mathbf{V}=\left(\begin{array}{c}
         \uu\\
         \eta\\
         \partial_t\eta
    \end{array}\right)\in\W^{1,1}(0,T;\B^{n/p-1}_{p,1}\times \B^{\frac{n-1}{p}+1}_{p,1}\times \B^{\frac{n-1}{p}-1}_{p,1})\\
    &\qquad \cap \L^1(0,T;\B^{n/p+1}_{p,1}\times \B^{\frac{n-1}{p}+3}_{p,1}\times \B^{\frac{n-1}{p}+1}_{p,1}),
\end{align*}
and for such a solution $(\uu,\eta)$, the integrability conditions in \eqref{eq:3DLadyzenskaya--Prodi--Serrin} are fulfilled in dimension $3$.

\medbreak

The standard idea is to construct a solution via fixed point-type arguments. One is then due to rewrite \eqref{eq:FSIFullIntro} seemingly as a (quasi-)linear abstract Cauchy problem
\begin{align}
    \partial_t\mathbf{V}+\boldsymbol{\mathcal{A}}\mathbf{V} =\mathbf{F} ,\qquad \text{and}\qquad \mathbf{V}(0)=\mathbf{V}_0,\tag{ACP}\label{eq:IntroACP}
\end{align}
in order to construct solutions via a  fixed point method, for a suitable linear ``elliptic'' operator $\boldsymbol{\mathcal{A}}$, asking then for a proper linear regularity theory, where ultimately
\begin{align*}
    \mathbf{F}=\mathbf{F}(\mathbf{V},\partial_t\uu)\in\L^q(0,T;\X),
\end{align*}
provided $1\leqslant q\leqslant \infty$. One is then due to prove existence and uniqueness to the corresponding subsequent linear problem with an estimate, when $\mathbf{V}(0)=0$,
\begin{align*}
    \lVert \partial_t\mathbf{V}\rVert_{\L^q(0,T;\X)}+\lVert \boldsymbol{\mathcal{A}}\mathbf{V}\rVert_{\L^q(0,T;\X)}\lesssim_{q,\X,\boldsymbol{\mathcal{A}}}\lVert \mathbf{F}\rVert_{\L^q(0,T;\X)}\tag{MR${}_q$}\label{eq:MaxRegLq}.
\end{align*}
As alluded in the previous discussions, we would  to take: $q=1$, $\X=\B^{n/p-1}_{p,1}\times \B^{\frac{n-1}{p}+1}_{p,1}\times \B^{\frac{n-1}{p}-1}_{p,1}$ with $\D(\boldsymbol{\mathcal{A}})\subseteq\B^{n/p+1}_{p,1}\times \B^{\frac{n-1}{p}+3}_{p,1}\times \B^{\frac{n-1}{p}+1}_{p,1}$.

When the (closed unbounded) operator $(\D(\boldsymbol{\mathcal{A}}),\boldsymbol{\mathcal{A}})$ (or in short $\boldsymbol{\mathcal{A}}$) satisfies existence and uniqueness to \eqref{eq:IntroACP} with the estimate \eqref{eq:MaxRegLq}, we say that $\boldsymbol{\mathcal{A}}$ has the $\boldsymbol{\L^q}$\textbf{-maximal regularity property} \ref{eq:MaxRegLq}.

It is classical, \cite{CoulhonLamberton1986}, that \eqref{eq:MaxRegLq} uniformly for $0<T<\infty$ for a closed, densely defined operator $(\D(\boldsymbol{\mathcal{A}}),\boldsymbol{\mathcal{A}})$ on $\X$ \emph{implies} that $\boldsymbol{\mathcal{A}}$ is \emph{necessarily} sectorial of angle $\omega$ for some $\omega\in[0,\frac{\pi}{2})$, which exactly means
\begin{enumerate}
    \item its spectrum satisfies $\sigma(\boldsymbol{\mathcal{A}})\subset \overline{\Sigma}_\omega=\{0\}\cup\{z\in\CC^\ast:|\arg(z)|\leqslant\omega\}$ for some $\omega \in[0,\frac{\pi}{2})$; and
    \item all $\mu\in(\omega,\pi)$, there exists $C_\mu>0$, such that the following holds
    \begin{align}\label{eq:SectCondtn}
        \lVert \lambda (\lambda\I-\boldsymbol{\mathcal{A}})^{-1} x\rVert_{\X} \leqslant C_\mu \lVert x\rVert_{\X},\qquad \forall x\in\X, \quad\forall \lambda \in\CC\setminus\overline{\Sigma}_\mu.
    \end{align}
\end{enumerate}
This, by  \cite[Thm.~3.7.11]{ArendtBattyHieberNeubranker2011}, for a densely defined operator is equivalent to the fact  that $-\boldsymbol{\mathcal{A}}$ generates a bounded holomorphic $\mathrm{C}_0$-semigroup  $(e^{-z\boldsymbol{\mathcal{A}}})_{z\in\Sigma_\theta\cup\{0\}}$ on $\X$ for all  $\theta\in(0,\frac{\pi}{2}-\omega)$.

Beyond the Hilbert space setting, establishing \eqref{eq:MaxRegLq} for an operator $\boldsymbol{\mathcal{A}}$ on $\X$ generally requires substantial work. The main criteria and proof techniques are by now well established~\cite{bookDenkHieberPruss2003,KunstmannWeis2004,PrussSimonett2016,KunstmannWeis2017,BreitGaudin2025}. The difficulty arises even for standard elliptic operators with sufficiently smooth coefficients, such as the Laplacian and elliptic operators from incompressible fluids mechanics such as the Stokes operator, in the familiar $\L^p(\Omega)$ setting with $1<p<\infty$. Proofs of \eqref{eq:MaxRegLq} often rely on operator-theoretic arguments that involve the geometry of the underlying Banach space. In particular, $\mathcal{R}$-boundedness controls the action of operator families on Rademacher sums and underpins the operator-valued Fourier multiplier theory used to characterize maximal regularity in the most common settings~\cite{Weis2001}. For a detailed account of $\L^q$-maximal regularity in \emph{natural frameworks}, we refer to \cite{bookDenkHieberPruss2003,KunstmannWeis2004,Monniaux2009MaxReg,PrussSimonett2016,BechtelBuiKunstmann2024} and the references therein, as well as to the second author's brief review~\cite[Sec.~2]{Gaudin2023}. The Fourier multiplier methods described above apply for time exponents $q\in(1,\infty)$ as they rely on Banach-valued Harmonic Analysis techniques, and this is known to be essentially optimal for most standard reflexive (actually UMD) Banach spaces.

\medbreak

However, this may raise the following legitimate questions:
\begin{enumerate}
    \item[(a)] \underline{\textbf{The importance of $\L^1$-in-time estimates.}} The first natural reason, is that the Lagragian flow following the particles \eqref{eq:IntroL1LipschitzBlowUpFlow} remains Lipschitz through the evolution and remains in the scale of critical spaces
    \begin{align*}
       \nabla\uu\in\L^1(0,T;\L^\infty), \text{ i.e. }\quad\uu\in\L^1(0,T;\dot{\W}^{1,\infty}),
    \end{align*}
    so that we never leave the critical (scaling invariant) framework.
    \item[(b)] \underline{\textbf{A motivation for the employment of the endpoint space $\B^s_{p,1}$.}} \newline
It turns out that $\B^{n/p}_{p,1}$ is the only space (among the ``standard'' scales of function spaces) which critically embeds in $\L^\infty$.

    Furthermore, question (a) suggests for $\L^1$-in-time maximal regularity over a Banach $\X$. It has been proved, in \cite[Thm~4.5]{BechtelBuiKunstmann2024}, that if it occurs,  it implies necessarily that $\X$ must be a real interpolation space with integrability index $1$, i.e., there exist two Banach spaces $\X_{-1}$ and $\X_1$ such that
    \begin{align*}
        \X =(\X_{-1},\X_{1})_{\frac{1}{2},1}
    \end{align*}
    as sets and with equivalence of norms. Here $(\cdot,\cdot)_{\theta,r}$, $0<\theta<1$, $r\in[1,\infty]$, is the real interpolation functor.

    Therefore, since in practice elliptic operators are given on $\L^p$ spaces with domains described as a closed subspace of Sobolev spaces, say $\W^{k,p}$, this suggests one is then naturally due to consider Besov spaces $\B^{s}_{p,1}=(\L^p,\W^{k,p})_{\frac{s}{k},1}$, $0<s<k$.
    
    \item[(c)] \underline{\textbf{The systematic approach to $\L^1$-in-time estimates on $\B^s_{p,1}$.}} \newline
Actually,  many $\L^1$-in-time results have been proved manually by localization techniques for several linear systems relevant within the fluid dynamic community, \cite{DanchinMucha2009,DanchinMucha2015,DanchinTolksdorf2023,OgawaShimizu2021,OgawaShimizu2022,OgawaShimizu2024,KuoShibata2025,ShibataWatanabe2025,OgawaShimizu2026}. \newline
However, it turns out that a general operator-theoretical framework was already available due to Da Prato and Grisvard \cite[Thms.~4.7~\&~4.15]{DaPratoGrisvard1975}, \newline
see also  \cite[Thm.~2.7,~Cor.~2.8]{DanchinTolksdorf2023}, \cite[Cor.~4.6,~Cor~4.8,~Thm.~4.9]{BechtelBuiKunstmann2024}: Assume $-\boldsymbol{\mathcal{A}}$ generates a bounded holomorphic $\C_0$-semigroup on $\X$ and that $0\in\rho(\boldsymbol{\mathcal{A}})$. For $0<\theta<1$, then $\boldsymbol{\mathcal{A}}$ has $\L^1$-maximal regularity in $\X_{\theta,1}=(\X,\D(\boldsymbol{\mathcal{A}}))_{\theta,1}$. In particular, solutions of \eqref{eq:IntroACP} are unique and satisfy an estimate
    \begin{align*}
        \lVert\partial_t\mathbf{V}\rVert_{\L^1(0,T;\X_{\theta,1})}+\lVert\boldsymbol{\mathcal{A}}\mathbf{V}\rVert_{\L^1(0,T;\X_{\theta,1})}\lesssim_{\X,\boldsymbol{\mathcal{A}},\theta}\lVert\mathbf{V}_0\rVert_{\X_{\theta,1}}+\lVert\mathbf{F}\rVert_{\L^1(0,T;\X_{\theta,1})},
    \end{align*}
    uniformly in $T$~\cite[Sec.~4]{BechtelBuiKunstmann2024}, \cite[Cor.~2.8]{DanchinTolksdorf2023}. Again, according to (b), the model identity $$(\mathrm{H}^{s_0,p},\mathrm{H}^{s_0+s_1,p})_{\theta,1}=\B^{s_0+s_1\theta}_{p,1}$$ explains how the Besov scale enters.
\end{enumerate}

More precisely, one has the following statement
\begin{theorem}[ \textbf{Da Prato--Grisvard} ]\label{thm:DaPratoGrisvard} Let $\theta\in(0,1)$. Consider $(\D(A),A)$ an $\omega$-sectorial operator on a Banach space $\X$, with $\omega\in[0,\frac{\pi}{2})$, i.e. satisfying \eqref{eq:SectCondtn}. Let $T\in(0,\infty)$. Then, provided $f\in\L^{1}(0,T; (\X,\D(A))_{\theta,1})$ and $u_0\in (\X,\D(A))_{\theta,1}$, the problem 
\begin{align}\tag{ACP}\label{ACP}
    \left\{\begin{array}{rl}
            \partial_t u(t) +Au(t)  &= f(t) \text{, }\quad 0<t<T \text{, }\\
            u(0) &= u_0\text{.}
    \end{array}
    \right.
\end{align}
admits a unique mild solution $u\in \C^{0}_{ub}([0,T];  (\X,\D(A))_{\theta,1})$, such that $$u\in\W^{1,1}(0,T;(\X,\D(A))_{\theta,1})\quad\text{ and }\quad Au \in \L^{1}(0,T;  (\X,\D(A))_{\theta,1}),$$
with the estimates
\begin{align*}
    &\lVert u\rVert_{\L^{\infty}(0,T; (\X,\D(A))_{\theta,1})} + \lVert (u,\partial_t u, Au)\rVert_{\L^1(0,T; (\X,\D(A))_{\theta,1})}\\
    &\qquad \lesssim_{\theta,\X,A,T} \lVert f \rVert_{\L^1(0,T; (\X,\D(A))_{\theta,1})}+ \lVert u_0\rVert_{ (\X,\D(A))_{\theta,1}}.
\end{align*}
If additionally  $0\in\rho(A)$, \textit{i.e.}, if $A$ is invertible, then the implicit continuity constants are independent of $T$, and the result remains valid for $T=\infty$. Furthermore, there exists $c_0>0$, such that for any $c\in[0,c_0]$, if $ e^{ct} f \in\L^1(\RR_+; (\X,\D(A))_{\theta,1})$,
\begin{align*}
    &\lVert e^{c t}u\rVert_{\L^{\infty}(\RR_+; (\X,\D(A))_{\theta,1})} + \lVert e^{ct}(u,\partial_t u, Au)\rVert_{\L^1(\RR_+; (\X,\D(A))_{\theta,1})}\\
    &\qquad \lesssim_{\theta,\X,A} \lVert e^{ct} f \rVert_{\L^1(\RR_+; (\X,\D(A))_{\theta,1})}+ \lVert u_0\rVert_{ (\X,\D(A))_{\theta,1}}.
\end{align*}
\end{theorem}

Another major advantage of such a framework given  by Theorem~\ref{thm:DaPratoGrisvard}, is that one is then ``just due'' to prove sectoriality of the operator  \eqref{eq:SectCondtn} and then to describe the subsequent real interpolation spaces. Both, in practice, often boils down to investigate for refined elliptic regularity theory, see, for instance, \cite{DanchinTolksdorf2023,BreitGaudin2025}.

\subsection{Presentation of the main results and outline of the paper.}\label{sec:intro-main}

In the following two statements, the normal trace in \eqref{eq:CompCdtnMainThmIntro} is understood by Green's formula. More precisely, for $\psi\in\Ccinfty(\RR^3)$, the compatibility condition reads
\begin{align*}
    \langle\uu_0,\nabla\psi\rangle_{\Omega_{\eta_0}}=\langle\dot{\eta}_0,(\psi\circ\boldsymbol{\varphi}_{\eta_0})\nn^\top\mathbf{B}_{\eta_0}^\top\nn\rangle_{\partial\Omega^\ast}.
\end{align*}
where, on $\partial\Omega^\ast$, $\nn^\top\mathbf B_{\eta_0}^\top\nn =\det(\mathbf{I}_n+\eta_0\nabla_{\partial\Omega^\ast}\nn).$

\begin{theorem}[Global well-posedness] Let $\alpha\in(0,1)$ and $2<p<\min(6,2/(1-\alpha))$. Let $\Omega^\ast\subset \RR^3$ be a connected bounded domain with connected $\B^{2/p+2+\alpha}_{p,1}$-boundary. There exists $\varepsilon>0$ such that for any  ${\eta}_0\in\B^{2/p+1}_{p,1}(\partial\Omega^\ast;\RR)$,  $\dot{\eta}_0\in\B^{2/p-1}_{p,1}(\partial\Omega^\ast;\RR)$ and $\uu_0\in\B^{3/p-1}_{p,1}(\Omega_{\eta_0};\RR^3)$ satisfying
\begin{align}\label{eq:CompCdtnMainThmIntro}
    \div \uu_0 =0,\quad  \text{ and }\quad(\uu_0|_{\partial\Omega_{\eta_0}}\cdot\nn_{\eta_0})\circ\boldsymbol{\varphi}_{\eta_0} = \dot{\eta}_0\nn\cdot(\nn_{\eta_0}\circ\boldsymbol{\varphi}_{\eta_0}),
\end{align}
and such that
\begin{align*}
    \lVert \uu_0\rVert_{\B^{3/p-1}_{p,1}(\Omega_{\eta_0})}+\lVert {\eta}_0\rVert_{\B^{2/p+1}_{p,1}(\partial\Omega^\ast)}+\lVert \dot{\eta}_0\rVert_{\B^{2/p-1}_{p,1}(\partial\Omega^\ast)}\leqslant \varepsilon,
\end{align*}
the fluid-structure interaction system with $T=\infty$
\begin{align}
    \left\{\begin{array}{rlc}
        \partial_t\uu + (\uu\cdot\nabla) \uu - \Delta\uu+\nabla\pi &= 0& \text{ in }(0,T)\times\Omega_{\eta(\cdot)}  \\
     \div \uu &= 0& \text{ in }(0,T)\times\Omega_{\eta(\cdot)}\\
     \uu|_{\partial\Omega_{\eta(t)}}\circ\boldsymbol{\varphi}_{\eta(t)}  &= \partial_t\eta \nn& \text{ on }(0,T)\times\partial\Omega^\ast\\
     \multicolumn{2}{l}{\partial_t^2\eta - \alpha\Delta_{\partial\Omega^\ast}\partial_t \eta + \Delta_{\partial\Omega^\ast}^2\eta} &\\
     \multicolumn{2}{r}{= -|\mathrm{Jac}_{\partial}(\boldsymbol{\varphi}_{\eta(t)})|\nn^\top[(\TT(\uu,\pi)|_{\partial\Omega_{\eta(t)}}\nn_{\eta(t)})\circ\boldsymbol{\varphi}_{\eta(t)}]}& \text{ on }(0,T)\times\partial\Omega^\ast\\
     \uu(0) &= \uu_0& \text{ in }\Omega_{\eta(0)}\\
     (\eta, \partial_t\eta)(0) &= (\eta_0,\dot{\eta}_0)& \text{ on }\partial\Omega^\ast
    \end{array}\right.\tag{$\mathrm{FSI}$}\label{eq:FSIFullMainThmIntro}
\end{align}
admits a unique solution $(\uu,\pi,\eta)$  and a constant $\eta_\infty$, determined near zero by $|\Omega_{\eta_\infty}|=|\Omega_{\eta_0}|$, with 
\begin{align*}
    (\uu,\pi)\in\W^{1,1}(\RR_+;\B^{3/p-1}_{p,1}(\Omega_{\eta(\cdot)}))\cap\L^{1}(\RR_+;\B^{3/p+1}_{p,1}(\Omega_{{\eta(\cdot)}}))\times \L^{1}(\RR_+;\B^{3/p}_{p,1}(\Omega_{\eta(\cdot)}))\\
    \text{ and }\quad \eta -\eta_\infty\in\W^{2,1}(\RR_+;\B^{2/p-1}_{p,1}(\partial\Omega^\ast))\cap\L^{1}(\RR_+;\D^{2/p-1}_{p,1}(\Delta_{\partial\Omega^\ast}^2)).
\end{align*}
\medbreak
\noindent Furthermore, the family of moving domains satisfies
\begin{align*}
     (\Omega_{\eta(t)})_{t\geqslant 0}\in\C^0(\C^1)\cap\C^{1/2}(\C^0)\cap\L^1_{\mathrm{loc}}(\C^{1,\alpha}).
\end{align*}
\end{theorem}

We also have a local well-posedness result for arbitrary large, but admissible, initial data. 

\begin{theorem}[Local well-posedness]\label{thm:LocalWellPosedness} Let $\alpha\in(0,1)$ and $2<p<\min(6,2/(1-\alpha))$. Let $\Omega^\ast\subset \RR^3$ be a connected bounded domain with connected $\B^{2/p+2+\alpha}_{p,1}$-boundary. For any  ${\eta}_0\in\B^{2/p+1}_{p,1}(\partial\Omega^\ast;\RR)$,  $\dot{\eta}_0\in\B^{2/p-1}_{p,1}(\partial\Omega^\ast;\RR)$ and $\uu_0\in\B^{3/p-1}_{p,1}(\Omega_{\eta_0};\RR^3)$ with $\eta_0$ admissible in the sense of Corollary~\ref{cor:RegularizedHanzawaBesovsp1}, satisfying \eqref{eq:CompCdtnMainThmIntro}, there exists $T>0$ depending on $\uu_0$, $\eta_0$ and $\dot{\eta}_0$ such that the fluid-structure interaction system \eqref{eq:FSIFullIntro} admits a unique solution $(\uu,\pi,\eta)$ with 
\begin{align*}
    (\uu,\pi)\in\W^{1,1}(0,T;\B^{3/p-1}_{p,1}(\Omega_{\eta(\cdot)}))\cap\L^{1}(0,T;\B^{3/p+1}_{p,1}(\Omega_{{\eta(\cdot)}}))\times \L^{1}(0,T;\B^{3/p}_{p,1}(\Omega_{\eta(\cdot)}))\\
    \text{ and }\quad \eta\in\W^{2,1}(0,T;\B^{2/p-1}_{p,1}(\partial\Omega^\ast))\cap\L^{1}(0,T;\D^{2/p-1}_{p,1}(\Delta_{\partial\Omega^\ast}^2)).
\end{align*}
Furthermore, the family of moving domains satisfies
\begin{align*}
     (\Omega_{\eta(t)})_{0 \leqslant t < T}\in\C^0(\C^1)\cap\C^{1/2}(\C^0)\cap\L^1_{\mathrm{loc}}(\C^{1,\alpha}).
\end{align*}
\end{theorem}

The assertions on the moving domains follow by time interpolation and the Besov embeddings, taking into account that $\nn\in\C^{1,\alpha}(\partial\Omega^\ast)$ in the parametrization $\boldsymbol{\varphi}_{\eta(t)}$. Above $\D^{2/p-1}_{p,1}(\Delta_{\partial\Omega^\ast}^2)$ stand for the domain of the square of the Laplace--Beltrami operator $\Delta_{\partial\Omega^\ast}$ on the space $\B^{2/p-1}_{p,1}(\partial\Omega^\ast)$. It coincides with $\B^{2/p+3}_{p,1}(\partial\Omega^\ast)$ when $\partial\Omega^\ast$ is sufficiently smooth.

The purpose of our results acts at multiple levels, since
\begin{itemize}
    \item we improve significantly the regularity requirements for the reference geometry, and the initial domain;
    \item we allow for distributional initial velocity of the moving domain;
    \item furthermore, our results do have an $n$-dimensional counterpart for $n\geqslant 2$, given by the proof strategy of the present paper\footnote{The choice of $n=3$ is due to presentation purpose.};
    \item this seems to be the first global-in-time $\L^p$-type well-posedness result for a fully deformable shell;
    \item we achieved the analysis in the full critical regime, which seems to be completely new in dimension $n\geqslant 3$.
\end{itemize}

In order to incentivize our claims, in the following \textbf{Table~\ref{tab:RegularityInitialData}} below, we list the regularities of $\partial\Omega_{\eta_0}$ which has to be understood as a consequence of the corresponding critical Sobolev--Besov embeddings, restricting ourselves to the deformable part of the boundary whenever necessary. Here, $\C^{k,1^-}:=\bigcap_{0<\beta<1}\C^{k,\beta}$, and $\beta\in(0,1)$ is sufficiently small. We also recall that \cite{MuhaSchwarzacher2022} deals with weak solutions.

\begin{table}[htbp]
    \centering
    \renewcommand{\arraystretch}{1.35}
    \resizebox{\linewidth}{!}{
    \begin{tabular}{lcccccc}
        \hline
        Reference & $n$ & $\partial\Omega^\ast$ & $\eta_0$ & $\partial\Omega_{\eta_0}$ & $\dot{\eta}_0$ & $\uu_0$ \\
        \hline
        Grandmont \& Hillairet~\cite{GrHi2016}
        & $2$ & Flat, periodic & $\H^{3,2}$ & $\C^{2,1/2}$ & $\H^{1,2}$ & $\H^{1,2}$ \\
        Casanova~\cite{Casanova2017}
        & $2$ & Flat or $\H^{3,2}$ & $\H^{3,2}$ & $\C^{2,1/2}$ & $\H^{1,2}$ & $\H^{1,2}$ \\
        Denk \& Saal~\cite{DenkSaal2020}
        & $n$ & Flat & $\W^{5-3/p,p}$ & $\C^{1,\beta}$ & $\W^{3-3/p,p}$ & $\W^{2-2/p,p}$ \\
        Maity \& Takahashi~\cite{MaityTakahashi2021Compressible}
        & $3$ & Smooth, partly flat & $\B^{4-2/q}_{p,q}$ & $\C^{2,\beta}$ & $\B^{2-2/q}_{p,q}$ & $\B^{2-2/q}_{p,q}$ \\
        Muha \& Schwarzacher~\cite{MuhaSchwarzacher2022}
        & $3$ & $\C^3$ & $\H^{2,2}$ & $\C^{0,1^-}$ & $\L^2$ & $\L^2$ \\
        Breit~\cite{Breit2024FSI2D}
        & $2$ & Smooth & $\H^{3,2}$ & $\C^{2,1/2}$ & $\H^{1,2}$ & $\H^{1,2}$ \\
        Breit, Mensah, Schwarzacher \& Su~\cite{BreitMensahSchwarzacherSu2023}
        & $3$ & Smooth & $\H^{3,2}$ & $\C^{1,1^-}$ & $\H^{1,2}$ & $\H^{1,2}$ \\
        Bhandari, Djebour \& Ne\v{c}asov\'a~\cite{BhandariDjebourNecasova2026}
        & $3$ & Smooth, partly flat & $\B^{4-2/q}_{p,q}$ & $\C^{2,\beta}$ & $\B^{2-2/q}_{p,q}$ & $\B^{2-2/q}_{p,q}$ \\
        Breit, Mensah, Schwarzacher \& Su~\cite{BreitMensahSchwarzacherSu2026}
        & $3$ & Smooth & $\H^{4,2}$ & $\C^{2,1^-}$ & $\H^{2,2}$ & $\H^{2,2}$ \\
        Brandt, M\^{i}ndril\u{a} \& Roy~\cite{BrandtMindrilaRoy2026}
        & $3$ & $\C^3$, partly flat & $\B^{4-2/q}_{p,q}$ & $\C^{1,\beta}$ & $\B^{2-2/q}_{p,q}$ & $\B^{2-2/q}_{p,q}$ \\
        \hline
        \textbf{The present work}
        & $\geqslant 2$ & $\B^{(n-1)/p+2+\alpha}_{p,1}$ & $\B^{(n-1)/p+1}_{p,1}$ & $\C^1$ & $\B^{(n-1)/p-1}_{p,1}$ & $\B^{n/p-1}_{p,1}(\Omega_{\eta_0})$ \\
        \hline
    \end{tabular}}
    \caption{Comparison of the regularity assumptions on the reference geometry and the initial data.}
    \label{tab:RegularityInitialData}
\end{table}
In the $n$-dimensional case of the present work, one has $p>n-1$ ($\geqslant 2$ when $n\geqslant 3$).

\medbreak
The improvements with respect to the most direct related previous known results are the following:
\begin{itemize}
    \item Although Denk and Saal \cite{DenkSaal2020} obtained well-posedness on arbitrarily large finite time intervals for sufficiently small initial data in their $\L^p(\L^p)$ framework, only the fluid velocity reaches the critical regime for $p=(n+2)/3$. Scaling-wise, their boundary unknowns require one extra derivative above the critical regularity threshold. Furthermore, their exponentially weighted framework for the linearized system allows for solutions with exponential growth. In that regard, our result lies within the critical regularity class for both the velocity and the boundary unknown.
    \item In their work, Maity and Takahashi \cite{MaityTakahashi2021} obtained global well-posedness results for small initial data in a $\L^q(\L^p)$, neither the velocity nor the boundary unknowns lie within a critical regularity class. In that regard, again, our result lies within the critical regularity class for both the velocity and the boundary. Furthermore, their reference geometry is essentially smooth, and their initial boundary description is, up to a critical Sobolev embedding, of class $\C^{2,\beta}$, $0<\beta<1$. Ours is $1+\beta$ derivatives  less regular than theirs. Even more, our initial boundary velocity my not be even a measurable function in the present work.
\end{itemize}

\medbreak

We also want to emphasize that, besides improving upon previous results in the literature, we provide several refinements of the tools involved in the analysis and develop a general strategy relying as little as possible on the specific structure of the coupled Stokes--Shell operator. Yet as we still need to deal with the incompressibility condition, we introduce the corresponding adapted Leray projection for our problem and investigate properly its boundedness and analytical properties.

\medbreak

The paper is organized as follows:
\begin{itemize}
    \item \textbf{Sections~\ref{sec:Notations}--\ref{sec:para}} gather known results and some of their non-trivial refinements for Sobolev and Besov multipliers, their behavior with respect to traces and extensions, as well as the description of rough domains with boundary in multiplier spaces.
    \item \textbf{Section~\ref{sec:LapSpaceshypersurfaces}} contains the construction of Sobolev and Besov spaces on hypersurfaces of low regularity, their interpolation properties and their connection to fractional powers of the Laplace--Beltrami operator.
    \item \textbf{Section~\ref{sec:Hanzawa} }contains the construction of a regularized Hanzawa transform and the appropriate boundedness results in Sobolev and Besov multiplier spaces, which seems to be new. \textbf{Section~\ref{sec:noncylindricalfunctionspaces}} gathers some basic properties of function spaces on non-cylindrical time-space domains.
    \item \textbf{Section~\ref{sec:Reformulated}} is then dedicated to the reformulation of the fluid-structure interaction problem in a fixed geometry and its reduction to the study of a linear elliptic resolvent problem.
    \item \textbf{Section~\ref{Sec:StokesHalfSpace}} contains the derivation of resolvent estimates for the extended Stokes--Shell system in the half-space, in the framework of homogeneous and inhomogeneous Besov spaces.
    \item \textbf{Sections~\ref{sec:StokesBVP}}--\textbf{\ref{sec:LerayFSI}} gather known results and some of their non-trivial refinements for the Stokes boundary value problem and the Robin Laplacian in bounded domains of low regularity, necessary to construct a Leray projection adapted to the fluid-structure interaction problem.
    \item \textbf{Section~\ref{sec:StokesShellHilbert}} is dedicated to the construction of the extended Stokes--Shell operator by means of its associated sesquilinear form, and the study of its spectral properties in the Hilbertian setting.
    \item \textbf{Section~\ref{sec:StokesShellResolvent}} contains the derivation of resolvent estimates in Sobolev and Besov spaces on bounded domains, built upon the analysis performed in \textbf{Section~\ref{Sec:StokesHalfSpace}}. \textbf{Section~\ref{sec:StokesShellInterpolation}} gathers the corresponding interpolation results and domain characterizations for the extended Stokes--Shell operator.
    \item \textbf{Section~\ref{sec:LinFSIMaximalRegularity}} contains the derivation of $\L^1$-in-time maximal regularity estimates for the complete linear system, according to the regularity results gathered in \textbf{Section~\ref{sec:stokessteady}}, via the Da Prato--Grisvard Theorem, Theorem~\ref{thm:DaPratoGrisvard}.
    \item \textbf{Section~\ref{sec:FSISolve}} is then dedicated to the proof of our main results. \textbf{Section~\ref{sec:NonLinearEstimates}} concerns the equivalence between cylindrical and non-cylindrical solution spaces, as well as the appropriate Lipschitz bounds for the non-linear terms arising from the change of variables performed in \textbf{Section~\ref{sec:Reformulated}}.  \textbf{Section~\ref{sec:GlobalExistence}} concerns the global-in-time existence part for small initial data. \textbf{Section~\ref{sec:LocalExistence}} concerns the local-in-time existence part for arbitrarily large admissible initial data, requiring first to establish $\L^1$-in-time maximal regularity estimates for the linearized system in the initial configuration $\Omega_{\eta_0}$. \textbf{Section~\ref{sec:Uniqueness}} gives the proof of uniqueness for arbitrary initial data on finite time intervals.
    \item \textbf{Appendix~\ref{sec:SmallMultiplierDomains}} contains some additional results on domains with small boundary multiplier norms. \textbf{Appendix~\ref{sec:AnisotropicInterpolation}} contains an anisotropic real interpolation result, necessary to complete the analysis performed in \textbf{Section~\ref{sec:FSISolve}}. For the reader's convenience, \textbf{Appendix~\ref{sec:RobinHalfSpace}} gathers some regularity results for the Robin Laplacian in the half-space.
\end{itemize}

\section{Functional Setting}

\subsection{Notations}\label{sec:Notations}

For $n\in\NN^\ast$, $\B_r(x)\subset\RR^n$ stands for the ball of radius $r>0$, centered in $x\in\RR^n$. 
\medbreak

For $\X$ be a Banach space, $\Omega\subset\RR^n$ an open set, $\Ccinfty(\Omega;\X)$ is the space of smooth  $\X$-valued functions compactly supported in $\Omega$. The space $\mathcal{D}'(\Omega;\X):=\mathcal{L}(\Ccinfty(\Omega);\X)$ stands for the space of $\X$-valued distributions on $\Omega$, with natural duality bracket $\langle\cdot,\cdot\rangle_{\Omega}$. We can introduce similarly $\mathcal{S}(\RR^n;\X)$ and $\mathcal{S}'(\RR^n;\X)$, the class of Schwartz functions and tempered distributions. For any $p\in[1,\infty]$, $k\in\NN$, $\W^{k,p}(\RR^n;\X)$ stands for the Bochner-Sobolev space with norm $\lVert u\rVert_{\W^{k,p}(\RR^{n};\X)} := \sum_{m=0}^k \lVert \nabla^m u\rVert_{\L^p(\RR^n;\X)}.$ For all $s\in\RR$, we set the Sobolev-Bessel potential space over $\L^p$ to be  $\H^{s,p}(\RR^n;\X):=(\I-\Delta)^{-s/2}\L^p(\RR^{n};\X)$, with the Bessel potential  $(\I-\Delta)^\frac{s}{2}:=\mathcal{F}^{-1}(1+|\xi|^2)^\frac{s}{2}\mathcal{F}$ and $\mathcal{F}$ is the Fourier transform. By definition, one has  $\L^p(\RR^n;\X) = \W^{0,p}(\RR^n;\X) = \H^{0,p}(\RR^n;\X)$, with equalities of norms.

Considering $\varphi\in\Ccinfty(\B_{4/3}(0),\RR)$, such that $\varphi_{|_{\B_{3/4}}(0)}=1$, for $j\in\ZZ$,  we set $\phi_{j}=\varphi(2^{-(j+1)}\cdot)$, $\psi_{j}:=\phi_{j} - \phi_{j-1}$ and $\dot{\Delta}_{k}:=\mathcal{F}^{-1}\psi_k\mathcal{F}$, for $k\in\ZZ$, $\Delta_\ell=\dot{\Delta}_\ell$, $\ell\geqslant 0$, and $\dot{S}_{j}=\mathcal{F}^{-1}\phi_{j-1}\mathcal{F}$, with $\dot{S}_{0}=:\Delta_{-1}$,  so that $\I = \sum_{j\geqslant -1} \Delta_j$ on $\mathcal{S}'(\RR^n;\X)$. For $s\in\RR$, $1\leqslant p,q\leqslant\infty$, we define the $\X$-valued Besov space $\B^{s}_{p,q}(\RR^n;\X)$ as the vector space made of elements $u\in\mathcal{S}'(\RR^n;\X)$ such that
\begin{align*}
    \lVert u\rVert_{\B^{s}_{p,q}(\RR^{n};\X)}:= \big(\sum_{j\geqslant-1} \lVert 2^{js}\Delta_j u\rVert_{\L^p(\RR^n;\X)}^q\big)^{1/q}<\infty
\end{align*}
with the standard change when $q=\infty$. One also sets:
\begin{align*}
    \boldsymbol{B}^{s}_{p,\infty}(\RR^n;\X) := \overline{\B^{s}_{p,\infty}\cap\C^\infty_{ub}(\RR^n;\X)}^{\lVert\cdot\rVert_{\B^{s}_{p,\infty}(\RR^{n};\X)}}.
\end{align*}
For all $s_0<s_1$, writing $s_0=k_0$, $s_1=k_1$ if $s_0,s_1\in\NN$, for all $p,q,q_0,q_1\in[1,\infty]$, all $\theta\in(0,1)$, it holds
\begin{align}
    \big(\W^{k_0,p}(\RR^{n};\X),\W^{k_1,p}(\RR^{n};\X)\big)_{\theta,q} = &\big(\H^{s_0,p}(\RR^{n};\X),\H^{s_1,p}(\RR^{n};\X)\big)_{\theta,q}\nonumber \\
    =&\big(\B^{s_0}_{p,q_0}(\RR^{n};\X),\B^{s_1}_{p,q_1}(\RR^{n};\X)\big)_{\theta,q}=\B^{(1-\theta)s_0+\theta s_1}_{p,q}(\RR^{n};\X)\label{eq:RealInterpbesovbasicIntro}
\end{align}
with equivalence of norms, where $(\cdot,\cdot)_{\theta,q}$ is the real interpolation method. A similar result holds for the spaces $\boldsymbol{B}^{\bullet}_{p,\infty}$. If $\Omega\subset\RR^n$ is a Lipschitz domain, $\R_\Omega$ is the restriction operator from $\mathcal{D}'(\RR^n;\X)$ to  $\mathcal{D}'(\Omega;\X)$, in which case we define
\begin{align*}
    \W^{k,p}(\Omega;\X):= \R_{\Omega}&[\W^{k,p}(\RR^{n};\X)],\quad\B^{s}_{p,q}(\Omega;\X):= \R_{\Omega}[\B^{s}_{p,q}(\RR^{n};\X)],\\ &\,\text{ and }\,\H^{s,p}(\Omega;\X):= \R_{\Omega}[\H^{s,p}(\RR^{n};\X)],
\end{align*}
with their respective induced norms, as well as
\begin{align*}
    \W^{k,p}_0(\Omega;\X):=\{u\in \W^{k,p}(\RR^{n};\X)\,|\,\supp u \subset\overline{\Omega}\}
\end{align*}
and similarly with $\B^{s}_{p,q,0}(\Omega;\X)$ and $\H^{s,p}_0(\Omega;\X)$, and $\Ccinfty(\Omega,\X)$ is, for each of them, strongly dense for all $s\in\RR$ as soon as  $1\leqslant p,q<\infty$, $p=1$ being excluded for Bessel potential spaces. Since one has an appropriate extension operator, thanks to the Lipschitz boundary of the domain, the real interpolation result \eqref{eq:RealInterpbesovbasicIntro} remains valid these variations of function spaces in domains.

\medbreak

When $\X$ is finite dimensional, we just write without any distinction the norms as $\lVert \cdot\rVert_{\W^{k,p}(\Omega)}$,  $\lVert \cdot\rVert_{\H^{s,p}(\Omega)}$ and $\lVert \cdot\rVert_{\B^{s}_{p,q}(\Omega)}$, and the omission means that the considered space $\X$ is \emph{necessarily} finite dimensional-valued. When the function space is directly concerned, not just its norm notation, we mean $\W^{k,p}(\Omega,\CC)=:\W^{k,p}(\Omega)$ and similarly for other function spaces. Here, $(\Y)'$ denotes the (anti-)dual of the Banach space $\Y$. For all $1<p<\infty$, $k\in\NN$, one has $\H^{k,p}(\Omega)=\W^{k,p}(\Omega)$ with equivalence of norms. For all $s\in\RR$,  $p,q\in(1,\infty]$, $p<\infty$, one has $\B^{s}_{p,q}(\Omega) = (\B^{-s}_{p',q',0}(\Omega))'$, $\B^{s}_{p,q,0}(\Omega) = (\B^{-s}_{p',q'}(\Omega))'$, $\B^{s}_{p,1}(\Omega) =( \boldsymbol{B}^{-s}_{p',\infty,0}(\Omega))'$, $\B^{s}_{p,1,0}(\Omega) =( \boldsymbol{B}^{-s}_{p',\infty}(\Omega))'$, $\H^{s,p}(\Omega)= (\H^{-s,p'}_0(\Omega))'$,  and $\H^{s,p}_0(\Omega)=(\H^{-s,p'}(\Omega))'$.  When $-1+1/p<s<1/p$, one has the canonical identifications $\H^{s,p}(\Omega)= \H^{s,p}_0(\Omega)$ and $\B^{s}_{p,q}(\Omega)=\B^{s}_{p,q,0}(\Omega)$, obtained through the canonical extension by $0$. When $1/p<s<1+1/p$, one has the bounded trace operator $\H^{s,p}(\Omega)\longrightarrow\B^{s-1/p}_{p,p}(\partial\Omega)$ and $\B^{s}_{p,q}(\Omega)\longrightarrow\B^{s-1/p}_{p,q}(\partial\Omega)$, with the corresponding null-spaces respectively  identified as $\H^{s,p}_0(\Omega)$ and $\B^{s}_{p,q,0}(\Omega)$ through the extension to whole space by $0$. Additionally, for all $1<p_0,p_1<\infty$, $s_0,s_1\in\RR$, $0<\theta<1$, for $s_\theta := (1-\theta)s_0+\theta s_1$, $1/p_\theta:=(1-\theta)/p_0+\theta/p_1$, one has the following:
\begin{align*}
    [\H^{s_0,p_0}_0(\Omega),\H^{s_1,p_1}_0(\Omega)]_{\theta} = \H^{s_\theta,p_\theta}_0(\Omega),\,\text{ and }\,[\H^{s_0,p_0}(\Omega),\H^{s_1,p_1}(\Omega)]_{\theta} = \H^{s_\theta,p_\theta}(\Omega),
\end{align*}
where  $[\cdot,\cdot]_\theta$ is the complex interpolation method.

When  $\Omega\subset\RR^n$ is a bounded connected Lipschitz domain, the characteristic function of $\Omega$ satisfies $\mathds{1}_{\Omega}\in\H^{s,p}_0(\Omega),\B^{s}_{p,q,0}(\Omega)$, for all $s<1/p$. Therefore, for all $u\in \H^{s,p}(\Omega),\in\B^{s}_{p,q}(\Omega)$, $s>-1+1/p$, one can make sense  of $\int_{\Omega} u := \langle u,\,\mathds{1}_{\Omega} \rangle_{\Omega}$. In this case, we define the (orthogonal) projection onto mean-free distributions as $\P_\circ:=\I-|\Omega|^{-1}  \langle \cdot ,\,\mathds{1}_{\Omega} \rangle_{\Omega}\mathbf{1}$, and the mean-free function spaces be $\H^{s,p}_\circ(\Omega) := \P_\circ\H^{s,p}(\Omega)$ and $\B^{s}_{p,q,\circ}(\Omega):=\P_\circ \B^{s}_{p,q}(\Omega)$, $s>-1+1/p$. When $s< 1/p$, one has  $\mathbf{1}\in\H^{-s,p'}(\Omega),\,\B^{-s}_{p',q'}(\Omega)$, identified with $\mathds{1}_\Omega$, so that one can extend the scale of mean-free function spaces to arbitrary negative regularity by setting  $\H^{s,p}_\circ(\Omega) := \P_\circ\H^{s,p}_0(\Omega)$ and $\B^{s}_{p,q,\circ}(\Omega):=\P_\circ \B^{s}_{p,q,0}(\Omega)$. The definitions are consistent on the overlap $-1+1/p<s<1/p$. Both families are again interpolation scales.

A similar treatment allows to define the corresponding mean-free versions on the connected compact boundary of a domain with $\H^{s,p}_\circ(\partial\Omega)$ and $\B^{s}_{p,q,\circ}(\partial\Omega)$ with projection $\P_\circ:=\I-|\partial\Omega|^{-1}\allowbreak   \langle \cdot ,\,\mathds{1} \rangle_{{\partial\Omega}}\mathbf{1}$. For more details about function spaces on hypersurfaces, see Section~\ref{sec:LapSpaceshypersurfaces} below.

Getting back to the case where $\Omega\subset\RR^n$ is a bounded  Lipschitz domain or the half space, one can define, for $s\in\RR$ and $p,q\in[1,\infty]$, the solenoidal function spaces as
\begin{align*}
    \mathcal{D}'_{\sigma}(\Omega):=\{\vv\in\mathcal{D}'(\Omega;\CC^n):\div \vv=0\},\\
    \Ccinftydiv(\bar{\Omega}):= \Ccinfty(\bar{\Omega};\CC^n)\cap\mathcal{D}'_{\sigma}(\Omega)\qquad&\text{ and }\qquad\Ccinftydiv({\Omega}):= \Ccinfty({\Omega};\CC^n)\cap\mathcal{D}'_{\sigma}(\Omega),\\
    \H^{s,p}_\sigma(\Omega) := \H^{s,p}(\Omega;\CC^n)\cap\mathcal{D}'_{\sigma}(\Omega)\qquad &\text{ and }\qquad \H^{s,p}_{0,\sigma}(\Omega) := \H^{s,p}_0(\Omega;\CC^n)\cap\mathcal{D}'_{\sigma}(\RR^n),
\end{align*}
and similarly for $\B^{s,\sigma}_{p,q}(\Omega)$ (resp. $\B^{s,\sigma}_{p,q,0}(\Omega)$). For both, when $1<p<\infty$, it is known to hold
\begin{align*}
     \H^{s,p}_\sigma(\Omega)=\overline{\C^\infty_{c,\sigma}(\bar{\Omega})}^{\lVert\cdot\rVert_{\H^{s,p}(\Omega)}}\qquad\text{ and }\qquad\H^{s,p}_{0,\sigma}(\Omega)=\overline{\C^\infty_{c,\sigma}({\Omega})}^{\lVert\cdot\rVert_{\H^{s,p}(\RR^n)}}
\end{align*}
with the following canonical identifications
\begin{align*}
   {\H}^{s,p}_{0,\sigma}(\Omega)\simeq \begin{cases}\left\{ \,\uu\in{\H}^{s,p}_\sigma(\Omega)\, \,:\,\, \uu\cdot\nn_{|_{\partial\Omega}}=0 \,\right\}  &\text{, if } -1+{\sfrac{1}{p}}<s < {\sfrac{1}{p}}\text{,}\\
    \left\{ \,\uu\in{\H}^{s,p}_\sigma(\Omega)\, \,:\,\, \uu_{|_{\partial\Omega}}=0 \,\right\} &\text{, if }{\sfrac{1}{p}}<s <1+{\sfrac{1}{p}}\text{,}
    \end{cases}
\end{align*}
and similarly for $\B^{s,\sigma}_{p,q}(\Omega)$ and $\B^{s,\sigma}_{p,q,0}(\Omega)$, provided $1\leqslant q<\infty$. 

Finally, for an unbounded linear operator $A$ that can be realized simultaneously on different function spaces, we write $\D_p(A)=\D_p^0(A)$ its domain on a space seemingly like $\L^p$, $\D_{p}^{s}(A)$ its domain on a space seemingly like $\H^{s,p}$ and $\D^{s}_{p,q}(A)$ its domain on a space seemingly like $\B^{s}_{p,q}$. We allow a slight abuse of notations extending this notation to different but similar scales of direct products of function spaces.

When $(\D(A),A)$ is an invertible sectorial operator on Banach space $\X$, following \cite[Chap.~6,~Sec~6.3]{bookHaase2006}, one can define the \emph{universal vector space adapted to A}
\begin{align*}
    \mathcal{U}_{A}:=\bigcup_{n\in\NN} (\I+A)^{2n}A^{-n}\X
\end{align*}
on which $A$ extends naturally and consistently. For $\alpha\in\RR$, this allows to define the abstract Banach spaces
\begin{align*}
    \{\, x\in\mathcal{U}_A\,|\, A^{\alpha} x \in\X\,\},\quad 
    \text{ with norm }\quad x\longmapsto\lVert A^{\alpha} x\rVert_{\X}.
\end{align*}
The latter can be canonically identified as $\D(A^\alpha)$ when $\alpha \geqslant0$, due to invertibility of $A$. When $\alpha<0$, we denote the corresponding space by  $A^{-\alpha}\X$. In particular, for all $0\leqslant \alpha \leqslant 1$, $A$ acts as an isomorphism from $\D(A^{1-\alpha})$ to $A^{\alpha}\X$. If additionally $\X=\H$ is a Hilbert space, then the norms of $A^{\alpha}\H$, $\alpha\in\mathbb{R}$, can be chosen so that the latter is still a Hilbert space and $A^{\alpha}\,:\,\H\longrightarrow A^{\alpha}\H$ to be a bijective isometry.

\subsection{The Sobolev and Besov multipliers}

For $s\in\RR$, $1\leqslant p,q\leqslant \infty$, the space of Sobolev-Besov multiplier norm on $$\X^{s,p}\in\{\W^{s,p},\B^{s}_{p,q},\H^{s,p}\},$$ is defined for $\varphi\in\L^1_{\text{loc}}(\Omega)$ by finiteness of the norm
\begin{align}\label{eq:SoMo'}
\|\varphi\|_{\mathcal{M}^{s,p}_{\X, \tt{or}}(\Omega)}:=\sup_{\substack{w\in\X^{s,p}(\Omega)\\\|{w}\|_{\X^{s,p}(\Omega)}=1}}\|\varphi \,w\|_{\X^{s,p}(\Omega)} <\infty,
\end{align}
up to appropriate modification in the case of non-diagonal Besov spaces, writing $\mathcal{M}^{s,p,q}_{\B, \tt or}(\Omega)$ instead. These induce suitable Banach spaces, which have been well studied for several decades, see for instance \cite{Strichartz1967,Shaposhnikova1989,MazyaShaposhnikova2009,RunstSickel96,Sickel1999,NguyenSickel2018,LiSickelYangYuan2024} and the references therein.

Note that for all $s\in\RR$, all $p,q\in[1,\infty]$, one always has
\begin{align*}
    \mathcal{M}^{s,p}_{\X, \tt{or}}(\RR^n)\hookrightarrow\L^\infty(\RR^n).
\end{align*}
 
In accordance with \cite[Chap.~14]{MazyaShaposhnikova2009}, motivated the case of study of boundary value problems in rough domains, it is suitable to introduce the following multiplier (semi-)norms for Sobolev (or Besov) spaces given for $\varphi\in\W^{1,1}_{\text{loc}}(\Omega)$ by
\begin{align}\label{eq:SoMo}
\|\varphi\|_{\mathcal{M}^{s,p}_{\X}(\Omega)}:=\sup_{\substack{\vv\in\X^{s-1,p}({\Omega},\CC^n)\\\|\vv\|_{\X^{s-1,p}(\Omega)}=1}}\|\nabla\varphi\cdot\mathbf{v}\|_{\X^{s-1,p}(\Omega)},
\end{align}
where $p\in[1,\infty]$ and $s\geqslant 1$ (we assume $1<p<\infty$ if $\X=\H$).
The space $\mathcal{M}^{s,p}_{\X}(\Omega)$ of Sobolev-Besov multipliers is defined as those objects for which the $\mathcal{M}^{s,p}_{\X}(\Omega)$-norm is finite.

In the case of (non-diagonal) Besov spaces, we write $\mathcal{M}^{s,p,q}_{\B}(\Omega)$, for $\X^{s-1,p}= \B^{s-1}_{p,q}$, provided $p,q\in[1,\infty]$.
The quantity \eqref{eq:SoMo'} also serves as a customary definition of the Sobolev-Besov multiplier norm in the literature, but \eqref{eq:SoMo} is more suitable for our purposes, noting that
\begin{align*}
    \|\varphi\|_{\mathcal{M}^{s,p}_{\X}(\Omega)}=\| \nabla \varphi\|_{\mathcal{M}^{s-1,p}_{\X, \tt{or}}(\Omega)}.
\end{align*}
We also define the following alternative, provided $s\geqslant 2$,
\begin{align*}
    \widetilde{\mathcal{M}}^{s,p}_{\X}(\Omega):=\{\varphi\in\W^{1,\infty}\cap{\mathcal{M}}^{s-1,p}_{\X}(\Omega): \nabla\varphi \in {\mathcal{M}}^{s-1,p}_{\X}(\Omega)^{n}\}.
\end{align*}

For $\varepsilon>0$, we denote by $\mathcal{M}^{s,p}_{\X}(\Omega,\varepsilon)$ the ball of radius $\varepsilon$ with respect to the $\mathcal{M}^{s,p}_{\X}(\Omega)$-(semi-)norm, given by the following description
\begin{align*}
    \varphi\in\mathcal{M}^{s,p}_{\X}(\Omega,\varepsilon) \Longleftrightarrow \max(\lVert\nabla \varphi\rVert_{\L^\infty(\Omega)},\lVert\nabla \varphi\rVert_{\mathcal{M}^{s-1,p}_{\X,\tt or}(\Omega)})<\varepsilon,
\end{align*}
and similarly we define the condition, when $s\geqslant 2$
\begin{align*}
    \varphi\in\widetilde{\mathcal{M}}^{s,p}_{\X}(\Omega,\varepsilon) \Longleftrightarrow \max(\lVert\nabla \varphi\rVert_{\L^\infty(\Omega)},\lVert\nabla^2 \varphi\rVert_{\L^\infty(\Omega)},\lVert\nabla \varphi\rVert_{\mathcal{M}^{s-2,p}_{\X,\tt or}(\Omega)},\lVert\nabla^2 \varphi\rVert_{\mathcal{M}^{s-2,p}_{\X,\tt or}(\Omega)})<\varepsilon.
\end{align*}

We also have the following natural continuous inclusions of Sobolev multipliers, this following proposition is a synthesis of results one can find in \cite[Chap.~2~\&~3]{MazyaShaposhnikova2009} and some are also summarized in  \cite[Sec.~2.5.1~\&~2.5.2]{BreitGaudin2025}:
\begin{proposition}\label{prop:embeddingmultipliers}Let $q\in[1,\infty]$, $1<p<\infty$, $0\leqslant s_0\leqslant s\leqslant s_1$. Then 
\begin{enumerate}
    \item If $s_0< s< s_1$, for any combination $\X,\Y,\Z\in\{\H,\B_{\cdot,q},\W\}$, it holds  that
\begin{align*}
    \mathcal{M}_{\X,\tt{or}}^{s_1,p}(\RR^n)\hookrightarrow\mathcal{M}_{\Y,\tt{or}}^{s,p}(\RR^n)\hookrightarrow\mathcal{M}_{\Z,\tt{or}}^{s_0,p}(\RR^n);
\end{align*}
    \item Provided $1<q<\infty$, if either 
    \begin{itemize}
        \item $s_1>n/p$ and $0 \leqslant s\leqslant s_1+\min(0,n(\frac{1}{q}-\frac{1}{p}))$; or
        \item $s_1\leqslant \frac{n}{p}$ and $s<s_1\frac{p}{q}$;
    \end{itemize}
    then it holds $\mathcal{M}_{\H,\tt or}^{s_1,p}(\RR^n)\hookrightarrow\mathcal{M}_{\H,\tt or}^{s,q}(\RR^n)$.
    \item We have the duality relations,
    \begin{align*}
         \mathcal{M}_{\H,\tt{or}}^{s,p}(\RR^n) = \mathcal{M}_{\H,\tt{or}}^{-s,p'}(\RR^n),\quad\text{ and }\quad \mathcal{M}_{\B,\tt{or}}^{s,p,q}(\RR^n) = \mathcal{M}_{\B,\tt{or}}^{-s,p',q'}(\RR^n),
    \end{align*}
    as sets and with equivalence of norms.
\end{enumerate}
\end{proposition}

Furthermore, when $s>m/p$, $1\leqslant q\leqslant p<\infty$, or $q=1$ and $s=m/p$, so when the function spaces are algebras, one has
\begin{align}\label{eq:MultiplierAlgebraUnif}
    \mathcal{M}^{s,p,q}_{\B,\tt{or}}(\RR^m)=\B_{p,q,\textrm{unif}}^{s}(\RR^m),
\end{align}
where $\X_{\textrm{unif}}$ is defined with the localised uniform norm
\begin{align}\label{eq:MultiplierAlgebraUnifNorm}
    \lVert u\rVert_{\B_{p,q,\textrm{unif}}^{s}(\RR^m)} := \sup_{x_0\in\RR^m}\lVert \varphi_{x_0}u\rVert_{\B_{p,q}^{s}(\RR^m)},
\end{align}
where $\varphi_{x_0}:=\varphi(\cdot-x_0)$,  $\varphi\in\Ccinfty(\B_2(0))$, and $\varphi|_{\B_1(0)}=1$.  For more details, we refer to \cite[Thm.~2.5]{Sickel1999} and \cite[Thm.~1.2]{NguyenSickel2018}.

 In particular the following product rules are well-known, $\mathcal{U}$ is a Lipschitz domain $\Omega$ of $\RR^n$ or a compact $n$-dimensional (sub-)manifold,
 \begin{enumerate}
     \item [a)] Provided $p\in[1,\infty)$, for $u,v\in\B^{n/p}_{p,1}(\mathcal{U})$,
     \begin{align}
         \lVert uv\rVert_{\B^{n/p}_{p,1}(\mathcal{U})} \lesssim_{p,n,\mathcal{U}}\lVert u\rVert_{\B^{n/p}_{p,1}(\mathcal{U})} \lVert v\rVert_{\B^{n/p}_{p,1}(\mathcal{U})}. \label{eq:besovmult1}
     \end{align}
     \item [b)] Provided $1\leqslant p< 2n$, for $u\in\B^{n/p}_{p,1}(\mathcal{U})$, $v\in\B^{n/p-1}_{p,1}(\mathcal{U})$,
     \begin{align}
         \lVert uv\rVert_{\B^{n/p-1}_{p,1}(\mathcal{U})} \lesssim_{p,n,\mathcal{U}}\lVert u\rVert_{\B^{n/p}_{p,1}(\mathcal{U})} \lVert v\rVert_{\B^{n/p-1}_{p,1}(\mathcal{U})}.\label{eq:besovmult2} 
     \end{align}
 \end{enumerate}

\subsection{Rough domains with boundary in multiplier spaces}\label{sec:para}
We follow the presentation from \cite[Sec.~3]{Breit2024FSI2D}, see also \cite{BreitGaudin2025}.
 Let $\Omega\subset\RR^n$ be a bounded open set with connected boundary. We say that $\Omega$ has continuous boundary, if there exist $N \in \mathbb{N}$ and a finite family $(\mathcal{U}_j)_{j\in\llb 0,N\rrb}$ of open subsets of $\RR^n$ such that
\begin{align*}\tag{$\mathbf{A1}$}\label{A1}
    \overline{\Omega} \subset \bigcup_{j=0}^{N}\mathcal{U}_j,\quad\text{with }\quad \mathcal{U}_0\Subset\Omega\quad\text{ and } \quad \partial\Omega \subset \bigcup_{j=1}^{N}\mathcal{U}_j.
\end{align*}
For each $j\in\llb 1,N\rrb$, there exist an orthogonal matrix $\mathrm{Q}_j$, an open set $\mathcal{V}_j\subset\RR^{n-1}$, a continuous function $\varphi_j:\mathcal{V}_j\to\RR$ and some $x_j\in\partial\Omega\cap\mathcal{U}_j$ such that, setting $\R_j(x):=\mathrm{Q}_j(x-x_j)$, there exist suitable $r_j>0$ and $h_j>0$, so that
\begin{align*}
    \R_j(\Omega\cap\mathcal{U}_j) &= \left\{(x',x_n)\in\mathcal{V}_j\times\RR:x_n>\varphi_j(x')\right\}\cap \R_j(\mathcal{U}_j)\subset \{(x',x_n)\in\RR^n; |x'|<r_j,\,x_n<h_j\},\nonumber\\
    \R_j(\partial\Omega\cap\mathcal{U}_j) &= \left\{(x',\varphi_j(x')):x'\in\mathcal{V}_j\right\}\cap \R_j(\mathcal{U}_j). \tag{$\mathbf{A2}$}\label{A2}
\end{align*}
Since $\R_j(x_j)=0$, one has $\varphi_j(0)=0$. In the case of a $\C^1$-boundary, up to a rotation and restricting the neighbourhood of $x_j$, we may assume that $\nabla'\varphi_j(0)=0$.

\noindent The regularity of $\partial{\Omega}$ will be described by means of local coordinates as just described. In what follows, the multiplier norms of the local graph functions are understood up to an isotropic rescaling of the local coordinates.
 \begin{definition}\label{def:besovboundary}
 Let ${\Omega}\subset\RR^n$ be a bounded domain, $\alpha\geqslant 1 $, $1\leqslant \rho,r\leqslant\infty$, and $\varepsilon>0$. If there exists $N\in\mathbb N$ and functions $\varphi_1,\dots,\varphi_N\in\C^{0}(\RR^{n-1})$   satisfying \eqref{A1}--\eqref{A2}, we say that $\partial{\Omega}$ belongs, either, to the class 
 \begin{enumerate}
     \item $\mathbf{B}^\alpha_{\rho,r}$ if for all $1\leqslant j\leqslant N $, $\varphi_j\in\B^\alpha_{\rho,r}(\RR^{n-1})$;
     \item $\mathcal{M}^{\alpha,\rho}_{\X}$ if for all $1\leqslant j\leqslant N $, $\varphi_j\in\mathcal{M}^{\alpha,\rho}_{\X}(\RR^{n-1})$;
     \item $[$ If $\alpha\geqslant 2$ $]$ $\widetilde{\mathcal{M}}^{\alpha,\rho}_{\X}$ if for all $1\leqslant j\leqslant N $, $\varphi_j\in\widetilde{\mathcal{M}}^{\alpha,\rho}_{\X}(\RR^{n-1})$;
     \item $\mathcal{M}^{\alpha,\rho}_{\X}(\varepsilon)$ if for all $1\leqslant j\leqslant N $, $\varphi_j\in\mathcal{M}^{\alpha,\rho}_{\X}(\RR^{n-1},\varepsilon)$;
     \item  $[$ If $\alpha\geqslant 2$ $]$ $\widetilde{\mathcal{M}}^{\alpha,\rho}_{\X}(\varepsilon)$ if for all $1\leqslant j\leqslant N $, $\varphi_j\in\widetilde{\mathcal{M}}^{\alpha,\rho}_{\X}(\RR^{n-1},\varepsilon)$.
 \end{enumerate}
 \end{definition}
Clearly, a similar definition applies for a Lipschitz boundary (or even a $\C^1$ or a $\C^{1,\alpha}$-boundary with $\alpha\in(0,1]$) by requiring that $\varphi_1,\dots,\varphi_N\in \C^{0,1}_{b}(\RR^{n-1})$ (or $\varphi_1,\dots,\varphi_N\in \C^{1,\alpha}(\RR^{n-1})$). We say that the local Lipschitz constant of $\partial{\Omega}$, denoted by $L_{\Omega}$, is (smaller or) equal to some number $L>0$ provided the Lipschitz constants of $\varphi_1,\dots,\varphi_N$ are not exceeding $L$. Many of our auxiliary results depend on the assumption of a not too large (or even sufficiently small) local Lipschitz constant.



In order to describe precisely the behaviour of functions defined in ${\Omega}$ close to the boundary, we need to extend the functions $\varphi_1,\dots,\varphi_\ell$  from \eqref{A1}--\eqref{A2} to the half space
$\RR^n_+ := \{z = (z',z_n)\,:\, z_n > 0\}$. Hence, we are confronted with the task of extending a function~$\phi\,:\, \RR^{n-1}\to \RR$ to a mapping $\Phi\,:\, \RR^n_+ \to \RR^n$ that maps the 0-neighborhood in~$\RR^n_+$ to the $x_0$-neighborhood in~${\Omega}$. The mapping $(z',0) \mapsto (z',\phi(z'))$ locally maps the boundary of~$\RR^n_+$ to the one of~$\partial {\Omega}$. We extend this mapping using the extension operator of Maz'ya and Shaposhnikova~\cite[Sec.~9.4.3]{MazyaShaposhnikova2009}. Let $\zeta \in \Ccinfty(\B_1(0'))$ with $\zeta \geqslant 0$ and $\int_{\RR^{n-1}} \zeta(x')\,\d x'=1$ and $\zeta$ to be radial\footnote{We also mention here that in \cite{MazyaShaposhnikova2009}, $\zeta$ also has some additional conditions on its moments.}. Let $\zeta_t(x') := t^{-(n-1)} \zeta(x'/t)$ denote the induced family of mollifiers. We define the extension operator 
\begin{equation}\label{eq:ExtOpMazya}
    (\mathcal{T}\phi)(z',z_n)=\int_{\RR^{n-1}} \zeta_{z_n}(z'-y')\phi(y')\,\d y',\quad (z',z_n) \in \RR^n_+,
\end{equation}
where~$\phi:\RR^{n-1}\to \RR$ is a Lipschitz function with Lipschitz constant~$K$. Up to replace $z_n$ by $|z_n|$, this provides an extension over the whole space $\RR^n$ instead of $\RR^n_+$.

\textbf{A major feature of the Sobolev-Besov multiplier theory} developed by Maz'ya and Shaposhnikova is that multipliers are stable under taking traces. That is, if one has a sufficient amount of regularity to define the trace, say  on $\W^{s,p}(\RR^n_+)$, $s>\frac{1}{p}$, then it holds that one can define naturally $\varphi_{|_{\partial\RR^n_+}} \in \mathcal{M}^{s-{\sfrac{1}{p}},p}_{\W,\tt{or}}(\RR^{n-1})$, provided $\varphi \in \mathcal{M}^{s,p}_{\W,\tt{or}}(\RR^{n}_+)$, thanks to the ontoness of the trace operator from $\W^{s,p}(\RR^n_+)$ to $\W^{s-\sfrac{1}{p},p}(\partial\RR^n_+)$, $s\notin \NN + \sfrac{1}{p}$.

This is even better. More precisely, \cite[Thms.~8.7.1,~8.7.2~\&~8.8.1]{MazyaShaposhnikova2009} and \cite[Thm.~1]{Shaposhnikova1989} can be summarized has follows:
\begin{theorem}[ \textbf{Maz'ya \& Shaposhnikova} ]\label{thm:LiftTraceMultiplier}Let $p\in[1,\infty)$, $s > {\sfrac{1}{p}}$ \newline
and $\X^{s,p}\in\{\H^{s,p},\W^{s,p}\}$, assuming
\begin{enumerate}
    \item $p>1$ when $\X=\H$; or
    \item $s\notin\NN$ if $p=1$.
\end{enumerate}

Then the trace operator $[\cdot]_{|_{\partial\RR^n_+}}\,:\,\mathcal{M}^{s,p}_{\X,\tt{or}}(\RR^{n}_+)\longrightarrow\mathcal{M}^{s-\sfrac{1}{p},p,p}_{\B,\tt{or}}(\RR^{n-1})$ is well-defined, bounded and onto with right bounded inverse $\mathcal{T}$ given by \eqref{eq:ExtOpMazya}, \textit{i.e.}, for all $\varphi\in\mathcal{M}^{s-\sfrac{1}{p},p,p}_{\B,\tt{or}}(\RR^{n-1})$,
\begin{align*}
    \lVert \mathcal{T}\varphi\rVert_{\mathcal{M}^{s,p}_{\X,\tt{or}}(\RR^{n}_+)}\lesssim_{p,s,n}\lVert \varphi\rVert_{\mathcal{M}^{s-{\sfrac{1}{p}},p,p}_{\B,\tt{or}}(\RR^{n-1})}.
\end{align*}
Furthermore, if $\varphi\,:\,\RR^{n-1}\longrightarrow\CC$ is such that $\nabla'\varphi\in \mathcal{M}^{s-{\sfrac{1}{p}},p,p}_{\B,\tt{or}}(\RR^{n-1})$, one also has $\nabla\mathcal{T}\varphi\in\mathcal{M}^{s,p}_{\X,\tt{or}}(\RR^{n}_+)$ with an estimate
\begin{align*}
    \lVert \nabla \mathcal{T}\varphi\rVert_{\mathcal{M}^{s,p}_{\X,\tt{or}}(\RR^{n}_+)}\lesssim_{p,s,n}\lVert \nabla'\varphi\rVert_{\mathcal{M}^{s-{\sfrac{1}{p}},p,p}_{\B,\tt{or}}(\RR^{n-1})}.
\end{align*}
\end{theorem}

\begin{remark}The case $p=\infty$ is not treated, notice point \textit{(v)} of Lemma~\ref{lem:SmoothinOPMaSh} below is an appropriate surrogate, since in this case those function spaces are algebras (with substitute $s>0$ to the condition $s>\frac{1}{p}$), in particular when used in combination with Proposition~\ref{prop:SmallMultiplierdomainAlgebras}.
\end{remark}

The following result was proved in  \cite[Lem.~2.36]{BreitGaudin2025} and its proof adapts \textit{verbatim} to the vector-valued case, except for Bessel potential spaces.

\begin{lemma}[ {\cite[Lem.~2.36]{BreitGaudin2025}} ]\label{lem:SmoothinOPMaSh}Let $s \in\RR$, $p,q\in[1,\infty]$. Let $\X$ be a Banach space. Then it holds that $\mathcal{T}$ maps continuously
\begin{enumerate}
    \item $\dot{\B}^{s-{\sfrac{1}{p}}}_{p,p}(\RR^{n-1};\CC)$ to $\dot{\H}^{s,p}(\RR^{n}_+;\CC)$, provided $1<p<\infty$;
    \item $\dot{\B}^{k-{\sfrac{1}{p}}}_{p,p}(\RR^{n-1};\X)$ to $\dot{\W}^{k,p}(\RR^{n}_+;\X)$, provided $k\in\NN$, $p<\infty$;
    \item $\W^{k,\infty}(\RR^{n-1};\X)$ to ${\W}^{k,\infty}(\RR^{n}_+;\X)$, provided $k\in\NN$, with homogeneous estimates;
    \item $\dot{\B}^{s-{\sfrac{1}{p}}}_{p,q}(\RR^{n-1};\X)$ to $\dot{\B}^{s}_{p,q}(\RR^{n}_+;\X)$;
    \item $\B^{s}_{\infty,q}(\RR^{n-1};\X)$ to $\B^{s}_{\infty,q}(\RR^{n}_+;\X)$.
\end{enumerate}
A similar result holds on $\RR^n$ instead of $\RR^n_+$ considering the bilateral extension $\mathcal{T}=\zeta_{|\cdot|}\ast$.
\end{lemma}

For our purpose, we  provide a counterpart of the result Theorem~\ref{thm:LiftTraceMultiplier} for non-diagonal Besov spaces, when they provide an algebra, which precisely means when $\B^{s}_{p,q}(\RR^n)\hookrightarrow\L^\infty(\RR^n)$.

\begin{theorem}\label{thm:LiftTraceMultiplierNonDiagBesov}Let $p,q\in[1,\infty]$ and $s>0$ such that either
\begin{align*}
     \left[ s\geqslant\frac{n}{p} \text{ and }q=1\right]\text{ or }\left[ s>\frac{n}{p} \text{ and }1\leqslant q \leqslant\infty\right].
\end{align*}
Then the trace operator $[\cdot]_{|_{\partial\RR^n_+}}\,:\,\mathcal{M}^{s,p,q}_{\B,\tt{or}}(\RR^{n}_+)\longrightarrow\mathcal{M}^{s-\sfrac{1}{p},p,q}_{\B,\tt{or}}(\RR^{n-1})$ is well-defined, bounded and onto with right bounded inverse $\mathcal{T}$ given by \eqref{eq:ExtOpMazya}, \textit{i.e.}, for all $\varphi\in\mathcal{M}^{s-\sfrac{1}{p},p,q}_{\B,\tt{or}}(\RR^{n-1})$,
\begin{align*}
    \lVert \mathcal{T}\varphi\rVert_{\mathcal{M}^{s,p,q}_{\B,\tt{or}}(\RR^{n}_+)}\lesssim_{p,s,n}\lVert \varphi\rVert_{\mathcal{M}^{s-{\sfrac{1}{p}},p,q}_{\B,\tt{or}}(\RR^{n-1})}.
\end{align*}
Furthermore, if $\varphi\,:\,\RR^{n-1}\longrightarrow\CC$ is such that $\nabla'\varphi\in \mathcal{M}^{s-{\sfrac{1}{p}},p,q}_{\B,\tt{or}}(\RR^{n-1})$, one also has $\nabla\mathcal{T}\varphi\in\mathcal{M}^{s,p,q}_{\B,\tt{or}}(\RR^{n}_+)$ with an estimate
\begin{align*}
    \lVert \nabla \mathcal{T}\varphi\rVert_{\mathcal{M}^{s,p,q}_{\B,\tt{or}}(\RR^{n}_+)}\lesssim_{p,s,n}\lVert \nabla'\varphi\rVert_{\mathcal{M}^{s-{\sfrac{1}{p}},p,q}_{\B,\tt{or}}(\RR^{n-1})}.
\end{align*}
\end{theorem}

\begin{remark}The result is eventually still true for $1/p<s\leqslant n/p$. However, the proof is way more involved as it requires more technology, while this case is irrelevant for our analysis.
\end{remark}

\begin{proof}[of Theorem~\ref{thm:LiftTraceMultiplierNonDiagBesov}] The boundedness of the trace operator is straightforward by ontonnes of the trace operator from $\B^{s}_{p,q}(\RR^n_+)$ to $\B^{s-1/p}_{p,q}(\RR^{n-1})$. We just prove the boundedness of  $\mathcal{T}\,:\,\mathcal{M}^{s-{\sfrac{1}{p}},p,q}_{\B,\tt{or}}(\RR^{n-1})\longrightarrow \mathcal{M}^{s,p,q}_{\B,\tt{or}}(\RR^{n})$, setting 
\begin{align*}
    \mathcal{T}f(\cdot,x_n)=\zeta_{|x_n|}\ast f,\quad x_n\in\RR.
\end{align*}

\noindent For $p=\infty$, $s>0$, one has $\mathcal{M}^{s,\infty,q}_{\B,\tt or}=\B^s_{\infty,q}$ by the algebra property and testing on $1$, so that Lemma~\ref{lem:SmoothinOPMaSh} applies directly. We assume $p<\infty$. Let $\vartheta\in\Ccinfty(-2,2)$ such that $\vartheta|_{[-1,1]}=1$.  We aim to bound the decomposition
\begin{align*}
    \mathcal{T}f = \vartheta\mathcal{T}f +(1-\vartheta) \mathcal{T}f.
\end{align*}

\noindent \textbf{Step 1:} We aim to bound $\vartheta\mathcal{T}f$.  Consider $\psi\in\Ccinfty((-1,1)^{n-1})$, non-negative, such that $\psi|_{[-1/2,1/2]^{n-1}}=1$, for any $\ell\in\ZZ^{n-1}$, we set
\begin{align*}
    \eta_\ell(x',x_n):=\vartheta(x_n)\frac{\psi(x'-\ell)}{\sum\limits_{k\in\ZZ^{n-1}}\psi(x'-k)},\quad (x',x_n)\in\RR^n.
\end{align*}
Consider $\chi_\ell$ subordinated to $\eta_\ell$, in the sense that $\chi_\ell=1$ on $\{x'-|x_n|y', x\in\supp(\eta_\ell),\,y'\in\supp(\zeta)\}\subset\RR^{n-1}$. Actually, it suffices to consider $\chi_\ell=\chi_0(\cdot-\ell)$ where $\chi_0\in\Ccinfty((-4,4)^{n-1})$ with $\chi_0|_{[-3,3]^{n-1}}=1$. For $u\in\B^{s}_{p,q}(\RR^n)$ and $f\in\mathcal{M}_{\B,\tt or}^{s-1/p,p,q}(\RR^{n-1})$, one writes
\begin{align*}
    \vartheta (\mathcal{T}f) u = \sum_{k\in\ZZ^{n-1}} (\eta_k u)(\mathcal{T}[\chi_k f]).
\end{align*}
Note that for a family of smooth cutoffs $(\theta_\ell)_{\ell\in\ZZ^{n-1}}$, with uniformly bounded overlap, the map $v\longmapsto (\theta_\ell v)_{\ell\in\ZZ^{n-1}}$ is well-defined and, \newline
following \cite[Thms~2.47~\& 2.52 and Thms~2.82~\&~2.85]{bookBahouriCheminDanchin}, it holds
\begin{align}
    \lVert (\theta_\ell v)_{\ell\in\ZZ^{n-1}}\rVert_{\B^{s}_{p,q}(\RR^m;\ell^p(\ZZ^{n-1}))} &\lesssim_{p,s,n} \lVert (\theta_\ell)_{\ell\in\ZZ^{n-1}}\rVert_{\L^\infty(\RR^m;\ell^p(\ZZ^{n-1}))} \lVert  v\rVert_{\dot{\B}^{s}_{p,q}(\RR^m)} \label{eq:FirstVecotrvaluedIneqMazyaShaposhnikovaBesov}\\ &\qquad\qquad\qquad+ \lVert (\theta_\ell)_{\ell\in\ZZ^{n-1}}\rVert_{\B^{s}_{\infty,q}(\RR^m;\ell^p(\ZZ^{n-1}))} \lVert  v\rVert_{\L^{p}(\RR^m)}.\nonumber
\end{align}
Similarly, one obtains 
\begin{align}
    \Bigl\lVert \sum_{\ell\in\ZZ^{n-1}}\theta_\ell v_\ell\Bigr\rVert_{\B^{s}_{p,q}(\RR^m)} &\lesssim_{m,s,p,q} \lVert (\theta_\ell)_{\ell\in\ZZ^{n-1}}\rVert_{\L^\infty(\RR^m;\ell^{p'}(\ZZ^{n-1}))} \lVert (v_\ell)_{\ell\in\ZZ^{n-1}}\rVert_{\dot{\B}^{s}_{p,q}(\RR^m;\ell^{p}(\ZZ^{n-1}))}\label{eq:LastVecotrvaluedIneqMazyaShaposhnikovaBesov} \\
    &\qquad\qquad+ \lVert (\theta_\ell)_{\ell\in\ZZ^{n-1}}\rVert_{\B^{s}_{\infty,q}(\RR^m;\ell^{p'}(\ZZ^{n-1}))} \lVert (v_\ell)_{\ell\in\ZZ^{n-1}}\rVert_{\L^{p}(\RR^m;\ell^{p}(\ZZ^{n-1}))}.\nonumber
\end{align}
This last inequality yields,
\begin{align}
    &\Bigl\lVert \sum_{\ell\in\ZZ^{n-1}}(\eta_\ell u)\mathcal{T}[\chi_\ell f] \Big\rVert_{\B^{s}_{p,q}(\RR^n)}  \nonumber\\
    &\lesssim_{n,s,p,q} \lVert (\widetilde{\eta}_\ell)_{\ell\in\ZZ^{n-1}}\rVert_{\L^\infty(\RR^n;\ell^{p'}(\ZZ^{n-1}))} \lVert ((\eta_\ell u)\mathcal{T}[\chi_\ell f])_{\ell\in\ZZ^{n-1}}\rVert_{\dot{\B}^{s}_{p,q}(\RR^n;\ell^{p}(\ZZ^{n-1}))} \nonumber\\
    &\qquad\qquad+ \lVert(\widetilde{\eta}_\ell)_{\ell\in\ZZ^{n-1}}\rVert_{\B^{s}_{\infty,q}(\RR^n;\ell^{p'}(\ZZ^{n-1}))} \lVert ((\eta_\ell u)\mathcal{T}[\chi_\ell f])_{\ell\in\ZZ^{n-1}}\rVert_{\L^{p}(\RR^n;\ell^{p}(\ZZ^{n-1}))}\nonumber\\
    &\lesssim_{n,s,p,q} \lVert{\eta}_0 \rVert_{\B^{s}_{\infty,q}(\RR^n)} \Big( \lVert ((\eta_\ell u)\mathcal{T}[\chi_\ell f])_{\ell\in\ZZ^{n-1}}\rVert_{\dot{\B}^{s}_{p,q}(\RR^n;\ell^{p}(\ZZ^{n-1}))}\notag\\
    &\qquad +  \lVert ((\eta_\ell u)\mathcal{T}[\chi_\ell f])_{\ell\in\ZZ^{n-1}}\rVert_{\L^{p}(\RR^n;\ell^{p}(\ZZ^{n-1}))}\Big).\label{eq:Estimate ThetaTf 1}
\end{align}
where $\widetilde{\eta}_\ell$ is a tangential translation and a dilation of $\eta_0$, so that it  has compact support and $\widetilde{\eta}_\ell=1$ on the support on $\eta_\ell$. By Young's inequality for the convolution, it holds
\begin{align*}
    &\lVert ((\eta_\ell u)\mathcal{T}[\chi_\ell f])_{\ell\in\ZZ^{n-1}}\rVert_{\L^{p}(\RR^n;\ell^{p}(\ZZ^{n-1}))}\\
    &\qquad \leqslant \lVert \zeta\rVert_{\L^1(\RR^{n})}\lVert \chi_0\rVert_{\L^\infty(\RR^n)}\lVert f\rVert_{\L^\infty(\RR^n)}\lVert (\eta_\ell u)_{\ell\in\ZZ^{n-1}}\rVert_{\L^{p}(\RR^n;\ell^{p}(\ZZ^{n-1}))}.
\end{align*}
On the other hand, in order to estimate $\lVert ((\eta_\ell u)\mathcal{T}[\chi_\ell f])_{\ell\in\ZZ^{n-1}}\rVert_{\dot{\B}^{s}_{p,q}(\RR^n;\ell^{p}(\ZZ^{n-1}))}$, according to \cite[Prop~2.10~\&~Section~2.6.1]{bookBahouriCheminDanchin} one writes
\begin{align*}
    (\eta_\ell u)\mathcal{T}[\chi_\ell f]=\sum_{j\in\ZZ} \dot{S}_{j-2}(\eta_\ell u) \dot{\Delta}_j(\mathcal{T}[\chi_\ell f])+\sum_{k\in\ZZ} \dot{\Delta}_{k}(\eta_\ell u) \dot{S}_{k+3}(\mathcal{T}[\chi_\ell f]).
\end{align*}
For $m\in\ZZ$,
\begin{align*}
    &\lVert \dot{\Delta}_m[(\eta_\ell u)\mathcal{T}[\chi_\ell f]]\rVert_{\L^p(\RR^n;\ell^p(\ZZ^{n-1}))}\\
    &\lesssim \sum_{j=m-2}^{m+2} \lVert \dot{S}_{j-2}(\eta_\ell u) \dot{\Delta}_j(\mathcal{T}[\chi_\ell f])\rVert_{\L^p(\RR^n;\ell^p(\ZZ^{n-1}))}\\
    &\qquad + \sum_{k=m-4}^{\infty} \lVert  \dot{\Delta}_{k}(\eta_\ell u) \dot{S}_{k+3}(\mathcal{T}[\chi_\ell f])\rVert_{\L^p(\RR^n;\ell^p(\ZZ^{n-1}))}\\
    &\lesssim_{n,\zeta,\chi_0} \sum_{j=m-2}^{m+2} 
    \lVert  \lVert\eta_\ell u\rVert_{\L^\infty(\RR^n)} \dot{\Delta}_j(\mathcal{T}[\chi_\ell f])\rVert_{\L^p(\RR^n;\ell^p(\ZZ^{n-1}))}\\
    &\qquad + \sum_{k=m-4}^{\infty} \lVert f\rVert_{\L^\infty(\RR^{n-1})}\lVert  \dot{\Delta}_{k}(\eta_\ell u) \rVert_{\L^p(\RR^n;\ell^p(\ZZ^{n-1}))}.
\end{align*}
Thus, by Young's inequality for convolution of series, after multiplication by $2^{ms}=2^{(m-k)s}2^{ks}$, we deduce
\begin{align*}
    &\lVert ((\eta_\ell u)\mathcal{T}[\chi_\ell f])_{\ell\in\ZZ^{n-1}} \rVert_{\dot{\B}^{s}_{p,q}(\RR^n;\ell^p(\ZZ^{n-1}))}\\
    &\lesssim_{p,s,n}^\zeta \lVert f\rVert_{\L^\infty(\RR^{n-1})}\lVert (\eta_\ell u)_{\ell\in\ZZ^{n-1}}\rVert_{{\B}^{s}_{p,q}(\RR^n;\ell^{p}(\ZZ^{n-1}))}\\
    &\qquad +\lVert (  \mathcal{T}[\lVert\eta_\ell u\rVert_{\L^\infty(\RR^n)}\chi_\ell f]))_{\ell\in\ZZ^{n-1}}\rVert_{\dot{\B}^{s}_{p,q}(\RR^n;\ell^{p}(\ZZ^{n-1}))}.
\end{align*}
The latter, by Lemma~\ref{lem:SmoothinOPMaSh}, becomes
\begin{align*}
    &\lVert ((\eta_\ell u)\mathcal{T}[\chi_\ell f])_{\ell\in\ZZ^{n-1}} \rVert_{\dot{\B}^{s}_{p,q}(\RR^n;\ell^p(\ZZ^{n-1}))}\\
    &\lesssim_{p,s,n}^\zeta \lVert f\rVert_{\L^\infty(\RR^{n-1})}\lVert (\eta_\ell u)_{\ell\in\ZZ^{n-1}}\rVert_{{\B}^{s}_{p,q}(\RR^n;\ell^{p}(\ZZ^{n-1}))}\\
    &\qquad +\lVert (\lVert\eta_\ell u\rVert_{\L^\infty(\RR^n)}\chi_\ell f)_{\ell\in\ZZ^{n-1}}\rVert_{\dot{\B}^{s-1/p}_{p,q}(\RR^{n-1};\ell^{p}(\ZZ^{n-1}))}.
\end{align*}
We plug it in \eqref{eq:Estimate ThetaTf 1}, which becomes, \newline
thanks to the embedding $\B^{s}_{p,q}(\RR^n;\ell^p(\ZZ^{n-1}))\hookrightarrow \dot{\B}^{s}_{p,q}(\RR^n;\ell^p(\ZZ^{n-1}))$,
\begin{align}
     &\Bigl\lVert \sum_{\ell\in\ZZ^{n-1}}(\eta_\ell u)\mathcal{T}[\chi_\ell f] \Big\rVert_{\B^{s}_{p,q}(\RR^n)} \label{eq:Estimate ThetaTf 2}\\
    &\lesssim_{n,s,p,q}^{\zeta} \lVert f\rVert_{\L^\infty(\RR^{n-1})}\lVert (\eta_\ell u)_{\ell\in\ZZ^{n-1}}\rVert_{{\B}^{s}_{p,q}(\RR^n;\ell^{p}(\ZZ^{n-1}))}\notag\\
    &\qquad +\lVert (\lVert\eta_\ell u\rVert_{\L^\infty(\RR^n)}\chi_\ell f)_{\ell\in\ZZ^{n-1}}\rVert_{{\B}^{s-1/p}_{p,q}(\RR^{n-1};\ell^{p}(\ZZ^{n-1}))}\nonumber.
\end{align}
We now want to bound the term $\lVert (\lVert\eta_\ell u\rVert_{\L^\infty(\RR^n)}\chi_\ell f)_{\ell\in\ZZ^{n-1}}\rVert_{{\B}^{s-1/p}_{p,q}(\RR^{n-1};\ell^{p}(\ZZ^{n-1}))}$. To do so, for $\boldsymbol{\nu}\in\llb 0,16\rrb^{n-1}$ and $M\in\NN$, for $\ell\in \boldsymbol{\nu}+17\ZZ^{n-1}$, setting $\widetilde{\chi}_\ell=\chi_0\left( \frac{\cdot-\ell}{2}\right)$ it holds
\begin{align*}
     \widetilde{\chi}_\ell\sum_{k\in\boldsymbol{\nu}+17\llb-M,M\rrb} \lVert\eta_k u\rVert_{\L^\infty(\RR^n)}\chi_k f = \lVert\eta_\ell u\rVert_{\L^\infty(\RR^n)}\chi_\ell f
\end{align*}
which satisfies $ \widetilde{\chi}_\ell\chi_k =0$ whenever $\sup_{j\in\llb1,n\rrb} |\ell_j-k_j|\geqslant 17$. By the Fatou lemma and then applying \eqref{eq:FirstVecotrvaluedIneqMazyaShaposhnikovaBesov} to $\theta_\ell = \widetilde{\chi}_\ell$, one obtains
\begin{align*}
    &\lVert (\lVert\eta_\ell u\rVert_{\L^\infty(\RR^n)}\chi_\ell f)_{\ell\in\ZZ^{n-1}}\rVert_{{\B}^{s-1/p}_{p,q}(\RR^{n-1};\ell^{p}(\ZZ^{n-1}))}\\
    &\leqslant  \liminf_{M\rightarrow+\infty} \sum_{\boldsymbol{\nu}\in\llb0,16\rrb^{n-1}} \lVert (\lVert\eta_\ell u\rVert_{\L^\infty(\RR^n)}\chi_\ell f)_{\ell\in\boldsymbol{\nu}+17\llb-M,M\rrb^{n-1}}\rVert_{{\B}^{s-1/p}_{p,q}(\RR^{n-1};\ell^{p}(\boldsymbol{\nu}+17\llb-M,M\rrb^{n-1}))}\\
    &\leqslant  \liminf_{M\rightarrow+\infty} \sum_{\boldsymbol{\nu}\in\llb0,16\rrb^{n-1}}\\
    &\qquad \Big\lVert \Big(\widetilde{\chi}_\ell\sum_{k\in\boldsymbol{\nu}+17\llb-M,M\rrb^{n-1}}\lVert\eta_k u\rVert_{\L^\infty(\RR^n)}\chi_k f)\Big)_{\ell\in\boldsymbol{\nu}+17\llb-M,M\rrb^{n-1}}\Big\rVert_{{\B}^{s-1/p}_{p,q}(\RR^{n-1};\ell^{p}(\boldsymbol{\nu}+17\llb-M,M\rrb^{n-1}))}\\
    &\lesssim_{p,s,n} \liminf_{M\rightarrow+\infty} \sum_{\boldsymbol{\nu}\in\llb0,16\rrb^{n-1}} \lVert (\widetilde{\chi}_\ell)_{\ell\in\ZZ^{n-1}}\rVert_{\B^{s-1/p}_{\infty,q}(\RR^{n-1};\ell^p(\ZZ^{n-1}))}\\
    &\qquad \Big\lVert \Big( \sum_{k\in\boldsymbol{\nu}+17\llb-M,M\rrb^{n-1}} \lVert\eta_k u\rVert_{\L^\infty(\RR^n)}\chi_k\Big) f \Big\rVert_{{\B}^{s-1/p}_{p,q}(\RR^{n-1})}\\
    &\lesssim_{p,s,n,\chi_{0}} \liminf_{M\rightarrow+\infty} \sum_{\boldsymbol{\nu}\in\llb0,16\rrb^{n-1}} \Big\lVert \Big( \sum_{k\in\boldsymbol{\nu}+17\llb-M,M\rrb^{n-1}} \lVert\eta_k u\rVert_{\L^\infty(\RR^n)}\chi_k\Big) f \Big\rVert_{{\B}^{s-1/p}_{p,q}(\RR^{n-1})}\\
    &\lesssim_{p,s,n,\chi_{0}} \liminf_{M\rightarrow+\infty} \sum_{\boldsymbol{\nu}\in\llb0,16\rrb^{n-1}}\\
    &\qquad \Big\lVert \Big( \sum_{k\in\boldsymbol{\nu}+17\llb-M,M\rrb^{n-1}} \lVert\eta_k u\rVert_{\L^\infty(\RR^n)}\chi_k\Big) \Big\rVert_{{\B}^{s-1/p}_{p,q}(\RR^{n-1})} \lVert f\rVert_{\mathcal{M}_{\B,\tt or}^{s-1/p,p,q}(\RR^{n-1})}.
\end{align*}
Inserting $\widetilde{\chi}_k$ in each summand and applying \eqref{eq:LastVecotrvaluedIneqMazyaShaposhnikovaBesov} yield in a similar way
\begin{align*}
    &\lVert (\lVert\eta_\ell u\rVert_{\L^\infty(\RR^n)}\chi_\ell f)_{\ell\in\ZZ^{n-1}}\rVert_{{\B}^{s-1/p}_{p,q}(\RR^{n-1};\ell^{p}(\ZZ^{n-1}))}\\
    &\lesssim_{p,s,n,\chi_{0}} \lVert f\rVert_{\mathcal{M}_{\B,\tt or}^{s-1/p,p,q}(\RR^{n-1})} \cdot \liminf_{M\rightarrow+\infty} \sum_{\boldsymbol{\nu}\in\llb0,16\rrb^{n-1}}\\
    &\qquad \Big\lVert ( \lVert\eta_\ell u\rVert_{\L^\infty(\RR^n)}\chi_\ell) _{\ell\in\boldsymbol{\nu}+17\llb-M,M\rrb^{n-1}}\Big\rVert_{{\B}^{s-1/p}_{p,q}(\RR^{n-1};\ell^p(\boldsymbol{\nu}+17\llb-M,M\rrb^{n-1}))}\\
    &\lesssim_{p,s,n,\chi_{0}} \lVert f\rVert_{\mathcal{M}_{\B,\tt or}^{s-1/p,p,q}(\RR^{n-1})} \cdot \liminf_{M\rightarrow+\infty} \sum_{\boldsymbol{\nu}\in\llb0,16\rrb^{n-1}}\\
    &\qquad \lVert \chi_0\rVert_{\B^{s-1/p}_{p,q}(\RR^{n-1})} \big\lVert  (\eta_\ell u) _{\ell\in\boldsymbol{\nu}+17\llb-M,M\rrb^{n-1}}\big\rVert_{\ell^p(\boldsymbol{\nu}+17\llb-M,M\rrb^{n-1};\L^\infty(\RR^n))}\\
    &\lesssim_{p,s,n,\chi_{0}} \lVert f\rVert_{\mathcal{M}_{\B,\tt or}^{s-1/p,p,q}(\RR^{n-1})} \big\lVert  (\eta_\ell u) _{\ell\in\ZZ^{n-1}}\big\rVert_{\ell^p(\ZZ^{n-1};\L^\infty(\RR^n))}.
\end{align*}
Now, by the Sobolev embedding and Minkowski's inequality yielding $$\B^{s}_{p,q}(\RR^{n};\ell^p(\ZZ^{n-1}))\hookrightarrow\B^{n/p}_{p,1}(\RR^{n};\ell^p(\ZZ^{n-1}))\hookrightarrow\ell^p(\ZZ^{n-1};\B^{n/p}_{p,1}(\RR^{n}))\hookrightarrow \ell^p(\ZZ^{n-1};\L^\infty(\RR^{n}))$$ we obtain
\begin{align*}
    &\lVert (\lVert\eta_\ell u\rVert_{\L^\infty(\RR^n)}\chi_\ell f)_{\ell\in\ZZ^{n-1}}\rVert_{{\B}^{s-1/p}_{p,q}(\RR^{n-1};\ell^{p}(\ZZ^{n-1}))}\\
    &\qquad \lesssim_{p,s,n,\chi_{0}} \lVert f\rVert_{\mathcal{M}_{\B,\tt or}^{s-1/p,p,q}(\RR^{n-1})} \big\lVert  (\eta_\ell u) _{\ell\in\ZZ^{n-1}}\big\rVert_{\B^s_{p,q}(\RR^n;\ell^p(\ZZ^{n-1}))}.
\end{align*}
Therefore, combined with \eqref{eq:Estimate ThetaTf 2} and the embedding $\mathcal{M}_{\B,\tt or}^{s-1/p,p,q}(\RR^{n-1})\hookrightarrow\L^\infty(\RR^{n-1})$, we are left with
\begin{align*}
     \Bigl\lVert \sum_{\ell\in\ZZ^{n-1}}(\eta_\ell u)\mathcal{T}[\chi_\ell f] \Big\rVert_{\B^{s}_{p,q}(\RR^n)} \label{eq:Estimate ThetaTf 3}&\lesssim_{n,s,p,q}^{\zeta,\chi_0} \lVert f\rVert_{\mathcal{M}_{\B,\tt or}^{s-1/p,p,q}(\RR^{n-1})}\lVert (\eta_\ell u)_{\ell\in\ZZ^{n-1}}\rVert_{{\B}^{s}_{p,q}(\RR^n;\ell^{p}(\ZZ^{n-1}))}.
\end{align*}
Thus, applying \eqref{eq:LastVecotrvaluedIneqMazyaShaposhnikovaBesov} again one concludes this step with
\begin{align*}
    \lVert \vartheta (\mathcal{T}f) u \rVert_{\B^{s}_{p,q}(\RR^n)}=\Bigl\lVert \sum_{\ell\in\ZZ^{n-1}}(\eta_\ell u)\mathcal{T}[\chi_\ell f] \Big\rVert_{\B^{s}_{p,q}(\RR^n)} &\lesssim_{n,s,p,q}^{\zeta,\chi_0,\eta_0} \lVert f\rVert_{\mathcal{M}_{\B,\tt or}^{s-1/p,p,q}(\RR^{n-1})}\lVert  u\rVert_{{\B}^{s}_{p,q}(\RR^n)}.
\end{align*}
This means, by taking the supremum over all $u$ with unitary $\B^{s}_{p,q}$-norm, that $\vartheta  (\mathcal{T}f)\in \mathcal{M}_{\B,\tt or}^{s,p,q}(\RR^{n})$ with
\begin{align*}
    \lVert \vartheta \mathcal{T}f \rVert_{\mathcal{M}_{\B,\tt or}^{s,p,q}(\RR^n_+)} \leqslant \lVert \vartheta \mathcal{T}f \rVert_{\mathcal{M}_{\B,\tt or}^{s,p,q}(\RR^n)} &\lesssim_{n,s,p,q}^{\zeta,\chi_0,\eta_0} \lVert f\rVert_{\mathcal{M}_{\B,\tt or}^{s-1/p,p,q}(\RR^{n-1})}.
\end{align*}

\noindent \textbf{Step 2:} The bound on $(1-\vartheta) \mathcal{T}f$. Let $l\in\NN$ such that $s<l$, for any $\alpha=(\alpha',\alpha_n)\in\NN^n$ such that $|\alpha|\leqslant l$ it holds
\begin{align*}
    \lVert \partial_{x_n}^{\alpha_n}\partial_{x'}^{\alpha'} \zeta_{|x_n|}\rVert_{\L^1(\RR^{n-1})} \lesssim_{\alpha,n,\zeta} \frac{1}{|x_n|^{|\alpha|}},\qquad x_n\in\RR^{n-1}\setminus\{0\}.
\end{align*}
Since $(1-\vartheta)|_{[-1,1]}=0$, it holds
\begin{align*}
    \lVert (1-\vartheta) \mathcal{T}f\rVert_{\W^{l,\infty}(\RR^n)} \lesssim_{n,l,\zeta} \lVert f\rVert_{\L^{\infty}(\RR^{n-1})}.
\end{align*}
Consequently, thanks to the embedding $\mathcal{M}_{\B,\tt or}^{s-1/p,p,q}(\RR^{n-1})\hookrightarrow\L^\infty(\RR^{n-1})$ it holds
\begin{align*}
     \lVert (1-\vartheta) (\mathcal{T}f) u \rVert_{\B^{s}_{p,q}(\RR^n)} &\lesssim_{p,s,n}\lVert (1-\vartheta) \mathcal{T}f\rVert_{\W^{l,\infty}(\RR^n)}\lVert  u \rVert_{\B^{s}_{p,q}(\RR^n)}\\
     &\lesssim_{p,s,n}^{l,\zeta}\lVert f\rVert_{\L^\infty(\RR^{n-1})}\lVert  u \rVert_{\B^{s}_{p,q}(\RR^n)}\\
     &\lesssim_{p,s,n}^{l,\zeta}\lVert f\rVert_{\mathcal{M}_{\B,\tt or}^{s-1/p,p,q}(\RR^{n-1})}\lVert  u \rVert_{\B^{s}_{p,q}(\RR^n)}.
\end{align*}
Taking the supremum over all $u$ with unitary $\B^{s}_{p,q}$-norm gives the first estimate. For the second one we commute tangential derivatives with $\mathcal{T}$ and write
\begin{align*}
    \partial_{z_n}\mathcal{T}\phi(z',z_n)=-\int_{\RR^{n-1}}\zeta(y')y'\cdot\nabla'\phi(z'-z_n y')\,\d y'.
\end{align*}
The same estimates apply component-wise with the smooth compactly supported kernels $y_j\zeta(y')$, using the signed dilation $z_n$ in this formula on both sides of the hyperplane.
\end{proof}

It is shown in \cite[Lem.~9.4.5]{MazyaShaposhnikova2009} that (for sufficiently large~$N$, i.e., $N \geqslant c(\phi) K+1$) the mapping
\begin{align*}
  \alpha_{z'}(z_n) := N\,z_n+(\mathcal{T} \phi)(z',z_n)
\end{align*}
is for every $z' \in \RR^{n-1}$ one to one and the inverse is Lipschitz with its gradient
bounded by $(N-K)^{-1}$.
Now, we define the mapping~$\boldsymbol{\Phi}\,:\, \RR^n_+ \to \RR^n$ as a rescaled version of the latter one by setting
\begin{align}\label{eq:Phi}
  \boldsymbol{\Phi}(z',z_n) &:=  \big(z',  \alpha_{z'}(z_n/N)\big) =   \big(z', \,z_n + (\mathcal{T} \phi)(z',z_n/N)\big).
\end{align}

Thus, $\boldsymbol{\Phi}$ is one-to-one (for sufficiently large~$N=N(K)$) and we can define its inverse $\boldsymbol{\Phi}^{-1}$.
The Jacobi matrix of the mapping $\boldsymbol{\Phi}$ is of the form
\begin{align}\label{J}
   \nabla \mathbf{\Phi} = 
  \begin{pmatrix}
    \mathbf{I}_{n-1}&0  \\
    \partial_{z'} (\mathcal{T}  \phi)& 1+ 1/N\partial_{z_n}\mathcal{T}  \phi
  \end{pmatrix}\bigg|_{(z',z_n/N)}.
\end{align}
Since $|\partial_{z_n}\mathcal{T}  \phi| \leqslant K$, we have \begin{align}\label{eq:detJ}\frac{1}{2} < 1-K/N \leqslant |\det(\nabla \mathbf{\Phi})| \leqslant 1+K/N\leqslant 2\end{align}
using that $N$ is large compared to~$K$. Finally, when $s\geqslant 1$, we note the implications
\begin{align} \label{eq:SMPhiPsi}
\nabla\boldsymbol{\Phi}\in\mathcal{M}^{s-1,p}_{\X,\tt{or}}(\RR^n_+)\,\,&\implies \,\,(\nabla\boldsymbol{\Phi})^{-1}\in\mathcal{M}^{s-1,p}_{\X,\tt{or}}(\RR^n_+),\\
\boldsymbol{\Phi}\in\mathcal{M}^{s,p}_{\X}(\RR^n_+)\,\,&\implies \,\,\boldsymbol{\Phi}^{-1}\in\mathcal{M}^{s,p}_{\X}(\RR^n_+),
\end{align}
which hold, for instance, if $\boldsymbol{\Phi}$ is Lipschitz continuous, cf. \cite[Lem.~9.4.2]{MazyaShaposhnikova2009}. In fact, one can prove \eqref{eq:SMPhiPsi} with the help of \eqref{eq:detJ}.

\subsection{Sobolev, Besov spaces and the Laplacian on hypersurfaces}\label{sec:LapSpaceshypersurfaces}

We provide here a short review on the canonical construction of function spaces on the boundary of a bounded Lipschitz domain as a manifold and their connection to its canonical Laplace(--Beltrami) operator following \cite[Sec.~4]{GesztesyMitrea3-2010}. We provide further refinements under additional regularity properties.

\medbreak

Following the notations and framework introduced in Section~\ref{sec:para}, let $\Omega \subset \RR^n$ be a bounded domain with (connected) Lipschitz boundary. We can set 
\begin{align*}
    \mathcal{V}_{j,\partial}:=\left\{x'\in\mathcal{V}_j:(x',\varphi_j(x'))\in \R_j(\mathcal{U}_j)\right\},
\end{align*}
where we recall $\mathcal{V}_j\subset\RR^{n-1}$, and define $\mathrm{S}_j:\mathcal{V}_{j,\partial}\to\mathcal{U}_j\cap\partial\Omega$ by
\begin{align*}
    \mathrm{S}_j(x'):=\R_j^{-1}\bigl(x',\varphi_j(x')\bigr).
\end{align*}
The map $\mathrm{S}_j$ is a local Lipschitz parametrization of the boundary.

Equivalently, if $\boldsymbol{\pi}_{n-1}:\RR^{n-1}\times\RR\to\RR^{n-1}$ denotes the projection defined by $\boldsymbol{\pi}_{n-1}(x',x_n):=x'$, then
\begin{align*}
    \mathrm{S}_j^{-1}:\mathcal{U}_j\cap\partial\Omega &\longrightarrow \mathcal{V}_{j,\partial},\\
    x &\longmapsto \boldsymbol{\pi}_{n-1}\bigl(\R_j(x)\bigr)
\end{align*}
is the inverse of $\mathrm{S}_j$. We say that $(\mathcal{U}_j\cap\partial\Omega,\mathrm{S}_j^{-1})$ is a local Lipschitz chart of the boundary. We recall that   $(\chi_j)_{j\in\llb 1,N\rrb}=(\boldsymbol{\chi}_j|_{\partial\Omega})_{j\in\llb 1,N\rrb}$ is a partition of unity on $\partial\Omega$ where $(\boldsymbol{\chi}_j)_{j\in\llb 0,N\rrb}$ is a partition of unity of $\Omega$ subordinated to $(\mathcal{U}_j)_{j\in\llb 0,N\rrb}$. The surface measure $\sigma$ on $\partial\Omega$ is obtained by gluing the measures induced by the local parametrizations $\mathrm{S}_{j}$: for every Borel set $A\subset\partial\Omega$,
\begin{align*}
    \sigma(A):=\sum_{j=1}^{N}\int_{\mathcal{V}_{j,\partial}}\mathds{1}_A\bigl(\mathrm{S}_j(x')\bigr)\chi_j\bigl(\mathrm{S}_j(x')\bigr)\sqrt{1+\lvert\nabla'\varphi_j(x')\rvert^2}\,\mathrm{d}x'.
\end{align*}
Equivalently, $\sigma=\mathscr{H}^{n-1}|_{\partial\Omega}$, where $\mathscr{H}^{n-1}$ denotes the $(n-1)$-dimensional Hausdorff measure. This gives rise to the Lebesgue spaces $\L^p(\partial\Omega;\mathbb{C})$. For every $1\leqslant p \leqslant \infty$, their norm is defined by
\begin{align*}
    \lVert f\rVert_{\L^p(\partial\Omega)}^p=\int_{\partial\Omega}\lvert f(x)\rvert^p\,\d\sigma_x,
\end{align*}
with the usual change when $p= \infty$. It also satisfies,
\begin{align}\label{eq:LocalisedboundarynormsLp}
    \lVert f\rVert_{\L^p(\partial\Omega)}\sim_{\partial\Omega} \sum_{j=1}^{N}\lVert \mathrm{S}_j^{\ast}[\chi_jf]\rVert_{\L^p(\RR^{n-1})}{\sim}_{\partial\Omega} \sum_{j=1}^{N}\lVert  \sqrt{{\mathsf{g}}_j}\mathrm{S}_j^{\ast}[\chi_jf]\rVert_{\L^{p}(\RR^{n-1})},
\end{align}
where ${\mathsf{g}}_j:={\det(\boldsymbol{\mathsf{g}}_j)}$, given associated local metric matrix is
\begin{align*}
    \boldsymbol{\mathsf{g}}_j(x'):=\D\mathrm{S}_j(x')^{\mathsf T}\D\mathrm{S}_j(x')=\I_{n-1}+\nabla'\varphi_j(x')\otimes\nabla'\varphi_j(x').
\end{align*}
More precisely, $\mathrm{S}_j(x')=\R_j^{-1}(x',\varphi_j(x'))=x_j+\mathrm{Q}_j^{\mathsf T}(x',\varphi_j(x'))$, for almost every $x'\in\mathcal{V}_{j,\partial}$, the differential of $\mathrm{S}_j$ is the linear map $\D\mathrm{S}_j(x'):\RR^{n-1}\to\RR^n$ given by
\begin{align*}
    \D\mathrm{S}_j(x')=\mathrm{Q}_j^{\mathsf T}\begin{pmatrix}\I_{n-1}\\ \nabla'\varphi_j(x')^{\mathsf T}\end{pmatrix}.
\end{align*}
For $f:\partial\Omega\to\mathbb{C}$, the surface gradient is defined locally by
\begin{align*}
    \mathrm{S}_j^\ast(\nabla_{\partial\Omega}f):=\D\mathrm{S}_j\bigl(\D\mathrm{S}_j^{\mathsf T}\D\mathrm{S}_j\bigr)^{-1}\nabla'(\mathrm{S}_j^*f).
\end{align*}
From this point, one can define the boundary Sobolev spaces of the first order as
\begin{align*}
    \W^{1,p}(\partial\Omega;\CC):=\{u\in\L^{p}(\partial\Omega;\CC):\nabla_{\partial\Omega}u\in\L^{p}(\partial\Omega;\CC^n)\},
\end{align*}
This a Banach space endowed with the norm
\begin{align*}
    \lVert u\rVert_{\W^{1,p}(\partial\Omega)}^p:=\lVert u\rVert_{\L^p(\partial\Omega)}^p+\lVert \nabla_{\partial\Omega} u\rVert_{\L^p(\partial\Omega)}^p,
\end{align*}
and resorting on \eqref{eq:LocalisedboundarynormsLp}, one can also prove
\begin{align}\label{eq:LocalisedboundarynormsW1,p}
    \lVert u\rVert_{\W^{1,p}(\partial\Omega)} {\sim}_{\partial\Omega} \sum_{j=1}^{N}\lVert  \mathrm{S}_j^{\ast}[\chi_j u]\rVert_{\W^{1,p}(\RR^{n-1})} .
\end{align}
So that the surface gradient from $\L^{p}(\partial\Omega;\CC)$ to $\L^{p}_{\mathrm{tan}}(\partial\Omega;\CC^n):=\{\uu\in\L^{p}(\partial\Omega;\CC^n):\uu\cdot\nn =0\}\subset \L^{p}(\partial\Omega;\CC^n)$, with domain  $\D_p(\nabla_{\partial\Omega})=\W^{1,p}(\partial\Omega;\CC)$ defines an unbounded closed (an densely defined if $p<\infty$) operator with nullspace $\CC$, whose dual operator is the so-called (negative) surface divergence
\begin{align*}
    -\divsurf:=\nabla^\ast_{\partial\Omega}\,:\,\D_{p}(\divsurf)\subset \L^p(\partial\Omega;\CC^n)\longrightarrow \L^p(\partial\Omega;\CC).
\end{align*}
In local coordinates in $\mathcal{U}_j$ it is given as
\begin{align*}
     \mathrm{S}_j^*(\divsurf\uu)=\frac{1}{\sqrt{{\mathsf{g}}_j}}\operatorname{div}'\left(\sqrt{{\mathsf{g}}_j}\,\boldsymbol{\mathsf{g}}_j^{-1}\D\mathrm{S}_j^{\mathsf T}(\mathrm{S}_j^*\uu)\right),
\end{align*}

If one sets $\W^{-1,p}(\partial\Omega;\CC):=(\W^{1,p'}(\partial\Omega;\CC))^\ast$, it can be proved that we have the canonical isometric identification
\begin{align*}
    \W^{-1,p}(\partial\Omega;\CC)=\L^p(\partial\Omega;\CC)+\divsurf \L^p(\partial\Omega;\CC^n),\qquad 1<p\leqslant \infty.
\end{align*}
when endowed with its natural norm. By duality applied to \eqref{eq:LocalisedboundarynormsW1,p}, one can reach the equivalence of norms
\begin{align*}
    \lVert u\rVert_{\W^{-1,p}(\partial\Omega)} \sim_{\partial\Omega} \sum_{j=1}^N\lVert \sqrt{{\mathsf{g}}_j}\mathrm{S}_j^\ast[\chi_ju]\rVert_{\W^{-1,p}(\RR^{n-1})} .
\end{align*}

\begin{definition}[Sobolev spaces on boundaries] Let $\Omega\subset\RR^n$ be a bounded Lipschitz domain. We can define the Bessel potential spaces on the boundary for any $1<p<\infty$;
\begin{enumerate}
    \item for $s\in[0,1]$, by complex interpolation
    \begin{align*}
        [\L^p(\partial\Omega),\W^{1,p}(\partial\Omega)]_{s}=:\H^{s,p}(\partial\Omega)
    \end{align*}
    \item for $s=\tau+\kappa\geqslant 1$, $\tau\in[0,1)$, $\kappa\in\NN$, by induction
    \begin{align*}
        \H^{s,p}(\partial\Omega;\CC):=\{u\in\H^{\tau,p}(\partial\Omega;\CC):\nabla_{\partial\Omega}^\ell u\in\H^{\tau,p}(\partial\Omega;\CC^{n^\ell}),\, 0\leqslant\ell\leqslant\kappa\}.
    \end{align*}
    \item for $s<0$, by duality
    \begin{align*}
        \H^{s,p}(\partial\Omega;\CC):=(\H^{-s,p'}(\partial\Omega;\CC))^\ast.
    \end{align*}
\end{enumerate}
\end{definition}

When $s\in[-1,1]$, these Bessel potential spaces are a good definition for Lipschitz boundaries. 

\begin{proposition}\label{prop:BesselPotentialBoundary} Let $\Omega\subset\RR^n$ be a bounded Lipschitz domain. Let $1<p,p_0,p_1<\infty$, $s_0,s_1,s\in[-1,1]$ where $s=(1-\theta)s_0+\theta s_1$ and $1/p=(1-\theta)/p_0+\theta/p_1$, $\theta\in(0,1)$. It holds
\begin{enumerate}
    \item The interpolation properties, provided $s,s_0,s_1\geqslant 0$,
    \begin{align*}
        [\H^{s_0,p_0}(\partial\Omega),\H^{s_1,p_1}(\partial\Omega)]_{\theta}=\H^{s,p}(\partial\Omega)\text{ and }[\H^{-s_0,p_0}(\partial\Omega),\H^{-s_1,p_1}(\partial\Omega)]_{\theta}=\H^{-s,p}(\partial\Omega);
    \end{align*}
    \item For all $f\in \H^{s,p}(\partial\Omega)$,
    \begin{align}
        \lVert f\rVert_{\H^{s,p}(\partial\Omega)}\sim_{\partial\Omega} \begin{cases}\sum_{j=1}^{N}\lVert \mathrm{S}_j^{\ast}[\chi_jf]\rVert_{\H^{s,p}(\RR^{n-1})}\,\quad s\in[0,1]\\\sum_{j=1}^{N}\lVert  \sqrt{{\mathsf{g}}_j}\mathrm{S}_j^{\ast}[\chi_jf]\rVert_{\H^{s,p}(\RR^{n-1})}\,\quad s\in[-1,0].
        \end{cases}.\label{retractsHsp}
    \end{align}
\end{enumerate}
\end{proposition}
However, first, it seems \textit{a priori} that one is not able to ``glue up'' the interpolation scales  for $-1\leqslant s\leqslant0$ and $0\leqslant s\leqslant 1$ as single one. This is due to the fact that the retraction and co-retraction on the pair $(\H^{s,p}(\partial\Omega),\H^{s,p}(\RR^{n-1}))$ induced by \eqref{retractsHsp}  are not the same. A second issue is the lack of possible local description of the boundary when $|s|>1$. This is due to the lack of regularity of boundary charts. We should refine to claim under which circumstances such local identifications \eqref{retractsHsp}  are available for larger regularity indices.

Consider the (negative) surface Laplacian $-\Delta_{\partial\Omega}=-\divsurf\nabla_{\partial\Omega}$ given by the closed, continuous,  symmetric and accretive  sesquilinear form
\begin{align*}
    (u,v)\longmapsto \int_{\partial\Omega} \nabla_{\partial\Omega} u(x) \cdot \overline{\nabla_{\partial\Omega} v(x)}\, \d \sigma_{x}
\end{align*}
with form domain $\H^{1,2}(\partial\Omega;\CC)$ on $\L^2(\partial\Omega;\CC)$, defining the  non-negative self--adjoint operator $(\D_2(\Delta_{\partial\Omega}),-\Delta_{\partial\Omega})$
\begin{align*}
\lVert (\I-\Delta_{\partial\Omega})^{1/2}u\rVert_{\L^2(\partial\Omega)}^2 &= \lVert u\rVert_{\W^{1,2}(\partial\Omega)}^2,\qquad\text{ and }\\
   \lVert (-\Delta_{\partial\Omega})^{1/2}u\rVert_{\L^2(\partial\Omega)}^2 &= \lVert \nabla_{\partial\Omega}u\rVert_{\L^2(\partial\Omega)}^2,\qquad u\in \D_2((-\Delta_{\partial\Omega})^{1/2})=\H^{1,2}(\partial\Omega;\CC).
\end{align*}

We recall some parts of the following result. 

\begin{proposition}[ {\cite[Thm~1.2]{GesztesyMitrea3-2010}} ]\label{prop:Fractional Lap Boundary Lip}Let  $\Omega\subset \RR^n$ be a bounded Lipschitz domain with connected boundary.

\medbreak

Then  the (negative) surface Laplacian $-\Delta_{\partial\Omega}$ is a $0$-sectorial invertible operator on $\L^p_\circ(\partial\Omega)$ for all $1<p<\infty$, whose spectrum is made of isolated real non-negative eigenvalues, and it admits a bounded $\mathbf{H}^{\infty}$-functional calculus of the same angle. So that, in particular,
\begin{align*}
    \{(\I-\Delta_{\partial\Omega})^{-s/2}\L^p(\partial\Omega)\}_{s\in\RR,p\in(1,\infty)},\quad\text{ and }\{(-\Delta_{\partial\Omega})^{-s/2}\L^p_\circ(\partial\Omega)\}_{s\in\RR,p\in(1,\infty)} 
\end{align*}
are complex interpolation scales. 

­

Furthermore, there exist $\varepsilon_{{}_\Omega}\in(0,1]$ such that for any $s\in(-\frac{1}{p'}\frac{2}{(1-\varepsilon_{{}_\Omega})},\frac{1}{p}\frac{2}{(1-\varepsilon_{{}_\Omega})})\cap[-1,1]$ one has isomorphisms
\begin{align*}
(\I-\Delta_{\partial\Omega})^{s/2}\,&:\,\H^{s,p}(\partial\Omega)\longrightarrow\L^p(\partial\Omega)\\
   \text{ and }\quad (-\Delta_{\partial\Omega})^{s/2}\,&:\,\H^{s,p}_{\circ}(\partial\Omega)\longrightarrow\L^p_\circ(\partial\Omega).
\end{align*}
Additionally, if $\Omega$ has $\C^{1}$ boundary, with the convention $1/0=+\infty$ in the preceding bounds, one can take $\varepsilon_{{}_\Omega}=1$ so that the isomorphisms properties hold for any $s\in[-1,1]$.
\end{proposition}

\begin{figure}[H]
\centering
\begin{tikzpicture}[yscale=1,xscale=8]

\def\littleparam{0.2}
\def\bizarre{2/(1-\littleparam)}

  \draw[->] (-0.1,0) -- (1.1,0) node[right,yshift=-2mm] {$1/p$};
  \draw[->] (0,-2) -- (0,2.6) node[above] {$s$};
 \fill[red!30,opacity=0.5] (0,0) -- plot[domain=0:{(1-\littleparam)/2}](\x,{\bizarre*\x})-- plot[domain={(1-\littleparam)/2}:1](\x,1)  -- (1,0)-- ({(1+\littleparam)/2},{-1})  -- (0,-1)-- cycle;

  \draw[domain=0:(5/6-\littleparam/3)),dashed,variable=\x,teal] plot (\x,{\bizarre*\x}) node[right,yshift=2mm] {$s=\frac{1}{p}\frac{2}{1-\varepsilon_{{}_\Omega}}$};
  \draw[domain=(1/6+\littleparam/3):1,dashed,variable=\x,teal] plot (\x,{(\x-1)*\bizarre});
  \node[anchor=north east] at (0.5,-1.75) {\color{teal}$s=-\frac{1}{p'}\frac{2}{1-\varepsilon_{{}_\Omega}}$};
  

  \draw[dashed] (1,1) -- (0,1)  node[left] {$s=1$};
  \draw[dashed] (1,2) -- (0,2)  node[left] {$s=2$};
  \draw[dashed] (1,-1) -- (0,-1)  node[left] {$s=-1$};
  \node[circle,fill,inner sep=1.5pt,label=below:$\mathrm{L}^2$] at (0.5,0) {};
  \node[circle,fill,inner sep=1.5pt,label=above:${\mathrm{H}}^1$] at (0.5,1) {};
  \draw[circle,fill,inner sep=1pt] (0,0) node[below left] {$0$};
  \draw[circle,fill,inner sep=1pt] (1,0) node[below right] {$1$};
\end{tikzpicture}
\caption{Representation of parameters $(s,\sfrac{1}{p})$}
\label{Fig:RegularityFracNeuLap}
\end{figure}
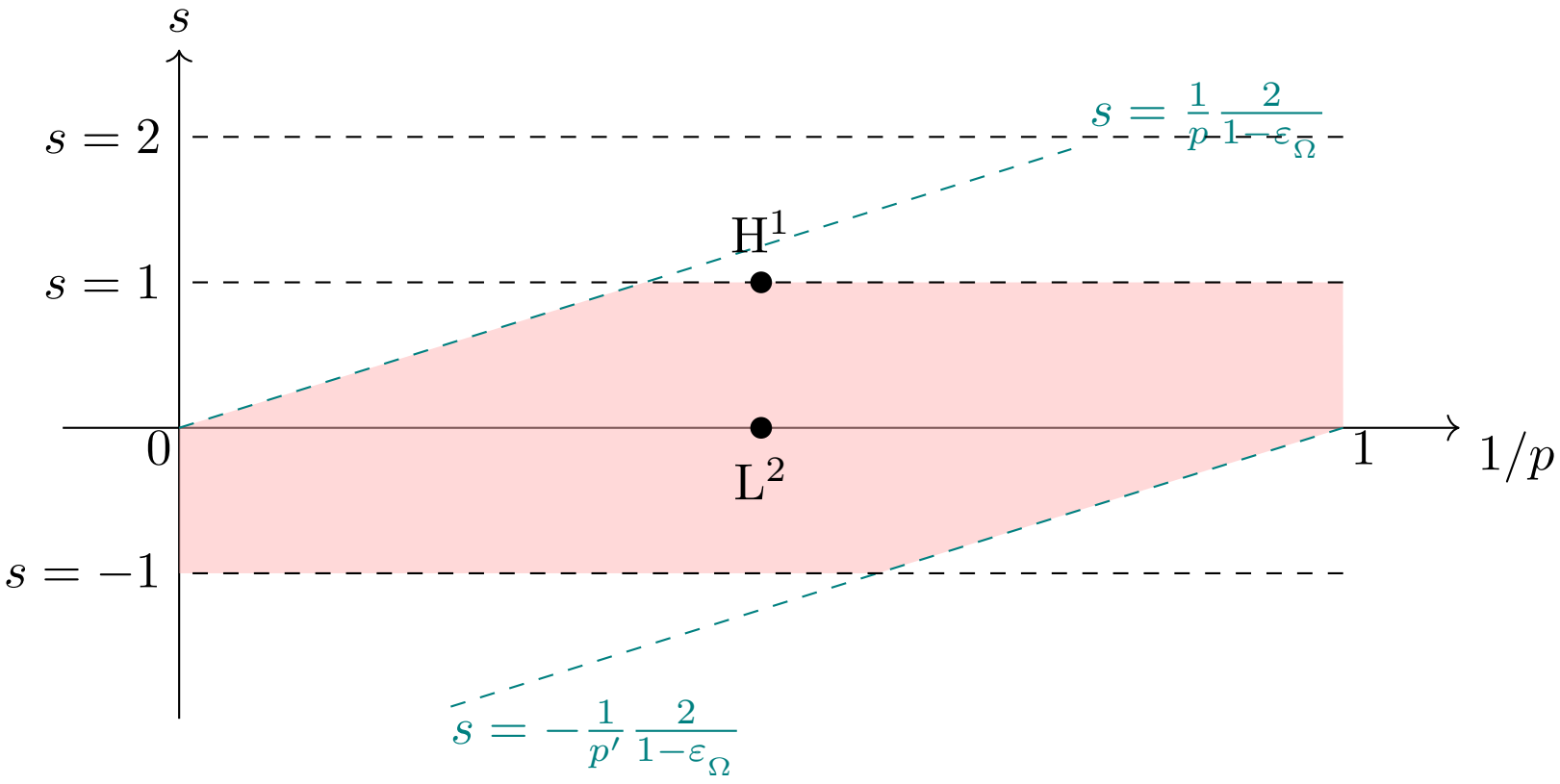

Hence, Proposition~\ref{prop:BesselPotentialBoundary} and Proposition~\ref{prop:Fractional Lap Boundary Lip} \newline
combined with Wolff's reiteration \cite[Thm~2]{JansonNilssonPeetre1984} on the overlapping ranges about $s=0$ yield the following corollary:
\begin{corollary}\label{cor:BesselPotentialBoundary} Let $\Omega\subset\RR^n$ be a bounded Lipschitz domain with connected boundary. Let $1<p,p_0,p_1<\infty$,  $s_0,s_1,s\in[-1,1]$, where $s=(1-\theta)s_0+\theta s_1$ and $1/p= (1-\theta)/p_0+\theta/p_1$, $\theta\in(0,1)$. It holds
    \begin{align*}
        [\H^{s_0,p_0}(\partial\Omega),\H^{s_1,p_1}(\partial\Omega)]_{\theta}=\H^{s,p}(\partial\Omega),\\
        [\H^{s_0,p_0}_\circ(\partial\Omega),\H^{s_1,p_1}_\circ(\partial\Omega)]_{\theta}=\H^{s,p}_\circ(\partial\Omega).
    \end{align*}
\end{corollary}

\begin{definition}[Besov spaces on boundaries] Let $\Omega\subset\RR^n$ be a bounded Lipschitz domain. We can define the Besov spaces on the boundary for any $1<p<\infty$, $1\leqslant q\leqslant \infty$ :
\begin{enumerate}
    \item for $s\in(-1,1)$, by real interpolation:
\begin{align*}
    \B^{s}_{p,q}(\partial\Omega):=(\W^{-1,p}(\partial\Omega),\W^{1,p}(\partial\Omega))_{\frac{1+s}{2},q}.
\end{align*}
    \item for $s=\tau+\kappa\geqslant 1$, $\tau\in[0,1)$, $\kappa\in\NN$, by induction
    \begin{align*}
        \B^{s}_{p,q}(\partial\Omega;\CC):=\{u\in\B^{\tau}_{p,q}(\partial\Omega;\CC):\nabla_{\partial\Omega}^\ell u\in\B^{\tau}_{p,q}(\partial\Omega;\CC^{n^\ell}),\, 0\leqslant\ell\leqslant\kappa\}.
    \end{align*}
    \item for $s\leqslant -1$, by duality, considering $\boldsymbol{B}^{-s}_{p',\infty}(\partial\Omega;\CC):=\overline{\B^{-s}_{p',1}(\partial\Omega;\CC)}^{\lVert \cdot \rVert_{\B^{-s}_{p',\infty}}}$,
    \begin{align*}
         \B^{s}_{p,q}(\partial\Omega;\CC) := ( \B^{-s}_{p',q'}(\partial\Omega;\CC))^\ast,\, q>1,\quad\text{ and }\quad\B^{s}_{p,1}(\partial\Omega;\CC) := ( \boldsymbol{B}^{-s}_{p',\infty}(\partial\Omega;\CC))^\ast.
    \end{align*}
\end{enumerate}
\end{definition}

\begin{remark}Note that by definition, and reiteration theorem, \cite[Thm~5.6.2]{BerghLofstrom1976}, for all $-1<s_0<s<s_1<1$ and $q,q_0,q_1\in[1,\infty]$ it holds
\begin{align}
    \B^{s}_{p,q}(\partial\Omega)=(\B^{s_0}_{p,q_0}(\partial\Omega),\B^{s_1}_{p,q_1}(\partial\Omega))_{\frac{s-s_0}{s_1-s_0},q}.
\end{align}
The result is valid for any arbitrary bounded Lipschitz domain whenever $|s|,|s_0|,|s_1|<1$.
\end{remark}

It is  then straightforward to check that if the domain $\Omega$ has a multiplier boundary of controlled size, then one can extend the desired properties for a wider range of indices. Notice that \textit{a priori} without this assumption, local characterizations and interpolation within the range $|s|\geqslant 1$ are not immediate from the definition. However, the following result follows directly from the regularity of the charts for $s>0$ then by dual description for $s<0$. 

\begin{proposition}\label{prop:BesovBesselPotentialMultiplierBoundary}Let $1<p<\infty$, $1\leqslant q,q_0,q_1\leqslant \infty$ and $s_0,s_1,s\in\RR$ where $s=(1-\theta)s_0+\theta s_1$, for some $\theta\in(0,1)$. Let $\Omega$ be a bounded Lipschitz domain $\mathcal{M}^{1+\beta,r}_{\W}(1)$-boundary, provided $r\in[1,\infty]$, $\beta\geqslant 0$.

\medbreak

\noindent Then provided $s,s_0,s_1\in(-(1+\beta),1+\beta)\cap(-\frac{r\beta}{p'}-1,\frac{r\beta}{p}+1)$, it holds
\begin{enumerate}
\item For all $f\in \H^{s,p}(\partial\Omega)$,
    \begin{align}
        \lVert f\rVert_{\H^{s,p}(\partial\Omega)}\sim_{\partial\Omega} \begin{cases}\sum_{j=1}^{N}\lVert \mathrm{S}_j^{\ast}[\chi_jf]\rVert_{\H^{s,p}(\RR^{n-1})}\,\quad s\geqslant 0\\\sum_{j=1}^{N}\lVert  \sqrt{{\mathsf{g}}_j}\mathrm{S}_j^{\ast}[\chi_jf]\rVert_{\H^{s,p}(\RR^{n-1})}\,\quad s\leqslant 0.
        \end{cases}.\label{retractsHspMultip}
    \end{align}\item For all $f\in \B^{s}_{p,q}(\partial\Omega)$,
    \begin{align}
        \lVert f\rVert_{\B^{s}_{p,q}(\partial\Omega)}\sim_{\partial\Omega} \begin{cases}\sum_{j=1}^{N}\lVert \mathrm{S}_j^{\ast}[\chi_jf]\rVert_{\B^{s}_{p,q}(\RR^{n-1})}\,\quad s> 0\\\sum_{j=1}^{N}\lVert  \sqrt{{\mathsf{g}}_j}\mathrm{S}_j^{\ast}[\chi_jf]\rVert_{\B^{s}_{p,q}(\RR^{n-1})}\,\quad s<0.
        \end{cases}.\label{retractsBspqMultip}
    \end{align}
    The case $s=0$ being allowed for both if $\beta>0$.
    \item The interpolation properties, provided $s_0<s_1$, $s=(1-\theta)s_0+\theta s_1$,
    \begin{align}
        [\H^{s_0,p}(\partial\Omega),\H^{s_1,p}(\partial\Omega)]_{\theta}=\H^{s,p}(\partial\Omega),\quad\text{and}\quad(\B^{s_0}_{p,q_0}(\partial\Omega),\B^{s_1}_{p,q_1}(\partial\Omega))_{\theta,q}=\B^{s}_{p,q}(\partial\Omega).\label{interpropSpaceMultip}
    \end{align}
\end{enumerate}
Furthermore, provided $\Omega$ has $\mathcal{M}^{1+\beta,p}_{\H}(1)$-boundary (\textit{resp.} $\mathcal{M}^{1+\beta,p,q_1}_{\B}(1)$-boundary)
\begin{itemize}
    \item  $s=1+\beta$ is allowed in \eqref{retractsHspMultip} (\textit{resp.} \eqref{retractsBspqMultip});
    \item $s_1=1+\beta$ is allowed in \eqref{interpropSpaceMultip}.
\end{itemize}
\end{proposition}

\begin{figure}[H]
\centering
\begin{tikzpicture}[yscale=1,xscale=8]

\def\littleparam{0.2}
\def\bizarre{2/(1-\littleparam)}

\pgfmathsetmacro{\a}{(1-\littleparam)/3}
\pgfmathsetmacro{\h}{1+\bizarre*\a}

\draw[->] (-0.1,0) -- (1.1,0)
  node[right,yshift=-2mm] {$1/p$};
\draw[->] (0,-2) -- (0,2.6)
  node[above] {$s$};

\draw[->] (-0.1,0) -- (1.1,0)
  node[right,yshift=-2mm] {$1/p$};
\draw[->] (0,-2) -- (0,2.6)
  node[above] {$s$};

\fill[blue!30,opacity=0.5]
  (0,0) -- (0,1) -- plot[domain=0:\a](\x,{1+\bizarre*\x}) -- plot[domain=\a:1] (\x,\h) -- (1,0) -- (1,-1) -- plot[domain=1:{1-\a}] (\x,{-1-\bizarre*(1-\x)}) -- plot[domain={1-\a}:0] (\x,{-\h}) -- cycle;

  \draw[domain=0:(4/6-\littleparam/3)),dashed,variable=\x,purple] plot (\x,{1+\bizarre*\x}) node[right,yshift=2mm] {$s=\frac{r\beta}{p}+1$};
  \draw[domain=(2/6+\littleparam/3):1,dashed,variable=\x,purple] plot (\x,{(\x-1)*\bizarre-1});
  \node[anchor=north east] at (0.5,-1.75) {\color{purple}$s=-\frac{r\beta}{p'}-1$};

  \draw[domain=0:1,dashed,variable=\x,teal] plot (\x,{\h}) node[right,yshift=0mm] {$s=1+\beta$};
  \draw[domain=0:1,dashed,variable=\x,teal] plot (\x,-{\h}) node[right,yshift=0mm] {$s=-1-\beta$};


  \draw[dashed] (1,1) -- (0,1)  node[left] {$s=1$};
  \draw[dashed] (1,2) -- (0,2)  node[left] {$s=2$};
  \draw[dashed] (1,-1) -- (0,-1)  node[left] {$s=-1$};
  \node[circle,fill,inner sep=1.5pt,label=below:$\mathrm{L}^2$] at (0.5,0) {};
  \node[circle,fill,inner sep=1.5pt,label=below:$\mathrm{L}^r$] at (\a,0) {};
  \node[circle,fill,inner sep=1.5pt,label=above:${\mathrm{H}}^1$] at (0.5,1) {};
  \draw[circle,fill,inner sep=1pt] (0,0) node[below left] {$0$};
  \draw[circle,fill,inner sep=1pt] (1,0) node[below right] {$1$};
\end{tikzpicture}
\caption{Representation for the range of parameters $(s,\sfrac{1}{p})$ for Propositions~\ref{prop:BesovBesselPotentialMultiplierBoundary} and \ref{prop:BoundaryFunctionSpacesAbstract}}
\label{Fig:RegularityBoundayrLap}
\end{figure}
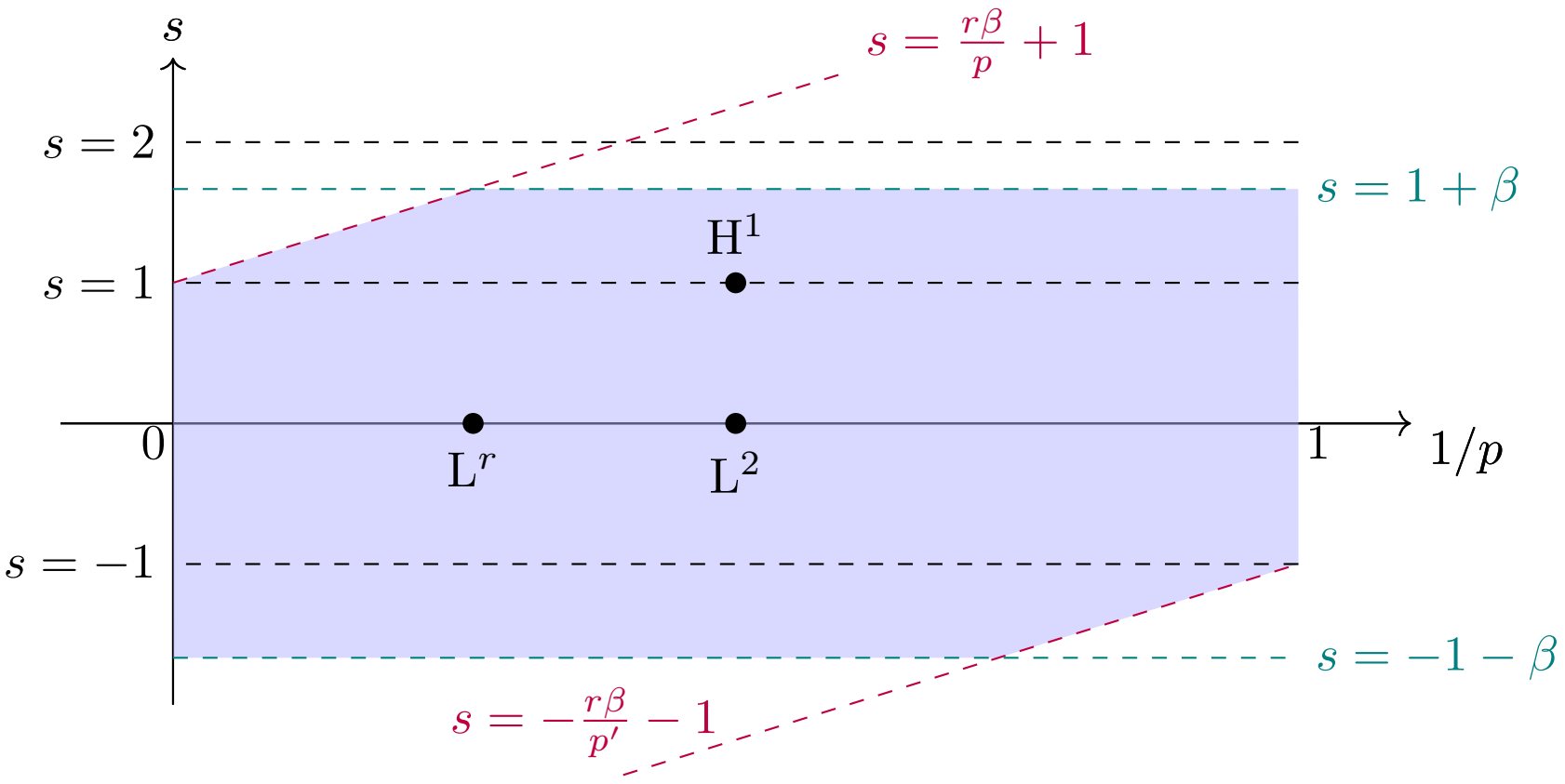

\begin{proposition}\label{prop:BoundaryFunctionSpacesAbstract}Let  $\Omega\subset \RR^n$ be a bounded $\C^1$ domain  with a connected $\mathcal{M}^{1+\beta,r}_{\W}(\epsilon)$-boundary, provided $r\in[1,\infty]$, $\beta\geqslant 0$ and $\epsilon>0$ sufficiently small.

\medbreak

\noindent Then, for all $1<p<\infty$ and $1\leqslant q\leqslant\infty$, for all $s\in(-(1+\beta),1+\beta)\cap(-\frac{r\beta}{p'}-1,\frac{r\beta}{p}+1)$ one has isomorphisms
\begin{align*}
(\I-\Delta_{\partial\Omega})^{s/2}\,&:\,\H^{s,p}(\partial\Omega)\longrightarrow\L^p(\partial\Omega),\\
   \text{ and }\quad (-\Delta_{\partial\Omega})^{s/2}\,&:\,\H^{s,p}_{\circ}(\partial\Omega)\longrightarrow\L^p_\circ(\partial\Omega);\\
(\I-\Delta_{\partial\Omega})^{s/2}\,&:\,\B^{s}_{p,q}(\partial\Omega)\longrightarrow\B^{0}_{p,q}(\partial\Omega),\\
   \text{ and }\quad (-\Delta_{\partial\Omega})^{s/2}\,&:\,\B^{s}_{p,q,\circ}(\partial\Omega)\longrightarrow\B^{0}_{p,q,\circ}(\partial\Omega).
\end{align*}
Furthermore, provided $\Omega$ has $\mathcal{M}^{1+\beta,p}_{\H}(\epsilon)$-boundary (\textit{resp.} $\mathcal{M}^{1+\beta,p,q}_{\B}(\epsilon)$-boundary for Besov spaces) then $s=1+\beta$ is allowed.
\end{proposition}

We now provide refinements on the trace theorem.

\begin{proposition}\label{prop:TraceThmMultiplierBoundary} Let  $\Omega\subset\RR^n$ be a bounded Lipschitz domain. Assume that, provided $\beta\geqslant0$, $r,q\in[1,\infty]$, $\Omega$ has $\mathcal{M}^{1+\beta,r,q}_{\B}(1)$-boundary. Then for all $p\in(1,\infty)$ and all $s\in(\frac{1}{p}, \frac{1+\min(r,p)\beta}{p}+1)$, the trace operator
\begin{align*}
    [\cdot]|_{\partial\Omega}\,:\,\B^{s}_{p,q}(\Omega),\H^{s,p}(\Omega)\longrightarrow\B^{s-1/p}_{p,q}(\partial\Omega).
\end{align*}
is well-defined bounded and onto, with an universal linear right bounded inverse $\E_{\partial\Omega}^{\beta,r}$ depending only on $\Omega$, $\beta$ and $r$, assuming $q=p$ in the case of Bessel potential spaces.

\noindent Furthermore, the result remains valid for $s=1+\beta+1/p$ whenever
\begin{itemize}
    \item  $p=q=r$ including the Bessel potential space; or 
    \item $p=r$ and $\beta\geqslant (n-1)/p$ and $q=1$; or 
    \item $p=r$ and $\beta > (n-1)/p$ and $1\leqslant q\leqslant \infty$.
\end{itemize}
\end{proposition}

\begin{proof} The proof of the trace theorem follows the usual lines, by localization rotations and traces on the half--space, thanks to the local description of the boundary Besov spaces \eqref{retractsBspqMultip} from Proposition~\ref{prop:BesovBesselPotentialMultiplierBoundary}. This is standard and left to the reader. It remains to show the existence of a linear right bounded inverse. Changing slightly the partition of unity, assume without loss of generality that $\sum_{j=1}^N \boldsymbol{\chi}_j^2 =1$ on $\partial\Omega$.

Let $\zeta\in\B^{s-1/p}_{p,q}(\partial\Omega)$, then we set
\begin{align*}
\E_{\partial\Omega}^{\beta,r}{\zeta} := \sum_{j=1}^N \boldsymbol{\chi}_j\R_j^{\ast}[ e^{-x_n(\I-\Delta')^{1/2}}\mathrm{S}_j^\ast[\chi_j\zeta]]\circ\boldsymbol{\Phi}_j^{-1}
\end{align*}
where  $\boldsymbol{\Phi}_j(x) :=(x',x_n+ \mathcal{T}\varphi_j(x',x_n/K_j))$, given by \eqref{eq:ExtOpMazya}--\eqref{eq:Phi}. Note that if $0<s<1$, since $\boldsymbol{\Phi}_j$ is a bi-Lipschitz diffeomorphism, it holds
\begin{align*}
    &\lVert\E_{\partial\Omega}^{\beta,r}{\zeta} \rVert_{\B^{s}_{p,q}(\Omega)}\\
    &\lesssim_{p,\Omega,s} \sum_{j=1}^N\lVert\R_j^{\ast}[ e^{-x_n(\I-\Delta')^{1/2}}\mathrm{S}_j^\ast[\chi_j\zeta]]\circ\boldsymbol{\Phi}_j^{-1} \rVert_{\B^{s}_{p,q}(\Omega)}\\
    &\lesssim_{p,\Omega,s} \sup_{\ell} (1+\lVert\nabla \mathcal{T}\varphi_\ell\rVert_{\L^\infty(\RR^n_+)})\sum_{j=1}^N\lVert[ e^{-x_n(\I-\Delta')^{1/2}}\mathrm{S}_j^\ast[\chi_j\zeta]] \rVert_{\B^{s}_{p,q}(\RR^n_+)}\\
    &\lesssim_{p,\Omega,s} \sup_{\ell} (1+\lVert \nabla'\varphi_\ell\rVert_{\L^\infty(\RR^{n-1})})\sum_{j=1}^N\lVert[ e^{-x_n(\I-\Delta')^{1/2}}\mathrm{S}_j^\ast[\chi_j\zeta]] \rVert_{\B^{s}_{p,q}(\RR^n_+)}\\
    &\lesssim_{p,\Omega,s} \sup_{\ell} (1+\lVert\nabla'\varphi_\ell\rVert_{\L^\infty(\RR^{n-1})})\sum_{j=1}^N\lVert\mathrm{S}_j^\ast[\chi_j\zeta]] \rVert_{\B^{s-1/p}_{p,q}(\RR^{n-1})}
\end{align*}
where we used the mapping property $e^{-x_n(\I-\Delta')^{1/2}}\,:\,\B^{s-1/p}_{p,q}(\RR^{n-1})\longrightarrow\B^{s}_{p,q}(\RR^{n}_+)\cap\H^{s,p}(\RR^{n}_+)$, with $q=p$ for the second target space. If $s\in(1/p,1)$, by \eqref{retractsBspqMultip} for $s-1/p>0$,
\begin{align*}
    &\lVert\E_{\partial\Omega}^{\beta,r}{\zeta} \rVert_{\B^{s}_{p,q}(\Omega)}\\&\lesssim_{p,\Omega,s} \sup_{\ell} (1+\lVert\nabla'\varphi_\ell\rVert_{\L^\infty(\RR^{n-1})})\lVert\zeta\rVert_{\B^{s-1/p}_{p,q}(\partial\Omega)}.
\end{align*}
For $-\min(r,p')\beta/p'+1/p<s<0$, the adjoint of the pullback by $\boldsymbol{\Phi}_j^{-1}$ is given by $v\longmapsto|\det\nabla\boldsymbol{\Phi}_j|(v\circ\boldsymbol{\Phi}_j)$ on the supported space $\B^{-s}_{p',q',0}$. By Theorem~\ref{thm:LiftTraceMultiplier} and Proposition~\ref{prop:embeddingmultipliers}, the Jacobian acts by multiplication at order $-s$. Hence the preceding estimate follows by duality, using the chain rule for positive orders above one, and by interpolation for $s=0$. Now if $-\min(r,p')\beta/p'+1/p<s<1/p$, by \eqref{retractsBspqMultip} for $s-1/p<0$,
\begin{align*}
    &\lVert\E_{\partial\Omega}^{\beta,r}{\zeta} \rVert_{\B^{s}_{p,q}(\Omega)}\\ &\lesssim_{p,\Omega,s} \sup_{\ell} (1+\lVert\nabla'\varphi_\ell\rVert_{\L^\infty(\RR^{n-1})})\lVert \sqrt{{\mathsf{g}}_\ell}^{-1}\rVert_{\mathcal{M}^{1+\beta,r,q}_{\B,\tt or}(\mathcal{V}_\ell)} \cdot\sum_{j=1}^N\lVert \sqrt{{\mathsf{g}}_j}\mathrm{S}_j^\ast[\chi_j\zeta]] \rVert_{\B^{s-1/p}_{p,q}(\RR^{n-1})}\\
    &\lesssim_{p,\Omega,s}\lVert\zeta\rVert_{\B^{s-1/p}_{p,q}(\partial\Omega)}.
\end{align*}
The case $s=1/p$ is obtained by real interpolation

Now, for $s\geqslant1$, one obtains
\begin{align*}
    &\lVert\E_{\partial\Omega}^{\beta,r}{\zeta} \rVert_{\B^{s}_{p,q}(\Omega)}\\
    &\lesssim_{p,\Omega,s}\lVert\E_{\partial\Omega}^{\beta,r}{\zeta} \rVert_{\B^{s-1}_{p,q}(\Omega)} + \lVert \nabla \E_{\partial\Omega}^{\beta,r}{\zeta} \rVert_{\B^{s-1}_{p,q}(\Omega)} \\
    &\lesssim_{p,\Omega,s} \sum_{j=1}^N\lVert\R_j^{\ast}[ e^{-x_n(\I-\Delta')^{1/2}}\mathrm{S}_j^\ast[\chi_j\zeta]]\circ\boldsymbol{\Phi}_j^{-1} \rVert_{\B^{s-1}_{p,q}(\Omega)} + \lVert \nabla \R_j^{\ast}[ e^{-x_n(\I-\Delta')^{1/2}}\mathrm{S}_j^\ast[\chi_j\zeta]]\circ\boldsymbol{\Phi}_j^{-1} \rVert_{\B^{s-1}_{p,q}(\Omega)} \\
    &\lesssim_{p,\Omega,s} \sum_{j=1}^N\lVert[ e^{-x_n(\I-\Delta')^{1/2}}\mathrm{S}_j^\ast[\chi_j\zeta]] \rVert_{\B^{s-1}_{p,q}(\RR^n_+)} + \lVert  (\nabla(\boldsymbol{\Phi}_j)^{-1})\circ\boldsymbol{\Phi}_j \nabla [ e^{-x_n(\I-\Delta')^{1/2}}\mathrm{S}_j^\ast[\chi_j\zeta]] \rVert_{\B^{s-1}_{p,q}(\RR^{n}_+)}.
\end{align*}
Thus by Theorem~\ref{thm:LiftTraceMultiplier}, or Lemma~\ref{lem:SmoothinOPMaSh} resorting on \eqref{eq:MultiplierAlgebraUnif}--\eqref{eq:MultiplierAlgebraUnifNorm},
\begin{align*}
    &\lesssim_{p,\Omega,s}\sup_{\ell\in\llb1,N\rrb}(1+ \lVert (\nabla(\boldsymbol{\Phi}_\ell)^{-1})\circ\boldsymbol{\Phi}_\ell\rVert_{\mathcal{M}_{\B, \tt or}^{s-1,p,q}(\RR^{n}_+)}) \sum_{j=1}^N\lVert[ e^{-x_n(\I-\Delta')^{1/2}}\mathrm{S}_j^\ast[\chi_j\zeta]] \rVert_{\B^{s}_{p,q}(\RR^n_+)} \\
    &\lesssim_{p,\Omega,s}\sup_{\ell\in\llb1,N\rrb}(1+ \lVert (\nabla\boldsymbol{\Phi}_\ell)^{-1}\rVert_{\mathcal{M}_{\B, \tt or}^{s-1,p,q}(\RR^{n}_+)}) \sum_{j=1}^N\lVert[ e^{-x_n(\I-\Delta')^{1/2}}\mathrm{S}_j^\ast[\chi_j\zeta]] \rVert_{\B^{s}_{p,q}(\RR^n_+)} \\
    &\lesssim_{p,\Omega,s}\sup_{\ell\in\llb1,N\rrb}C_{\lVert \varphi_\ell\rVert_{\mathcal{M}_\B^{1+\beta,r,q}(\RR^{n-1})}} \sum_{j=1}^N\lVert[ \mathrm{S}_j^\ast[\chi_j\zeta]] \rVert_{\B^{s-1/p}_{p,q}(\RR^{n-1})} \\
    &\lesssim_{p,\Omega,s}\sup_{\ell\in\llb1,N\rrb}C_{\lVert \varphi_\ell\rVert_{\mathcal{M}_\B^{1+\beta,r,q}(\RR^{n-1})}} \lVert\zeta\rVert_{\B^{s-1/p}_{p,q}(\partial\Omega)}.
\end{align*}
Again, we concluded applying \eqref{retractsBspqMultip}.
\end{proof}

The proof above yields also the following result, due to the duality property of Besov--Sobolev multipliers.

\begin{corollary}\label{cor:BoundaryextOpBelow1/p}The operator $\E_{\partial\Omega}^{\beta,r}$ from Proposition~\ref{prop:TraceThmMultiplierBoundary} remains well-defined and bounded whenever $s\in(-\min(r,p')\beta/p'+1/p,1+(1+\min(r,p)\beta)/{p})$. Furthermore, the case $s=-\beta+1/p$ remains valid whenever $r=p'$, with $\mathcal{M}^{1+\beta,r,q'}_{\B}(1)$-boundary.
\end{corollary}

\subsection{From classical to regularized Hanzawa transform}\label{sec:Hanzawa}

We aim to describe the changes of variables mapping the reference domain $\Omega^\ast$ onto the evolving domain $\Omega_{\eta(\cdot)}$, with the aim of reformulating system \eqref{eq:FSIFullMainThmIntro} as a fixed-point problem on $\Omega^\ast$. We assume that, at least $\eta\in \L^{\infty}(0,T;\W^{1,\infty}(\partial\Omega^\ast))$. For simplicity of presentation, we will omit temporarily the reference too the variable $t\geqslant 0$, and just discuss the case of $\eta\in\W^{1,\infty}(\partial\Omega^\ast)$.

\medbreak

We consider $\Omega^\ast\subset\RR^n$, $n\geqslant 2$, a bounded Lipschitz domain with connected boundary and outer unit normal $\nn$.

\medbreak

\noindent Let $p,q\in[1,\infty]$ and $\tau\geqslant 0$. We assume that $\Omega^\ast$ has a $\C^{1,1}$ \emph{and} $\widetilde{\mathcal{M}}_{\X}^{2+\tau,p}(1)$-boundary, so that after localization and extension of the charts from $\mathcal{U}_j\cap\partial\Omega$, retaining the notations introduced  in Sections~\ref{sec:para} and \ref{sec:LapSpaceshypersurfaces}, up to localization
\begin{align*}
    \nn\circ\mathrm{S}_j \in \mathcal{M}_{\X,\tt or}^{\tau,p}(\RR^{n-1}),
\end{align*}
as well as
\begin{align*}
    \nabla' (\nn\circ\mathrm{S}_j)\in\mathcal{M}_{\X,\tt or}^{\tau,p}(\RR^{n-1}),
\end{align*}
where $\X\in\{ \B^{\cdot}_{\cdot,q},\,\H^{\cdot,\cdot},\,\W^{\cdot,\cdot}\}$ (i.e. $\X^{s,p}\in\{ \B^{s}_{p,q},\,\H^{s,p},\,\W^{s,p}\}$).

Since the boundary of $\Omega^\ast$ has a $\C^{1,1}$ regularity, there exists $L>0$ small enough such that any $x\in\RR^n$ satisfying
\begin{align*}
    \d(x,\partial\Omega^\ast)<2L
\end{align*}
admits a unique closest point on $\partial\Omega^\ast$.
We set
\begin{align*}
    \mathcal{N}_\rho:=\{x\in\RR^n:\d(x,\partial\Omega^\ast)<\rho\},\qquad \text{provided }0<\rho\leqslant 2 L.
\end{align*}
A neighbourhood of this form is called a \emph{tubular neighbourhood} of $\partial\Omega^\ast$. Up to reduce the size of $L$ if necessary, we also require this neighbourhood to be covered by the fixed two sided coordinate neighbourhoods, i.e., we can assume
\begin{align*}
    \mathcal{N}_{2L} \subset \bigcup_{j=1}^N \mathcal{U}_j.
\end{align*}

For $x\in\mathcal{N}_L$, we define the local projection to the nearest point on $\partial\Omega^\ast$ to be
\begin{align*}
    \mathbf{p}(x):= \underset{y\in\partial\Omega^\ast}{\mathrm{argmin}}\, |x-y|,
\end{align*}
and define the signed distance
\begin{align*}
    \mathfrak{d}(x):=\left\{\begin{array}{ll}
        -\d(x,\partial\Omega^\ast), & x\in\Omega^\ast, \\
         0, &x\in\partial\Omega^\ast,\\
         \d(x,\partial\Omega^\ast), & x\in \RR^n\setminus \overline{\Omega^\ast}.
    \end{array}\right.
\end{align*}
Therefore, every $x\in\mathcal{N}_L$ has the unique representation
\begin{align*}
    x=\mathbf{p}(x)+\mathfrak{d}(x)\nn(\mathbf{p}(x)).
\end{align*}
Now, if $\eta\,:\,[0,T)\times\partial\Omega^\ast\longrightarrow\RR$ is such that
\begin{align*}
    \sup_{t\in(0,T)}\lVert \eta(t)\rVert_{\L^\infty(\partial\Omega^\ast)}<L,
\end{align*}
so that, one has the following description for any $t\in[0,T)$
\begin{align*}
    \partial\Omega_{\eta}=\{ y+\eta(y)\nn(y),\,y\in\partial\Omega^\ast\}
\end{align*}
with the interior domain description
\begin{align*}
    \Omega_{\eta}=(\Omega^\ast\setminus\mathcal{N}_{L})\cup\{ x\in\mathcal{N}_L:\mathfrak{d}(x)<\eta(\mathbf{p}(x))\}.
\end{align*}
\begin{figure}[H]
\centering
\begin{tikzpicture}[scale=2]
    \definecolor{GreenTube}{RGB}{165,200,110}
  \def\courbeReference{
    (4.5,-0.5) .. controls (4,0) and (4.5,0.2) .. (4.5,0.2) .. controls (4.7,0.3) and (4.7,0.3) .. (4.7,0.3) .. controls (4.8,0.4) and (4.9,0.3) .. (5.1,0.2) .. controls (5.3,-0.3) and (5.5,0.3) .. (6.5,0) .. controls (6.8,-0.2) and (6.5,-0.9) .. (4.5,-0.5) -- cycle}

  \draw[  draw=GreenTube!22!white, line width=6.5mm, line cap=round, line join=round] \courbeReference;

  \draw[thick,<->] (4.5,0.5) -- (4.5,-0.5) -- (6.8,-0.5);
  \node at (4.5,0.6) {$\RR$};
  \node at (7.1,-0.5) {$\RR^{n-1}$};

  \draw[blue,dashed] \courbeReference;

  \draw[red] plot[smooth cycle,tension=0.85] coordinates { (4.5,0.2) (4.72,0.16) (4.95,0.42) (5.3,0.1)
    (5.55,-0.04) (5.78,0.21) (6.5,0) (6.72,-0.22) (6.3,-0.5) (5.95,-0.47) (5.65,-0.68) (5.30,-0.48) (4.90,-0.65) (4.55,-0.48) (4.25,-0.18)};

  \node at (5.4,-0.25) {
    \textcolor{blue}{$\Omega^\ast$}
    $\rightsquigarrow$
    \textcolor{red}{$\Omega_{\eta(\cdot)}$}
  };
  \node[red] at (5.5,0.4) {$\eta$};
  \node[GreenTube] at (6.8,0.32) {$\mathcal{N}_L$};
\end{tikzpicture}
\caption{Tubular neighbourhood.}
\label{fig:3}
\end{figure}
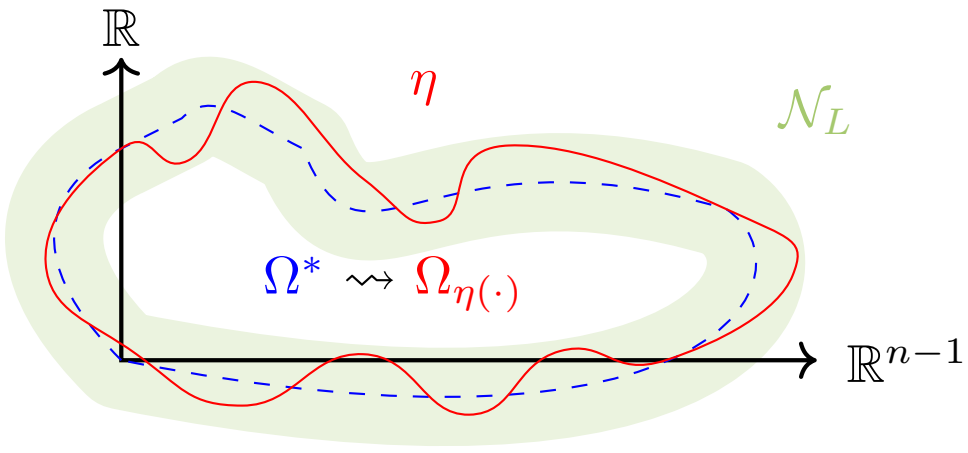
From this point can define, provided $\widetilde{\chi}\in\Ccinfty(-L,L)$ with $\widetilde{\chi}|_{(-L/2,L/2)}=1$, for any $x\in\RR^n$,
\begin{align}
    \boldsymbol{\Psi}^{\mathrm{cl}}_{\eta}(x):=\left\{\begin{array}{ll}
         \mathbf{p}(x)+\big[\mathfrak{d}(x)+\widetilde{\chi}(\mathfrak{d}(x))\eta(\mathbf{p}(x))\big]\nn(\mathbf{p}(x)),&x\in\mathcal{N}_{L};  \\
         x,& x\notin\mathcal{N}_{L}
    \end{array}\right.,\label{eq:ClassicalHanzawa}
\end{align}
with
\begin{align*}
    \varphi_{\eta}(x) := \boldsymbol{\Psi}^{\mathrm{cl}}_{\eta}|_{\partial\Omega^\ast}(x) = x+\eta(x)\nn(x),\qquad\forall x\in\partial\Omega^\ast.
\end{align*}
Provided $\lVert \eta\rVert_{\L^\infty(\partial\Omega^\ast)}\lVert \widetilde{\chi}'\rVert_{\L^\infty(-L,L)}<1$, one can check, and it is standard and well-known, that $\boldsymbol{\Psi}^{\mathrm{cl}}_{\eta}$ is at least a (global) bi-Lipschitz transformation (even a $\C^{1,1}$-diffeomorphism) satisfying
\begin{align*}
    \boldsymbol{\Psi}^{\mathrm{cl}}_{\eta}(\Omega^\ast)=\Omega_{\eta}
\end{align*}
and that its inverse preserves normal fivers and is locally given for $x\in\mathcal{N}_L$ by
\begin{align*}
    (\boldsymbol{\Psi}^{\mathrm{cl}}_{\eta}){}^{-1}(x)= \mathbf{p}(x)+r_x\nn(\mathbf{p}(x))
\end{align*}
where $-L<r_x<L$ is the unique solution to the equation
\begin{align*}
    r_x+\widetilde{\chi}(r_x)\eta(\mathbf{p}(x))=\mathfrak{d}(x).
\end{align*}
and the inverse is given by the identity otherwise. The transformation from $\Omega$ to $\Omega_\eta$ given by \eqref{eq:ClassicalHanzawa} is called the \emph{(classical) Hanzawa Transform}.

This construction is now very well-known and investigated, especially for $\C^{k,1}$ reference domains with $k \geqslant 1$, possibly large enough, possibly with $\W^{m,p}$ estimates. Notice that here due to the $\widetilde{\mathcal{M}}^{2+\tau,p}_{\X}(1)$-regularity of $\partial\Omega^\ast$, from the formulas
\begin{align*}
    \nabla\mathfrak{d} = \nn\circ\mathbf{p},\quad\text{ and }\quad\nabla\mathbf{p}= \mathbf{I}_n- (\nn\circ\mathbf{p})\otimes (\nn\circ\mathbf{p})-\mathfrak{d}\nabla(\nn\circ\mathbf{p})
\end{align*}
it is straightforward to check by the Leibniz rule and by induction that
\begin{align*}
    &\mathfrak{d} \in\C^{1,1}\cap{\mathcal{M}}_{\X}^{2+\tau,p}(\mathcal{N}_L),\quad \mathbf{p} \in\W^{1,\infty}\cap{\mathcal{M}}_{\X}^{1+\tau,p}(\mathcal{N}_L),\\
    &\quad\text{ and }\quad\nabla \mathfrak{d}=\nn\circ\mathbf{p}\in\W^{1,\infty}\cap{\mathcal{M}}_{\X}^{1+\tau,p}\cap{\mathcal{M}}_{\X, \tt or}^{1+\tau,p}(\mathcal{N}_L).
\end{align*}

This implies directly the following result.

\begin{proposition}[Classical Hanzawa Transform] Let $ s\geqslant 0$, $\tau\geqslant0$, $s\leqslant 1+ \tau $, $1<p< \infty$, $1\leqslant q\leqslant \infty$, and assume that $\Omega^\ast$ is a bounded $\C^{1,1}\cap \widetilde{\mathcal{M}}_\X^{2+\tau,p}(1)$-domain of $\RR^n$ with connected boundary. Assume $\Omega^\ast$ is given a tubular neighbourhood $\mathcal{N}_{2L}$ of radius $L>0$ and set $\hat{\Omega}_L:={\Omega^\ast}\cup\mathcal{N}_L$. Let $\eta,\zeta\in \L^\infty([0,T);\C^0(\partial\Omega^\ast;\RR))$, $0<T\leqslant \infty$, such that for any $0\leqslant t <T$, $\eta(t)$, $\zeta(t)\in\W^{1,\infty}\cap\X^{s,p}(\partial\Omega^\ast)$ where $\X^{s,p}\in\{\B^{s}_{p,q},\H^{s,p},\W^{s,p}\}$, assuming $s>0$ if $\X^{s,p}=\B^{s}_{p,q}$. Then the classical Hanzawa Transform given by \eqref{eq:ClassicalHanzawa} satisfies the estimate
\begin{align*}
    \lVert \boldsymbol{\Psi}^{\mathrm{cl}}_{\eta} -\boldsymbol{\Psi}^{\mathrm{cl}}_{\zeta} \rVert_{\X^{s,p}(\hat{\Omega}_L)} &\lesssim_{p,\tau,s,L}^{\Omega^\ast} \lVert {\eta} -\zeta\rVert_{\X^{s,p}(\partial\Omega^\ast)}.
\end{align*}
Furthermore, provided that for $\xi\in\{\eta,\zeta\}$ one has $\lVert \xi\rVert_{\L^\infty(0,T;\L^{\infty}(\partial\Omega^\ast))}<L$ and \[
    \max_{\xi\in\{\eta,\zeta\}}\lVert \xi\rVert_{\L^\infty(0,T;\L^{\infty}(\partial\Omega^\ast))}\lVert \widetilde{\chi}'\rVert_{\L^\infty(\RR)}=:1-\kappa<1,
\] it holds that $\boldsymbol{\Psi}^{\mathrm{cl}}_{\xi}$ is a bi-Lipschitz diffeomorphism  of $\hat{\Omega}_L$, which also maps $\Omega^\ast$ to $\Omega_\xi$, mapping $\partial\Omega^\ast$ to $\partial\Omega_\xi$, with the estimates
\begin{align*}
    \lVert (\boldsymbol{\Psi}^{\mathrm{cl}}_{\eta})^{-1} -(\boldsymbol{\Psi}^{\mathrm{cl}}_{\zeta})^{-1}\rVert_{\X^{s,p}(\hat{\Omega}_L)} &\lesssim_{p,\tau,s,L}^{\Omega^\ast,\kappa} \lVert {\eta}-\zeta \rVert_{\X^{s,p}(\partial\Omega^\ast)}\\
    &\qquad + (1+\lVert \eta\rVert_{\X^{s,p}(\partial\Omega^\ast)}+\lVert \zeta\rVert_{\X^{s,p}(\partial\Omega^\ast)})\lVert {\eta}-\zeta \rVert_{\L^\infty(\partial\Omega^\ast)}.
\end{align*}
\end{proposition}

\medbreak

However, since we are concerned with trace theory and sharper regularity on the reference geometry, one has to deal more properly with the loss of $1/p$ derivatives. Relying on the assumed multiplier smoothness of the boundary $\partial\Omega^\ast$, we introduce a proper regularized version of \eqref{eq:ClassicalHanzawa}.

\medbreak

The core idea is to rely on the extension procedure as given by \eqref{eq:Phi}--\eqref{J} and Theorem~\ref{thm:LiftTraceMultiplier}  and Lemma~\ref{lem:SmoothinOPMaSh}. We set $z_j(x):={\boldsymbol{\Phi}}_j^{-1}(\mathrm{R}_jx)$ for $x\in\mathcal{U}_j$ and ${\boldsymbol{\Phi}}_j(x)=(x',x_n+\mathcal{T}\varphi_j(x',\frac{x_n}{K_j}))$, recalling that one assumed without loss of generality $\varphi_j(0)=0$ and $\nabla'\varphi_j(0)=0$. Let  $r_0 \leqslant L/128$ due to the boundary regularity, up to increase the number of charts, one can  assume for $0<r\leqslant r_0$,
\begin{itemize}
    \item $\supp(\varphi_j)\subseteq\B_{32r}(0')$;
    \item $\lVert \varphi_j\rVert_{\L^\infty(\RR^{n-1})}=\lVert \varphi_j\rVert_{\L^\infty(\B_{32r}(0'))}\lesssim_{n,\Omega^\ast} \frac{r^2}{L}$;
    \item $\lVert \nabla'\varphi_j\rVert_{\L^\infty(\RR^{n-1})}=\lVert \nabla'\varphi_j\rVert_{\L^\infty(\B_{32r}(0'))}\lesssim_{n,\Omega^\ast} \frac{r}{L}$;
    \item $\lVert \D\mathrm{S}_j\rVert_{\L^\infty(\mathcal{V}_{j,\partial})}\lesssim_{n,\Omega^\ast} 1$ and $\lVert \nabla (\mathrm{S}_j^\ast \nn)\rVert_{\L^\infty(\mathcal{V}_{j,\partial})}\lesssim_{n,\Omega^\ast} \frac{1}{L}$.
\end{itemize}
where we also emphasize on the underlying choice of charts
\begin{align*}
    \mathcal{U}_j:=\R_j^{-1}(\B_{16r}(0')\times(-7L/4,7L/4)),\text{ as well as } \mathcal{V}_{j,\partial}=\B_{16r}(0') \qquad 1\leqslant j\leqslant N.
\end{align*}

For $\kappa\in\Ccinfty(\B_1(0))\subset \Ccinfty(\RR^n)$ such that $\int_{\RR^{n}}\kappa =1$, we define
\begin{align*}
    \varrho:= \mathbf{1}_{\mathcal{N}_{L/2}}\ast \kappa_{L/8}
\end{align*}
where $ \kappa_t = t^{-n}\kappa(\cdot/t)$, $t>0$, so that
\begin{align*}
    \varrho|_{\mathcal{N}_{3L/8}} =1,\quad \supp( \varrho)\subseteq \mathcal{N}_{3L/4},\quad\text{ and }\quad \lVert \nabla \varrho\rVert_{\L^\infty(\RR^n)}\lesssim_{\kappa} \frac{1}{L}.
\end{align*}
Considering $\boldsymbol{\omega}\in\Ccinfty(\B_8(0'))\subset\Ccinfty(\RR^{n-1})$, $\theta\in\Ccinfty(\B_{12}(0'))\subset\Ccinfty(\RR^{n-1})$ and $\vartheta\in\Ccinfty(-3/2,\allowbreak 3/2)$ such that
\begin{align*}
    \boldsymbol{\omega}|_{\B_4(0')}=1,\quad \theta|_{\B_8(0')}=1,\quad\text{ and }\quad\vartheta|_{[-1,1]} =1.
\end{align*}
One can then define
\begin{align}
    \rho_j(x):= \varrho(x)\frac{\boldsymbol{\omega}(r^{-1}(\R_j x)')\vartheta(L^{-1}(\R_j x)_n)}{\sum_{k=1}^N \boldsymbol{\omega}(r^{-1}(\R_k x)')\vartheta(L^{-1}(\R_k x)_n)},\label{eq:RegularizedHanzawaLocalisers}
\end{align}
which is well-defined with the quotient extended by zero off $\mathcal{N}_{3L/4}$, since 
\begin{align*}
    \sum_{k=1}^N \boldsymbol{\omega}(r^{-1}(\R_k x)')\vartheta(L^{-1}(\R_k x)_n) \geqslant 1,\text{ for all }x\in\mathcal{N}_{3L/4}\supseteq\supp(\varrho).
\end{align*}
More precisely, one has $\rho_j\in\Ccinfty(\mathcal{U}_j)$ for all $1\leqslant j \leqslant N$, with $\sum_{k=1}^N\rho_k =\varrho$ on $\mathcal{N}_{3L/4}$. Now, the quantity $\max_{1\leqslant j\leqslant N}|J_j|:= \max_{1\leqslant j\leqslant N}|\{ k\in\llb 1,N\rrb:\mathcal{U}_k\cap\mathcal{U}_j\neq\emptyset \}|$ which can be checked to be bounded by a constant $j_0>0$ independent of $r$, with
\begin{align}
    k\in J_j \text{ if and only if }j\in J_k\text{, in which case we write }j\sim k.\label{eq:equivalenceClassesIndexIntersecHanzawaRegularized}
\end{align}
Indeed, choose the centres to form a maximal $r$-separated family on $\partial\Omega^\ast$. The nearest point projection is uniformly Lipschitz on the smaller tube containing the charts for $r$ small. Projecting a point of intersection and the corresponding points on the two normal lines shows that the centres are at distance at most $Cr$. The bound follows by packing disjoint balls of radius $r/2$.
Consequently, for
\begin{align*}
    \mathfrak{n}_j:=\mathrm{Q}_j^\top \mathfrak{e}_n,\qquad 1\leqslant j \leqslant N,
\end{align*}
it holds successively 
\begin{align*}
    |(\mathrm{Q}_k\mathfrak{n}_j)'|\lesssim_{\Omega^\ast,n} \frac{r}{L}
\end{align*}
and differentiating  then estimating \eqref{eq:RegularizedHanzawaLocalisers}
\begin{align*}
    \sum_{j\sim k}[r\lVert (\mathrm{Q}_j\nabla\rho_k)'\rVert_{\L^\infty(\mathcal{U}_j)}+ L\lVert \partial_{\mathfrak{n}_j}\rho_k\rVert_{\L^\infty(\mathcal{U}_j)} ] \lesssim_{\Omega^\ast,n,j_0} 1,
\end{align*}
where the implicit constant is independent of $r$ in virtue of
\begin{align*}
    \big|\frac{1}{r}\nabla \boldsymbol{\omega}(r^{-1}(\mathrm{R}_kx)')\cdot( \mathrm{Q}_k\mathfrak{n}_j)\big|\lesssim_{\Omega^\ast,n} \frac{1}{L},\qquad \forall x\in\mathcal{U}_j,\quad j\sim k.
\end{align*}

Now, we can consider and introduce the following regularized version of
\begin{align}
 \boldsymbol{\Psi}_\eta(x)=x+\sum_{j=1}^N \rho_j(x)\mathcal{T}[\vartheta_j\mathrm{S}_j^\ast(\eta\nn)]\big(z_j'(x),z_{j,n}(x)/M_j\big),\label{eq:RegularizedHanzawa}
\end{align}
where $M_j>0$ will be determined \textit{a posteriori} in \eqref{eq:RegularizedHanzawaScalingLocalDiffeo}.

One can first notice that, by the trace theorem for multipliers Theorem~\ref{thm:LiftTraceMultiplier} and Lemma~\ref{lem:SmoothinOPMaSh}, due the choice of localizing cut-offs $\rho_j$ and $\theta$ it holds
\begin{align*}
    \boldsymbol{\Psi}_\eta(x) = x+\eta(x)\nn(x)=\varphi_\eta(x),\qquad x\in\partial\Omega^\ast.
\end{align*}
It also holds by construction
\begin{align*}
    \boldsymbol{\Psi}_\eta|_{\RR^n\setminus\mathcal{N}_{3L/4}}=\mathrm{Id},\quad\text{ with }\quad\lVert \boldsymbol{\Psi}_\eta-\mathrm{Id}\rVert_{\L^\infty(\RR^n)} = \lVert \eta\rVert_{\L^\infty(\partial\Omega^\ast)}.
\end{align*}
Now, we want to uniformly estimate the jacobian of the regularized transformation and treat its invertibility. To do so we introduce the partial dilation matrix
\begin{align*}
    \mathfrak{D}_{r}=\begin{bmatrix}\frac{L}{r}\mathbf{I}_{n-1}& {0}\\ 0 & 1\end{bmatrix}.
\end{align*}
One can compute for $x\in\RR^n$, provided $\boldsymbol{\pi}_{n-1}\,:\,\RR^{n}\longrightarrow \RR^{n-1}$ is the canonical projection onto $n-1$ first coordinates,
\begin{align}
    \nabla  \boldsymbol{\Psi}_\eta(x)-\mathbf{I}_{n} &= \sum_{j=1}^N \mathcal{T}[\vartheta_j\mathrm{S}_j^\ast(\eta\nn)]\big(z_j'(x),z_{j,n}(x)/M_j\big)\otimes \nabla \rho_j(x)\nonumber\\
    &\qquad+\sum_{j=1}^N \rho_j(x)[\nabla'\mathcal{T}\vartheta_j\mathrm{S}_j^\ast(\eta\nn)]\big(z_j'(x),z_{j,n}(x)/M_j\big) \boldsymbol{\pi}_{n-1}\mathrm{Q}_j \nonumber \\
    &\qquad+\sum_{j=1}^N \frac{\rho_j(x)}{M_j}[\partial_{x_n}\mathcal{T}\vartheta_j\mathrm{S}_j^\ast(\eta\nn)]\big(z_j'(x),z_{j,n}(x)/M_j\big) \otimes \nabla z_{j,n}(x).\label{eq:RegularizedHanzawaGradient}
\end{align}
For $j\sim k$, see \eqref{eq:equivalenceClassesIndexIntersecHanzawaRegularized}, it holds
\begin{align*}
    \lVert \vartheta_j\mathrm{S}_j^\ast(\eta\nn)\rVert_{\L^\infty(\RR^{n-1})} \leqslant \lVert \eta\rVert_{\L^\infty(\partial\Omega^\ast)}, \qquad  \lVert (\mathrm{Q}_j \vartheta_k\mathrm{S}_k^\ast(\eta\nn))'\rVert_{\L^\infty(\RR^{n-1})} \lesssim_{\Omega^\ast,n} \frac{r}{L}\lVert \eta\rVert_{\L^\infty(\partial\Omega^\ast)},\\
    \lVert \nabla' (\mathrm{Q}_j \vartheta_k\mathrm{S}_k^\ast(\eta\nn))'\rVert_{\L^\infty(\RR^{n-1})} \lesssim_{\Omega^\ast,n} \frac{\lVert \eta\rVert_{\L^\infty(\partial\Omega^\ast)}+r\lVert \nabla_{\partial\Omega^\ast}\eta\rVert_{\L^\infty(\partial\Omega^\ast)}}{L},\\\lVert  \nabla' \vartheta_k\mathrm{S}_k^\ast(\eta\nn)\rVert_{\L^\infty(\RR^{n-1})} \lesssim_{\Omega^\ast,n} \frac{1}{r}\lVert \eta\rVert_{\L^\infty(\partial\Omega^\ast)}+\lVert \nabla_{\partial\Omega^\ast}\eta\rVert_{\L^\infty(\partial\Omega^\ast)}.
\end{align*}
By Lemma~\ref{lem:SmoothinOPMaSh}, it holds
\begin{align}
    &\lVert \mathfrak{D}_{r}\mathrm{Q}_j[\vartheta_k\mathrm{S}_k^\ast(\eta\nn)]\rVert_{\L^\infty(\RR^{n-1})} \lesssim_{\Omega^\ast,n}\lVert \eta\rVert_{\L^\infty(\partial\Omega^\ast)},\qquad\qquad \text{ and }\qquad\\
    &\lVert \mathfrak{D}_{r}\mathrm{Q}_j \nabla'\mathcal{T}[\vartheta_k\mathrm{S}_k^\ast(\eta\nn)]\rVert_{\L^\infty(\RR^{n})} +\lVert \mathfrak{D}_{r}\mathrm{Q}_j \partial_{x_n}\mathcal{T}[\vartheta_k\mathrm{S}_k^\ast(\eta\nn)]\rVert_{\L^\infty(\RR^{n})}\notag\\
    &\qquad \lesssim_{\Omega^\ast,n}\frac{1}{r}\lVert \eta\rVert_{\L^\infty(\partial\Omega^\ast)}+\lVert \nabla_{\partial\Omega^\ast}\eta\rVert_{\L^\infty(\partial\Omega^\ast)}
\end{align}
as well as
\begin{align}
    &|\boldsymbol{\pi}_{n-1}\mathrm{Q}_k\mathrm{Q}_j^\top\mathfrak{D}_r^{-1}| \lesssim_{n} \frac{r}{L},\notag\\
    &\quad \text{ and } \quad\lVert \mathfrak{D}_r^{-1}\mathrm{Q}_j\nabla z_{k,n}\Vert_{\L^\infty(\RR^n)} \leqslant\lVert \nabla z_{k,n}\Vert_{\L^\infty(\RR^n)}\leqslant 2\sqrt{1+\lVert\nabla'\varphi_k\rVert_{\L^\infty(\RR^{n-1})}^2}
\end{align}
according to Section~\ref{sec:para}. Now, if we conjugate  \eqref{eq:RegularizedHanzawaGradient} by $\mathfrak{D}_r\mathrm{Q}_j$, we can deduce there exists $C_0>0$ dependingonly on $\Omega^\ast$, $n$, and $L$, but independent of $r$, such that
\begin{align}
    &\max_{1\leqslant j \leqslant N} \lVert \mathfrak{D}_r\mathrm{Q}_j(\nabla \boldsymbol{\Psi}_\eta-\mathbf{I}_n)\mathrm{Q}_j^\top\mathfrak{D}_r^{-1}\rVert_{\L^\infty(\mathcal{U}_j)}\notag\\
    &\qquad \leqslant C_0 (\lVert \eta\rVert_{\L^\infty(\partial\Omega^\ast)}+r\lVert \nabla_{\partial\Omega^\ast}\eta\rVert_{\L^\infty(\partial\Omega^\ast)})\cdot\Big(\frac{1}{L}+\frac{1}{r}\max_{1\leqslant k\leqslant N } \frac{1}{M_k}\Big).\label{eq:ProtoEstimation JacobianHanzawaTransform}
\end{align}
Thus, one can set successively 
\begin{align*}
    c_0:= \min\Big\{ \frac{1}{4},\frac{r_0}{2L},\frac{1}{8C_0}\Big\}
\end{align*}
for $\mathfrak{M}\geqslant \lVert \nabla_{\partial\Omega^\ast}\eta\rVert_{\L^\infty(\partial\Omega^\ast)}$, setting
\begin{align}
    M_k:=8C_0(1+\mathfrak{M})\label{eq:RegularizedHanzawaScalingLocalDiffeo}
\end{align}
a given arbitrary bound and one chooses
\begin{align*}
    r=\frac{c_0 L}{1+\mathfrak{M}}.
\end{align*}
Hence, for $\eta$ such that
\begin{align*}
    \lVert \eta\rVert_{\L^\infty(\partial\Omega^\ast)} \leqslant c_0 L,\quad\text{ and }\quad\lVert \nabla_{\partial\Omega^\ast}\eta\rVert_{\L^\infty(\partial\Omega^\ast)}\leqslant \mathfrak{M},
\end{align*}
we can deduce that \eqref{eq:ProtoEstimation JacobianHanzawaTransform} becomes
\begin{align*}
      \max_{1\leqslant j \leqslant N} \lVert \mathfrak{D}_r\mathrm{Q}_j(\nabla \boldsymbol{\Psi}_\eta-\mathbf{I}_n)\mathrm{Q}_j^\top\mathfrak{D}_r^{-1}\rVert_{\L^\infty(\mathcal{U}_j)} \leqslant \frac{1}{2}.
\end{align*}
There the Jacobian of $\boldsymbol{\Psi}_\eta$ is uniformly invertible on each $\mathcal{U}_j$ with
\begin{align*}
    \Big(\frac{1}{2}\Big)^n\leqslant|\det (\nabla \boldsymbol{\Psi}_\eta(x))|\leqslant \Big(\frac{3}{2}\Big)^n, \qquad x\in\bigcup_{1\leqslant j\leqslant N}\mathcal{U}_j,
\end{align*}
and the preceding bound by $1/2$ in the conjugated coordinates yields local bi-Lipschitz continuity on each ball contained in a chart. Since the map coincides with the identity off a compact set, it is proper, hence a covering of $\RR^n$, and therefore one-to-one. The local bounds for the inverse are uniform and give the global bound by subdivision of line segments. Consequently $\boldsymbol{\Psi}_\eta$ is a bi-Lipschitz transformation of $\RR^n$, and we also have the uniform bounds
\begin{align*}
&\lVert \nabla \boldsymbol{\Psi}_\eta-\mathbf{I}_n\rVert_{\L^\infty(\RR^n)} \leqslant \frac{1+\mathfrak{M}}{4 c_0^2L} \lVert \eta\rVert_{\L^\infty(\partial\Omega^\ast)}+\frac{\lVert \nabla_{\partial\Omega^\ast}\eta\rVert_{\L^\infty(\partial\Omega^\ast)}}{4c_0},\\
\lVert (\nabla \boldsymbol{\Psi}_\eta)^{-1}-\mathbf{I}_n\rVert_{\L^\infty(\RR^n)}&=\lVert \nabla (\boldsymbol{\Psi}_\eta^{-1})-\mathbf{I}_n\rVert_{\L^\infty(\RR^n)} \leqslant \frac{1+\mathfrak{M}}{2c_0^2L} \lVert \eta\rVert_{\L^\infty(\partial\Omega^\ast)}+\frac{\lVert \nabla_{\partial\Omega^\ast}\eta\rVert_{\L^\infty(\partial\Omega^\ast)}}{2c_0}.
\end{align*}
And by linearity
\begin{align*}
    \lVert \nabla \boldsymbol{\Psi}_\eta-\nabla \boldsymbol{\Psi}_\zeta\rVert_{\L^\infty(\RR^n)} \leqslant \frac{1+\mathfrak{M}}{4 c_0^2L} \lVert \eta-\zeta\rVert_{\L^\infty(\partial\Omega^\ast)}+\frac{\lVert \nabla_{\partial\Omega^\ast}(\eta-\zeta)\rVert_{\L^\infty(\partial\Omega^\ast)}}{4c_0},\quad\text{ and }\\
    \lVert (\nabla \boldsymbol{\Psi}_\eta)^{-1}-(\nabla \boldsymbol{\Psi}_\zeta)^{-1}\rVert_{\L^\infty(\RR^n)} \leqslant \frac{1+\mathfrak{M}}{c_0^2L} \lVert \eta-\zeta\rVert_{\L^\infty(\partial\Omega^\ast)}+\frac{\lVert \nabla_{\partial\Omega^\ast}(\eta-\zeta)\rVert_{\L^\infty(\partial\Omega^\ast)}}{c_0}.
\end{align*}

Relying on the additional multiplier regularity assumptions of the boundary $\partial\Omega^\ast$ and also assumed for the normal displacement $\eta$, one obtains the following proposition follows by combining the bilateral lifting and trace estimates with the inversion and change-of-variables rules for Sobolev multipliers \cite[Sec.~8.7--8.9 and 9.4, Cor. 2.7.1 and 3.5.2]{MazyaShaposhnikova2009}, one obtains the following direct consequence.

\begin{proposition}[Regularized Hanzawa Transform]\label{prop:RegularizedHanzawa} Let $s_0\geqslant 0$, $\tau \geqslant0$, $1<p< \infty$, and assume that $\Omega^\ast$ is a bounded $\C^{1,1}\cap \widetilde{\mathcal{M}}_{\X_\partial}^{2+\tau,p}(1)$-domain of $\RR^n$ with connected boundary. Assume $\Omega^\ast$ is given a tubular neighbourhood $\mathcal{N}_{2L}$ of radius $L>0$ and set $\hat{\Omega}_L:={\Omega^\ast}\cup\mathcal{N}_L$. Let $\eta,\zeta\in \L^\infty([0,T);\C^0(\partial\Omega^\ast;\RR))$, $0<T\leqslant \infty$, such that or any $0\leqslant t <T$, $\eta(t)$, $\zeta(t)\in\W^{1,\infty}\cap\mathcal{M}^{1+s_0,p}_{\X_\partial}(\partial{\Omega}^\ast)\subset\mathcal{M}^{s_0,p}_{\X_\partial, \tt or}(\partial{\Omega}^\ast)$ where $(\X^{s,p}_\partial,\X^{s+1/p,p})\in\{(\B^{s}_{p,p},\H^{s+1/p,p}),(\B^{s}_{p,p},\W^{s+1/p,p})\}$. Assume that
\begin{align*}
    \max_{\xi\in\{\eta,\zeta\}} \lVert \xi\rVert_{\L^\infty(0,T;\L^\infty(\partial\Omega^\ast))}\leqslant c_0L,\quad\text{ and }\quad\max_{\xi\in\{\eta,\zeta\}} \lVert \nabla_{\partial\Omega^\ast}\xi\rVert_{\L^\infty(0,T;\L^\infty(\partial\Omega^\ast))}\leqslant \mathfrak{M}.
\end{align*}

Then the regularized Hanzawa Transform given by \eqref{eq:RegularizedHanzawa} is a bi-Lipschitz transformation of $\hat{\Omega}_L$, which maps $\Omega^\ast$ to $\Omega_{\xi}$, $\xi\in\{\eta,\zeta\}$, and that satisfies the estimates, for all $0< s\leqslant \min(\tau,s_0)$,
\begin{align*}
    \lVert \boldsymbol{\Psi}_{\eta} -\boldsymbol{\Psi}_{\zeta} \rVert_{\mathcal{M}^{s+1/p,p}_{\X, \tt or}(\hat{\Omega}_L)} &\lesssim_{p,\tau,s,L}^{\Omega^\ast,\mathfrak{M}} \lVert {\eta} -\zeta\rVert_{\mathcal{M}^{s,p}_{\X_\partial, \tt or}(\partial{\Omega}^\ast)},\\
    \lVert \nabla \boldsymbol{\Psi}_{\eta} - \nabla\boldsymbol{\Psi}_{\zeta} \rVert_{\mathcal{M}^{s+1/p,p}_{\X,\tt or}(\hat{\Omega}_L)}  &\lesssim_{p,\tau,s,L}^{\Omega^\ast,\mathfrak{M}} \lVert {\eta} -\zeta\rVert_{\mathcal{M}^{s,p}_{\X_\partial, \tt or}(\partial{\Omega}^\ast)}+\lVert \nabla_{\partial\Omega^\ast} {\eta} - \nabla_{\partial\Omega^\ast}\zeta\rVert_{\mathcal{M}^{s,p}_{\X_\partial,\tt or}(\partial{\Omega}^\ast)}\\
    \lVert (\nabla \boldsymbol{\Psi}_{\eta})^{-1} - (\nabla \boldsymbol{\Psi}_{\zeta})^{-1} \rVert_{\mathcal{M}^{s+1/p,p}_{\X,\tt or}(\hat{\Omega}_L)}  &\lesssim_{p,\tau,s,L}^{\Omega^\ast,\mathfrak{M}} \lVert {\eta} -\zeta\rVert_{\mathcal{M}^{s,p}_{\X_\partial, \tt or}(\partial{\Omega}^\ast)}+\lVert \nabla_{\partial\Omega^\ast} {\eta} - \nabla_{\partial\Omega^\ast}\zeta\rVert_{\mathcal{M}^{s,p}_{\X_\partial,\tt or}(\partial{\Omega}^\ast)}\\
    &\quad+\max_{\xi\in\{\eta,\zeta\}}\left(\lVert\xi\rVert_{\mathcal{M}^{s,p}_{\X_\partial, \tt or}(\partial{\Omega}^\ast)}+\lVert \nabla_{\partial\Omega^\ast} \xi\rVert_{\mathcal{M}^{s,p}_{\X_\partial,\tt or}(\partial{\Omega}^\ast)}\right)\\
    &\qquad\qquad \lVert \nabla \boldsymbol{\Psi}_{\eta} - \nabla\boldsymbol{\Psi}_{\zeta} \rVert_{\L^\infty(\hat{\Omega}_L)} .
\end{align*}
In the case of non-diagonal Besov spaces with $(\X^{s,p}_\partial,\X^{s+1/p,p})=(\B^{s}_{p,q},\B^{s+1/p}_{p,q})$, $1\leqslant q\leqslant \infty$, the result remains valid whenever
\begin{align*}
     \left[ s\geqslant\frac{n-1}{p} \text{ and }q=1\right]\text{ or }\left[ s>\frac{n-1}{p} \text{ and }1\leqslant q \leqslant\infty\right].
\end{align*}
\end{proposition}

\begin{remark}\begin{itemize}
    \item \textbf{Trace gain on curved reference boundaries.} The classical Hanzawa transform extends the scalar displacement along the normal fibres, with estimates at the same Besov order on the boundary and in the bulk~\cite[Eqs.~(2.9)--(2.12)]{BreitMensahSchwarzacherSu2023}. We lift the full displacement $\eta\nn$ in flattened charts and glue the local lifts. On a $\mathrm{C}^{1,1}$ reference boundary in the prescribed multiplier class, this transfers the $1/p$ trace gain to the Jacobian in multiplier norms.

    \item \textbf{Invertibility for bounded slopes.} One should notice that while $c_0$ and $L$ are determined by $\Omega^\ast$ the choice of $\mathfrak{M}$ is completely free and it can be chosen to be arbitrarily large if needed. For each fixed bound $\mathfrak{M}$ on $\lVert\nabla_{\partial\Omega^\ast}\eta\rVert_{\L^\infty(\partial\Omega^\ast)}$, a single choice of charts and normal dilations works for all displacements satisfying $\lVert\eta\rVert_{\L^\infty(\partial\Omega^\ast)}\leqslant c_0L$, with $c_0$ independent of $\mathfrak{M}$. The height condition is already classical. In the regularized construction of Abels and Wilke, the comparison with the classical map is controlled in $\C^1$ by the stronger norm $\lVert h\rVert_{\mathbb{E}_{1,T}}$~\cite[Eq.~(2.9) and Lem.~3.1]{AbelsWilke2013}.

    \item \textbf{Stability of the transformed coefficients at the lifted index.} Proposition~\ref{prop:RegularizedHanzawa} controls both $\nabla\Psi_\eta-\nabla\Psi_\zeta$ and $(\nabla\Psi_\eta)^{-1}-(\nabla\Psi_\zeta)^{-1}$ in $\mathcal{M}_{\X,\mathrm{or}}^{s+1/p,p}(\widehat{\Omega}_L)$. These are estimates for the coefficient differences on the common reference domain. The classical stability estimates are formulated for differences of the maps and their inverses~\cite[Eq.~(2.11)]{BreitMensahSchwarzacherSu2023}.

    \item \textbf{Trace lifting for non-diagonal Besov multipliers.} Theorem~\ref{thm:LiftTraceMultiplierNonDiagBesov} is what allows to cover the critical boundary index $s\geqslant (n-1)/p$ with $q=1$. 

    \item \textbf{Boundedness without restriction.}  Actually the estimates on $\boldsymbol{\Psi}_\eta$, $\boldsymbol{\Psi}_\zeta$, and $\nabla\boldsymbol{\Psi}_\eta$,$\nabla\boldsymbol{\Psi}_\zeta$ \textbf{do not} require for $\eta$ or $\zeta$ to be admissible, since $\eta\longmapsto \boldsymbol{\Psi}_{\eta}-\mathrm{Id}$ is linear and remains bounded over the whole considered Banach multiplier spaces without restrictions. The extra requirements, on uniform bounds for admissibility, are just here in order to ensure that we have diffeomorphisms.
\end{itemize}
\end{remark}

Thanks to Proposition~\ref{prop:SmallMultiplierdomainAlgebras}, \eqref{eq:MultiplierAlgebraUnif}--\eqref{eq:MultiplierAlgebraUnifNorm}, the boundedness of $\hat{\Omega}_L$, the compactness of $\partial\Omega^\ast$ and Theorem~\ref{thm:LiftTraceMultiplierNonDiagBesov}, one can specialize Proposition~\ref{prop:RegularizedHanzawa}  as
\begin{corollary}\label{cor:RegularizedHanzawaBesovsp1} Let $(n-1)/p\leqslant s\leqslant\tau $, $1<p< \infty$, and assume that $\Omega^\ast$ is a bounded ${\B}^{2+\tau}_{p,1}$-domain of $\RR^n$ with connected boundary. Assume $\Omega^\ast$ is given a tubular neighbourhood $\mathcal{N}_{2L}$ of radius $L>0$ and set $\hat{\Omega}_L:={\Omega^\ast}\cup\mathcal{N}_L$. Let $\eta,\zeta\in \L^\infty([0,T);\C^0(\partial\Omega^\ast;\RR))$, $0<T\leqslant \infty$, such that for almost every $0\leqslant t <T$, $\eta(t)$, $\zeta(t)\in\B^{s+1}_{p,1}(\partial{\Omega}^\ast)$. Assume that
\begin{align*}
    \max_{\xi\in\{\eta,\zeta\}} \lVert \xi\rVert_{\L^\infty(0,T;\L^\infty(\partial\Omega^\ast))}\leqslant c_0L,\quad\text{ and }\quad\max_{\xi\in\{\eta,\zeta\}} \lVert \nabla_{\partial\Omega^\ast}\xi\rVert_{\L^\infty(0,T;\L^\infty(\partial\Omega^\ast))}\leqslant \mathfrak{M}.
\end{align*}

Then the regularized Hanzawa Transform $\boldsymbol{\Psi}_\xi$ given by \eqref{eq:RegularizedHanzawa} is a bi-Lipschitz transformation of $\hat{\Omega}_L$, which maps $\Omega^\ast$ to $\Omega_{\xi}$, $\xi\in\{\eta,\zeta\}$, and that satisfies the estimates
\begin{align*}
    \lVert \boldsymbol{\Psi}_{\eta} -\boldsymbol{\Psi}_{\zeta} \rVert_{\B^{s+1/p}_{p,1}(\hat{\Omega}_L)} &\lesssim_{p,\tau,s,L}^{\Omega^\ast,\mathfrak{M}} \lVert {\eta} -\zeta\rVert_{\B^{s}_{p,1}(\partial{\Omega}^\ast)},\\
    \lVert \nabla \boldsymbol{\Psi}_{\eta} - \nabla\boldsymbol{\Psi}_{\zeta} \rVert_{\B^{s+1/p}_{p,1}(\hat{\Omega}_L)}  &\lesssim_{p,\tau,s,L}^{\Omega^\ast,\mathfrak{M}} \lVert {\eta} -\zeta\rVert_{\B^{s+1}_{p,1}(\partial{\Omega}^\ast)}\\
    \lVert (\nabla \boldsymbol{\Psi}_{\eta})^{-1} - (\nabla \boldsymbol{\Psi}_{\zeta})^{-1} \rVert_{\B^{s+1/p}_{p,1}(\hat{\Omega}_L)}  &\lesssim_{p,\tau,s,L}^{\Omega^\ast,\mathfrak{M}} \lVert {\eta} -\zeta\rVert_{\B^{s+1}_{p,1}(\partial{\Omega}^\ast)}\\
    &\qquad +\big(\max_{\xi\in\{\eta,\zeta\}}\,\lVert\xi\rVert_{\B^{s+1}_{p,1}(\partial{\Omega}^\ast)}\big)\lVert \nabla \boldsymbol{\Psi}_{\eta} - \nabla\boldsymbol{\Psi}_{\zeta} \rVert_{\L^\infty(\hat{\Omega}_L)} .
\end{align*}
\end{corollary}

\subsection{Function spaces on non-cylindrical time-space domains }\label{sec:noncylindricalfunctionspaces}

According to the previous subsection, one can define, following  e.g. \cite{BreitMensahSchwarzacherSu2026}, see also the reference therein, function spaces over non-cylindrical domains.

By non-cylindrical domains, we mean that if $I\subset\RR$ is an interval and $\Omega^\ast\subset\RR^n$, a bounded domain with $\C^{1,1}$-boundary, outward unit normal $\nn$, and  a given tubular neighbourhood $\mathcal{N}_{2L}$, $L>0$, for $ \eta\in\C^{0}_{ub}(I;\W^{1,\infty}(\partial\Omega^\ast))$ satisfying the assumptions of Proposition~\ref{prop:RegularizedHanzawa}, we define \emph{the non-cylindrical space-time domain}
\begin{align*}
    I\times\Omega_{\eta(\cdot)} := \bigcup_{t\in I} \{t\}\times\Omega_{\eta(t)} \subset\RR^{1+n}.
\end{align*}
\begin{definition}[Non-cylindrical function spaces] Consider a non-cylindrical space-time domain $I\times\Omega_{\eta(\cdot)}$. Let $\X^{s,p}\in\{\H^{s,p},\W^{s,p},\B^{s}_{p,q}\}$, where $1\leqslant p,q<\infty$\footnote{The cases $p=\infty$ or $q=\infty$ are not under consideration as they may encounter measurability issues (defined as such they may not coincide with the standard Bochner spaces otherwise) and are of no use for our purpose.} and $s\in\RR$.

\begin{enumerate}
    \item The  non-cylindrical Bochner Lebesgue space $\L^r(I;\X^{s,p}(\Omega_{\eta(\cdot)}))$,  $1\leqslant r\leqslant \infty$, is defined has the set of families $(v(t))_{t\in I}$, such that $v(t)\in\X^{s,p}(\Omega_{\eta(t)})$ for almost every $t\in I$, such that they are measurable in the sense that
    \begin{itemize}
        \item for every $J\times U\Subset I\times\Omega_{\eta(\cdot)}$, and any $\varphi\in\Ccinfty(U)$, $t\longmapsto \langle v(t),\varphi\rangle_{\Omega_{\eta(t)}}$ is (Lebesgue-)measurable,
    \end{itemize}
    and which satisfy
    \begin{align*}
        \lVert v\rVert_{\L^r(I;\X(\Omega_{\eta(\cdot)}))}:= \Big\lVert t\mapsto \lVert v(t)\rVert_{\X^{s,p}(\Omega_{\eta(t)})} \Big\rVert_{\L^r(I)}<\infty.
    \end{align*}
    
    \item The non-cylindrical Bochner Sobolev space $\W^{1,r}(I;\X(\Omega_{\eta(\cdot)}))$,  $1\leqslant r\leqslant \infty$, consists of all $v\in \L^r(I;\X^{s,p}(\Omega_{\eta(\cdot)}))$, for which there exists $w=:\partial_t v\in \L^r(I;\X(\Omega_{\eta(\cdot)}))$ such that for every $J\times U\Subset I\times\Omega_{\eta(\cdot)}$, and any $\varphi\in\Ccinfty(U)$, any $\gamma\in\Ccinfty(J)$,
    \begin{align*}
        \int_{J}\langle v(t),\varphi\rangle_{\Omega_{\eta(t)}}\partial_t\gamma(t) \d t =-\int_{J}\langle w(t),\varphi\rangle_{\Omega_{\eta(t)}}\gamma(t) \d t.
    \end{align*}
    It is endowed with the graph norm
    \begin{align*}
        \lVert v\rVert_{\W^{1,r}(I;\X^{s,p}(\Omega_{\eta(\cdot)}))}:=\lVert v\rVert_{\L^r(I;\X^{s,p}(\Omega_{\eta(\cdot)}))}+\lVert \partial_t v\rVert_{\L^r(I;\X^{s,p}(\Omega_{\eta(\cdot)}))}.
    \end{align*}
\end{enumerate}
\end{definition}

The following proposition is straightforward: \textit{(i)} can be proved by standard arguments while \textit{(ii)} is a direct consequence of Proposition~\ref{prop:RegularizedHanzawa} and \cite[Lem.~2.28]{BreitGaudin2025}.

\begin{proposition}[Properties]\label{prop:PropertiesNoncylindricalDomains} Let $ s\in\RR$, $\tau\geqslant0$, $1<p< \infty$, and assume that $\Omega^\ast$ is a bounded $\C^{1,1}\cap \widetilde{\mathcal{M}}_{\X_\partial}^{2+\tau,p}(1)$-domain of $\RR^n$ with connected boundary. Assume $\Omega^\ast$ is given a tubular neighbourhood $\mathcal{N}_{2L}$ of radius $L>0$ and set $\hat{\Omega}_L:={\Omega^\ast}\cup\mathcal{N}_L$. We set $(\X^{s-1/p,p}_\partial,\X^{s,p})\in\{(\B^{s-1/p}_{p,p},\H^{s,p}),(\B^{s-1/p}_{p,p},\W^{s,p})\}$. Let $T\in(0,\infty]$.

\medbreak

Let $\eta\in\C^0_{ub}([0,T);\mathcal{M}^{s_0,p}_{\X_\partial,\tt or}\cap\mathcal{M}^{s_0+1,p}_{\X_\partial}(\partial\Omega^\ast))\subset\C^0_{ub}([0,T);\W^{1,\infty}(\partial\Omega^\ast))$, $s_0>0$, as in Proposition~\ref{prop:RegularizedHanzawa}. It holds:

\begin{enumerate}
    \item For all $1\leqslant r \leqslant \infty$, $\L^r(0,T;\X^{s,p}(\Omega_{\eta(\cdot)}))$ and $\W^{1,r}(I;\X^{s,p}(\Omega_{\eta(\cdot)}))$ are Banach spaces;
    \item For $0 \leqslant  s \leqslant 1+1/p+\min(\tau,s_0)$, the map
    \begin{align*}
        u\longmapsto u \circ \boldsymbol{\Psi}_\eta
    \end{align*}
    is an isomorphism from $\L^r(0,T;\X^{s,p}(\Omega_{\eta(\cdot)}))$ to $\L^r(0,T;\X^{s,p}(\Omega^\ast))$. More specifically, it holds
    \begin{align*}
        \lVert u \circ \boldsymbol{\Psi}_\eta \rVert_{\L^r(0,T;\X^{s,p}(\Omega^\ast))}\lesssim_{p,s,n} C[\nabla\boldsymbol{\Psi}_\eta]\lVert u \rVert_{\L^r(0,T;\X^{s,p}(\Omega_{\eta(\cdot)}))},\\
        \lVert v \circ \boldsymbol{\Psi}_\eta^{-1} \rVert_{\L^r(0,T;\X^{s,p}(\Omega_{\eta(\cdot)}))}\lesssim_{p,s,n} C[(\nabla\boldsymbol{\Psi}_\eta)^{-1}]\lVert v \rVert_{\L^r(0,T;\X^{s,p}(\Omega^\ast))},
    \end{align*}
    where
    \begin{align*}
      &C[\mathbf{M}_{(\cdot)}]:=\sup_{t\in [0,T)}\Bigg[\lVert \det(\mathbf{M}_t^{-1})\|_{\L^\infty(\RR^n)}^{1/p}(1+\lVert \mathbf{M}_t-\mathbf{I}_n\rVert_{\L^\infty(\RR^n)})\\
    &\qquad\qquad \prod_{j=1}^{\lfloor s\rfloor}\left(1+\lVert\mathbf{M}_t-\mathbf{I}_n\rVert_{\mathcal{M}_{\X,\tt or}^{s-j,p}(\RR^n)}\right)\Bigg].
    \end{align*}
\end{enumerate}
In the case of non-diagonal Besov spaces with $(\X^{s-1/p,p}_\partial,\X^{s,p})=(\B^{s-1/p}_{p,q},\B^{s}_{p,q})$, $1\leqslant q< \infty$, \textit{(i)} remains valid. Provided additionally that
\begin{align*}
     \left[ s\geqslant\frac{n-1}{p} \text{ and }q=1\right]\text{ or }\left[ s>\frac{n-1}{p} \text{ and }1\leqslant q <\infty\right],
\end{align*}
$\textit{(ii)}$ still holds for non-diagonal Besov spaces.
\end{proposition}

\subsection{The reformulated system in fixed geometry and reduction to the study of a linear elliptic resolvent problem }\label{sec:Reformulated}

Now, that for a given reference geometry $\Omega^\ast$, a bounded domain with $\C^{1,1}$-boundary, outward unit normal $\nn$, with a given tubular neighbourhood $\mathcal{N}_{2L}$, $L>0$, for $\eta\,:\,[0,T)\times\partial\Omega^\ast\longrightarrow\RR$ to be admissible in the sense of Proposition~\ref{prop:RegularizedHanzawa}, we have the Hanzawa transform defined in \eqref{eq:RegularizedHanzawa} inducing a diffeomorphism
\begin{align*}
   \boldsymbol{\Psi}_{\eta(t)}\,:\,\Omega^\ast\longrightarrow\Omega_{\eta(t)},\qquad t\in[0,T),
\end{align*}
whose trace (or restriction) induce the global manifold diffeomorphism
\begin{align*}
    \boldsymbol{\varphi}_{\eta(t)}=\boldsymbol{\Psi}_{\eta(t)}|_{\partial\Omega^\ast}\,:\,\partial\Omega^\ast\longrightarrow \partial\Omega_{\eta(t)},\qquad t\in[0,T),
\end{align*}
satisfying the identity
\begin{align*}
    \boldsymbol{\varphi}_{\eta(t)}(x) = x+\eta(t,x)\nn(x),\qquad t\in[0,T),\qquad x\in\partial\Omega^\ast.
\end{align*}
In this regard, one could rewrite the system
\begin{align}
    \left\{\begin{array}{rlc}
        \partial_t\uu + (\uu\cdot\nabla) \uu - \Delta\uu+\nabla\pi &= 0& \text{ in }(0,T)\times\Omega_{\eta(\cdot)}  \\
     \div \uu &= 0& \text{ in }(0,T)\times\Omega_{\eta(\cdot)}\\
     \uu|_{\partial\Omega_{\eta(t)}}\circ\boldsymbol{\varphi_{\eta(t)}}  &= \partial_t\eta \nn& \text{ on }(0,T)\times\partial\Omega^\ast\\
     \multicolumn{2}{l}{\partial_t^2\eta - \alpha\Delta_{\partial\Omega^\ast}\partial_t \eta + \Delta_{\partial\Omega^\ast}^2\eta} &\\
     \multicolumn{2}{r}{= -|\mathrm{Jac}_{\partial}(\boldsymbol{\varphi}_{\eta(t)})|\nn^\top[(\TT(\uu,\pi)|_{\partial\Omega_{\eta(t)}}\nn_{\eta(t)})\circ\boldsymbol{\varphi}_{\eta(t)}]}& \text{ on }(0,T)\times\partial\Omega^\ast\\
     \uu(0) &= \uu_0& \text{ in }\Omega_{\eta(0)}\\
     (\eta, \partial_t\eta)(0) &= (\eta_0,\dot{\eta}_0)& \text{ on }\partial\Omega^\ast
    \end{array}\right.\tag{$\mathrm{FSI}$}\label{eq:FSIUntouched}
\end{align}
as a perturbation of a linear one in the fixed reference  geometry $\Omega^\ast$. In order to do this, given that the surfacic differential of $\boldsymbol{\varphi}_{\eta}$
\begin{align*}
    \D_\partial \boldsymbol{\varphi}_{\eta} = (\mathbf{I}_{n}-\nn\otimes\nn) +\eta \nabla_{\partial\Omega^\ast} \nn + \nn \otimes\nabla_{\partial\Omega^\ast} \eta
\end{align*}
which yields the Jacobian identities
\begin{align*}
    |\mathrm{Jac}_{\partial}(\boldsymbol{\varphi}_{\eta})| = \sqrt{\det(\D_\partial \boldsymbol{\varphi}_{\eta}^\top\D_\partial \boldsymbol{\varphi}_{\eta}+\nn\otimes\nn)} =|\det(\nabla\boldsymbol{\Psi}_\eta)(\nabla\boldsymbol{\Psi}_\eta)^{-\top} \nn|, 
\end{align*}
where the last identity is written up to take the trace on $\partial\Omega^\ast$.  In particular, keeping track of the orientation, one has
\begin{align*}
    |\mathrm{Jac}_{\partial}(\boldsymbol{\varphi}_\eta)|(\nn_\eta\circ\boldsymbol{\varphi}_\eta)
    =\det(\nabla\boldsymbol{\Psi}_\eta)(\nabla\boldsymbol{\Psi}_\eta)^{-\top}\nn.
\end{align*}

We set the following
\begin{align*}
    \mathfrak{u}(t):= \uu(t)\circ \boldsymbol{\Psi}_{\eta(t)},\qquad \text{ and }\qquad \mathfrak{p}(t)=\pi(t)\circ\boldsymbol{\Psi}_{\eta(t)},\quad t\in[0,T),
\end{align*}
which are well defined over $\Omega^\ast$, as well as the \textit{ad-hoc} quantities 
\begin{align*}
    J_\eta = \det(\nabla\boldsymbol{\Psi}_{\eta}),\quad \mathbf{B}_{\eta}= \det(\nabla\boldsymbol{\Psi}_{\eta})(\nabla\boldsymbol{\Psi}_{\eta})^{-1},\quad \text{ and }\quad\mathbf{A}_{\eta}= \det(\nabla\boldsymbol{\Psi}_{\eta})(\nabla\boldsymbol{\Psi}_{\eta})^{-1} (\nabla\boldsymbol{\Psi}_{\eta})^{-\top}.
\end{align*}
With these notations, the system \eqref{eq:FSIUntouched} becomes
\begin{align}
    \left\{\begin{array}{rlc}
        \partial_t\mathfrak{u}  - \Delta\mathfrak{u}+\nabla\mathfrak{p} &= \mathbf{F}(\mathfrak{u},\partial_t\mathfrak{u},\mathfrak{p},\eta,\partial_t\eta)& \text{ in }(0,T)\times\Omega^\ast  \\
     \div \mathfrak{u}  &= \mathfrak{g}(\eta,\mathfrak{u})& \text{ in }(0,T)\times\Omega^\ast\\
     \mathfrak{u} |_{\partial\Omega^\ast} &= \partial_t\eta \nn& \text{ on }(0,T)\times\partial\Omega^\ast\\
     \partial_t^2\eta - \alpha\Delta_{\partial\Omega^\ast}\partial_t \eta + \Delta_{\partial\Omega^\ast}^2\eta + \nn^\top\TT(\mathfrak{u},\mathfrak{p})|_{\partial\Omega^\ast}\nn &= \boldsymbol{\Gamma}(\mathfrak{u},\mathfrak{p},\eta)& \text{ on }(0,T)\times\partial\Omega^\ast\\
     \mathfrak{u}(0) &= \uu_0\circ\boldsymbol{\Psi}_{\eta_0}& \text{ in }\Omega^\ast\\
     (\eta, \partial_t\eta)(0) &= (\eta_0,\dot{\eta}_0)& \text{ on }\partial\Omega^\ast
    \end{array}\right.\tag{$\mathrm{FSI}^{\ast}$}\label{eq:FSITransformed}
\end{align}
where
\begin{align}
    \mathbf{F}(\mathfrak{u},\mathfrak{v},\mathfrak{p},\eta,\zeta) &:= (1-J_\eta)\mathfrak{v}+(\nabla \mathfrak{u})\mathbf{B}_\eta(\boldsymbol{\Psi}_{\zeta}-\mathrm{Id}-\mathfrak{u})+\div(\nabla \mathfrak{u}[\mathbf{A}_\eta-\mathbf{I}_n]) + (\mathbf{I}_n-\mathbf{B}_\eta^\top)\nabla\mathfrak{p}\label{eq:bigFnonLinFSIReduc}\\
    \mathfrak{g}(\eta,\mathfrak{u})&:= \div([\mathbf{I}_n-\mathbf{B}_\eta]\mathfrak{u})\label{eq:DivGnonLinFSIReduc}\\
    \boldsymbol{\Gamma}(\mathfrak{u},\mathfrak{p},\eta)&:=\nn^\top\TT(\mathfrak{u},\mathfrak{p})(\mathbf{I}_n-\mathbf{B}_\eta^\top)\nn\notag\\
    &\qquad +\nn^\top[(\nabla \mathfrak{u})[\mathbf{I}_n-(\nabla\boldsymbol{\Psi}_\eta)^{-1}]+[\mathbf{I}_n-(\nabla\boldsymbol{\Psi}_\eta)^{-\top}](\nabla \mathfrak{u})^\top]\mathbf{B}_\eta^\top\nn.\label{eq:bigGammanonLinFSIReduc}
\end{align}
In \eqref{eq:bigFnonLinFSIReduc}, we did take advantage of the identity $\partial_t\boldsymbol{\Psi}_{\eta}=\boldsymbol{\Psi}_{\partial_t\eta}-\mathrm{Id}$. The term \eqref{eq:bigGammanonLinFSIReduc} is understood up to take the trace operator on $\partial\Omega^\ast$. Thus our analysis lead us to the solvability of the following linear system
\begin{align}
    \left\{\begin{array}{rlc}
        \partial_t\mathfrak{u}  - \Delta\mathfrak{u}+\nabla\mathfrak{p} &= \ff& \text{ in }(0,T)\times\Omega^\ast  \\
     \div \mathfrak{u}  &= g& \text{ in }(0,T)\times\Omega^\ast\\
     \mathfrak{u} |_{\partial\Omega^\ast} &= \zeta \nn& \text{ on }(0,T)\times\partial\Omega^\ast\\
     \partial_t\eta - \zeta &= 0& \text{ on }(0,T)\times\partial\Omega^\ast\\
     \partial_t\zeta - \alpha\Delta_{\partial\Omega^\ast} \zeta + \Delta_{\partial\Omega^\ast}^2\eta + \nn^\top\TT(\mathfrak{u},\mathfrak{p})|_{\partial\Omega^\ast}\nn &= {\Gamma}& \text{ on }(0,T)\times\partial\Omega^\ast\\
     \mathfrak{u}(0) &= \mathfrak{u}_0& \text{ in }\Omega^\ast\\
     (\eta, \zeta)(0) &= (\eta_0,\dot{\eta}_0)& \text{ on }\partial\Omega^\ast
    \end{array}\right.\tag{$\mathrm{LFSI}^{\ast}$}\label{eq:LFSITransformed}
\end{align}

As outlined in the Introduction, end of Section~\ref{sec:intro-history}, the analysis and the regularity estimates for \eqref{eq:LFSITransformed} in the good maximal regularity class boils down to the (elliptic) well-posedness and regularity properties of the following resolvent problem for $\lambda\in\CC$
\begin{align}
    \left\{\begin{array}{rlc}
        \lambda\mathfrak{u}  - \Delta\mathfrak{u}+\nabla\mathfrak{p} &= \ff& \text{ in }\Omega^\ast  \\
     \div \mathfrak{u}  &= g& \text{ in }\Omega^\ast\\
     \mathfrak{u} |_{\partial\Omega^\ast} &= \zeta \nn& \text{ on }\partial\Omega^\ast\\
     \lambda\eta - \zeta &= \phi& \text{ on }\partial\Omega^\ast\\
     \lambda\zeta - \alpha\Delta_{\partial\Omega^\ast} \zeta + \Delta_{\partial\Omega^\ast}^2\eta + \nn^\top\TT(\mathfrak{u},\mathfrak{p})|_{\partial\Omega^\ast}\nn &= {\Gamma}& \text{ on }\partial\Omega^\ast,
    \end{array}\right.\tag{$\mathrm{LFSI}^{\ast}_\lambda$}\label{eq:resolvFSITransformed}
\end{align}
then to provide appropriate characterizations of the underlying operator, when it is well-defined.

\section{The extended Stokes--Shell resolvent estimates on the half-space}\label{Sec:StokesHalfSpace}

The goal of this short section is to establish regularity estimates for the resolvent problem \eqref{eq:resolvFSITransformed} in the model case where the reference domain $\Omega^\ast$ is the half-space $\mathbb{R}^n_+$.

\medbreak

The next straightforward result, which is an application of the standard trace theorem to {\cite[Thm.~5.9]{BreitGaudin2025}}, just means that the Stokes--Dirichlet-to-Neumann operator is well-defined within the appropriate classes of function spaces.

\begin{lemma}Let $1<p<\infty$, $q\in[1,\infty]$, $s\in (-1+\sfrac{1}{p},\sfrac{1}{p})$. Let $\mu\in[0,\pi)$ and $\lambda\in\Sigma_\mu$. For either any $\hh\in \dot{\B}^{s-1/p}_{p,q}\cap\dot{\B}^{s+2-1/p}_{p,q}(\partial\RR^n_+,\CC^{n})$, consider the unique solution $(\vv_\hh,\nabla\mathfrak{q}_\hh)$ to
\begin{equation*}\tag{DS${}_\lambda$}\label{eq:DirStokesSystemtn+}
    \left\{ \begin{array}{rllr}
         \lambda \vv_\hh - \Delta \vv_\hh +\nabla \mathfrak{q}_\hh &= 0 \text{, }&&\text{ in } \RR^n_+\text{,}\\
        \div \vv_\hh &= 0\text{, } &&\text{ in } \RR^n_+\text{,}\\
        \vv_\hh{}_{|_{\partial\RR^n_+}} &=\hh\text{, } &&\text{ on } \partial\RR^n_+\text{.}
    \end{array}
    \right.
\end{equation*}
Then the Stokes--Dirichlet--to--Neumann boundary operator
\begin{align*}
    \mathcal{N}_\lambda\,:\,\hh\longmapsto {\mathfrak{e}_n}^\top\TT(\vv_\hh,\mathfrak{q}_\hh)|_{\partial\RR^n_+}\mathfrak{e}_n
\end{align*}
with value in  $\dot{\B}^{s+1-1/p}_{p,q}(\partial\RR^n_+)$ is well-defined and bounded.
\end{lemma}

Now, we perform the analysis of the linear Stokes--Shell resolvent problem on the half space in homogeneous Sobolev and Besov spaces. In \cite[Sec.~3]{DenkSaal2020}, the system they did study is very similar, yet, the sign for the normal displacement yielding the coupling between the fluid and the shell equations, is different. Fortunately, the calculations for the Fourier symbols will remain similar, and simplifies a bit in some places.

\begin{theorem}\label{thm:halfSpaceStokesShell}Let  $1<p<\infty$, $q\in[1,\infty]$, $s\in (-1+\sfrac{1}{p},\sfrac{1}{p})$. Let $\alpha>0$. Let $\lambda_0>0$. For
\begin{align*}
    \omega_\alpha := \begin{cases}
        \frac{\pi}{2}-\arcsin{\frac{\alpha}{2}}&, \,\alpha<2,\\
        0&,\,\alpha\geqslant 2,
    \end{cases}
\end{align*}
so that for any $\mu\in[0,\pi-\omega_{\alpha})$, and  any $\lambda\in\Sigma_\mu$ such that $|\lambda|\geqslant\lambda_0>0$, provided $\ff\in \dot{\B}^{s}_{p,q}(\RR^n_+,\CC^n)$, $g\in[\dot{\B}^{s-1}_{p,q,0}\cap\dot{\B}^{s+1}_{p,q}](\RR^n_+,\CC)$, $\hh\in \dot{\B}^{s-1/p}_{p,q}\cap\dot{\B}^{s+2-1/p}_{p,q}(\partial\RR^n_+,\CC^{n})$, $\phi \in{\B}^{s+2-1/p}_{p,q}(\partial\RR^n_+)$ and $\Gamma \in{\B}^{s-1/p}_{p,q}(\partial\RR^n_+)$, the linear Stokes--Shell resolvent problem
    \begin{equation*}\tag{LFS${}_\lambda^+$}\label{eq:StokesShellSystemtn+}
    \left\{ \begin{array}{rllr}
         \lambda \uu - \Delta \uu +\nabla \mathfrak{p} &= \ff \text{, }&&\text{ in } \RR^n_+\text{,}\\
        \div \uu &= g\text{, } &&\text{ in } \RR^n_+\text{,}\\
        \uu_{|_{\partial\RR^n_+}}+\zeta\mathfrak{e}_n &=\hh\text{, } &&\text{ on } \partial\RR^n_+\text{,}\\
        \lambda \eta -\zeta &=\phi\text{, } &&\text{ on } \partial\RR^n_+\text{,}\\
        \lambda \zeta -\alpha \Delta'\zeta + \Delta'^2\eta+ {\mathfrak{e}_n}^\top\TT(\uu,\mathfrak{p})|_{\partial\RR^n_+}\mathfrak{e}_n  &= \Gamma\text{, } &&\text{ on } \partial\RR^n_+\text{.}
    \end{array}
    \right.
\end{equation*}
         admits a unique solution
         \begin{align*}
             (\uu,\nabla \mathfrak{p},\zeta,\eta)\in \dot{\B}^{s}_{p,q}\cap{\dot{\B}^{s+2}_{p,q}}(\RR^n_+,\CC^n) \times {\dot{\B}^{s}_{p,q}}(\RR^n_+,\CC^n)\times {\B}^{s+2-1/p}_{p,q}(\partial\RR^n_+)\times {\B}^{s+4-1/p}_{p,q}(\partial\RR^n_+)
         \end{align*}
         with the estimates
        \begin{align}\label{eq:FullResolvEstRn+LinFSIRn+}
            \lvert\lambda\rvert\lVert  \uu\rVert_{\dot{\B}^{s}_{p,q}(\RR^n_+)}+\lVert (\nabla^2 \uu,  \nabla \mathfrak{p})\rVert_{\dot{\B}^{s}_{p,q}(\RR^n_+)}+ &|\lambda|\lVert\eta\rVert_{{\B}^{s+2-1/p}_{p,q}(\partial\RR^n_+)}+\lVert\eta\rVert_{{\B}^{s+4-1/p}_{p,q}(\partial\RR^n_+)}\\
            &+ |\lambda|\lVert\zeta\rVert_{\dot{\B}^{s-1/p}_{p,q}(\partial\RR^n_+)}+\lVert\zeta\rVert_{{\B}^{s+2-1/p}_{p,q}(\partial\RR^n_+)} \nonumber\\&\lesssim_{p,n,s,\mu}^{\lambda_0,\alpha} \lVert \ff\rVert_{\dot{\B}^{s}_{p,q}(\RR^n_+)} + \lvert\lambda\rvert\lVert  g\rVert_{\dot{\B}^{s-1}_{p,q,0}(\RR^n_+)}+\lVert \nabla g\rVert_{\dot{\B}^{s}_{p,q}(\RR^n_+)}\nonumber\\
            &\qquad +  
 \lvert\lambda\rvert\lVert  \hh\rVert_{\dot{\B}^{s-1/p}_{p,q}(\partial\RR^n_+)}+\lVert \hh\rVert_{\dot{\B}^{s+2-1/p}_{p,q}(\partial\RR^n_+)} \nonumber\\
&\qquad + \lVert\phi\rVert_{{\B}^{s+2-1/p}_{p,q}(\partial\RR^n_+)} +\lVert\Gamma\rVert_{{\B}^{s-1/p}_{p,q}(\partial\RR^n_+)}.\nonumber
        \end{align}
If $q=p$, a similar result holds for Sobolev spaces \newline
replacing $(\dot{\B}^{s-1}_{p,q},\dot{\B}^{s}_{p,q},\dot{\B}^{s+2}_{p,q})$ by $(\dot{\H}^{s-1,p},\dot{\H}^{s,p},\dot{\H}^{s+2,p})$.
\end{theorem}

\begin{proof}\textbf{Step 1: Reduction to the analysis of the structure equation.} By {\cite[Thm.~5.9]{BreitGaudin2025}}, we are due to solve
\begin{equation}\label{eq:StokesShellSystemtn+-Stokes}
    \left\{ \begin{array}{rllr}
         \lambda \uu - \Delta \uu +\nabla \mathfrak{p} &= 0 \text{, }&&\text{ in } \RR^n_+\text{,}\\
        \div \uu &= 0\text{, } &&\text{ in } \RR^n_+\text{,}\\
        \uu_{|_{\partial\RR^n_+}}+\zeta\mathfrak{e}_n &=0\text{, } &&\text{ on } \partial\RR^n_+\text{,}\\
        \lambda \eta -\zeta &=\phi\text{, } &&\text{ on } \partial\RR^n_+\text{,}\\
        \lambda \zeta -\alpha \Delta'\zeta + \Delta'^2\eta+ {\mathfrak{e}_n}^\top\TT(\uu,\mathfrak{p})|_{\partial\RR^n_+}\mathfrak{e}_n  &= \Gamma - {\mathfrak{e}_n}^\top\TT(\vv,\mathfrak{q})|_{\partial\RR^n_+}\mathfrak{e}_n\text{, } &&\text{ on } \partial\RR^n_+\text{,}
    \end{array}
    \right.
\end{equation}
where $(\vv,\nabla\mathfrak{q})$ solves
 \begin{equation*}\tag{DS${}_\lambda$}\label{eq:DirStokesSystemtn+forSHell}
    \left\{ \begin{array}{rllr}
         \lambda \vv - \Delta \vv +\nabla \mathfrak{q} &= \ff \text{, }&&\text{ in } \RR^n_+\text{,}\\
        \div \vv &= g\text{, } &&\text{ in } \RR^n_+\text{,}\\
        \vv_{|_{\partial\RR^n_+}} &=\hh\text{, } &&\text{ on } \partial\RR^n_+\text{.}
    \end{array}
    \right.
\end{equation*}
with the estimate
\begin{align}\label{eq:FullResolvEstRn+StokesforShell}
            \lvert\lambda\rvert\lVert  \vv\rVert_{{\dot{\X}}^{s,p}(\RR^n_+)}+&\lVert \nabla^2 \vv\rVert_{{\dot{\X}}^{s,p}(\RR^n_+)} + \lVert \nabla \mathfrak{q}\rVert_{{\dot{\X}}^{s,p}(\RR^n_+)} \nonumber\\&\lesssim_{p,n,s,\mu} \lVert \ff\rVert_{{\dot{\X}}^{s,p}(\RR^n_+)} + \lvert\lambda\rvert\lVert  g\rVert_{{\dot{\X}}^{s-1,p}(\RR^n_+)}+\lVert \nabla g\rVert_{{\dot{\X}}^{s,p}(\RR^n_+)}\\
            &\qquad \quad+ 
 \lvert\lambda\rvert\lVert  \hh\rVert_{{\dot{\X}}_\partial^{s-1/p,p}(\partial\RR^n_+)}+\lVert \hh\rVert_{{\dot{\X}}_\partial^{s+2-1/p,p}(\partial\RR^n_+)}.\nonumber
\end{align}
Writing ${\mathfrak{e}_n}^\top\TT(\uu,\mathfrak{p})|_{\partial\RR^n_+}\mathfrak{e}_n=\mathcal{N}_\lambda (\zeta(-\mathfrak{e}_n))$, we obtain
\begin{equation}\label{eq:StokesShellSystemtn+-Stokes2}
    \left\{ \begin{array}{rllr}
        \lambda \eta -\zeta &=\phi\text{, } &&\text{ on } \partial\RR^n_+\text{,}\\
        \lambda \zeta - \alpha \Delta'\zeta + \Delta'^2\eta+ \mathcal{N}_\lambda (\zeta(-\mathfrak{e}_n))  &= \Gamma - {\mathfrak{e}_n}^\top\TT(\vv,\mathfrak{q})|_{\partial\RR^n_+}\mathfrak{e}_n\text{, } &&\text{ on } \partial\RR^n_+\text{.}
    \end{array}
    \right.
\end{equation}
Therefore, following \cite[Sec.~3.3 up to eq. (3.14)]{DenkSaal2020} with minor modifications, one necessarily has
\begin{align*}
    \mathcal{F}\mathcal{N}_\lambda [w(-\mathfrak{e}_n)](\xi') = \frac{(\lambda+|\xi'|^2)^{1/2}((\lambda+|\xi'|^2)^{1/2}+|\xi'|)}{|\xi'|}\mathcal{F}w(\xi').
\end{align*}
so that
\begin{align*}
    \mathcal{F}[\mathcal{L}_\lambda w](\xi')&:=\mathcal{F}[\lambda w - \alpha \Delta'w +\mathcal{N}_\lambda [w(-\mathfrak{e}_n)]](\xi') \\
    &= \frac{|\xi'|(\lambda+\alpha |\xi'|^2)+(\lambda+|\xi'|^2)^{1/2}((\lambda+|\xi'|^2)^{1/2}+|\xi'|)}{|\xi'|}\mathcal{F}w(\xi').
\end{align*}
The structure equation \eqref{eq:StokesShellSystemtn+-Stokes2} can be written as
\begin{align}\label{eq:StokesShellSystemtn+-Stokes3}
        \lambda \mathcal{L}_\lambda \eta + \Delta'^2\eta  = \Gamma - {\mathfrak{e}_n}^\top\TT(\vv,\mathfrak{q})|_{\partial\RR^n_+}\mathfrak{e}_n + \mathcal{L}_\lambda \phi\text{, } \quad\text{ on } \partial\RR^n_+\text{.}
\end{align}
We set  $T_\lambda:= (\lambda \mathcal{L}_\lambda  + \Delta'^2)^{-1}$.

\medbreak

\noindent \textbf{Step 2: Boundedness properties of $T_\lambda$ for $\lambda\in \Sigma_{\theta}$, $0<\theta<\pi-\omega_\alpha$.} The linear operator $T_\lambda$ has Fourier symbol
\begin{align*}
    m_\lambda(\xi') = \frac{|\xi'|}{|\xi'|[\lambda^2 + \alpha\lambda|\xi'|^2+|\xi'|^4] + \lambda(\lambda+|\xi'|^2)^{1/2}[(\lambda+|\xi'|^2)^{1/2}+|\xi'|]},\qquad \xi'\in\RR^{n-1}.
\end{align*}
Here the square root has positive real part. To see the lower bound for the denominator, divide by $\lambda|\xi'|^2$ and set $z=\lambda/|\xi'|^2$. One is left with
\begin{align*}
    |\xi'|(z+\alpha+1/z)+(1+z)+(1+z)^{1/2}.
\end{align*}
By conjugation we may assume $\Im \mathrm{m}\,z\geqslant0$. For $|z|\geqslant1$ the first summand has non-negative imaginary part, and for $|z|=1$ one has $\alpha+2\cos(\arg z)>0$. For $|z|<1$ and $\Im z>0$, the first summand has negative imaginary part, whereas
\begin{align*}
    \Im \mathrm{m}\,\frac{z+\alpha+1/z}{1+z}
    =\frac{\Im \mathrm{m}\, z}{|1+z|^2}\Big(1-\alpha-\frac{1}{|z|^2}-\frac{2\cos(\arg z)}{|z|}\Big)<0.
\end{align*}
Indeed $2\cos(\arg z)>-\min(\alpha,2)$. Thus the arguments of the first summand and of the sum of the last two differ by strictly less than $\pi$, since the latter argument lies between $0$ and $\arg(1+z)$. The separation is uniform by compactness, as the difference tends to $-\arg z$ at zero and to zero at infinity, uniformly for $|\arg z|\leqslant\theta$. Finally $|z+\alpha+1/z|\sim_{\alpha,\theta}|z|+1/|z|$ by the location of the roots of $z^2+\alpha z+1$.
Writing $\kappa=|\lambda|^{1/2}>0$, for $0\leqslant k\leqslant4$,  due to $\lambda\in \Sigma_{\theta}$, $0<\theta<\pi-\omega_\alpha$, it holds
\begin{align*}
    |\xi'|^k|m_\lambda(\xi')| &\sim_{\alpha,\theta} \frac{|\xi'|^{1+k}}{|\xi'|[\kappa^2+|\xi'|^2]^2 + \kappa^2[\kappa+|\xi'|]^2}\\
    &\lesssim_{\alpha,\theta} \kappa^{k-3} \sup_{r>0}\frac{r^{1+k}}{\kappa r[1+r^2]^2 + (1+r)^2}\\
    &\lesssim_{\alpha}\kappa^{-(4-k)}, \qquad \qquad \qquad \qquad \qquad \qquad \qquad \qquad 0\leqslant k\leqslant 4.
\end{align*}
Thus
\begin{align}
    |\lambda|^{2-\frac{k}{2}}|\xi'|^{k}|m_\lambda(\xi')| &\lesssim_{\alpha,\theta}1, \qquad |\lambda|>0,\quad 0\leqslant k \leqslant 4.
\end{align}
In fact, applying $|\xi'|^{|\beta|}\partial^\beta_{\xi'}$ to each term of the denominator gives a bound by the sum of their absolute values up to a constant depending on $\beta,\theta$, since $|\lambda+|\xi'|^2|\sim_\theta|\lambda|+|\xi'|^2$. Differentiating the product of the denominator with $m_\lambda$,  by the Leibniz rule, induction and rotation invariance of the symbol, one can check that for any $\beta\in\NN^{n-1}$,
\begin{align}
    |\lambda|^{2-\frac{k}{2}}| \partial^\beta_{\xi'}[|\xi'|^{k}m_\lambda(\xi')]|  &\lesssim_{\alpha,\theta,\beta} \frac{1}{|\xi'|^{|\beta|}}, \qquad |\lambda|>0, \quad 0 \leqslant k \leqslant 4.
\end{align}
Consequently, by Bernstein inequalities \cite[Lem.~2.2]{bookBahouriCheminDanchin}, one has the boundedness properties
\begin{align*}
  |\lambda|^{(4-k)/2}\lVert T_\lambda\rVert_{\mathcal{L}(\dot{\B}^{s-1/p}_{p,q}(\RR^{n-1}),\dot{\B}^{s+k-1/p}_{p,q}(\RR^{n-1}))}&\lesssim_{s,n,\theta,\alpha} 1,\qquad |\lambda| > 0, 
\end{align*}
as well as similar $\L^p$-bounds via the H\"{o}rmander--Mikhlin Fourier multiplier theorem. In particular, 
\begin{align*}
   |\lambda|^{2}\lVert T_\lambda\rVert_{\mathcal{L}(\dot{\B}^{s-1/p}_{p,q}(\RR^{n-1}))}
   + \lVert T_\lambda\rVert_{\mathcal{L}(\dot{\B}^{s-1/p}_{p,q}(\RR^{n-1}),\dot{\B}^{s-1/p+4}_{p,q}(\RR^{n-1}))} \lesssim_{s,n\theta,\alpha} 1.
\end{align*}
Interpolation, and since $T_\lambda$ commutes with $(-\Delta')$, one obtains
\begin{align*}
   |\lambda|\lVert T_\lambda\rVert_{\mathcal{L}(\dot{\B}^{s-1/p+\ell}_{p,q}(\RR^{n-1}),\dot{\B}^{s-1/p+2+\ell}_{p,q}(\RR^{n-1}))} \lesssim_{\theta,\alpha} 1,\qquad \ell\in\ZZ.
\end{align*}
Moreover, since it can be checked by the Fourier symbols that respectively, for $|\lambda|\geqslant \lambda_0>0$
\begin{align}
    |\lambda|\lVert T_\lambda\mathcal{L}_\lambda\rVert_{\mathcal{L}(\dot{\B}^{s-1/p}_{p,q}(\RR^{n-1}))} &\lesssim_{p,s,\alpha,\theta}^{\lambda_0} 1, \qquad \text{ and }\label{inverseDTnEst1}\\
    \lVert (-\Delta)' T_\lambda\mathcal{L}_\lambda\rVert_{\mathcal{L}(\dot{\B}^{s-1/p}_{p,q}(\RR^{n-1}))} &\lesssim_{p,s,\alpha,\theta}^{\lambda_0} 1.\label{inverseDTnEst2}
\end{align}
On the other hand, one can similarly prove for $\varphi_0\in\Ccinfty(\B_{R}(0))$, $R>0$,
\begin{align*}
      |\partial^\beta_{\xi'}[\varphi_0(\xi')m_\lambda(\xi')]| &\lesssim_{\alpha,\theta,\beta}^{\varphi,R}\frac{1}{|\lambda|^{2}}\cdot\frac{1}{|\xi'|^{|\beta|-1}}\\
      &\lesssim_{\alpha,\theta}^{\varphi,R}\frac{R}{\lambda_0}\frac{1}{|\lambda|}\cdot\frac{1}{|\xi'|^{|\beta|}},\quad\text{ whenever } |\lambda|\geqslant\lambda_0>0.
\end{align*}
By Bernstein's inequalities \cite[Lem.~2.1~\&~2.2]{bookBahouriCheminDanchin}, it implies for $f\in\S'_h(\RR^{n-1})$
\begin{align*}
    &\lVert \Delta_{-1}'T_\lambda f\rVert_{\L^p(\RR^{n-1})} \\
    &\lesssim_{p,n,\theta,\alpha} \frac{1}{|\lambda|^{2}} \sum_{j<0} 2^{j}\lVert \dot{\Delta}_{j}'f\rVert_{\L^p(\RR^{n-1})} = \frac{1}{|\lambda|^{2}}\sum_{j<0} 2^{-j(s-1/p)}2^{j(1+s-1/p)}\lVert \dot{\Delta}_{j}'f\rVert_{\L^p(\RR^{n-1})}\\
    &\lesssim_{p,n,\theta,\alpha} \frac{1}{|\lambda|^{2}}\Big(\sum_{j<0} 2^{-j(s-1/p)q'}\Big)^{1/q'} \lVert f\rVert_{\dot{\B}^{s+1-1/p}_{p,q}(\RR^{n-1})}\lesssim_{p,n,\theta,\alpha}^{s} \frac{1}{|\lambda|^{2}}\lVert f\rVert_{\dot{\B}^{s+1-1/p}_{p,q}(\RR^{n-1})}.
\end{align*}
Here for $q=1$ the $\ell^{q\prime}$-norm is understood as a supremum. Hence
\begin{align}
    |\lambda|^{2}\lVert  \Delta_{-1}' T_\lambda\rVert_{\mathcal{L}(\dot{\B}^{s+1-1/p}_{p,q}(\RR^{n-1}),\L^p(\RR^{n-1}))} &\lesssim_{p,n,\alpha,\theta}^{s} 1.\label{iInhomogeneousLowerEstTlambda}
\end{align}
\noindent\textbf{Step 3: We close the estimate of the system for the structure equation.} We have to bound $\eta =\eta_\Gamma+\eta_\tau+\eta_\phi$ and $\zeta =\zeta_\Gamma+\zeta_\tau+\zeta_\phi$, for the following terms
\begin{enumerate}
    \item $\eta_\Gamma :=T_\lambda \Gamma$ and $\zeta_\Gamma:=\lambda T_\lambda \Gamma$;
    \item $\eta_\tau:=-T_\lambda {\mathfrak{e}_n}^\top\TT(\vv,\mathfrak{q})|_{\partial\RR^n_+}\mathfrak{e}_n$ and $\zeta_\tau:=-\lambda T_\lambda  {\mathfrak{e}_n}^\top\TT(\vv,\mathfrak{q})|_{\partial\RR^n_+} {\mathfrak{e}_n}$;
    \item $\eta_\phi = T_\lambda \mathcal{L}_\lambda \phi$ and $ \zeta_\phi =(\lambda T_\lambda \mathcal{L}_\lambda - \I) \phi = -\Delta'^2T_\lambda\phi$;
\end{enumerate}
We deal with the case of Besov spaces for solvability of the fluid velocity. The case of Sobolev spaces admits a similar proof.

\noindent Since $|\lambda|\geqslant \lambda_0>0$, by boundedness properties of Step 2, \eqref{inverseDTnEst1}--\eqref{inverseDTnEst2}, it holds 
\begin{align*}
     |\lambda|\lVert \eta_\phi\rVert_{\dot{\B}^{s+2-1/p}_{p,q}(\RR^{n-1})}+\lVert \eta_\phi\rVert_{\dot{\B}^{s+4-1/p}_{p,q}(\RR^{n-1})} &\lesssim_{p,n,\theta,\alpha}^{\lambda_0}\lVert \phi\rVert_{\dot{\B}^{s+2-1/p}_{p,q}(\RR^{n-1})}, \\
     \text{ and }\qquad
     (1+|\lambda|)\lVert \eta_\phi\rVert_{{\L}^{p}(\RR^{n-1})}&\lesssim_{p,n,\theta,\alpha}(1+\frac{1}{\lambda_0})\lVert \phi\rVert_{{\L}^{p}(\RR^{n-1})}.
\end{align*}
Summing up both yields
\begin{align}
    |\lambda|\lVert \eta_\phi\rVert_{{\B}^{s+2-1/p}_{p,q}(\RR^{n-1})}+\lVert \eta_\phi\rVert_{{\B}^{s+4-1/p}_{p,q}(\RR^{n-1})} &\lesssim_{p,n,s,\theta,\alpha}^{\lambda_0}\lVert \phi\rVert_{{\B}^{s+2-1/p}_{p,q}(\RR^{n-1})}.\label{estEtaphi}
\end{align}
For $\eta_\tau$ we distinguish the cases $\lambda_0\leqslant|\lambda|\leqslant 1$ and $|\lambda|\geqslant 1$. For $\lambda_0\leqslant|\lambda|\leqslant 1$, by \eqref{iInhomogeneousLowerEstTlambda},
\begin{align*}
      &|\lambda|\lVert \eta_\tau\rVert_{{\B}^{s+2-1/p}_{p,q}(\RR^{n-1})}+\lVert \eta_\tau\rVert_{{\B}^{s+4-1/p}_{p,q}(\RR^{n-1})}\\
      &\leqslant \Big(\frac{1+{\lambda_0}}{\lambda_0^{2}}\Big) |\lambda|^{2}(\lVert \eta_\tau\rVert_{{\B}^{s+2-1/p}_{p,q}(\RR^{n-1})}+\lVert \eta_\tau\rVert_{{\B}^{s+4-1/p}_{p,q}(\RR^{n-1})})\\
      &\lesssim_{p,s,n}^{\lambda_0}  |\lambda|^{2} \lVert \Delta_{-1}'T_\lambda {\mathfrak{e}_n}^\top\TT(\vv,\mathfrak{q})|_{\partial\RR^n_+}\mathfrak{e}_n\rVert_{\L^p(\RR^{n-1})} +  |\lambda|^{2} \lVert T_\lambda {\mathfrak{e}_n}^\top\TT(\vv,\mathfrak{q})|_{\partial\RR^n_+}\mathfrak{e}_n\rVert_{\dot{\B}^{s+4-1/p}_{p,q}(\RR^{n-1})}\\
      &\lesssim_{p,n,\theta,\alpha}^{s,\lambda_0} (1+|\lambda|^{2-3/2}) \lVert  \TT(\vv,\mathfrak{q})|_{\partial\RR^n_+}\rVert_{\dot{\B}^{s+1-1/p}_{p,q}(\RR^{n-1})}\\
      &\lesssim_{p,n,\theta,\alpha}^{s,\lambda_0}  \lVert  \TT(\vv,\mathfrak{q})|_{\partial\RR^n_+}\rVert_{\dot{\B}^{s+1-1/p}_{p,q}(\RR^{n-1})}. 
\end{align*}
Similarly, if $|\lambda|\geqslant 1$,
\begin{align*}
      &|\lambda|\lVert \eta_\tau\rVert_{{\B}^{s+2-1/p}_{p,q}(\RR^{n-1})}+\lVert \eta_\tau\rVert_{{\B}^{s+4-1/p}_{p,q}(\RR^{n-1})}\\
      &\lesssim_{p,s,n}  |\lambda|^{2} \lVert \Delta_{-1}'T_\lambda {\mathfrak{e}_n}^\top\TT(\vv,\mathfrak{q})|_{\partial\RR^n_+}\mathfrak{e}_n\rVert_{\L^p(\RR^{n-1})} +  |\lambda| \lVert T_\lambda {\mathfrak{e}_n}^\top\TT(\vv,\mathfrak{q})|_{\partial\RR^n_+}\mathfrak{e}_n\rVert_{\dot{\B}^{s+2-1/p}_{p,q}(\RR^{n-1})}\\&\qquad\qquad+  \lVert T_\lambda {\mathfrak{e}_n}^\top\TT(\vv,\mathfrak{q})|_{\partial\RR^n_+}\mathfrak{e}_n\rVert_{\dot{\B}^{s+4-1/p}_{p,q}(\RR^{n-1})}\\
      &\lesssim_{p,n,\theta,\alpha}^{s} \lVert  \TT(\vv,\mathfrak{q})|_{\partial\RR^n_+}\rVert_{\dot{\B}^{s+1-1/p}_{p,q}(\RR^{n-1})}.
\end{align*}
So that in any case, for any $|\lambda|\geqslant\lambda_0$
\begin{align}
    |\lambda|\lVert \eta_\tau\rVert_{{\B}^{s+2-1/p}_{p,q}(\RR^{n-1})}+\lVert \eta_\tau\rVert_{{\B}^{s+4-1/p}_{p,q}(\RR^{n-1})}\lesssim_{p,n,\theta,\alpha}^{s,\lambda_0} \lVert  \TT(\vv,\mathfrak{q})|_{\partial\RR^n_+}\rVert_{\dot{\B}^{s+1-1/p}_{p,q}(\RR^{n-1})}.\label{estEtatau}
\end{align}
By similar arguments, one can check
\begin{align}
    |\lambda|\lVert \zeta_\Gamma\rVert_{\dot{\B}^{s-1/p}_{p,q}(\RR^{n-1})} + \lVert \zeta_\Gamma\rVert_{{\B}^{s+2-1/p}_{p,q}(\RR^{n-1})}&+ |\lambda|\lVert \eta_\Gamma\rVert_{{\B}^{s+2-1/p}_{p,q}(\RR^{n-1})}+\lVert \eta_\Gamma\rVert_{{\B}^{s+4-1/p}_{p,q}(\RR^{n-1})}\nonumber \\&\lesssim_{p,n,s,\theta,\alpha}^{\lambda_0}\lVert \Gamma\rVert_{{\B}^{s-1/p}_{p,q}(\RR^{n-1})},\label{estZetaEtaGamma}
\end{align}
as well as
\begin{align}
    |\lambda|\lVert \zeta_\tau\rVert_{\dot{\B}^{s-1/p}_{p,q}(\RR^{n-1})} + \lVert \zeta_\tau\rVert_{{\B}^{s+2-1/p}_{p,q}(\RR^{n-1})} &\lesssim_{p,n,s,\theta,\alpha}^{\lambda_0}\lVert  \TT(\vv,\mathfrak{q})|_{\partial\RR^n_+}\rVert_{\dot{\B}^{s+1-1/p}_{p,q}(\RR^{n-1})},\label{estZetatau}
\end{align}
\begin{align}
    \text{ and }\qquad |\lambda|\lVert \zeta_\phi\rVert_{\dot{\B}^{s-1/p}_{p,q}(\RR^{n-1})}+\lVert \zeta_\phi\rVert_{{\B}^{s+2-1/p}_{p,q}(\RR^{n-1})} &\lesssim_{p,n,s,\theta,\alpha}^{\lambda_0}\lVert \phi\rVert_{{\B}^{s+2-1/p}_{p,q}(\RR^{n-1})}.\label{estZetaphi}
\end{align}
Consequently, summing up \eqref{estEtaphi}--\eqref{estZetaphi}, we have obtained
\begin{align}
    &|\lambda|\lVert \zeta\rVert_{\dot{\B}^{s-1/p}_{p,q}(\RR^{n-1})} + \lVert \zeta\rVert_{{\B}^{s+2-1/p}_{p,q}(\RR^{n-1})}+ |\lambda|\lVert \eta\rVert_{{\B}^{s+2-1/p}_{p,q}(\RR^{n-1})}+\lVert \eta\rVert_{{\B}^{s+4-1/p}_{p,q}(\RR^{n-1})} \label{StructEqEstPartial} \\&\lesssim_{p,n,s,\theta,\alpha}^{\lambda_0}\lVert \Gamma\rVert_{{\B}^{s-1/p}_{p,q}(\RR^{n-1})}+\lVert \phi\rVert_{{\B}^{s+2-1/p}_{p,q}(\RR^{n-1})}+\lVert  \TT(\vv,\mathfrak{q})|_{\partial\RR^n_+}\rVert_{\dot{\B}^{s+1-1/p}_{p,q}(\RR^{n-1})}\nonumber.
\end{align}
Combined with the trace theorem and \eqref{eq:FullResolvEstRn+StokesforShell}, \eqref{StructEqEstPartial} becomes
\begin{align}\label{eq:FullResolvEstRn+StructEq}
             |\lambda|\lVert\eta\rVert_{{\B}^{s+2-1/p}_{p,q}(\partial\RR^n_+)}+&\lVert\eta\rVert_{{\B}^{s+4-1/p}_{p,q}(\partial\RR^n_+)}+ |\lambda|\lVert\zeta\rVert_{\dot{\B}^{s-1/p}_{p,q}(\partial\RR^n_+)}+\lVert\zeta\rVert_{{\B}^{s+2-1/p}_{p,q}(\partial\RR^n_+)} \\&\lesssim_{p,n,s,\mu}^{\lambda_0} \lVert \ff\rVert_{{\dot{\X}}^{s,p}(\RR^n_+)} + \lvert\lambda\rvert\lVert  g\rVert_{{\dot{\X}}^{s-1,p}(\RR^n_+)}+\lVert \nabla g\rVert_{{\dot{\X}}^{s,p}(\RR^n_+)}\nonumber\\
            &\qquad +     \lvert\lambda\rvert\lVert  \hh\rVert_{{\dot{\X}}_\partial^{s-1/p,p}(\partial\RR^n_+)}+\lVert \hh\rVert_{\dot{\B}^{s+2-1/p}_{p,q}(\partial\RR^n_+)} \nonumber\\
&\qquad + \lVert\phi\rVert_{{\B}^{s+2-1/p}_{p,q}(\partial\RR^n_+)} +\lVert\Gamma\rVert_{{\B}^{s-1/p}_{p,q}(\partial\RR^n_+)}.\nonumber
\end{align}

\noindent\textbf{Step 4: We reconstruct the fluid part and close the estimates.}  It remains to bound the solution of
\begin{equation}\label{eq:StokesShellSystemtn+-StokesSolvedBoundary}
    \left\{ \begin{array}{rllr}
         \lambda \uu - \Delta \uu +\nabla \mathfrak{p} &= 0 \text{, }&&\text{ in } \RR^n_+\text{,}\\
        \div \uu &= 0\text{, } &&\text{ in } \RR^n_+\text{,}\\
        \uu_{|_{\partial\RR^n_+}} &=\zeta(-\mathfrak{e}_n)\text{, } &&\text{ on } \partial\RR^n_+\text{.}
    \end{array}
    \right.
\end{equation} 
By {\cite[Thm.~5.9]{BreitGaudin2025}}, one has the estimates
\begin{align*}\label{eq:FullResolvEstRn+SolvedBound}
            \lvert\lambda\rvert&\lVert  \uu\rVert_{{\dot{\X}}^{s,p}(\RR^n_+)}+\lVert \nabla^2 \uu\rVert_{{\dot{\X}}^{s,p}(\RR^n_+)} + \lVert \nabla \mathfrak{p}\rVert_{{\dot{\X}}^{s,p}(\RR^n_+)} \\
            &\lesssim_{p,n,s,\mu}^{\lambda_0} |\lambda|\lVert \zeta\rVert_{\dot{\B}^{s-1/p}_{p,q}(\partial\RR^n_+)}+\lVert \zeta\rVert_{{\B}^{s+2-1/p}_{p,q}(\partial\RR^n_+)}.
\end{align*}
Combined with \eqref{eq:FullResolvEstRn+StructEq}, this achieves to show existence with the estimate \eqref{eq:FullResolvEstRn+LinFSIRn+}.

\noindent\textbf{Step 5: Uniqueness.}  Assume we have a solution of
\begin{equation*}
    \left\{ \begin{array}{rllr}
         \lambda \uu - \Delta \uu +\nabla \mathfrak{p} &= 0 \text{, }&&\text{ in } \RR^n_+\text{,}\\
        \div \uu &=0\text{, } &&\text{ in } \RR^n_+\text{,}\\
        \uu_{|_{\partial\RR^n_+}}+\zeta\mathfrak{e}_n &=0\text{, } &&\text{ on } \partial\RR^n_+\text{,}\\
        \lambda \eta -\zeta &=0\text{, } &&\text{ on } \partial\RR^n_+\text{,}\\
        \lambda \zeta -\alpha \Delta'\zeta + \Delta'^2\eta+ {\mathfrak{e}_n}^\top\TT(\uu,\mathfrak{p})|_{\partial\RR^n_+}\mathfrak{e}_n  &= 0\text{, } &&\text{ on } \partial\RR^n_+\text{.}
    \end{array}
    \right.
\end{equation*}
Up to regularize by frequency cut-offs with respect to the $\RR^{n-1}$ variables, in that case computations on the Fourier side from Step 1, are necessary conditions and are all entirely legitimate, and implying necessarily $\zeta=\eta=0$. Indeed the remaining tangential Fourier transforms are supported at zero, and polynomials in $\L^p(\RR^{n-1})$, $p<\infty$, vanish. We are left with uniqueness for the fluid part which is guaranteed by {\cite[Thm.~5.9]{BreitGaudin2025}}.
\end{proof}

\begin{remark}\label{rmk:HalfSpaceRboundedness}With a slightly different proof, one can even prove $\mathcal{R}$-boundedness for this resolvent problem \eqref{eq:StokesShellSystemtn+}, away from $0$,  by taking advantage of \cite[Stat.~5.2~(a)]{KunstmannWeis2004}, a suitable version of the H\"{o}rmander--Mikhlin Fourier Multiplier Theorem. Apply it for the boundary equation following Steps 2-3 above. By linearity, combined with \cite[Prop.~5.22]{BreitGaudin2025}, one obtains $\mathcal{R}$-boundedness for the full system in the range  $|\lambda|\geqslant\lambda_0$. This yields an  $\L^q(\L^p)$-maximal regularity (for finite times or allowing exponential growth) type result of a different nature than the one obtained in \cite[Thm.~3.1]{DenkSaal2020}. In comparison, our tools here are  a bit more elementary or well-known. This also allows to prove boundedness of the $\mathbf{H}^{\infty}$-functional calculus for the underlying Stokes--Shell operator (up to an arbitrary small translation by the identity). As we  are not interested in $\L^q(\L^p)$-maximal regularity here, we do not give much more details. 
\end{remark}

\section{The extended linear Stokes--Shell operator in bounded domains}\label{sec:stokessteady}

In this section, we consider the steady (resolvent) Stokes system
\begin{equation*}\tag{LFS${_\lambda}$}\label{eq:StokesFSIDomain}
    \left\{\begin{aligned}
        \lambda \uu - \Delta\uu + \nabla{\mathfrak{p}} & = \ff & \quad & \text{in $\Omega$}, \\
        \div \uu & =  0 & \quad & \text{in $\Omega$}, \\
        \uu  & = \zeta\nn&  &  \text{on $\partial\Omega$}, \\
        \lambda \eta - \zeta & =  \phi & \quad & \text{in $\partial\Omega$}, \\
        \lambda \zeta - \alpha\Delta_{\partial\Omega}\zeta + \Delta_{\partial\Omega}^2\eta+[\nn^\top\mathbb{T}(\uu,\mathfrak{p}) \nn ]_{|_{\partial\Omega}} &= \Gamma  & \quad & \text{in $\partial\Omega$},  
    \end{aligned}\right.
\end{equation*}
in a bounded domain $\Omega\subset\RR^n$ with unit normal $\nn$.

\subsection{The Stokes boundary value problem and related trace results.}\label{sec:StokesBVP}

Let $\Omega\subset\RR^n$, $n\geqslant 2$, be a Lipschitz domain. 
 We introduce the Stokes--Dirichlet operator drawing inspiration from \cite[Section~4]{MitreaMonniaux2008}, \cite[Section~2]{MonniauxShen2018}. On bounded Lipschitz domains, we endow $\H^{1,2}_{0}(\Omega)$ and $\H^{1,2}_{0,\sigma}(\Omega)$ with the norm $\lVert \cdot \rVert_{\dot{\H}^{1,2}}$. When $\Omega$ is a special Lipschitz domain, we endow respectively ${\H}^{1,2}_{0}(\Omega)$, ${\H}^{1,2}_{0,\sigma}(\Omega)$,  and $\dot{\H}^{1,2}_{0}(\Omega)$, $\dot{\H}^{1,2}_{0,\sigma}(\Omega)$ with the norms $\lVert \cdot \rVert_{{\H}^{1,2}}$ and $\lVert \cdot \rVert_{\dot{\H}^{1,2}}$. We set
\begin{enumerate}
    \item $\iota\,:\,\L^2_{\sigma}(\Omega)\longrightarrow \L^2(\Omega,\CC^n)$ to be the canonical embedding;
    \item $\PP_{\Omega}\,:\,\L^2(\Omega,\CC^n)\longrightarrow\L^2_{\mathfrak{n},\sigma}(\Omega)$ to be the Leray projection; note that $\iota_{|_{\L^{2}_{\mathfrak{n},\sigma}(\Omega)}}'=\PP_{\Omega}$ with $\PP_{\Omega}\iota_{|_{\L^{2}_{\mathfrak{n},\sigma}(\Omega)}}=\mathbf{I}_{\L^2_{\mathfrak{n},\sigma}(\Omega)}$;
    \item $\iota_0\,:\,\H^{1,2}_{0,\sigma}(\Omega)\longrightarrow \H^{1,2}_{0}(\Omega,\CC^n)$ to be the canonical embedding, with the property $\iota_{|_{\H^{1,2}_{0,\sigma}}}=\iota_0$;
    \item $\PP_{1}\,:\,\H^{-1,2}(\Omega,\CC^n)\longrightarrow(\H^{1,2}_{0,\sigma}(\Omega))'$, the projection given by $\PP_1:=\iota_0'$.
\end{enumerate}

We warn the reader that in general, with our current choice of notation, the Hilbert space $(\H^{1,2}_{0,\sigma}(\Omega))'$ may not be identifiable with $\H^{-1,2}_{\sigma}(\Omega)$. In general, the elements $(\H^{1,2}_{0,\sigma}(\Omega))'$ may not even be \textit{a priori} identifiable with distributions on $\Omega$, unless the domain has more regularity.

\begin{definition}The (linear) Stoker operator is the unbounded $\L^2_{\mathfrak{n},\sigma}$-realization of the bounded operator $\AA_{\mathcal{D}}\,:\,\H^{1,2}_{0,\sigma}(\Omega)\to (\H^{1,2}_{0,\sigma}(\Omega))'$, denoted by $(\D_2(\AA_{\mathcal{D}}),\AA_{\mathcal{D}})$, and induced by the sesquilinear form
\begin{align*}
    \mathfrak{a}_{\mathcal{D},\sigma}\,:\,\D(\mathfrak{a}_{\mathcal{D},\sigma})\times \D(\mathfrak{a}_{\mathcal{D},\sigma}) &\longrightarrow \CC\\
    (\uu ,\vv)\quad\qquad&\longmapsto \langle \nabla \iota \uu, \nabla \iota \vv\rangle_{\Omega},
\end{align*}
with form domain $\D(\mathfrak{a}_{\mathcal{D},\sigma}):=\H^{1,2}_{0,\sigma}(\Omega)$.
\end{definition}

\begin{remark}$\Ccinftydiv(\Omega)$ is strongly dense in $\H^{1,2}_{0,\sigma}(\Omega)$,  so that integration by parts yields the identity
\begin{align*}
    \mathfrak{a}_{\mathcal{D},\sigma}(\uu,\vv) = 2\langle \DD \iota \uu, \DD \iota \vv \rangle_{\Omega},\quad\forall\uu,\vv\in\H^{1,2}_{0,\sigma}(\Omega).
\end{align*}
    
\end{remark}

\begin{proposition}[ {\cite[Theorem~4.7]{MitreaMonniaux2008},  \cite[Prop.~1]{MonniauxShen2018}} ]\label{Prop:L2StokesDir} \leavevmode\newline
For bounded $\Omega$, the $\L^2_{\mathfrak{n},\sigma}$-realization of the Stokes--Dirichlet operator -- with the description:
\begin{align*}
        \D_2(\AA_{\mathcal{D}}) &= \{\, \uu\in \H^{1,2}_{0,\sigma}(\Omega) \,:\, \PP_1(-\Delta_\mathcal{D})\iota_0 \uu\in \L^2_{\mathfrak{n},\sigma}(\Omega) \,\},\\
        \AA_{\mathcal{D}}\uu&=\PP_1(-\Delta_\mathcal{D})\iota_0 \uu, \quad \uu\in\D_2(\AA_{\mathcal{D}}),
\end{align*}
    where $\Delta_\mathcal{D}\,:\,\H^{1,2}_{0}(\Omega)\longrightarrow \H^{-1,2}(\Omega)$ is the (weak) Dirichlet Laplacian -- enjoys the following properties:
\begin{enumerate}
    \item It is a $0$-sectorial self-adjoint invertible operator on $\L^2_{\mathfrak{n},\sigma}(\Omega)$. More precisely, for $\mu\in[0,\pi)$, for all $\lambda\in\Sigma_\mu\cup\{0\}$ and for all $\ff\in\L^2_{\mathfrak{n},\sigma}(\Omega)$, there exists a unique $\uu\in\D_2(\AA_{\mathcal{D}})\subset\H^{1,2}_{0,\sigma}(\Omega)$, such that
    \begin{align*}
        \lambda \uu +\AA_\mathcal{D}\uu =\ff\quad \text{ in } \L^2_{\mathfrak{n},\sigma}(\Omega)
    \end{align*}
    with the estimate
    \begin{align*}
        |\lambda|\lVert \uu \rVert_{\L^2(\Omega)} + |\lambda|^{\sfrac{1}{2}}\lVert \nabla \uu \rVert_{\L^2(\Omega)} +   \lVert \AA_\mathcal{D} \uu \rVert_{\L^2(\Omega)} \less_{\mu} \lVert \ff\rVert_{\L^2(\Omega)}.
    \end{align*}
    In particular, $-\AA_\mathcal{D}$ generates a uniformly bounded holomorphic $\C_0$-semigroup on $\L^2_{\mathfrak{n},\sigma}(\Omega)$. Furthermore, $\AA_\mathcal{D}$ admits a bounded $\mathrm{\mathbf{H}}^\infty(\Sigma_\theta)$-functional calculus  for any $\theta\in(0,\pi)$.
    \item For all $ \uu \in\D_2(\AA_{\mathcal{D}})$, there exists $\mathfrak{p}\in\L^2_{\mathrm{loc}}(\overline{\Omega})$, such that
    \begin{align*}
        \iota \AA_\mathcal{D} \uu = - \Delta \iota_0 \uu + \nabla \mathfrak{p}\quad\text{ in } \H^{-1,2}(\Omega,\CC^n), 
    \end{align*}
    and the domain has the following description
    \begin{align*}
        \D_2(\AA_{\mathcal{D}})=\{\, \uu\in \H^{1,2}_{0,\sigma}(\Omega) \,:\, \exists \mathfrak{p} \in\L^2_{\mathrm{loc}}(\overline{\Omega}),\, -\Delta \iota_0 \uu + \nabla \mathfrak{p} \in \L^2_{\mathfrak{n},\sigma}(\Omega) \,\}.
    \end{align*}
    \item The operator is injective, and, when $\Omega$ is bounded, the operator is invertible. Its square root has domain $\D_2(\AA_\mathcal{D}^{\sfrac{1}{2}})=\H^{1,2}_{0,\sigma}(\Omega)$, with 
    \begin{align*}
        \lVert \AA_\mathcal{D}^{\sfrac{1}{2}} \uu \rVert_{\L^2(\Omega)}= \lVert \nabla \uu \rVert_{\L^2(\Omega)}, \quad \uu\in\D_2(\AA_\mathcal{D}^{\sfrac{1}{2}}).
    \end{align*}
     This induces an isomorphism $\AA_\mathcal{D}^{\sfrac{1}{2}}\,:\,\H^{1,2}_{0,\sigma}(\Omega)\longrightarrow\L^2_{\mathfrak{n},\sigma}(\Omega)$.
\end{enumerate}
\end{proposition}

In particular, according to Proposition~\ref{Prop:L2StokesDir} above, we have a suitable standard description on the Hilbert space setting $(\H^{1,2}_{0,\sigma}(\Omega),\L^2_{\mathfrak{n},\sigma}(\Omega), (\H^{1,2}_{0,\sigma}(\Omega))')$ to solve uniquely the following partial differential equation, provided $\mu\in(0,\pi)$, for any $\lambda\in\Sigma_\mu$ and any $\ff \in\L^2_{\mathfrak{n},\sigma}(\Omega)$,
\begin{equation*}\tag{DS${}_\lambda$}\label{eq:DirStokesSystemBddLip}
    \left\{ \begin{array}{rllr}
         \lambda \uu - \Delta \uu +\nabla \mathfrak{p} &= \ff \text{, }&&\text{ in } \Omega\text{,}\\
        \div \uu &= 0\text{, } &&\text{ in } \Omega\text{,}\\
        \uu_{|_{\partial\Omega}} &=0\text{, } &&\text{ on } \partial\Omega\text{.}
    \end{array}
    \right.
\end{equation*}
called the Stokes (resolvent) problem. We recall the following result

\begin{lemma}[ {\cite[Cor.~5.3]{MitreaMitreaShaw2008}} ]\label{lem:ExtensionpartialTrace} Let $\Omega$ be a bounded Lipschitz domain of $\RR^n$. Let $1<p<\infty$, $s\in(-1+1/p,1/p)$ and $q\in[1,\infty]$. Then the partial trace operators
\begin{align*}
    \{\vv\in \H^{s,p}(\Omega;\CC^n): \div \vv \in\H^{s,p}(\Omega;\CC)\} &\longrightarrow \B^{s-1/p}_{p,p}(\partial\Omega;\CC)\\
    \uu\qquad&\longmapsto\quad\uu|_{\partial\Omega}\cdot\nn
\end{align*}
and
\begin{align*}
    \{\vv\in \B^{s}_{p,q}(\Omega;\CC^n): \div \vv \in\B^{s}_{p,q}(\Omega;\CC)\} &\longrightarrow \B^{s-1/p}_{p,q}(\partial\Omega;\CC)\\
    \uu\qquad&\longmapsto\quad\uu|_{\partial\Omega}\cdot\nn.
\end{align*}
are well-defined, linear, bounded and onto. In particular, there exists a universal linear bounded right inverse $\E_{\partial\Omega,\nn}$.
\end{lemma}

\begin{lemma}\label{lem:NonzeroDBCStokesL2} Let $\Omega$ be a bounded Lipschitz domain. For any $\uu\in\H^{1,2}(\Omega,\CC^n)$ and any $\mathfrak{p}\in\L^2(\Omega)$ such that $\div \TT(\uu,\mathfrak{p})\in\L^2(\Omega;\CC^n)$, it holds that $\TT(\uu,\mathfrak{p})$ admits a partial trace
\begin{align*}
    \TT(\uu,\mathfrak{p})\nn\in\H^{-1/2,2}(\partial\Omega;\CC^n)
\end{align*}
with an estimate
\begin{align*}
    \lVert\TT(\uu,\mathfrak{p})\nn\rVert_{\H^{-1/2}(\partial\Omega)} \lesssim_{\Omega}\lVert\nabla \uu\rVert_{\L^2(\Omega)}+\lVert\mathfrak{p}\rVert_{\L^2(\Omega)}+ \lVert \div \TT(\uu,\mathfrak{p})\rVert_{\L^2(\Omega)}.
\end{align*}
If additionally  $\Omega$ has $\mathcal{M}^{3/2,2}_{\H}(1)$-boundary it also holds that $\nn^\top\TT(\uu,\mathfrak{p})\nn\in \H^{-1/2,2}(\partial\Omega;\CC)$ with the corresponding estimate.
\end{lemma}

\begin{proof}This is straightforward application of Lemma~\ref{lem:ExtensionpartialTrace}. If $\Omega$ has $\mathcal{M}^{3/2,2}_{\H}(1)$-boundary, then it holds that $\nn\in\mathcal{M}^{1/2,2}_{\H,\tt or}(\partial\Omega)=\mathcal{M}^{-1/2,2}_{\H,\tt or}(\partial\Omega)$, so that
\begin{align*}
    \lVert \nn^\top\TT(\uu,\mathfrak{p})\nn\rVert_{\H^{-1/2}(\partial\Omega)} \leqslant \lVert\nn\rVert_{\mathcal{M}^{1/2,2}_{\H,\tt or}(\partial\Omega)}\lVert \TT(\uu,\mathfrak{p})\nn\rVert_{\H^{-1/2}(\partial\Omega)}.
\end{align*}
\end{proof}

\noindent We provide below a divergence--free refinement of Lemma~\ref{lem:ExtensionpartialTrace}, that will be of use later on to compute interpolation spaces.

\begin{lemma}\label{lem:SurjecTraceDivergencefree}Let  $\Omega\subset \RR^n$ be a bounded Lipschitz domain  with $\mathcal{M}^{1+\beta,r,q}_{\B}(1)$-boundary, provided $r\in[1,\infty]$, $\beta\geqslant 0$. Then for all $s\in(-\min(r/p',1)\beta+1/p,1/p+\min(r/p,1)\beta)\cap(-1+1/p,1+1/p)$, the partial trace operator
\begin{align*}
    [\cdot]|_{\partial\Omega}\cdot\nn\,:\,\B^{s,\sigma}_{p,q}(\Omega)&\longrightarrow\B^{s-1/p}_{p,q,\circ}(\partial\Omega)\\
   \uu &\longmapsto \uu|_{\partial\Omega}\cdot\nn
\end{align*}
is well-defined, bounded and onto. Furthermore, it admits a bounded right inverse $\E^{\sigma}_{\partial\Omega,\nn}$ depending only on $\Omega$, $\beta$ and $r$.

\medbreak

\noindent Additionally,
\begin{enumerate}
    \item the same result holds with the partial trace operator $\H^{s,p}_{\sigma}(\Omega)\longrightarrow\B^{s-1/p}_{p,p,\circ}(\partial\Omega)$;
    \item the case $\beta>0$, $s=\beta+1/p$, $p=r$ is allowed ($p=q=r$ for the case of Sobolev spaces);
    \item the case $\beta>0$, $s=-\beta+1/p$, $p'=r$ is allowed ($p'=q'=r$ for the case of Sobolev spaces);
    \item the result remains valid for $\beta=0$, $-1+1/p<s<1/p$ if the domain has a purely Lipschitz boundary.
\end{enumerate}
\end{lemma}

\begin{proof}\textbf{Step 1:} The purely Lipschitz case, $\beta=0$, $-1+1/p<s<1/p$. By Lemma~\ref{lem:ExtensionpartialTrace} the trace operator is already well-defined and bounded. Furthermore, by the Green formula, the extra divergence-free condition imposes
\begin{align*}
    \int_{\partial\Omega} \uu\cdot \nn \,\d \sigma = 0.
\end{align*}
By Lemma~\ref{lem:ExtensionpartialTrace} and the consideration of the Bogovski{\i} operator $\mathcal{B}^{0,\sigma}$, see for instance \cite[Prop,~2.5]{MitreaMonniaux2008}, \cite[Thm.~2.5,~Rmk.~2.2]{GesseirtHeckHieber} or \cite[Thm~4.9]{BreitGaudin2025}, we define
\begin{align*}
    \E^{\sigma}_{\partial\Omega,\nn}\,:\,\zeta\longmapsto\E_{\partial\Omega,\nn}(\zeta)-\mathcal{B}^{0,\sigma}(\div \E_{\partial\Omega,\nn}(\zeta))
\end{align*}
which is a well-defined and bounded linear operator by Lemma~\ref{lem:ExtensionpartialTrace} and  \cite[Thm~4.9]{BreitGaudin2025}. 

\medbreak

\noindent \textbf{Step 2:} The case of a domain $\Omega$ with $\mathcal{M}^{1+\beta,r,q}_{\B}(1)$-boundary. In this case the component-wise trace 
\begin{align*}
    \B^{\beta+1/r,\sigma}_{r,q}(\Omega)\longrightarrow\B^{\beta}_{r,q}(\partial\Omega;\CC^n)
\end{align*}
is well-defined and bounded, and similarly for $1/p<s<1/p+\min(r/p,1)\beta)$ the trace operator
\begin{align*}
    \B^{s,\sigma}_{p,q}(\Omega)\longrightarrow\B^{s-1/p}_{p,q}(\partial\Omega;\CC^n).
\end{align*}
is well--defined and bounded. Additionally, since $\Omega$ has $\mathcal{M}^{1+\beta,r,q}_{\B}(1)$-boundary, it holds $\nn\in\mathcal{M}^{\beta,r,q}_{\B,\tt or}(\partial\Omega)$ and  $\nn\in\mathcal{M}^{s-1/p,p,q}_{\B,\tt or}(\partial\Omega)$  for $1/p<s<1/p+\min(r/p,1)\beta$. Consequently, in any case
\begin{align*}
    [\cdot]|_{\partial\Omega}\cdot\nn\,:\,\B^{s,\sigma}_{p,q}(\Omega)&\longrightarrow\B^{s-1/p}_{p,q,\circ}(\partial\Omega),\\
   \uu &\longmapsto \uu|_{\partial\Omega}\cdot\nn
\end{align*}
is well-defined and bounded. By real interpolation with the case $-1+1/p<s<1/p$ for the boundedness of the trace operator, for bounded Lipschitz domains, one also obtains the case $s=1/p$.

\medbreak

We aim to build the extension operator from the boundary to the interior of the domain. According to Corollary~\ref{cor:BoundaryextOpBelow1/p}, for $\zeta\in\B^{s-1/p}_{p,q,\circ}(\partial\Omega)$, we set
\begin{align}
    \E_{\partial\Omega,\nn}^{\sigma}\zeta :=[\I-\mathcal{B}^{0,\sigma}\div]\sum_{j=1}^n\E^{\beta,r}_{\partial\Omega}[\zeta\nn_j]\mathfrak{e}_j.  \label{eq:DivergenceFreeExtensionNormalTraceOnlyDef}
\end{align}
and it yields a bounded linear operator
\begin{align}
      \E_{\partial\Omega,\nn}^{\sigma}\,:\,\B^{s-1/p}_{p,q,\circ}(\partial\Omega)\longrightarrow\B^{s,\sigma}_{p,q}(\Omega),\label{eq:DivergenceFreeExtensionNormalTraceOnlyBddProp}
\end{align}
whenever $s\in(- \min(r,p')\beta/p'+1/p,1/p+\min(r,p)\beta/p)$, due to the fact that one has $\nn\in\mathcal{M}^{\beta,r,q}_{\B, \tt or}(\partial\Omega)$.  Since $\div \E_{\partial\Omega,\nn}^{\sigma} \zeta =0$ by construction, it admits a trace $\E_{\partial\Omega,\nn}^{\sigma} \zeta |_{\partial\Omega}\cdot\nn\in\B^{s-1/p}_{p,q,\circ}(\partial\Omega)$ (even $\E_{\partial\Omega,\nn}^{\sigma} \zeta |_{\partial\Omega}= \zeta\nn$ if $s>1/p$). The later is the identity operator on regular enough Lipschitz functions, so that it remains the identity on the whole $\B^{s-1/p}_{p,q,\circ}(\partial\Omega)$. Clearly, according to Corollary~\ref{cor:BoundaryextOpBelow1/p} the property of boundedness for $\E_{\partial\Omega,\nn}^{\sigma}$, \eqref{eq:DivergenceFreeExtensionNormalTraceOnlyBddProp} remain valid for $s=-\beta+1/p$ with $r=p'$, and for $s=\beta+1/p$ with $r=p$.
\end{proof}

Motivated by \cite[Cor.~1.5]{FarwigSohr1994} and \cite[Thm.~3.4]{GesseirtHeckHieber}, and with a view toward proving the upcoming interpolation result stated in Proposition~\ref{prop:InterpolationSpacesDivergenceFreeFSI}, which is needed to develop an $\L^p$-theory of function spaces for fluid–structure interaction, we investigate the Stokes problem in negative-order Sobolev and Besov spaces on domains with rough boundaries.

\begin{proposition}\label{prop:InhomogeneousStokesDirPbBddDomain}Let $1<p<\infty$, $q\in[1,\infty]$. Let $\Omega$ be a bounded Lipschitz domain $\mathcal{M}^{1+\beta,r,q}_{\B}(\epsilon)$-boundary for $0<\beta\leqslant1$, $r\in[1,\infty]$, and  $\epsilon>0$ sufficiently small. Let $s\in(-2+1/p,-1+(\min(p,r)\beta+1)/p)$. For any $\ff\in\B^{s}_{p,q}(\Omega;\CC^n)$, $g\in\B^{s+1}_{p,q}(\Omega)$ and any $\hh\in\B^{s+2-1/p}_{p,q}(\partial\Omega;\CC^n)$ such that
\begin{align*}
    \int_{\Omega} g(x)\,\d x  = \int_{\partial\Omega} \hh(x)\cdot\nn(x) \d \sigma_x,
\end{align*}
the system\begin{equation*}\tag{DS}\label{eq:DirStokesSystemBddLipFull}
    \left\{ \begin{array}{rllr}
         - \Delta \uu +\nabla \mathfrak{p} &= \ff \text{, }&&\text{ in } \Omega\text{,}\\
        \div \uu &= g\text{, } &&\text{ in } \Omega\text{,}\\
        \uu_{|_{\partial\Omega}} &=\hh\text{, } &&\text{ on } \partial\Omega\text{.}
    \end{array}
    \right.
\end{equation*}
admits a unique solution $(\uu,\mathfrak{p})\in\B^{s+2}_{p,q}(\Omega;\CC^n)\times\B^{s+1}_{p,q,\circ}(\Omega)$, with the estimate
\begin{align*}
    \lVert \uu\rVert_{\B^{s+2}_{p,q}(\Omega)}+\lVert \mathfrak{p}\rVert_{\B^{s+1}_{p,q}(\Omega)} \lesssim_{p,s,n,\Omega} \lVert \ff\rVert_{\B^{s}_{p,q}(\Omega)}+\lVert g\rVert_{\B^{s+1}_{p,q}(\Omega)}+\lVert \hh\rVert_{\B^{s+2-1/p}_{p,q}(\partial\Omega)}.
\end{align*}
A similar result holds for Bessel potential spaces replacing\newline
$(\B^{s}_{p,q},\B^{s+1}_{p,q},\B^{s+2}_{p,q},\B^{s+2-1/p}_{p,q})$  by   $(\H^{s,p},\H^{s+1,p},\H^{s+2,p},\B^{s+2-1/p}_{p,p})$. Additionally, for Besov spaces, if $\beta\geqslant (n-1)/p$, $p=r$ and $q=1$, then the case $s=-1+\beta+1/p<1/p$ is allowed.
\end{proposition}

\begin{remark}A similar result is available for the corresponding resolvent problem.
\end{remark}

\begin{proof}Uniqueness is clear. It suffices to construct a solution. By Proposition~\ref{prop:TraceThmMultiplierBoundary}, one can consider
\begin{align*}
    \vv:=\uu-\E^{\beta,r}_{\partial\Omega}\hh
\end{align*}
where $\E^{\beta,r}_{\partial\Omega}$ is applied component wise so that by regularity assumptions on the boundary
\begin{align*}
    \E^{\beta,r}_{\partial\Omega}\hh\in\B^{s+2}_{p,q}(\Omega;\CC^n) \text{ and }\lVert\E^{\beta,r}_{\partial\Omega}\hh\rVert_{\B^{s+2}_{p,q}(\Omega)}\lesssim\lVert\hh\rVert_{\B^{s+2-1/p}_{p,q}(\partial\Omega)}.
\end{align*}
We are left with solvability of  the system
\begin{equation}
    \left\{ \begin{array}{rllr}
         - \Delta \vv +\nabla \mathfrak{p} &= \widetilde{\ff} :=\ff+\Delta \E^{\beta,r}_{\partial\Omega}\hh \text{, }&&\text{ in } \Omega\text{,}\\
        \div \vv &= \widetilde{g}:= g-\div(\E^{\beta,r}_{\partial\Omega}\hh)\text{, } &&\text{ in } \Omega\text{,}\\
        \vv_{|_{\partial\Omega}} &=0\text{, } &&\text{ on } \partial\Omega\text{.}
    \end{array}
    \right.\label{eq:StokesNonDivFree}
\end{equation}
Notice that, since $\E^{\beta,r}_{\partial\Omega}\hh|_{\partial\Omega} =\hh$,
\begin{align*}
    \int_{\Omega}\widetilde{g}(x)\,\d x &= \int_{\Omega}g(x)-\div(\E^{\beta,r}_{\partial\Omega}\hh)(x)\,\d x \\
    &= \int_{\partial\Omega} \hh(x)\cdot\nn(x) \,\d \sigma_x - \int_{\partial\Omega} [\E^{\beta,r}_{\partial\Omega}\hh]|_{\partial\Omega}(x)\cdot\nn(x) \,\d \sigma_x =0.
\end{align*}
\noindent \textbf{Step 1:} If $s\in(-2+1/p,-1+1/p)$, $\Tilde{g}\in\B^{s+1}_{p,q}(\Omega)\cap\B^{s}_{p,q,\circ}(\Omega)$, with $\B^{s+1}_{p,q}(\Omega)=\B^{s+1}_{p,q,0}(\Omega)$ due to $s+1\in(-1+1/p,1/p)$, and applying the Bogovski{\i} operator $\mathcal{B}^{0,\sigma}$, see for instance \cite[Prop,~2.5]{MitreaMonniaux2008}, \cite[Thm.~2.5,~Rmk.~2.2]{GesseirtHeckHieber} or \cite[Thm~4.9]{BreitGaudin2025}, one has
\begin{align*}
    \mathcal{B}^{0,\sigma}\Tilde{g}\in\B^{s+2}_{p,q,0}(\Omega)\text{ and }\lVert\mathcal{B}^{0,\sigma}\Tilde{g}\rVert_{\B^{s+2}_{p,q}(\Omega)}\lesssim\lVert \Tilde{g}\rVert_{\B^{s+1}_{p,q}(\Omega)}.
\end{align*}
Therefore, for $\ww:=\vv-\mathcal{B}^{0,\sigma}\Tilde{g}$, we are ultimately left with solvability of  the system
\begin{equation*}
    \left\{ \begin{array}{rllr}
         - \Delta \ww +\nabla \mathfrak{p} &= \widetilde{\boldsymbol{f}} :=\widetilde{\ff}+\Delta \mathcal{B}^{0,\sigma}\Tilde{g}\text{, }&&\text{ in } \Omega\text{,}\\
        \div \ww &= 0\text{, } &&\text{ in } \Omega\text{,}\\
        \ww_{|_{\partial\Omega}} &=0\text{, } &&\text{ on } \partial\Omega\text{.}
    \end{array}
    \right.
\end{equation*}
Then $\B^{s}_{p,q}(\Omega;\CC^n)=\div (\B^{s+1}_{p,q}(\Omega,\CC^{n\times n}))=\div (\B^{s+1}_{p,q,0}(\Omega,\CC^{n\times n}))$, since $s+1\in(-1+1/p,1/p)$. Writing $\widetilde{\boldsymbol{f}}=\div \FF$ for $\FF\in\B^{s+1}_{p,q,0}(\Omega,\CC^{n\times n})$, we are due to solve
\begin{equation*}
    \left\{ \begin{array}{rllr}
         - \Delta \ww +\nabla \mathfrak{p} &= \div \FF\text{, }&&\text{ in } \Omega\text{,}\\
        \div \ww &= 0\text{, } &&\text{ in } \Omega\text{,}\\
        \ww_{|_{\partial\Omega}} &=0\text{, } &&\text{ on } \partial\Omega\text{.}
    \end{array}
    \right.
\end{equation*}
Therefore, we set $\ww:=\AA_{\mathcal{D}}^{-1}\PP_\Omega\div \FF$, and one can write \[
    \nabla \ww = \nabla \AA_{\mathcal{D}}^{-1}\PP_\Omega\div \FF = -(\nabla \iota \AA_{\mathcal{D}}^{-1/2})(\nabla \iota \AA_{\mathcal{D}}^{-1/2})^\ast\FF,
\] so that by boundedness of $\nabla\AA_{\mathcal{D}}^{-1/2}$ on $\B^{s+1}_{p,q}(\Omega)$, thanks to \cite[Thm~6.5,~Thm~6.11,~Thm~6.20]{BreitGaudin2025}, and Poincaré's inequality \cite[Lem.~2.11]{BreitGaudin2025},
\begin{align*}
    \lVert \ww \rVert_{\B^{s+2}_{p,q}(\Omega)}\lesssim_{p,s,n,\Omega}\lVert \nabla \ww \rVert_{\B^{s+1}_{p,q}(\Omega)}=\lVert \nabla \iota \AA_{\mathcal{D}}^{-1/2}(\nabla \iota \AA_{\mathcal{D}}^{-1/2})^\ast\FF\rVert_{\B^{s+1}_{p,q}(\Omega)}\lesssim_{p,s,n,\Omega}\lVert \FF \rVert_{\B^{s+1}_{p,q}(\Omega)}.
\end{align*}
Taking the infimum on all such $\FF$, then applying Poincaré's inequality \cite[Lem.~2.11]{BreitGaudin2025} to the mean-free pressure, since $\nabla\mathfrak{p}=\widetilde{\boldsymbol{f}}+\Delta\ww$, one deduces
\begin{align*}
    \lVert \ww \rVert_{\B^{s+2}_{p,q}(\Omega)}+\lVert \mathfrak{p} \rVert_{\B^{s+1}_{p,q}(\Omega)}\lesssim_{p,s,n,\Omega}\lVert \widetilde{\boldsymbol{f}} \rVert_{\B^{s}_{p,q}(\Omega)}.
\end{align*}

\noindent \textbf{Step 2:} If $-1+1/p<s<-1+(\min(p,r)\beta+1)/p$, we start again from the solvability of \eqref{eq:StokesNonDivFree}. Since $\widetilde{\ff}\in\B^{s}_{p,q}(\Omega;\CC^n)\subset \B^{s-1}_{p,q}(\Omega;\CC^n)$, and $\widetilde{g}\in\B^{s+1}_{p,q}(\Omega)\subset \B^{s}_{p,q}(\Omega)$, with $s-1\in(-2+1/p,-1+1/p)$, by the previous step (i.e. the case $\tilde{s}:=s-1\in(-2+1/p,-1+1/p)$), there exists a  unique solution $(\vv,\mathfrak{p})\in \B^{s+1}_{p,q}(\Omega;\CC^n)\times \B^{s}_{p,q,\circ}(\Omega)$ to \eqref{eq:StokesNonDivFree} with the estimate
\begin{align}
      \lVert \vv \rVert_{\B^{s+1}_{p,q}(\Omega)}+\lVert \mathfrak{p} \rVert_{\B^{s}_{p,q}(\Omega)}\lesssim_{p,s,n,\Omega}\lVert \widetilde{\ff} \rVert_{\B^{s-1}_{p,q}(\Omega)}+\lVert \widetilde{g} \rVert_{\B^{s}_{p,q}(\Omega)}.\label{eq:PrimalEstimateStokesnonDivergenceFreeHighreg}
\end{align}
Thanks to \eqref{eq:PrimalEstimateStokesnonDivergenceFreeHighreg}, it suffices to prove
\begin{align*}
     \lVert \vv \rVert_{\B^{s+2}_{p,q}(\Omega)}+\lVert \mathfrak{p} \rVert_{\B^{s+1}_{p,q}(\Omega)}\lesssim_{p,s,n,\Omega} \lVert \vv \rVert_{\B^{s+1}_{p,q}(\Omega)}+\lVert \mathfrak{p} \rVert_{\B^{s}_{p,q}(\Omega)}+\lVert \widetilde{\ff} \rVert_{\B^{s}_{p,q}(\Omega)}+\lVert \widetilde{g} \rVert_{\B^{s+1}_{p,q}(\Omega)}.
\end{align*}
This follows from standard localisation arguments and the half-space estimates \cite[Thm~5.12]{BreitGaudin2025}: for instance, one can follow the localization strategy as exhibited in the proof of Proposition~\ref{prop:RobinHinftyPrecised}. See also the proof of \cite[Thm~6.2]{BreitGaudin2025} for the localisation procedure for the specific Stokes system.
The remaining index $s=-1+1/p$ follows by interpolation at two sufficiently close indices on either side of $-1+1/p$. Indeed, the compatibility condition defines a complemented subspace at both indices, with common projection obtained by subtracting from $g$ the constant $|\Omega|^{-1}(\int_\Omega g\,\d x-\int_{\partial\Omega}\hh\cdot\nn\,\d\sigma)$. The two solution operators agree on the intersection by uniqueness at the lower index. We use real interpolation for Besov spaces and complex interpolation for Bessel potential spaces. Uniqueness at the intermediate index follows by the same embedding.
This finishes the proof, since the case of  Besov spaces $s=-1+\beta+1/p<1/p$, if $\beta\geqslant (n-1)/p$, $p=r$ and $q=1$ being allowed is due to Proposition~\ref{prop:SmallMultiplierdomainAlgebras}. 
\end{proof}

\subsection{A Leray Projection for Fluid Structure Interaction}\label{sec:LerayFSI}

Due to the coupling of $(\ff,\Gamma)$ and divergence--free condition on $\ff$, we would like to relax these conditions in order to tackle any boundary data $\Gamma$ and forcing term $\ff$ without the coupling/com\-patibility conditions. The solution to this problem is analogous as the for the Stokes--Dirichlet problem by  means of a variant of the Leray Projection.

To this end we introduce the
\paragraph{The Robin Laplacian.}

We start dealing with standard and refined properties of the Robin Laplacian in bounded Lipschitz domains.

\begin{definition}For $\Omega\subset \RR^n$, to be a Lipschitz domain, the (negative) Robin Laplacian is the unbounded $\L^2$-realization of the bounded operator $-\Delta\,:\,\H^{1,2}(\Omega)\longrightarrow (\H^{1,2}(\Omega))'= \H^{-1,2}_{0}(\Omega)$, denoted by $(\D_2(-\Delta_\mathcal{R}),-\Delta_\mathcal{R})$, and induced by the sesquilinear form
\begin{align*}
    \mathfrak{a}_{\mathcal{R}}\,:\,\D(\mathfrak{a}_{\mathcal{R}})\times \D(\mathfrak{a}_{\mathcal{R}}) &\longrightarrow \CC\\
    (u ,v)\quad\quad&\longmapsto \langle \nabla u , \nabla  v\rangle_{\Omega} + \langle u ,  v\rangle_{\partial\Omega}\\
    &\qquad\qquad= \int_{\Omega} \nabla u (x) \cdot \overline{\nabla v(x)}\,\d x+\int_{\partial\Omega} u (x) \overline{v(x)}\,\d \sigma_x,
\end{align*}
with form domain $\D(\mathfrak{a}_{\mathcal{R}}):=\H^{1,2}(\Omega)$.
\end{definition}
In particular, the Hilbert space setting $(\H^{1,2}(\Omega),\L^2(\Omega), (\H^{1,2}(\Omega))')$ allows to solve uniquely the Laplace equation supplemented with a Robin boundary condition : for any $f \in\L^2(\Omega)$, there exists a unique $u\in\H^{1,2}(\Omega)$, such that
\begin{equation*}
    \left\{ \begin{array}{rllr}
         - \Delta u  &= f \text{, }&&\text{ in } \Omega\text{,}\\
        \partial_\mathbf{n} u+u_{|_{\partial\Omega}} &=0\text{, } &&\text{ on } \partial\Omega\text{.}
    \end{array}
    \right.
\end{equation*}
Since the Robin Laplacian defined this way is given by a reasonable symmetric sesquilinear form, it is very well-known, \cite[Chap.~1--2]{bookOuhabaz2005},  it defines an invertible positive self-adjoint operator $(\D_2(-\Delta_\mathcal{R}),-\Delta_\mathcal{R})$, with
\begin{align*}
    \D_2(-\Delta_\mathcal{R})=\{ u\in\H^{1,2}(\Omega;\CC):\Delta u\in\L^2(\Omega;\CC)\text{ and }\partial_\nn u|_{\partial\Omega}=-u|_{\partial\Omega}\text{ in }\H^{-1/2,2}(\partial\Omega;\CC)\},
\end{align*}
and is such that
\begin{align*}
 \begin{array}{rlll}
     -\Delta_\mathcal{R}\quad&\,:\, & \H^{1,2}(\Omega;\CC)&\longrightarrow \H^{-1,2}_0(\Omega;\CC),\\
  (-\Delta_\mathcal{R})^{1/2}&\,:\, & \H^{1,2}(\Omega;\CC)&\longrightarrow \L^2(\Omega;\CC),\\
  \text{ and }\quad(-\Delta_\mathcal{R})^{1/2}&\,:\, & \L^2(\Omega;\CC)&\longrightarrow \H^{-1,2}_0(\Omega;\CC),
 \end{array}
\end{align*}
are canonical induced isomorphisms.

We define the following function space
\begin{align*}
    \widetilde{\mathbf{L}}^2(\Omega):=\L^2(\Omega;\CC^n)\times\L^2(\partial\Omega;\CC)
\end{align*}
and its closed subspace
\begin{align*}
    \widetilde{\mathbf{L}}^2_{\sigma}(\Omega)=\{ (\uu,\zeta)\in\widetilde{\mathbf{L}}^2(\Omega): \div \uu =0 \text{ and }\uu|_{\partial\Omega}\cdot\nn=\zeta\},
\end{align*}
both endowed with their natural norms. For such spaces, we have the following Hodge--Leray type result.

\begin{proposition}\label{prop:LerayProjeAdaptFSIPureL2} let $\Omega$ be a bounded Lipschitz domain of $\RR^n$ with a connected boundary. There exists a unique orthogonal projection
    \begin{align*}
        \boldsymbol{\PP}_{\mathcal{S},\Omega}\,:\, \widetilde{\mathbf{L}}^2(\Omega) \longrightarrow\widetilde{\mathbf{L}}^2_\sigma(\Omega).
    \end{align*}
Furthermore, the following assertion hold
\begin{enumerate}
    \item $\boldsymbol{\PP}_{\mathcal{S},\Omega}$ induces the topological orthogonal decomposition
    \begin{align*}
        \widetilde{\mathbf{L}}^2(\Omega) =\widetilde{\mathbf{L}}^2_\sigma(\Omega)\overset{\perp}{\oplus}\widetilde{\mathrm{G}}^{2}(\Omega).
    \end{align*}
    \item We have the following description
    \begin{align*}
        \widetilde{\mathrm{G}}^{2}(\Omega)=\{(\nabla \mathfrak{p}, - \mathfrak{p}|_{\partial\Omega}),\,\mathfrak{p}\in{\H}^{1,2}(\Omega)\}.
    \end{align*}
    \item Every $(\uu,\zeta)\in\widetilde{\mathbf{L}}^2(\Omega)$ admits a unique decomposition
    \begin{align}\label{eq:HodgeDecompFluidStruct}
        (\uu,\zeta)=(\vv,\zeta+\mathfrak{p}|_{\partial\Omega})+(\nabla\mathfrak{p},-\mathfrak{p}|_{\partial\Omega})\in \widetilde{\mathbf{L}}^2_\sigma(\Omega)\overset{\perp}{\oplus}\widetilde{\mathrm{G}}^{2}(\Omega)
    \end{align}
    where $\vv$ satisfies
    \begin{align*}
        \div \vv =0 \quad \text{ in } \mathcal{D}'(\Omega),\quad \text{ and } \quad \vv|_{\partial\Omega}\cdot\nn = \zeta+\mathfrak{p}|_{\partial\Omega} \text{ in }\H^{-1/2,2}(\partial\Omega;\CC),
    \end{align*}
    and $\mathfrak{p}$ solves uniquely the following weak Robin boundary value problem
    \begin{equation*}\tag{R}\label{eq:Robin}
    \left\{ \begin{array}{rllr}
         -\Delta \mathfrak{p} &= -\div \uu \text{, }&&\text{ in } \Omega\text{,}\\
        \partial_{\nn}\mathfrak{p}+\mathfrak{p}{|_{\partial\Omega}} &=\uu|_{\partial\Omega}\cdot\nn-\zeta\text{, } &&\text{ on } \partial\Omega\text{.}
    \end{array}
    \right.
    \end{equation*}
    or, equivalently,
    \begin{align*}
        \langle \nabla \mathfrak{p},\nabla \mathfrak{q}\rangle_{\Omega} + \langle  \mathfrak{p},\mathfrak{q}\rangle_{\partial\Omega} = 
        \langle \uu,\nabla \mathfrak{q}\rangle_{\Omega} - \langle  \zeta,\mathfrak{q}\rangle_{\partial\Omega},\qquad\forall \mathfrak{q}\in\H^{1,2}(\Omega).
    \end{align*}
\end{enumerate}
\end{proposition}

\begin{proof} It suffices to check \textit{(ii)} by proving $\widetilde{\mathrm{G}}^{2}(\Omega)^\perp=\widetilde{\mathbf{L}}^2_\sigma(\Omega)$ and to check that solutions to the weak formulation of \eqref{eq:Robin} are unique yielding an element of $\widetilde{\mathrm{G}}^{2}(\Omega)$.  Indeed, if $(\ff,\zeta)\in\widetilde{\mathbf{L}}^2_\sigma(\Omega)$, then for all $\mathfrak{p}\in\H^{1,2}(\Omega)$, by Green's formula
\begin{align*}
    \langle \ff,\nabla \mathfrak{p}\rangle_{\Omega} - \langle \zeta,\mathfrak{p}\rangle_{\partial\Omega} = \langle \ff\cdot\nn,\mathfrak{p}\rangle_{\partial\Omega}-\langle \zeta,\mathfrak{p}\rangle_{\partial\Omega} = 0.
\end{align*}
Thus $\widetilde{\mathbf{L}}^2_\sigma(\Omega)\subset\widetilde{\mathrm{G}}^{2}(\Omega)^\perp$. Conversely, if $(\ff,\zeta)\in\widetilde{\mathbf{L}}^2(\Omega)$, is such that for all $\mathfrak{p}\in\H^{1,2}(\Omega)$
\begin{align*}
    \langle \ff,\nabla \mathfrak{p}\rangle_{\Omega} - \langle \zeta,\mathfrak{p}\rangle_{\partial\Omega} = 0.
\end{align*}
testing with any $\mathfrak{p}\in\Ccinfty(\Omega;\CC)$ imlplies $\div \ff=0$ in $\mathcal{D}'(\Omega)$, so that $\ff\in\L^2_{\sigma}(\Omega)$, and  $\ff\cdot\nn|_{\partial\Omega}$ makes sense in $\H^{-1/2,2}(\partial\Omega)$. Green's formula implies then 
\begin{align*}
    \langle \ff\cdot\nn,\mathfrak{p}\rangle_{\partial\Omega}-\langle \zeta,\mathfrak{p}\rangle_{\partial\Omega} = 0,\qquad\forall \mathfrak{p}\in\C^{\infty}(\bar\Omega;\CC),
\end{align*}
which proves $\ff\cdot\nn|_{\partial\Omega} = \zeta$, and $\widetilde{\mathrm{G}}^{2}(\Omega)^\perp\subset\widetilde{\mathbf{L}}^2_\sigma(\Omega)$. This proves that \textit{(i)}, \textit{(ii)} and \eqref{eq:HodgeDecompFluidStruct} hold.

For point \textit{(iii)}, taking the divergence on the first component of \eqref{eq:HodgeDecompFluidStruct} yields
\begin{align*}
    -\Delta \mathfrak{p} =-\div \uu.
\end{align*}
Taking the partial normal trace on the first component of \eqref{eq:HodgeDecompFluidStruct} yields
\begin{align*}
    \uu\cdot\nn = \vv\cdot\nn + \partial_\nn\mathfrak{p}= \zeta + \mathfrak{p}+\partial_\nn\mathfrak{p}\qquad \text{ on }\partial\Omega,
\end{align*}
so that $\mathfrak{p}$ necessarily satisfies \eqref{eq:Robin}. This specifically holds in the weak sense. We recall that the sesquilinear form
\begin{align*}
     \mathfrak{a}_{\mathcal{R}}\,:\,(\mathfrak{p},\mathfrak{q})\longmapsto\langle \nabla \mathfrak{p},\nabla \mathfrak{q}\rangle_{\Omega} + \langle  \mathfrak{p},\mathfrak{q}\rangle_{\partial\Omega}
\end{align*}
is symmetric and $\H^{1,2}$-coercive on $\L^2(\Omega)$. For any $\ff\in\L^2(\Omega;\CC^n)$, $\zeta\in\L^2(\partial\Omega;\CC)\subset\H^{-1/2,2}(\partial\Omega)$,
\begin{align*}
    \ell_{\ff,\zeta}\,:\, \mathfrak{q}\longmapsto
        \langle \ff,\nabla \mathfrak{q}\rangle_{\Omega} - \langle  \zeta,\mathfrak{q}\rangle_{\partial\Omega}\quad\in(\H^{1,2}(\Omega;\CC))^\ast.
\end{align*}
So that Lax--Milgram's Theorem gives a unique solution $\mathfrak{p}$ to the problem
\begin{align*}
   \mathfrak{a}_{\mathcal{R}}(\mathfrak{p},\cdot) =\ell_{\ff,\zeta}
\end{align*}
and Green's formula implies that $\mathfrak{p}\in\H^{1,2}(\Omega;\CC)$ satisfies \eqref{eq:Robin}, which finishes the proof.
\end{proof}

\begin{lemma}\label{lem:LerayisActuallyRobin} For any $(\nabla\mathfrak{p},-\mathfrak{p}|_{\partial\Omega})\in\widetilde{\mathrm{G}}^{2}(\Omega)$ in \eqref{eq:HodgeDecompFluidStruct}, $\mathfrak{p}$ is given by
\begin{align*}
    \mathfrak{p}=\mathfrak{p}_\uu + \mathfrak{p}_\zeta 
\end{align*}
where
\begin{align}
    \nabla \mathfrak{p}_\uu = \nabla(-\Delta_\mathcal{R})^{-1}[-\div \uu] = \nabla(-\Delta_\mathcal{R})^{-1/2}[\nabla(-\Delta_\mathcal{R})^{-1/2}]^\ast \uu, \label{eq:RobinRieszTransforms}
\end{align}
and $\mathfrak{p}_\zeta$ is the unique weak solution of
\begin{equation*}\tag{R${}_{\partial}$}\label{eq:RobinBVP0}
    \left\{ \begin{array}{rllr}
         -\Delta \mathfrak{p}_\zeta &= 0 \text{, }&&\text{ in } \Omega\text{,}\\
        \partial_{\nn}\mathfrak{p}_\zeta+\mathfrak{p}_\zeta{|_{\partial\Omega}} &=-\zeta\text{, } &&\text{ on } \partial\Omega\text{.}
    \end{array}
    \right.
    \end{equation*}    
\end{lemma}

\begin{proof}Since the problem \eqref{eq:Robin} is linear, it suffices to show that $\mathfrak{p}_\uu$, the unique solution to 
\begin{align*}
     \langle \nabla\mathfrak{p}_\uu,\nabla \mathfrak{q}\rangle_{\Omega}+\langle \mathfrak{p}_\uu, \mathfrak{q}\rangle_{\partial\Omega}=\langle \uu,\nabla \mathfrak{q}\rangle_{\Omega},\qquad\mathfrak{q}\in\H^{1,2}(\Omega;\CC),
\end{align*}
satisfies the identity \eqref{eq:RobinRieszTransforms}. By the definition of the squareroot of a self-adjoint operator
\begin{align*}
     \langle (-\Delta_\mathcal{R})^{1/2}\mathfrak{p}_\uu,(-\Delta_\mathcal{R})^{1/2} \mathfrak{q}\rangle_{\Omega}=\langle \uu,\nabla \mathfrak{q}\rangle_{\Omega},\qquad\mathfrak{q}\in\H^{1,2}(\Omega;\CC).
\end{align*}
Hence for arbitrary $f\in\L^2(\Omega)$, setting $\mathfrak{q}=(-\Delta_\mathcal{R})^{-1/2}f$, so that
\begin{align*}
     \langle (-\Delta_\mathcal{R})^{1/2}\mathfrak{p}_\uu,f\rangle_{\Omega}=\langle \uu,\nabla (-\Delta_\mathcal{R})^{-1/2}f\rangle_{\Omega}=\langle [\nabla (-\Delta_\mathcal{R})^{-1/2}]^\ast\uu,f\rangle_{\Omega},\qquad f\in\L^{2}(\Omega;\CC).
\end{align*}
This implies $(-\Delta_\mathcal{R})^{1/2}\mathfrak{p}_\uu=[\nabla (-\Delta_\mathcal{R})^{-1/2}]^\ast\uu$, which means $\mathfrak{p}_\uu=(-\Delta_\mathcal{R})^{-1/2}[\nabla (-\Delta_\mathcal{R})^{-1/2}]^\ast\uu$, yielding \eqref{eq:RobinRieszTransforms}. This finishes the proof.
\end{proof}

We want to propagate the behavior of such projection to the reduced scales, provided $\Omega$ is a bounded Lipschitz domain, 
\begin{align}
\check{{\mathcal{H}}}^{s,p}(\Omega)&:=\H^{s,p}(\Omega;\CC^n)\times \B^{s-1/p}_{p,p}( \partial\Omega ;\CC),\label{eq:ReducedScaleHsp0}\\
    \text{ and }\quad\check{{\mathcal{B}}}^{s}_{p,q}(\Omega)&:=\B^{s}_{p,q}(\Omega;\CC^n)\times \B^{s-1/p}_{p,q}( \partial\Omega ;\CC ) ,\label{eq:ReducedScaleBspq0}\\
    \check{{\mathcal{H}}}^{s,p}_{\sigma}(\Omega)&:=\{(\uu,\zeta)\in\H^{s,p}_\sigma(\Omega)\times \B^{s-1/p}_{p,p,\circ}( \partial\Omega ) : \uu|_{\partial\Omega} =\zeta\nn\},\label{eq:ReducedScaleHsp}\\
    \text{ and }\quad\check{{\mathcal{B}}}^{s,\sigma}_{p,q}(\Omega)&:=\{(\uu,\zeta)\in\B^{s,\sigma}_{p,q}(\Omega)\times \B^{s-1/p}_{p,q,\circ}( \partial\Omega ) : \uu|_{\partial\Omega} =\zeta\nn\},\label{eq:ReducedScaleBspq}
\end{align}
where $-1+1/p<s<2+1/p$, $s\neq1/p,1+1/p$, $1<p<\infty$, $q\in[1,\infty]$. We made here a slight abuse of notations identifying the conditions 
\begin{align*}
   \uu|_{\partial\Omega} =\zeta \nn,\quad \text{ and }\quad\uu|_{\partial\Omega}\cdot \nn =\zeta,\quad \text{ when }-1+1/p<s<1/p.
\end{align*}
However, when $s>1/p$, we truly mean that one has $\uu-(\uu\cdot\nn)\nn =\uu-\zeta\nn = 0$ on $\partial\Omega$.

For our upcoming related analysis, we first need to collect some additional information on the Robin Laplacian. Although the following result appears to be well known to experts, we were unable to locate a precise reference in the literature. We therefore include a sketch of the proof.

\begin{proposition}\label{prop:RobinHinfty} Let $\Omega$ be a bounded Lipschitz domain of $\RR^n$. For all $p\in(1,\infty)$, the (negative) Robin Laplacian $-\Delta_\mathcal{R}$ is an invertible sectorial operator of angle $0$ in $\L^p(\Omega)$. Furthermore, it has  a bounded $\mathbf{H}^\infty(\Sigma_\theta)$-functional calculus for all $\theta\in(0,\pi)$.
\end{proposition}

\begin{proof}As a positive self-adjoint operator $\L^2(\Omega)$, $(\D_2(-\Delta_{\mathcal{R}}),-\Delta_{\mathcal{R}})$ is an invertible $0$-sectorial operator on $\L^2(\Omega)$ which admits a bounded $\mathbf{H}^{\infty}(\Sigma_\theta)$-functional calculus for all $\theta\in(0,\pi)$. One can check that \cite[Cor.~2.18]{bookOuhabaz2005} applies, so that the generated semigroup $(e^{t\Delta_{\mathcal{R}}})_{t\geqslant 0}$ extends naturally  has a uniformly bounded (holomorphic) one on $\L^p(\Omega)$ for all $p\in[1,\infty]$ (resp. $p\in(1,\infty)$). Also, we have the bound
\begin{align}\label{eq:LpLqDecay}
    \lVert e^{t\Delta_{\mathcal{R}}} u\rVert_{\L^q(\Omega)} \lesssim_{p,q,n,\Omega} \frac{1}{t^{\frac{n}{2}(\frac{1}{p}-\frac{1}{q})}}\lVert  u\rVert_{\L^p(\Omega)}, 
\end{align}
for all $u\in\L^p(\Omega)$ and all $t>0$, provided $1\leqslant p\leqslant q\leqslant \infty$.
Now, notice that as in the proof of \cite[Thm.~8]{Davies1995}, one can deduce that there exists $c>0$, such that for all measurable sets $E,F\subset\Omega$, all $u\in\L^2(\Omega)$, all $t>0$
\begin{align}\label{eq:L2offdiag}
    \lVert {\car}_{F} e^{t\Delta_{\mathcal{R}}}({\car}_{E} u)\rVert_{\L^2(\Omega)} \lesssim_{n,\Omega} e^{-c \frac{\d(E,F)^2}{t}}\lVert  u\rVert_{\L^2(E)}.
\end{align}
Having \eqref{eq:LpLqDecay} and \eqref{eq:L2offdiag} in hand, one can apply \cite[Thm.~2.2]{BlunckKuntsmann2003} to deduce boundedness of the $\mathbf{H}^\infty(\Sigma_\theta)$-functional calculus on $\L^p(\Omega)$, for all $\theta\in(0,\pi)$, all $p\in(1,\infty)$.
\end{proof}

\begin{proposition}\label{prop:RobinHinftyPrecised} Let $\Omega$ be a bounded Lipschitz domain of $\RR^n$ with a connected $\mathcal{M}^{1+\beta,r}_{\W}(\epsilon)$-boundary, provided $0<\beta\leqslant1$, $1\leqslant r\leqslant \infty$, and $\epsilon>0$ sufficiently small. It holds
\begin{enumerate}
    \item for all $p\in(1,\infty)$, and all $s\in(1/p, 1+(\min(p,r)\beta+1)/p)$, $s\neq1+1/p$
    \begin{align*}
        -\Delta_\mathcal{R}\,:\,\begin{cases}
            \H^{s,p}(\Omega;\CC)\longrightarrow \H^{s-2,p}_0(\Omega;\CC),\qquad 1/p<s<1+1/p,\\
        \H^{s,p}_{\mathcal{R}}(\Omega;\CC)\longrightarrow \H^{s-2,p}(\Omega;\CC),\qquad 1+1/p<s<1 +(\min(p,r)\beta+1)/p,
        \end{cases}
    \end{align*}
    are isomorphisms, with $\H^{s,p}_{\mathcal{R}}(\Omega;\CC):=\H^{s,p}(\Omega;\CC)\cap\{\partial_\nn v+v|_{\partial\Omega}=0\}$;
    \item for all $p\in(1,\infty)$, and all $s\in(-2+1/p, 1+(\min(p,r)\beta+1)/p)$, $s-1/p\neq1$
    \begin{align}\label{eq:FractionalPowersRobin}
        (-\Delta_\mathcal{R})^{-s/2}\L^p(\Omega)=\begin{cases}
            \H^{s,p}_{\mathcal{R}}(\Omega;\CC),\quad 1+1/p<s<1+(\min(p,r)\beta+1)/p;\\
            \H^{s,p}(\Omega;\CC),\quad -1+1/p<s<1+1/p;\\
            \H^{s,p}_0(\Omega;\CC),\quad -2+1/p<s<1/p.
        \end{cases}
    \end{align}
    accompanied with canonical underlying isomorphisms ;
    \item $\{(-\Delta_\mathcal{R})^{-s/2}\L^p(\Omega)\}_{1<p<\infty,s\in\RR}$ is a complex interpolation scale.
\end{enumerate}
\end{proposition}

\begin{proof}Point \textit{(iii)} follows directly from Proposition~\ref{prop:RobinHinfty}. \newline
For simplicity we set $\beta_p^r:=\min(p,r)\beta/p$ We rather prove \textit{(i)} and \textit{(ii)}. To do, so we prove regularity of the following resolvent problem, provided $\lambda\in\Sigma_\mu$, $\mu\in[0,\pi)$,
\begin{equation*}\tag{R}\label{eq:RobinHomogeneousBCBddDomain}
    \left\{ \begin{array}{rllr}
        \lambda \mathfrak{p} -\Delta \mathfrak{p} &= f \text{, }&&\text{ in } \Omega\text{,}\\
        \partial_{\nn}\mathfrak{p}+\mathfrak{p}{|_{\partial\Omega}} &=0\text{, } &&\text{ on } \partial\Omega\text{.}
    \end{array}
    \right. 
\end{equation*}
following a way simplified version of \cite[Thm~6.2,~Thm~6.5~and~Meta-Thm~6.20]{BreitGaudin2025}. Take $s\in(-1+1/p,-1+\beta_p^r+1/p)$ and consider $f\in\Ccinfty(\Omega;\CC)\subset\L^2(\Omega;\CC)\cap\H^{s,p}(\Omega;\CC)$. As in \cite[Thm~6.2]{BreitGaudin2025}, we first regularize the boundary charts. The estimates below are uniform under this regularization, since convolution preserves the multiplier bounds by translation invariance and the cut-offs are fixed. According to the notations introduced in Section~\ref{sec:para}, we consider the covering given by $\mathcal U_0\Subset{\Omega}$ and a family of open sets $(\mathcal{U}_j)_{j\in\llb 1,N\rrb}$ such that $\bar{\Omega}\subset \cup_{j=0}^N \mathcal U^j$ and its subordinated partition of unity $(\chi_j)_{j\in\llb0,N\rrb}$ with respect to the covering
$\mathcal U_0,\dots,\mathcal U_N$ of ${\Omega}$. 
For $j\in\llb 1,N\rrb$, we consider the extension $\boldsymbol{\Phi}_j$ of $\varphi_j$ given by \eqref{eq:Phi} with inverse $\boldsymbol{\Phi}_j^{-1}$.  Setting $\boldsymbol{p}_j:= (\chi_j \mathfrak{p})\circ\boldsymbol{\Phi}_j$, $\boldsymbol{f}_j=\det(\nabla\boldsymbol{\Phi}_j)[(\chi_j f)\circ\boldsymbol{\Phi}_j]$, $\boldsymbol{g}_j:=-\det(\nabla \boldsymbol{\Phi}_j)[(\Delta\chi_j)\mathfrak{p}+2\nabla\chi_j\cdot\nabla \mathfrak{p}]\circ\boldsymbol{\Phi}_j$,
for each $j\in\llb1,N\rrb$ one can write
\begin{equation}\label{eq:RobinHomogeneousPerturbedBCBddDomainRn+}
    \left\{ \begin{array}{rllr}
        \lambda \boldsymbol{p}_j -\Delta \boldsymbol{p}_j &= \lambda[1-\det(\nabla \boldsymbol{\Phi}_j)]\boldsymbol{p}_j+ \boldsymbol{f}_j+ \boldsymbol{g}_j+\div((\mathbf{A}_j-\I_n)\nabla\boldsymbol{p}_j)\text{, }&&\text{ in } \RR^n_+\text{,}\\
        -\partial_{x_n}\boldsymbol{p}_j+\boldsymbol{p}_j{|_{\partial\RR^n_+}} &= \mathfrak{e}_n^\top(\mathbf{A}_j-\I_n)\nabla\boldsymbol{p}_j{|_{\partial\RR^n_+}}+[1-(1+|\nabla\varphi_j|^2)^{1/2}]\boldsymbol{p}_j{|_{\partial\RR^n_+}}\text{, } &&\text{ on } \partial\RR^n_+\\
        &\qquad+ [(\nabla'\chi_j\cdot\nabla'\varphi_j-\partial_{x_n}\chi_j)\mathfrak{p}]\circ\boldsymbol{\Phi}_j{|_{\partial\RR^n_+}}.
    \end{array}
    \right. 
\end{equation}
where $\mathbf{A}_j=\det(\nabla \boldsymbol{\Phi}_j)(\nabla \boldsymbol{\Phi}_j)^{-1}(\nabla \boldsymbol{\Phi}_j)^{-1}{}^{\top}$. By uniqueness and Proposition~\ref{prop:ResolvHalfSpaceRobin} applied to \eqref{eq:RobinHomogeneousPerturbedBCBddDomainRn+}, as well as by compact support, recalling that $s>-1+1/p$, one obtains
\begin{align*}
    &|\lambda|\lVert \boldsymbol{p}_j \rVert_{\H^{s,p}(\RR^n_+)} +\lVert \boldsymbol{p}_j \rVert_{\H^{s+2,p}(\RR^n_+)}\\
    &\lesssim_{p,s,n,\Omega} 
    |\lambda|\lVert \boldsymbol{p}_j \rVert_{\dot{\H}^{s,p}(\RR^n_+)} +\lVert \nabla^2\boldsymbol{p}_j \rVert_{\dot{\H}^{s,p}(\RR^n_+)}\\ 
    &\lesssim_{p,s,n,\Omega,\mu} 
    |\lambda| \lVert[1-\det(\nabla \boldsymbol{\Phi}_j)]\boldsymbol{p}_j \rVert_{\dot{\H}^{s,p}(\RR^n_+)} +\lVert ( \boldsymbol{f}_j ,\boldsymbol{g}_j ) \rVert_{\dot{\H}^{s,p}(\RR^n_+)}+\lVert \div((\mathbf{A}_j-\I_n)\nabla\boldsymbol{p}_j) \rVert_{\dot{\H}^{s,p}(\RR^n_+)}\\
    &\qquad \qquad + 
    |\lambda|^{\frac{1}{2}+(\frac{s}{2}-\frac{1}{2p})} \lVert \mathfrak{e}_n^\top(\mathbf{A}_j-\I_n)\nabla\boldsymbol{p}_j\rVert_{{\L}^{p}(\partial\RR^n_+)} +\lVert \mathfrak{e}_n^\top(\mathbf{A}_j-\I_n)\nabla\boldsymbol{p}_j \rVert_{\B^{s+1-1/p}_{p,p}(\partial\RR^n_+)}\\
    &\qquad\qquad + 
    |\lambda|^{\frac{1}{2}+(\frac{s}{2}-\frac{1}{2p})} \lVert [1-(1+|\nabla\varphi_j|^2)^{1/2}]\boldsymbol{p}_j\rVert_{{\L}^{p}(\partial\RR^n_+)}\\
    &\qquad + \lVert[1-(1+|\nabla\varphi_j|^2)^{1/2}]\boldsymbol{p}_j \rVert_{\B^{s+1-1/p}_{p,p}(\partial\RR^n_+)}\\
     &\qquad\qquad + 
    |\lambda|^{\frac{1}{2}+(\frac{s}{2}-\frac{1}{2p})} \lVert [(\nabla'\chi_j\cdot\nabla'\varphi_j-\partial_{x_n}\chi_j)\mathfrak{p}]\circ\boldsymbol{\Phi}_j\rVert_{{\L}^{p}(\partial\RR^n_+)}\\
    &\qquad\qquad+ \lVert [(\nabla'\chi_j\cdot\nabla'\varphi_j-\partial_{x_n}\chi_j)\mathfrak{p}]\circ\boldsymbol{\Phi}_j\rVert_{\B^{s+1-1/p}_{p,p}(\partial\RR^n_+)}.
\end{align*}
By multiplier estimates, Proposition~\ref{prop:embeddingmultipliers},
\begin{align*}
    &\lesssim_{p,s,n} |\lambda| \lVert 1-\det(\nabla \boldsymbol{\Phi}_j)\rVert_{\mathcal{M}^{s,p}_{\H, \tt or}(\RR^n_+)}\lVert\boldsymbol{p}_j \rVert_{{\H}^{s,p}(\RR^n_+)} +\lVert ( \boldsymbol{f}_j ,\boldsymbol{g}_j ) \rVert_{{\H}^{s,p}(\RR^n_+)}\\
    &\qquad \qquad + \lVert\mathbf{A}_j-\I_n\rVert_{\mathcal{M}^{s+1,p}_{\H, \tt or}(\RR^n_+)}\lVert \nabla\boldsymbol{p}_j \rVert_{{\H}^{s+1,p}(\RR^n_+)}\\
    &\qquad \qquad + 
    |\lambda|^{\frac{1}{2}+(\frac{s}{2}-\frac{1}{2p})} \lVert \mathbf{A}_j-\I_n\rVert_{\L^\infty(\RR^{n-1})}\lVert\nabla\boldsymbol{p}_j\rVert_{{\L}^{p}(\partial\RR^n_+)}\\
    &\qquad \qquad + \lVert \mathbf{A}_j{|_{\partial\RR^n_+}}-\I_n\rVert_{\mathcal{M}^{s+1-1/p,p,p}_{\B, \tt or}(\RR^n_+)}\lVert \nabla\boldsymbol{p}_j \rVert_{\B^{s+1-1/p}_{p,p}(\partial\RR^n_+)}\\
    &\qquad\qquad + 
    |\lambda|^{\frac{1}{2}+(\frac{s}{2}-\frac{1}{2p})} \lVert 1-(1+|\nabla'\varphi_j|^2)^{1/2}\rVert_{\L^\infty(\RR^{n-1})} \lVert \boldsymbol{p}_j\rVert_{{\L}^{p}(\partial\RR^n_+)}\\
    &\qquad \qquad +  \lVert 1-(1+|\nabla'\varphi_j|^2)^{1/2}\rVert_{\mathcal{M}^{s+1-1/p,p,p}_{\B, \tt or}(\RR^n_+)} \lVert\boldsymbol{p}_j \rVert_{\B^{s+1-1/p}_{p,p}(\partial\RR^n_+)}\\
    &\qquad\qquad +  |\lambda|^{\frac{1}{2}+(\frac{s}{2}-\frac{1}{2p})}\big(1+\lVert \nabla'\varphi_j\rVert_{\L^\infty(\RR^{n-1})}\big)^2 \lVert\mathfrak{p}\rVert_{\L^{p}(\partial\Omega)}\\
    &\qquad\qquad+ \big(1+\lVert \nabla'\varphi_j\rVert_{\mathcal{M}^{s+1-1/p,p,p}_{\B, \tt or}(\RR^{n-1})}\big)^2 \lVert\mathfrak{p}\rVert_{\B^{s+1-1/p}_{p,p}(\partial\Omega)}.
\end{align*}
However, by the trace theorem for multipliers, Theorem~\ref{thm:LiftTraceMultiplier}, the smallness assumption, and $0<s+1-1/p<\beta$, see Proposition~\ref{prop:embeddingmultipliers},
\begin{align*}
    \lVert 1-\det(\nabla \boldsymbol{\Phi}_j)\rVert_{\mathcal{M}^{s,p}_{\H, \tt or}(\RR^n_+)}+&\lVert\mathbf{A}_j-\I_n\rVert_{\mathcal{M}^{s+1,p}_{\H, \tt or}(\RR^n_+)}+ \lVert 1-(1+|\nabla'\varphi_j|^2)^{1/2}\rVert_{\mathcal{M}^{s+1-1/p,p,p}_{\B, \tt or}(\RR^n_+)}\\& \lesssim_{p,s,n} \lVert \nabla'\varphi_j\rVert_{\mathcal{M}_{\B,\tt or}^{s+1-1/p,p,p}(\RR^{n-1})}\lesssim_{p,s,n} \lVert \nabla'\varphi_j\rVert_{\mathcal{M}_{\W,\tt or}^{\beta,r}(\RR^{n-1})} \lesssim_{p,s,n}\epsilon.
\end{align*}
Consequently, we have obtained\footnote{To throw away  the $\L^p(\partial\RR^n_+)$-termes, use the trace theorem $(\H^{s-1,p}_0(\RR^n_+),\H^{s+1}(\RR^n_+))_{\theta,1}=\B^{1/p}_{p,1}(\RR^n_+)\rightarrow\L^p(\partial\RR^n_+)$.},
\begin{align*}
    &|\lambda|\lVert \boldsymbol{p}_j \rVert_{\H^{s,p}(\RR^n_+)} +\lVert \boldsymbol{p}_j \rVert_{\H^{s+2,p}(\RR^n_+)}\\
    &\lesssim_{p,s,n,\Omega,\mu} 
    \epsilon\big[|\lambda| \lVert\boldsymbol{p}_j \rVert_{\dot{\H}^{s,p}(\RR^n_+)} +\lVert \boldsymbol{p}_j \rVert_{\H^{s+2,p}(\RR^n_+)}\big] +\lVert ( \boldsymbol{f}_j ,\boldsymbol{g}_j ) \rVert_{{\H}^{s,p}(\RR^n_+)}+ \lVert \mathfrak{p}\rVert_{\H^{s+1,p}(\Omega)}.
\end{align*}
Choosing $\epsilon>0$, small enough, we are left with
\begin{align*}
    |\lambda|\lVert \boldsymbol{p}_j \rVert_{\H^{s,p}(\RR^n_+)} +\lVert \boldsymbol{p}_j \rVert_{\H^{s+2,p}(\RR^n_+)} \lesssim_{p,s,n,\Omega,\mu} \lVert \chi_j f \rVert_{{\H}^{s,p}(\Omega)} + \lVert  \mathfrak{p} \rVert_{{\H}^{s+1,p}(\Omega)}.
\end{align*}
Hence, summing up of $j$, we have obtained
\begin{align*}
   (1+|\lambda|)\lVert \mathfrak{p}\rVert_{\H^{s,p}(\Omega)} +\lVert \mathfrak{p}\rVert_{\H^{s+2,p}(\Omega)}\lesssim_{p,s,n,\Omega,\mu} \lVert f \rVert_{{\H}^{s,p}(\Omega)} + \lVert  \mathfrak{p} \rVert_{{\H}^{s+1,p}(\Omega)}.
\end{align*}
By interpolation inequalities
\begin{align*}
   &(1+|\lambda|)\lVert \mathfrak{p}\rVert_{\H^{s,p}(\Omega)} +\lVert \mathfrak{p}\rVert_{\H^{s+2,p}(\Omega)}\\
    &\qquad \lesssim_{p,s,n,\Omega,\mu} \lVert f \rVert_{{\H}^{s,p}(\Omega)} + \kappa \lVert  \mathfrak{p} \rVert_{{\H}^{s+2,p}(\Omega)} + \frac{1}{\kappa}\lVert  \mathfrak{p} \rVert_{{\H}^{s,p}(\Omega)}, \qquad\forall \kappa>0,
\end{align*}
so that for $\kappa>0$ small enough
\begin{align}\label{eq:IncompleteRobinResolvEstOmega}
   (1+|\lambda|)\lVert \mathfrak{p}\rVert_{\H^{s,p}(\Omega)} +\lVert \mathfrak{p}\rVert_{\H^{s+2,p}(\Omega)}\lesssim_{p,s,n,\Omega,\mu} \lVert f \rVert_{{\H}^{s,p}(\Omega)} + \lVert  \mathfrak{p} \rVert_{{\H}^{s,p}(\Omega)}, \qquad\forall \kappa>0,
\end{align}
Since, $\Omega$ is bounded, we also have
\begin{align}\label{eq:SqrtresolvnegativeEst}
    \lVert (\lambda\I-\Delta_\mathcal{R})^{-1}\rVert_{\mathcal{L}(\H^{-1,2}_0(\Omega),\L^2(\Omega))} \lesssim_{\mu,\Omega} \frac{1}{(1+|\lambda|)^{1/2}}.
\end{align}
For $n=2$, set $p_0=3$. Indeed, for $p\in(3/2,3)$ and $0<s<1/p$, one has $0<1/p-s/2<1-s$, so that one may interpolate $\D_2((-\Delta_\mathcal{R})^{1/2})=\H^{1,2}(\Omega)$ with $\L^r(\Omega)$, $1/r=(1/p-s/2)/(1-s)$, and argue by duality for $s<0$. For $n\geqslant3$, set $\frac{1}{p_0}:=\max(\frac{1}{2}-\frac{1}{2(n-1)},\frac{1}{n})$. For all $s\in(-1+1/p,-1+\beta_p^r+1/p)$ such that $\max(-1,-1+n/p-n/2)<s\leqslant \min(0,n/p-n/2)$, it holds
\begin{align*}
    \L^2(\Omega)\hookrightarrow\H^{s,p}(\Omega)\hookrightarrow\H^{-1,2}_0(\Omega),\qquad p\in(p_0',p_0).
\end{align*}
this, combined with \eqref{eq:SqrtresolvnegativeEst}, yields
\begin{align*}
    \lVert  \mathfrak{p} \rVert_{{\H}^{s,p}(\Omega)} \lesssim_{p,s,n,\Omega} \lVert  \mathfrak{p} \rVert_{\L^2(\Omega)} \lesssim_{p,s,n,\Omega,\mu} \lVert  f \rVert_{\H^{-1,2}_0(\Omega)} \lesssim_{p,s,n,\Omega,\mu} \lVert  f \rVert_{\H^{s,p}(\Omega)}.
\end{align*}
Thus, we can bound
\begin{align}\label{eq:CorrectRobinResolvEstOmega}
   (1+|\lambda|)\lVert \mathfrak{p}\rVert_{\H^{s,p}(\Omega)} +\lVert \mathfrak{p}\rVert_{\H^{s+2,p}(\Omega)}\lesssim_{p,s,n,\Omega,\mu} \lVert f \rVert_{{\H}^{s,p}(\Omega)}.
\end{align}
 By Proposition~\ref{prop:RobinHinfty} combined with complex interpolation and duality, one has bounded  $\mathbf{H}^\infty$-calculus for the Robin Laplacian for all $2|\frac{1}{p}-\frac{1}{2}|+|s|<1$ on $\H^{s,p}(\Omega)$, $s\in(-1+1/p,1/p)$. In particular, this holds true for all $p\in(p_0',p_0)$, since $p_0\leqslant 3$. In particular,
\begin{align*}
    (1+|\lambda|)\lVert \mathfrak{p}\rVert_{\H^{s,p}(\Omega)} \lesssim_{p,s,n,\Omega,\mu} \lVert f \rVert_{{\H}^{s,p}(\Omega)},\qquad \forall s\in(-1+1/p,1/p),\quad\forall p\in(p_0',p_0).
\end{align*}
The preceding resolvent bound, applied to \eqref{eq:IncompleteRobinResolvEstOmega}, implies that \eqref{eq:CorrectRobinResolvEstOmega} remains valid for all $s\in(-1+1/p,-1+\beta_p^r+1/p)$, and all $p\in(p_0',p_0)$. In particular, \eqref{eq:FractionalPowersRobin} holds for any $p\in(p_0',p_0)$, with the more precise isomorphism
\begin{align*}
    (-\Delta_\mathcal{R})^{1/2}\,:\H^{1,p}(\Omega;\CC)\longrightarrow \L^{p}(\Omega;\CC),\qquad p\in(p_0',p_0)
\end{align*}
which, by duality turns into an isomorphism
\begin{align}\label{eq:NegativSqrtProp}
    (-\Delta_\mathcal{R})^{1/2}\,:\L^p(\Omega;\CC)\longrightarrow \H^{-1,p}_0(\Omega;\CC),\qquad p\in(p_0',p_0),
\end{align}
so that
\begin{align}\label{eq:Sqrtresolvnegatifp}
    \lVert (\lambda\I-\Delta_\mathcal{R})^{-1}\rVert_{\mathcal{L}(\H^{-1,p}_0(\Omega),\L^p(\Omega))} \lesssim_{p,s,n,\mu,\Omega} \frac{1}{(1+|\lambda|)^{1/2}}\qquad p\in(p_0',p_0).
\end{align}
Now, we proceed by induction setting $p_{k+1}:=p_k+1$, $k\in\NN$. By $\mathbf{H}^\infty$-calculus on $\L^q$, for $q\in(p_{k}',p_k)$, one can apply complex interpolation between $\D_q((-\Delta_\mathcal{R})^{1/2})=\H^{1,q}(\Omega;\CC)$ and $\L^r$, for any $r\in(1,\infty)$ and duality, so that we obtain that the Robin Laplacian has bounded $\mathbf{H}^\infty$-calculus on $\H^{s,p}(\Omega)$ for all $s\in(-1+1/p,1/p)$ for all $p\in(p_{k+1}',p_{k+1})$. Indeed, for $0<s<1/p$ we choose $1/q\in(1/p_k,1-1/p_k)$ so that $0<1/p-s/q<1-s$, and set $1/r=(1/p-s/q)/(1-s)$. Such a choice is possible since $p<p_k+1$ and $s<1/p$. The negative indices follow by duality. This allows to transform \eqref{eq:IncompleteRobinResolvEstOmega} into \eqref{eq:CorrectRobinResolvEstOmega} for all such $p$. In particular, since $\D_p^s(-\Delta_\mathcal{R})\subset\H^{s+2,p}(\Omega)$ when $-1+1/p<s<-1+\beta_p^r+1/p$,  by complex interpolation  \eqref{eq:NegativSqrtProp} remains valid for any $p\in(p_{k+1}',p_{k+1})$, then so does \eqref{eq:Sqrtresolvnegatifp}. This finishes the induction. Since it holds for any $k\in\NN$, the result is then valid for all $p\in(1,\infty)$ and all $-1+1/p<s<-1+\beta_p^r+1/p$ in \eqref{eq:CorrectRobinResolvEstOmega}. Duality applied to the case $s\in(-1+1/p,1+1/p)$ yields the isomorphism property for $s\in(-2+1/p,-1+1/p]$, which finishes the proof.
\end{proof}

\begin{corollary}\label{cor:PoissonRobinPb}Let $\Omega$ be a bounded Lipschitz domain of $\RR^n$ with $\mathcal{M}^{1+\beta,r}_{\W}(\epsilon)$-boundary, provided $\beta>0$, $1\leqslant r\leqslant \infty$, and $\epsilon>0$ is sufficiently small. Then, provided $p\in(1,\infty)$, $q\in[1,\infty]$ and $s\in(-1+1/p,1/p)$, for any $\uu\in\B^{s}_{p,q}(\Omega;\CC^n)$ and $\zeta\in\B^{s-1/p}_{p,q}(\partial\Omega;\CC)$ the problem \eqref{eq:Robin} admits a unique solution $\mathfrak{p}\in\B^{s+1}_{p,q}(\Omega;\CC)$ with the estimate
\begin{align*}
    \lVert \nabla \mathfrak{p}\rVert_{\B^{s}_{p,q}(\Omega)} +\lVert \mathfrak{p}|_{\partial\Omega}\rVert_{\B^{s+1-1/p}_{p,q}(\partial\Omega)} \lesssim_{p,s,n,\Omega}\lVert \mathfrak{p}\rVert_{\B^{s+1}_{p,q}(\Omega)} \lesssim_{p,s,n,\Omega} \lVert \uu\rVert_{\B^{s}_{p,q}(\Omega)}+\lVert \zeta\rVert_{\B^{s-1/p}_{p,q}(\partial\Omega)}.
\end{align*}
When $p=q$, a similar result holds for Bessel potential spaces, \newline
replacing $(\B^{s}_{p,q},\B^{s+1}_{p,q})$ by $(\H^{s,p},\H^{s+1,p})$.
\end{corollary}

\begin{proof} We prove the result for Bessel potential-type spaces, the case of Besov-type spaces will follow by real interpolation. Uniqueness follows by linearity and the invertibility of the Robin Laplacian provided by Proposition~\ref{prop:RobinHinftyPrecised}.

\noindent \textbf{Step 1:} The case $\zeta=0$. Let $\uu\in\C^\infty(\bar\Omega;\CC^n)\subset\L^2(\Omega;\CC^n)\cap\H^{s,p}(\Omega;\CC^n)$.

Then it holds that $\mathfrak{p}=(-\Delta_\mathcal{R})^{-1}[-\div\uu] = (-\Delta_\mathcal{R})^{-1/2}[\nabla(-\Delta_\mathcal{R})^{-1/2}]^\ast \uu$ satisfies \eqref{eq:Robin}, and by Proposition~\ref{prop:RobinHinftyPrecised} it holds
\begin{align*}
    \lVert \mathfrak{p}\rVert_{\H^{s+1,p}(\Omega)}=&\lVert (-\Delta_\mathcal{R})^{-1/2}[\nabla(-\Delta_\mathcal{R})^{-1/2}]^\ast \uu\rVert_{\H^{s+1,p}(\Omega)}\\
    &\lesssim_{p,s,n,\Omega}\lVert [\nabla(-\Delta_\mathcal{R})^{-1/2}]^\ast \uu\rVert_{\H^{s,p}(\Omega)}\lesssim_{p,s,n,\Omega}\lVert  \uu\rVert_{\H^{s,p}(\Omega)},
\end{align*}
and the result extends by density. 

\noindent \textbf{Step 2:} 
 To do, so we prove regularity of the following problem
\begin{equation*}\tag{R}\label{eq:RobinInHomogeneousBCBddDomain}
    \left\{ \begin{array}{rllr}
         -\Delta \mathfrak{p} &= 0 \text{, }&&\text{ in } \Omega\text{,}\\
        \partial_{\nn}\mathfrak{p}+\mathfrak{p}{|_{\partial\Omega}} &=-\zeta\text{, } &&\text{ on } \partial\Omega\text{.}
    \end{array}
    \right. 
\end{equation*}
for $\zeta\in\H^{-1/2,2}(\partial\Omega;\CC)\cap\B^{s-1/p}_{p,p}(\partial\Omega;\CC)$.  Setting
\begin{align*}
    \boldsymbol{p}_j&:= (\chi_j \mathfrak{p})\circ\boldsymbol{\Phi}_j,\quad \boldsymbol{f}_j:=-\det(\nabla \boldsymbol{\Phi}_j)[\nabla\chi_j\cdot\nabla \mathfrak{p}]\circ\boldsymbol{\Phi}_j,\\
    \boldsymbol{F}_j&:=\det(\nabla \boldsymbol{\Phi}_j)(\nabla \boldsymbol{\Phi}_j)^{-1}[\mathfrak{p}\nabla\chi_j]\circ\boldsymbol{\Phi}_j,\quad \boldsymbol{\zeta}_j=(1+|\nabla'\varphi_j|^2)^{1/2}(\chi_j\zeta)\circ\boldsymbol{\Phi}_j
\end{align*}
for each $j\in\llb1,N\rrb$ one can write
\begin{equation}\label{eq:RobinInHomogeneousPerturbedBCBddDomainRn+}
    \left\{ \begin{array}{rllr}
         \boldsymbol{p}_j -\Delta \boldsymbol{p}_j &=   \boldsymbol{p}_j+\boldsymbol{f}_j- \div \boldsymbol{F}_j+\div((\mathbf{A}_j-\I_n)\nabla\boldsymbol{p}_j)\text{, }&&\text{ in } \RR^n_+\text{,}\\
        -\partial_{x_n}\boldsymbol{p}_j+\boldsymbol{p}_j{|_{\partial\RR^n_+}} &= \mathfrak{e}_n^\top(\mathbf{A}_j-\I_n)\nabla\boldsymbol{p}_j{|_{\partial\RR^n_+}}+[1-(1+|\nabla\varphi_j|^2)^{1/2}]\boldsymbol{p}_j{|_{\partial\RR^n_+}}\text{, } &&\text{ on } \partial\RR^n_+\\
        &\qquad+ \underbrace{[(\nabla'\chi_j\cdot\nabla'\varphi_j-\partial_{x_n}\chi_j)\mathfrak{p}]\circ\boldsymbol{\Phi}_j{|_{\partial\RR^n_+}}}_{=-\boldsymbol{F}_{jn}|_{\partial\RR^n_+}=-\mathfrak{e}_n\cdot\boldsymbol{F}_{j}|_{\partial\RR^n_+}} - \boldsymbol{\zeta}_j.
    \end{array}
    \right. 
\end{equation}
Applying Proposition~\ref{prop:RobinInhomWeakRn+Shifted}, proceeding as in the proof of Proposition~\eqref{prop:RobinHinftyPrecised}, we are left with the estimate,
\begin{align*}
    \lVert \boldsymbol{p}_j \rVert_{\H^{s+1,p}(\RR^n_+)}&\lesssim_{p,s,n,\Omega}  \epsilon\big[\lVert \boldsymbol{p}_j \rVert_{\H^{s+1,p}(\RR^n_+)}\big] +\lVert \boldsymbol{p}_j  \rVert_{{\H}^{s-1,p}(\RR^n_+)} +\lVert \boldsymbol{f}_j  \rVert_{{\H}^{s-1,p}(\RR^n_+)} +\lVert \boldsymbol{F}_j  \rVert_{{\H}^{s,p}(\RR^n_+)}\\
    &\qquad + \lVert\boldsymbol{\zeta}_j\rVert_{\B^{s-1/p}_{p,p}(\partial\RR^n_+)}.
\end{align*}
By \eqref{retractsBspqMultip} applied to the last term, and choosing $\epsilon>0$ small enough, one obtains
\begin{align*}
    \lVert \boldsymbol{p}_j \rVert_{\H^{s+1,p}(\RR^n_+)}\lesssim_{p,s,n,\Omega,\mu}  \lVert \mathfrak{p}\rVert_{\H^{s,p}(\Omega)} + \lVert{\zeta}\rVert_{\B^{s-1/p}_{p,p}(\partial\Omega)}.
\end{align*}
Summing up over $0\leqslant j\leqslant N$, we deduce
\begin{align*}
    \lVert \mathfrak{p} \rVert_{\H^{s+1,p}(\Omega)}\lesssim_{p,s,n,\Omega}  \lVert \mathfrak{p}\rVert_{\H^{s,p}(\Omega)} + \lVert{\zeta}\rVert_{\B^{s-1/p}_{p,p}(\partial\Omega)}.
\end{align*}
By contradiction and compactness argument, since $\H^{s+1,p}(\Omega;\CC)\hookrightarrow\H^{s,p}(\Omega;\CC)$ is compact, one deduces
\begin{align*}
    \lVert \mathfrak{p} \rVert_{\H^{s+1,p}(\Omega)}\lesssim_{p,s,n,\Omega}   \lVert{\zeta}\rVert_{\B^{s-1/p}_{p,p}(\partial\Omega)}.
\end{align*}
This finishes the proof.
\end{proof}

The following proposition for the spaces as given in \eqref{eq:ReducedScaleHsp0}--\eqref{eq:ReducedScaleBspq} is then an immediate consequence of Corollary~\ref{cor:PoissonRobinPb} whose details are left to the reader.

\begin{proposition}\label{prop:AdaptedlerayProjAllSpaces}Let $\Omega$ be a bounded Lipschitz domain of $\RR^n$ with $\mathcal{M}^{1+\beta,r}_{\W}(\epsilon)$, provided $\beta>0$, $1\leqslant r\leqslant \infty$, and $\epsilon>0$ sufficiently small. Then, for all $p\in(1,\infty)$, $q\in[1,\infty]$ and $s\in(-1+1/p,1/p)$, $\PP_{\mathcal{S},\Omega}$ extends uniquely as a bounded linear operator
\begin{align*}
    \PP_{\mathcal{S},\Omega}\,:\,\begin{cases}
        \check{\mathcal{B}}^{s}_{p,q}(\Omega)\longrightarrow \check{\mathcal{B}}^{s,\sigma}_{p,q}(\Omega),\\
        \check{\mathcal{H}}^{s,p}(\Omega)\longrightarrow \check{\mathcal{H}}^{s,p}_{\sigma}(\Omega),
    \end{cases}
\end{align*}
inducing the topological Hodge-type decompositions
\begin{align*}
    \check{\mathcal{H}}^{s,p}(\Omega)= \check{\mathcal{H}}^{s,p}_{\sigma}(\Omega)\oplus \check{\mathrm{G}}^{s,p}(\Omega) \quad\text{ and }\quad\check{\mathcal{B}}^{s}_{p,q}(\Omega)= \check{\mathcal{B}}^{s,\sigma}_{p,q}(\Omega)\oplus \check{\mathrm{G}}^{s}_{p,q}(\Omega),
\end{align*}
where $\check{\mathrm{G}}^{s}_{p,q}(\Omega) = \{ (\nabla\mathfrak{p},-\mathfrak{p}|_{\partial\Omega}),\quad\mathfrak{p}\in\B^{s+1}_{p,q}(\Omega;\CC)\}$, and a similar description in the case of Bessel potential spaces.
\end{proposition}

\subsection{The definition of extended Stokes--Shell operator by its sesquilinear form.}\label{sec:StokesShellHilbert}

Here is the analysis of the linear Stokes-Shell operator in  the Hilbertian setting, introducing the sesquilinear giving access to unique weak solutions for linearized (resolvent problem) even on a domain with pure Lipschitz boundary.

\begin{definition}[Extended Fluid Structure sesquilinear form]\leavevmode\newline
Let $\Omega\subset\RR^n$ be a bounded Lipschitz domain. We set
\begin{align*}
    \widetilde{\mathcal{L}}^2(\Omega):=\L^2(\Omega;\CC^n)\times \D_{2,\circ}(\Delta_{\partial\Omega})\times\L^2( \partial\Omega;\CC ),
\end{align*}
then
\begin{align*}
    \H&:=\widetilde{\mathcal{L}}^2_{\sigma}(\Omega):= \{ (\uu,\eta,\zeta)\in\L^2_{\sigma}(\Omega)\times \D_{2,\circ}(\Delta_{\partial\Omega})\times\L^2_\circ( \partial\Omega ):\uu\cdot\nn|_{\partial\Omega}=\zeta\},\\
   \text{ and }\quad \mathcal{V}&:=\widetilde{\mathcal{H}}^{1,2}_{\sigma}(\Omega):= \{ (\uu,\eta,\zeta)\in\H^{1,2}_{\sigma}(\Omega)\times \D_{2,\circ}((-\Delta_{\partial\Omega})^{3/2})\times\H^{1,2}_\circ( \partial\Omega ):\uu|_{\partial\Omega}=\zeta\nn\}
\end{align*}
Here, $\widetilde{\mathcal{L}}^2(\Omega)$ is endowed with its natural norm
\begin{align*}
    \lVert (\uu,\eta,\zeta)\rVert_{\widetilde{\mathcal{L}}^2(\Omega)}^2=\lVert \uu\rVert_{\L^2(\Omega)}^2+\lVert \Delta_{\partial\Omega}\eta\rVert_{\L^2(\partial\Omega)}^2+\lVert \zeta\rVert_{\L^2(\partial\Omega)}^2
\end{align*}
and its inherited inner product.

Let $\alpha>0$ and set the  \emph{Stokes--Shell sesquilinear form} $(\D(\mathfrak{a}_{\mathcal{S}}),\mathfrak{a}_\mathcal{S})$ with form domain $\D(\mathfrak{a}_{\mathcal{S}}):=\widetilde{\mathcal{H}}^{1,2}_{\sigma}(\Omega)$ on $\H=\widetilde{\mathcal{L}}^2_{\sigma}(\Omega)$  as
\begin{align*}
    \mathfrak{a}_{\mathcal{S}}\,:\,\D(\mathfrak{a}_{\mathcal{S}})\times \D(\mathfrak{a}_{\mathcal{S}}) &\longrightarrow \CC\\
    ((\uu,\eta,\zeta) , (\vv,\xi,\chi))&\longmapsto  2\langle \DD \iota \uu, \DD  \iota \vv\rangle_{\Omega} -\langle\Delta_{\partial\Omega}\zeta,\Delta_{\partial\Omega}\xi\rangle_{\partial\Omega}\\&\qquad\qquad\qquad+\langle\Delta_{\partial\Omega}\eta,\Delta_{\partial\Omega}\chi\rangle_{\partial\Omega}+\alpha\langle\nabla_{\partial\Omega}\zeta,\nabla_{\partial\Omega}\chi\rangle_{\partial\Omega}
\end{align*}
Here the two brackets involving $\Delta_{\partial\Omega}$ are understood by duality. For instance,
\begin{align*}
    \langle\Delta_{\partial\Omega}\zeta,\Delta_{\partial\Omega}\xi\rangle_{\partial\Omega}
    =\langle(-\Delta_{\partial\Omega})^{1/2}\zeta,(-\Delta_{\partial\Omega})^{3/2}\xi\rangle_{\L^2(\partial\Omega)}.
\end{align*}
\end{definition}

\begin{remark}This approach enables us to construct the extended fluid--structure, or Stokes--shell, operator under minimal assumptions on the boundary, without imposing excessive smoothness on the domain~$\Omega$. Although this construction is not groundbreaking, it appears to be new. Its main purpose is to avoid, as far as possible, artificial regularity assumptions in the definition of the operator and to obtain a nearly sharp linear elliptic regularity theory relative to the regularity of the boundary.

The limited boundary regularity entails a loss of elliptic regularity for the surface Laplacian and, consequently, a loss of regularity for the coupled system as a whole. This makes the derivation of resolvent estimates more delicate, since even at the level of the linear theory one cannot directly use the standard test functions.
\end{remark}

We show that the sesquilinear form and its associated weak problem allows us to construct the extended Stokes-shell operator on Lipschitz domains.

\begin{proposition}\label{prop:DefStokesShellOp}Let $\Omega\subset\RR^n$ be a bounded Lipschitz domain with a connected $\mathcal{M}_{\H}^{3/2,2}(1)$-boundary. Let $\alpha>0$. The unbounded sesquilinear form $(\D(\mathfrak{a}_{\mathcal{S}}),\mathfrak{a}_\mathcal{S})$ with $\D(\mathfrak{a}_{\mathcal{S}})=\widetilde{\mathcal{H}}^{1,2}_{\sigma}(\Omega)$ on $\widetilde{\mathcal{L}}^2_{\sigma}(\Omega)$ is
\begin{enumerate}
    \item Densely defined, i.e. $\overline{\widetilde{\mathcal{H}}^{1,2}_{\sigma}(\Omega)}^{\lVert\rVert_{\L^2(\Omega)\times\D_2(\Delta_{\partial\Omega})\times\L^2(\partial\Omega)}} = \widetilde{\mathcal{L}}^2_{\sigma}(\Omega)$;
    \item Accretive with
    \begin{align*}
        \Re e\,\mathfrak{a}_\mathcal{S}((\uu,\eta,\zeta) , (\uu,\eta,\zeta) ) =2\lVert\DD \uu\rVert_{\L^2(\Omega)}^2 + \alpha\lVert\nabla_{\partial\Omega} \zeta\lVert_{\L^2(\partial\Omega)}^2\geqslant 0.
    \end{align*}
    \item \textbf{NOT} a closed sesquilinear form;
    \item Yet, for any $(\ff,\phi,\Gamma)\in\widetilde{\mathcal{L}}^2_{\sigma}(\Omega)$, there exists a unique $(\uu,\eta,\zeta)\in {\widetilde{\mathcal{H}}^{1,2}_{\sigma}(\Omega)}$ such that
    \begin{align*}
         &\mathfrak{a}_{\mathcal{S}} ((\uu,\eta,\zeta) , (\vv,\xi,\chi))= \langle \ff ,\vv\rangle_{\L^2(\Omega)} + \langle \Delta_{\partial\Omega}\phi ,\Delta_{\partial\Omega}\xi\rangle_{\L^2(\partial\Omega)} + \langle \Gamma ,\chi\rangle_{\L^2(\partial\Omega)},\\
    &\qquad\forall (\vv,\xi,\chi)\in{\widetilde{\mathcal{H}}^{1,2}_{\sigma}(\Omega)}.
    \end{align*}
    Furthermore, there exists a unique $\mathfrak{p}\in\L^2(\Omega)$ such that
    \begin{align*}
        -\div(\TT(\uu,\mathfrak{p}))=\ff \text{ in }\H^{-1,2}(\Omega;\CC^n),\quad\text{ and }\quad \nn^\top\TT(\uu,\mathfrak{p})\nn \in\H^{-1/2,2}_{\circ}(\partial\Omega;\CC).
    \end{align*}
\end{enumerate}
In particular, it realizes the unbounded, closed, densely defined  and invertible linear operator $(\D(\mathcal{A}_\mathcal{S}),\mathcal{A}_\mathcal{S})$ on $\widetilde{\mathcal{L}}^2_{\sigma}(\Omega)$ with domain description
\begin{align*}
    \D(\mathcal{A}_\mathcal{S})=\{(\uu,\eta,\zeta) \in\widetilde{\mathcal{H}}^{1,2}_{\sigma}(\Omega):& \zeta\in\D_{2,\circ}(\Delta_{\partial\Omega}),\\
    &\,\,\exists! \mathfrak{p}\in\L^2(\Omega),\,\div(\TT(\uu,\mathfrak{p}))=-\ff\in\L^2_{\sigma}({\Omega}),\\&\quad-\alpha\Delta_{\partial\Omega}\zeta+\Delta_{\partial\Omega}^2\eta+\nn^\top\TT(\uu,\mathfrak{p})\nn=\ff\cdot\nn|_{\partial\Omega}\in\L^2_\circ(\partial\Omega)\}.
\end{align*}
and the following explicit formula is valid for all $(\uu,\eta,\zeta)\in\D(\mathcal{A}_\mathcal{S})$,
\begin{align*}
    \mathcal{A}_\mathcal{S}\begin{bmatrix}
        \uu\\
        \eta\\
        \zeta
    \end{bmatrix}=\begin{bmatrix}
        -\div(\TT(\uu,\mathfrak{p}))\\
        -\zeta\\
        -\alpha\Delta_{\partial\Omega}\zeta+\Delta_{\partial\Omega}^2\eta+\nn^\top\TT(\uu,\mathfrak{p})\nn
    \end{bmatrix}\in \L^2_{\sigma}(\Omega)\times\D_2(\Delta_{\partial\Omega})\times\L^2(\partial\Omega).
\end{align*}
\end{proposition}

\begin{remark}Before starting the proof, we highlight why we require a boundary in the class $\mathcal{M}_{\H}^{3/2,2}(1)$, although the weak formulation may \textit{a priori} still make sense on a generic bounded Lipschitz domain. On a Lipschitz domain, the vector traction $\TT(\uu,\mathfrak{p})\nn$ belongs to $\H^{-1/2,2}(\partial\Omega;\CC^n)$ at energy regularity, provided $\operatorname{div}\TT(\uu,\mathfrak{p})\in \L^2(\Omega;\CC^n)$.
Set $\mathcal{X}_\circ:=\{\chi\in \H^{1,2}_\circ(\partial\Omega):\chi\nn\in \H^{1/2,2}(\partial\Omega;\CC^n)\}$; compare \cite[Sec.~6]{GesztesyMitrea2011}.
The natural extension of Green's formula by duality identifies the abstract normal traction on $\mathcal{X}_\circ$ through $\langle \nn^\top\TT(\uu,\mathfrak{p})\nn,\chi\rangle_{\partial\Omega}:=\langle \TT(\uu,\mathfrak{p})\nn,\chi\nn\rangle_{\partial\Omega}$.
Any extension belonging to $\H^{-1,2}(\partial\Omega)$, when it exists, is determined only modulo $\mathcal{X}_\circ^\perp:=\{\mathfrak{r}\in \H^{-1,2}(\partial\Omega):\langle \mathfrak{r},\chi\rangle_{\partial\Omega}=0\ \forall\chi\in\mathcal{X}_\circ\}$.
The $\mathcal{M}_{\H}^{3/2,2}(1)$-boundary assumption ensures $\mathcal{X}_\circ=\H^{1,2}_\circ(\partial\Omega)$, reducing this ambiguity to an additive constant, which can actually be uniquely determined in the present setting.
\end{remark}

\begin{proof}[of Proposition~\ref{prop:DefStokesShellOp}] Point \textit{(ii)} is immediate. \newline
For \textit{(iii)}, take $\eta\in\D_{2,\circ}(\Delta_{\partial\Omega})\setminus\D_{2,\circ}((-\Delta_{\partial\Omega})^{3/2})$. Its spectral truncations, with $\uu=\zeta=0$, form a Cauchy sequence for the form norm by \textit{(ii)}, while the limit does not belong to the form domain. We are left with proving \textit{(iv)} which will imply \textit{(i)}.

\textbf{Step 1:} We prove \textit{(iv)}. We consider the sesquilinear problem
\begin{align}
    2\langle \DD \iota \uu, \DD  \iota \vv\rangle_{\Omega} -\langle\Delta_{\partial\Omega}\zeta&,\Delta_{\partial\Omega}\xi\rangle_{\partial\Omega}+\langle\Delta_{\partial\Omega}\eta,\Delta_{\partial\Omega}\chi\rangle_{\partial\Omega}+\alpha\langle\nabla_{\partial\Omega}\zeta,\nabla_{\partial\Omega}\chi\rangle_{\partial\Omega}\label{eq:TrueSesquilinearproblemDefiningStokesShellOp} \\
    &= \langle \ff ,\vv\rangle_{\L^2(\Omega)} + \langle \Delta_{\partial\Omega}\phi ,\Delta_{\partial\Omega}\xi\rangle_{\L^2(\partial\Omega)} + \langle \Gamma ,\chi\rangle_{\L^2(\partial\Omega)},\notag\\
    &\qquad \forall (\vv,\xi,\chi)\in{\widetilde{\mathcal{H}}^{1,2}_{\sigma}(\Omega)}\nonumber
\end{align}
Testing with $(0,\xi,0)$, $\xi\in\D_{2,\circ}((-\Delta_{\partial\Omega})^{3/2})$, implies
\begin{align*}
   \langle\Delta_{\partial\Omega}[\zeta+\phi],\Delta_{\partial\Omega}\xi\rangle_{\partial\Omega} =  \langle(-\Delta_{\partial\Omega})^{1/2}[\zeta+\phi],(-\Delta_{\partial\Omega})^{3/2}\xi\rangle_{\partial\Omega} =0.
\end{align*}
Since $(-\Delta_{\partial\Omega})^{3/2}\D_{2,\circ}((-\Delta_{\partial\Omega})^{3/2})=\L^2_\circ(\partial\Omega)$, and $(-\Delta_{\partial\Omega})^{1/2}$ is invertible  by Proposition~\ref{prop:Fractional Lap Boundary Lip}, one obtains
\begin{align}
    \phi=-\zeta.
\end{align}
Now, we consider the extension operator\footnote{This is where the need of a $\mathcal{M}^{3/2,2}_\H(1)$-boundary comes from.} $\E^\sigma_{\partial\Omega,\nn}$ \newline
given by \eqref{eq:DivergenceFreeExtensionNormalTraceOnlyDef}--\eqref{eq:DivergenceFreeExtensionNormalTraceOnlyBddProp} from (the proof of) Lemma~\ref{lem:SurjecTraceDivergencefree}. We write
\begin{align*}
    \uu= - \E^\sigma_{\partial\Omega,\nn}(\phi)+\ww,\qquad \ww\in\H^{1,2}_{0,\sigma}(\Omega),
\end{align*}
so that testing \eqref{eq:TrueSesquilinearproblemDefiningStokesShellOp} by $(\vv,0,0)$, with $\vv\in\H^{1,2}_{0,\sigma}(\Omega)$, one obtains the sub problem
\begin{align}\label{eq:BoundaryStokesStokesShell}
    2\langle \DD \iota \ww, \DD  \iota \vv\rangle_{\Omega}=\langle \ff, \vv\rangle_{\Omega}+2\langle \DD \E^\sigma_{\partial\Omega,\nn}(\phi), \DD  \iota \vv\rangle_{\Omega},\qquad\forall\vv\in\H^{1,2}_{0,\sigma}(\Omega).
\end{align}
By Lax--Milgram, there exists a unique such  $\ww\in\H^{1,2}_{0,\sigma}(\Omega)$, this also implies by linearity that $\uu$ is unique. Furthermore, by the De Rham Theorem, there exists $\mathfrak{p}\in\L^2(\Omega;\CC)$ unique up to a constant, such that
\begin{align}\label{eq:FluidPressureLiftStokesShell}
    -\div[2\DD \uu - \mathfrak{p}\I_n] = \ff \in\L^2_{\sigma}(\Omega),\qquad \text{ in }\H^{-1,2}(\Omega;\CC^n).
\end{align}
Then, if one sets $\boldsymbol{\eta}^{\uparrow}=(-\Delta_{\partial\Omega})\eta$, one can test \eqref{eq:TrueSesquilinearproblemDefiningStokesShellOp} with $(\E^\sigma_{\partial\Omega,\nn}(\chi),0,\chi)$ provided $\chi\in\H^{1,2}_{\circ}(\partial\Omega;\CC)$, so that we obtain
\begin{align}
    &\langle (-\Delta_{\partial\Omega})^{1/2}\boldsymbol{\eta}^{\uparrow},(-\Delta_{\partial\Omega})^{1/2}\chi\rangle_{\partial\Omega}\nonumber \\
    &=  \langle \ff, \E^\sigma_{\partial\Omega,\nn}(\chi)\rangle_{\Omega}+\langle \Gamma, \chi\rangle_{\partial\Omega} -2\langle \DD\iota \uu, \DD\iota\E^\sigma_{\partial\Omega,\nn}(\chi)\rangle_{\Omega}+\alpha\langle \nabla_{\partial\Omega} \phi,\nabla_{\partial\Omega}\chi\rangle_{\partial\Omega},\notag\\
    &\qquad\forall\chi\in\H^{1,2}_{\circ}(\partial\Omega;\CC).\label{eq:BoundaryStructEqStokesShellL2}
\end{align}
By Lax--Milgram again, there exits a unique such $\boldsymbol{\eta}^{\uparrow}\in\H^{1,2}_\circ(\partial\Omega;\CC)$, and by invertibility of the boundary Laplacian, Proposition~\ref{prop:Fractional Lap Boundary Lip}, a unique such $\eta =(-\Delta_{\partial\Omega})^{-1}\boldsymbol{\eta}^{\uparrow}\in\D_{2,\circ}((-\Delta_{\partial\Omega})^{3/2})$. Hence, we did build $(\uu,\eta,\zeta)$.

Now, for any $(\vv,0,\chi)\in\widetilde{\mathcal{H}}^{1,2}_{\sigma}(\Omega)$, one can write $(\vv-\E^\sigma_{\partial\Omega,\nn}(\chi),0,0)+(\E^\sigma_{\partial\Omega,\nn}(\chi),0,\chi)$ with $\vv-\E^\sigma_{\partial\Omega,\nn}(\chi)\in\H^{1,2}_{0,\sigma}(\Omega)$, so that one can rewrite \eqref{eq:BoundaryStokesStokesShell} as
\begin{align*}
    2\langle \DD \iota \uu, \DD  \iota [\vv-\E^\sigma_{\partial\Omega,\nn}(\chi)]\rangle_{\Omega}=\langle \ff, [\vv-\E^\sigma_{\partial\Omega,\nn}(\chi)]\rangle_{\Omega},\qquad \forall (\vv,0,\chi)\in\widetilde{\mathcal{H}}^{1,2}_{\sigma}(\Omega).
\end{align*}
Summing it up with \eqref{eq:BoundaryStructEqStokesShellL2} replacing $\boldsymbol{\eta}^{\uparrow}=(-\Delta_{\partial\Omega})\eta$, we obtain
\begin{align*}
    2\langle \DD \iota \uu, \DD  \iota \vv\rangle_{\Omega} +\langle\Delta_{\partial\Omega}\eta,\Delta_{\partial\Omega}\chi\rangle_{\partial\Omega}-&\alpha\langle\nabla_{\partial\Omega}\phi,\nabla_{\partial\Omega}\chi\rangle_{\partial\Omega}\\
    &= \langle \ff ,\vv\rangle_{\L^2(\Omega)} + \langle \Gamma ,\chi\rangle_{\L^2(\partial\Omega)},\qquad \forall (\vv,0,\chi)\in{\widetilde{\mathcal{H}}^{1,2}_{\sigma}(\Omega)}.
\end{align*}
Now replacing $\zeta=-\phi$ and adding $-\langle\Delta_{\partial\Omega}\zeta,\Delta_{\partial\Omega}\xi\rangle_{\partial\Omega}=\langle\Delta_{\partial\Omega}\phi,\Delta_{\partial\Omega}\xi\rangle_{\partial\Omega}$ on both sides, one recovers \eqref{eq:TrueSesquilinearproblemDefiningStokesShellOp}. Quickly, the uniqueness: by the same but simpler computations if $(\ff,\phi,\Gamma)=(0,0,0)$ then necessarily $\zeta=0$,  so that $\uu$ solves the weak Stokes problem with forcing term $0$ which implies $\uu=0$ by Proposition~\ref{Prop:L2StokesDir}. Again, invertibility of the boundary Laplace operator, Proposition~\ref{prop:Fractional Lap Boundary Lip}, implies $(-\Delta)^{3/2}\eta =0$ which in turns implies $\eta=0$.

\textbf{Step 2:} The operator and its description. For any $\chi\in \H^{1,2}_\circ(\partial\Omega)\subset\H^{1/2,2}_\circ(\partial\Omega)$, testing \eqref{eq:TrueSesquilinearproblemDefiningStokesShellOp} by $(\E^\sigma_{\partial\Omega,\nn}(\chi),0,\chi)\in\widetilde{\mathcal{H}}^{1,2}_{\sigma}(\Omega)$, one obtains
\begin{align*}
    2\langle \DD \iota \uu, \DD  \iota \E^\sigma_{\partial\Omega,\nn}(\chi)\rangle_{\Omega} +\langle\Delta_{\partial\Omega}\eta,\Delta_{\partial\Omega}\chi\rangle_{\partial\Omega}&+\alpha\langle\nabla_{\partial\Omega}\zeta,\nabla_{\partial\Omega}\chi\rangle_{\partial\Omega}\\
    &= \langle \ff ,\E^\sigma_{\partial\Omega,\nn}(\chi)\rangle_{\L^2(\Omega)} + \langle \Gamma ,\chi\rangle_{\L^2(\partial\Omega)},\\
    &\qquad \forall \chi\in\H^{1,2}_{\circ}(\partial\Omega).
\end{align*}
By \eqref{eq:FluidPressureLiftStokesShell} and Lemma~\ref{lem:NonzeroDBCStokesL2}, by integration by parts one obtains
\begin{align*}
    \langle \TT(\uu,\mathfrak{p})\nn, \chi\nn\rangle_{\partial\Omega} +\langle\Delta_{\partial\Omega}^2\eta,\chi\rangle_{\partial\Omega}-\alpha\langle\Delta_{\partial\Omega}\zeta,\chi\rangle_{\partial\Omega}=  \langle \Gamma ,\chi\rangle_{\L^2(\partial\Omega)},\qquad \forall \chi\in\H^{1,2}_{\circ}(\partial\Omega).
\end{align*}
However, by $\mathcal{M}_\H^{3/2,2}(1)$-boundary assumption, Lemma~\ref{lem:NonzeroDBCStokesL2} yields $ \nn^\top\TT(\uu,\mathfrak{p})\nn\in\H^{-1/2}(\partial\Omega;\CC)$. One can write
\begin{align*}
    \langle \nn^\top\TT(\uu,\mathfrak{p})\nn, \chi\rangle_{\partial\Omega} +\langle\Delta_{\partial\Omega}^2\eta,\chi\rangle_{\partial\Omega}-\alpha\langle\Delta_{\partial\Omega}\zeta,\chi\rangle_{\partial\Omega}=  \langle \Gamma ,\chi\rangle_{\L^2(\partial\Omega)},\qquad \forall \chi\in\H^{1,2}_{\circ}(\partial\Omega).
\end{align*}
Since $\chi$ is chosen mean--free and so are $\zeta,\eta,\Gamma,\Delta_{\partial\Omega}\eta,\Delta_{\partial\Omega}\zeta$, one can rewrite
\begin{align}\label{eq:Weak-StrongDefOperatorstokesShellStructEq}
    \big\langle \P_\circ[\nn^\top\TT(\uu,\mathfrak{p})\nn]+\Delta_{\partial\Omega}^2\eta-\alpha\Delta_{\partial\Omega}\zeta,\chi\big\rangle_{\partial\Omega}=  \langle \Gamma ,\chi\rangle_{\L^2(\partial\Omega)},\qquad \forall \chi\in\H^{1,2}(\partial\Omega).
\end{align}
This proves
\begin{align*}
     \P_\circ[\nn^\top\TT(\uu,\mathfrak{p})\nn]+\Delta_{\partial\Omega}^2\eta-\alpha\Delta_{\partial\Omega}\zeta = \Gamma,\qquad\text{ on }\partial\Omega.
\end{align*}
We choose an additive constant for $\mathfrak{p}$ such that
\begin{align}\label{eq:NormalizationpressureTractionStokesShell}
    \P_\circ[\nn^\top\TT(\uu,\mathfrak{p})\nn]=\nn^\top\TT(\uu,\mathfrak{p})\nn
\end{align}
which means
\begin{align*}
    \int_{\partial\Omega} \nn^\top\TT(\uu,\mathfrak{p})\nn\,\d \sigma =0.
\end{align*}
Testing \eqref{eq:TrueSesquilinearproblemDefiningStokesShellOp} by $(\vv-\E^\sigma_{\partial\Omega,\nn}(\chi),0,0)\in\widetilde{\mathcal{H}}^{1,2}_{\sigma}(\Omega)$ for $(\vv,0,\chi)\in\widetilde{\mathcal{H}}^{1,2}_{\sigma}(\Omega)$, since $\vv-\E^\sigma_{\partial\Omega,\nn}(\chi)\in\H^{1,2}_{0,\sigma}(\Omega)=\overline{\Ccinftydiv(\Omega)}^{\lVert \cdot\rVert_{\H^{1,2}(\Omega)}}$,  yields
\begin{align}\label{eq:Weak-StrongDefOperatorstokesShell}
    -\big\langle \div(\TT(\uu,\mathfrak{p})) , [\vv-\E^\sigma_{\partial\Omega,\nn}(\chi)]\big\rangle_{\Omega} &= 2\langle \DD \iota \uu, \DD  \iota[\vv-\E^\sigma_{\partial\Omega,\nn}(\chi)]\rangle_{\Omega} \nonumber  \\
    &= \langle \ff ,[\vv-\E^\sigma_{\partial\Omega,\nn}(\chi)]\rangle_{\L^2(\Omega)}, \qquad \forall (\vv,0,\chi)\in\widetilde{\mathcal{H}}^{1,2}_{\sigma}(\Omega).
\end{align}
Hence, we can set
\begin{align*}
    \D(\mathcal{A}_\mathcal{S})=\{(\uu,\eta,\zeta) \in\widetilde{\mathcal{H}}^{1,2}_{\sigma}(\Omega):& \zeta\in\D_{2,\circ}(\Delta_{\partial\Omega}),\\
    &\,\,\exists! \mathfrak{p}\in\L^2(\Omega),\,\div(\TT(\uu,\mathfrak{p}))=-\ff\in\L^2_{\sigma}({\Omega}),\\&\quad-\alpha\Delta_{\partial\Omega}\zeta+\Delta_{\partial\Omega}^2\eta+\nn^\top\TT(\uu,\mathfrak{p})\nn=\ff\cdot\nn|_{\partial\Omega}\in\L^2_\circ(\partial\Omega)\},
\end{align*}
and for all $(\uu,\eta,\zeta)\in\D(\mathcal{A}_\mathcal{S})$,
\begin{align*}
    \mathcal{A}_\mathcal{S}\begin{bmatrix}
        \uu\\
        \eta\\
        \zeta
    \end{bmatrix}:=\begin{bmatrix}
        -\div(\TT(\uu,\mathfrak{p}))\\
        -\zeta\\
        -\alpha\Delta_{\partial\Omega}\zeta+\Delta_{\partial\Omega}^2\eta+\nn^\top\TT(\uu,\mathfrak{p})\nn
    \end{bmatrix}.
\end{align*}
Therefore, it holds by summing up again \eqref{eq:Weak-StrongDefOperatorstokesShell} and \eqref{eq:Weak-StrongDefOperatorstokesShellStructEq} (coupled with \eqref{eq:NormalizationpressureTractionStokesShell}), that one obtains
\begin{align}\label{eq:Strong-weakOperatorIdentity}
    \langle \mathcal{A}_\mathcal{S}(\uu,\eta,\zeta),(\vv,\xi,\chi)\rangle_{\widetilde{\mathcal{L}}^{2}(\Omega)} = \mathfrak{a}_\mathcal{S}((\uu,\eta,\zeta),(\vv,\xi,\chi)),\qquad\forall (\uu,\eta,\zeta)\in\D(\mathcal{A}_\mathcal{S}),(\vv,\xi,\chi)\in\widetilde{\mathcal{H}}^{1,2}_{\sigma}(\Omega).
\end{align}
Since $\mathcal{A}_\mathcal{S}\,:\,\D(\mathcal{A}_\mathcal{S})\longrightarrow \widetilde{\mathcal{L}}^{2}_\sigma(\Omega)$ is bijective, and its inverse is bounded by Step 1, it holds that $(\D(\mathcal{A}_\mathcal{S}),\mathcal{A}_\mathcal{S})$ is closed.

\textbf{Step 3:} Consequences about density. Since by accretivity, Point \textit{(ii)} and \eqref{eq:Strong-weakOperatorIdentity}, one has
\begin{align*}
    \Re e\langle \mathcal{A}_\mathcal{S}(\uu,\eta,\zeta),(\uu,\eta,\zeta)\rangle_{\widetilde{\mathcal{L}}^{2}(\Omega)} = \Re e\,\mathfrak{a}_\mathcal{S}((\uu,\eta,\zeta),(\uu,\eta,\zeta))\geqslant 0,\quad\forall (\uu,\eta,\zeta)\in\D(\mathcal{A}_\mathcal{S}),
\end{align*}
it holds that $\D(\mathcal{A}_\mathcal{S})$ is strongly dense in $\widetilde{\mathcal{L}}^{2}_\sigma(\Omega)$. Indeed, if $\boldsymbol{V}$ is orthogonal to the domain, set $\boldsymbol{U}=\mathcal{A}_\mathcal{S}^{-1}\boldsymbol{V}$. Applying accretivity to $\boldsymbol{U}+\lambda\boldsymbol{W}$ for all $\boldsymbol{W}\in\D(\mathcal{A}_\mathcal{S})$ and $\lambda\in\CC$, the linear term must vanish, hence $\langle\mathcal{A}_\mathcal{S}\boldsymbol{W},\boldsymbol{U}\rangle=0$. Surjectivity yields $\boldsymbol{U}=0$. Since $\D(\mathcal{A}_\mathcal{S})\subset \widetilde{\mathcal{H}}^{1,2}_{\sigma}(\Omega)\subset \widetilde{\mathcal{L}}^{2}_\sigma(\Omega)$, it also holds that $ \widetilde{\mathcal{H}}^{1,2}_{\sigma}(\Omega)$ is strongly dense in $\widetilde{\mathcal{L}}^{2}_\sigma(\Omega)$, which proves Point \textit{(i)}, and finishes the proof.
\end{proof}

\begin{proposition}\label{prop:StokesShellOPResolvEstL2}Let $\Omega\subset\RR^n$ be a bounded Lipschitz domain with connected $\mathcal{M}_{\H}^{3/2,2}(1)$-bound\-ary. Let $\alpha>0$. Then there exists $\omega_\alpha\in[0,\pi/2)$, such that $(\D(\mathcal{A}_\mathcal{S}),\mathcal{A}_\mathcal{S})$ on $\widetilde{\mathcal{L}}^2_{\sigma}(\Omega)$ is an invertible sectorial operator of angle $\omega_\alpha$ and its spectrum is made of isolated eigenvalues.

\medbreak

\noindent In particular for $\mu\in[0,\pi-\omega_\alpha)$, for any $\lambda\in\Sigma_\mu\cup\{0\}$, for any $(\ff,\phi,\Gamma)\in\widetilde{\mathcal{L}}^2_{\sigma}(\Omega)$, there exists a unique (weak) solution $(\uu,\eta,\zeta)\in\D(\mathcal{A}_\mathcal{S})$ with a unique $\mathfrak{p}\in\L^2(\Omega)$ to the system \eqref{eq:StokesFSIDomain} with the estimate 
\begin{align}
    (1+|\lambda|)&\Big[\lVert \uu\rVert_{\L^2(\Omega)}+\lVert \Delta_{\partial\Omega}\eta\rVert_{\L^2(\partial\Omega)}+\lVert \zeta\rVert_{\L^2(\partial\Omega)}\Big]\nonumber\\
    &+ (1+|\lambda|)^{1/2}\Big[\lVert \nabla \uu\rVert_{\L^2(\Omega)}+\sqrt{\alpha}\lVert \nabla_{\partial\Omega}\zeta\rVert_{\L^2(\partial\Omega)}\Big]\label{eq:FullL2resolvEstimateStokesShell}\\
    &\qquad\qquad+ \Big[\lVert \div\TT(\uu,\mathfrak{p})\rVert_{\L^2(\Omega)}+\lVert \Delta_{\partial\Omega}\zeta\rVert_{\L^2(\partial\Omega)}+\lVert (-\Delta_{\partial\Omega})^{3/2}\eta\rVert_{\L^{2}(\partial\Omega)}\Big]\nonumber\\
    &\qquad\qquad\qquad\qquad\qquad\qquad\lesssim_{\mu,\alpha,\Omega} \lVert \ff\rVert_{\L^2(\Omega)}+\lVert \Delta_{\partial\Omega}\phi\rVert_{\L^2(\partial\Omega)}+\lVert \Gamma\rVert_{\L^2(\partial\Omega)}.\nonumber
\end{align}
\end{proposition}

\begin{proof}We aim to show that, there exists $\theta_{\alpha,\Omega}\in(0,\pi/2)$ such that
\begin{align}
    \sup_{\lambda\in{\Sigma}_{\pi/2+\theta{{}_{\alpha,\Omega}}}}\,(1+|\lambda|)\lVert (\lambda\I+\mathcal{A}_\mathcal{S})^{-1}\rVert_{\mathcal{L}(\widetilde{\mathcal{L}}^2_{\sigma}(\Omega))}<\infty.\label{eq:AimedResolvEstStokesShellL2}
\end{align}
\textbf{Step 1:} Some preliminary estimates away from the imaginary axis, in the right half-plane and near zero. Since $(\D(\mathcal{A}_\mathcal{S}),\mathcal{A}_\mathcal{S})$ is invertible on $\widetilde{\mathcal{L}}^2_{\sigma}(\Omega)$, there exists $r_0>0$ such that $\overline{\B^\CC_{r_0}(0)}\subset \rho(\mathcal{A}_\mathcal{S})$, by holomorphy over the resolvent set, and continuity it holds
\begin{align}\label{eq:smallBallresolvestStokesShellL2}
    \sup_{\lambda\in\overline{\B^\CC_{r_0}(0)}}\,(1+|\lambda|)\lVert (\lambda\I+\mathcal{A}_\mathcal{S})^{-1}\rVert_{\mathcal{L}(\widetilde{\mathcal{L}}^2_{\sigma}(\Omega))}\lesssim_{r_0,\Omega} 1.
\end{align}
Since the operator $(\D(\mathcal{A}_\mathcal{S}),\mathcal{A}_\mathcal{S})$ is bijective and accretive due to Point~\textit{(ii)} of Proposition~\ref{prop:DefStokesShellOp}, it holds that for any $\theta\in[0,\pi/2)$, and any $\lambda\in\Sigma_\theta$
\begin{align}
    \sup_{\lambda\in\Sigma_\theta}\,|\lambda|\lVert (\lambda\I+\mathcal{A}_\mathcal{S})^{-1}\rVert_{\mathcal{L}(\widetilde{\mathcal{L}}^2_{\sigma}(\Omega))}\lesssim_{\theta,\Omega}1.\label{eq:pi/2resolvestStokesShellL2}
\end{align}

\textbf{Step 2.1:} The imaginary axis is included in the resolvent set. We want to show that $i\RR\subset \rho(\mathcal{A}_\mathcal{S})$. Since $\D(\mathcal{A}_\mathcal{S})\hookrightarrow \widetilde{\mathcal{H}}^{1,2}_{\sigma}(\Omega)\hookrightarrow \widetilde{\mathcal{L}}^{2}_\sigma(\Omega)$ is compact, by the Fredholm alternative, the spectrum of $(\D(\mathcal{A}_\mathcal{S}),\mathcal{A}_\mathcal{S})$ is purely made of eigenvalues with finite algebraic multiplicity. From this point, if $\tau\in\RR^\ast$ and $(\uu,\eta,\zeta)\in\D(\mathcal{A}_\mathcal{S})$ are such that
\begin{align*}
    \mathcal{A}_\mathcal{S}\begin{bmatrix}
        \uu\\
        \eta\\
        \zeta
    \end{bmatrix}=i\tau\begin{bmatrix}
        \uu\\
        \eta\\
        \zeta
    \end{bmatrix},
\end{align*}
testing with $(\uu,\eta,\zeta)$, by accretivity, Point \textit{(ii)} of Proposition~\ref{prop:DefStokesShellOp}, one obtains
\begin{align*}
    0=\Re e \langle\mathcal{A}_\mathcal{S} (\uu,\eta,\zeta), (\uu,\eta,\zeta)\rangle_{\widetilde{\mathcal{L}}^2(\Omega)} = 2\lVert\DD \uu\rVert_{\L^2(\Omega)}^2 + \alpha\lVert \nabla_{\partial\Omega}\zeta\rVert_{\L^2(\partial\Omega)}^2 .
\end{align*}
By the mean-free property and Korn's inequality, we deduce respectively $\zeta=0$ and $\uu=0$. Consequently $\eta = -\frac{\zeta}{i\tau}=0$. This proves $i\RR\subset \rho(\mathcal{A}_\mathcal{S})$ since, by compactness of the resolvent, to be an element of the spectrum is equivalent to be an eigenvalue.

\textbf{Step 2.2:} Resolvent estimates for purely imaginary resolvent parameter. Hence, for $\tau\in\RR^\ast$, consider for  $(\ff,\phi,\Gamma)\in\widetilde{\mathcal{L}}^2_{\sigma}(\Omega)$, the unique solution  $(\uu,\eta,\zeta)\in\D(\mathcal{A}_\mathcal{S})$ to
\begin{align*}
    i\tau\begin{bmatrix}
        \uu\\
        \eta\\
        \zeta
    \end{bmatrix}+\mathcal{A}_\mathcal{S}\begin{bmatrix}
        \uu\\
        \eta\\
        \zeta
    \end{bmatrix}=\begin{bmatrix}
        \ff\\
        \phi\\
        \Gamma
    \end{bmatrix}.
\end{align*}
In particular, it satisfies the weak formulation
\begin{align}
 i\tau\langle  \uu, \vv\rangle_{\Omega} +i\tau\langle\Delta_{\partial\Omega}\eta,\Delta_{\partial\Omega}\xi&\rangle_{\partial\Omega}+i\tau\langle\zeta,\chi\rangle_{\partial\Omega}\nonumber\\+2\langle \DD \iota \uu, \DD  \iota \vv\rangle_{\Omega} -\langle\Delta_{\partial\Omega}\zeta&,\Delta_{\partial\Omega}\xi\rangle_{\partial\Omega}+\langle\Delta_{\partial\Omega}\eta,\Delta_{\partial\Omega}\chi\rangle_{\partial\Omega}+\alpha\langle\nabla_{\partial\Omega}\zeta,\nabla_{\partial\Omega}\chi\rangle_{\partial\Omega}\label{eq:TrueSesquilinearproblemDefiningStokesShellOpResolv} \\
    &= \langle \ff ,\vv\rangle_{\L^2(\Omega)} + \langle \Delta_{\partial\Omega}\phi ,\Delta_{\partial\Omega}\xi\rangle_{\L^2(\partial\Omega)} + \langle \Gamma ,\chi\rangle_{\L^2(\partial\Omega)},\notag\\
    &\qquad \forall (\vv,\xi,\chi)\in{\widetilde{\mathcal{H}}^{1,2}_{\sigma}(\Omega)}\nonumber
\end{align}
First, we aim to reduce the estimate on $\Delta_{\partial\Omega}\eta$  to the need of an estimate on $\uu$ and $\DD\uu$.

Since $\zeta=i\tau \eta - \phi$, plugging it back in the weak formulation \eqref{eq:TrueSesquilinearproblemDefiningStokesShellOpResolv}, and, as in the proof of Proposition~\ref{prop:DefStokesShellOp}, testing with $(\E_{\partial\Omega,\nn}^{\sigma}(\chi),0,\chi)$, $\chi\in\H^{1,2}_\circ(\partial\Omega)\subset \H^{1/2,2}_\circ(\partial\Omega)\subset \H^{-1/2,2}_\circ(\partial\Omega)$, one obtains
\begin{align*}
    \langle &\Delta_{\partial\Omega}\eta,\Delta_{\partial\Omega}\chi\rangle_{\partial\Omega}-\tau^2 \langle \eta,\chi\rangle_{\partial\Omega} + i\alpha \tau \langle \nabla_{\partial\Omega}\eta,\nabla_{\partial\Omega}\chi\rangle_{\partial\Omega}\\
    &=\langle \ff, \E_{\partial\Omega,\nn}^{\sigma}(\chi)\rangle_{\Omega}-i\tau\langle \uu, \E_{\partial\Omega,\nn}^{\sigma}(\chi)\rangle_{\Omega} -2\langle\DD\iota \uu, \DD\iota\E_{\partial\Omega,\nn}^{\sigma}(\chi)\rangle_{\Omega}\\
    & \qquad+\langle \Gamma,\chi\rangle_{\partial\Omega}+i\tau \langle \phi,\chi\rangle_{\partial\Omega} + \alpha \langle \nabla_{\partial\Omega}\phi,\nabla_{\partial\Omega}\chi\rangle_{\partial\Omega}.
\end{align*}
By boundedness of the extension operator $\E_{\partial\Omega,\nn}^{\sigma}$, \newline
there exists uniquely determined $g_{1,\tau}\in\H^{1/2,2}_\circ(\partial\Omega)$ and $g_{2,\tau}\in\H^{-1/2,2}_\circ(\partial\Omega)$, with
\begin{align*}
    \langle g_{1,\tau}, \chi\rangle_{\partial\Omega}=\langle \ff, \E_{\partial\Omega,\nn}^{\sigma}(\chi)\rangle_{\Omega}-i\tau\langle \uu, \E_{\partial\Omega,\nn}^{\sigma}(\chi)\rangle_{\Omega}\quad\text{ and }\quad\langle g_{2,\tau}, \chi\rangle_{\partial\Omega}=-2\langle\DD\iota \uu, \DD\iota\E_{\partial\Omega,\nn}^{\sigma}(\chi)\rangle_{\Omega}
\end{align*}
with estimates
\begin{align}
     |\langle g_{1,\tau}, \chi\rangle_{\partial\Omega}| &\lesssim_{\Omega} \big(\lVert \ff\rVert_{\L^2(\Omega)}+ |\tau|\lVert \uu\rVert_{\L^2(\Omega)}\big)\lVert \E_{\partial\Omega,\nn}^{\sigma}(\chi)\rVert_{\L^2(\Omega)}\nonumber\\
     &\lesssim_{\Omega} \big(\lVert \ff\rVert_{\L^2(\Omega)}+ |\tau|\lVert \uu\rVert_{\L^2(\Omega)}\big)\lVert \chi\rVert_{\H^{-1/2,2}(\partial\Omega)}\label{eq:StructEqStokesShellg1boundary}\\
     \text{ and }\qquad |\langle g_{2,\tau}, \chi\rangle_{\partial\Omega}| &\lesssim_{\Omega} \lVert \DD\uu\rVert_{\L^2(\Omega)}\lVert \DD \E_{\partial\Omega,\nn}^{\sigma}(\chi)\rVert_{\L^2(\Omega)}\nonumber\\
     &\lesssim_{\Omega} \lVert \DD\uu\rVert_{\L^2(\Omega)}\lVert \chi\rVert_{\H^{1/2,2}(\partial\Omega)}\label{eq:StructEqStokesShellg2boundary}.
\end{align}
By linearity, it holds
\begin{align*}
    \mathrm{Q}_\tau\eta:=& \Delta_{\partial\Omega}^2\eta-i\alpha\tau\Delta_{\partial\Omega}\eta-\tau^2\eta \\
    =& g_{1,\tau}+g_{2,\tau}+\Gamma + (i\tau\I-\alpha\Delta_{\partial\Omega})\phi \in\H^{1/2,2}_\circ(\partial\Omega)+\H^{-1/2,2}_\circ(\partial\Omega) + \L^2_\circ(\partial\Omega)\subset \H^{-1/2,2}_\circ(\partial\Omega).
    \end{align*}
However, since $-\Delta_{\partial\Omega}$ is a positive self-adjoint operator, one can write
\begin{align*}
    \mathrm{Q}_\tau=(\rho^{\alpha}_+|\tau|\I-\Delta_{\partial\Omega})(\rho^{\alpha}_-|\tau|\I-\Delta_{\partial\Omega})
\end{align*}
with 
\begin{align*}
    \rho^{\alpha}_\pm = \frac{i\alpha}{2}\sgn(\tau)\mp\frac{\sqrt{4-\alpha^2}}{2},\quad\text{ with }\sgn(\tau)\in\{-1,1\}.
\end{align*}
Therefore, since $(-\Delta_{\partial\Omega})^{s/2}\,:\,\H^{s,2}_{\circ}(\partial\Omega)\longrightarrow\L^2_\circ(\partial\Omega)$ is a topological isomorphism for $s\in[-1,1]$, so that 
\begin{align*}
    \lVert \Delta_{\partial\Omega}\eta\rVert_{\L^2(\partial\Omega)} &\leqslant \lVert \Delta_{\partial\Omega}\mathrm{Q}_\tau^{-1}g_{1,\tau}\rVert_{\L^2(\partial\Omega)} +\lVert \Delta_{\partial\Omega}\mathrm{Q}_\tau^{-1}g_{2,\tau}\rVert_{\L^2(\partial\Omega)} +\lVert \Delta_{\partial\Omega}\mathrm{Q}_\tau^{-1}\Gamma\rVert_{\L^2(\partial\Omega)} \\
    &\qquad\qquad\qquad\qquad\qquad\qquad\qquad\qquad+\lVert \Delta_{\partial\Omega}\mathrm{Q}_\tau^{-1}(i\tau\I-\alpha\Delta_{\partial\Omega})\phi\rVert_{\L^2(\partial\Omega)}\\
    &\lesssim_{\Omega,\alpha} \frac{1}{|\tau|^{5/4}}\lVert g_{1,\tau}\rVert_{\H^{1/2,2}(\partial\Omega)} +  \frac{1}{|\tau|^{3/4}}\lVert g_{2,\tau}\rVert_{\H^{-1/2,2}(\partial\Omega)}\\
    &\qquad +  \frac{1}{|\tau|}\lVert \Gamma\rVert_{\L^{2}(\partial\Omega)}+  \frac{1}{|\tau|}\lVert \Delta_{\partial\Omega}\phi\rVert_{\L^{2}(\partial\Omega)}\\
    &\lesssim_{\Omega,\alpha} \frac{1}{|\tau|^{5/4}}\big(\lVert \ff\rVert_{\L^2(\Omega)}+|\tau|\lVert \uu\rVert_{\L^2(\Omega)}\big) +  \frac{1}{|\tau|^{3/4}}\lVert \DD\uu\rVert_{\L^{2}(\Omega)}+  \frac{1}{|\tau|}\lVert \Gamma\rVert_{\L^{2}(\partial\Omega)}\\
    &\qquad +  \frac{1}{|\tau|}\lVert \Delta_{\partial\Omega}\phi\rVert_{\L^{2}(\partial\Omega)},
\end{align*}
where the last line took advantages of \eqref{eq:StructEqStokesShellg1boundary}--\eqref{eq:StructEqStokesShellg2boundary}. This reduces to
\begin{align}
     &|\tau|\lVert \Delta_{\partial\Omega}\eta\rVert_{\L^2(\partial\Omega)}\lesssim_{\Omega,\alpha} \frac{1}{|\tau|^{1/4}}\lVert \ff\rVert_{\L^2(\Omega)}
\notag\\
    &\qquad +|\tau|^{3/4}\lVert \uu\rVert_{\L^2(\Omega)}+|\tau|^{1/4}\lVert \DD\uu\rVert_{\L^2(\Omega)}+\lVert \Gamma\rVert_{\L^{2}(\partial\Omega)}+  \lVert \Delta_{\partial\Omega}\phi\rVert_{\L^{2}(\partial\Omega)}.\label{eq:resolvEstDelatetaStokesShellL2}
\end{align}

Now, we aim to prove the resolvent estimate for $\uu,\Delta_{\partial\Omega}\eta$ and $\zeta$. Testing the weak formulation \eqref{eq:TrueSesquilinearproblemDefiningStokesShellOpResolv} with $(u,\eta,\zeta)$, and take the real part, so that by Point~\textit{(ii)} of Proposition~\ref{prop:DefStokesShellOp} and Cauchy--Schwarz
\begin{align}
    \lVert \DD\uu\rVert_{\L^2(\Omega)}^2+\alpha\lVert \nabla_{\partial\Omega}\zeta\rVert_{\L^2(\partial\Omega)}^2 &\leqslant \big(\lVert \ff\rVert_{\L^2(\Omega)}^2+\lVert \Delta_{\partial\Omega}\phi\rVert_{\L^2(\partial\Omega)}^2+\lVert \Gamma\rVert_{\L^2(\partial\Omega)}^2\big)^{1/2}\nonumber\\
    &\qquad\cdot\big(\lVert \uu\rVert_{\L^2(\Omega)}^2+\lVert \Delta_{\partial\Omega}\eta\rVert_{\L^2(\partial\Omega)}^2+\lVert \zeta\rVert_{\L^2(\partial\Omega)}^2\big)^{1/2}.\label{eq:energyEstimatesStokesShellResolvL2}
\end{align}
On the other hand, testing the weak formulation \eqref{eq:TrueSesquilinearproblemDefiningStokesShellOpResolv} with $(u,-\eta,\zeta)$, taking the imaginary part, we get
\begin{align*}
    &\tau \big(\lVert \uu\rVert_{\L^2(\Omega)}^2-\lVert \Delta_{\partial\Omega}\eta\rVert_{\L^2(\partial\Omega)}^2+\lVert \zeta\rVert_{\L^2(\partial\Omega)}^2\big)\\
    &\qquad =\Im m(\langle \ff ,\uu\rangle_{\L^2(\Omega)} - \langle \Delta_{\partial\Omega}\phi ,\Delta_{\partial\Omega}\eta\rangle_{\L^2(\partial\Omega)} + \langle \Gamma ,\zeta\rangle_{\L^2(\partial\Omega)}),
\end{align*}
so that adding $2\tau\lVert \Delta_{\partial\Omega}\eta\rVert_{\L^2(\partial\Omega)}^2$ on both sides, by Cauchy--Schwarz inequality, it follows
\begin{align*}
    &|\tau| \big(\lVert \uu\rVert_{\L^2(\Omega)}^2+\lVert \Delta_{\partial\Omega}\eta\rVert_{\L^2(\partial\Omega)}^2+\lVert \zeta\rVert_{\L^2(\partial\Omega)}^2\big)\\
    &\leqslant2|\tau|\lVert \Delta_{\partial\Omega}\eta\rVert_{\L^2(\partial\Omega)}^2 +\big(\lVert \ff\rVert_{\L^2(\Omega)}^2+\lVert \Delta_{\partial\Omega}\phi\rVert_{\L^2(\partial\Omega)}^2+\lVert \Gamma\rVert_{\L^2(\partial\Omega)}^2\big)^{1/2}\\&\qquad\qquad\qquad\qquad\qquad\qquad\cdot\big(\lVert \uu\rVert_{\L^2(\Omega)}^2+\lVert \Delta_{\partial\Omega}\eta\rVert_{\L^2(\partial\Omega)}^2+\lVert \zeta\rVert_{\L^2(\partial\Omega)}^2\big)^{1/2}.
\end{align*}
By Young's inequality $ab \leqslant \frac{1}{2|\tau|}a^2+\frac{|\tau|}{2}b^2$, $a,b\in\RR$, then multiplying by $2|\tau|$, we obtain
\begin{align*}
    &|\tau|^2 \big(\lVert \uu\rVert_{\L^2(\Omega)}^2+\lVert \Delta_{\partial\Omega}\eta\rVert_{\L^2(\partial\Omega)}^2+\lVert \zeta\rVert_{\L^2(\partial\Omega)}^2\big)\\
    &\leqslant4|\tau|^2\lVert \Delta_{\partial\Omega}\eta\rVert_{\L^2(\partial\Omega)}^2 +\lVert \ff\rVert_{\L^2(\Omega)}^2+\lVert \Delta_{\partial\Omega}\phi\rVert_{\L^2(\partial\Omega)}^2+\lVert \Gamma\rVert_{\L^2(\partial\Omega)}^2.
\end{align*}
Combining \eqref{eq:resolvEstDelatetaStokesShellL2} and \eqref{eq:energyEstimatesStokesShellResolvL2}, we can estimate
\begin{align*}
    &|\tau|^2 \big(\lVert \uu\rVert_{\L^2(\Omega)}^2+\lVert \Delta_{\partial\Omega}\eta\rVert_{\L^2(\partial\Omega)}^2+\lVert \zeta\rVert_{\L^2(\partial\Omega)}^2\big)\\
    &\lesssim_{\Omega,\alpha} |\tau|^{3/2}\lVert \uu\rVert_{\L^2(\Omega)}^2 +\left(1+\frac{1}{|\tau|^{1/2}}\right)\lVert \ff\rVert_{\L^2(\Omega)}^2+\lVert \Delta_{\partial\Omega}\phi\rVert_{\L^2(\partial\Omega)}^2+\lVert \Gamma\rVert_{\L^2(\partial\Omega)}^2\\
    &\qquad+ \big(\lVert \ff\rVert_{\L^2(\Omega)}^2+\lVert \Delta_{\partial\Omega}\phi\rVert_{\L^2(\partial\Omega)}^2+\lVert \Gamma\rVert_{\L^2(\partial\Omega)}^2\big)^{1/2}\\
    &\qquad \cdot|\tau|^{1/2}(\lVert \uu\rVert_{\L^2(\Omega)}^2+\lVert \Delta_{\partial\Omega}\eta\rVert_{\L^2(\partial\Omega)}^2+\lVert \zeta\rVert_{\L^2(\partial\Omega)}^2\big)^{1/2}.
\end{align*}
We denote temporarily the implicit inequality constant above $C_{\Omega,\alpha}>0$, and consider $\tau_0\geqslant 4C_{\Omega,\alpha}^2>0$. Thus, for any  $|\tau|>\tau_0$, it holds $|\tau|^2-C_{\Omega,\alpha}|\tau|^{3/2}\geqslant \frac{1}{2}|\tau|^2$, from which, by applying again Young's inequality, one deduces
\begin{align*}
    |\tau|^2 \big(\lVert \uu\rVert_{\L^2(\Omega)}^2+\lVert \Delta_{\partial\Omega}\eta\rVert_{\L^2(\partial\Omega)}^2+\lVert \zeta\rVert_{\L^2(\partial\Omega)}^2\big)\lesssim_{\Omega,\alpha,\tau_0}\lVert \ff\rVert_{\L^2(\Omega)}^2+\lVert \Delta_{\partial\Omega}\phi\rVert_{\L^2(\partial\Omega)}^2+\lVert \Gamma\rVert_{\L^2(\partial\Omega)}^2.
\end{align*}
Therefore, we have obtained the resolvent estimate
\begin{align}
    \sup_{|\tau|\geqslant \tau_0}\,\lVert i\tau(i\tau\I+\mathcal{A}_\mathcal{S})^{-1}\rVert_{\mathcal{L}(\widetilde{\mathcal{L}}^2_{\sigma}(\Omega))}\lesssim_{\theta,\Omega,\alpha}1.\label{eq:pi/2resolvestStokesShellL2Away0}
\end{align}
Since $i[-\tau_0,\tau_0]\subset i\RR\subset \rho(\mathcal{A}_\mathcal{S})$, by holomorphy, hence, strong continuity, and compactness, we obtain
\begin{align*}
     \sup_{|\tau|\leqslant \tau_0}\,\lVert i\tau (i\tau\I+\mathcal{A}_\mathcal{S})^{-1}\rVert_{\mathcal{L}(\widetilde{\mathcal{L}}^2_{\sigma}(\Omega))}&=\sup_{|\tau|\leqslant \tau_0}\,|\tau|\lVert (i\tau\I+\mathcal{A}_\mathcal{S})^{-1}\rVert_{\mathcal{L}(\widetilde{\mathcal{L}}^2_{\sigma}(\Omega))}\\
     &\leqslant\tau_0\cdot\sup_{|\tau|\leqslant \tau_0}\,\lVert (i\tau\I+\mathcal{A}_\mathcal{S})^{-1}\rVert_{\mathcal{L}(\widetilde{\mathcal{L}}^2_{\sigma}(\Omega))}\lesssim_{\Omega,\alpha,\tau_0} 1.
\end{align*}
Consequently, we can summarize \eqref{eq:pi/2resolvestStokesShellL2}--\eqref{eq:pi/2resolvestStokesShellL2Away0} with
\begin{align*}
     \sup_{\tau\in\RR}\,\lVert i\tau (i\tau\I+\mathcal{A}_\mathcal{S})^{-1}\rVert_{\mathcal{L}(\widetilde{\mathcal{L}}^2_{\sigma}(\Omega))}\lesssim_{\Omega,\alpha,\tau_0} 1.
\end{align*}
\textbf{Step 3:} We prove sectoriality with an angle strictly less than $\pi/2$. From the  previous Step 2.2, we have obtained,
\begin{align*}
    \sup_{\tau>0}\,\lVert \tau (\tau\I\pm i\mathcal{A}_\mathcal{S})^{-1}\rVert_{\mathcal{L}(\widetilde{\mathcal{L}}^2_{\sigma}(\Omega))}\lesssim_{\Omega,\alpha,\tau_0} 1.
\end{align*}
By \cite[Prop~2.1.1~(a)]{bookHaase2006}, there exists $\theta_{\alpha,\Omega}\in(0,\pi/2)$, such that $\Sigma_{\theta_{\alpha,\Omega}}\subset\rho(i\mathcal{A}_\mathcal{S})$ and
\begin{align}
    \sup_{\lambda\in\Sigma_{\theta_{\alpha,\Omega}}}\,\lVert \lambda (\lambda\I\pm i\mathcal{A}_\mathcal{S})^{-1}\rVert_{\mathcal{L}(\widetilde{\mathcal{L}}^2_{\sigma}(\Omega))}\lesssim_{\Omega,\alpha,\tau_0} 1.\label{eq:ResolvEstImaginaryAxisStokesShell}
\end{align}
Since $\Sigma_{\pi/2+\theta_{\alpha,\Omega}}=\overline{\Sigma}_{\pi/2-\theta_{\alpha,\Omega}}\cup (-i\Sigma_{\theta_{\alpha,\Omega}})\cup (i\Sigma_{\theta_{\alpha,\Omega}})$, combining \eqref{eq:pi/2resolvestStokesShellL2} and \eqref{eq:ResolvEstImaginaryAxisStokesShell} yields
\begin{align*}
    \sup_{\lambda\in\Sigma_{\pi/2+\theta_{\alpha,\Omega}}}\,\lVert \lambda (\lambda\I+\mathcal{A}_\mathcal{S})^{-1}\rVert_{\mathcal{L}(\widetilde{\mathcal{L}}^2_{\sigma}(\Omega))}\lesssim_{\Omega,\alpha,\tau_0} 1.
\end{align*}
Since $(\D(\mathcal{A}_\mathcal{S}),\mathcal{A}_\mathcal{S})$ is invertible on $\widetilde{\mathcal{L}}^2_{\sigma}(\Omega)$, one gets \eqref{eq:AimedResolvEstStokesShellL2}. The remaining terms in the estimate \eqref{eq:FullL2resolvEstimateStokesShell} are obtained by bootstrapping the resolvent estimate in the energy inequality \eqref{eq:energyEstimatesStokesShellResolvL2} and by linearity.
\end{proof}

Taking advantage of the adapted Leray projection, Proposition~\ref{prop:LerayProjeAdaptFSIPureL2}, we can remove the need of compatibility (coupling) conditions for the forcing terms as well as the need of divergence freeness in the fluid part of the equation.

\begin{proposition}\label{prop:StokesShellProblemResolvEstL2}Let $\Omega\subset\RR^n$ be a bounded Lipschitz domain with connected $\mathcal{M}_{\H}^{3/2,2}(1)$-bound\-ary. Let $\alpha>0$. Let $\omega_\alpha\in[0,\pi/2)$ given by Proposition~\ref{prop:StokesShellOPResolvEstL2}. For $\mu\in[0,\pi-\omega_\alpha)$, for any $\lambda\in\Sigma_\mu\cup\{0\}$, for any 
\begin{align*}
    (\ff,\phi,\Gamma)\in\L^2(\Omega;\CC^n)\times\D_{2,\circ}(\Delta_{\partial\Omega})\times\L^2(\partial\Omega;\CC)=\widetilde{\mathcal{L}}^2(\Omega),
\end{align*}
the system \eqref{eq:StokesFSIDomain} admits a unique solution $(\uu,\eta,\zeta)\in\D(\mathcal{A}_\mathcal{S})$ with a unique $\mathfrak{p}\in\L^2(\Omega)$, which, moreover, satisfy the estimates \eqref{eq:FullL2resolvEstimateStokesShell}.
\end{proposition}

\begin{proof}Let $(\ff,\phi,\Gamma)\in\L^2(\Omega;\CC^n)\times\D_{2,\circ}(\Delta_{\partial\Omega})\times\L^2(\partial\Omega;\CC)=\widetilde{\mathcal{L}}^2(\Omega)$, in particular $(\ff,\Gamma)\in\widetilde{\mathbf{L}}^2(\Omega)$, so that by Proposition~\ref{prop:LerayProjeAdaptFSIPureL2}, there exists a unique $\pi\in\H^{1,2}(\Omega;\CC)$, such that
\begin{align*}
    (\ff_{\sigma},\Gamma_{\sigma}):=\PP_{\mathcal{S},\Omega}(\ff,\Gamma) = (\ff-\nabla\pi,\Gamma+\pi|_{\partial\Omega})\in \widetilde{\mathbf{L}}^2_{\sigma}(\Omega)
\end{align*}
which in particular means $\div \ff_\sigma =0$ and  $\ff_{\sigma|_{\partial\Omega}}\cdot\nn= \Gamma_{\sigma}$. In particular, one can extend naturally $\PP_{\mathcal{S},\Omega}$ as orthogonal projection defined on $\widetilde{\mathcal{L}}^{2}(\Omega)$ onto $\widetilde{\mathcal{L}}^{2}_{\sigma}(\Omega)$, still denoted the same way, setting
\begin{align}
    \PP_{\mathcal{S},\Omega}(\ff,\phi,\Gamma) := (\ff_{\sigma},\phi,\Gamma_{\sigma}).\label{eq:naturalExtAdaptedLerayProj}
\end{align}
By Proposition~\ref{prop:StokesShellOPResolvEstL2}, the system
\begin{equation*}\tag{LFS${_\lambda}$}\label{eq:StokesFSIDomainDiverFree}
    \left\{\begin{aligned}
        \lambda \uu - \Delta\uu + \nabla{\mathfrak{q}} & = \ff_{\sigma} & \quad & \text{in $\Omega$}, \\
        \div \uu & =  0 & \quad & \text{in $\Omega$}, \\
        \uu  & = \zeta\nn&  &  \text{on $\partial\Omega$}, \\
        \lambda \eta - \zeta & =  \phi & \quad & \text{in $\partial\Omega$}, \\
        \lambda \zeta - \alpha\Delta_{\partial\Omega}\zeta + \Delta_{\partial\Omega}^2\eta+[\nn^\top\mathbb{T}(\uu,\mathfrak{q}) \nn ]_{|_{\partial\Omega}} &= \Gamma_{\sigma}  & \quad & \text{in $\partial\Omega$},  
    \end{aligned}\right.
\end{equation*}
admits a unique solution $(\uu,\eta,\zeta)\in\D(\mathcal{A}_\mathcal{S})$ and a unique $\mathfrak{q}\in\L^2(\Omega)$ with appropriate estimates. Now, rewriting, $\ff_{\sigma}=\ff-\nabla\pi$ and $\Gamma_{\sigma} = \Gamma + \pi|_{\partial\Omega}$, one can set $\mathfrak{p}:=\mathfrak{q}+\pi$, and we then obtain directly
\begin{equation*}\tag{LFS${_\lambda}$}
    \left\{\begin{aligned}
        \lambda \uu - \Delta\uu + \nabla{\mathfrak{p}} & = \ff & \quad & \text{in $\Omega$}, \\
        \div \uu & =  0 & \quad & \text{in $\Omega$}, \\
        \uu  & = \zeta\nn&  &  \text{on $\partial\Omega$}, \\
        \lambda \eta - \zeta & =  \phi & \quad & \text{in $\partial\Omega$}, \\
        \lambda \zeta - \alpha\Delta_{\partial\Omega}\zeta + \Delta_{\partial\Omega}^2\eta+[\nn^\top\mathbb{T}(\uu,\mathfrak{p}) \nn ]_{|_{\partial\Omega}} &= \Gamma  & \quad & \text{in $\partial\Omega$},  
    \end{aligned}\right.
\end{equation*}
The complete estimate including  $\mathfrak{p}$ follows by linearity and the boundedness of the adapted Leray projection (i.e. continuous dependance of $\pi$ with respect to $(\ff,\Gamma)$), Proposition~\ref{prop:LerayProjeAdaptFSIPureL2}. Uniqueness is straightforward by linearity and Proposition~\ref{prop:StokesShellOPResolvEstL2}.
\end{proof}

\begin{remark}One can improve the results Propositions~\ref{prop:StokesShellOPResolvEstL2} and \ref{prop:StokesShellProblemResolvEstL2} in two ways which are not needed here:
\begin{itemize}
    \item Without further assumption, in Proposition~\ref{prop:StokesShellOPResolvEstL2}, \eqref{eq:FullL2resolvEstimateStokesShell} can be proved with some additional work, including the following estimate
    \begin{align*}
        |\lambda|^{1/2}\lVert (-\Delta_{\partial\Omega})^{3/2}\eta\rVert_{\L^2(\partial\Omega)} \lesssim_{\mu,\Omega,\alpha} \lVert \ff\rVert_{\L^2(\Omega)}+\lVert \Delta_{\partial\Omega}\phi\rVert_{\L^2(\partial\Omega)}+\lVert \Gamma\rVert_{\L^2(\partial\Omega)}.
    \end{align*}
    \item If $\Omega\subset\RR^n$, $n=2,3$, has a Lispchitz boundary with small enough Lipschitz constant and $\H^{2,2}$-boundary regularity, one can improve the results , showing that
    \begin{align*}
        \nn^{\top}\TT(\uu,\mathfrak{p})\nn\in\L^2_{\circ}(\partial\Omega),\quad\text{ then by linearity }\quad\Delta_{\partial\Omega}^2\eta\in\L^2_{\circ}(\partial\Omega)
    \end{align*}
    having only $\eta\in\H^{2,2}_{\circ}(\partial\Omega)$.
\end{itemize}
The latter, if shifted to the weak setting by a proper duality argument allows to deal with generic $\C^1\cap\H^{2,2}$ (even $\H^{2,2}$ in dimension $n=2$) reference geometry to construct weak solutions, even for the non-linear evolution system, which would yield a sharp result.
\end{remark}

\subsection{Resolvent estimates on Sobolev and Besov spaces}\label{sec:StokesShellResolvent}

We start introducing the complete scale function spaces that are going to of use for the $\L^p$-type theory for the Stokes--Shell operator, guided by the intuition by taking $\lambda=0$ in \eqref{eq:StokesFSIDomain} and standard trace theory.

\begin{definition}\label{def:StokesShellSpaces} For $1<p<\infty$, $q\in[1,\infty]$, $s>-1+1/p$, $s-1/p\notin\NN$, and $\Omega$ a bounded Lipschitz domain with connected boundary, we define
    \begin{align*}
    \mathcal{H}^{s,p}(\Omega)&:=\H^{s,p}(\Omega;\CC^n)\times \B^{s+2-1/p}_{p,p,\circ}( \partial\Omega ;\CC)\times\B^{s-1/p}_{p,p}( \partial\Omega;\CC ) ,\\
    \mathcal{B}^{s}_{p,q}(\Omega)&:=\B^{s}_{p,q}(\Omega;\CC^n)\times \B^{s+2-1/p}_{p,q,\circ}( \partial\Omega ;\CC)\times\B^{s-1/p}_{p,q}( \partial\Omega ;\CC),\\
    \mathcal{H}^{s,p}_{\sigma}(\Omega)&:=\{(\uu,\eta,\zeta)\in\H^{s,p}_\sigma(\Omega)\times \B^{s+2-1/p}_{p,p,\circ}( \partial\Omega )\times\B^{s-1/p}_{p,p,\circ}( \partial\Omega ) : \uu|_{\partial\Omega} =\zeta \nn\},\\
    \mathcal{B}^{s,\sigma}_{p,q}(\Omega)&:=\{(\uu,\eta,\zeta)\in\B^{s,\sigma}_{p,q}(\Omega)\times \B^{s+2-1/p}_{p,q,\circ}( \partial\Omega )\times\B^{s-1/p}_{p,q,\circ}( \partial\Omega ) : \uu|_{\partial\Omega} =\zeta\nn\}.
    \end{align*}
We set $\mathcal{L}^p(\Omega):=\mathcal{H}^{0,p}(\Omega)$ and $\mathcal{L}^p_{\sigma}(\Omega):=\mathcal{H}^{0,p}_\sigma(\Omega)$. 
\end{definition}

\begin{theorem}\label{thm:LFSIDomainBspq} Let $0<\beta<1$. Let $p\in(1,\infty)$, $q\in[1,\infty]$, $s\in(-1+1/p,\beta-1+1/p)$. Let $\Omega$ be a bounded Lipschitz domain with connected boundary of class $\mathcal{M}_{\B}^{3+\beta,p,q}(\epsilon)$, $\epsilon>0$ small enough. There exists $\omega :=\omega_{\alpha,\Omega}\in[0,\pi/2)$, such that provided $\mu\in[0,\pi-\omega)$, for every $\lambda\in\Sigma_\mu\cup\{0\}$ and every
\begin{align*}
    (\ff,\phi,\Gamma)\in\B^{s}_{p,q}(\Omega;\CC^n)\times\B^{s+2-1/p}_{p,q,\circ}(\partial\Omega;\CC)\times\B^{s-1/p}_{p,q}(\partial\Omega;\CC)
\end{align*}
the system \eqref{eq:StokesFSIDomain} admits a unique solution
\begin{align*}
    (\uu,\mathfrak{p},\eta,\zeta)\in\B^{s+2,\sigma}_{p,q}(\Omega;\CC^n)\times\B^{s+1}_{p,q}(\Omega;\CC)\times\B^{s+4-1/p}_{p,q,\circ}(\partial\Omega;\CC)\times\B^{s+2-1/p}_{p,q,\circ}(\partial\Omega;\CC)
\end{align*}
such that
\begin{align*}
\int_{\partial\Omega}\nn^\top\TT (\uu,\mathfrak{p})|_{\partial\Omega}\nn \,\d \sigma =\int_{\partial\Omega} \Gamma \,\d \sigma 
\end{align*}
with the estimate
\begin{align*}
    (1+|\lambda|)\Big[\lVert \uu\rVert_{\B^{s}_{p,q}(\Omega)}&+ \lVert \eta\rVert_{\B^{s+2-1/p}_{p,q}(\partial\Omega)}+ \lVert \zeta\rVert_{\B^{s-1/p}_{p,q}(\partial\Omega)}\Big]\\
    &+\lVert (\nabla^2 \uu, \nabla\mathfrak{p})\rVert_{\B^{s}_{p,q}(\Omega)} +\lVert \eta\rVert_{\B^{s+4-1/p}_{p,q}(\partial\Omega)}+ \lVert \zeta\rVert_{\B^{s+2-1/p}_{p,q}(\partial\Omega)}\\
    &\qquad \qquad \lesssim_{\omega,\alpha,\Omega}^{p,s,\mu} \lVert \ff\rVert_{\B^{s}_{p,q}(\Omega)} +\lVert \phi\rVert_{\B^{s+2-1/p}_{p,q}(\partial\Omega)}+ \lVert \Gamma\rVert_{\B^{s-1/p}_{p,q}(\partial\Omega)}.
\end{align*}
A similar result holds for Sobolev spaces, setting $q=p$, with $(\H^{s,p},\H^{s+1,p},\H^{s+2,p})$ replacing $(\B^{s}_{p,q},\B^{s+1}_{p,q},\B^{s+2}_{p,q})$.
\end{theorem}

The proof of the theorem above will yield the following straightforward consequence.

\begin{corollary}\label{cor:FSIOperatorBspqHsp}Let $0<\beta\leqslant1$. Let $p\in(1,\infty)$, $q,r\in[1,\infty]$, $s\in(-1+1/p,\beta-1+1/p)$. Let $\Omega$ be a bounded Lipschitz domain with connected boundary of class $\mathcal{M}_{\H}^{3/2,2}(1)\cap\mathcal{M}_{\B}^{3+\beta,p,q}(\epsilon)$, $\epsilon>0$ small enough. There exists $\omega :=\omega_{\alpha,\Omega}\in[0,\pi/2)$ such that $\mathcal{A}_\mathcal{S}$ is an invertible $\omega$-sectorial operator 
\begin{itemize}
    \item on $\mathcal{H}^{s,p}_{\sigma}(\Omega)$ with domain $\D^{s}_{p}(\mathcal{A}_\mathcal{S})=\mathcal{H}^{s+2,p}_{\sigma}(\Omega);$
    \item on $\mathcal{B}^{s,\sigma}_{p,q}(\Omega)$ with domain $\D^{s}_{p,q}(\mathcal{A}_\mathcal{S})=\mathcal{B}^{s+2,\sigma}_{p,q}(\Omega)$;
\end{itemize}
and the operator is densely defined whenever $q$ is finite.

\medbreak

\noindent Furthermore, in any of the cases above, the following identity holds
\begin{align}
    \mathcal{A}_\mathcal{S}\begin{bmatrix}
        \uu\\
        \eta\\
        \zeta
    \end{bmatrix}= \PP_{\Omega,\mathcal{S}}\begin{bmatrix}
        -\Delta\uu\\
        -\zeta\\
        -\alpha\Delta_{\partial\Omega}\zeta+\Delta_{\partial\Omega}^2\eta+2\nn^\top(\DD\uu)\nn
    \end{bmatrix},\qquad \forall (\uu,\eta,\zeta)\in\D^{s}_{p,q}(\mathcal{A}_\mathcal{S}).\label{eq:StokesShellP(-Delta)}
\end{align}
\end{corollary}
For $\beta=1$ and $s<1/p$, it suffices to apply the preceding theorem with $\beta$ slightly decreased, keeping $s<-1+\beta+1/p$.
\begin{remark}Note that \eqref{eq:StokesShellP(-Delta)} is not a definition but rather a consequence from the definition, allowed by the gain of regularity which is in turn a consequence of the extra boundary regularity assumption. Additionally, note that if $p\geqslant 2$, then $\mathcal{M}_{\H}^{3/2,2}(1)\cap\mathcal{M}_{\B}^{3+\beta,p,q}(\epsilon)=\mathcal{M}_{\B}^{3+\beta,p,q}(\epsilon)$.
\end{remark}

\begin{proof}[of Theorem~\ref{thm:LFSIDomainBspq}]

\textbf{Step 1:} The resolvent estimate for large parameters $|\lambda|\geqslant 1$.

\noindent \textbf{Step 1.1: Preliminary setting.}
Fix $\vartheta>0$ such that
\begin{align*}
    0<\vartheta<s+1-1/p<\beta.
\end{align*}
For $\ff\in\Ccinfty(\Omega;\CC^n)$ and $\phi\in\C^\infty_\circ(\partial\Omega;\CC)$, $\Gamma\in\C^\infty(\partial\Omega;\CC)$, consider the energy solution $(\uu,\mathfrak{p},\eta,\zeta)$ to \eqref{eq:StokesFSIDomain} given by Proposition~\ref{prop:StokesShellProblemResolvEstL2}. As in \cite[Theorem~6.2]{BreitGaudin2025}, we may regularize the boundary charts and first work with smooth solutions.

Let $\varphi_j$, $j=1,\ldots,N$, be the boundary graphs, with $\nabla'\varphi_j\in\mathcal{M}_{\H,\tt or}^{1/2,2}(\RR^{n-1})\cap\mathcal{M}^{2+\beta,p,q}_{\B,\tt or}(\RR^{n-1})$. Take $U_0\Subset\Omega$ and a partition of unity $(\chi_j)_{j\in\llb0,N\rrb}$ subordinate to the interior and boundary neighbourhoods. Let $\boldsymbol{\Phi}_j$ be the lifted charts given by Theorem~\ref{thm:LiftTraceMultiplier}, and set
\begin{align*}
    J_j:=\det(\nabla \boldsymbol{\Phi}_j),\qquad \mathbf{B}_j:=J_j(\nabla \boldsymbol{\Phi}_j)^{-1},\qquad
    S_j:=\boldsymbol{\Phi}_j|_{\partial\RR^n_+},\qquad a_j:=\sqrt{\det\boldsymbol{\mathsf{g}}_j},
\end{align*}
where $\boldsymbol{\mathsf{g}}_j$ is the metric induced by $S_j$. Translations and rotations are omitted. Set $\mathbf{A}_j:=\mathbf{B}_j(\nabla \boldsymbol{\Phi}_j)^{-T}$ and $C_j:=a_j\boldsymbol{\mathsf{g}}_j^{-1}$.

The multiplier extension estimates, including \cite[Proposition~2.38]{BreitGaudin2025} at the two low indices, give
\begin{align}\label{eq:StokesShellChartMultiplierBulk}
    \lVert \nabla \boldsymbol{\Phi}_j-\I\rVert_{\mathcal{M}^{t,p,q}_{\B,\tt or}(\RR^n_+)}
    &\lesssim_{p,q,s,\vartheta,n}
    \lVert\varphi_j\rVert_{\mathcal{M}^{3+\beta,p,q}_{\B}(\RR^{n-1})}
    \lesssim\epsilon,
    \quad t\in\{s-\vartheta,s,s+1,s+2\}.
\end{align}
The multiplier algebra property and the Neumann series give, for the same $t$,
\begin{align}\label{eq:StokesShellCoefficientMultiplierBulk}
    &\lVert J_j-1\rVert_{\mathcal{M}^{t,p,q}_{\B,\tt or}(\RR^n_+)}
    +\lVert J_j^{-1}-1\rVert_{\mathcal{M}^{t,p,q}_{\B,\tt or}(\RR^n_+)}
    +\lVert(\nabla \boldsymbol{\Phi}_j)^{-1}-\I\rVert_{\mathcal{M}^{t,p,q}_{\B,\tt or}(\RR^n_+)}
    +\lVert \mathbf{B}_j-\I\rVert_{\mathcal{M}^{t,p,q}_{\B,\tt or}(\RR^n_+)}\notag\\
    &\qquad+\lVert \mathbf{B}_j^{-1}-\I\rVert_{\mathcal{M}^{t,p,q}_{\B,\tt or}(\RR^n_+)}
    +\lVert \mathbf{A}_j-\I\rVert_{\mathcal{M}^{t,p,q}_{\B,\tt or}(\RR^n_+)}
    \lesssim_{p,q,s,\vartheta,n}
    \lVert\varphi_j\rVert_{\mathcal{M}^{3+\beta,p,q}_{\B}(\RR^{n-1})}
    \lesssim\epsilon.
\end{align}
On the boundary, $\boldsymbol{\mathsf{g}}_j=\I+\nabla'\varphi_j\otimes\nabla'\varphi_j$. The same argument and the power series for the square root yield
\begin{align}\label{eq:StokesShellCoefficientMultiplierSurface}
    &\lVert a_j-1\rVert_{\mathcal{M}^{t,p,q}_{\B,\tt or}(\RR^{n-1})}
    +\lVert a_j^{-1}-1\rVert_{\mathcal{M}^{t,p,q}_{\B,\tt or}(\RR^{n-1})}
    +\lVert C_j-\I\rVert_{\mathcal{M}^{t,p,q}_{\B,\tt or}(\RR^{n-1})}\notag\\
    &\qquad\lesssim_{p,q,s,n}
    \lVert\nabla'\varphi_j\rVert_{\mathcal{M}^{t,p,q}_{\B,\tt or}(\RR^{n-1})}^2
    \lesssim\epsilon^2,
    \qquad -1+1/p < t\leqslant s+3-1/p<2+\beta.
\end{align}
We will only need the weaker bound $C\epsilon$. For $$h_j:= \left[ a_j^{-1}\mathbf{B}_j|_{\partial\RR^n_+}(\nn\circ S_j)-(-\mathfrak{e}_n) \right] = \Big(\frac{\nabla'\varphi_j}{1+|\nabla'\varphi_j|^2},0\Big),$$ the trace multiplier estimates also give
\begin{align}\label{eq:StokesShellNormalMultiplier}
    &\lVert \mathcal{T} h_j
        \rVert_{\mathcal{M}^{t,p,q}_{\B,\tt or}(\RR^n_+)}
    \lesssim_{p,q,s,n}
    \lVert\varphi_j\rVert_{\mathcal{M}^{3+\beta,p,q}_{\B}(\RR^{n-1})}
    \lesssim_{p,q,s,n}\epsilon,
    \quad -1+1/p< t\leqslant s+2.
\end{align}
The bulk pullbacks are bounded at the indices used below. On the boundary, we use scalar pullbacks at positive indices and density pullbacks at negative indices.

\medbreak

\noindent \textbf{Step 1.2: Localisation and the divergence condition.}
Fix $j\in\llb 1,N\rrb$. We set
\begin{align*}
    \uu_j&:=\mathbf{B}_j[(\chi_j\uu)\circ\boldsymbol{\Phi}_j],& \mathfrak{p}_j&:=(\chi_j\mathfrak{p})\circ\boldsymbol{\Phi}_j,\\
    \eta_j&:=(\chi_j\eta)\circ S_j,& \zeta_j&:=a_j[(\chi_j\zeta)\circ S_j].
\end{align*}
By the Piola identity and the boundary condition in \eqref{eq:StokesFSIDomain},
\begin{align*}
    \div\uu_j=J_j[\nabla\chi_j\cdot\uu]\circ\boldsymbol{\Phi}_j, \qquad \uu_j|_{\partial\RR^n_+}\cdot(-\mathfrak{e}_n)=\zeta_j.
\end{align*}
Thus $\eta_j$ is a scalar pullback and $\zeta_j$ is a density pullback.

Set
\begin{align*}
    m_j:=\int_{\partial\Omega}\chi_j\zeta\,\d\sigma,\qquad
    k_j:=\int_{\partial\Omega}\chi_j\eta\,\d\sigma,\qquad
    \ell_j:=\int_{\partial\Omega}\chi_j\phi\,\d\sigma.
\end{align*}
Then
\begin{align}\label{eq:StokesShellLocalMoments}
    \int_{\RR^n_+}\div\uu_j\,\d x=m_j,\qquad \lambda k_j-m_j=\ell_j.
\end{align}
Choose $b_j\in\C^\infty_c(\RR^{n-1})$, supported in the chart, with $\int_{\RR^{n-1}}a_jb_j\,\d x'=1$. Let $\ww_j\in\B^{s+2}_{p,q}(\RR^n_+;\CC^n)$ be a fixed compactly supported lifting of
\begin{align*}
    \ww_j|_{\partial\RR^n_+}=\mathbf{B}_j|_{\partial\RR^n_+}(\nn\circ S_j)b_j.
\end{align*}
By the trace theorem followed by a cutoff, $\lVert\ww_j\rVert_{\B^{s+2}_{p,q}(\RR^n_+)}\lesssim_{p,q,s,\Omega}(1+\epsilon)\lVert b_j\rVert_{\B^{s+2-1/p}_{p,q}(\RR^{n-1})}$. The functions $b_j$ are normalized fixed bumps, and $\int_{\RR^n_+}\div\ww_j\,\d x=1$ by the normal trace of $\ww_j$. Set
\begin{align*}
    \widetilde\eta_j&:=\eta_j-k_jb_j,\qquad \widetilde\zeta_j:=\zeta_j-m_ja_jb_j,\\
    \boldsymbol{\omega}_j(x',x_n)&:=(\mathcal{T}h_j)[(\uu_j-m_j\ww_j)\cdot(-\mathfrak{e}_n)],\qquad \widetilde\uu_j:=\uu_j-m_j\ww_j-\boldsymbol{\omega}_j.
\end{align*}
Since $\boldsymbol{\omega}_j\cdot\mathfrak{e}_n=0$, its divergence has integral zero. We set
\begin{align}\label{eq:StokesShellDivergenceDatum}
    g_j:=J_j[(\nabla\chi_j\cdot\uu)\circ\boldsymbol{\Phi}_j] -m_j\div\ww_j,\qquad \int_{\RR^n_+}g_j\,\d x=0.
\end{align}
Localized expressions are extended by zero away from the coordinate neighbourhoods within $\overline{\RR^n_+}$. We use $(\nabla v)_{r\ell}=\partial_{x_\ell}v_r$ and take $\div(\mathbf{A}_j\nabla v)$ component-wise. Set
\begin{align*}
    L_jw&:=a_j^{-1}\div'(C_j\nabla'w),\\
    T_{1,j}w&:=\div'(C_j\nabla'(a_j^{-1}w)),\\
    T_{2,j}w&:=\div'(C_j\nabla'[a_j^{-1}\div'(C_j\nabla'w)]).
\end{align*}
The first two localized equations hold in $\RR^n_+$:
\begin{subequations}\label{eq:StokesShellLocalizedSystem}
\begin{align}
    \lambda\widetilde\uu_j-\Delta\widetilde\uu_j+\nabla\mathfrak{p}_j &=\mathbf{B}_j\Big[ \big(\chi_j\ff-(\Delta\chi_j)\uu -2\nabla\chi_j\cdot\nabla\uu +(\nabla\chi_j)\mathfrak{p}\big)\circ\boldsymbol{\Phi}_j \Big]\notag\\
    &\quad+(\nabla \boldsymbol{\Phi}_j)^{-1}\div\!\left(\mathbf{A}_j\nabla(\mathbf{B}_j^{-1}\uu_j)\right)-\Delta\widetilde\uu_j\notag\\&\quad+(\I-\mathbf{A}_j)\nabla\mathfrak{p}_j-\lambda(m_j\ww_j+\boldsymbol{\omega}_j),
    \label{eq:StokesShellLocalizedMomentum}\\
    \div\widetilde\uu_j&=g_j-\div\boldsymbol{\omega}_j. \label{eq:StokesShellCorrectedDivergence}
\end{align}
The three boundary equations hold on $\partial\RR^n_+$, identified with $\RR^{n-1}$:
\begin{align}
    \widetilde\uu_j|_{\partial\RR^n_+}-\widetilde\zeta_j(-\mathfrak{e}_n) &=0, \label{eq:StokesShellCorrectedBoundary}\\
    \lambda\widetilde\eta_j-\widetilde\zeta_j &=(\chi_j\phi)\circ S_j-\ell_jb_j+(a_j^{-1}-1)\widetilde\zeta_j, \label{eq:StokesShellCorrectedKinematic}\\
    \lambda\widetilde\zeta_j-\alpha\Delta'\widetilde\zeta_j+\Delta'^2\widetilde\eta_j\notag\\
    {}+(-\mathfrak{e}_n)^\top\TT(\widetilde\uu_j,\mathfrak{p}_j)|_{\partial\RR^n_+}(-\mathfrak{e}_n) &=a_j\Big[\big(\chi_j\Gamma-\alpha[\Delta_{\partial\Omega},\chi_j]\zeta+[\Delta_{\partial\Omega}^2,\chi_j]\eta\notag\\
    &\hspace{45mm}+2(\partial_{\nn}\chi_j)\zeta\big)\circ S_j\Big]\notag\\
    &\quad+\alpha(T_{1,j}-\Delta')\widetilde\zeta_j-(T_{2,j}-\Delta'^2)\widetilde\eta_j\notag\\
    &\quad+2(-\mathfrak{e}_n)^\top(\nabla\widetilde\uu_j)|_{\partial\RR^n_+}(-\mathfrak{e}_n)+(a_j-1)\mathfrak{p}_j|_{\partial\RR^n_+}\notag\\
    &\quad-2a_j(\nn\circ S_j)^\top\left[\nabla(\mathbf{B}_j^{-1}\uu_j)(\nabla \boldsymbol{\Phi}_j)^{-1}\right]|_{\partial\RR^n_+}(\nn\circ S_j)\notag\\
    &\quad-\lambda m_ja_jb_j+\alpha m_jT_{1,j}(a_jb_j)-k_jT_{2,j}b_j. \label{eq:StokesShellLocalizedShell}
\end{align}
\end{subequations}

The stress terms in \eqref{eq:StokesShellLocalizedShell} follow from the cutoff identity and the chain rule
\begin{align}\label{eq:StokesShellLocalStressCommutator}
    \nn^\top\TT(\chi_j\uu,\chi_j\mathfrak{p})|_{\partial\Omega}\nn
    =\chi_j\,\nn^\top\TT(\uu,\mathfrak{p})|_{\partial\Omega}\nn
       +2(\partial_{\nn}\chi_j)\zeta.
\end{align}
\begin{align}\label{eq:StokesShellLocalStressChainRule}
    \nabla\!\left[(\mathbf{B}_j^{-1}v)\circ\boldsymbol{\Phi}_j^{-1}\right] \circ\boldsymbol{\Phi}_j =\nabla(\mathbf{B}_j^{-1}v)(\nabla \boldsymbol{\Phi}_j)^{-1}.
\end{align}
The corrections give
\begin{align}\label{eq:StokesShellLocalBoundaryMoments}
    \int_{\RR^{n-1}}\widetilde\zeta_j\,\d x'=0,\qquad
    \int_{\RR^{n-1}}a_j\widetilde\eta_j\,\d x'=0.
\end{align}
and \eqref{eq:StokesShellLocalMoments} yields the cancellation in \eqref{eq:StokesShellCorrectedKinematic}
\begin{align}\label{eq:StokesShellLocalKinematicCancellation}
    (a_j^{-1}-1)m_ja_jb_j-\lambda k_jb_j+m_ja_jb_j
       =-\ell_jb_j,
\end{align}

We now estimate the divergence datum in the homogeneous space required by Theorem~\ref{thm:halfSpaceStokesShell}. If $v$ is supported in a fixed compact subset of $\overline{\RR^n_+}$ and $\int v=0$, then
\begin{align}\label{eq:StokesShellCompactMomentEstimate}
    \lVert E_0v\rVert_{\dot\B^{s-1}_{p,q}(\RR^n)} \lesssim_{p,q,s,\vartheta,\Omega} \lVert v\rVert_{\B^{s-\vartheta}_{p,q}(\RR^n_+)},
\end{align}
where $E_0$ denotes extension by zero. Indeed, $-1+1/p<s-\vartheta<1/p$, so that $E_0$ is bounded at the latter index. The high frequencies are controlled since $\vartheta<1$. For $k<0$, cancellation of the mean and compact support yield
\begin{align*}
    \lVert\dot\Delta_kE_0v\rVert_{\L^p(\RR^n)} \lesssim_{p,s,n} 2^{k(1+n/p')}\lVert v\rVert_{\B^{s-\vartheta}_{p,q}(\RR^n_+)}.
\end{align*}
These low frequencies are summable since $s+n/p'>0$.

Using the fluid equation, we have
\begin{align*}
    \lambda m_j
    =\int_\Omega\nabla\chi_j\cdot(\Delta\uu-\nabla\mathfrak{p}+\ff)\,\d x.
\end{align*}
By \eqref{eq:StokesShellCompactMomentEstimate} applied to $\lambda g_j$, composition and multiplication at index $s-\vartheta$ give
\begin{align}\label{eq:StokesShellDivergenceEstimate}
    |\lambda|\lVert g_j\rVert_{\dot\B^{s-1}_{p,q,0}(\RR^n_+)}+|\lambda m_j| \lesssim_{p,q,s,\vartheta,\Omega} \lVert\ff\rVert_{\B^s_{p,q}(\Omega)} +\lVert\uu\rVert_{\B^{s+2-\vartheta}_{p,q}(\Omega)} +\lVert\mathfrak{p}\rVert_{\B^{s+1-\vartheta}_{p,q}(\Omega)}.
\end{align}
Also, $\lVert\nabla g_j\rVert_{\dot\B^s_{p,q}(\RR^n_+)}\lesssim_{p,q,s,\vartheta,\Omega}\lVert\uu\rVert_{\B^{s+2-\vartheta}_{p,q}(\Omega)}$, by multiplication at index $s+1$ and $m_j=\int_\Omega\nabla\chi_j\cdot\uu\,\d x$. Since $E_0\div\boldsymbol{\omega}_j=\div E_0\boldsymbol{\omega}_j$, \eqref{eq:StokesShellNormalMultiplier} gives
\begin{align}
    |\lambda|\lVert\div\boldsymbol{\omega}_j\rVert_{\dot{\B}^{s-1}_{p,q,0}(\RR^n_+)}+\lVert\div\boldsymbol{\omega}_j\rVert_{\dot{\B}^{s+1}_{p,q}(\RR^n_+)} &\lesssim_{p,s,n}|\lambda|\lVert\boldsymbol{\omega}_j\rVert_{\B^s_{p,q}(\RR^n_+)}+\lVert\boldsymbol{\omega}_j\rVert_{\B^{s+2}_{p,q}(\RR^n_+)}\\
    &\lesssim_{p,s,n}\epsilon\big(|\lambda|\lVert\widetilde\uu_j\rVert_{\B^s_{p,q}(\RR^n_+)}+\lVert\widetilde\uu_j\rVert_{\B^{s+2}_{p,q}(\RR^n_+)}\big).
\end{align}

\medbreak

\noindent \textbf{Step 1.3: Estimates for the transformed problem.}
In \eqref{eq:StokesShellLocalizedMomentum}, substitute $\uu_j=\widetilde\uu_j+m_j\ww_j+\boldsymbol{\omega}_j$. The difference of the transformed viscous operator and $\Delta$, applied to $v$, is
\begin{align*}
    &(\nabla \boldsymbol{\Phi}_j)^{-1}\div\left((\mathbf{A}_j-\I)\nabla(\mathbf{B}_j^{-1}v)\right)\\
    &\qquad+\left((\nabla \boldsymbol{\Phi}_j)^{-1}-\I\right)\Delta(\mathbf{B}_j^{-1}v)
       +\Delta\left((\mathbf{B}_j^{-1}-\I)v\right).
\end{align*}
By \eqref{eq:StokesShellCoefficientMultiplierBulk} at the indices $s,s+1,s+2$, this difference and the pressure perturbation satisfy
\begin{align*}
    &\left\lVert(\nabla \boldsymbol{\Phi}_j)^{-1}\div\!\left(\mathbf{A}_j\nabla(\mathbf{B}_j^{-1}v)\right)-\Delta v\right\rVert_{\dot\B^s_{p,q}(\RR^n_+)}+\lVert(\I-\mathbf{A}_j)\nabla\mathfrak{q}\rVert_{\dot\B^s_{p,q}(\RR^n_+)}\\
    &\qquad\lesssim_{p,q,s,n,\Omega}\epsilon\big(\lVert v\rVert_{\B^{s+2}_{p,q}(\RR^n_+)}+\lVert\mathfrak{q}\rVert_{\B^{s+1}_{p,q}(\RR^n_+)}\big).
\end{align*}
The passage to the homogeneous norm at index $s$ follows from compact support as in \cite[Step~2, proof of Thm.~6.2]{BreitGaudin2025}. The cutoff terms and the terms involving $m_j\ww_j$ are bounded by the right-hand side of \eqref{eq:StokesShellDivergenceEstimate}. The terms involving $\boldsymbol{\omega}_j$ are bounded by $C\epsilon\big(|\lambda|\lVert\widetilde\uu_j\rVert_{\B^s_{p,q}(\RR^n_+)}+\lVert\widetilde\uu_j\rVert_{\B^{s+2}_{p,q}(\RR^n_+)}\big)$ by \eqref{eq:StokesShellNormalMultiplier}. There is no perturbation of the factor $\lambda$ in the Piola-transformed principal part.

In \eqref{eq:StokesShellLocalizedShell}, we keep the surface operators in divergence form. In particular,
\begin{align*}
    (T_{2,j}-\Delta'^2)w &=\div'((C_j-\I)\nabla'[a_j^{-1}\div'(C_j\nabla'w)])\\
    &\quad+\Delta'[(a_j^{-1}-1)\div'(C_j\nabla'w)] +\Delta'\div'((C_j-\I)\nabla'w).
\end{align*}
By \eqref{eq:StokesShellCoefficientMultiplierSurface}, at the positive indices $s+1-1/p$, $s+2-1/p$ and $s+3-1/p$, we obtain
\begin{align*}
    \lVert(T_{1,j}-\Delta')w\rVert_{\B^{s-1/p}_{p,q}(\RR^{n-1})}&\lesssim_{p,q,s,n}\epsilon\lVert w\rVert_{\B^{s+2-1/p}_{p,q}(\RR^{n-1})},\\
    \lVert(T_{2,j}-\Delta'^2)w\rVert_{\B^{s-1/p}_{p,q}(\RR^{n-1})}&\lesssim_{p,q,s,n}\epsilon\lVert w\rVert_{\B^{s+4-1/p}_{p,q}(\RR^{n-1})}.
\end{align*}

Set $\psi_j:=\chi_j\circ S_j$ and $\psi_j^0(x'):=\chi_j(x',0)$ in the rotated coordinates, with a fixed tangential cutoff if necessary. The chain rule, the graph multiplier bound and the small Lipschitz norm give
\begin{align*}
    &\lVert\psi_j-\psi_j^0\rVert_{\mathcal{M}^{s+4-1/p,p,q}_{\B,\tt or}(\RR^{n-1})}  +\lVert\psi_j-\psi_j^0\rVert_{\mathcal{M}^{s+2-1/p,p,q}_{\B,\tt or}(\RR^{n-1})}\\
    &\qquad\lesssim_{p,q,s,n,\Omega} \lVert\varphi_j\rVert_{\L^\infty(\operatorname{supp}\psi_j)} +\lVert\nabla'\varphi_j\rVert_{\mathcal{M}^{s+3-1/p,p,q}_{\B,\tt or}(\RR^{n-1})}\lesssim_{p,q,s,n,\Omega}\epsilon.
\end{align*}
At index $s-1/p\in(-1,0)$ we use the small $\W^{1,\infty}$ norm of $\psi_j-\psi_j^0$. For $k=1,2$, write
\begin{align*}
    [T_{k,j},\psi_j] =[\Delta'^k,\psi_j^0]  +[\Delta'^k,\psi_j-\psi_j^0]  +[T_{k,j}-\Delta'^k,\psi_j].
\end{align*}
The last two terms are small at full order by the cutoff and operator bounds. The first is of order $2k-1$ by Leibniz' rule. Thus,
\begin{align*}
    \lVert[T_{1,j},\psi_j]w\rVert_{\B^{s-1/p}_{p,q}(\RR^{n-1})} &\lesssim_{p,q,s,n,\Omega} \epsilon\lVert w\rVert_{\B^{s+2-1/p}_{p,q}(\RR^{n-1})} +\lVert w\rVert_{\B^{s+1-1/p}_{p,q}(\RR^{n-1})},\\
    \lVert[T_{2,j},\psi_j]w\rVert_{\B^{s-1/p}_{p,q}(\RR^{n-1})}
    &\lesssim_{p,q,s,n,\Omega} \epsilon\lVert w\rVert_{\B^{s+4-1/p}_{p,q}(\RR^{n-1})} +\lVert w\rVert_{\B^{s+3-1/p}_{p,q}(\RR^{n-1})}.
\end{align*}
We apply these estimates after a larger localisation, to the density representative of $\zeta$ and the scalar representative of $\eta$, respectively.

For the stresses, \eqref{eq:StokesShellLocalStressChainRule} and the trace theorem at the positive index $s+1-1/p-\vartheta$ give
\begin{align*}
    &\left\lVert a_j(\nn\circ S_j)^\top\left[\TT\big((\mathbf{B}_j^{-1}v)\circ\boldsymbol{\Phi}_j^{-1},\mathfrak{q}\circ\boldsymbol{\Phi}_j^{-1}\big)\circ S_j\right](\nn\circ S_j)\right\rVert_{\B^{s-1/p}_{p,q}(\RR^{n-1})}\\
    &\qquad\lesssim_{p,q,s,\vartheta,n,\Omega}\lVert v\rVert_{\B^{s+2-\vartheta}_{p,q}(\RR^n_+)}+\lVert\mathfrak{q}\rVert_{\B^{s+1-\vartheta}_{p,q}(\RR^n_+)}.
\end{align*}
The flat stress and the cutoff stress in \eqref{eq:StokesShellLocalStressCommutator} are estimated at the same trace index. The force $a_j[(\chi_j\Gamma)\circ S_j]$ is estimated by the density pullback. The corrections involving $m_j$, $\lambda m_j$ and $k_j$ are controlled by Step 1.2 and the full-order bounds for $T_{1,j}$ and $T_{2,j}$ on the fixed bumps, while the stress of $\boldsymbol{\omega}_j$ is controlled by \eqref{eq:StokesShellNormalMultiplier}.

In \eqref{eq:StokesShellCorrectedKinematic}, \eqref{eq:StokesShellCoefficientMultiplierSurface} gives
\begin{align*}
    &\lVert(a_j^{-1}-1)\widetilde\zeta_j\rVert_{\B^{s+2-1/p}_{p,q}(\RR^{n-1})} \leqslant \lVert a_j^{-1}-1\rVert_{\mathcal{M}^{s+2-1/p,p,q}_{\B,\tt or}(\RR^{n-1})} \lVert\widetilde\zeta_j\rVert_{\B^{s+2-1/p}_{p,q}(\RR^{n-1})}\\
    &\lesssim_{p,q,s,n}\epsilon\lVert\widetilde\zeta_j\rVert_{\B^{s+2-1/p}_{p,q}(\RR^{n-1})}.
\end{align*}
The other terms are bounded by $\lVert\phi\rVert_{\B^{s+2-1/p}_{p,q}(\partial\Omega)}$ by scalar pullback and the definition of $\ell_j$.

For reconstruction, use the inverse Piola transformation at $t=s,s+2$ and scalar pullback for $\widetilde\eta_j+k_jb_j$ and $a_j^{-1}\widetilde\zeta_j+m_jb_j$ at the positive indices. At the negative index use the density description
\begin{align*}
    \lVert\zeta\rVert_{\B^{s-1/p}_{p,q}(\partial\Omega)} &\lesssim_{p,q,s,\Omega}\sum_{j=1}^N \left[\lVert\widetilde\zeta_j\rVert_{\B^{s-1/p}_{p,q}(\RR^{n-1})}  +|m_j|\lVert a_jb_j\rVert_{\B^{s-1/p}_{p,q}(\RR^{n-1})}\right].
\end{align*}
where the norm of $a_jb_j$ is controlled by its positive norm. For the parameter-weighted terms use \eqref{eq:StokesShellDivergenceEstimate} and $|\lambda k_j|\leqslant|m_j|+|\ell_j|$.

Applying Theorem~\ref{thm:halfSpaceStokesShell}, choosing $\epsilon$ sufficiently small to absorb the principal perturbations, and summing over the boundary charts gives the desired estimate up to lower-order terms. The interior chart is treated by the whole-space Stokes estimate. The estimates just established yield
\begin{align}\label{eq:StokesShellIncompleteBesovEstimate}
    |\lambda|\Big[\lVert\uu\rVert_{\B^s_{p,q}(\Omega)} &+\lVert\eta\rVert_{\B^{s+2-1/p}_{p,q}(\partial\Omega)} +\lVert\zeta\rVert_{\B^{s-1/p}_{p,q}(\partial\Omega)}\Big]\notag\\
    &+\lVert\uu\rVert_{\B^{s+2}_{p,q}(\Omega)}+\lVert\mathfrak{p}\rVert_{\B^{s+1}_{p,q}(\Omega)} +\lVert\eta\rVert_{\B^{s+4-1/p}_{p,q}(\partial\Omega)} +\lVert\zeta\rVert_{\B^{s+2-1/p}_{p,q}(\partial\Omega)}\notag\\
    &\lesssim_{p,q,s,\mu,\alpha,\Omega}\lVert\ff\rVert_{\B^s_{p,q}(\Omega)} +\lVert\phi\rVert_{\B^{s+2-1/p}_{p,q}(\partial\Omega)} +\lVert\Gamma\rVert_{\B^{s-1/p}_{p,q}(\partial\Omega)}\notag\\
    &+\lVert\uu\rVert_{\B^{s+2-\vartheta}_{p,q}(\Omega)} +\lVert\mathfrak{p}\rVert_{\B^{s+1-\vartheta}_{p,q}(\Omega)} +\lVert\eta\rVert_{\B^{s+4-1/p-\vartheta}_{p,q}(\partial\Omega)} +\lVert\zeta\rVert_{\B^{s+2-1/p-\vartheta}_{p,q}(\partial\Omega)}.
\end{align}

\medbreak

\noindent \textbf{Step 1.4: The final resolvent estimate.}
We first deal with the pressure on the right-hand side. Combining the normal component of the fluid equation with the surface equation gives
\begin{align}\label{eq:RobinpressureProofBspqLFSI}
    \left\{\begin{aligned}
        \Delta\mathfrak{p}&=\div\ff&&\text{in }\Omega,\\
        \partial_{\nn}\mathfrak{p}+\mathfrak{p} &=(\ff+\Delta\uu)\cdot\nn-\Gamma -\alpha\Delta_{\partial\Omega}\zeta+\Delta_{\partial\Omega}^2\eta  +2\nn^\top(\DD\uu)\nn&&\text{on }\partial\Omega.
    \end{aligned}\right.
\end{align}
This is understood as the weak Robin problem \eqref{eq:Robin}, with volume datum $\ff+\Delta\uu$. No separate normal trace of $\ff$ is required. Notice that the terms containing $\lambda$ have cancelled out.

The surface operators at the shifted indices are estimated in divergence form as in Step 1.3. Thus Corollary~\ref{cor:PoissonRobinPb} at the index $s-\vartheta$, together with the trace estimate for the viscous stress, gives
\begin{align*}
    \lVert\mathfrak{p}\rVert_{\B^{s+1-\vartheta}_{p,q}(\Omega)}&\lesssim_{p,q,s,\vartheta,\Omega}  \lVert\ff\rVert_{\B^s_{p,q}(\Omega)} +\lVert\Gamma\rVert_{\B^{s-1/p}_{p,q}(\partial\Omega)} +\lVert\uu\rVert_{\B^{s+2-\vartheta}_{p,q}(\Omega)}\\
    &\qquad\qquad\qquad+\lVert\eta\rVert_{\B^{s+4-1/p-\vartheta}_{p,q}(\partial\Omega)} +\lVert\zeta\rVert_{\B^{s+2-1/p-\vartheta}_{p,q}(\partial\Omega)}.
\end{align*}
Substitute this into \eqref{eq:StokesShellIncompleteBesovEstimate}. Interpolation and Young's inequality give, for every $\kappa>0$,
\begin{align*}
    \lVert\uu\rVert_{\B^{s+2-\vartheta}_{p,q}(\Omega)} &\leqslant\kappa\lVert\uu\rVert_{\B^{s+2}_{p,q}(\Omega)}  +C_\kappa\lVert\uu\rVert_{\B^s_{p,q}(\Omega)},\\
    \lVert\eta\rVert_{\B^{s+4-1/p-\vartheta}_{p,q}(\partial\Omega)}&\leqslant\kappa\lVert\eta\rVert_{\B^{s+4-1/p}_{p,q}(\partial\Omega)} +C_\kappa\lVert\eta\rVert_{\B^{s+2-1/p}_{p,q}(\partial\Omega)},\\
    \lVert\zeta\rVert_{\B^{s+2-1/p-\vartheta}_{p,q}(\partial\Omega)} &\leqslant\kappa\lVert\zeta\rVert_{\B^{s+2-1/p}_{p,q}(\partial\Omega)}  +C_\kappa\lVert\zeta\rVert_{\B^{s-1/p}_{p,q}(\partial\Omega)}.
\end{align*}
Choose first $\kappa$ sufficiently small, and then $R_0\geqslant 1$ sufficiently large. For $|\lambda|\geqslant R_0$, all these terms are absorbed into the left-hand side of \eqref{eq:StokesShellIncompleteBesovEstimate}. Consequently, we have obtained
\begin{align*}
    (1+|\lambda|)\Big[\lVert\uu\rVert_{\B^s_{p,q}(\Omega)}
    &+\lVert\eta\rVert_{\B^{s+2-1/p}_{p,q}(\partial\Omega)}  +\lVert\zeta\rVert_{\B^{s-1/p}_{p,q}(\partial\Omega)}\Big]\\
    &+\lVert\uu\rVert_{\B^{s+2}_{p,q}(\Omega)}  +\lVert\mathfrak{p}\rVert_{\B^{s+1}_{p,q}(\Omega)}  +\lVert\eta\rVert_{\B^{s+4-1/p}_{p,q}(\partial\Omega)}+\lVert\zeta\rVert_{\B^{s+2-1/p}_{p,q}(\partial\Omega)}\\
    &\qquad\lesssim_{p,q,s,\mu,\alpha,\Omega}^{R_0}
    \lVert\ff\rVert_{\B^s_{p,q}(\Omega)} +\lVert\phi\rVert_{\B^{s+2-1/p}_{p,q}(\partial\Omega)} +\lVert\Gamma\rVert_{\B^{s-1/p}_{p,q}(\partial\Omega)}.
\end{align*}
\textbf{Step 1.5: Solvability of the resolvent problem, and closed extension on $\mathcal{A}_\mathcal{S}$.} For $q<\infty$, density extends the preceding estimate to the data spaces of the theorem. The energy solution operator on these spaces is given by $(\lambda\I+\mathcal{A}_\mathcal{S})^{-1}\PP_{\mathcal{S},\Omega}$, using \eqref{eq:naturalExtAdaptedLerayProj} and Proposition~\ref{prop:AdaptedlerayProjAllSpaces}.

For uniqueness, suppose the data vanish. If $p\geqslant2$, boundedness of $\Omega$ gives $\uu\in\H^{1,2}(\Omega;\CC^n)$, $\eta\in\H^{3,2}_\circ(\partial\Omega)$ and $\zeta\in\H^{1,2}_\circ(\partial\Omega)$. Proposition~\ref{prop:StokesShellOPResolvEstL2} then gives uniqueness in the energy class.

If $1<p<2$, put $p_0=p$ and $\frac{1}{p_{j+1}}=\max\{\frac{1}{2},\frac{1}{p_j}-\frac{1}{n}\}$. Since $\zeta=\lambda\eta$, initially $\zeta\in\B^{2-1/p_1}_{p_1,p_1}(\partial\Omega)$. For $\delta>0$ sufficiently small and $\theta=(3-\delta)/2$, Proposition~\ref{prop:InhomogeneousStokesDirPbBddDomain}, Lemma~\ref{lem:ExtensionpartialTrace} and the shell equation give $\uu\in\H^{1+1/p_1-\delta,p_1}(\Omega;\CC^n)$, $\mathfrak{p}\in\H^{1/p_1-\delta,p_1}(\Omega)$ and $\eta,\zeta\in\D_{p_1,\circ}((-\Delta_{\partial\Omega})^\theta)$. Consistency of fractional powers gives $\zeta\in\H^{1,p_1}_\circ(\partial\Omega)$ by applying the embedding $\D_{p_1,\circ}((-\Delta_{\partial\Omega})^{\theta-1/2})\hookrightarrow\H^{1,p_1}(\partial\Omega)$ to $(-\Delta_{\partial\Omega})^{1/2}\zeta$. At each subsequent step use the embeddings $\H^{1+1/p_j-\delta,p_j}(\Omega)\hookrightarrow\L^{p_{j+1}}(\Omega)$ and $\D_{p_j,\circ}((-\Delta_{\partial\Omega})^\theta)\hookrightarrow\B^{1-\delta}_{p_{j+1},p_{j+1}}(\partial\Omega)$. At $p_N=2$, the shell equation gives $\eta\in\D_{2,\circ}((-\Delta_{\partial\Omega})^{3/2})$, and Proposition~\ref{prop:StokesShellOPResolvEstL2} again applies.

Consequently, $\mathcal{A}_\mathcal{S}$ has a closed sectorial extension on $\mathcal{B}^{s,\sigma}_{p,q}(\Omega)$ with domain
\begin{align*}
    \D^{s}_{p,q}(\mathcal{A}_\mathcal{S})=\mathcal{B}^{s+2,\sigma}_{p,q}(\Omega)
\end{align*}
and the description
\begin{align*}
    \mathcal{A}_\mathcal{S}\begin{bmatrix}
        \uu\\
        \eta\\
        \zeta
    \end{bmatrix}=\begin{bmatrix}
        -\div(\TT(\uu,\mathfrak{p}))\\
        -\zeta\\
        -\alpha\Delta_{\partial\Omega}\zeta+\Delta_{\partial\Omega}^2\eta+\nn^\top\TT(\uu,\mathfrak{p})\nn
    \end{bmatrix} = \PP_{\Omega,\mathcal{S}}\begin{bmatrix}
        -\Delta\uu\\
        -\zeta\\
        -\alpha\Delta_{\partial\Omega}\zeta+\Delta_{\partial\Omega}^2\eta+2\nn^\top(\DD\uu)\nn
    \end{bmatrix}.
\end{align*}
This description follows from \eqref{eq:RobinpressureProofBspqLFSI}, Corollary~\ref{cor:PoissonRobinPb} and Proposition~\ref{prop:AdaptedlerayProjAllSpaces}. We have $\Sigma_{\mu}\cap\B_{R_0}(0)^c\subset\rho^{s}_{p,q}(-\mathcal{A}_\mathcal{S})$. Real interpolation gives the resolvent bounds for $q=\infty$. Uniqueness follows by embedding the solution spaces at index $s$ and $q=\infty$ into those at index $s-\varepsilon$ and $q=1$.

\textbf{Step 2:  Resolvent parameter $\lambda$ in the ball $\{0\}\cup\overline{\B_{R_0}(0)}\cap\Sigma_\mu$.} The embedding $\D^{s}_{p,q}(\mathcal{A}_\mathcal{S})=\mathcal{B}^{s+2,\sigma}_{p,q}(\Omega)\hookrightarrow\mathcal{B}^{s,\sigma}_{p,q}(\Omega)$ is compact. By the Fredholm alternative the spectrum consists of isolated eigenvalues. The energy embeddings and the iteration of Step 1.5 give $\sigma^{s}_{p,q}(\mathcal{A}_\mathcal{S})\subset\sigma_2(\mathcal{A}_\mathcal{S})$. Hence $\{0\}\cup\overline{\B_{R_0}(0)}\cap\Sigma_\mu\subset\rho^{s}_{p,q}(-\mathcal{A}_\mathcal{S})$, and holomorphy of the resolvent gives
\begin{align*}
    \sup_{\lambda \in \{0\}\cup\overline{\B_{R_0}(0)}\cap\Sigma_\mu} \lVert (1+|\lambda|)(\lambda\I+\mathcal{A}_\mathcal{S})^{-1}\rVert_{\mathcal{L}(\mathcal{B}^{s,\sigma}_{p,q}(\Omega))}<\infty.
\end{align*}
This finishes the proof, since the solvability of the full (unconstrained) problem for $\lambda \in \{0\}\cup\overline{\B_{R_0}(0)}\cap\Sigma_\mu$ follows by considering the solution operator $(\lambda\I+\mathcal{A}_\mathcal{S})^{-1}\PP_{\Omega,\mathcal{S}}$ and Proposition~\ref{prop:AdaptedlerayProjAllSpaces}.
\end{proof}

\subsection{The extended Stokes-Shell operator: interpolation and domain characterization}\label{sec:StokesShellInterpolation}

We start with an interpolation result for the ``reduced scales'' of corresponding function spaces as introduced by \eqref{eq:ReducedScaleHsp}--\eqref{eq:ReducedScaleBspq}.

\begin{proposition}\label{prop:InterpolationSpacesDivergenceFreeFSI} Let $1<p<\infty$, $1\leqslant q,q_0,q_1\leqslant \infty$ and $s_0,s_1>-1+1/p$, such that $s_0< s_1$ and $s_j-1/p\notin\NN$, $j=0,1$. Let $\theta\in(0,1)$. Let  $0 < \beta \leqslant 1$. Consider $\Omega$ to be a bounded Lipschitz domain with connected boundary, and set
\begin{align*}
    s= (1-\theta)s_0+\theta s_1,\qquad s-1/p\notin\NN\text{.}
\end{align*}
Provided either
\begin{itemize}
    \item   $s_1<1/p$,  and $\Omega$ has a purely Lipschitz boundary; or
    \item $s_1<\beta+1/p$, and $\Omega$ has a $\mathcal{M}^{1+\beta,p,q}_{\B}(1)$-boundary;
    \item $s_1<1+\beta+1/p$, and $\Omega$ has a $\mathcal{M}^{2+\beta,p,q}_{\B}(\epsilon)$-boundary for some small enough $\epsilon>0$;
\end{itemize}
we have the following interpolation identities with equivalence of norms
\begin{enumerate}
    \item $(\check{{\mathcal{B}}}^{s_0,\sigma}_{p,q_0}(\Omega),\check{{\mathcal{B}}}^{s_1,\sigma}_{p,q_1}(\Omega))_{\theta,q}=(\check{{\mathcal{H}}}^{s_0,p}_{\sigma}(\Omega),\check{{\mathcal{H}}}^{s_1,p}_{\sigma}(\Omega))_{\theta,q}=\check{{\mathcal{B}}}^{s,\sigma}_{p,q}(\Omega)$\label{eq:realInterpHomBspqBddLip};
    \item $[\check{{\mathcal{H}}}^{s_0,p}_{\sigma}(\Omega),\check{{\mathcal{H}}}^{s_1,p}_{\sigma}(\Omega)]_{\theta} = \check{{\mathcal{H}}}^{s,p}_{\sigma}(\Omega)$\label{eq:complexInterpHomSobBddLip}.
\end{enumerate}
Furthermore, if $\Omega$ has boundary regularity $\mathcal{M}^{s_1+1-1/p,p,p}_{\B}(\epsilon)$ (\textit{resp.} $\mathcal{M}^{s_1+1-1/p,p,1}_{\B}(\epsilon)$, with $s_1\geqslant n/p+1$) then \ref{eq:realInterpHomBspqBddLip} and \ref{eq:complexInterpHomSobBddLip} (\textit{resp.}\ref{eq:realInterpHomBspqBddLip} for Besov spaces) remain valid.
\end{proposition}

\begin{proof}We just deal with \ref{eq:realInterpHomBspqBddLip} for Besov spaces the other identities admit a similar proof. We first notice that the embedding 
\begin{align*}
    (\check{\mathcal{B}}^{s_0,\sigma}_{p,q_0}(\Omega),\check{\mathcal{B}}^{s_1,\sigma}_{p,q_1}(\Omega))_{\theta,q}\hookrightarrow\check{\mathcal{B}}^{s,\sigma}_{p,q}(\Omega)
\end{align*}
is straightforward. 
\textbf{Step 1:} We prove the cases
\begin{itemize}
    \item   $s_1<1/p$,  and $\Omega$ has a purely Lipschitz boundary; or
    \item $s_1<\beta+1/p$, and $\Omega$ has a $\mathcal{M}^{1+\beta,p,q}_{\B}(1)$-boundary;
\end{itemize}
The key point is the operator $\E_{\partial\Omega,\nn}^{\sigma}$ from Lemma~\ref{lem:SurjecTraceDivergencefree}. Indeed, we introduce the operators
\begin{align*}
    \check{\mathcal{P}}_{0,\sigma}(\uu,\zeta):= (\uu-\E_{\partial\Omega,\nn}^{\sigma}(\zeta),\,\zeta)
\end{align*}
as well as
\begin{align*}
    \check{\mathcal{E}}_{0,\sigma}(\vv,\eta):= (\vv+\E_{\partial\Omega,\nn}^{\sigma}(\eta),\,\eta).
\end{align*}
We obtain the boundedness properties
\begin{align*}
    \check{\mathcal{P}}_{0,\sigma}\,:\,\check{{\mathcal{B}}}^{s_j,\sigma}_{p,q_j}(\Omega)\longrightarrow \B^{s_j,\sigma}_{p,q_j,0}(\Omega)\times\B^{s_j-1/p}_{p,q_j,\circ}(\partial\Omega)
\end{align*}
as well as
\begin{align*}
     \check{\mathcal{E}}_{0,\sigma}\,:\,\B^{s_j,\sigma}_{p,q_j,0}(\Omega)\times\B^{s_j-1/p}_{p,q_j,\circ}(\partial\Omega)\longrightarrow\check{{\mathcal{B}}}^{s_j,\sigma}_{p,q_j}(\Omega).
\end{align*}
Furthermore, it holds $\check{\mathcal{E}}_{0,\sigma}\check{\mathcal{P}}_{0,\sigma}=\I$ on $\check{{\mathcal{B}}}^{s_j,\sigma}_{p,q_j}(\Omega)$, and  $\check{\mathcal{P}}_{0,\sigma}\check{\mathcal{E}}_{0,\sigma}=\I$, $j=0,1$ on $\B^{s_j,\sigma}_{p,q_j,0}(\Omega)\times\B^{s_j-1/p}_{p,q_j,\circ}(\partial\Omega)$, they are consistent bounded operators in the cases
\begin{enumerate}
    \item  $-1+1/p<s_j<1/p$ with a purely Lipschitz boundary;
    \item  $1/p-\beta<s_j<\beta+1/p$ with $\mathcal{M}^{1+\beta,p,{q}}_{\B}(1)$-boundary;
\end{enumerate}
So that in each of the cases above, by a retraction co-retraction argument it holds,
\begin{align*}
    &(\check{{\mathcal{B}}}^{s_0,\sigma}_{p,q_0}(\Omega),\check{{\mathcal{B}}}^{s_1,\sigma}_{p,q_1}(\Omega))_{\theta,q} \\
    &= \check{\mathcal{E}}_{0,\sigma} \Big(\B^{s_0,\sigma}_{p,q_0,0}(\Omega)\times\B^{s_0-1/p}_{p,q_0,\circ}(\partial\Omega),\B^{s_1,\sigma}_{p,q_1,0}(\Omega)\times\B^{s_1-1/p}_{p,q_1,\circ}(\partial\Omega)\Big)_{\theta,q} \\
    &= \check{\mathcal{E}}_{0,\sigma} \Big[\B^{s,\sigma}_{p,q,0}(\Omega)\times\B^{s-1/p}_{p,q,\circ}(\partial\Omega)\Big] \\
    &= \check{{\mathcal{B}}}^{s,\sigma}_{p,q}(\Omega).
\end{align*}
This finishes the proof for the case of Lipschitz domains. To glue interpolation scales with different retracts and co-retracts but common overlap, it suffices to apply Wolff's reiteration Theorem \cite[Thm.~2]{JansonNilssonPeetre1984}. This concludes the proof for the case
\begin{center}
    $-1+1/p<s_j<\beta+1/p$ with $\mathcal{M}^{1+\beta,p,{q}}_{\B}(1)$-boundary.
\end{center}
\textbf{Step 2:} Now, we perform the case with $1/p<s_0<s<s_1<1+\beta+1/p$, and $\Omega$ has a $\mathcal{M}^{2+\beta,p,q}_{\B}(\epsilon)$-boundary for some small enough $\epsilon>0$. We start considering $\ww_\zeta$ the unique solution of
\begin{align*}
        \left\{ \begin{array}{rllr}
         - \Delta \ww_\zeta +\nabla \mathfrak{p}_\zeta &= 0 \text{, }&&\text{ in } \Omega\text{,}\\
        \div \ww_\zeta &= 0\text{, } &&\text{ in } \Omega\text{,}\\
        \ww_\zeta {}_{|_{\partial\Omega}} &=\zeta\nn\text{, } &&\text{ on } \partial\Omega\text{.}
    \end{array}
    \right.
\end{align*}
and for $(\uu,\zeta)\in \check{{\mathcal{B}}}^{s_j,\sigma}_{p,q_j}(\Omega)$, we define
\begin{align*}
    \widetilde{\boldsymbol{\mathcal{P}}}_{0,\sigma}(\uu,\zeta):=(\uu-\ww_\zeta,\zeta)\in\B^{s_j,\sigma}_{p,q_j,\mathcal{D}}(\Omega)\times\B^{s_j-1/p}_{p,q_j,\circ}(\partial\Omega)
\end{align*}
and for any $(\vv,\zeta)\in\B^{s_j,\sigma}_{p,q_j,\mathcal{D}}(\Omega)\times\B^{s_j-1/p}_{p,q_j,\circ}(\partial\Omega)$,
\begin{align*}
    \widetilde{\boldsymbol{\mathcal{E}}}_{0,\sigma}(\vv,\zeta):=(\vv+\ww_\zeta,\zeta)\in \check{{\mathcal{B}}}^{s_j,\sigma}_{p,q_j}(\Omega).
\end{align*}
By uniqueness of the solution $\ww_\zeta$ at the lower index, both operators agree with their respective restrictions at the higher index. They are bounded at both indices. Indeed, since   a $\mathcal{M}^{2+\beta,p,q}_{\B}(\epsilon)$-boundary is in particular a $\mathcal{M}^{2,p,q}_{\B}(\epsilon)$ boundary, by Proposition~\ref{prop:InhomogeneousStokesDirPbBddDomain}
\begin{align*}
    \lVert \ww_\zeta\rVert_{\B^{s_j}_{p,q_j}(\Omega)}\lesssim_{p,s_j,q_j,n,\Omega} \lVert \zeta\nn\rVert_{\B^{s_j-1/p}_{p,q_j}(\partial\Omega)}\lesssim_{p,s_j,q_j,n,\Omega}\lVert \nn\rVert_{\mathcal{M}^{s_j-1/p,p,q_j}_{\B,\tt or}(\partial\Omega)} \lVert \zeta\rVert_{\B^{s_j-1/p}_{p,q_j}(\partial\Omega)}.
\end{align*}
where the last follows from the fact that $\nn\in\mathcal{M}^{1+\beta,p,q}_{\B,\tt or}(\partial\Omega)\hookrightarrow\mathcal{M}^{s_j-1/p,p,q_j}_{\B,\tt or}(\partial\Omega)$, which, we recall, is due to the $\mathcal{M}^{2+\beta,p,q}_{\B}(\epsilon)$-boundary regularity assumption. Here we use $s_j-1/p<1+\beta$ and interpolate at two neighbouring indices, so that the estimate holds for any $q_j\in[1,\infty]$. Therefore, we have obtained
\begin{align*}
    \widetilde{\boldsymbol{\mathcal{P}}}_{0,\sigma}\in\mathcal{L}(\check{\mathcal{B}}^{s_j,\sigma}_{p,q_j}(\Omega),\B^{s_j,\sigma}_{p,q_j,\mathcal{D}}(\Omega)\times\B^{s_j-1/p}_{p,q_j,\circ}(\partial\Omega)),\\
    \widetilde{\boldsymbol{\mathcal{E}}}_{0,\sigma}\in\mathcal{L}(\B^{s_j,\sigma}_{p,q_j,\mathcal{D}}(\Omega)\times\B^{s_j-1/p}_{p,q_j,\circ}(\partial\Omega),\check{\mathcal{B}}^{s_j,\sigma}_{p,q_j}(\Omega)),
\end{align*}
with the identity
\begin{align*}
    \widetilde{\boldsymbol{\mathcal{E}}}_{0,\sigma}\widetilde{\boldsymbol{\mathcal{P}}}_{0,\sigma}=\I\quad\text{ on }\quad \check{{\mathcal{B}}}^{s_j,\sigma}_{p,q_j}(\Omega),\quad\text{ and }\quad\widetilde{\boldsymbol{\mathcal{P}}}_{0,\sigma}\widetilde{\boldsymbol{\mathcal{E}}}_{0,\sigma}=\I\quad\text{ on }\quad \B^{s_j,\sigma}_{p,q_j,\mathcal{D}}(\Omega)\times\B^{s_j-1/p}_{p,q_j,\circ}(\partial\Omega).
\end{align*}
Therefore, by a retraction co-retraction argument it holds,
\begin{align*}
    &(\check{{\mathcal{B}}}^{s_0,\sigma}_{p,q_0}(\Omega),\check{{\mathcal{B}}}^{s_1,\sigma}_{p,q_1}(\Omega))_{\theta,q} \\
    &= \widetilde{\boldsymbol{\mathcal{E}}}_{0,\sigma} \Big(\B^{s_0,\sigma}_{p,q_0,\mathcal{D}}(\Omega)\times\B^{s_0-1/p}_{p,q_0,\circ}(\partial\Omega),\B^{s_1,\sigma}_{p,q_1,\mathcal{D}}(\Omega)\times\B^{s_1-1/p}_{p,q_1,\circ}(\partial\Omega)\Big)_{\theta,q} \\
    &= \widetilde{\boldsymbol{\mathcal{E}}}_{0,\sigma} \Big[\Big(\B^{s_0,\sigma}_{p,q_0,\mathcal{D}}(\Omega),\B^{s_1,\sigma}_{p,q_1,\mathcal{D}}(\Omega)\Big)_{\theta,q}\times\big(\B^{s_0-1/p}_{p,q_0,\circ}(\partial\Omega),\B^{s_1-1/p}_{p,q_1,\circ}(\partial\Omega)\Big)_{\theta,q}\Big] .
\end{align*}
However, by \cite[Prop.~7.1,~eq.~(7.1)]{BreitGaudin2025} and \eqref{interpropSpaceMultip} from Proposition~\ref{prop:BesovBesselPotentialMultiplierBoundary}, \begin{align*}
   &\widetilde{\boldsymbol{\mathcal{E}}}_{0,\sigma} \Big[\Big(\B^{s_0,\sigma}_{p,q_0,\mathcal{D}}(\Omega),\B^{s_1,\sigma}_{p,q_1,\mathcal{D}}(\Omega)\Big)_{\theta,q}\times\big(\B^{s_0-1/p}_{p,q_0,\circ}(\partial\Omega),\B^{s_1-1/p}_{p,q_1,\circ}(\partial\Omega)\Big)_{\theta,q}\Big] \\
    &=\widetilde{\boldsymbol{\mathcal{E}}}_{0,\sigma}  \Big[\B^{s,\sigma}_{p,q,\mathcal{D}}(\Omega)\times\B^{s-1/p}_{p,q,\circ}(\partial\Omega)\Big] \\&=\check{{\mathcal{B}}}^{s,\sigma}_{p,q}(\Omega).
\end{align*}
Thus, we have obtained the result in the case
\begin{center}
    $1/p<s_j<1+\beta+1/p$ with $\mathcal{M}^{2+\beta,p,{q}}_{\B}(\epsilon)$-boundary.
\end{center}
Now, we finish the proof. Since a $\mathcal{M}^{2+\beta,p,{q}}_{\B}(\epsilon)$-boundary is in particular a $\mathcal{M}^{2,p,{q}}_{\B}(\epsilon)$-boundary, the result from Step 1, is valid for any $-1+1/p<s_0<s<s_1<1+1/p$. Since both interpolation scales overlap over $1/p<s<1+1/p$, applying Wolff's reiteration Theorem  again, \cite[Thm.~2]{JansonNilssonPeetre1984}, concludes the whole proof by yielding the final case $-1+1/p<s_0<s<s_1<1+\beta+1/p$ with $\mathcal{M}^{2+\beta,p,{q}}_{\B}(\epsilon)$-boundary.
\end{proof}

\begin{lemma}\label{lem:InterpolationLFSIOpDomain}Let $1< p<\infty$, $r,q\in[1,\infty]$. Let $0<\beta\leqslant 1$. Let  $\Omega$ be a bounded Lipschitz domain with $\mathcal{M}_{\H}^{3/2,2}(1)\cap\mathcal{M}^{3+\beta,p,q}(\epsilon)$-boundary for $\epsilon>0$ small enough. Let $s\in(-1+1/p,\beta-1+1/p)$, then for all $\theta\in(0,1)$ such that $s+2\theta\neq1/p,1+1/p$, it holds as sets and with equivalence of norms
\begin{align*}
    [\mathcal{H}^{s,p}_{\sigma}(\Omega),\D^{s}_{p}(\mathcal{A}_\mathcal{S})]_{\theta} &= \mathcal{H}^{s+2\theta,p}_{\sigma}(\Omega), \quad\text{ and }\\
    (\mathcal{H}^{s,p}_{\sigma}(\Omega),\D^{s}_{p}(\mathcal{A}_\mathcal{S}))_{\theta,r}  &=(\mathcal{B}^{s,\sigma}_{p,q}(\Omega),\D^{s}_{p,q}(\mathcal{A}_\mathcal{S}))_{\theta,r} =\mathcal{B}^{s+2\theta,\sigma}_{p,r}(\Omega).
\end{align*}
\end{lemma}

\begin{proof}By Corollary~\ref{cor:FSIOperatorBspqHsp} and Definitions~\ref{def:StokesShellSpaces} and \eqref{eq:ReducedScaleHsp}--\eqref{eq:ReducedScaleBspq}, it holds the canonical identification
\begin{align*}
    \mathcal{B}^{s+k,\sigma}_{p,q}(\Omega)\simeq \check{\mathcal{B}}^{s+k,\sigma}_{p,q}(\Omega)\times\B^{s+2+k-1/p}_{p,q,\circ}(\partial\Omega), \qquad k=0,2.
\end{align*}
with $\D^{s}_{p,q}(\mathcal{A}_\mathcal{S})=\mathcal{B}^{s+2,\sigma}_{p,q}(\Omega)\simeq \check{\mathcal{B}}^{s+2,\sigma}_{p,q}(\Omega)\times\B^{s+4-1/p}_{p,q,\circ}(\partial\Omega)$. Consequently, by the previous canonical identification and Proposition~\ref{prop:InterpolationSpacesDivergenceFreeFSI}, we deduce
\begin{align*}
    (\mathcal{B}^{s,\sigma}_{p,q}(\Omega),\D^{s}_{p,q}(\mathcal{A}_\mathcal{S}))_{\theta,r} &\simeq(\check{\mathcal{B}}^{s,\sigma}_{p,q}(\Omega),\check{\mathcal{B}}^{s+2,\sigma}_{p,q}(\Omega))_{\theta,r} \times (\B^{s+2-1/p}_{p,q,\circ}(\partial\Omega),\B^{s+4-1/p}_{p,q,\circ}(\partial\Omega))_{\theta,r}\\
    &\simeq\check{\mathcal{B}}^{s+2\theta,\sigma}_{p,r}(\Omega) \times \B^{s+2+2\theta-1/p}_{p,r,\circ}(\partial\Omega)\\
    &\simeq\mathcal{B}^{s+2\theta,\sigma}_{p,r}(\Omega).
\end{align*}
The case for real interpolation of Sobolev spaces follows from $\mathcal{B}^{s+k,\sigma}_{p,1}(\Omega)\hookrightarrow\mathcal{H}^{s+k,p}_{\sigma}(\Omega)\hookrightarrow\mathcal{B}^{s+k,\sigma}_{p,\infty}(\Omega)$, $k=0,2$. The case of complex interpolation for Sobolev type spaces admits a similar proof.
\end{proof}

Now, we precise the behavior of the operator on any ground space when $s\in(-1+1/p,1/p)$, with a more precise description when the boundary regularity  matches the regularity of the bulk equation.

\begin{corollary}\label{cor:FSILsharpDomain}Let $1< p<\infty$, $q,r\in[1,\infty]$. Let $ \gamma\in(-1+1/p,1/p)$, and $\beta=\gamma+1-1/p$. Let  $\Omega$ be a bounded Lipschitz domain with connected $\mathcal{M}^{3+\beta,p,q}(\epsilon)$-boundary for $\epsilon>0$ small enough. Then,  there exists $\omega :=\omega_{\alpha,\Omega}\in[0,\pi/2)$ such that $\mathcal{A}_\mathcal{S}$ is an invertible $\omega$-sectorial operator on both
\begin{align*}
    \mathcal{H}^{s,p}_{\sigma}(\Omega)\qquad\text{ and }\qquad\mathcal{B}^{s,\sigma}_{p,r}(\Omega),\qquad \text{ for all $s\in(-1+1/p,1/p)$},
\end{align*}
and the operator is densely defined when $p\in(1,\infty)$ and $1\leqslant r<\infty$.

\medbreak

\noindent Furthermore, if more specifically, if $-1+1/p<s<\gamma$ it holds
\begin{align}
    \D^{s}_{p,r}(\mathcal{A}_\mathcal{S})=\mathcal{B}^{s+2,\sigma}_{p,r}(\Omega),\quad \text{ and }\quad
     \D^{s}_{p}(\mathcal{A}_\mathcal{S})=\mathcal{H}^{s+2,p}_\sigma(\Omega).\label{eq:DomainCaracFSIBsp1boundary}
\end{align}
and otherwise, if $s\in[\gamma,1/p)$, one as the characterization
\begin{align*}
    &\D^{s}_{p,r}(\mathcal{A}_\mathcal{S})=\{ (\uu,\eta,\zeta)\in\mathcal{B}^{s,\sigma}_{p,r}(\Omega):\uu\in\B^{s+2}_{p,r}(\Omega;\CC^n),\\
    &\qquad \eta,\zeta\in\B^{s+2-1/p}_{p,r,\circ}(\partial\Omega;\CC),\,\uu|_{\partial\Omega}=\zeta\nn,\, \, \Delta_{\partial\Omega}^2\eta \in\B^{s-1/p}_{p,r}(\partial\Omega;\CC)\}\label{eq:RoughDomainCaracFSI}
\end{align*}
and is a closed subspace of
\begin{align*}
    \B^{s+2,\sigma}_{p,r}(\Omega;\CC^n)\times \D_{p,r}^{s-1/p}(\Delta_{\partial\Omega}^2)\times\B^{s+2-1/p}_{p,r,\circ}(\partial\Omega;\CC).
\end{align*}
The induced norm is equivalent to the graph norm of $\mathcal{A}_\mathcal{S}$. A similar characterization holds for Bessel potential spaces.
\end{corollary}

\begin{proof} By Corollary~\ref{cor:FSIOperatorBspqHsp}, $\mathcal{A}_\mathcal{S}$ is an invertible $\omega$-sectorial operator on
\begin{align*}
    \mathcal{H}^{s,p}_\sigma(\Omega)\quad\text{ and }\quad\D^{s}_{p}(\mathcal{A}_\mathcal{S})=\mathcal{H}^{s+2,p}_\sigma(\Omega),\qquad -1+1/p<s<\beta-1+1/p.
\end{align*}
By complex interpolation, Lemma~\ref{lem:InterpolationLFSIOpDomain}, for all $\tau\in[\beta-1+1/p,1/p)$, $\mathcal{A}_\mathcal{S}$ remains an invertible $\omega$-sectorial operator on 
\begin{align*}
    [\mathcal{H}^{s,p}_\sigma(\Omega),\D^{s}_{p}(\mathcal{A}_\mathcal{S})]_{\frac{\tau-s}{2}}=\mathcal{H}^{\tau,p}_\sigma(\Omega).
\end{align*}
The same arguments apply for Besov spaces via  real interpolation. The domain characterization is direct consequence \eqref{eq:DomainCaracFSIBsp1boundary} from Corollary~\ref{cor:FSIOperatorBspqHsp}.

Now we treat the domain characterization in the case $s\geqslant\gamma$. Assume that $(\uu,\eta,\zeta)\in\mathcal{B}^{s,\sigma}_{p,r}(\Omega):\uu\in\B^{s+2}_{p,r}(\Omega;\CC^n),\,\eta,\zeta\in\B^{s+2-1/p}_{p,r}(\partial\Omega;\CC),\,\uu|_{\partial\Omega}=\zeta\nn,\, \, \Delta_{\partial\Omega}^2\eta \in\B^{s-1/p}_{p,r}(\partial\Omega;\CC)$, then by construction
\begin{align*}
    \begin{bmatrix}
        -\Delta\uu\\
        -\zeta\\
        -\alpha\Delta_{\partial\Omega}\zeta+\Delta_{\partial\Omega}^2\eta+2\nn^\top(\DD\uu)\nn
    \end{bmatrix}\in\B^{s}_{p,r}(\Omega;\CC^n)\times\B^{s+2-1/p}_{p,r,\circ}(\partial\Omega;\CC)\times\B^{s-1/p}_{p,r}(\partial\Omega;\CC)
\end{align*}
Proposition~\ref{prop:AdaptedlerayProjAllSpaces},
\begin{align*}
    \mathbb{P}_{\Omega,\mathcal{S}}\begin{bmatrix}
        -\Delta\uu\\
        -\zeta\\
        -\alpha\Delta_{\partial\Omega}\zeta+\Delta_{\partial\Omega}^2\eta+2\nn^\top(\DD\uu)\nn
    \end{bmatrix}\in\B^{s}_{p,r}(\Omega;\CC^n)\times\B^{s+2-1/p}_{p,r,\circ}(\partial\Omega;\CC)\times\B^{s-1/p}_{p,r,\circ}(\partial\Omega;\CC)
\end{align*}
which exactly means there exists a unique $\mathfrak{p}\in\B^{s+1}_{p,r}(\Omega;\CC)$, such that
\begin{align*}
    \begin{bmatrix}
        \ff\\
        \phi\\
        \Gamma
    \end{bmatrix}:=\begin{bmatrix}
        -\Delta\uu+\nabla\mathfrak{p}\\
        -\zeta\\
        -\alpha\Delta_{\partial\Omega}\zeta+\Delta_{\partial\Omega}^2\eta+\nn^\top\TT(\uu,\mathfrak{p})\nn
    \end{bmatrix}\in\B^{s,\sigma}_{p,r}(\Omega)\times\B^{s+2-1/p}_{p,r,\circ}(\partial\Omega;\CC)\times\B^{s-1/p}_{p,r,\circ}(\partial\Omega;\CC)
\end{align*}
and $\ff\cdot \nn = \Gamma$ on $\partial\Omega$.

Conversely, let $(\uu,\eta,\zeta)\in\D^{s}_{p,r}(\mathcal{A}_\mathcal{S})$, decreasing embedding of Sobolev and Besov spaces gives $(\uu,\eta,\zeta)\in\D^{s^\ast}_{p,r}(\mathcal{A}_\mathcal{S})$ for $-1+1/p<s^\ast<\gamma\leqslant s$, so that $\uu\in\B^{s^\ast+2}_{p,r}(\Omega;\CC^n),\,\zeta\in\B^{s^\ast+2-1/p}_{p,r}(\partial\Omega;\CC),\,\uu|_{\partial\Omega}=\zeta\nn,\, \, \eta \in\B^{s^\ast+4-1/p}_{p,r}(\partial\Omega;\CC)$, there exists a unique $\mathfrak{p}\in\B^{s^\ast+1}_{p,r}(\Omega;\CC)$ such that
\begin{align*}
    \begin{bmatrix}
        \ff\\
        \phi\\
        \Gamma
    \end{bmatrix}:=\begin{bmatrix}
        -\Delta\uu+\nabla\mathfrak{p}\\
        -\zeta\\
        -\alpha\Delta_{\partial\Omega}\zeta+\Delta_{\partial\Omega}^2\eta+\nn^\top\TT(\uu,\mathfrak{p})\nn
    \end{bmatrix}\in\B^{s,\sigma}_{p,r}(\Omega)\times\B^{s+2-1/p}_{p,r,\circ}(\partial\Omega;\CC)\times\B^{s-1/p}_{p,r,\circ}(\partial\Omega;\CC)
\end{align*}
and $\ff\cdot \nn = \Gamma$ on $\partial\Omega$. Thus $\zeta\in\B^{s+2-1/p}_{p,r,\circ}(\partial\Omega;\CC)$ and $\ff\in\B^{s,\sigma}_{p,r}(\Omega)$, by regularity uniqueness of the Stokes problem for $\mathcal{M}^{3+\beta,p,q}_{\B}$-boundary, by Proposition~\ref{prop:InhomogeneousStokesDirPbBddDomain}, this implies $(\uu,\mathfrak{p})\in\B^{s+2}_{p,r}(\Omega;\CC^n)\times\B^{s+1}_{p,r}(\Omega;\CC)$. by the trace theorem and linearity, it trivially holds
\begin{align*}
    \Delta_{\partial\Omega}^2\eta=\alpha\Delta_{\partial\Omega}\zeta-\nn^\top\TT(\uu,\mathfrak{p})\nn+\Gamma\in\B^{s-1/p}_{p,r,\circ}(\partial\Omega;\CC).
\end{align*}
The mean value and trace conditions define a closed subspace of the above product space. Since both this space and $\D^{s}_{p,r}(\mathcal{A}_\mathcal{S})$ endowed with the graph norm are continuously embedded in $\mathcal{B}^{s,\sigma}_{p,r}(\Omega)$ and coincide as sets, the equivalence of norms follows from the closed graph theorem. This finishes the proof.
\end{proof}

We conclude this section with a remark on a possible strategy to obtain a pure $\L^p$-type theory with the bounded $\mathbf{H}^\infty$-functional calculus on $\mathcal{L}^p$ and the $\L^q(\mathcal{L}^p)$-maximal regularity, and further properties. 

\begin{remark}Following the possible results indicated by Remark~\ref{rmk:HalfSpaceRboundedness}, one can prove $\mathcal{R}$--bound\-edness for the resolvent problem \eqref{eq:StokesFSIDomain} on $\mathcal{H}^{s,p}_{\sigma}(\Omega)$, $-1+1/p<s<-1+1/p+\beta^{(n)}_{p,r}$\footnote{ Actually $\beta^{(n)}_{p,r}=\beta-\max\big(0,\big(\frac{1}{r}-\frac{1}{p}\big)\big)\min\{n-1,(2+\beta)r\}$, up to choose $r\geqslant 1$ such that $\beta^{(n)}_{p,r}>0$.}, $1< p< \infty$, for a given $\mathcal{M}_{\H}^{3/2,2}(1)\cap\mathcal{M}^{3+\beta,r,q}(\epsilon)$-boundary, $0<\beta\leqslant 1$. This can be done following the strategies from \cite[p.~217--222]{BreitGaudin2025} (in a more involved way) along with the Kunstmann--Weis argument \cite[Thm.~9,~Props.~10~\&~11]{KunstmannWeis2017}. This last argument combined with boundedness of the $\mathbf{H}^\infty$-functional calculus on $\mathcal{H}^{s,2}_{\sigma}(\Omega)$, $-1/2<s<-1/2+\beta$ for a $\mathcal{M}_{\H}^{3+\beta,2}(\epsilon)$-boundary --which can be derived by real interpolation, Lemma~\ref{lem:InterpolationLFSIOpDomain}, and the Dore Theorem \cite[Thm.~6.1.2]{bookHaase2006}-- giving the bounded $\mathbf{H}^\infty$-functional calculus on $\mathcal{H}^{s,p}_{\sigma}(\Omega)$, $s\in(-1+1/p,-1+\beta^{(n)}_{p,r}+1/p)$\footnote{ For $\L^2$-based spaces, it seems possible to obtain the result requiring  only $\mathcal{M}_{\H}^{2,2}(\epsilon)\cap\C^1$-boundary regularity, using a weak triangular operator block formulation of the problem so that \cite[Cor.~7.1]{AgrestiHussein2023} should allow to prove $\mathbf{H}^\infty$-functional calculus on $\mathcal{H}^{s,2}_{\sigma}(\Omega)$, $s>-1/2$, close to $-1/2$, then on $\mathcal{L}^2_{\sigma}(\Omega)$ by complex interpolation.}. By complex interpolation, Lemma~\ref{lem:InterpolationLFSIOpDomain}, one can transfer it to $\mathcal{L}^p_{\sigma}(\Omega)$, given  $\mathcal{M}_{\H}^{3+\beta,2}(1)\cap \mathcal{M}_{\H}^{3+\beta,r}(\epsilon)$-boundary regularity. This yields in particular $\L^q(\mathcal{L}^p)$-maximal regularity for the corresponding linear evolution system, and furthermore the operator $\mathcal{A}_\mathcal{S}$ admits the BIP property with  characterizations of fractional power domains and the isomorphisms 
\begin{align*}
    \mathcal{A}_\mathcal{S}^{s/2}\,:\,\mathcal{H}^{s,p}_{\sigma}(\Omega)\longrightarrow\mathcal{L}^p_{\sigma}(\Omega),\qquad -1+1/p<s<1+1/p+\beta^{(n)}_{p,r},\qquad s\neq1/p,1+1/p,
\end{align*}
due, again, to Lemma~\ref{lem:InterpolationLFSIOpDomain}. The in-depth details are left for future research or the interested reader.
\end{remark}


\section{$\L^1$-in-time maximal regularity estimates for the complete linear system}\label{sec:LinFSIMaximalRegularity}

We start stating a maximal regularity whose use will mainly concern global-in-time existence.

\begin{theorem}\label{thm:MaxRegL1FullFSI}Let $1< p<\infty$. Let $\Omega$ be a bounded domain of $\RR^n$ with connected $\B^{\gamma+4-1/p}_{p,1}$-boundary with $\gamma\in(-1+1/p,1/p)$ and $\gamma+2> n/p$. Let $s\in(-1+1/p,1/p)$. Let $T\in(0,\infty]$.

For every 
\begin{itemize}
    \item $\ff\in\L^{1}(0,T;\B^{s}_{p,1}(\Omega;\CC^n))$,  $g\in\W^{1,1}(0,T;\B^{s-1}_{p,1,0}(\Omega;\CC))\cap\L^{1}(0,T;\B^{s+1}_{p,1}(\Omega;\CC))$;
    \item $\hh\in\W^{1,1}(0,T;\B^{s-1/p}_{p,1}(\partial\Omega;\CC^n))\cap\L^1(0,T;\B^{s+2-1/p}_{p,1}(\partial\Omega;\CC^n))$, $\Gamma\in\L^{1}(0,T;\B^{s-1/p}_{p,1}(\partial\Omega;\CC))$;
    \item $\uu_0\in\B^{s}_{p,1}(\Omega;\CC^n)$, $\eta_0\in\B^{s+2-1/p}_{p,1}(\partial\Omega;\CC)$, $\dot{\eta}_0\in\B^{s-1/p}_{p,1}(\partial\Omega;\CC)$; 
\end{itemize}
that are such that the following relation is satisfied
\begin{align*}
    \int_{\Omega} g(0,x) \varphi(x)\d x + \int_{\Omega} \uu_0(x) \cdot\nabla \varphi(x)\d x = \int_{\partial\Omega}   (\dot{\eta}_0+ \hh(0)\cdot\nn)\varphi(x)\d \sigma_x,\qquad \forall \varphi\in\C^\infty(\bar\Omega;\CC),
\end{align*}
where the integrals are understood by duality,
and set
    \begin{align*}
        c(t)  :=\frac{1}{|\partial\Omega|} \int_{\partial\Omega} {\eta}_0\d \sigma_x + \frac{1}{|\partial\Omega|}\int_0^t \bigg[\int_{\Omega} g(\tau,x)\d x-\int_{\partial\Omega}\hh(\tau,x)\cdot\nn(x)\d \sigma_x \bigg]\d \tau,\qquad t\in[0,T).
    \end{align*}
Then, the following system 
\begin{align*}\tag{LFSI}\label{eq:LinFSiFullMaxReg}
    \left\{\begin{array}{rlc}
        \partial_t\uu- \Delta\uu+\nabla\pi &= \ff& \text{ in }(0,T)\times\Omega  \\
     \div \uu &= g& \text{ in }(0,T)\times\Omega\\
     \uu|_{\partial\Omega} &= \partial_t\eta \nn+\hh& \text{ on }(0,T)\times\partial\Omega\\
     \partial_t^2\eta - \alpha\Delta_{\partial\Omega}\partial_t \eta + \Delta_{\partial\Omega}^2\eta + \nn^\top\TT(\uu,\pi)|_{\partial\Omega}\nn &= \Gamma& \text{ on }(0,T)\times\partial\Omega\\
     \uu(0) &= \uu_0& \text{ in }\Omega\\
     (\eta, \partial_t\eta)(0) &= (\eta_0,\dot{\eta}_0)& \text{ on }\partial\Omega
    \end{array}\right.
\end{align*}
admits a unique solution $(\uu,\pi,\eta)$ with
\begin{align*}
    (\uu,\pi)\in\W^{1,1}(0,T;\B^{s}_{p,1}(\Omega))\cap\L^{1}(0,T;\B^{s+2}_{p,1}(\Omega))\times \L^{1}(0,T;\B^{s+1}_{p,1}(\Omega))\\
    \text{ and }\quad \eta-c\in\W^{2,1}(0,T;\B^{s-1/p}_{p,1,\circ}(\partial\Omega))\cap\L^{1}(0,T;\D_{p,1}^{s-1/p}(\Delta_{\partial\Omega}^2))
\end{align*}
which, furthermore, satisfy the estimate
\begin{align*}
    \lVert(\uu, \partial_t\uu,&\nabla^2\uu)\rVert_{\L^1(0,T;\B^{s}_{p,1}(\Omega))}+\lVert \pi\rVert_{\L^1(0,T;\B^{s+1}_{p,1}(\Omega))}+\lVert(\eta-c, \partial_t^2\eta,\Delta_{\partial\Omega}^2\eta)\rVert_{\L^1(0,T;\B^{s-1/p}_{p,1}(\partial\Omega))}\\
    &\lesssim_{p,s,n,\Omega}\lVert \ff\rVert_{\L^1(0,T;\B^{s}_{p,1}(\Omega))} + \lVert \partial_t g\rVert_{\L^1(0,T;\B^{s-1}_{p,1,0}(\Omega))}\\
    &\qquad + \lVert g\rVert_{\L^1(0,T;\B^{s+1}_{p,1}(\Omega))}+\lVert \Gamma\rVert_{\L^1(0,T;\B^{s-1/p}_{p,1}(\partial\Omega))}\\
    &\qquad\qquad+ 
        \lVert \hh(0) \rVert_{\B^{s-1/p}_{p,1}(\partial\Omega)}+ 
        \lVert \partial_t\hh\rVert_{\L^1(0,T;\B^{s-1/p}_{p,1}(\partial\Omega))}+ \lVert \hh\rVert_{\L^1(0,T;\B^{s+2-1/p}_{p,1}(\partial\Omega))}\\
    &\qquad\qquad+ \lVert \uu_0\rVert_{\B^{s}_{p,1}(\Omega)}+\lVert \eta_0\rVert_{\B^{s+2-1/p}_{p,1}(\partial\Omega)}+\lVert \dot{\eta}_0\rVert_{\B^{s-1/p}_{p,1}(\partial\Omega)}.
\end{align*}
\end{theorem}

\begin{proof}[of Theorem~\ref{thm:MaxRegL1FullFSI}]We start noticing that $\gamma+2\geqslant n/p$ ensures that $\Omega$ has $\C^2$-boundary.

\textbf{Step 1:} The case $c(t)=0$. We set
\begin{align*}
    \vv =  \uu - \underline{\uu}_{\hh,g}
\end{align*}
 where $(\underline{\uu}_{\hh,g},\mathfrak{p}_{\hh,g})$ solves uniquely the system
\begin{equation*}
    \left\{ \begin{array}{rllr}
         - \Delta \underline{\uu}_{\hh,g} +\nabla \mathfrak{p}_{\hh,g} &=0 \text{, }&&\text{ in } \Omega\text{,}\\
        \div \underline{\uu}_{\hh,g} &= g\text{, } &&\text{ in } \Omega\text{,}\\
        \underline{\uu}_{\hh,g}{}_{|_{\partial\Omega}} &=\hh\text{, } &&\text{ on } \partial\Omega\text{.}
    \end{array}
    \right.
\end{equation*}
by Proposition~\ref{prop:InhomogeneousStokesDirPbBddDomain}. By Proposition~\ref{prop:InhomogeneousStokesDirPbBddDomain}, it holds
\begin{align*}
    \underline{\uu}_{\hh,g}\in\L^1(0,T;\B^{s+2}_{p,1}(\Omega))
\end{align*}
with an estimate
\begin{align*}
     \lVert (\underline{\uu}_{\hh,g}, \nabla^2\underline{\uu}_{\hh,g},\nabla\mathfrak{p}_{\hh,g})\rVert_{\L^1(0,T;\B^{s}_{p,1}(\Omega))} 
     \lesssim_{p,s,n,\gamma}^{\Omega}  \lVert g\rVert_{\L^1(0,T;\B^{s+1}_{p,1}(\Omega))}+ \lVert \hh\rVert_{\L^1(0,T;\B^{s+2-1/p}_{p,1}(\partial\Omega))}.
\end{align*}
Now, for $\varphi\in\Ccinfty(\RR^n;\CC^n)$, consider $(z_\varphi,\rho_\varphi)$ the unique solution to
\begin{equation*}
    \left\{ \begin{array}{rllr}
         - \Delta z_\varphi +\nabla \rho_\varphi &=\varphi|_\Omega \text{, }&&\text{ in } \Omega\text{,}\\
        \div z_\varphi &= 0\text{, } &&\text{ in } \Omega\text{,}\\
       z_\varphi{}_{|_{\partial\Omega}} &=0\text{, } &&\text{ on } \partial\Omega\text{.}
    \end{array}
    \right.
\end{equation*}
provided by Proposition~\ref{prop:InhomogeneousStokesDirPbBddDomain}. It holds
\begin{align*}
    \langle \underline{\uu}_{\hh,g},\varphi \rangle_{\Omega} &= \int_{\Omega} \nabla \underline{\uu}_{\hh,g} :\nabla z_\varphi - \langle g, \rho_\varphi\rangle_{\Omega} + \langle \hh, \rho_\varphi\nn-\partial_\nn z_\varphi\rangle_{\partial\Omega}\\
    &= - \langle g, \rho_\varphi\rangle_{\Omega} + \langle \hh, \rho_\varphi\nn-\partial_\nn z_\varphi\rangle_{\partial\Omega}.
\end{align*}
By linearity, the same applies to $\frac{\underline{\uu}_{\hh,g}(t+\tau)-\underline{\uu}_{\hh,g}(t)}{\tau}$, $0<t<t+\tau<T$, so that by linearity, duality and Proposition~\ref{prop:InhomogeneousStokesDirPbBddDomain}, it holds
\begin{align*}
    &\Big|\Big\langle \frac{\underline{\uu}_{\hh,g}(t+\tau)-\underline{\uu}_{\hh,g}(t)}{\tau},\varphi \Big\rangle_{\Omega}\Big|\\
    &\lesssim_{p,s,n,\Omega} \Big\lVert \frac{g(t+\tau)-g(t)}{\tau}\Big\rVert_{\B^{s-1}_{p,1,0}(\Omega)} \lVert \rho_\varphi\rVert_{\B^{1-s}_{p',\infty}(\Omega)}+\Big\lVert \frac{\hh(t+\tau)-\hh(t)}{\tau}\Big\rVert_{\B^{s-1/p}_{p,1}(\partial\Omega)} \big(\lVert \rho_\varphi\rVert_{\B^{1/p-s}_{p',\infty}(\partial\Omega)}\\
    &\qquad +\lVert \nabla z_\varphi\rVert_{\B^{1/p-s}_{p',\infty}(\partial\Omega)}\big)\\
    &\lesssim_{p,s,n,\Omega} \Big(\Big\lVert \frac{g(t+\tau)-g(t)}{\tau}\Big\rVert_{\B^{s-1}_{p,1,0}(\Omega)} +\Big\lVert \frac{\hh(t+\tau)-\hh(t)}{\tau}\Big\rVert_{\B^{s-1/p}_{p,1}(\partial\Omega)}\Big) \lVert (z_\varphi,\nabla^2z_\varphi,\nabla\rho_\varphi)\rVert_{\B^{-s}_{p',\infty}(\Omega)}\\
    &\lesssim_{p,s,n,\Omega} \Big(\Big\lVert \frac{g(t+\tau)-g(t)}{\tau}\Big\rVert_{\B^{s-1}_{p,1,0}(\Omega)} +\Big\lVert \frac{\hh(t+\tau)-\hh(t)}{\tau}\Big\rVert_{\B^{s-1/p}_{p,1}(\partial\Omega)}\Big) \lVert \varphi\rVert_{\B^{-s}_{p',\infty}(\Omega)}.
\end{align*}
Taking the supremum over $\varphi$ with $\lVert \varphi\rVert_{\B^{-s}_{p',\infty}(\Omega)}\leqslant 1$, we obtain a bounded linear lifting on the closure of the compatible data in the two lower norms. Since the difference quotients of the data converge strongly in $\L^1$ on compact time intervals, the same is true of their liftings. Exhausting $(0,T)$, we obtain
\begin{align*}
    \lVert \partial_t\underline{\uu}_{\hh,g}\rVert_{\L^1(0,T;\B^{s}_{p,1}(\Omega))} 
     \lesssim_{p,s,n,\gamma}^{\Omega}  \lVert \partial_t g\rVert_{\L^1(0,T;\B^{s-1}_{p,1,0}(\Omega))}+ \lVert  \partial_t\hh\rVert_{\L^1(0,T;\B^{s-1/p}_{p,1}(\partial\Omega))}.
\end{align*}
A similar estimate, using that $g(0)=\div \uu_0$, yields
\begin{align*}
      \lVert \underline{\uu}_{\hh,g}(0)\rVert_{\B^{s}_{p,1}(\Omega)} 
     &\lesssim_{p,s,n,\gamma}^{\Omega}  \lVert  \uu_0\rVert_{\B^{s}_{p,1}(\Omega)}+ \lVert  \dot{\eta}_0\rVert_{\B^{s-1/p}_{p,1}(\partial\Omega)}+\lVert  \hh(0)\rVert_{\B^{s-1/p}_{p,1}(\partial\Omega)}.
\end{align*}
Consequently, $\underline{\uu}_{\hh,g}\in\W^{1,1}(0,T;\B^{s}_{p,1}(\Omega;\CC^n))\cap\L^{1}(0,T;\B^{s+2}_{p,1}(\Omega))$, accompanied with the appropriate estimate.

Setting $\mathfrak{q}= \pi-\mathfrak{p}_{\hh,g}$, it holds that  $(\uu,\pi,\eta)$ is a solution to \eqref{eq:LinFSiFullMaxReg} if and only if $(\vv,\mathfrak{q},\eta,\zeta)$ is a solution to
\begin{align*}
    \left\{\begin{array}{rlc}
        \partial_t\vv- \Delta\vv+\nabla\mathfrak{q} &= \ff - \partial_t \underline{\uu}_{\hh,g}=:\widetilde{\ff}& \text{ in }(0,T)\times\Omega  \\
     \div \vv &= 0& \text{ in }(0,T)\times\Omega\\
     \vv|_{\partial\Omega} &= \zeta\nn& \text{ on }(0,T)\times\partial\Omega\\
     \partial_t\eta - \zeta &= 0& \text{ on }(0,T)\times\partial\Omega\\
     \partial_t\zeta - \alpha\Delta_{\partial\Omega} \zeta + \Delta_{\partial\Omega}^2\eta + \nn^\top\TT(\vv,\mathfrak{q})|_{\partial\Omega}\nn &= \Gamma - \nn^\top\TT(\underline{\uu}_{\hh,g},\mathfrak{p}_{\hh,g})|_{\partial\Omega}\nn=:\widetilde{\Gamma}& \text{ on }(0,T)\times\partial\Omega\\
     \vv(0) &= \uu_0-\underline{\uu}_{\hh,g}(0)=:\vv_0& \text{ in }\Omega\\
     (\eta, \zeta)(0) &= (\eta_0,\dot{\eta}_0)& \text{ on }\partial\Omega
    \end{array}\right.
\end{align*}
This  system is equivalent to the abstract evolution system
\begin{align*}
    \partial_t\begin{bmatrix}
        \vv\\
        \eta\\
        \zeta
    \end{bmatrix}+\mathcal{A}_\mathcal{S}\begin{bmatrix}
        \vv\\
        \eta\\
        \zeta
    \end{bmatrix}=\PP_{\mathcal{S},\Omega}\begin{bmatrix}
        \widetilde{\ff}\\
        0\\
        \widetilde{\Gamma}
    \end{bmatrix},\quad\text{ with }\quad \begin{bmatrix}
        \vv(0)\\
        \eta(0)\\
        \zeta(0)
    \end{bmatrix} = \begin{bmatrix}
        \vv_0\\
        \eta_0\\
        \dot{\eta}_0
    \end{bmatrix}.
\end{align*}
This ends the proof of Step 1, since this last system is uniquely solvable with the appropriate estimates due to the Da Prato--Grisvard Theorem \ref{thm:DaPratoGrisvard} applied to the (extended) Stokes-Shell operator; thanks to Corollaries~\ref{cor:FSIOperatorBspqHsp} and \ref{cor:FSILsharpDomain}, Lemma~\ref{lem:InterpolationLFSIOpDomain}, and the boundedness of the adapted Leray projection Proposition~\ref{prop:AdaptedlerayProjAllSpaces}, and its natural extension \eqref{eq:naturalExtAdaptedLerayProj}. The complementary projection in \eqref{eq:naturalExtAdaptedLerayProj} applied to the difference between the right-hand side and the unprojected spatial operator in \eqref{eq:StokesShellP(-Delta)} gives $(\nabla\mathfrak{q},0,-\mathfrak{q}|_{\partial\Omega})$. The corresponding Robin estimate gives the asserted bound on $\mathfrak{q}$, including its constant part.

\medbreak

\textbf{Step 2:} Removing the restriction on $c$. It suffices to apply Step 1 to $(\ff,g,\hh+c'\nn,\Gamma,\uu_0,\eta_0-c(0),\dot{\eta}_0-c'(0))$. It provides a solution $(\uu,\widetilde{\pi},\widetilde{\eta})$. Then the final solution is the triplet $(\uu,\pi,\eta)=(\uu,\widetilde{\pi}+c'',\widetilde{\eta}+c)$.  Indeed, testing $g,\partial_tg$ against $1$ in the formula for $c$ controls $c',c''$ in $\L^1$, and the compatibility condition tested against $1$ gives $c'(0)=|\partial\Omega|^{-1}\int_{\partial\Omega}\dot{\eta}_0\,\d\sigma$. Since $\nn\in\B^{\gamma+3-1/p}_{p,1}(\partial\Omega)$ and $s<\gamma+1$, the additional boundary datum $c'\nn$ satisfies both required estimates.
\end{proof}

The Da Prato--Grisvard Theorem, Theorem~\ref{thm:DaPratoGrisvard} and real interpolation applied to Proposition~\ref{prop:RobinHinftyPrecised} yield the following maximal regularity result, that will be of use later on.

\begin{proposition}\label{prop:RobinHeatL1MaxReg}Let $1< p<\infty$. Let $\Omega$ be a bounded domain of $\RR^n$ with $\C^{1,\alpha}$-boundary, $\alpha>0$. Let $T\in(0,\infty]$. Let $s\in(-1+1/p,1/p)$. For every  $\ff\in\L^{1}(0,T;\B^{s-1}_{p,1,0}(\Omega;\CC))$, $\uu_0\in\B^{s-1}_{p,1,0}(\Omega;\CC)$  the following system 
\begin{align*}\tag{RH}\label{eq:RobinHeat}
    \left\{\begin{array}{rlc}
        \partial_t\uu- \Delta\uu &= \ff& \text{ in }(0,T)\times\Omega  \\
     \partial_\nu\uu|_{\partial\Omega}+\uu|_{\partial\Omega} &= 0&\text{ on }(0,T)\times\partial\Omega\\
     \uu(0) &= \uu_0& \text{ in }\Omega.
    \end{array}\right.
\end{align*}
admits a unique solution $\uu$ with
\begin{align*}
    \uu\in\W^{1,1}(0,T;\B^{s-1}_{p,1,0}(\Omega))\cap\L^{1}(0,T;\B^{s+1}_{p,1}(\Omega))
\end{align*}
which, furthermore, satisfy the estimate
\begin{align*}
    \lVert(\uu, \partial_t\uu&)\rVert_{\L^1(0,T;\B^{s-1}_{p,1,0}(\Omega))}+\lVert \uu\rVert_{\L^1(0,T;\B^{s+1}_{p,1}(\Omega))}\lesssim_{p,s,n,\Omega}\lVert \ff\rVert_{\L^1(0,T;\B^{s-1}_{p,1,0}(\Omega))} +\lVert \uu_0\rVert_{\B^{s-1}_{p,1,0}(\Omega)}.
\end{align*}
\end{proposition}


\section{Well-posedness of the fully non-linear Fluid--Structure Interaction problem}\label{sec:FSISolve}

This whole section is dedicated to the solvability of our Fluid-Structure Interaction problem. Thanks to the linear analysis performed in previous sections, we are just due to prove existence and uniqueness via  a fixed point argument. This reduces to prove Lipschitz continuity of the map induced by the reduction to the quasi-linear problem. One also has to prove that solving the transformed problem in the fixed geometry $\Omega^\ast$ is equivalent to the original problem.

We recall here for convenience that, according to Section~\ref{sec:Reformulated}, see \eqref{eq:FSITransformed} and \eqref{eq:bigFnonLinFSIReduc}--\eqref{eq:bigGammanonLinFSIReduc},
we aim to solve the non-linear problem
\begin{align*}
    \left\{\begin{array}{rlc}
        \partial_t\mathfrak{u}  - \Delta\mathfrak{u}+\nabla\mathfrak{p} &= \mathbf{F}(\mathfrak{u},\partial_t\mathfrak{u},\mathfrak{p},\eta,\partial_t\eta)& \text{ in }(0,T)\times\Omega^\ast  \\
     \div \mathfrak{u}  &= \mathfrak{g}(\eta,\mathfrak{u})& \text{ in }(0,T)\times\Omega^\ast\\
     \mathfrak{u} |_{\partial\Omega^\ast} &= \partial_t\eta \nn& \text{ on }(0,T)\times\partial\Omega^\ast\\
     \partial_t^2\eta - \alpha\Delta_{\partial\Omega^\ast}\partial_t \eta + \Delta_{\partial\Omega^\ast}^2\eta + \nn^\top\TT(\mathfrak{u},\mathfrak{p})|_{\partial\Omega^\ast}\nn &= \boldsymbol{\Gamma}(\mathfrak{u},\mathfrak{p},\eta)& \text{ on }(0,T)\times\partial\Omega^\ast\\
     \mathfrak{u}(0) &= \uu_0\circ\boldsymbol{\Psi}_{\eta_0}& \text{ in }\Omega^\ast\\
     (\eta, \partial_t\eta)(0) &= (\eta_0,\dot{\eta}_0)& \text{ on }\partial\Omega^\ast
    \end{array}\right.\tag{$\mathrm{FSI}^{\ast}$}\label{eq:FSITransformedSecWP}
\end{align*}
where
\begin{align}
    \mathbf{F}(\mathfrak{u},\mathfrak{v},\mathfrak{p},\eta,\zeta) &= (1-J_\eta)\mathfrak{v}+(\nabla \mathfrak{u})\mathbf{B}_\eta(\boldsymbol{\Psi}_{\zeta}-\mathrm{Id}-\mathfrak{u})+\div(\nabla \mathfrak{u}[\mathbf{A}_\eta-\mathbf{I}_n]) + (\mathbf{I}_n-\mathbf{B}_\eta^\top)\nabla\mathfrak{p}\label{eq:bigFnonLinFSIReduc2}\\
    \mathfrak{g}(\eta,\mathfrak{u})&= \div([\mathbf{I}_n-\mathbf{B}_\eta]\mathfrak{u}) = (\mathbf{I}_n-\mathbf{B}_{\eta}^\top):\nabla\mathfrak{u}\label{eq:DivGnonLinFSIReduc2}\\
    \boldsymbol{\Gamma}(\mathfrak{u},\mathfrak{p},\eta)&=\nn^\top\TT(\mathfrak{u},\mathfrak{p})(\mathbf{I}_n-\mathbf{B}_\eta^\top)\nn\notag\\
    &\qquad +\nn^\top[(\nabla \mathfrak{u})[\mathbf{I}_n-(\nabla\boldsymbol{\Psi}_\eta)^{-1}]+[\mathbf{I}_n-(\nabla\boldsymbol{\Psi}_\eta)^{-\top}](\nabla \mathfrak{u})^\top]\mathbf{B}_\eta^\top\nn\label{eq:bigGammanonLinFSIReduc2},
\end{align}
recalling the choice of notations:
\begin{align*}
    J_\eta = \det(\nabla\boldsymbol{\Psi}_{\eta}),\quad \mathbf{B}_{\eta}= \det(\nabla\boldsymbol{\Psi}_{\eta})(\nabla\boldsymbol{\Psi}_{\eta})^{-1},\quad \text{ and }\quad\mathbf{A}_{\eta}= \det(\nabla\boldsymbol{\Psi}_{\eta})(\nabla\boldsymbol{\Psi}_{\eta})^{-1} (\nabla\boldsymbol{\Psi}_{\eta})^{-\top}.
\end{align*}
In order to perform our analysis, we highlight that throughout this section the we will heavily rely on the following interpolation identities
\begin{align}
    \lVert w\rVert_{\L^2(0,T;\B^{n/p}_{p,1}(\Omega^\ast))}&\lesssim_{p,s,n}^{\Omega^\ast} \lVert w\rVert_{\L^\infty(0,T;\B^{n/p-1}_{p,1}(\Omega^\ast))}^{1/2}\lVert w\rVert_{\L^1(0,T;\B^{n/p+1}_{p,1}(\Omega^\ast))}^{1/2},\label{eq:BesovInterpolIneq1}\\
    \lVert \partial_t\eta\rVert_{\L^2(0,T;\B^{(n-1)/p}_{p,1}(\partial\Omega^\ast))}&\lesssim_{p,n}^{\Omega^\ast} \lVert \partial_t\eta\rVert_{\L^\infty(0,T;\B^{(n-1)/p-1}_{p,1}(\partial\Omega^\ast))}^{1/2}\lVert \partial_t\eta\rVert_{\L^1(0,T;\B^{(n-1)/p+1}_{p,1}(\partial\Omega^\ast))}^{1/2}\label{eq:BesovInterpolIneq2},\\
    \lVert \eta\rVert_{\W^{1,1}(0,T;\B^{(n-1)/p+1}_{p,1}(\partial\Omega^\ast))}&\lesssim_{p,n}^{\Omega^\ast} \Big(1+\frac{1}{T}\Big)^{1/2}\lVert \eta\rVert_{\W^{2,1}(0,T;\B^{(n-1)/p-1}_{p,1}(\partial\Omega^\ast))}^{1/2}\notag\\
    &\qquad \lVert \eta\rVert_{\L^1(0,T;\D^{(n-1)/p-1}_{p,1}(\Delta_{\partial\Omega^\ast}^2))}^{1/2}\label{eq:BesovInterpolIneq3},
\end{align}
which are classical for $1\leqslant p\leqslant\infty$,  $T\in(0,\infty]$ and  $\Omega^\ast$ a (bounded) Lipschitz domain for \eqref{eq:BesovInterpolIneq1}. However, \eqref{eq:BesovInterpolIneq2} follows from \eqref{interpropSpaceMultip} and H\"{o}lder's $\L^1\cdot\L^\infty\hookrightarrow\L^1$. For the boundary estimates we assume \eqref{eq:assumptions}. To obtain \eqref{eq:BesovInterpolIneq3}, apply the retraction argument of Lemma~\ref{lem:InterpolationHybrid} with $k=2$, $\gamma=1/2$ to the scale generated by $\I-\Delta_{\partial\Omega^\ast}$ on $\L^p$. More precisely, take the base space in Lemma~\ref{lem:InterpolationHybrid} two powers below $\L^p$ and the domain two powers above, with operator $(\I-\Delta_{\partial\Omega^\ast})^4$. The interpolation indices are $(4+(n-1)/p-1)/8$ and $(4+(n-1)/p+3)/8$. By reiteration and Proposition~\ref{prop:BoundaryFunctionSpacesAbstract} the lower and middle spaces are the indicated Besov spaces, and the upper one is obtained from the lower one by applying $(\I-\Delta_{\partial\Omega^\ast})^{-2}$, with equivalent graph norm.

For $T<1$, first subtract the time average of $\eta$ and extend the difference by the reflection and cutoff of Lemma~\ref{lem:InterpolationHybrid}. Its $\L^1$-norm in the upper space is bounded uniformly by that of $\eta$. In the lower space the term with two derivatives on the cutoff is bounded by $C T^{-1}\lVert\partial_t\eta\rVert_{\L^1}$ by Poincar\'e's inequality in time. Thus the loss in $\W^{2,1}$ is at most $C/T$, giving the power $1/2$ after interpolation and the embedding $\B^1_{1,1}\hookrightarrow\W^{1,1}$. The average itself is estimated by spatial interpolation. For vanishing initial traces, applying Poincar\'e's inequality twice to $\eta$ and once to $\partial_t\eta$ gives a uniform bound without subtracting the average.

We set, until the end of this paper,
\begin{align*}
    \mathbb{E}^p_T:=&[\W^{1,1}(0,T;\B^{ n/p -1}_{p,1}(\Omega^\ast))\cap\L^{1}(0,T;\B^{ n/p +1}_{p,1}(\Omega^\ast))]\times\L^{1}(0,T;\B^{ n/p }_{p,1}(\Omega^\ast))\\
    \mathbb{E}^p_{\partial,T}:=&\W^{2,1}(0,T;\B^{ (n-1)/p -1}_{p,1}(\partial\Omega^\ast))\cap\L^{1}(0,T;\D^{ (n-1)/p -1}_{p,1}(\Delta_{\partial\Omega^\ast}^2)),
\end{align*}
as well as $\mathbb{E}^p:=\mathbb{E}^p_{\infty}$ and $\mathbb{E}^p_{\partial}:=\mathbb{E}^p_{\partial,\infty}$. We also recall the convention $1/T =0$ when $T=\infty$. We set
\begin{align*}
    \mathbb{X}^p_T:= \mathbb{E}^p_{T}\times \mathbb{E}^p_{\partial,T},\qquad T\in(0,\infty].
\end{align*}
All the functions spaces that are considered are either $\RR$ or $\RR^n$-valued. Throughout this whole section \footnote{In Theorem~\ref{thm:MaxRegL1FullFSI} and Proposition~\ref{prop:nonlinearLispchitzBounds}, take $\gamma= n/p-2+\alpha$, $s=n/p-1$, with $-1+1/p<\gamma<s<1/p$, this imposes $n-1<p<\frac{n-1}{1-\alpha}$, the restriction $p<2n$ comes from the product rule $\B^{n/p}_{p,1}\cdot \B^{n/p-1}_{p,1}\hookrightarrow \B^{n/p-1}_{p,1}$. } we assume the following
\begin{align}
    n-1<p<\min\Big(2n,\frac{n-1}{1-\alpha}\Big),\quad\Omega^\ast\text{ has }\B^{(n-1)/p+2+\alpha}_{p,1}\text{-boundary},\quad 0<\alpha<1\label{eq:assumptions}.
\end{align}

\subsection{Equivalence between non-cylindrical and cylindrical \texorpdfstring{\protect\newline}{}solution spaces and nonlinear estimates.} \label{sec:NonLinearEstimates}

We first start with result that will imply that working with the transformed problem or the original are equivalent approaches, when the solutions are in the appropriate classes.

\begin{lemma}\label{lem:CompositionHanzawa}Let $T\in(0,\infty]$. Let $n-1<p< 2n$. Assume $\Omega^\ast$ is a bounded  $\B^{(n-1)/p+2}_{p,1}$-domain with connected boundary. Let $\eta\in \W^{2,1}(0,T;\B^{(n-1)/p-1}_{p,1}(\partial\Omega^\ast))\cap\L^{1}(0,T;\D^{(n-1)/p-1}_{p,1}(\Delta_{\partial\Omega^\ast}^2))$ to satisfy the assumption  of Corollary~\ref{cor:RegularizedHanzawaBesovsp1}, and consider $\boldsymbol{\Psi}_\eta$ its associated regularized Hanzawa transform given by \eqref{eq:RegularizedHanzawa}. \footnote{For simplicity, we recall that $\Omega^\ast$ is a bounded $\C^{1,1}$-domain with tubular neighborhood $\mathcal{N}_{2L}$, $L>0$, in the sense given in Section~\ref{sec:Hanzawa}. }

Then, the linear map $\mathrm{T}_\eta\,:\,v\longmapsto v\circ\boldsymbol{\Psi}_\eta$ induces an isomorphism
\begin{align*}
    &\mathrm{T}_\eta\,:\,\W^{1,1}(0,T;\B^{ n/p -1}_{p,1}(\Omega_{\eta(\cdot)}))\cap\L^{1}(0,T;\B^{ n/p +1}_{p,1}(\Omega_{\eta(\cdot)}))\\
    &\qquad \longrightarrow\W^{1,1}(0,T;\B^{ n/p -1}_{p,1}(\Omega^\ast))\cap\L^{1}(0,T;\B^{ n/p +1}_{p,1}(\Omega^\ast)).
\end{align*}
\end{lemma}

\begin{proof}Let $s=n/p-1$ and $v\in\W^{1,1}(0,T;\B^s_{p,1}(\Omega_{\eta(\cdot)}))\cap\L^1(0,T;\B^{s+2}_{p,1}(\Omega_{\eta(\cdot)}))$. Set $\mathfrak{v}:=v\circ\boldsymbol{\Psi}_\eta$. By the chain rule, we have
\begin{align*}
    \partial_t \mathfrak{v}=(\partial_tv)\circ\boldsymbol{\Psi}_\eta+[(\nabla v)\circ\boldsymbol{\Psi}_\eta]\partial_t\boldsymbol{\Psi}_\eta.
\end{align*}
By \eqref{eq:besovmult2} and H\"{o}lder's inequality,
\begin{align}
    \lVert\partial_t \mathfrak{v}\rVert_{\L^1(0,T;\B^s_{p,1}(\Omega^\ast))} &\lesssim_{p,s,n,\Omega^\ast}\lVert(\partial_tv)\circ\boldsymbol{\Psi}_\eta\rVert_{\L^1(0,T;\B^s_{p,1}(\Omega^\ast))}\notag\\
    &\qquad +\lVert\partial_t\boldsymbol{\Psi}_\eta\rVert_{\L^2(0,T;\B^{s+1}_{p,1}(\Omega^\ast))}\lVert(\nabla v)\circ\boldsymbol{\Psi}_\eta\rVert_{\L^2(0,T;\B^s_{p,1}(\Omega^\ast))}.\label{eq: Cylindrical Domain Function spaces Eq time Deriv}
\end{align}
For $0<s<1$ the composition estimate follows by interpolation between $\L^p$ and $\W^{1,p}$. For $-1+1/p<s<0$, the adjoint acts by inverse composition followed by multiplication by the inverse Jacobian. We use zero extension in this range and duality with $\B^{-s}_{p',\infty}$, the Jacobian multiplier bound following from Proposition~\ref{prop:embeddingmultipliers} and $-s<n/p$. The case $s=0$ follows by interpolation at two nearby indices. Thus, for $(w,r)\in\{(\partial_t v,1),(\nabla v,2)\}$ it holds
\begin{align}
    \lVert w\circ\boldsymbol{\Psi}_\eta\rVert_{\L^r(0,T;\B^s_{p,1}(\Omega^\ast))} &\lesssim_{p,s,n}^{L,c_0,\Omega^\ast,\mathfrak{M}} \Big( 1+\lVert\eta\rVert_{\L^\infty(0,T;\B^{s+2-1/p}_{p,1}(\partial\Omega^\ast))}\Big)\lVert w\rVert_{\L^r(0,T;\B^s_{p,1}(\Omega_{\eta(\cdot)}))}.\label{eq: Cylindrical Domain Function spaces Eq First Step}
\end{align}
Since $\partial_t\boldsymbol{\Psi}_\eta=\boldsymbol{\Psi}_{\partial_t\eta}-\mathrm{Id}$ with the parameters of the regularized Hanzawa transform being fixed, Corollary~\ref{cor:RegularizedHanzawaBesovsp1} gives
\begin{align}
    \lVert\partial_t\boldsymbol{\Psi}_\eta\rVert_{\L^2(0,T;\B^{s+1}_{p,1}(\Omega^\ast))} &\lesssim_{p,s,n}^{L,c_0,\Omega^\ast,\mathfrak{M}}\lVert\partial_t\eta\rVert_{\L^2(0,T;\B^{s+1-1/p}_{p,1}(\partial\Omega^\ast))}.\label{eq: Cylindrical Domain Function spaces Eq Second Step}
\end{align}
Here no time dependent constant occurs until one estimates the right-hand side by \eqref{eq:BesovInterpolIneq2}--\eqref{eq:BesovInterpolIneq3} and the embedding $\W^{1,1}\hookrightarrow\L^\infty$.

Inserting \eqref{eq: Cylindrical Domain Function spaces Eq First Step} and \eqref{eq: Cylindrical Domain Function spaces Eq Second Step} into \eqref{eq: Cylindrical Domain Function spaces Eq time Deriv} leaves $\lVert v\rVert_{\L^2(0,T;\B^{s+1}_{p,1}(\Omega_{\eta(\cdot)}))}$ to estimate. Writing $v=\mathfrak{v}\circ\boldsymbol{\Psi}_\eta^{-1}$, Proposition~\ref{prop:PropertiesNoncylindricalDomains} and Corollary~\ref{cor:RegularizedHanzawaBesovsp1} give
\begin{align*}
    \lVert v\rVert_{\L^2(0,T;\B^{s+1}_{p,1}(\Omega_{\eta(\cdot)}))} &\lesssim_{p,s,n,\Omega^\ast}^{L,\mathfrak{M},c_0}\Big(1+\lVert\eta\rVert_{\L^\infty(0,T;\B^{s+2-1/p}_{p,1}(\partial\Omega^\ast))}\Big)\lVert \mathfrak{v}\rVert_{\L^2(0,T;\B^{s+1}_{p,1}(\Omega^\ast))}.
\end{align*}
By \eqref{eq:BesovInterpolIneq1} and the embedding $\W^{1,1}\hookrightarrow\L^\infty$,
\begin{align*}
    \lVert \mathfrak{v}\rVert_{\L^2(0,T;\B^{s+1}_{p,1}(\Omega^\ast))} &\lesssim_{p,n,\Omega^\ast}\Big(1+\frac{1}{T}\Big)^{1/2}\lVert \mathfrak{v}\rVert_{\W^{1,1}(0,T;\B^s_{p,1}(\Omega^\ast))}^{1/2}\lVert \mathfrak{v}\rVert_{\L^1(0,T;\B^{s+2}_{p,1}(\Omega^\ast))}^{1/2},
\end{align*}
with
\begin{align}
    \lVert \mathfrak{v}\rVert_{\L^1(0,T;\B^{s+2}_{p,1}(\Omega^\ast))} &\lesssim_{p,s,n,\Omega^\ast}\lVert \mathfrak{v}\rVert_{\L^1(0,T;\L^p(\Omega^\ast))}+\lVert[(\nabla v)\circ\boldsymbol{\Psi}_\eta]\nabla\boldsymbol{\Psi}_\eta\rVert_{\L^1(0,T;\B^{s+1}_{p,1}(\Omega^\ast))}\nonumber\\
    &\lesssim_{p,s,n,\Omega^\ast}^{L,\mathfrak{M},c_0} \Big( 1+\lVert\eta\rVert_{\L^\infty(0,T;\B^{s+2-1/p}_{p,1}(\partial\Omega^\ast))}\Big)\lVert v\rVert_{\L^1(0,T;\B^{s+2}_{p,1}(\Omega_{\eta(\cdot)}))}.\label{eq: Cylindrical Domain Function spaces Eq Spacial Regularity Step}
\end{align}
Therefore, up to now, by \textit{(ii)} of Proposition~\ref{prop:PropertiesNoncylindricalDomains}  and previous estimates we have obtained
\begin{align*}
    &\lVert \mathfrak{v}\rVert_{\W^{1,1}(0,T;\B^s_{p,1}(\Omega^\ast))} \\
    &\lesssim_{p,s,n,\Omega^\ast}^{L,\mathfrak{M},c_0} \lVert \mathfrak{v}\rVert_{\L^{1}(0,T;\B^s_{p,1}(\Omega^\ast))}+\lVert \partial_t\mathfrak{v}\rVert_{\L^{1}(0,T;\B^s_{p,1}(\Omega^\ast))}\\
    &\lesssim_{p,s,n,\Omega^\ast}^{L,\mathfrak{M},c_0} \Big( 1+\lVert\eta\rVert_{\L^\infty(0,T;\B^{s+2-1/p}_{p,1}(\partial\Omega^\ast))}\Big)\lVert v\rVert_{\W^{1,1}(0,T;\B^s_{p,1}(\Omega_{\eta(\cdot)}))}\\
    & +\Big(1+\frac{1}{T}\Big)^{1/2}\lVert\partial_t\eta\rVert_{\L^2(0,T;\B^{s+1-1/p}_{p,1}(\partial\Omega^\ast))}\Big( 1+\lVert\eta\rVert_{\L^\infty(0,T;\B^{s+2-1/p}_{p,1}(\partial\Omega^\ast))}\Big)^{5/2}\\
    &\qquad \lVert \mathfrak{v}\rVert_{\W^{1,1}(0,T;\B^s_{p,1}(\Omega^\ast))}^{1/2}\lVert v\rVert_{\L^1(0,T;\B^{s+2}_{p,1}(\Omega_{\eta(\cdot)}))}^{1/2}.
\end{align*}
By Young's inequality $ab\leqslant \frac{1}{2\kappa}a^2+\frac{\kappa}{2}b^2$, for any $\kappa>0$, choosing $\kappa$ small enough yields
\begin{align*}
    &\lVert \mathfrak{v}\rVert_{\W^{1,1}(0,T;\B^s_{p,1}(\Omega^\ast))} \\
    &\lesssim_{p,s,n,\Omega^\ast}^{L,\mathfrak{M},c_0} \Big( 1+\lVert\eta\rVert_{\L^\infty(0,T;\B^{s+2-1/p}_{p,1}(\partial\Omega^\ast))}\Big)\lVert v\rVert_{\W^{1,1}(0,T;\B^s_{p,1}(\Omega_{\eta(\cdot)}))}\\
    & +\Big(1+\frac{1}{T}\Big)\lVert\partial_t\eta\rVert_{\L^2(0,T;\B^{s+1-1/p}_{p,1}(\partial\Omega^\ast))}^2\Big( 1+\lVert\eta\rVert_{\L^\infty(0,T;\B^{s+2-1/p}_{p,1}(\partial\Omega^\ast))}\Big)^{5}\lVert v\rVert_{\L^1(0,T;\B^{s+2}_{p,1}(\Omega_{\eta(\cdot)}))}.
\end{align*}
This, along with \eqref{eq: Cylindrical Domain Function spaces Eq Spacial Regularity Step}, finishes to prove the boundedness of $\mathrm{T}_\eta$. \newline
Since for $\mathfrak{v}\in\W^{1,1}(0,T;\B^{ n/p -1}_{p,1}(\Omega^\ast))\cap\L^{1}(0,T;\B^{ n/p +1}_{p,1}(\Omega^\ast))$,
it holds
\begin{align*}
\partial_t(\mathfrak{v}\circ\boldsymbol{\Psi}_\eta^{-1})= [\partial_t \mathfrak{v}-(\nabla \mathfrak{v})(\nabla \boldsymbol{\Psi}_\eta)^{-1}\partial_t\boldsymbol{\Psi}_\eta]\circ\boldsymbol{\Psi}_\eta^{-1}, 
\end{align*}
the boundedness of $\mathrm{T}_\eta^{-1}$ can be achieved via similar (and even shorter) arguments.
\end{proof}
 We need to show that we also preserve regularity of the initial data, and underlying space associated to it. This is true. It is straightforward from Corollary~\ref{cor:RegularizedHanzawaBesovsp1}, that we have
\begin{lemma}\label{lem:CompositionHanzawaInitialData}Let $n-1<p<2n$. Assume $\Omega^\ast$ is a bounded  $\B^{(n-1)/p+2}_{p,1}$-domain with connected boundary. Let $\eta_0\in\B^{(n-1)/p+1}_{p,1}(\partial\Omega^\ast)$ to satisfy the assumption  of Corollary~\ref{cor:RegularizedHanzawaBesovsp1}.

Then, the linear map $\mathrm{T}_{\eta_0}\,:\,v\longmapsto v\circ\boldsymbol{\Psi}_{\eta_0}$ induces an isomorphism
\begin{align*}
    \mathrm{T}_{\eta_0}\,:\,\B^{ n/p -1}_{p,1}(\Omega_{\eta_0})\longrightarrow\B^{ n/p -1}_{p,1}(\Omega^\ast),
\end{align*}
as well as an isomorphism
\begin{align*}
    &\mathrm{T}_{\eta_0}\,:\,\W^{1,1}(0,T;\B^{ n/p -1}_{p,1}(\Omega_{\eta_0}))\cap \L^1(0,T;\B^{ n/p +1}_{p,1}(\Omega_{\eta_0}))\\
    &\qquad \longrightarrow\W^{1,1}(0,T;\B^{ n/p -1}_{p,1}(\Omega^\ast))\cap \L^1(0,T;\B^{ n/p +1}_{p,1}(\Omega^\ast)).
\end{align*}
\end{lemma}

Now, we prove appropriate boundedness and Lipschitz-type bounds for \eqref{eq:bigFnonLinFSIReduc2}--\eqref{eq:bigGammanonLinFSIReduc2}.

\begin{proposition}\label{prop:nonlinearLispchitzBounds} Let $\alpha\in(0,1)$. Let $T\in(0,\infty]$. Assume \eqref{eq:assumptions}. Assume $\Omega^\ast$ is a bounded  $\B^{(n-1)/p+2+\alpha}_{p,1}$-domain with connected boundary. For all
\begin{align*}
    (\mathfrak{u}_1,\mathfrak{p}_1,\eta_1),\,(\mathfrak{u}_2,\mathfrak{p}_2,\eta_2)&\in\mathbb{X}^p_T,
\end{align*}
where  $\eta_1$ and $\eta_2$ are admissible in the sense of Corollary~\ref{cor:RegularizedHanzawaBesovsp1}, writing  $\mathfrak{w} = \mathfrak{u}_1-\mathfrak{u}_2$, $\mathfrak{q}=\mathfrak{p_1}-\mathfrak{p}_2$, $\boldsymbol{\xi}=\eta_1-\eta_2$, it holds:
\begin{enumerate}
    \item The following Lipschitz bounds for $\mathbf{F}$ given by \eqref{eq:bigFnonLinFSIReduc2}:
    \begin{align}
    &\lVert \mathbf{F}(\mathfrak{u}_1,\partial_t\mathfrak{u}_1,\mathfrak{p}_1,\eta_1,\partial_t\eta_1)-\mathbf{F}(\mathfrak{u}_2,\partial_t\mathfrak{u}_2,\mathfrak{p}_2,\eta_2,\partial_t\eta_2)\rVert_{\L^1(0,T;\B^{n/p-1}_{p,1}(\Omega^\ast))} \nonumber\\
    &\lesssim_{p,s,n,\Omega^\ast}^{L,\mathfrak{M},c_0} \Bigl[\lVert\eta_1\rVert_{\L^\infty(0,T;\B^{(n-1)/p+1}_{p,1}(\partial\Omega^\ast))}\notag\\
    &\qquad +\big(1+\sum_{j=1,2}\lVert \eta_j\rVert_{\L^\infty(0,T;\B^{(n-1)/p+1}_{p,1}(\partial\Omega^\ast))}\big)\Big(\lVert\partial_t\mathfrak{u}_2\rVert_{\L^1(0,T;\B^{n/p-1}_{p,1}(\Omega^\ast))}\nonumber\\
    &\qquad+\lVert\mathfrak{u}_2\rVert_{\L^1(0,T;\B^{n/p+1}_{p,1}(\Omega^\ast))}+\lVert\mathfrak{p}_2\rVert_{\L^1(0,T;\B^{n/p}_{p,1}(\Omega^\ast))}\notag\\
    &\qquad +\lVert\mathfrak{u}_2\rVert_{\L^2(0,T;\B^{n/p}_{p,1}(\Omega^\ast))}+\big(\lVert\mathfrak{u}_1\rVert_{\L^2(0,T;\B^{n/p}_{p,1}(\Omega^\ast))}\nonumber\\
    &\qquad+\lVert\partial_t\eta_1\rVert_{\L^2(0,T;\B^{(n-1)/p}_{p,1}(\partial\Omega^\ast))}\big)\big(1+\lVert\mathfrak{u}_2\rVert_{\L^2(0,T;\B^{n/p}_{p,1}(\Omega^\ast))}\big)\Big)\Bigr]\nonumber\\
    &\quad\cdot\Bigl[\lVert\partial_t\mathfrak{w}\rVert_{\L^1(0,T;\B^{n/p-1}_{p,1}(\Omega^\ast))}+\lVert\mathfrak{w}\rVert_{\L^2(0,T;\B^{n/p}_{p,1}(\Omega^\ast))}\notag\\
    &\qquad +\lVert\mathfrak{w}\rVert_{\L^1(0,T;\B^{n/p+1}_{p,1}(\Omega^\ast))} +\lVert\mathfrak{q}\rVert_{\L^1(0,T;\B^{n/p}_{p,1}(\Omega^\ast))}\nonumber\\
    &\qquad+\lVert\boldsymbol{\xi}\rVert_{\L^\infty(0,T;\B^{(n-1)/p+1}_{p,1}(\partial\Omega^\ast))} +\lVert\partial_t\boldsymbol{\xi}\rVert_{\L^2(0,T;\B^{(n-1)/p}_{p,1}(\partial\Omega^\ast))}\Bigr]\label{eq: Estimate F Lipschitz Factorized Decay}\\
     &\lesssim_{p,s,n,\Omega^\ast}^{L,\mathfrak{M},c_0} \big(1+\frac{1}{T}\big)^4\big[ \lVert \eta_1\rVert_{\EE^p_{\partial,T}}\notag\\
    & +\big(1+\sum_{j=1,2} \lVert \eta_j\rVert_{\EE^p_{\partial,T}}\big)\big(\sum_{j=1,2}\lVert (\mathfrak{u}_j,\mathfrak{p}_j,\eta_j)\rVert_{\mathbb{X}^p_{T}}\big)(1+\lVert (\mathfrak{u}_2,\mathfrak{p}_2,\eta_2)\rVert_{\mathbb{X}^p_{T}})\big]\lVert (\mathfrak{w},\mathfrak{q},\boldsymbol{\xi})\rVert_{\mathbb{X}^p_{T}}\label{eq: Estimate F Lipschitz Factorized NonDecay};
\end{align}

    \item That $\mathfrak{g}$, given by \eqref{eq:DivGnonLinFSIReduc2}, admits the Lipschitz bounds:
    \begin{align}
        &\lVert \mathfrak{g}(\eta_1,\mathfrak{u}_1)-\mathfrak{g}(\eta_2,\mathfrak{u}_2)\rVert_{\L^1(0,T;\B^{n/p}_{p,1}(\Omega^\ast))}\nonumber \\
        &\lesssim_{p,s,n,\Omega^\ast}^{L,\mathfrak{M},c_0}\big(\lVert {\eta_1}\rVert_{\L^{\infty}(0,T;\B^{(n-1)/p+1}_{p,1}(\partial\Omega^\ast))}\notag\\
    &\qquad + \big(1+\sum_{j=1,2} \lVert \eta_j\rVert_{\L^\infty(0,T;\B^{(n-1)/p+1}_{p,1}(\partial\Omega^\ast))}\big)\lVert \mathfrak{u}_2\rVert_{\L^{1}(0,T;\B^{n/p+1}_{p,1}(\Omega^\ast))}\big)\nonumber \\
        &\qquad\qquad\qquad\qquad\cdot\big[  \lVert \mathfrak{w}\rVert_{\L^{1}(0,T;\B^{n/p+1}_{p,1}(\Omega^\ast))}+ \lVert \boldsymbol{\xi}\rVert_{\L^{\infty}(0,T;\B^{(n-1)/p+1}_{p,1}(\partial\Omega^\ast))}\big] \label{eq: Estimate g Lipschitz Factorized Decay} \\
        &\lesssim_{p,s,n,\Omega^\ast}^{L,\mathfrak{M},c_0}\big(1+\frac{1}{T}\big)^3\big[ \lVert \eta_1\rVert_{\EE^p_{\partial,T}}+\big(1+\sum_{j=1,2} \lVert \eta_j\rVert_{\EE^p_{\partial,T}}\big)\lVert (\mathfrak{u}_2,\mathfrak{p}_2, \eta_2)\rVert_{\mathbb{X}^p_{T}}\big]\lVert (\mathfrak{w},\mathfrak{q},\boldsymbol{\xi})\rVert_{\mathbb{X}^p_{T}}\label{eq: Estimate g Lipschitz Factorized NonDecay}
    \end{align}
For the following estimate in the supported space we assume in addition that $\mathfrak{u}_j|_{\partial\Omega^\ast}=\partial_t\eta_j\nn$, $j=1,2$.
    \begin{align}
        &\lVert \partial_t\mathfrak{g}(\eta_1,\mathfrak{u}_1)-\partial_t\mathfrak{g}(\eta_2,\mathfrak{u}_2)\rVert_{\L^1(0,T;\B^{n/p-2}_{p,1,0}(\Omega^\ast))}\nonumber\\
        &\lesssim_{p,s,n,\Omega^\ast}^{L,\mathfrak{M},c_0} \Bigg[\lVert\eta_1\rVert_{\L^\infty(0,T;\B^{(n-1)/p+1}_{p,1}(\partial\Omega^\ast))}\nonumber\\
    &\qquad\qquad+\Big(1+\sum_{j=1}^2\lVert\eta_j\rVert_{\L^\infty(0,T;\B^{(n-1)/p+1}_{p,1}(\partial\Omega^\ast))}\Big)^3
\notag\\
    &\qquad \Bigg(\lVert\partial_t\mathfrak{u}_2\rVert_{\L^1(0,T;\B^{n/p-1}_{p,1}(\Omega^\ast))}+\lVert\mathfrak{u}_2\rVert_{\L^2(0,T;\B^{n/p}_{p,1}(\Omega^\ast))}\nonumber\\
    &\qquad\qquad+\lVert\partial_t^2\eta_2\rVert_{\L^1(0,T;\B^{(n-1)/p-1}_{p,1}(\partial\Omega^\ast))}+\lVert\partial_t\eta_2\rVert_{\L^2(0,T;\B^{(n-1)/p}_{p,1}(\partial\Omega^\ast))}\notag\\
    &\qquad +\lVert\partial_t\eta_2\rVert_{\L^2(0,T;\B^{(n-1)/p}_{p,1}(\partial\Omega^\ast))}^2\nonumber\\
    &\qquad\qquad+\Big[1+\lVert\mathfrak{u}_2\rVert_{\L^2(0,T;\B^{n/p}_{p,1}(\Omega^\ast))}\Big]\lVert\partial_t\eta_1\rVert_{\L^2(0,T;\B^{(n-1)/p}_{p,1}(\partial\Omega^\ast))}\Bigg)\Bigg]\label{eq: Estimate partial_t g Lipschitz Factorized Decay}\\
    &\qquad\cdot\Big[\lVert\partial_t\mathfrak{w}\rVert_{\L^1(0,T;\B^{n/p-1}_{p,1}(\Omega^\ast))}+\lVert\mathfrak{w}\rVert_{\L^2(0,T;\B^{n/p}_{p,1}(\Omega^\ast))}\notag\\
    &\qquad +\lVert\boldsymbol{\xi}\rVert_{\L^\infty(0,T;\B^{(n-1)/p+1}_{p,1}(\partial\Omega^\ast))}+\lVert\partial_t\boldsymbol{\xi}\rVert_{\L^2(0,T;\B^{(n-1)/p}_{p,1}(\partial\Omega^\ast))}\nonumber\\
    &\qquad\qquad+\lVert\partial_t^2\boldsymbol{\xi}\rVert_{\L^1(0,T;\B^{(n-1)/p-1}_{p,1}(\partial\Omega^\ast))}\Big]\nonumber\\
    &\resizebox{.90\linewidth}{!}{$\displaystyle \lesssim_{p,n,\Omega^\ast}^{L,\mathfrak{M},c_0}\Big(1+\frac{1}{T}\Big)^{8}\Bigg[\lVert\eta_1\rVert_{\EE^p_{\partial,T}}+\Big(1+\sum_{j=1}^2\lVert\eta_j\rVert_{\EE^p_{\partial,T}}\Big)^3\cdot\Big(\sum_{j=1,2}\lVert(\mathfrak{u}_j,\mathfrak{p}_j,\eta_j)\rVert_{\mathbb{X}^p_T}\Big)\Big(1+\lVert(\mathfrak{u}_2,\mathfrak{p}_2,\eta_2)\rVert_{\mathbb{X}^p_T}\Big)\Bigg]\cdot\lVert(\mathfrak{w},\mathfrak{q},\boldsymbol{\xi})\rVert_{\mathbb{X}^p_T}$}\label{eq: Estimate partial_t g Lipschitz Factorized NonDecay}.
    \end{align}

    \item  $\boldsymbol{\Gamma}$, given by \eqref{eq:bigGammanonLinFSIReduc2}, admits the Lipschitz bounds:
    \begin{align}
        &\lVert \boldsymbol{\Gamma}(\mathfrak{u}_1,\mathfrak{p}_1,\eta_1)-\boldsymbol{\Gamma}(\mathfrak{u}_2,\mathfrak{p}_2,\eta_2)\rVert_{\L^1(0,T;\B^{(n-1)/p-1}_{p,1}(\partial\Omega^\ast))}\nonumber\\
        &\lesssim_{p,s,n,\Omega^\ast}^{L,\mathfrak{M},c_0}\big(1+\sum_{j=1,2}\lVert\eta_j\rVert_{\L^\infty(0,T;\B^{(n-1)/p+1}_{p,1}(\partial\Omega^\ast))}\big)\Bigl[\lVert\eta_1\rVert_{\L^\infty(0,T;\B^{(n-1)/p+1}_{p,1}(\partial\Omega^\ast))}\nonumber\\
    &\qquad+\big(1+\sum_{j=1,2}\lVert\eta_j\rVert_{\L^\infty(0,T;\B^{(n-1)/p+1}_{p,1}(\partial\Omega^\ast))}\big)\lVert\mathfrak{u}_2\rVert_{\L^1(0,T;\B^{n/p+1}_{p,1}(\Omega^\ast))}+\lVert\mathfrak{p}_2\rVert_{\L^1(0,T;\B^{n/p}_{p,1}(\Omega^\ast))}\Bigr]\nonumber\\
    &\quad\cdot\Bigl[\lVert\mathfrak{w}\rVert_{\L^1(0,T;\B^{n/p+1}_{p,1}(\Omega^\ast))}+\lVert\mathfrak{q}\rVert_{\L^1(0,T;\B^{n/p}_{p,1}(\Omega^\ast))}+\lVert\boldsymbol{\xi}\rVert_{\L^\infty(0,T;\B^{(n-1)/p+1}_{p,1}(\partial\Omega^\ast))}\Bigr],\label{eq: Estimate Gamma Lipschitz Factorized Decay}\\
    &\lesssim_{p,s,n,\Omega^\ast}^{L,\mathfrak{M},c_0}
    \big(1+\frac{1}{T}\big)^3\big(1+\sum_{j=1,2}\lVert\eta_j\rVert_{\EE^p_{\partial,T}}\big)\Bigl[\lVert\eta_1\rVert_{\EE^p_{\partial,T}}\notag\\
    &\qquad +\big(1+\sum_{j=1,2}\lVert\eta_j\rVert_{\EE^p_{\partial,T}}\big)\lVert(\mathfrak{u}_2,\mathfrak{p}_2)\rVert_{\EE^p_T}\Bigr]\lVert(\mathfrak{w},\mathfrak{q},\boldsymbol{\xi})\rVert_{\mathbb{X}^p_{T}}.\label{eq: Estimate Gamma Lipschitz Factorized NonDecay}
    \end{align}
\end{enumerate}
\end{proposition}

\begin{remark}\label{rmk:AboutLipschitzEstimates} \begin{itemize}
    \item  If either $T=\infty$ or both $\eta_j(0)=\partial_t\eta_j(0)=0$ and $\mathfrak{u}_j(0)=0$, $j=1,2$, one can replace $(1+1/T)$ by $1$ in the estimates \eqref{eq: Estimate F Lipschitz Factorized NonDecay}, \eqref{eq: Estimate g Lipschitz Factorized NonDecay}, \eqref{eq: Estimate partial_t g Lipschitz Factorized NonDecay} and \eqref{eq: Estimate Gamma Lipschitz Factorized NonDecay}. It also applies to \eqref{eq:BesovInterpolIneq3}. The latter is possible since in those cases the embeddings of $\W^{1,1}(0,\infty),\W^{1,1}_0(0,T)$ in $\L^\infty$ admit uniform bounds. See the proof below.
    \item A close inspection of the proof shows that the estimates \eqref{eq: Estimate F Lipschitz Factorized Decay}, \eqref{eq: Estimate g Lipschitz Factorized Decay}, \eqref{eq: Estimate partial_t g Lipschitz Factorized Decay} and \eqref{eq: Estimate Gamma Lipschitz Factorized Decay} are still valid, subject to the same trace conditions, but also when either $\eta_1$ or $\eta_2$ are (admissible) identically constants functions. 
\end{itemize}
\end{remark}

\begin{proof} \textbf{Step  1:} The Lipschitz bound on $\mathbf{F}$. We set $\mathfrak{w} = \mathfrak{u}_1-\mathfrak{u}_2$, $\mathfrak{q}=\mathfrak{p_1}-\mathfrak{p}_2$, $\boldsymbol{\xi}=\eta_1-\eta_2$. It holds
\begin{align*}
    &\mathbf{F}(\mathfrak{u}_1,\partial_t\mathfrak{u}_1,\mathfrak{p}_1,\eta_1,\partial_t\eta_1)-\mathbf{F}(\mathfrak{u}_2,\partial_t\mathfrak{u}_2,\mathfrak{p}_2,\eta_2,\partial_t\eta_2)\\
    &\quad=(1-J_{\eta_1})\partial_t\mathfrak{w}+(J_{\eta_2}-J_{\eta_1})\partial_t\mathfrak{u}_2+(\nabla\mathfrak{w})\mathbf{B}_{\eta_1}\bigl(\boldsymbol{\Psi}_{\partial_t\eta_1}- \mathrm{Id}-\mathfrak{u}_1\bigr)\\
    &\qquad +(\nabla\mathfrak{u}_2)(\mathbf{B}_{\eta_1}-\mathbf{B}_{\eta_2})\bigl(\boldsymbol{\Psi}_{\partial_t\eta_1}-\mathrm{Id}-\mathfrak{u}_1\bigr)\\
    &\qquad+(\nabla\mathfrak{u}_2)\mathbf{B}_{\eta_2}\bigl(\boldsymbol{\Psi}_{\partial_t\eta_1}-\boldsymbol{\Psi}_{\partial_t\eta_2}-\mathfrak{w}\bigr)+\div\!\left((\nabla\mathfrak{w})(\mathbf{A}_{\eta_1}-\mathbf{I}_n)+(\nabla\mathfrak{u}_2)(\mathbf{A}_{\eta_1}-\mathbf{A}_{\eta_2})\right)\\
    &\qquad+(\mathbf{I}_n-\mathbf{B}_{\eta_1}^{\top})\nabla\mathfrak{q}+(\mathbf{B}_{\eta_2}^{\top}-\mathbf{B}_{\eta_1}^{\top})\nabla \mathfrak{p}_2.
\end{align*}
We have to bound each term. We mention that one can write
\begin{align*}
    J_\zeta-J_{\gamma} = \int_{0}^{1} \mathrm{cof}((1-\tau)\nabla \boldsymbol{\Psi}_\gamma + \tau\nabla \boldsymbol{\Psi}_\zeta):(\nabla\boldsymbol{\Psi}_\zeta - \nabla \boldsymbol{\Psi}_\gamma) \d\tau.
\end{align*}
So that up to write
\begin{align*}
    J_{\eta_1}-J_{\eta_2} &= \mathbf{I}_n:(\nabla\boldsymbol{\Psi}_{\eta_1} - \nabla \boldsymbol{\Psi}_{\eta_2}) + \int_{0}^1[\mathrm{cof}((1-\tau)\nabla \boldsymbol{\Psi}_{\eta_2} + \tau\nabla \boldsymbol{\Psi}_{\eta_1})-\mathbf{I}_n]:(\nabla\boldsymbol{\Psi}_{\eta_1} - \nabla \boldsymbol{\Psi}_{\eta_2}) \d\tau,\\
    \mathbf{B}_{\eta_1}-\mathbf{B}_{\eta_2} &= J_{\eta_1}(\nabla\boldsymbol{\Psi}_{\eta_1})^{-1}-J_{\eta_2}(\nabla\boldsymbol{\Psi}_{\eta_2})^{-1}\\
    &= (J_{\eta_1}-J_{\eta_2})(\nabla\boldsymbol{\Psi}_{\eta_1})^{-1}+J_{\eta_2}[(\nabla\boldsymbol{\Psi}_{\eta_1})^{-1}-(\nabla\boldsymbol{\Psi}_{\eta_2})^{-1}], \text{ and }\\
    \mathbf{A}_{\eta_1}-\mathbf{A}_{\eta_2} & = \mathbf{B}_{\eta_1}(\nabla\boldsymbol{\Psi}_{\eta_1})^{-\top}-\mathbf{B}_{\eta_2}(\nabla\boldsymbol{\Psi}_{\eta_2})^{-\top}\\
    &=\mathbf{B}_{\eta_1}[(\nabla\boldsymbol{\Psi}_{\eta_1})^{-\top}-(\nabla\boldsymbol{\Psi}_{\eta_2})^{-\top}]+[\mathbf{B}_{\eta_1}-\mathbf{B}_{\eta_2}](\nabla\boldsymbol{\Psi}_{\eta_2})^{-\top}.\\
\end{align*}
By Corollary~\ref{cor:RegularizedHanzawaBesovsp1},  for $C\in\{J,\mathbf{A},\mathbf{B}\}$,  one can deduce
\begin{align}
    &\lVert C_{\eta_2}-C_{\eta_1}\rVert_{\L^\infty(0,T;\B^{n/p}_{p,1}(\Omega^\ast))}\nonumber\\
    &\lesssim_{p,n,\Omega^\ast}^{\mathfrak{M},L,c_0}\big(1+\sum_{j=1,2}\lVert \eta_j\rVert_{\L^\infty(0,T;\W^{1,\infty}(\partial\Omega^\ast))}\big)^{n+1}\notag\\
    &\qquad \big(1+\sum_{j=1,2}\lVert \eta_j\rVert_{\L^\infty(0,T;\B^{(n-1)/p+1}_{p,1}(\partial\Omega^\ast))}\big)\lVert \boldsymbol{\xi}\rVert_{\L^\infty(0,T;\B^{(n-1)/p+1}_{p,1}(\partial\Omega^\ast))}\nonumber\\
    &\lesssim_{p,n,\Omega^\ast}^{\mathfrak{M},L,c_0}\big(1+\sum_{j=1,2}\lVert \eta_j\rVert_{\L^\infty(0,T;\B^{(n-1)/p+1}_{p,1}(\partial\Omega^\ast))}\big)\lVert \boldsymbol{\xi}\rVert_{\L^\infty(0,T;\B^{(n-1)/p+1}_{p,1}(\partial\Omega^\ast))}\label{eq:DiffIntermediateEstimate}
\end{align}
and otherwise it simplifies to
\begin{align}
    \lVert C_{\zeta}-C_0\rVert_{\L^\infty(0,T;\B^{n/p}_{p,1}(\Omega^\ast))}\lesssim_{p,n,\Omega^\ast}^{\mathfrak{M},L,c_0}\lVert \zeta\rVert_{\L^\infty(0,T;\B^{(n-1)/p+1}_{p,1}(\partial\Omega^\ast))}.
\end{align}
We set $\mathrm{K}_{\eta_1,\eta_2}:=\big(1+\sum_{j=1,2}\lVert \eta_j\rVert_{\L^\infty(0,T;\B^{(n-1)/p+1}_{p,1}(\partial\Omega^\ast))}\big)$.

The estimate \eqref{eq:DiffIntermediateEstimate} implies
\begin{align}
    &\lVert (1-J_{\eta_1})\partial_t\mathfrak{w}+(J_{\eta_2}-J_{\eta_1})\partial_t\mathfrak{u}_2\rVert_{\L^1(0,T;\B^{n/p-1}_{p,1}(\Omega^\ast))}\nonumber\\
    &\lesssim_{p,n,\Omega^\ast}^{\mathfrak{M},L,c_0}\lVert\eta_1\rVert_{\L^\infty(0,T;\B^{(n-1)/p+1}_{p,1}(\partial\Omega^\ast))}\lVert \partial_t \mathfrak{w}\rVert_{\L^1(0,T;\B^{n/p-1}_{p,1}(\Omega^\ast))} \nonumber\\&\qquad\qquad+\mathrm{K}_{\eta_1,\eta_2}\lVert \partial_t \mathfrak{u}_2\rVert_{\L^1(0,T;\B^{n/p-1}_{p,1}(\Omega^\ast))}\lVert\boldsymbol{\xi}\rVert_{\L^\infty(0,T;\B^{(n-1)/p+1}_{p,1}(\partial\Omega^\ast))}\label{eq: Estimate F Lipschitz Term 1}.
\end{align}
Now, thanks to $\B^{n/p}_{p,1}\cdot \B^{n/p-1}_{p,1}\hookrightarrow\B^{n/p-1}_{p,1}$, Cauchy--Schwarz inequality and \eqref{eq:DiffIntermediateEstimate} for $\mathbf{B}_{\eta_1}=\mathbf{B}_{\eta_1}-\mathbf{I}_n+\mathbf{I}_n$, it holds
\begin{align*}
    &\lVert (\nabla\mathfrak{w})\mathbf{B}_{\eta_1}(\boldsymbol{\Psi}_{\partial_t\eta_1}-\mathrm{Id}-\mathfrak{u}_1)\rVert_{\L^1(0,T;\B^{n/p-1}_{p,1}(\Omega^\ast))}\nonumber\\
    &\lesssim_{p,n}\lVert \nabla\mathfrak{w}\rVert_{\L^2(0,T;\B^{n/p-1}_{p,1}(\Omega^\ast))}\lVert (\boldsymbol{\Psi}_{\partial_t\eta_1}-\mathrm{Id}-\mathfrak{u}_1)\rVert_{\L^2(0,T;\B^{n/p}_{p,1}(\Omega^\ast))}\lVert \mathbf{B}_{\eta_1}\rVert_{\L^\infty(0,T;\B^{n/p}_{p,1}(\Omega^\ast))}\nonumber\\
    &\lesssim_{p,n,\Omega^\ast}^{\mathfrak{M},L,c_0}\lVert \mathfrak{w}\rVert_{\L^2(0,T;\B^{n/p}_{p,1}(\Omega^\ast))}\big(1+\lVert {\eta_1}\rVert_{\L^\infty(0,T;\B^{(n-1)/p+1}_{p,1}(\partial\Omega^\ast))}\big)\\
    &\qquad \big(\lVert \mathfrak{u}_1\rVert_{\L^2(0,T;\B^{n/p}_{p,1}(\Omega^\ast))}+ \lVert \partial_{t}\eta_1\rVert_{\L^2(0,T;\B^{(n-1)/p}_{p,1}(\partial\Omega^\ast))}\big)\nonumber\\
    &\lesssim_{p,n,\Omega^\ast}^{\mathfrak{M},L,c_0}\mathrm{K}_{\eta_1,\eta_2}\lVert \mathfrak{w}\rVert_{\L^2(0,T;\B^{n/p}_{p,1}(\Omega^\ast))}\big(\lVert \mathfrak{u}_1\rVert_{\L^2(0,T;\B^{n/p}_{p,1}(\Omega^\ast))}+ \lVert \partial_{t}\eta_1\rVert_{\L^2(0,T;\B^{(n-1)/p}_{p,1}(\partial\Omega^\ast))}\big)\label{eq: Estimate F Lipschitz Term 2}.
\end{align*}
where the last estimates follows from Corollary~\ref{cor:RegularizedHanzawaBesovsp1}. Similarly, one obtains
\begin{align}
    &\lVert(\nabla\mathfrak{u}_2)(\mathbf{B}_{\eta_1}-\mathbf{B}_{\eta_2})(\boldsymbol{\Psi}_{\partial_t\eta_1}-\mathrm{Id}-\mathfrak{u}_1)\rVert_{\L^1(0,T;\B^{n/p-1}_{p,1}(\Omega^\ast))}\label{eq: Estimate F Lipschitz Term 3}.\\
    &\lesssim_{p,n,\Omega^\ast} \mathrm{K}_{\eta_1,\eta_2}\lVert \boldsymbol{\xi}\rVert_{\L^\infty(0,T;\B^{(n-1)/p+1}_{p,1}(\partial\Omega^\ast))}\lVert \mathfrak{u}_2\rVert_{\L^2(0,T;\B^{n/p}_{p,1}(\Omega^\ast))}\notag\\
    &\qquad \big(\lVert \mathfrak{u}_1\rVert_{\L^2(0,T;\B^{n/p}_{p,1}(\Omega^\ast))}+ \lVert \partial_{t}\eta_1\rVert_{\L^2(0,T;\B^{(n-1)/p}_{p,1}(\partial\Omega^\ast))}\big)\nonumber
\end{align}
as well as
\begin{align}
    &\lVert(\nabla\mathfrak{u}_2)\mathbf{B}_{\eta_2}(\boldsymbol{\Psi}_{\partial_t\eta_1}-\boldsymbol{\Psi}_{\partial_t\eta_2}-\mathfrak{w})\rVert_{\L^1(0,T;\B^{n/p-1}_{p,1}(\Omega^\ast))}\nonumber\\
    &\lesssim_{p,n,\Omega^\ast}\big(1+\lVert \eta_2\rVert_{\L^\infty(0,T;\B^{(n-1)/p+1}_{p,1}(\partial\Omega^\ast))}\big)\lVert \mathfrak{u}_2\rVert_{\L^2(0,T;\B^{n/p}_{p,1}(\Omega^\ast))}\notag\\
    &\qquad \big(\lVert \mathfrak{w}\rVert_{\L^2(0,T;\B^{n/p}_{p,1}(\Omega^\ast))}+ \lVert \partial_{t}\boldsymbol{\xi}\rVert_{\L^2(0,T;\B^{(n-1)/p}_{p,1}(\partial\Omega^\ast))}\big)\nonumber\\
    &\lesssim_{p,n,\Omega^\ast}\mathrm{K}_{\eta_1,\eta_2}\lVert \mathfrak{u}_2\rVert_{\L^2(0,T;\B^{n/p}_{p,1}(\Omega^\ast))}\big(\lVert \mathfrak{w}\rVert_{\L^2(0,T;\B^{n/p}_{p,1}(\Omega^\ast))}+ \lVert \partial_{t}\boldsymbol{\xi}\rVert_{\L^2(0,T;\B^{(n-1)/p}_{p,1}(\partial\Omega^\ast))}\big)\label{eq: Estimate F Lipschitz Term 4}.
\end{align}
Similarly, but using only the algebra property $\B^{n/p}_{p,1}\cdot \B^{n/p}_{p,1}\hookrightarrow\B^{n/p}_{p,1}$ and Cauchy-Schwarz, one obtains
\begin{align}
    &\lVert \div[(\nabla \mathfrak{w})(\mathbf{A}_{\eta_1}-\mathbf{I}_n)]\rVert_{\L^1(0,T;\B^{n/p-1}_{p,1}(\Omega^\ast))}\notag\\
    &\quad \lesssim_{p,n} \lVert \mathfrak{w}\rVert_{\L^1(0,T;\B^{n/p+1}_{p,1}(\Omega^\ast))}\lVert \mathbf{A}_{\eta_1}-\mathbf{I}_n\rVert_{\L^\infty(0,T;\B^{n/p}_{p,1}(\Omega^\ast))}\nonumber\\
    &\lesssim_{p,n,\Omega^\ast}^{L,\mathfrak{M},c_0} \lVert \mathfrak{w}\rVert_{\L^1(0,T;\B^{n/p+1}_{p,1}(\Omega^\ast))}\lVert {\eta_1}\rVert_{\L^\infty(0,T;\B^{(n-1)/p+1}_{p,1}(\partial\Omega^\ast))}\label{eq: Estimate F Lipschitz Term 5}.
\end{align}
Similarly,
\begin{align}
    &\lVert \div[(\nabla \mathfrak{u}_2)(\mathbf{A}_{\eta_1}-\mathbf{A}_{\eta_2})]\rVert_{\L^1(0,T;\B^{n/p-1}_{p,1}(\Omega^\ast))}\notag\\
    &\quad \lesssim_{p,n,\Omega^\ast}^{L,\mathfrak{M},c_0} \mathrm{K}_{\eta_1,\eta_2}\lVert \mathfrak{u}_2\rVert_{\L^1(0,T;\B^{n/p+1}_{p,1}(\Omega^\ast))}\lVert \boldsymbol{\xi}\rVert_{\L^\infty(0,T;\B^{(n-1)/p+1}_{p,1}(\partial\Omega^\ast))}.\label{eq: Estimate F Lipschitz Term 6}
\end{align}
For the perturbed pressure parts, one can estimate using again $\B^{n/p}_{p,1}\cdot \B^{n/p-1}_{p,1}\hookrightarrow\B^{n/p-1}_{p,1}$
\begin{align}
   \lVert (\mathbf{I}_n-\mathbf{B}_{\eta_1}^{\top})\nabla\mathfrak{q}\rVert_{\L^1(0,T;\B^{n/p-1}_{p,1}(\Omega^\ast))}&\lesssim_{p,n}\lVert (\mathbf{I}_n-\mathbf{B}_{\eta_1}^{\top})\rVert_{\L^\infty(0,T;\B^{n/p}_{p,1}(\Omega^\ast))}\lVert\nabla\mathfrak{q}\rVert_{\L^1(0,T;\B^{n/p-1}_{p,1}(\Omega^\ast))}\nonumber\\
   &\lesssim_{p,n,\Omega^\ast}^{\mathfrak{M},L,c_0}\lVert{\eta_1}\rVert_{\L^\infty(0,T;\B^{(n-1)/p+1}_{p,1}(\partial\Omega^\ast))}\lVert\mathfrak{q}\rVert_{\L^1(0,T;\B^{n/p}_{p,1}(\Omega^\ast))}\label{eq: Estimate F Lipschitz Term 7}.
\end{align}
Similarly,
\begin{align}
\begin{aligned}
   \lVert (\mathbf{B}_{\eta_2}^{\top}&-\mathbf{B}_{\eta_1}^{\top})\nabla\mathfrak{p}_2\rVert_{\L^1(0,T;\B^{n/p-1}_{p,1}(\Omega^\ast))}\\&\lesssim_{p,n,\Omega^\ast}^{\mathfrak{M},L,c_0}\mathrm{K}_{\eta_1,\eta_2}\lVert \boldsymbol\xi\rVert_{\L^\infty(0,T;\B^{(n-1)/p+1}_{p,1}(\partial\Omega^\ast))}\lVert\mathfrak{p}_2\rVert_{\L^1(0,T;\B^{n/p}_{p,1}(\Omega^\ast))}\label{eq: Estimate F Lipschitz Term 8}.
\end{aligned}
\end{align}
Summing up \eqref{eq: Estimate F Lipschitz Term 1}--\eqref{eq: Estimate F Lipschitz Term 8} yields \eqref{eq: Estimate F Lipschitz Factorized Decay}. the estimate \eqref{eq: Estimate F Lipschitz Factorized NonDecay} is obtained by means of estimate such as \eqref{eq:BesovInterpolIneq1} and \eqref{eq:BesovInterpolIneq2} combined with the Sobolev embedding $\W^{1,1}(0,T)\hookrightarrow\L^\infty(0,T)$ with bound $\lesssim 1+\frac{1}{T}$.

\medbreak

\noindent\textbf{Step 2:} The Lipschitz bounds for $\mathfrak{g}$. One writes
\begin{align*}
    \mathfrak{g}(\eta_1,\mathfrak{u}_1)-\mathfrak{g}(\eta_2,\mathfrak{u}_2)= (\mathbf{I}_n-\mathbf{B}_{\eta_1}^\top):\nabla[\mathfrak{u}_1-\mathfrak{u}_2]+(\mathbf{B}_{\eta_2}^\top-\mathbf{B}_{\eta_1}^\top):\nabla\mathfrak{u}_2.
\end{align*}
Therefore, as in Step 1, one obtains thanks to the algebra property of $\B^{n/p}_{p,1}$ and \eqref{eq:DiffIntermediateEstimate}:
\begin{align*}
    &\lVert \mathfrak{g}(\eta_1,\mathfrak{u}_1)-\mathfrak{g}(\eta_2,\mathfrak{u}_2)\rVert_{\L^{1}(0,T;\B^{n/p}_{p,1}(\Omega^\ast))}\\ &\lesssim_{p,n,\Omega^\ast}\lVert \mathbf{I}_n-\mathbf{B}_{\eta_1}\rVert_{\L^{\infty}(0,T;\B^{n/p}_{p,1}(\Omega^\ast))} \lVert \mathfrak{w}\rVert_{\L^{1}(0,T;\B^{n/p+1}_{p,1}(\Omega^\ast))}\\
    &\qquad +\lVert \mathbf{B}_{\eta_1}-\mathbf{B}_{\eta_2}\rVert_{\L^{\infty}(0,T;\B^{n/p}_{p,1}(\Omega^\ast))} \lVert \mathfrak{u}_2\rVert_{\L^{1}(0,T;\B^{n/p+1}_{p,1}(\Omega^\ast))} \\
    &\lesssim_{p,n,\Omega^\ast}^{L,\mathfrak{M},c_0} \lVert {\eta_1}\rVert_{\L^{\infty}(0,T;\B^{(n-1)/p+1}_{p,1}(\partial\Omega^\ast))} \lVert \mathfrak{w}\rVert_{\L^{1}(0,T;\B^{n/p+1}_{p,1}(\Omega^\ast))}\\
    &\qquad + \mathrm{K}_{\eta_1,\eta_2}\lVert \boldsymbol{\xi}\rVert_{\L^{\infty}(0,T;\B^{(n-1)/p+1}_{p,1}(\partial\Omega^\ast))} \lVert \mathfrak{u}_2\rVert_{\L^{1}(0,T;\B^{n/p+1}_{p,1}(\Omega^\ast))}.
\end{align*}
The latter implies \eqref{eq: Estimate g Lipschitz Factorized Decay}, while, again, \eqref{eq: Estimate g Lipschitz Factorized NonDecay} follows from  \eqref{eq:BesovInterpolIneq2} combined with the Sobolev embedding $\W^{1,1}(0,T)\hookrightarrow\L^\infty(0,T)$ with bound $\lesssim 1+\frac{1}{T}$.

For the estimate on the differences of $\partial_t\mathfrak{g}$-terms, writing $\mathrm{M}_\zeta:=(\nabla \boldsymbol{\Psi}_\zeta)^{-1}[\nabla\boldsymbol{\Psi}_{\partial_t\zeta}-\mathbf{I}_n ]$ one can notice the relation
\begin{align}
    \partial_t\mathbf{B}_\zeta = (\mathrm{tr}(\mathrm{M}_\zeta)\mathbf{I}_n-\mathrm{M}_\zeta)\mathbf{B}_\zeta \label{eq: derivative B}
\end{align}
with
\begin{align*}
    \mathrm{M}_{\eta_1}-\mathrm{M}_{\eta_2}=(\nabla \boldsymbol{\Psi}_{\eta_2})^{-1}\big[(\nabla\boldsymbol{\Psi}_{\partial_t\boldsymbol{\xi}}-\mathbf{I}_n)-(\nabla\boldsymbol{\Psi}_{\boldsymbol{\xi}}-\mathbf{I}_n)\mathrm{M}_{\eta_1}\big].
\end{align*}
from this identity and \eqref{eq: derivative B}, one can write, in the interior,
\begin{align*}
    \partial_t\mathfrak{g}(\eta_1,\mathfrak{u}_1)-\partial_t\mathfrak{g}(\eta_2,\mathfrak{u}_2)=&\div\big[(\mathbf{I}_n-\mathbf{B}_{\eta_1})\partial_t\mathfrak{w}+(\mathbf{B}_{\eta_2}-\mathbf{B}_{\eta_1})\partial_t\mathfrak{u}_2\\
     &-(\mathrm{tr}(\mathrm{M}_{\eta_1})\mathbf{I}_n-\mathrm{M}_{\eta_1})\mathbf{B}_{\eta_1} \mathfrak{w} \\
     &+(\mathrm{tr}(\mathrm{M}_{\eta_1})\mathbf{I}_n-\mathrm{M}_{\eta_1})(\mathbf{B}_{\eta_2}-\mathbf{B}_{\eta_1}) \mathfrak{u}_2  \\
     &-(\mathrm{tr}(\mathrm{M}_{\eta_1}-\mathrm{M}_{\eta_2})\mathbf{I}_n-(\mathrm{M}_{\eta_1}-\mathrm{M}_{\eta_2}))\mathbf{B}_{\eta_2} \mathfrak{u}_2\big] .
\end{align*}
In the estimates of the divergence below, the vector fields inside the brackets are first extended by zero. The boundary contribution will be estimated separately.
\begin{align*}
    &\lVert \div((\mathbf{I}_n-\mathbf{B}_{\eta_1})\partial_t\mathfrak{w})\rVert_{\L^1(0,T;\B^{n/p-2}_{p,1,0}(\Omega^\ast))}\\
    &\quad \lesssim_{p,n,\Omega^\ast}\lVert (\mathbf{I}_n-\mathbf{B}_{\eta_1})\partial_t\mathfrak{w}\rVert_{\L^1(0,T;\B^{n/p-1}_{p,1}(\Omega^\ast))}\\
    &\lesssim_{p,n,\Omega^\ast}\lVert \mathbf{I}_n-\mathbf{B}_{\eta_1}\rVert_{\L^\infty(0,T;\B^{n/p}_{p,1}(\Omega^\ast))}\lVert\partial_t\mathfrak{w}\rVert_{\L^1(0,T;\B^{n/p-1}_{p,1}(\Omega^\ast))}\\
    &\lesssim_{p,n,\Omega^\ast}^{\mathfrak{M},L,c_0}\lVert {\eta_1}\rVert_{\L^\infty(0,T;\B^{(n-1)/p+1}_{p,1}(\partial\Omega^\ast))}\lVert\partial_t\mathfrak{w}\rVert_{\L^1(0,T;\B^{n/p-1}_{p,1}(\Omega^\ast))}.
\end{align*}
Similarly, due to \eqref{eq:DiffIntermediateEstimate},
\begin{align*}
    &\lVert \div((\mathbf{B}_{\eta_2}-\mathbf{B}_{\eta_1})\partial_t\mathfrak{u}_2)\rVert_{\L^1(0,T;\B^{n/p-2}_{p,1,0}(\Omega^\ast))}\\
    &\quad \lesssim_{p,s,n,\Omega^\ast}^{\mathfrak{M},L,c_0}\mathrm{K}_{\eta_1,\eta_2}\lVert \boldsymbol{\xi}\rVert_{\L^\infty(0,T;\B^{(n-1)/p+1}_{p,1}(\Omega^\ast))}\lVert\partial_t\mathfrak{u}_2\rVert_{\L^1(0,T;\B^{n/p-1}_{p,1}(\Omega^\ast))}.
\end{align*}
Now, for the terms involving $\mathrm{M}_\zeta$'s, we do some preliminary estimate: one uses $\B^{n/p}_{p,1}\cdot \B^{n/p-1}_{p,1}\hookrightarrow \B^{n/p-1}_{p,1}$ and Corollary~\ref{cor:RegularizedHanzawaBesovsp1}, so that
\begin{align}
    \lVert \mathrm{M}_\zeta\rVert_{\L^2(0,T;\B^{n/p-1}_{p,1}(\Omega^\ast))}&\lesssim_{p,n,\Omega^\ast}\lVert (\nabla \boldsymbol{\Psi}_\zeta)^{-1}\rVert_{\L^\infty(0,T;\B^{n/p}_{p,1}(\Omega^\ast))}\lVert \nabla \boldsymbol{\Psi}_{\partial_t\zeta}-\mathbf{I}_n\rVert_{\L^2(0,T;\B^{n/p-1}_{p,1}(\Omega^\ast))}\nonumber\\
    &\lesssim_{p,n,\Omega^\ast}\lVert (\nabla \boldsymbol{\Psi}_\zeta)^{-1}\rVert_{\L^\infty(0,T;\B^{n/p}_{p,1}(\Omega^\ast))}\lVert \boldsymbol{\Psi}_{\partial_t\zeta}-\mathrm{Id}\rVert_{\L^2(0,T;\B^{n/p}_{p,1}(\Omega^\ast))}\nonumber\\
    &\lesssim_{p,n,\Omega^\ast}^{\mathfrak{M},L,c_0}\big(1+\lVert \zeta\rVert_{\L^\infty(0,T;\B^{(n-1)/p+1}_{p,1}(\partial\Omega^\ast))}\big)\lVert {\partial_t\zeta}\rVert_{\L^2(0,T;\B^{(n-1)/p}_{p,1}(\partial\Omega^\ast))}.\label{eq: Estimate Lipschitz bounded on M's}
\end{align}
Similarly, and now taking advantage of \eqref{eq: Estimate Lipschitz bounded on M's}
\begin{align}
    &\lVert \mathrm{M}_{\eta_1}-\mathrm{M}_{\eta_2}\rVert_{\L^2(0,T;\B^{n/p-1}_{p,1}(\Omega^\ast))}\nonumber\\
    &\lesssim_{p,n,\Omega^\ast}^{\mathfrak{M},L,c_0}\big(1+\lVert \eta_2\rVert_{\L^\infty(0,T;\B^{(n-1)/p+1}_{p,1}(\partial\Omega^\ast))}\big)\label{eq: Estimate Lipschitz bounded on M's Differences}\\
    &\qquad\qquad\cdot\big[\lVert {\partial_t\boldsymbol{\xi}}\rVert_{\L^2(0,T;\B^{(n-1)/p}_{p,1}(\partial\Omega^\ast))}+\lVert\boldsymbol{\xi} \rVert_{\L^\infty(0,T;\B^{(n-1)/p+1}_{p,1}(\partial\Omega^\ast))}\lVert \mathrm{M}_{\eta_1}\rVert_{\L^2(0,T;\B^{n/p-1}_{p,1}(\Omega^\ast))}\big]\nonumber.
\end{align}
By Cauchy-Schwarz, \eqref{eq: Estimate Lipschitz bounded on M's} and \eqref{eq:DiffIntermediateEstimate},
\begin{align*}
    &\lVert (\mathrm{tr}(\mathrm{M}_{\eta_1})\mathbf{I}_n-\mathrm{M}_{\eta_1})(\mathbf{B}_{\eta_1}-\mathbf{B}_{\eta_2})\mathfrak{u}_2\rVert_{\L^1(0,T;\B^{n/p-1}_{p,1}(\Omega^\ast))}\\
    &\lesssim_{p,n,\Omega^\ast}\lVert \mathrm{M}_{\eta_1}\rVert_{\L^2(0,T;\B^{n/p-1}_{p,1}(\Omega^\ast))}\lVert \mathbf{B}_{\eta_1}-\mathbf{B}_{\eta_2}\rVert_{\L^\infty(0,T;\B^{n/p}_{p,1}(\Omega^\ast))}\lVert \mathfrak{u}_2\rVert_{\L^2(0,T;\B^{n/p}_{p,1}(\Omega^\ast))}\\
    &\lesssim_{p,n,\Omega^\ast}^{\mathfrak{M},L,c_0} \mathrm{K}_{\eta_1,\eta_2}\big(1+\lVert \eta_1\rVert_{\L^\infty(0,T;\B^{(n-1)/p+1}_{p,1}(\partial\Omega^\ast))}\big)\lVert {\partial_t\eta_1}\rVert_{\L^2(0,T;\B^{(n-1)/p}_{p,1}(\partial\Omega^\ast))}\\&\qquad\qquad\times\lVert \mathfrak{u}_2\rVert_{\L^2(0,T;\B^{n/p}_{p,1}(\Omega^\ast))}\lVert \boldsymbol{\xi}\rVert_{\L^\infty(0,T;\B^{(n-1)/p+1}_{p,1}(\partial\Omega^\ast))}
\end{align*}
Similarly,
\begin{align*}
    &\lVert (\mathrm{tr}(\mathrm{M}_{\eta_1})\mathbf{I}_n-\mathrm{M}_{\eta_1})\mathbf{B}_{\eta_1}\mathfrak{w}\rVert_{\L^1(0,T;\B^{n/p-1}_{p,1}(\Omega^\ast))}\\
    &\lesssim_{p,n,\Omega^\ast}^{\mathfrak{M},L,c_0} \big(1+\lVert \eta_1\rVert_{\L^\infty(0,T;\B^{(n-1)/p+1}_{p,1}(\partial\Omega^\ast))}\big)^2\lVert {\partial_t\eta_1}\rVert_{\L^2(0,T;\B^{(n-1)/p}_{p,1}(\partial\Omega^\ast))}\lVert \mathfrak{w}\rVert_{\L^2(0,T;\B^{n/p}_{p,1}(\Omega^\ast))},
\end{align*}
as well as, by taking advantage of \eqref{eq: Estimate Lipschitz bounded on M's Differences} (and \eqref{eq: Estimate Lipschitz bounded on M's})
\begin{align*}
    &\lVert (\mathrm{tr}(\mathrm{M}_{\eta_1}-\mathrm{M}_{\eta_2})\mathbf{I}_n-(\mathrm{M}_{\eta_1}-\mathrm{M}_{\eta_2}))\mathbf{B}_{\eta_2} \mathfrak{u}_2\rVert_{\L^1(0,T;\B^{n/p-1}_{p,1}(\Omega^\ast))}\\
    &\lesssim_{p,n,\Omega^\ast}^{\mathfrak{M},L,c_0} \mathrm{K}_{\eta_1,\eta_2}^3\big(1+\lVert {\partial_t\eta_1}\rVert_{\L^2(0,T;\B^{(n-1)/p}_{p,1}(\partial\Omega^\ast))}\big)\\
    &\qquad\qquad\qquad \cdot\lVert \mathfrak{u}_2\rVert_{\L^2(0,T;\B^{n/p}_{p,1}(\Omega^\ast))}\cdot \big[\lVert {\partial_t\boldsymbol{\xi}}\rVert_{\L^2(0,T;\B^{(n-1)/p}_{p,1}(\partial\Omega^\ast))}+\lVert\boldsymbol{\xi} \rVert_{\L^\infty(0,T;\B^{(n-1)/p+1}_{p,1}(\partial\Omega^\ast))}\big],
\end{align*}
For the boundary term, since $\mathfrak{u}|_{\partial\Omega^\ast}=\partial_t\eta\nn$, for all $\varphi\in\Ccinfty(\RR^n)$, one has by Green's formula
\begin{align*}
    \langle\mathfrak{g}(\eta,\mathfrak{u}),\varphi\rangle_{\Omega^\ast}&=-\langle(\mathbf{I}_n-\mathbf{B}_\eta)\mathfrak{u},\nabla\varphi\rangle_{\Omega^\ast}+\langle (1-\nn^\top\mathbf{B}_\eta\nn)\partial_t\eta,\varphi\rangle_{\partial\Omega^\ast}.
\end{align*}
Now, for any unit tangent vector $\tau$ to $\partial\Omega^\ast$, we have $\partial_\tau\boldsymbol{\varphi}_\eta=(\mathbf{I}_n+\eta\nabla_{\partial\Omega^\ast}\nn)\tau+(\partial_\tau\eta)\nn.$ Hence, computing the cofactor in an orthonormal basis the last vector of which is $\nn$, one can notice that
\begin{align*}
    \nn^\top\mathbf{B}_\eta\nn=\det(\mathbf{I}_n+\eta\nabla_{\partial\Omega^\ast}\nn)\qquad\text{ on }\partial\Omega^\ast,
\end{align*}
since the last summand in the preceding identity does not contribute to the tangential minor and $(\nabla_{\partial\Omega^\ast}\nn)\nn=0$. In particular, $1-\nn^\top\mathbf{B}_\eta\nn$ is a polynomial in $\eta$ of degree at most $n-1$, vanishing at $0$. Since $\nn\in\B^{(n-1)/p+1+\alpha}_{p,1}(\partial\Omega^\ast;\RR^n)$, its coefficients belong to $\B^{(n-1)/p+\alpha}_{p,1}(\partial\Omega^\ast)$, the latter space being an algebra.

By \eqref{eq:assumptions}, $0<1-(n-1)/p<\alpha$, so that, by the usual product laws, on $\partial\Omega^\ast$,
\begin{align*}
    &\B^{(n-1)/p+\alpha}_{p,1}\cdot\B^{(n-1)/p-1}_{p,1}\hookrightarrow\B^{(n-1)/p-1}_{p,1},\\
    &\qquad\text{and}\qquad \B^{(n-1)/p}_{p,1}\cdot\B^{(n-1)/p}_{p,1}\hookrightarrow\B^{(n-1)/p}_{p,1}\hookrightarrow\B^{(n-1)/p-1}_{p,1}.
\end{align*}
Consequently, it suffices to estimate, for $1\leqslant k\leqslant n-1$,
\begin{align*}
    \partial_t(\eta_1^k\partial_t\eta_1-\eta_2^k\partial_t\eta_2)&=\eta_1^k\partial_t^2\boldsymbol{\xi}+(\eta_1^k-\eta_2^k)\partial_t^2\eta_2\\
    &\qquad +k\eta_1^{k-1}(\partial_t\eta_1+\partial_t\eta_2)\partial_t\boldsymbol{\xi}+k(\eta_1^{k-1}-\eta_2^{k-1})(\partial_t\eta_2)^2.
\end{align*}
The identity follows by regularization in time, taking advantage of the two preceding product laws. For the first two terms, writing $\eta_1^k-\eta_2^k=\boldsymbol{\xi}\sum_{j=0}^{k-1}\eta_1^{k-1-j}\eta_2^j,$ and recalling that $\lVert\eta_j\rVert_{\L^\infty(0,T;\L^\infty(\partial\Omega^\ast))}\leqslant c_0L$, $j=1,2$, we obtain by the product estimates
\begin{align*}
    \lVert \eta_1^k\rVert_{\L^\infty(0,T;\B^{(n-1)/p+\alpha}_{p,1}(\partial\Omega^\ast))}&\lesssim_{p,n,\Omega^\ast}^{\mathfrak{M},L,c_0} \lVert \eta_1\rVert_{\L^\infty(0,T;\B^{(n-1)/p+1}_{p,1}(\partial\Omega^\ast))},\\
    \lVert \eta_1^k-\eta_2^k\rVert_{\L^\infty(0,T;\B^{(n-1)/p+\alpha}_{p,1}(\partial\Omega^\ast))}&\lesssim_{p,n,\Omega^\ast}^{\mathfrak{M},L,c_0} \mathrm{K}_{\eta_1,\eta_2} \lVert \boldsymbol{\xi}\rVert_{\L^\infty(0,T;\B^{(n-1)/p+1}_{p,1}(\partial\Omega^\ast))}.
\end{align*}
Thus, omitting $\partial\Omega^\ast$ in the norms and keeping the same dependence of the constants, we obtain
\begin{align*}
    \lVert \eta_1^k\partial_t^2\boldsymbol{\xi}\rVert_{\L^1(0,T;\B^{(n-1)/p-1}_{p,1})}&\lesssim  \lVert \eta_1\rVert_{\L^\infty(0,T;\B^{(n-1)/p+1}_{p,1})}\lVert \partial_t^2\boldsymbol{\xi}\rVert_{\L^1(0,T;\B^{(n-1)/p-1}_{p,1})},\\
    \lVert (\eta_1^k-\eta_2^k)\partial_t^2\eta_2\rVert_{\L^1(0,T;\B^{(n-1)/p-1}_{p,1})}&\lesssim  \mathrm{K}_{\eta_1,\eta_2} \lVert \boldsymbol{\xi}\rVert_{\L^\infty(0,T;\B^{(n-1)/p+1}_{p,1})}\lVert \partial_t^2\eta_2\rVert_{\L^1(0,T;\B^{(n-1)/p-1}_{p,1})}.
\end{align*}
Similarly, by H\"older's inequality in time, for the third term we have
\begin{align*}
    &\lVert \eta_1^{k-1}(\partial_t\eta_1+\partial_t\eta_2)\partial_t\boldsymbol{\xi}\rVert_{\L^1(0,T;\B^{(n-1)/p-1}_{p,1})}\\
    &\quad \lesssim  (1+\lVert \eta_1\rVert_{\L^\infty(0,T;\B^{(n-1)/p+1}_{p,1})})\,\sum_{j=1}^2\lVert \partial_t\eta_j\rVert_{\L^2(0,T;\B^{(n-1)/p}_{p,1})}\,\lVert \partial_t\boldsymbol{\xi}\rVert_{\L^2(0,T;\B^{(n-1)/p}_{p,1})},
\end{align*}
and for the last one, which vanishes whenever $k=1$,
\begin{align*}
    \lVert (\eta_1^{k-1}-\eta_2^{k-1})(\partial_t\eta_2)^2\rVert_{\L^1(0,T;\B^{(n-1)/p-1}_{p,1})}&\lesssim  \mathrm{K}_{\eta_1,\eta_2} \lVert \boldsymbol{\xi}\rVert_{\L^\infty(0,T;\B^{(n-1)/p+1}_{p,1})}\lVert \partial_t\eta_2\rVert_{\L^2(0,T;\B^{(n-1)/p}_{p,1})}^2.
\end{align*}
Finally, since $2-n/p>1/p'$, by the trace theorem, $\lVert\varphi|_{\partial\Omega^\ast}\rVert_{\B^{1-(n-1)/p}_{p',\infty}(\partial\Omega^\ast)}\lesssim_{p,n,\Omega^\ast}\lVert\varphi\rVert_{\B^{2-n/p}_{p',\infty}(\RR^n)}.$ Hence, by duality, for almost every $t\in(0,T)$,
\begin{align*}
    &\Big\lvert\Big\langle\partial_t\big[(1-\nn^\top\mathbf{B}_{\eta_1}\nn)\partial_t\eta_1-(1-\nn^\top\mathbf{B}_{\eta_2}\nn)\partial_t\eta_2\big],\varphi\Big\rangle_{\partial\Omega^\ast}\Big\rvert\\
    &\quad \lesssim_{p,n,\Omega^\ast}\sum_{k=1}^{n-1}\lVert\partial_t(\eta_1^k\partial_t\eta_1-\eta_2^k\partial_t\eta_2)\rVert_{\B^{(n-1)/p-1}_{p,1}(\partial\Omega^\ast)}\lVert\varphi\rVert_{\B^{2-n/p}_{p',\infty}(\RR^n)}.
\end{align*}
Taking the supremum over all such $\varphi$ of norm less than or equal to $1$, then integrating over $(0,T)$, the preceding estimates together with the ones for the divergence yield \eqref{eq: Estimate partial_t g Lipschitz Factorized Decay}. Applying \eqref{eq:BesovInterpolIneq1}--\eqref{eq:BesovInterpolIneq3} as above, we obtain \eqref{eq: Estimate partial_t g Lipschitz Factorized NonDecay}.

\medbreak

\noindent\textbf{Step 3:} The Lipschitz bounds for $\boldsymbol{\Gamma}$.  In order to obtain the bound, one writes
\begin{align*}
    &\boldsymbol{\Gamma}(\mathfrak{u}_1,\mathfrak{p}_1,\eta_1)-\boldsymbol{\Gamma}(\mathfrak{u}_2,\mathfrak{p}_2,\eta_2)\\
    &=\mathbf{n}^\top\mathbf{T}(\mathfrak{w},\mathfrak{q})(\mathbf{I}_n-\mathbf{B}_{\eta_1}^\top)\mathbf{n}+\mathbf{n}^\top\mathbf{T}(\mathfrak{u}_2,\mathfrak{p}_2)(\mathbf{B}_{\eta_2}^\top-\mathbf{B}_{\eta_1}^\top)\mathbf{n}\\
    &\quad+\mathbf{n}^\top\Big[(\nabla\mathfrak{w})\big(\mathbf{I}_n-(\nabla\boldsymbol{\Psi}_{\eta_1})^{-1}\big)+\big(\mathbf{I}_n-(\nabla\boldsymbol{\Psi}_{\eta_1})^{-\top}\big)(\nabla\mathfrak{w})^\top\Big]\mathbf{B}_{\eta_1}^\top\mathbf{n}\\
    &\quad+\mathbf{n}^\top\Big[(\nabla\mathfrak{u}_2)\big((\nabla\boldsymbol{\Psi}_{\eta_2})^{-1}-(\nabla\boldsymbol{\Psi}_{\eta_1})^{-1}\big)+\big((\nabla\boldsymbol{\Psi}_{\eta_2})^{-\top}-(\nabla\boldsymbol{\Psi}_{\eta_1})^{-\top}\big)(\nabla\mathfrak{u}_2)^\top\Big]\mathbf{B}_{\eta_1}^\top\mathbf{n}\\
    &\quad+\mathbf{n}^\top\Big[(\nabla\mathfrak{u}_2)\big(\mathbf{I}_n-(\nabla\boldsymbol{\Psi}_{\eta_2})^{-1}\big)+\big(\mathbf{I}_n-(\nabla\boldsymbol{\Psi}_{\eta_2})^{-\top}\big)(\nabla\mathfrak{u}_2)^\top\Big](\mathbf{B}_{\eta_1}^\top-\mathbf{B}_{\eta_2}^\top)\mathbf{n}.
\end{align*}
Since $\Omega^\ast$ has $\B^{(n-1)/p+2+\alpha}_{p,1}$-boundary it holds that $\nn\in\B^{(n-1)/p+1+\alpha}_{p,1}(\partial\Omega^\ast;\RR^n)$, the latter space being an algebra, so that the multiplication $\nn$ or $\nn^\top$ is irrelevant. \newline
By the embedding $\B^{(n-1)/p}_{p,1}(\partial\Omega^\ast)\hookrightarrow\B^{(n-1)/p-1}_{p,1}(\partial\Omega^\ast)$, the trace theorem and the algebra property of $\B^{n/p}_{p,1}$,
\begin{align*}
    &\lVert \mathbf{T}(\mathfrak{w},\mathfrak{q})(\mathbf{I}_n-\mathbf{B}_{\eta_1}^\top) \rVert_{\L^1(0,T;\B^{(n-1)/p-1}_{p,1}(\partial\Omega^\ast))}\\
    &\lesssim_{p,n,\Omega} \lVert \mathbf{I}_n-\mathbf{B}_{\eta_1} \rVert_{\L^\infty(0,T;\B^{n/p}_{p,1}(\Omega^\ast))} \lVert \mathbf{T}(\mathfrak{w},\mathfrak{q}) \rVert_{\L^1(0,T;\B^{n/p}_{p,1}(\Omega^\ast))}\\
    &\lesssim_{p,n,\Omega}^{\mathfrak{M},L,c_0} \lVert \eta_1 \rVert_{\L^\infty(0,T;\B^{(n-1)/p+1}_{p,1}(\partial\Omega^\ast))} \big( \lVert \mathfrak{w}\rVert_{\L^1(0,T;\B^{n/p+1}_{p,1}(\Omega^\ast))}+\lVert \mathfrak{q}\rVert_{\L^1(0,T;\B^{n/p}_{p,1}(\Omega^\ast))}\big).
\end{align*}
Similarly, by \eqref{eq:DiffIntermediateEstimate},
\begin{align*}
    &\lVert \mathbf{T}(\mathfrak{u}_2,\mathfrak{p}_2)(\mathbf{B}_{\eta_2}^\top-\mathbf{B}_{\eta_1}^\top)\rVert_{\L^1(0,T;\B^{(n-1)/p-1}_{p,1}(\partial\Omega^\ast))}\\
    &\lesssim_{p,n,\Omega}^{\mathfrak{M},L,c_0} \mathrm{K}_{\eta_1,\eta_2}\lVert \boldsymbol{\xi} \rVert_{\L^\infty(0,T;\B^{(n-1)/p+1}_{p,1}(\partial\Omega^\ast))} \big( \lVert \mathfrak{u}_2\rVert_{\L^1(0,T;\B^{n/p+1}_{p,1}(\Omega^\ast))}+\lVert \mathfrak{p}_2\rVert_{\L^1(0,T;\B^{n/p}_{p,1}(\Omega^\ast))}\big).
\end{align*}
As in the previous steps, one can check that
\begin{align*}
    &\lVert (\nabla\mathfrak{w})(\mathbf{I}_n-(\nabla\boldsymbol{\Psi}_{\eta_1})^{-1})\mathbf{B}_{\eta_1}^\top\rVert_{\L^1(0,T;\B^{(n-1)/p-1}_{p,1}(\partial\Omega^\ast))}\\
    &\lesssim_{p,n,\Omega}^{\mathfrak{M},L,c_0} (1+\lVert \eta_1 \rVert_{\L^\infty(0,T;\B^{(n-1)/p+1}_{p,1}(\partial\Omega^\ast))})\lVert \mathfrak{w}\rVert_{\L^1(0,T;\B^{n/p+1}_{p,1}(\Omega^\ast))}\lVert \eta_1\rVert_{\L^\infty(0,T;\B^{(n-1)/p+1}_{p,1}(\partial\Omega^\ast))}.
\end{align*}
The same goes the symmetrized variant. For the  other terms
\begin{align*}
    &\lVert (\nabla\mathfrak{u}_2)[(\nabla\boldsymbol{\Psi}_{\eta_2})^{-1}-(\nabla\boldsymbol{\Psi}_{\eta_1})^{-1}]\mathbf{B}_{\eta_1}^\top\rVert_{\L^1(0,T;\B^{(n-1)/p-1}_{p,1}(\partial\Omega^\ast))}\\
    &\lesssim_{p,n,\Omega}^{\mathfrak{M},L,c_0} (1+\lVert \eta_1 \rVert_{\L^\infty(0,T;\B^{(n-1)/p+1}_{p,1}(\partial\Omega^\ast))})\mathrm{K}_{\eta_1,\eta_2}\lVert \mathfrak{u}_2\rVert_{\L^1(0,T;\B^{n/p+1}_{p,1}(\Omega^\ast))}\lVert \boldsymbol{\xi}\rVert_{\L^\infty(0,T;\B^{(n-1)/p+1}_{p,1}(\partial\Omega^\ast))}.
\end{align*}
The same estimate applies for symmetrized part. Finally, the last terms also satisfy
\begin{align*}
    &\lVert (\nabla\mathfrak{u}_2)(\mathbf{I}_n-(\nabla\boldsymbol{\Psi}_{\eta_2})^{-1})(\mathbf{B}_{\eta_1}^\top-\mathbf{B}_{\eta_2}^\top)\rVert_{\L^1(0,T;\B^{(n-1)/p-1}_{p,1}(\partial\Omega^\ast))}\\
    &\lesssim_{p,n,\Omega}^{\mathfrak{M},L,c_0} \lVert \eta_2 \rVert_{\L^\infty(0,T;\B^{(n-1)/p+1}_{p,1}(\partial\Omega^\ast))}\mathrm{K}_{\eta_1,\eta_2}\lVert \mathfrak{u}_2\rVert_{\L^1(0,T;\B^{n/p+1}_{p,1}(\Omega^\ast))}\lVert \boldsymbol{\xi}\rVert_{\L^\infty(0,T;\B^{(n-1)/p+1}_{p,1}(\partial\Omega^\ast))}.
\end{align*}
Summing up everything yields \eqref{eq: Estimate Gamma Lipschitz Factorized Decay}, then \eqref{eq: Estimate Gamma Lipschitz Factorized NonDecay}.
\end{proof}

Now, for $1<p<\infty$, $T\in(0,\infty]$, $\mathfrak{M},R\in(0,\infty]$, we set the set of admissible solutions and data
\begin{align*}
    &\widetilde{\mathbb{X}}^{p,\mathfrak{M}}_T(R)=\{ (\uu,\pi,\eta)\in \mathbb{X}^{p}_T:\lVert \eta\rVert_{\L^\infty(0,T;\L^{\infty}(\partial\Omega^\ast))}\leqslant c_0L,\\
    &\quad\lVert \nabla_{\partial\Omega^\ast}\eta\rVert_{\L^\infty(0,T;\L^{\infty}(\partial\Omega^\ast))}\leqslant \mathfrak{M}\quad\text{ and }\quad\lVert (\uu,\pi,\eta)\rVert_{{\mathbb{X}}^{p}_T}\leqslant R\}
\end{align*}
as well as
\begin{align*}
    \widetilde{\mathbb{X}}^{p}_T(R):=\widetilde{\mathbb{X}}^{p,\infty}_T(R),\qquad\text{ and }\qquad\widetilde{\mathbb{X}}^{p,\mathfrak{M}}_T:=\widetilde{\mathbb{X}}^{p,\mathfrak{M}}_T(\infty).
\end{align*}
Due to the interpolation inequality \eqref{eq:BesovInterpolIneq3} and Sobolev embeddings
\begin{align*}
    \mathbb{E}^{p}_{\partial,T}\hookrightarrow\W^{1,1}(0,T;\B^{(n-1)/p+1}_{p,1}(\partial\Omega^\ast))\hookrightarrow\L^\infty(0,T;\W^{1,\infty}(\partial\Omega^\ast)),
\end{align*}
so that $\widetilde{\mathbb{X}}^{p,\mathfrak{M}}_T(R)$ is closed in ${\mathbb{X}}^{p}_T$, making it a complete metric space.

For the moment let $T<\infty$. In the definition of the solution operator we restrict the above sets to triples satisfying $\mathfrak{u}|_{\partial\Omega^\ast}=\partial_t\zeta\nn$ and $\mathfrak{u}(0)=0$, $\zeta(0)=\partial_t\zeta(0)=0$. These are closed conditions, and the preceding Green formula gives $\mathfrak{g}(\zeta,\mathfrak{u})(0)=0$.
For $\boldsymbol{V}=(\mathfrak{u},\mathfrak{p},\zeta)\in\widetilde{\mathbb{X}}^{p,\mathfrak{M}}_T$,  from Theorem~\ref{thm:MaxRegL1FullFSI} and Proposition~\ref{prop:nonlinearLispchitzBounds}, consider $\boldsymbol{\mathcal{S}}\boldsymbol{V}=:(\uu,\pi,\eta)\in\mathbb{X}^{p}_T$ the unique solution to
\begin{align*}
    \left\{\begin{array}{rlc}
        \partial_t\uu  - \Delta\uu+\nabla\pi &= \mathbf{F}(\mathfrak{u},\partial_t\mathfrak{u},\mathfrak{p},\zeta,\partial_t\zeta)& \text{ in }(0,T)\times\Omega^\ast  \\
     \div \uu  &= \mathfrak{g}(\zeta,\mathfrak{u})& \text{ in }(0,T)\times\Omega^\ast\\
     \uu |_{\partial\Omega^\ast} &= \partial_t\eta \nn& \text{ on }(0,T)\times\partial\Omega^\ast\\
     \partial_t^2\eta - \alpha\Delta_{\partial\Omega^\ast}\partial_t \eta + \Delta_{\partial\Omega^\ast}^2\eta + \nn^\top\TT(\uu,\pi)|_{\partial\Omega^\ast}\nn &= \boldsymbol{\Gamma}(\mathfrak{u},\mathfrak{p},\zeta)& \text{ on }(0,T)\times\partial\Omega^\ast\\
     \uu(0) &=0& \text{ in }\Omega^\ast\\
     (\eta, \partial_t\eta)(0) &= (0,0)& \text{ on }\partial\Omega^\ast
    \end{array}\right.
\end{align*}
giving a locally Lipschitz map
\begin{align}
    \boldsymbol{\mathcal{S}}\,:\,\widetilde{\mathbb{X}}^{p,\mathfrak{M}}_T\longrightarrow{\mathbb{X}}^{p}_T
\end{align}
with for all $\boldsymbol{V},\boldsymbol{U}\in\widetilde{\mathbb{X}}^{p,\mathfrak{M}}_T(R)$, referring again to Proposition~\ref{prop:nonlinearLispchitzBounds},
\begin{align}
    \lVert \mathcal{S}\boldsymbol{V}-\mathcal{S}\boldsymbol{U}\rVert_{{\mathbb{X}}^{p}_T}\lesssim_{p,n,\Omega^\ast}^{\mathfrak{M},L,c_0} (1+T)(R+R^5) \lVert \boldsymbol{V}-\boldsymbol{U}\rVert_{{\mathbb{X}}^{p}_T}.\label{eq:LipschitzBoundFakeSolutionOperator}
\end{align}
Here we used Remark~\ref{rmk:AboutLipschitzEstimates} and $\lVert c\rVert_{\L^1(0,T)}\leqslant T\lVert c'\rVert_{\L^1(0,T)}$ for the mean in Theorem~\ref{thm:MaxRegL1FullFSI}. The latter term has to be treated separately on the half-line.

\subsection{Global-in-time  existence for small initial data.}\label{sec:GlobalExistence}

The purpose of this section is given $\eta_0\in\B^{(n-1)/p+1}_{p,1}(\partial\Omega^\ast)$ admissible, $\dot{\eta}_0\in\B^{(n-1)/p-1}_{p,1}(\partial\Omega^\ast)$, $\uu_0\in\B^{n/p-1}_{p,1}(\Omega_{\eta_0})$ such that
\begin{align*}
    \div \uu_0 =0,\qquad\text{ and }\qquad (\uu_0|_{\partial\Omega_{\eta_0}}\cdot\nn_{\eta_0})\circ\boldsymbol{\varphi}_{\eta_0} = \dot{\eta}_0\nn\cdot(\nn_{\eta_0}\circ\boldsymbol{\varphi}_{\eta_0}).
\end{align*}
The corresponding data for the transformed system are $\uu_0\circ\boldsymbol{\Psi}_{\eta_0}$, $\eta_0$ and $\dot{\eta}_0$. In the following auxiliary system, $\div(\uu_0\circ\boldsymbol{\Psi}_{\eta_0})$ is understood in $\B^{n/p-2}_{p,1,0}(\Omega^\ast)$ by
\begin{align*}
    \langle\div(\uu_0\circ\boldsymbol{\Psi}_{\eta_0}),\varphi\rangle_{\Omega^\ast}
    &= -\langle\uu_0\circ\boldsymbol{\Psi}_{\eta_0},\nabla\varphi\rangle_{\Omega^\ast}+\langle\dot{\eta}_0,\varphi\rangle_{\partial\Omega^\ast}\\
    &= -\langle(\mathbf{I}_n-\mathbf{B}_{\eta_0})(\uu_0\circ\boldsymbol{\Psi}_{\eta_0}),\nabla\varphi\rangle_{\Omega^\ast}
    +\langle(1-\nn^\top\mathbf{B}_{\eta_0}\nn)\dot{\eta}_0,\varphi\rangle_{\partial\Omega^\ast}.
\end{align*}
The second identity follows by the Piola transformation and the compatibility condition. Thus the norm of this datum is bounded by $C\varepsilon^2$ for data of size $\varepsilon\leqslant1$, by the same multiplier estimates as above.
We set $\underline{\boldsymbol{V}}_0=(\mathfrak{v}^0,\mathfrak{r}^0,\zeta^0)$, where $(\mathfrak{v}^0,\mathfrak{r}^0,\zeta^0)$ is the unique solution of
\begin{align}
    \left\{\begin{array}{rlc}
        \partial_t\mathfrak{v}^0  - \Delta\mathfrak{v}^0+\nabla\mathfrak{r}^0 &= 0& \text{ in }\RR_+\times\Omega^\ast  \\
     \div \mathfrak{v}^0  &= e^{t\Delta_{\mathcal{R}}}[\div(\uu_0\circ\boldsymbol{\Psi}_{\eta_0})]& \text{ in }\RR_+\times\Omega^\ast\\
     \mathfrak{v}^0 |_{\partial\Omega^\ast} &= \partial_t\zeta^0 \nn& \text{ on }\RR_+\times\partial\Omega^\ast\\
     \partial_t^2\zeta^0 - \alpha\Delta_{\partial\Omega^\ast}\partial_t \zeta^0 + \Delta_{\partial\Omega^\ast}^2\zeta^0 + \nn^\top\TT(\mathfrak{v}^0,\mathfrak{r}^0)|_{\partial\Omega^\ast}\nn &= 0& \text{ on }\RR_+\times\partial\Omega^\ast\\
     \mathfrak{v}^0(0) &=\uu_0\circ\boldsymbol{\Psi}_{\eta_0}& \text{ in }\Omega^\ast\\
     (\zeta^0, \partial_t\zeta^0)(0) &= (\eta_0,\dot{\eta}_0)& \text{ on }\partial\Omega^\ast
    \end{array}\right.\label{eq:Auxiliarry system FSI for GWP}
\end{align}
and, for $t\geqslant 0$,
\begin{align*}
    &c(t):=\frac{1}{|\partial\Omega^\ast|}\bigg[\int_{\partial\Omega^\ast}\eta_0(x)\d \sigma_x +\int_{0}^t\int_{\Omega^\ast} e^{\tau\Delta_{\mathcal{R}}}\div(\uu_0\circ \boldsymbol{\Psi}_{\eta_0})(x)\d x\,\d \tau\bigg] \\
    &\qquad \text{ and }\quad c_\infty:=\frac{1}{|\partial\Omega^\ast|}\bigg[\int_{\partial\Omega^\ast}\eta_0(x)\d \sigma_x +\int_{\Omega^\ast} (-\Delta_\mathcal{R})^{-1}[\div(\uu_0\circ\boldsymbol{\Psi}_{\eta_0})](x)\d x\bigg].
\end{align*}
It can be checked
\begin{align*}
    c(t)-c_\infty\xrightarrow[t\longrightarrow \infty]{}0,
\end{align*}
as well as, more specifically, $c-c_\infty\in\W^{2,1}(\RR_+;\RR)$ thanks to the exponential decay of the Heat-Robin semigroup (by sectoriality and invertibility of the Robin Laplacian), see Proposition~\ref{prop:RobinHinftyPrecised}.

\medbreak

By Theorem~\ref{thm:DaPratoGrisvard} applied as in Proposition~\ref{prop:RobinHeatL1MaxReg}, the divergence in \eqref{eq:Auxiliarry system FSI for GWP} satisfies the bounds of Theorem~\ref{thm:MaxRegL1FullFSI} with a small exponential weight. Consequently $c-c_\infty$ is integrable, by integrating $c'$ from $t$ to infinity and applying Fubini's theorem.

Notice that the compatibility conditions are necessarily satisfied, and by Theorem~\ref{thm:MaxRegL1FullFSI} and Proposition~\ref{prop:RobinHeatL1MaxReg}, one has :
\begin{lemma}\label{lemma:InitialProfileGWP} It holds that $\underline{\boldsymbol{V}}_0-(0,0,c_{\infty})\in\mathbb{X}^p_T$, for any $T\in(0,\infty]$, with the estimate
\begin{align*}
    \lVert \underline{\boldsymbol{V}}_0-(0,0,c_{\infty})\rVert_{\mathbb{X}^p}&\lesssim_{p,n,\Omega^\ast}^{\mathfrak{M},L,c_0} \lVert (\uu_0,\eta_0-c_{\infty},\dot{\eta}_0)\rVert_{\B^{n/p-1}_{p,1}(\Omega_{\eta_0})\times\B^{(n-1)/p+1}_{p,1}(\partial\Omega^\ast)\times\B^{(n-1)/p-1}_{p,1}(\partial\Omega^\ast)},
\end{align*}
and $|c_\infty| \lesssim_{p,n,\Omega^\ast}^{\mathfrak{M},L,c_0} \Big(1+\lVert \eta_0\rVert_{\B^{(n-1)/p+1}_{p,1}(\partial\Omega^\ast)}\big)\lVert \uu_0\rVert_{\B^{n/p-1}_{p,1}(\Omega_{\eta_0})}+\lVert \eta_0\rVert_{\B^{(n-1)/p+1}_{p,1}(\partial\Omega^\ast)}.$
\end{lemma}
Since \eqref{eq:Auxiliarry system FSI for GWP} has a non-zero prescribed divergence, we consider the equation
\begin{align}
    \boldsymbol{V}=\boldsymbol{\mathcal{S}}^\infty_{\underline{\boldsymbol{V}}_0}(\boldsymbol{V}),\label{eq: GWp Abstract Formualtion to Modify}
\end{align}
where we denote by
\begin{align}
    \boldsymbol{\mathcal{S}}^\infty_{\underline{\boldsymbol{V}}_0}(\boldsymbol{V}) =: (\uu,\pi,\eta),\qquad \boldsymbol{V}=(\mathfrak{u},\mathfrak{p},\zeta)\label{eq:True Sol Op for GWP.}
\end{align}
the unique solution of
\begin{align*}
    \left\{\begin{array}{rlc}
        \multicolumn{2}{l}{\partial_t\uu  - \Delta\uu+\nabla\pi} &\\
     \multicolumn{2}{r}{= \mathbf{F}(\mathfrak{u}+\mathfrak{v}^0,\partial_t(\mathfrak{u}+\mathfrak{v}^0),\mathfrak{p}+\mathfrak{r}^0,\zeta+\zeta^0,\partial_t(\zeta+\zeta^0))}& \text{ in }\RR_+\times\Omega^\ast  \\
     \div \uu  &= \mathfrak{g}(\zeta+\zeta^0,\mathfrak{u}+\mathfrak{v}^0)-\div(\mathfrak{v}^0)& \text{ in }\RR_+\times\Omega^\ast\\
     \uu |_{\partial\Omega^\ast} &= \partial_t\eta \nn& \text{ on }\RR_+\times\partial\Omega^\ast\\
     \multicolumn{2}{l}{\partial_t^2\eta - \alpha\Delta_{\partial\Omega^\ast}\partial_t \eta + \Delta_{\partial\Omega^\ast}^2\eta + \nn^\top\TT(\uu,\pi)|_{\partial\Omega^\ast}\nn} &\\
     \multicolumn{2}{r}{= \boldsymbol{\Gamma}(\mathfrak{u}+\mathfrak{v}^0,\mathfrak{p}+\mathfrak{r}^0,\zeta+\zeta^0)}& \text{ on }\RR_+\times\partial\Omega^\ast\\
     \uu(0) &=0& \text{ in }\Omega^\ast\\
     (\eta, \partial_t\eta)(0) &= (0,0)& \text{ on }\partial\Omega^\ast
    \end{array}\right.
\end{align*}

In this subsection only, we equip the space of corrections $\boldsymbol{V}=(\mathfrak{u},\mathfrak{p},\zeta)$ with the norm
\begin{align}
    \lVert(\mathfrak{u},\mathfrak{p},\P_\circ\zeta)\rVert_{\mathbb{X}^p}
    +\lVert(\I-\P_\circ)\partial_t\zeta\rVert_{\W^{1,1}(\RR_+;\RR)},\label{eq:Difference of GWP Sol Ope}
\end{align}
identifying constant functions with their values. We denote the closed ball of radius $R$ for this norm by $\widetilde{\mathbb{X}}^{p,\mathfrak{M}}_0(R)$, imposing the same geometric bounds, $\mathfrak{u}|_{\partial\Omega^\ast}=\partial_t\zeta\nn$ and $\mathfrak{u}(0)=0$, $\zeta(0)=\partial_t\zeta(0)=0$. This gives a complete metric space, since the mean of $\zeta$ is recovered by integration from zero and is bounded by the second term of \eqref{eq:Difference of GWP Sol Ope}. In particular, its limit is not prescribed.

\begin{proposition}Let $\mathfrak{M}>0$. There exists $\varepsilon>0$, such that for any admissible initial data $(\uu_0,\eta_0,\dot{\eta}_0)$ satisfying \eqref{eq:CompCdtnMainThmIntro} and
\begin{align*}
    \lVert \uu_0\rVert_{\B^{n/p-1}_{p,1}(\Omega_{\eta_0})}+\lVert \eta_0\rVert_{\B^{(n-1)/p+1}_{p,1}(\partial\Omega^\ast)}+\lVert \dot{\eta_0}\rVert_{\B^{(n-1)/p-1}_{p,1}(\partial\Omega^\ast)}\leqslant \varepsilon
\end{align*}
there exists $r_0>0$ such that
$$\boldsymbol{\mathcal{S}}^\infty_{\underline{\boldsymbol{V}}_0}\,:\,\widetilde{\mathbb{X}}^{p,\mathfrak{M}}_0(r_0)\longrightarrow \widetilde{\mathbb{X}}^{p,\mathfrak{M}}_0(r_0)$$
is well-defined and contractive.
\end{proposition}

before we start the proof, we recall here, for the reader's convenience, that the  mean-free projection $\P_\circ$, is defined  by
\begin{align*}
    \P_\circ = \I - \frac{1}{|\partial\Omega^\ast|}\langle \mathbf{1}, \cdot \rangle_{\partial\Omega^\ast}.
\end{align*}

\begin{proof}Let $0<R,\varepsilon<1$, and let $\boldsymbol{V}=(\mathfrak{u},\mathfrak{p},\zeta)\in\widetilde{\mathbb{X}}^{p,\mathfrak{M}}_0(R)$. We first notice that, since $\zeta(0)=0$,
\begin{align*}
    \lVert(\I-\P_\circ)\zeta\rVert_{\L^\infty(\RR_+;\RR)}
    \leqslant\lVert(\I-\P_\circ)\partial_t\zeta\rVert_{\L^1(\RR_+;\RR)}\leqslant R.
\end{align*}
On the other hand, by \eqref{eq:BesovInterpolIneq2} and \eqref{eq:BesovInterpolIneq3} applied to $\P_\circ\zeta$, taking advantage of the embeddings $\W^{1,1}(\RR_+)\hookrightarrow\L^\infty(\RR_+)\cap\L^2(\RR_+)$, we obtain
\begin{align*}
    &\lVert\zeta\rVert_{\L^\infty(\RR_+;\B^{(n-1)/p+1}_{p,1}(\partial\Omega^\ast))}
    +\lVert\partial_t\zeta\rVert_{\L^2(\RR_+;\B^{(n-1)/p}_{p,1}(\partial\Omega^\ast))}
    +\lVert\partial_t^2\zeta\rVert_{\L^1(\RR_+;\B^{(n-1)/p-1}_{p,1}(\partial\Omega^\ast))}\\
    &\qquad\qquad\qquad\qquad\qquad\qquad\qquad\lesssim_{p,n,\Omega^\ast}\lVert\P_\circ\zeta\rVert_{\EE^p_{\partial,\infty}}+\lVert(\I-\P_\circ)\partial_t\zeta\rVert_{\W^{1,1}(\RR_+;\RR)}\lesssim R.
\end{align*}
Similarly, by Lemma~\ref{lemma:InitialProfileGWP}, we have
\begin{align*}
    \lVert\underline{\boldsymbol{V}}_0-(0,0,c_\infty)\rVert_{\mathbb{X}^p}+|c_\infty|\lesssim_{p,n,\Omega^\ast}^{\mathfrak{M},L,c_0}\varepsilon,
\end{align*}
so that the same estimate holds for $\zeta^0$ with $\varepsilon$ instead of $R$. In particular, by the embedding $\B^{(n-1)/p+1}_{p,1}(\partial\Omega^\ast)\hookrightarrow\W^{1,\infty}(\partial\Omega^\ast)$,
\begin{align*}
    \lVert\zeta^0+\zeta\rVert_{\L^\infty(\RR_+;\W^{1,\infty}(\partial\Omega^\ast))}\leqslant C(R+\varepsilon).
\end{align*}
Hence, $\zeta^0+\zeta$ is admissible provided $C(R+\varepsilon)<\min\{c_0L,\mathfrak{M}\}$.

Let now $\ff$, $g$ and $\Gamma$ be the right-hand sides of the momentum, divergence and shell equations defining \eqref{eq:True Sol Op for GWP.}, respectively. Since both $\underline{\boldsymbol{V}}_0$ and $\boldsymbol{V}$ satisfy the kinematic boundary condition, we may apply \eqref{eq: Estimate F Lipschitz Factorized Decay}, \eqref{eq: Estimate g Lipschitz Factorized Decay}, \eqref{eq: Estimate partial_t g Lipschitz Factorized Decay} and \eqref{eq: Estimate Gamma Lipschitz Factorized Decay} to $\underline{\boldsymbol{V}}_0+\boldsymbol{V}$ and $(0,0,0)$ on any finite time interval $(0,T)$. Indeed, in each of these estimates, the only norm of the displacement itself is the one in $\L^\infty(0,\infty;\B^{(n-1)/p+1}_{p,1}(\partial\Omega^\ast))$. By the preceding estimates and \eqref{eq:BesovInterpolIneq1}, both factors in each right-hand side are bounded by $C(R+\varepsilon)$. As for the prescribed divergence, by Proposition~\ref{prop:RobinHeatL1MaxReg} and Lemma~\ref{lemma:InitialProfileGWP},
\begin{align*}
    &\lVert\div\mathfrak{v}^0\rVert_{\L^1(\RR_+;\B^{n/p}_{p,1}(\Omega^\ast))}+\lVert\partial_t\div\mathfrak{v}^0\rVert_{\L^1(\RR_+;\B^{n/p-2}_{p,1,0}(\Omega^\ast))}\\
    &\lesssim_{p,n,\Omega^\ast}\lVert\div(\uu_0\circ\boldsymbol{\Psi}_{\eta_0})\rVert_{\B^{n/p-2}_{p,1,0}(\Omega^\ast)}\lesssim_{p,n,\Omega^\ast}^{\mathfrak{M},L,c_0}\varepsilon.
\end{align*}
Consequently, we obtain
\begin{align*}
    &\lVert\ff\rVert_{\L^1(\RR_+;\B^{n/p-1}_{p,1}(\Omega^\ast))}+\lVert\Gamma\rVert_{\L^1(\RR_+;\B^{(n-1)/p-1}_{p,1}(\partial\Omega^\ast))}+\lVert g\rVert_{\L^1(\RR_+;\B^{n/p}_{p,1}(\Omega^\ast))}\\
    &\qquad +\lVert\partial_t g\rVert_{\L^1(\RR_+;\B^{n/p-2}_{p,1,0}(\Omega^\ast))}\lesssim_{p,n,\Omega^\ast}^{\mathfrak{M},L,c_0}(R+\varepsilon)^2.
\end{align*}
Since $\B^{n/p}_{p,1}(\Omega^\ast)$ embeds by zero extension into $\B^{n/p-2}_{p,1,0}(\Omega^\ast)$, we have $g\in\W^{1,1}(\RR_+;\B^{n/p-2}_{p,1,0}(\Omega^\ast))$. Moreover, $(\mathfrak{u}+\mathfrak{v}^0,\zeta+\zeta^0,\partial_t(\zeta+\zeta^0))(0)=(\uu_0\circ\boldsymbol{\Psi}_{\eta_0},\eta_0,\dot{\eta}_0)$. Thus, taking the initial trace in the identity obtained by Green's formula in the proof of Proposition~\ref{prop:nonlinearLispchitzBounds}, for all $\varphi\in\C^\infty(\overline{\Omega^\ast})$, we have
\begin{align*}
    \langle g(0),\varphi\rangle_{\Omega^\ast}
    &=-\langle(\mathbf{I}_n-\mathbf{B}_{\eta_0})(\uu_0\circ\boldsymbol{\Psi}_{\eta_0}),\nabla\varphi\rangle_{\Omega^\ast}
    +\langle(1-\nn^\top\mathbf{B}_{\eta_0}\nn)\dot{\eta}_0,\varphi\rangle_{\partial\Omega^\ast}\\
    &\quad-\langle\div(\uu_0\circ\boldsymbol{\Psi}_{\eta_0}),\varphi\rangle_{\Omega^\ast}=0.
\end{align*}
Hence, the compatibility condition in Theorem~\ref{thm:MaxRegL1FullFSI} is satisfied. Applying the Theorem~\ref{thm:MaxRegL1FullFSI} with $s=n/p-1$, $\hh=0$ and vanishing initial data yields a unique solution $(\uu,\pi,\eta)$ with
\begin{align*}
    \lVert(\uu,\pi,\P_\circ\eta)\rVert_{\mathbb{X}^p}\lesssim_{p,n,\Omega^\ast}^{\mathfrak{M},L,c_0}(R+\varepsilon)^2.
\end{align*}
To estimate the remaining term in \eqref{eq:Difference of GWP Sol Ope}, by the divergence theorem and the boundary condition,
\begin{align*}
    |\partial\Omega^\ast|(\I-\P_\circ)\partial_t\eta=\int_{\partial\Omega^\ast}\uu\cdot\nn\,\d\sigma=\int_{\Omega^\ast}g\,\d x,\qquad
    |\partial\Omega^\ast|(\I-\P_\circ)\partial_t^2\eta=\langle\partial_t g,1\rangle_{\Omega^\ast}.
\end{align*}
Since $1\in\B^{2-n/p}_{p',\infty}(\Omega^\ast)$, it follows that
\begin{align*}
    \lVert(\I-\P_\circ)\partial_t\eta\rVert_{\W^{1,1}(\RR_+;\RR)}
    \lesssim_{p,n,\Omega^\ast}\lVert g\rVert_{\L^1(\RR_+;\B^{n/p}_{p,1}(\Omega^\ast))}+\lVert\partial_t g\rVert_{\L^1(\RR_+;\B^{n/p-2}_{p,1,0}(\Omega^\ast))}.
\end{align*}

Finally, let $\boldsymbol{V}_j=(\mathfrak{u}_j,\mathfrak{p}_j,\zeta_j)\in\widetilde{\mathbb{X}}^{p,\mathfrak{M}}_0(R)$, and $(\uu_j,\pi_j,\eta_j)=\boldsymbol{\mathcal{S}}^\infty_{\underline{\boldsymbol{V}}_0}(\boldsymbol{V}_j)$, $j=1,2$. Taking differences, we notice that the term $\div\mathfrak{v}^0$ cancels out. Applying the estimates of Proposition~\ref{prop:nonlinearLispchitzBounds} to $\underline{\boldsymbol{V}}_0+\boldsymbol{V}_1$ and $\underline{\boldsymbol{V}}_0+\boldsymbol{V}_2$, the first factor is still bounded by $C(R+\varepsilon)$, whereas the second one only involves $\boldsymbol{V}_1-\boldsymbol{V}_2$. Hence, proceeding as above for the mean and applying Theorem~\ref{thm:MaxRegL1FullFSI} to the difference, we obtain
\begin{align*}
    &\lVert(\uu_1-\uu_2,\pi_1-\pi_2,\P_\circ(\eta_1-\eta_2))\rVert_{\mathbb{X}^p}+\lVert(\I-\P_\circ)\partial_t(\eta_1-\eta_2)\rVert_{\W^{1,1}(\RR_+;\RR)}\\
    &\leqslant C(R+\varepsilon)\Big[\lVert(\mathfrak{u}_1-\mathfrak{u}_2,\mathfrak{p}_1-\mathfrak{p}_2,\P_\circ(\zeta_1-\zeta_2))\rVert_{\mathbb{X}^p}+\lVert(\I-\P_\circ)\partial_t(\zeta_1-\zeta_2)\rVert_{\W^{1,1}(\RR_+;\RR)}\Big].
\end{align*}
Taking $r_0=R=\varepsilon$ and increasing $C$ if necessary, the norm \eqref{eq:Difference of GWP Sol Ope} of the image is bounded by $4C\varepsilon^2$ and the Lipschitz constant by $2C\varepsilon$. Choosing $\varepsilon$ small enough so that $4C\varepsilon<1$ and $2C\varepsilon<\min\{c_0L,\mathfrak{M}\}$, the image satisfies the required geometric bounds by the first estimate on the displacement. This concludes the proof.
\end{proof}

By the Banach fixed point theorem, we directly obtain the global-in-time existence result.

\begin{corollary}Let $\mathfrak{M}>0$. There exists $\varepsilon>0$, such that for any admissible initial data $(\uu_0,\eta_0,\dot{\eta}_0)\in\B^{n/p-1}_{p,1}(\Omega_{\eta_0})\times\B^{(n-1)/p+1}_{p,1}(\partial\Omega^\ast)\times\B^{(n-1)/p-1}_{p,1}(\partial\Omega^\ast)$ satisfying \eqref{eq:CompCdtnMainThmIntro} and
\begin{align*}
    \lVert \uu_0\rVert_{\B^{n/p-1}_{p,1}(\Omega_{\eta_0})}+\lVert \eta_0\rVert_{\B^{(n-1)/p+1}_{p,1}(\partial\Omega^\ast)}+\lVert \dot{\eta_0}\rVert_{\B^{(n-1)/p-1}_{p,1}(\partial\Omega^\ast)}\leqslant \varepsilon,
\end{align*}
the problem \eqref{eq:FSITransformedSecWP} admits a solution $(\mathfrak{u},\pi,\eta)\in\mathbb{X}^{p}+(0,0,\eta_{\ast})$, for some $\eta_\ast\in\RR$ such that $|\Omega_{\eta_\ast}|=|\Omega_{\eta_0}|$.
\end{corollary}

\begin{proof}By the Banach fixed point theorem, there exists a unique $\boldsymbol{V}\in\widetilde{\mathbb{X}}^{p,\mathfrak{M}}_0(r_0)$ satisfying \eqref{eq: GWp Abstract Formualtion to Modify}. We set
\begin{align*}
    (\mathfrak{u},\pi,\eta)=\underline{\boldsymbol{V}}_0+\boldsymbol{V}.
\end{align*}
Adding \eqref{eq:Auxiliarry system FSI for GWP} to the system defining \eqref{eq:True Sol Op for GWP.}, the two terms involving $\div\mathfrak{v}^0$ cancel out, so that $\div\mathfrak{u}=\mathfrak{g}(\eta,\mathfrak{u})$. The other equations follow directly by linearity of the left-hand sides. Hence, $(\mathfrak{u},\pi,\eta)$ solves \eqref{eq:FSITransformedSecWP} and, by Lemma~\ref{lemma:InitialProfileGWP} and \eqref{eq:Difference of GWP Sol Ope},
\begin{align*}
    \lVert(\mathfrak{u},\pi,\P_\circ\eta)\rVert_{\mathbb{X}^p}+\lVert(\I-\P_\circ)\partial_t\eta\rVert_{\W^{1,1}(\RR_+;\RR)}
    +\lVert\eta\rVert_{\L^\infty(\RR_+;\W^{1,\infty}(\partial\Omega^\ast))}\lesssim_{p,n,\Omega^\ast}^{\mathfrak{M},L,c_0}\varepsilon.
\end{align*}
It remains to prove that $(\I-\P_\circ)\eta-\eta_\ast\in\W^{2,1}(\RR_+;\RR)$ for some $\eta_\ast\in\RR$. First, since $(\I-\P_\circ)\partial_t\eta\in\L^1(\RR_+;\RR)$, we may set
\begin{align*}
    \eta_\ast=(\I-\P_\circ)\eta_0+\int_0^\infty(\I-\P_\circ)\partial_t\eta(\tau)\,\d\tau,\qquad
    (\I-\P_\circ)\eta(t)-\eta_\ast=-\int_t^\infty(\I-\P_\circ)\partial_t\eta(\tau)\,\d\tau.
\end{align*}
On the other hand, by \eqref{eq:BesovInterpolIneq3}, $\P_\circ\eta\in\W^{1,1}(\RR_+;\B^{(n-1)/p+1}_{p,1}(\partial\Omega^\ast))$, so that
\begin{align*}
    \lVert\eta(t)-\eta_\ast\rVert_{\B^{(n-1)/p+1}_{p,1}(\partial\Omega^\ast)}
    \lesssim_{p,n,\Omega^\ast}\int_t^\infty\lVert\partial_t\eta(\tau)\rVert_{\B^{(n-1)/p+1}_{p,1}(\partial\Omega^\ast)}\,\d\tau\xrightarrow[t\longrightarrow\infty]{}0.
\end{align*}
To obtain the integrability in time of $(\I-\P_\circ)\eta-\eta_\ast$, we take advantage of the conservation of the volume. Indeed, writing the change of variables in tubular coordinates, we have
\begin{align*}
    |\Omega_{\eta(t)}|-|\Omega^\ast|=\int_{\partial\Omega^\ast}\int_0^{\eta(t,x)}\det(\mathbf{I}_n+r\nabla_{\partial\Omega^\ast}\nn(x))\,\d r\,\d\sigma_x.
\end{align*}
Since $\partial_t\eta\in\L^1(\RR_+;\C^0(\partial\Omega^\ast))$, differentiating the latter identity and recalling the computation of $\nn^\top\mathbf{B}_\eta\nn$ in the proof of Proposition~\ref{prop:nonlinearLispchitzBounds}, we obtain for almost every $t>0$,
\begin{align*}
    \frac{\d}{\d t}|\Omega_{\eta(t)}|
    &=\int_{\partial\Omega^\ast}\partial_t\eta\,\nn^\top\mathbf{B}_\eta\nn\,\d\sigma
    =\int_{\partial\Omega^\ast}\nn^\top\mathbf{B}_\eta\mathfrak{u}\,\d\sigma
    =\int_{\Omega^\ast}\div(\mathbf{B}_\eta\mathfrak{u})\,\d x=0,
\end{align*}
where we used successively the boundary condition and $\div\mathfrak{u}=\div((\mathbf{I}_n-\mathbf{B}_\eta)\mathfrak{u})$. Passing to the limit as $t$ goes to infinity in the volume formula, we deduce that $|\Omega_{\eta_\ast}|=|\Omega_{\eta_0}|$.

Now, decreasing $\varepsilon$ if necessary, $\det(\mathbf{I}_n+r\nabla_{\partial\Omega^\ast}\nn)$ is bounded from above, away from zero, uniformly for $|r|\leqslant\lVert\eta\rVert_{\L^\infty(\RR_+;\L^\infty(\partial\Omega^\ast))}$. In particular, the volume is strictly increasing with respect to small constant displacements, so that $\eta_\ast$ is uniquely determined near $0$. Applying the preceding formula twice, since $(\I-\P_\circ)\eta(t)$ and $\eta_\ast$ are constant on $\partial\Omega^\ast$,
\begin{align*}
    |(\I-\P_\circ)\eta(t)-\eta_\ast|
    &\lesssim_{\Omega^\ast}\big||\Omega_{(\I-\P_\circ)\eta(t)}|-|\Omega_{\eta_\ast}|\big|
    =\big||\Omega_{(\I-\P_\circ)\eta(t)}|-|\Omega_{\eta(t)}|\big|\\
    &\lesssim_{\Omega^\ast}\int_{\partial\Omega^\ast}|\P_\circ\eta(t,x)|\,\d\sigma_x
    \lesssim_{\Omega^\ast}\lVert\P_\circ\eta(t)\rVert_{\C^0(\partial\Omega^\ast)}.
\end{align*}
Consequently, by \eqref{eq:BesovInterpolIneq3} and the preceding estimates,
\begin{align*}
    \lVert(\I-\P_\circ)\eta-\eta_\ast\rVert_{\W^{2,1}(\RR_+;\RR)}
    \lesssim_{p,n,\Omega^\ast}\lVert\P_\circ\eta\rVert_{\EE^p_{\partial}}+\lVert(\I-\P_\circ)\partial_t\eta\rVert_{\W^{1,1}(\RR_+;\RR)}
    \lesssim_{p,n,\Omega^\ast}^{\mathfrak{M},L,c_0}\varepsilon.
\end{align*}
Since constant functions belong to $\D^{(n-1)/p-1}_{p,1}(\Delta_{\partial\Omega^\ast}^2)$ and are annihilated by $\Delta_{\partial\Omega^\ast}^2$, we obtain $\eta-\eta_\ast\in\EE^p_{\partial}$. Applying Lemma~\ref{lem:CompositionHanzawa} on $(0,T)$, $T\geqslant1$, we recover the solution on $\Omega_{\eta(\cdot)}$. Indeed, the spatial bounds are uniform by Corollary~\ref{cor:RegularizedHanzawaBesovsp1}, while in the estimate of $\partial_t\boldsymbol{\Psi}_\eta$ one may replace $\eta$ by $\eta-\eta_\ast$ by linearity of the lifting. Letting $T$ go to infinity yields the result.
\end{proof}

\subsection{Existence in finite time for arbitrary initial data}\label{sec:LocalExistence}

Contrary to the previous subsection, the admissibility of $\eta_0$ does not ensure the smallness of $\mathbf{I}_n-\mathbf{A}_{\eta_0}$, $\mathbf{I}_n-\mathbf{B}_{\eta_0}$ and $1-J_{\eta_0}$ in $\B^{n/p}_{p,1}(\Omega^\ast)$. We first provide the corresponding linear result on the initial configuration.

\subsubsection{Auxiliary system and reference profile given by the initial data}

Throughout this subsection, we assume \eqref{eq:assumptions}. Let $\eta_0\in\B^{(n-1)/p+1}_{p,1}(\partial\Omega^\ast)$ be admissible in the sense of Corollary~\ref{cor:RegularizedHanzawaBesovsp1}. By Corollary~\ref{cor:RegularizedHanzawaBesovsp1}, for $\eta\in\EE^p_{\partial,T}$ admissible, such that $\eta(0)=\eta_0$, the change of variables from $\Omega_{\eta_0}$ onto $\Omega_{\eta(t)}$ satisfies
\begin{align*}
    \lVert\nabla(\boldsymbol{\Psi}_\eta\circ\boldsymbol{\Psi}_{\eta_0}^{-1})-\mathbf{I}_n\rVert_{\L^\infty(0,T;\B^{n/p}_{p,1}(\Omega_{\eta_0}))}&\lesssim_{p,n,\Omega^\ast,\eta_0}^{\mathfrak{M},L,c_0}\lVert\eta-\eta_0\rVert_{\L^\infty(0,T;\B^{(n-1)/p+1}_{p,1}(\partial\Omega^\ast))}\xrightarrow[T\longrightarrow0]{}0,
\end{align*}
by \eqref{eq:BesovInterpolIneq3}. Here and below the limit is taken by restriction of a given function to shorter time intervals. Notice that the displacement is still defined on $\partial\Omega^\ast$. In particular, neither the direction of the displacement nor the surface Laplacian is to be replaced by the one associated with $\partial\Omega_{\eta_0}$.

We consider the following system, writing $j_{\eta_0}:=|\mathrm{Jac}_{\partial}(\boldsymbol{\varphi}_{\eta_0})|$,
\begin{align}\label{eq:InitialConfigFSI}
    \left\{\begin{array}{rl}
        \partial_t\uu-\Delta\uu+\nabla\pi&=\ff\quad\text{ in }(0,T)\times\Omega_{\eta_0},\\
        \div\uu&=g\quad\text{ in }(0,T)\times\Omega_{\eta_0},\\
        \uu|_{\partial\Omega_{\eta_0}}\circ\boldsymbol{\varphi}_{\eta_0}&=\partial_t\eta\nn\quad\text{ on }(0,T)\times\partial\Omega^\ast,\\
        \partial_t^2\eta-\alpha\Delta_{\partial\Omega^\ast}\partial_t\eta+\Delta_{\partial\Omega^\ast}^2\eta
        &=\Gamma-j_{\eta_0}\nn^\top[(\TT(\uu,\pi)|_{\partial\Omega_{\eta_0}}\nn_{\eta_0})\circ\boldsymbol{\varphi}_{\eta_0}],\\
        \uu(0)&=\uu_0\quad\text{ in }\Omega_{\eta_0},\\
        (\eta,\partial_t\eta)(0)&=(\eta_0,\dot{\eta}_0)\quad\text{ on }\partial\Omega^\ast.
    \end{array}\right.
\end{align}
We start with an auxiliary result for the shell subproblem alone. We provide a construction relying on Theorem~\ref{thm:MaxRegL1FullFSI}.

\begin{lemma}\label{lem:InitialConfigShell}There exists $T_0>0$ such that, for all $T\in(0,T_0]$ \newline
and $\Gamma\in\L^1(0,T;\B^{(n-1)/p-1}_{p,1}(\partial\Omega^\ast))$, the problem
\begin{align*}
    \partial_t^2\eta-\alpha\Delta_{\partial\Omega^\ast}\partial_t\eta+\Delta_{\partial\Omega^\ast}^2\eta=\Gamma,\qquad
    (\eta,\partial_t\eta)(0)=(0,0),
\end{align*}
admits a unique solution $\eta\in\EE^p_{\partial,T}$ with the estimate
\begin{align}\label{eq:InitialConfigShellEst}
    &\lVert \eta\rVert_{\W^{2,1}(0,T;\B^{(n-1)/p-1}_{p,1}(\partial\Omega^\ast))}+\lVert \eta\rVert_{\L^1(0,T;\D^{(n-1)/p-1}_{p,1}(\Delta_{\partial\Omega^\ast}^2))}+\lVert\partial_t\eta\rVert_{\L^1(0,T;\B^{(n-1)/p+1}_{p,1}(\partial\Omega^\ast))}\nonumber\\
    &\qquad\lesssim_{p,n,\Omega^\ast}\lVert\Gamma\rVert_{\L^1(0,T;\B^{(n-1)/p-1}_{p,1}(\partial\Omega^\ast))}.
\end{align}
\end{lemma}

\begin{proof}We assume $T\leqslant 1$.

\noindent\textbf{Step 1:} For $F\in\L^1(0,T;\B^{(n-1)/p-1}_{p,1}(\partial\Omega^\ast))$, let $(\mathfrak{u},\mathfrak{p},\zeta)$ be the solution given by Theorem~\ref{thm:MaxRegL1FullFSI} on $\Omega^\ast$, with vanishing initial data, $\ff=\hh=0$, $g=0$ and $\Gamma=F$. We set
\begin{align*}
    \mathcal{S}_{\partial}F:=\zeta,\qquad\mathcal{K}F:=\nn^\top\TT(\mathfrak{u},\mathfrak{p})|_{\partial\Omega^\ast}\nn.
\end{align*}
Since $\int_{\partial\Omega^\ast}\partial_t\zeta\,\d\sigma=\int_{\Omega^\ast}\div\mathfrak{u}\,\d x=0$, we have $\zeta=\P_\circ\zeta$. By the boundary condition, Proposition~\ref{prop:TraceThmMultiplierBoundary} and the algebra property of $\B^{(n-1)/p}_{p,1}(\partial\Omega^\ast)$, it holds that
\begin{align}
    &\lVert \mathcal{S}_{\partial}F\rVert_{\W^{2,1}(0,T;\B^{(n-1)/p-1}_{p,1}(\partial\Omega^\ast))}+\lVert \mathcal{S}_{\partial}F\rVert_{\L^1(0,T;\D^{(n-1)/p-1}_{p,1}(\Delta_{\partial\Omega^\ast}^2))}+\lVert\partial_t\mathcal{S}_{\partial}F\rVert_{\L^1(0,T;\B^{(n-1)/p+1}_{p,1}(\partial\Omega^\ast))}\nonumber\\
    &\quad+\lVert\mathcal{K}F\rVert_{\L^1(0,T;\B^{(n-1)/p}_{p,1}(\partial\Omega^\ast))}\notag\\
    &\qquad \lesssim_{p,n,\Omega^\ast}\lVert \mathfrak{u}\rVert_{\W^{1,1}(0,T;\B^{n/p-1}_{p,1}(\Omega^\ast))}+\lVert \mathfrak{u}\rVert_{\L^1(0,T;\B^{n/p+1}_{p,1}(\Omega^\ast))}+\lVert \mathfrak{p}\rVert_{\L^1(0,T;\B^{n/p}_{p,1}(\Omega^\ast))}\nonumber\\
    &+\lVert \zeta\rVert_{\W^{2,1}(0,T;\B^{(n-1)/p-1}_{p,1}(\partial\Omega^\ast))}+\lVert \zeta\rVert_{\L^1(0,T;\D^{(n-1)/p-1}_{p,1}(\Delta_{\partial\Omega^\ast}^2))}\nonumber\\&\qquad\lesssim_{p,n,\Omega^\ast}\lVert F\rVert_{\L^1(0,T;\B^{(n-1)/p-1}_{p,1}(\partial\Omega^\ast))}.\label{eq:InitialConfigGain}
\end{align}
In particular, the last term in
\begin{align*}
    (\partial_t^2-\alpha\Delta_{\partial\Omega^\ast}\partial_t+\Delta_{\partial\Omega^\ast}^2)\mathcal{S}_{\partial}F=F-\mathcal{K}F
\end{align*}
enjoys one more derivative in the space variable than $F$.

\medbreak

\noindent\textbf{Step 2:} We set $\mathcal{R}_T=(\I-T\Delta_{\partial\Omega^\ast})^{-2}$. By Propositions~\ref{prop:Fractional Lap Boundary Lip} and~\ref{prop:BoundaryFunctionSpacesAbstract}, the realization of $-\Delta_{\partial\Omega^\ast}$ on $\B^{(n-1)/p-1}_{p,1}(\partial\Omega^\ast)$ is $0$-sectorial with domain $\B^{(n-1)/p+1}_{p,1}(\partial\Omega^\ast)$. Indeed, one may first interpolate the resolvent estimates on the fractional scale associated with $\I-\Delta_{\partial\Omega^\ast}$ at two indices on either side of $(n-1)/p-1$ in $(-1,1)$, then use the isomorphism $\I-\Delta_{\partial\Omega^\ast}:\B^{(n-1)/p+1}_{p,1}(\partial\Omega^\ast)\longrightarrow\B^{(n-1)/p-1}_{p,1}(\partial\Omega^\ast)$. The constants are left invariant by $\mathcal{R}_T$. Hence,
\begin{align*}
    &\lVert\mathcal{R}_Th\rVert_{\B^{(n-1)/p-1}_{p,1}(\partial\Omega^\ast)}+T\lVert\mathcal{R}_Th\rVert_{\B^{(n-1)/p+1}_{p,1}(\partial\Omega^\ast)}+T^2\lVert\Delta_{\partial\Omega^\ast}^2\mathcal{R}_Th\rVert_{\B^{(n-1)/p-1}_{p,1}(\partial\Omega^\ast)}\\
    &\lesssim_{p,n,\Omega^\ast}\lVert h\rVert_{\B^{(n-1)/p-1}_{p,1}(\partial\Omega^\ast)}.
\end{align*}
On the other hand, writing
\begin{align*}
    \I-\mathcal{R}_T=-T\Delta_{\partial\Omega^\ast}(\I-T\Delta_{\partial\Omega^\ast})^{-1}\big[\I+(\I-T\Delta_{\partial\Omega^\ast})^{-1}\big],
\end{align*}
and commuting one surface Laplacian with $\mathcal{R}_T$, we obtain
\begin{align*}
    &\lVert(\I-\mathcal{R}_T)h\rVert_{\B^{(n-1)/p-1}_{p,1}(\partial\Omega^\ast)}+T\lVert\mathcal{R}_Th\rVert_{\B^{(n-1)/p+1}_{p,1}(\partial\Omega^\ast)}+T^2\lVert\Delta_{\partial\Omega^\ast}^2\mathcal{R}_Th\rVert_{\B^{(n-1)/p-1}_{p,1}(\partial\Omega^\ast)}\\
    &\lesssim_{p,n,\Omega^\ast}T\lVert h\rVert_{\B^{(n-1)/p+1}_{p,1}(\partial\Omega^\ast)}.
\end{align*}
By real interpolation, see \eqref{interpropSpaceMultip}, it follows that
\begin{align}\label{eq:InitialConfigReg}
    &\lVert(\I-\mathcal{R}_T)h\rVert_{\B^{(n-1)/p-1}_{p,1}(\partial\Omega^\ast)}+T\lVert\mathcal{R}_Th\rVert_{\B^{(n-1)/p+1}_{p,1}(\partial\Omega^\ast)}+T^2\lVert\Delta_{\partial\Omega^\ast}^2\mathcal{R}_Th\rVert_{\B^{(n-1)/p-1}_{p,1}(\partial\Omega^\ast)}\notag\\
    &\lesssim_{p,n,\Omega^\ast}T^{1/2}\lVert h\rVert_{\B^{(n-1)/p}_{p,1}(\partial\Omega^\ast)}.
\end{align}
We now consider
\begin{align*}
    \mathcal{S}_{\partial,T}F(t):=\mathcal{S}_{\partial}F(t)+\int_0^t(t-\tau)\mathcal{R}_T\mathcal{K}F(\tau)\,\d\tau.
\end{align*}
By Fubini's theorem, the bounds on the integral and its time derivative in $\L^1(0,T)$ are obtained multiplying the corresponding norms of $\mathcal{R}_T\mathcal{K}F$ by $T^2/2$ and $T$, respectively. Its second time derivative is precisely $\mathcal{R}_T\mathcal{K}F$. Thus, by \eqref{eq:InitialConfigGain} and \eqref{eq:InitialConfigReg},
\begin{align*}
    &\lVert \mathcal{S}_{\partial,T}F\rVert_{\W^{2,1}(0,T;\B^{(n-1)/p-1}_{p,1}(\partial\Omega^\ast))}+\lVert \mathcal{S}_{\partial,T}F\rVert_{\L^1(0,T;\D^{(n-1)/p-1}_{p,1}(\Delta_{\partial\Omega^\ast}^2))}\\
    &\qquad +\lVert\partial_t\mathcal{S}_{\partial,T}F\rVert_{\L^1(0,T;\B^{(n-1)/p+1}_{p,1}(\partial\Omega^\ast))}\\
    &\qquad\lesssim_{p,n,\Omega^\ast}\lVert F\rVert_{\L^1(0,T;\B^{(n-1)/p-1}_{p,1}(\partial\Omega^\ast))}.
\end{align*}
Moreover, both initial traces vanish and
\begin{align*}
    &F(t)-(\partial_t^2-\alpha\Delta_{\partial\Omega^\ast}\partial_t+\Delta_{\partial\Omega^\ast}^2)\mathcal{S}_{\partial,T}F(t)\\
    &=(\I-\mathcal{R}_T)\mathcal{K}F(t)+\alpha\int_0^t\Delta_{\partial\Omega^\ast}\mathcal{R}_T\mathcal{K}F(\tau)\,\d\tau
    -\int_0^t(t-\tau)\Delta_{\partial\Omega^\ast}^2\mathcal{R}_T\mathcal{K}F(\tau)\,\d\tau.
\end{align*}
Applying once again \eqref{eq:InitialConfigReg} and \eqref{eq:InitialConfigGain}, the $\L^1(0,T;\B^{(n-1)/p-1}_{p,1}(\partial\Omega^\ast))$-norm of the right-hand side is bounded by
\begin{align*}
    CT^{1/2}\lVert F\rVert_{\L^1(0,T;\B^{(n-1)/p-1}_{p,1}(\partial\Omega^\ast))}.
\end{align*}
Taking $CT_0^{1/2}<1/2$, by a Neumann series argument,
\begin{align*}
    \eta=\mathcal{S}_{\partial,T}\big[(\partial_t^2-\alpha\Delta_{\partial\Omega^\ast}\partial_t+\Delta_{\partial\Omega^\ast}^2)\mathcal{S}_{\partial,T}\big]^{-1}\Gamma
\end{align*}
is a solution satisfying \eqref{eq:InitialConfigShellEst}.

\medbreak

\noindent\textbf{Step 3:} Uniqueness. If $\Gamma=0$, applying $\mathcal{R}_1$ to the equation, by consistency of the realizations of the surface Laplacian, $\mathcal{R}_1\eta$ solves the same problem. Since $\mathcal{R}_1$ maps $\B^{(n-1)/p-1}_{p,1}(\partial\Omega^\ast)$ into $\D^{(n-1)/p-1}_{p,1}(\Delta_{\partial\Omega^\ast}^2)$ and $\B^{(n-1)/p+1}_{p,1}(\partial\Omega^\ast)\hookrightarrow\L^2(\partial\Omega^\ast)$, both $\mathcal{R}_1\eta$ and $\Delta_{\partial\Omega^\ast}\mathcal{R}_1\eta$ belong to $\W^{2,1}(0,T;\L^2(\partial\Omega^\ast))$. Testing against $\partial_t\mathcal{R}_1\eta$ yields
\begin{align*}
    \frac12\lVert\partial_t\mathcal{R}_1\eta(t)\rVert_{\L^2(\partial\Omega^\ast)}^2+\frac12\lVert\Delta_{\partial\Omega^\ast}\mathcal{R}_1\eta(t)\rVert_{\L^2(\partial\Omega^\ast)}^2
    +\alpha\int_0^t\lVert\nabla_{\partial\Omega^\ast}\partial_t\mathcal{R}_1\eta(\tau)\rVert_{\L^2(\partial\Omega^\ast)}^2\,\d\tau=0.
\end{align*}
By injectivity of $\mathcal{R}_1$, we obtain $\eta=0$.
\end{proof}

\begin{proposition}\label{prop:InitialConfigFSI} We recall that $\Omega^\ast$ is a connected domain with connected $\B^{(n-1)/p+2+\alpha}_{p,1}$-bound\-ary, where $p$ and $\alpha$ satisfy \eqref{eq:assumptions}. Let $\eta_0\in\B^{(n-1)/p+1}_{p,1}(\partial\Omega^\ast)$ be admissible in the sense of Corollary~\ref{cor:RegularizedHanzawaBesovsp1}. There exists $T_0>0$ depending on $\eta_0$ such that, for all $T\in(0,T_0]$, for any
\begin{align*}
    &\ff\in\L^1(0,T;\B^{n/p-1}_{p,1}(\Omega_{\eta_0})),\qquad g\in\W^{1,1}(0,T;\B^{n/p-2}_{p,1,0}(\Omega_{\eta_0}))\cap\L^1(0,T;\B^{n/p}_{p,1}(\Omega_{\eta_0})),\\
    &\Gamma\in\L^1(0,T;\B^{(n-1)/p-1}_{p,1}(\partial\Omega^\ast)),\qquad \uu_0\in\B^{n/p-1}_{p,1}(\Omega_{\eta_0}),\qquad \dot{\eta}_0\in\B^{(n-1)/p-1}_{p,1}(\partial\Omega^\ast),
\end{align*}
such that, for all $\varphi\in\Ccinfty(\RR^n)$,
\begin{align}\label{eq:InitialConfigCompatibility}
    \langle g(0),\varphi\rangle_{\Omega_{\eta_0}}+\langle\uu_0,\nabla\varphi\rangle_{\Omega_{\eta_0}}
    =\langle\dot{\eta}_0,j_{\eta_0}(\varphi\circ\boldsymbol{\varphi}_{\eta_0})\nn^\top(\nn_{\eta_0}\circ\boldsymbol{\varphi}_{\eta_0})\rangle_{\partial\Omega^\ast},
\end{align}
the system \eqref{eq:InitialConfigFSI} admits a unique solution with
\begin{align*}
    (\uu\circ\boldsymbol{\Psi}_{\eta_0},\pi\circ\boldsymbol{\Psi}_{\eta_0},\eta)\in\mathbb{X}^p_T.
\end{align*}
Furthermore, the following estimate holds uniformly with respect to $T\in(0,T_0]$,
\begin{align}
    &\lVert \uu\rVert_{\W^{1,1}(0,T;\B^{n/p-1}_{p,1}(\Omega_{\eta_0}))}+\lVert\uu\rVert_{\L^1(0,T;\B^{n/p+1}_{p,1}(\Omega_{\eta_0}))}\notag\\
    &\qquad +\lVert\pi\rVert_{\L^1(0,T;\B^{n/p}_{p,1}(\Omega_{\eta_0}))}+\lVert\eta\rVert_{\W^{2,1}(0,T;\B^{(n-1)/p-1}_{p,1}(\partial\Omega^\ast))}\nonumber\\
    &\quad+\lVert\eta\rVert_{\L^1(0,T;\D^{(n-1)/p-1}_{p,1}(\Delta_{\partial\Omega^\ast}^2))}\notag\\
    &\qquad \lesssim_{p,n,\Omega^\ast,\eta_0}\lVert\ff\rVert_{\L^1(0,T;\B^{n/p-1}_{p,1}(\Omega_{\eta_0}))}+\lVert g\rVert_{\L^1(0,T;\B^{n/p}_{p,1}(\Omega_{\eta_0}))}+\lVert\partial_tg\rVert_{\L^1(0,T;\B^{n/p-2}_{p,1,0}(\Omega_{\eta_0}))}\nonumber\\
    &\qquad+\lVert\Gamma\rVert_{\L^1(0,T;\B^{(n-1)/p-1}_{p,1}(\partial\Omega^\ast))}+\lVert\uu_0\rVert_{\B^{n/p-1}_{p,1}(\Omega_{\eta_0})}\nonumber\\&\qquad+\lVert\eta_0\rVert_{\B^{(n-1)/p+1}_{p,1}(\partial\Omega^\ast)}+\lVert\dot{\eta}_0\rVert_{\B^{(n-1)/p-1}_{p,1}(\partial\Omega^\ast)}.\label{eq:InitialConfigMaxReg}
\end{align}
\end{proposition}

\begin{proof}We first perform the change of variables associated with $\boldsymbol{\Psi}_{\eta_0}$. In order to distinguish the initial configuration from the initial trace of the displacement, we replace the former by $\Omega_\xi$, where $\xi=\theta\eta_0$, $\theta\in[0,1]$. We keep $\xi$ fixed until the last step of the proof. Set
\begin{align*}
    \mathfrak{u}:=\uu\circ\boldsymbol{\Psi}_\xi,\qquad \mathfrak{p}:=\pi\circ\boldsymbol{\Psi}_\xi,\qquad
    \FF:=J_\xi(\ff\circ\boldsymbol{\Psi}_\xi),\qquad G:=J_\xi(g\circ\boldsymbol{\Psi}_\xi).
\end{align*}
By the Piola transformation, we are reduced to solve on $\Omega^\ast$
\begin{align}\label{eq:InitialConfigFixed}
    \left\{\begin{array}{rl}
        J_\xi\partial_t\mathfrak{u}-\div(\nabla\mathfrak{u}\mathbf{A}_\xi)+\mathbf{B}_\xi^\top\nabla\mathfrak{p}&=\FF,\\
        \div(\mathbf{B}_\xi\mathfrak{u})&=G,\\
        \mathfrak{u}|_{\partial\Omega^\ast}&=\partial_t\eta\nn,\\
        \partial_t^2\eta-\alpha\Delta_{\partial\Omega^\ast}\partial_t\eta+\Delta_{\partial\Omega^\ast}^2\eta+\nn^\top\TT_\xi(\mathfrak{u},\mathfrak{p})|_{\partial\Omega^\ast}\mathbf{B}_\xi^\top\nn&=\Gamma,
    \end{array}\right.
\end{align}
where
\begin{align*}
    \TT_\xi(\mathfrak{u},\mathfrak{p})=\nabla\mathfrak{u}(\nabla\boldsymbol{\Psi}_\xi)^{-1}+(\nabla\boldsymbol{\Psi}_\xi)^{-\top}(\nabla\mathfrak{u})^\top-\mathfrak{p}\mathbf{I}_n.
\end{align*}
In particular, at $\theta=1$, the initial traces are $(\uu_0\circ\boldsymbol{\Psi}_{\eta_0},\eta_0,\dot{\eta}_0)$. We recall from the proof of Proposition~\ref{prop:nonlinearLispchitzBounds} that
\begin{align}\label{eq:InitialConfigMinor}
    a_\xi:=\nn^\top\mathbf{B}_\xi\nn=j_\xi\nn^\top(\nn_\xi\circ\boldsymbol{\varphi}_\xi)=\det(\mathbf{I}_n+\xi\nabla_{\partial\Omega^\ast}\nn)\qquad\text{ on }\partial\Omega^\ast.
\end{align}
Hence $a_\xi$ is bounded away from zero and belongs to $\B^{(n-1)/p+\alpha}_{p,1}(\partial\Omega^\ast)$, uniformly in $\theta$. In particular, multiplication by $a_\xi$ is bounded on $\B^{(n-1)/p-1}_{p,1}(\partial\Omega^\ast)$ since $1-(n-1)/p<\alpha$.

The changes of variables in the norms of $\uu,\pi,\ff$ and $g$ follow as in Subsection~6.1 by Corollary~\ref{cor:RegularizedHanzawaBesovsp1}. For the time derivative of $G$ one has, more precisely,
\begin{align*}
    \langle\partial_tG,\varphi\rangle_{\Omega^\ast}
    =\langle\partial_tg,\varphi\circ\boldsymbol{\Psi}_\xi^{-1}\rangle_{\Omega_\xi}.
\end{align*}
Composition by $\boldsymbol{\Psi}_\xi^{-1}$ from $\B^{2-n/p}_{p',\infty}(\Omega^\ast)$ into $\B^{2-n/p}_{p',\infty}(\Omega_\xi)$ follows by interpolation for $0<2-n/p<1$. For $1<2-n/p<2$, differentiate once and use that $\B^{n/p}_{p,1}(\Omega_\xi)$ acts by multiplication on $\B^{1-n/p}_{p',\infty}(\Omega_\xi)$, by duality and $1-n/p<n/p$. The case $p=n$ follows by interpolation at two nearby indices. These arguments apply to the inverse change of variables as well. In particular, one does not have to multiply a distribution in $\B^{n/p-2}_{p,1,0}(\Omega^\ast)$ by $J_\xi$.

\medbreak

\noindent\textbf{Step 1:} Estimates for the shell and the fluid with vanishing initial data. Let $(\mathfrak{u},\mathfrak{p},\eta)\in\mathbb{X}^p_T$ be a solution to \eqref{eq:InitialConfigFixed} with $\mathfrak{u}(0)=0$, $\eta(0)=\partial_t\eta(0)=0$. Take $\delta>0$ sufficiently small so that
\begin{align*}
    \delta<\min\big\{(n-1)/p,2n/p-1,n/p-1/2,\alpha+(n-1)/p-1,1\big\}.
\end{align*}
By Proposition~\ref{prop:TraceThmMultiplierBoundary}, the traces of the coefficients belong to $\B^{(n-1)/p}_{p,1}(\partial\Omega^\ast)$. Since
\begin{align*}
    \B^{(n-1)/p}_{p,1}(\partial\Omega^\ast)\cdot\B^{(n-1)/p-\delta}_{p,1}(\partial\Omega^\ast)\hookrightarrow\B^{(n-1)/p-\delta}_{p,1}(\partial\Omega^\ast)\hookrightarrow\B^{(n-1)/p-1}_{p,1}(\partial\Omega^\ast),
\end{align*}
by Lemma~\ref{lem:InitialConfigShell},
\begin{align}
    &\lVert \eta\rVert_{\W^{2,1}(0,T;\B^{(n-1)/p-1}_{p,1}(\partial\Omega^\ast))}+\lVert \eta\rVert_{\L^1(0,T;\D^{(n-1)/p-1}_{p,1}(\Delta_{\partial\Omega^\ast}^2))}+\lVert\partial_t\eta\rVert_{\L^1(0,T;\B^{(n-1)/p+1}_{p,1}(\partial\Omega^\ast))}\nonumber\\
    &\lesssim_{p,n,\Omega^\ast,\eta_0}\lVert\Gamma\rVert_{\L^1(0,T;\B^{(n-1)/p-1}_{p,1}(\partial\Omega^\ast))}+\lVert\mathfrak{u}\rVert_{\L^1(0,T;\B^{n/p+1-\delta}_{p,1}(\Omega^\ast))}+\lVert\mathfrak{p}\rVert_{\L^1(0,T;\B^{n/p-\delta}_{p,1}(\Omega^\ast))}.\label{eq:InitialConfigShellLow}
\end{align}
On the other hand, for any $\ww\in\W^{1,1}(0,T;\B^{n/p-1}_{p,1}(\Omega^\ast))\cap\L^1(0,T;\B^{n/p+1}_{p,1}(\Omega^\ast))$ with $\ww(0)=0$, by interpolation and H\"older's inequality,
\begin{align}
    \lVert\ww\rVert_{\L^1(0,T;\B^{n/p+1-\delta}_{p,1}(\Omega^\ast))}
    &\lesssim_{p,n,\Omega^\ast}T^{\delta/2}\lVert\partial_t\ww\rVert_{\L^1(0,T;\B^{n/p-1}_{p,1}(\Omega^\ast))}^{\delta/2}\lVert\ww\rVert_{\L^1(0,T;\B^{n/p+1}_{p,1}(\Omega^\ast))}^{1-\delta/2}.\label{eq:InitialConfigSmallTime}
\end{align}

We now apply Theorem~\ref{thm:MaxRegL1FullFSI} to $(\ww,q,0)$, for $(\ww,q)\in\EE^p_T$ with $\ww(0)=0$. The right-hand sides are respectively
\begin{align*}
    \partial_t\ww-\Delta\ww+\nabla q,\qquad \div\ww,\qquad\hh:=\ww|_{\partial\Omega^\ast},\qquad\nn^\top\TT(\ww,q)|_{\partial\Omega^\ast}\nn.
\end{align*}
We assume $\hh\in\W^{1,1}(0,T;\B^{(n-1)/p-1}_{p,1}(\partial\Omega^\ast))$ with $\hh(0)=0$. The compatibility condition follows by Green's formula, since the time derivative of the divergence extended by zero acts on $\varphi$ as
\begin{align*}
    -\langle\partial_t\ww,\nabla\varphi\rangle_{\Omega^\ast}+\langle\partial_t\hh\cdot\nn,\varphi\rangle_{\partial\Omega^\ast}.
\end{align*}
The mean in Theorem~\ref{thm:MaxRegL1FullFSI} vanishes by the divergence theorem. Estimating the traction as in \eqref{eq:InitialConfigShellLow}, applying \eqref{eq:InitialConfigSmallTime} and decreasing $T_0$ if necessary, we obtain
\begin{align}
    &\lVert \ww\rVert_{\W^{1,1}(0,T;\B^{n/p-1}_{p,1}(\Omega^\ast))}+\lVert \ww\rVert_{\L^1(0,T;\B^{n/p+1}_{p,1}(\Omega^\ast))}+\lVert q\rVert_{\L^1(0,T;\B^{n/p}_{p,1}(\Omega^\ast))}\nonumber\\
    &\lesssim_{p,n,\Omega^\ast}\lVert\partial_t\ww-\Delta\ww+\nabla q\rVert_{\L^1(0,T;\B^{n/p-1}_{p,1}(\Omega^\ast))}\notag\\
    &\qquad +\lVert\div\ww\rVert_{\L^1(0,T;\B^{n/p}_{p,1}(\Omega^\ast))}+\lVert\partial_t\div\ww\rVert_{\L^1(0,T;\B^{n/p-2}_{p,1,0}(\Omega^\ast))}\nonumber\\
    &\quad+\lVert\partial_t\hh\rVert_{\L^1(0,T;\B^{(n-1)/p-1}_{p,1}(\partial\Omega^\ast))}+\lVert\hh\rVert_{\L^1(0,T;\B^{(n-1)/p+1}_{p,1}(\partial\Omega^\ast))}+\lVert q\rVert_{\L^1(0,T;\B^{n/p-\delta}_{p,1}(\Omega^\ast))}.\label{eq:InitialConfigFluid}
\end{align}

\medbreak

\noindent\textbf{Step 2:} Localization of the fluid equations. We follow the localization procedure in the proof of Theorem~\ref{thm:LFSIDomainBspq}, see also \cite[Theorem~6.2]{BreitGaudin2025}. We give the details concerning the changes of variables since we shall apply \eqref{eq:InitialConfigFluid} on $\Omega^\ast$ itself.

Let $x_j\in\partial\Omega^\ast$. Take a rotation $\mathbf{R}_j$ such that $\mathbf{R}_j\nn(x_j)=\nn_\xi(\boldsymbol{\varphi}_\xi(x_j))$. Then $(\nabla\boldsymbol{\Psi}_\xi(x_j))^{-1}\mathbf{R}_j$ preserves the tangent space at $x_j$ and the inner half-space. Conjugating this linear map, centred at $x_j$, by a flattening map with differential $\mathbf{I}_n$ at $x_j$, we obtain a local change of variables $\boldsymbol{\Phi}_j$ preserving $\Omega^\ast$ locally, with
\begin{align*}
    \boldsymbol{\Phi}_j(x_j)=x_j,\qquad \nabla\boldsymbol{\Phi}_j(x_j)=(\nabla\boldsymbol{\Psi}_\xi(x_j))^{-1}\mathbf{R}_j.
\end{align*}
One may take the flattening map given by subtraction of the local boundary graph in tangent coordinates. Both the map and its inverse are locally of class $\C^{2,\alpha}$, with boundary changes of coordinates of the same regularity. In the interior we simply take the corresponding affine map. Set
\begin{align*}
    \boldsymbol{\Psi}_j:=\mathbf{R}_j^\top\boldsymbol{\Psi}_\xi\circ\boldsymbol{\Phi}_j,\quad
    J_j:=\det(\nabla\boldsymbol{\Psi}_j),\quad
    \mathbf{B}_j:=J_j(\nabla\boldsymbol{\Psi}_j)^{-1},\quad
    \mathbf{A}_j:=\mathbf{B}_j(\nabla\boldsymbol{\Psi}_j)^{-\top}.
\end{align*}
Since $\nabla\boldsymbol{\Psi}_j(x_j)=\mathbf{I}_n$, for any $\varepsilon>0$, up to shrinking the neighbourhoods, the differences $J_j-1$, $\mathbf{B}_j-\mathbf{I}_n$ and $\mathbf{A}_j-\mathbf{I}_n$ admit extensions with
\begin{align}\label{eq:InitialConfigSmallCoefficients}
    \lVert J_j-1\rVert_{\B^{n/p}_{p,1}(\Omega^\ast)}+\lVert\mathbf{B}_j-\mathbf{I}_n\rVert_{\B^{n/p}_{p,1}(\Omega^\ast)}
    +\lVert\mathbf{A}_j-\mathbf{I}_n\rVert_{\B^{n/p}_{p,1}(\Omega^\ast)}\leqslant\varepsilon.
\end{align}
Indeed, for $b\in\B^{n/p}_{p,1}(\RR^n)$ and $\chi\in\Ccinfty(\RR^n)$ equal to $1$ near $0$, one has
\begin{align*}
    \lVert\chi((\cdot-x_j)/\rho)(b-b(x_j))\rVert_{\B^{n/p}_{p,1}(\RR^n)}\xrightarrow[\rho\longrightarrow0]{}0.
\end{align*}
This follows as in Proposition~\ref{prop:SmallMultiplierdomainAlgebras}, first for smooth functions by scaling, then by density, since the $\B^{n/p}_{p,1}(\RR^n)$-norms of the cut-offs are uniformly bounded for $\rho\leqslant1$. We apply this observation after extension to the entries of $\nabla\boldsymbol{\Psi}_j$, then use the algebra property. Since $2+(n-1)/p+\alpha>1+n/p$, the Jacobian matrices and their inverses belong locally to $\B^{n/p}_{p,1}(\RR^n)$. We may thus argue as in the proof of Lemma~\ref{lem:CompositionHanzawa}.

Let $(\chi_j)_{j\in\llb1,N\rrb}$ be a partition of unity subordinated to a finite covering by the preceding neighbourhoods in the original coordinates, with supports contained in the images of the corresponding charts. We set, extending by zero outside each chart in $\Omega^\ast$,
\begin{align*}
    \mathfrak{u}_j:=\mathbf{R}_j^\top(\chi_j\mathfrak{u})\circ\boldsymbol{\Phi}_j,\quad
    \mathfrak{p}_j:=(\chi_j\mathfrak{p})\circ\boldsymbol{\Phi}_j,\quad
    \hh_j:=\mathbf{R}_j^\top(\chi_j\partial_t\eta\nn)\circ\boldsymbol{\Phi}_j|_{\partial\Omega^\ast}.
\end{align*}
For the interior neighbourhoods $\hh_j=0$. Writing $J_{\boldsymbol{\Phi}_j}=\det(\nabla\boldsymbol{\Phi}_j)$, by the Piola transformation,
\begin{align*}
    \partial_t\mathfrak{u}_j-\Delta\mathfrak{u}_j+\nabla\mathfrak{p}_j
    &=\FF_j+(1-J_j)\partial_t\mathfrak{u}_j+\div(\nabla\mathfrak{u}_j(\mathbf{A}_j-\mathbf{I}_n))+(\mathbf{I}_n-\mathbf{B}_j^\top)\nabla\mathfrak{p}_j,\\
    \div\mathfrak{u}_j&=G_j+\div((\mathbf{I}_n-\mathbf{B}_j)\mathfrak{u}_j),
\end{align*}
where
\begin{align*}
    \FF_j&=J_{\boldsymbol{\Phi}_j}\mathbf{R}_j^\top\big[\chi_j\FF-\nabla\mathfrak{u}\mathbf{A}_\xi\nabla\chi_j-\div((\mathfrak{u}\otimes\nabla\chi_j)\mathbf{A}_\xi)+\mathfrak{p}\mathbf{B}_\xi^\top\nabla\chi_j\big]\circ\boldsymbol{\Phi}_j,\\
    G_j&=J_{\boldsymbol{\Phi}_j}\big[\chi_j G+\nabla\chi_j\cdot\mathbf{B}_\xi\mathfrak{u}\big]\circ\boldsymbol{\Phi}_j.
\end{align*}
For almost every $t\in(0,T)$, by the product laws used in the proof of Proposition~\ref{prop:nonlinearLispchitzBounds}, we have
\begin{align*}
    &\lVert\FF_j(t)\rVert_{\B^{n/p-1}_{p,1}(\Omega^\ast)}\!+\lVert G_j(t)\rVert_{\B^{n/p}_{p,1}(\Omega^\ast)}\\
    &\qquad \lesssim_{p,n,\Omega^\ast,\eta_0,\varepsilon}\lVert\FF(t)\rVert_{\B^{n/p-1}_{p,1}(\Omega^\ast)}\!+\lVert G(t)\rVert_{\B^{n/p}_{p,1}(\Omega^\ast)}\!+\lVert\mathfrak{u}(t)\rVert_{\B^{n/p}_{p,1}(\Omega^\ast)}\!+\lVert\mathfrak{p}(t)\rVert_{\B^{n/p-1}_{p,1}(\Omega^\ast)},\\
    &\lVert\partial_tG_j(t)\rVert_{\B^{n/p-2}_{p,1,0}(\Omega^\ast)}\lesssim_{p,n,\Omega^\ast,\eta_0,\varepsilon}\lVert\partial_tG(t)\rVert_{\B^{n/p-2}_{p,1,0}(\Omega^\ast)}+\lVert\partial_t\mathfrak{u}(t)\rVert_{\B^{n/p-1-\delta}_{p,1}(\Omega^\ast)},\\
    &\lVert\partial_t\hh_j(t)\rVert_{\B^{(n-1)/p-1}_{p,1}(\partial\Omega^\ast)}+\lVert\hh_j(t)\rVert_{\B^{(n-1)/p+1}_{p,1}(\partial\Omega^\ast)}\\
    &\qquad \lesssim_{p,n,\Omega^\ast,\eta_0,\varepsilon}\lVert\partial_t^2\eta(t)\rVert_{\B^{(n-1)/p-1}_{p,1}(\partial\Omega^\ast)}+\lVert\partial_t\eta(t)\rVert_{\B^{(n-1)/p+1}_{p,1}(\partial\Omega^\ast)}.
\end{align*}
For the second estimate, we used duality for the first summand in $G_j$ and the boundedness of the zero extension at index $n/p-1-\delta>-1+1/p$ for the second one. Moreover, by \eqref{eq:InitialConfigSmallCoefficients},
\begin{align*}
    &\lVert(1-J_j)\partial_t\mathfrak{u}_j(t)\rVert_{\B^{n/p-1}_{p,1}(\Omega^\ast)}+\lVert\div(\nabla\mathfrak{u}_j(\mathbf{A}_j-\mathbf{I}_n))(t)\rVert_{\B^{n/p-1}_{p,1}(\Omega^\ast)}+\lVert(\mathbf{I}_n-\mathbf{B}_j^\top)\nabla\mathfrak{p}_j(t)\rVert_{\B^{n/p-1}_{p,1}(\Omega^\ast)}\\
    &\quad+\lVert\div((\mathbf{I}_n-\mathbf{B}_j)\mathfrak{u}_j)(t)\rVert_{\B^{n/p}_{p,1}(\Omega^\ast)}\\
    &\qquad \lesssim_{p,n,\Omega^\ast}\varepsilon\big[\lVert\partial_t\mathfrak{u}_j(t)\rVert_{\B^{n/p-1}_{p,1}(\Omega^\ast)}+\lVert\mathfrak{u}_j(t)\rVert_{\B^{n/p+1}_{p,1}(\Omega^\ast)}+\lVert\mathfrak{p}_j(t)\rVert_{\B^{n/p}_{p,1}(\Omega^\ast)}\big].
\end{align*}
For the last term we used $\div((\mathbf{I}_n-\mathbf{B}_j)\mathfrak{u}_j)=(\mathbf{I}_n-\mathbf{B}_j^\top):\nabla\mathfrak{u}_j$ on the support of $\mathfrak{u}_j$.

It remains to estimate the time derivative of the latter term in the supported space. As in the proof of \eqref{eq: Estimate partial_t g Lipschitz Factorized Decay}, for all $\varphi\in\Ccinfty(\RR^n)$,
\begin{align*}
    &\langle\partial_t\div((\mathbf{I}_n-\mathbf{B}_j)\mathfrak{u}_j),\varphi\rangle_{\Omega^\ast}
    =-\langle(\mathbf{I}_n-\mathbf{B}_j)\partial_t\mathfrak{u}_j,\nabla\varphi\rangle_{\Omega^\ast}\\
    &\qquad+\langle\nn\cdot\partial_t\hh_j,\varphi\rangle_{\partial\Omega^\ast}
    -\langle a_\xi\partial_t^2\eta,\chi_j(\varphi\circ\boldsymbol{\Phi}_j^{-1})\rangle_{\partial\Omega^\ast}.
\end{align*}
Indeed, the last bracket follows by transforming the flux of $\mathbf{B}_j\mathfrak{u}_j$ back to the original chart before differentiating in time. By \eqref{eq:InitialConfigMinor} and the trace estimate $\B^{2-n/p}_{p',\infty}(\Omega^\ast)\longrightarrow\B^{1-(n-1)/p}_{p',\infty}(\partial\Omega^\ast)$, this gives
\begin{align*}
    \lVert\partial_t\div((\mathbf{I}_n-\mathbf{B}_j)\mathfrak{u}_j)(t)\rVert_{\B^{n/p-2}_{p,1,0}(\Omega^\ast)}
    &\leqslant C\varepsilon\lVert\partial_t\mathfrak{u}_j(t)\rVert_{\B^{n/p-1}_{p,1}(\Omega^\ast)}+C_\varepsilon\lVert\partial_t^2\eta(t)\rVert_{\B^{(n-1)/p-1}_{p,1}(\partial\Omega^\ast)}.
\end{align*}
Applying \eqref{eq:InitialConfigFluid} to $(\mathfrak{u}_j,\mathfrak{p}_j)$, we first take $\varepsilon$ small enough to absorb the terms involving the localized unknowns, then sum over $j$. By \eqref{eq:InitialConfigShellLow} and \eqref{eq:InitialConfigSmallTime}, taking $T_0$ smaller if necessary, we obtain
\begin{align}
    &\lVert \mathfrak{u}\rVert_{\W^{1,1}(0,T;\B^{n/p-1}_{p,1}(\Omega^\ast))}+\lVert \mathfrak{u}\rVert_{\L^1(0,T;\B^{n/p+1}_{p,1}(\Omega^\ast))}+\lVert \mathfrak{p}\rVert_{\L^1(0,T;\B^{n/p}_{p,1}(\Omega^\ast))}+\lVert \eta\rVert_{\W^{2,1}(0,T;\B^{(n-1)/p-1}_{p,1}(\partial\Omega^\ast))}\nonumber\\
    &\quad+\lVert \eta\rVert_{\L^1(0,T;\D^{(n-1)/p-1}_{p,1}(\Delta_{\partial\Omega^\ast}^2))}\lesssim_{p,n,\Omega^\ast,\eta_0}\lVert\FF\rVert_{\L^1(0,T;\B^{n/p-1}_{p,1}(\Omega^\ast))}+\lVert G\rVert_{\L^1(0,T;\B^{n/p}_{p,1}(\Omega^\ast))}\nonumber\\
    &\quad+\lVert\partial_tG\rVert_{\L^1(0,T;\B^{n/p-2}_{p,1,0}(\Omega^\ast))}+\lVert\Gamma\rVert_{\L^1(0,T;\B^{(n-1)/p-1}_{p,1}(\partial\Omega^\ast))}\notag\\
    &\qquad +\lVert\partial_t\mathfrak{u}\rVert_{\L^1(0,T;\B^{n/p-1-\delta}_{p,1}(\Omega^\ast))}+\lVert\mathfrak{p}\rVert_{\L^1(0,T;\B^{n/p-\delta}_{p,1}(\Omega^\ast))}.\label{eq:InitialConfigLow}
\end{align}

\medbreak

\noindent\textbf{Step 3:} Estimate on the pressure and the time derivative of the velocity. We claim that, for all $\varepsilon>0$, there exists $C_\varepsilon>0$ such that, for almost every $t\in(0,T)$,
\begin{align}
    &\lVert\partial_t\mathfrak{u}(t)\rVert_{\B^{n/p-1-\delta}_{p,1}(\Omega^\ast)}+\lVert\mathfrak{p}(t)\rVert_{\B^{n/p-\delta}_{p,1}(\Omega^\ast)}\notag\\
    &\qquad \leqslant\varepsilon\Big[\lVert\partial_t\mathfrak{u}(t)\rVert_{\B^{n/p-1}_{p,1}(\Omega^\ast)}+\lVert\mathfrak{u}(t)\rVert_{\B^{n/p+1}_{p,1}(\Omega^\ast)}+\lVert\mathfrak{p}(t)\rVert_{\B^{n/p}_{p,1}(\Omega^\ast)}\label{eq:InitialConfigCompact}\\
    &+\lVert\partial_t^2\eta(t)\rVert_{\B^{(n-1)/p-1}_{p,1}(\partial\Omega^\ast)}+\lVert\partial_t\eta(t)\rVert_{\B^{(n-1)/p+1}_{p,1}(\partial\Omega^\ast)}+\lVert\eta(t)\rVert_{\D^{(n-1)/p-1}_{p,1}(\Delta_{\partial\Omega^\ast}^2)}\Big]\notag\\
    &\qquad +C_\varepsilon\Big[\lVert\FF(t)\rVert_{\B^{n/p-1}_{p,1}(\Omega^\ast)}\nonumber\\
    &+\lVert\partial_tG(t)\rVert_{\B^{n/p-2}_{p,1,0}(\Omega^\ast)}+\lVert\Gamma(t)\rVert_{\B^{(n-1)/p-1}_{p,1}(\partial\Omega^\ast)}+\lVert\mathfrak{u}(t)\rVert_{\B^{n/p-1}_{p,1}(\Omega^\ast)}\notag\\
    &\qquad +\lVert\partial_t\eta(t)\rVert_{\B^{(n-1)/p-1}_{p,1}(\partial\Omega^\ast)}+\lVert\eta(t)\rVert_{\B^{(n-1)/p-1}_{p,1}(\partial\Omega^\ast)}\Big].\nonumber
\end{align}
We argue by contradiction. Otherwise, keeping $\varepsilon>0$ fixed and taking $C_\varepsilon=k$, we obtain, after normalization, a sequence of values of the unknowns and their time derivatives for which the left-hand side is equal to $1$, the first bracket is bounded by $1/\varepsilon$ and the second one tends to zero. We may even take $\xi_k=\theta_k\eta_0$, $\theta_k\to\theta\in[0,1]$, since by Corollary~\ref{cor:RegularizedHanzawaBesovsp1} the coefficients converge in $\B^{n/p}_{p,1}(\Omega^\ast)$ and $a_{\xi_k}\to a_\xi$ in $\B^{(n-1)/p+\alpha}_{p,1}(\partial\Omega^\ast)$.

By compactness of the embeddings, up to extracting a subsequence,
\begin{align*}
    &\partial_t\mathfrak{u}_k\longrightarrow\mathfrak{w}\quad\text{in }\B^{n/p-1-\delta}_{p,1}(\Omega^\ast),\\
    &\mathfrak{p}_k\longrightarrow\mathfrak{q}\quad\text{in }\B^{n/p-\delta}_{p,1}(\Omega^\ast),\\
    &\partial_t^2\eta_k\longrightarrow\zeta\quad\text{in }\B^{(n-1)/p-1-\delta}_{p,1}(\partial\Omega^\ast).
\end{align*}
On the other hand, by interpolation, $\mathfrak{u}_k\to0$ in $\B^{n/p+1-\delta}_{p,1}(\Omega^\ast)$ \newline
and $\partial_t\eta_k\to0$ in $\B^{(n-1)/p+1-\delta}_{p,1}(\partial\Omega^\ast)$. Also $\Delta_{\partial\Omega^\ast}^2\eta_k\to0$ when tested against elements of the domain of the adjoint, since $\eta_k\to0$ in $\B^{(n-1)/p-1}_{p,1}(\partial\Omega^\ast)$. Equivalently, applying $(\I-\Delta_{\partial\Omega^\ast})^{-2}$ to the shell equation, one uses the boundedness of $\Delta_{\partial\Omega^\ast}^2(\I-\Delta_{\partial\Omega^\ast})^{-2}$ on $\B^{(n-1)/p-1}_{p,1}(\partial\Omega^\ast)$ and injectivity of the resolvent on $\B^{(n-1)/p-1-\delta}_{p,1}(\partial\Omega^\ast)$. Thus, passing to the limit in the first and last equations of \eqref{eq:InitialConfigFixed}, we have
\begin{align*}
    J_\xi\mathfrak{w}+\mathbf{B}_\xi^\top\nabla\mathfrak{q}=0,\qquad
    \zeta-a_\xi\mathfrak{q}|_{\partial\Omega^\ast}=0.
\end{align*}
Moreover, for all $\varphi\in\C^\infty(\overline{\Omega^\ast})$,
\begin{align*}
    \langle\partial_tG_k,\varphi\rangle_{\Omega^\ast}
    =-\langle\mathbf{B}_{\xi_k}\partial_t\mathfrak{u}_k,\nabla\varphi\rangle_{\Omega^\ast}
    +\langle a_{\xi_k}\partial_t^2\eta_k,\varphi\rangle_{\partial\Omega^\ast}.
\end{align*}
Passing to the limit, recalling that $J_\xi^{-1}\mathbf{B}_\xi\mathbf{B}_\xi^\top=\mathbf{A}_\xi$, it follows that
\begin{align}\label{eq:InitialConfigRobin}
    \langle\mathbf{A}_\xi\nabla\mathfrak{q},\nabla\varphi\rangle_{\Omega^\ast}
    +\langle a_\xi^2\mathfrak{q},\varphi\rangle_{\partial\Omega^\ast}=0.
\end{align}
We point out that the square of $a_\xi$ comes from the two boundary terms, respectively in the shell equation and in the time derivative of the divergence.

Set $q=\mathfrak{q}\circ\boldsymbol{\Psi}_\xi^{-1}$. By the change of variables in \eqref{eq:InitialConfigRobin}, $q$ is a weak solution to
\begin{align*}
    \left\{\begin{array}{rlc}
        -\Delta q&=0&\text{ in }\Omega_\xi,\\
        \partial_{\nn_\xi}q+q|_{\partial\Omega_\xi}
        &=\big[1-(a_\xi^2/j_\xi)\circ\boldsymbol{\varphi}_\xi^{-1}\big]q|_{\partial\Omega_\xi}&\text{ on }\partial\Omega_\xi.
    \end{array}\right.
\end{align*}
Indeed, one may take $\varphi=\psi\circ\boldsymbol{\Psi}_\xi$ for $\psi\in\Ccinfty(\RR^n)$ by approximation, since $2-n/p+\delta<1+n/p$ and $\nabla\boldsymbol{\Psi}_\xi\in\B^{n/p}_{p,1}(\Omega^\ast)$. Let us check that $q\in\H^{1,2}(\Omega_\xi)$. By $n/p-\delta>1/2$, for $p\geqslant2$ we may take $1/2<\sigma<\min(1,n/p-\delta)$. Hence, by the Besov embeddings on the bounded reference domain and the bi-Lipschitz change of variables, $q\in\H^{\sigma,2}(\Omega_\xi)$. For $p<2$, necessarily $n=2$, and the same assertion follows taking $1/2<\sigma<1-\delta$, decreasing $\delta$ if necessary.

By Corollary~\ref{cor:RegularizedHanzawaBesovsp1}, $\partial\Omega_\xi$ has $\B^{1+(n-1)/p}_{p,1}(\partial\Omega_\xi)$-regularity. Indeed, the differentials of the boundary parametrizations belong to the algebra $\B^{(n-1)/p}_{p,1}(\partial\Omega^\ast)$, and the same holds in graph coordinates by the inverse matrix formula and bi-Lipschitz composition at index $(n-1)/p\in(0,1)$. By Propositions~\ref{prop:SmallMultiplierdomainAlgebras} and~\ref{prop:embeddingmultipliers}, decreasing the multiplier index to any $0<\beta<(n-1)/p$, we may apply Corollary~\ref{cor:PoissonRobinPb}. Since the right-hand side of the boundary condition belongs to $\L^2(\partial\Omega_\xi)$, the Corollary~\ref{cor:PoissonRobinPb} with $p=2$ at index zero provides an energy solution. By uniqueness at index $\sigma-1\in(-1/2,0)$, it coincides with $q$. Testing against $q$, we obtain
\begin{align*}
    \int_{\Omega_\xi}|\nabla q|^2\,\d x+\int_{\partial\Omega^\ast}a_\xi^2|q\circ\boldsymbol{\varphi}_\xi|^2\,\d\sigma=0.
\end{align*}
Hence $\mathfrak{q}=0$ and $\mathfrak{w}=0$, contradicting the normalization. This proves \eqref{eq:InitialConfigCompact}.

\medbreak

\noindent\textbf{Step 4:} Solvability for vanishing initial data. Since the initial traces vanish and $T\leqslant1$,
\begin{align*}
    &\lVert\mathfrak{u}\rVert_{\L^1(0,T;\B^{n/p-1}_{p,1}(\Omega^\ast))}+\lVert\partial_t\eta\rVert_{\L^1(0,T;\B^{(n-1)/p-1}_{p,1}(\partial\Omega^\ast))}+\lVert\eta\rVert_{\L^1(0,T;\B^{(n-1)/p-1}_{p,1}(\partial\Omega^\ast))}\\
    &\qquad\lesssim T\big[\lVert\partial_t\mathfrak{u}\rVert_{\L^1(0,T;\B^{n/p-1}_{p,1}(\Omega^\ast))}+\lVert\partial_t^2\eta\rVert_{\L^1(0,T;\B^{(n-1)/p-1}_{p,1}(\partial\Omega^\ast))}\big].
\end{align*}
Integrating \eqref{eq:InitialConfigCompact} over $(0,T)$, using $\partial_t\eta=\mathfrak{u}|_{\partial\Omega^\ast}\cdot\nn$ and \eqref{eq:InitialConfigLow}, the contribution of the unknowns is bounded by $C(\varepsilon+C_\varepsilon T)$ times the left-hand side of \eqref{eq:InitialConfigZero}. Taking first $\varepsilon>0$ small enough, then $T_0>0$ so that $C(\varepsilon+C_\varepsilon T_0)<1/2$, we obtain
\begin{align}
    &\lVert \mathfrak{u}\rVert_{\W^{1,1}(0,T;\B^{n/p-1}_{p,1}(\Omega^\ast))}+\lVert \mathfrak{u}\rVert_{\L^1(0,T;\B^{n/p+1}_{p,1}(\Omega^\ast))}+\lVert \mathfrak{p}\rVert_{\L^1(0,T;\B^{n/p}_{p,1}(\Omega^\ast))}\nonumber\\
    &\quad+\lVert \eta\rVert_{\W^{2,1}(0,T;\B^{(n-1)/p-1}_{p,1}(\partial\Omega^\ast))}+\lVert \eta\rVert_{\L^1(0,T;\D^{(n-1)/p-1}_{p,1}(\Delta_{\partial\Omega^\ast}^2))}\lesssim_{p,n,\Omega^\ast,\eta_0}\lVert\FF\rVert_{\L^1(0,T;\B^{n/p-1}_{p,1}(\Omega^\ast))}\nonumber\\
    &\quad+\lVert G\rVert_{\L^1(0,T;\B^{n/p}_{p,1}(\Omega^\ast))}+\lVert\partial_tG\rVert_{\L^1(0,T;\B^{n/p-2}_{p,1,0}(\Omega^\ast))}+\lVert\Gamma\rVert_{\L^1(0,T;\B^{(n-1)/p-1}_{p,1}(\partial\Omega^\ast))}.\label{eq:InitialConfigZero}
\end{align}
This estimate is uniform with respect to $\theta\in[0,1]$. Indeed, for each fixed $\theta$, the same charts and rotations in Step 2 still satisfy \eqref{eq:InitialConfigSmallCoefficients} with $2\varepsilon$ in a neighbourhood of $\theta$, by Corollary~\ref{cor:RegularizedHanzawaBesovsp1}. It suffices to take a finite subcover of $[0,1]$. The uniformity in Step 3 was already accounted for.

We apply the method of continuity on the closed subspace of $\mathbb{X}^p_T$ given by
\begin{align*}
    \mathfrak{u}|_{\partial\Omega^\ast}=\partial_t\eta\nn,\qquad \mathfrak{u}(0)=0,\qquad \eta(0)=\partial_t\eta(0)=0.
\end{align*}
The target space is the product of the data spaces in Theorem~\ref{thm:MaxRegL1FullFSI} on $\Omega^\ast$ for $(\FF,G,\Gamma)$ with $G(0)=0$. By Corollary~\ref{cor:RegularizedHanzawaBesovsp1} and the product estimates in Proposition~\ref{prop:nonlinearLispchitzBounds}, the operators given by the first, second and last left-hand sides of \eqref{eq:InitialConfigFixed} depend continuously on $\theta$ in the operator norm. For the second one, this follows more precisely from
\begin{align*}
    \langle\div(\mathbf{B}_\xi\mathfrak{u}),\varphi\rangle_{\Omega^\ast}
    =-\langle\mathbf{B}_\xi\mathfrak{u},\nabla\varphi\rangle_{\Omega^\ast}+\langle a_\xi\partial_t\eta,\varphi\rangle_{\partial\Omega^\ast}
\end{align*}
and the same identity differentiated in time. In particular, the initial trace of the divergence vanishes for all $\theta$. At $\theta=0$ the operator is an isomorphism by Theorem~\ref{thm:MaxRegL1FullFSI} with $\hh=0$. Hence, by \eqref{eq:InitialConfigZero}, the same holds at $\theta=1$.

\medbreak

\noindent\textbf{Step 5:} Non-vanishing initial data. We now take $\xi=\eta_0$. As in \eqref{eq:Auxiliarry system FSI for GWP}, for $\varphi\in\C^\infty(\overline{\Omega^\ast})$, set
\begin{align*}
    \langle g_0,\varphi\rangle_{\Omega^\ast}
    &:=-\langle\uu_0\circ\boldsymbol{\Psi}_{\eta_0},\nabla\varphi\rangle_{\Omega^\ast}+\langle\dot{\eta}_0,\varphi\rangle_{\partial\Omega^\ast}.
\end{align*}
By duality and Proposition~\ref{prop:TraceThmMultiplierBoundary},
\begin{align*}
    \lVert g_0\rVert_{\B^{n/p-2}_{p,1,0}(\Omega^\ast)}
    \lesssim_{p,n,\Omega^\ast,\eta_0}\lVert\uu_0\rVert_{\B^{n/p-1}_{p,1}(\Omega_{\eta_0})}+\lVert\dot{\eta}_0\rVert_{\B^{(n-1)/p-1}_{p,1}(\partial\Omega^\ast)}.
\end{align*}
Let $\underline{\boldsymbol{V}}_0=(\mathfrak{v}^0,\mathfrak{r}^0,\zeta^0)$ be the solution of \eqref{eq:Auxiliarry system FSI for GWP} with prescribed divergence $e^{t\Delta_{\mathcal{R}}}g_0$. Notice that $g_0$ is chosen for the compatibility condition in Theorem~\ref{thm:MaxRegL1FullFSI} on $\Omega^\ast$, whereas $G(0)$ is prescribed by \eqref{eq:InitialConfigCompatibility}. By Proposition~\ref{prop:RobinHeatL1MaxReg} and Theorem~\ref{thm:MaxRegL1FullFSI}, since $T\leqslant1$,
\begin{align}
    &\lVert \mathfrak{v}^0\rVert_{\W^{1,1}(0,T;\B^{n/p-1}_{p,1}(\Omega^\ast))}+\lVert \mathfrak{v}^0\rVert_{\L^1(0,T;\B^{n/p+1}_{p,1}(\Omega^\ast))}\notag\\
    &\qquad +\lVert \mathfrak{r}^0\rVert_{\L^1(0,T;\B^{n/p}_{p,1}(\Omega^\ast))}+\lVert \zeta^0\rVert_{\W^{2,1}(0,T;\B^{(n-1)/p-1}_{p,1}(\partial\Omega^\ast))}\nonumber\\
    &\quad+\lVert \zeta^0\rVert_{\L^1(0,T;\D^{(n-1)/p-1}_{p,1}(\Delta_{\partial\Omega^\ast}^2))}\notag\\
    &\qquad \lesssim_{p,n,\Omega^\ast,\eta_0}\lVert\uu_0\rVert_{\B^{n/p-1}_{p,1}(\Omega_{\eta_0})}+\lVert\eta_0\rVert_{\B^{(n-1)/p+1}_{p,1}(\partial\Omega^\ast)}+\lVert\dot{\eta}_0\rVert_{\B^{(n-1)/p-1}_{p,1}(\partial\Omega^\ast)}.\label{eq:InitialConfigLift}
\end{align}
Indeed, the mean is estimated by integrating the prescribed divergence as in the proof of Lemma~\ref{lemma:InitialProfileGWP}. Writing
\begin{align*}
    (\mathfrak{u},\mathfrak{p},\eta)=\underline{\boldsymbol{V}}_0+(\mathfrak{w},\mathfrak{q},\boldsymbol{\xi}),
\end{align*}
the latter triple solves \eqref{eq:InitialConfigFixed} with vanishing initial data and right-hand sides
\begin{align*}
    \widetilde{\FF}&=\FF+(1-J_{\eta_0})\partial_t\mathfrak{v}^0+\div(\nabla\mathfrak{v}^0(\mathbf{A}_{\eta_0}-\mathbf{I}_n))+(\mathbf{I}_n-\mathbf{B}_{\eta_0}^\top)\nabla\mathfrak{r}^0,\\
    \widetilde G&=G-\div(\mathbf{B}_{\eta_0}\mathfrak{v}^0),\\
    \widetilde\Gamma&=\Gamma+\nn^\top\TT(\mathfrak{v}^0,\mathfrak{r}^0)|_{\partial\Omega^\ast}\nn-\nn^\top\TT_{\eta_0}(\mathfrak{v}^0,\mathfrak{r}^0)|_{\partial\Omega^\ast}\mathbf{B}_{\eta_0}^\top\nn.
\end{align*}
In particular, by \eqref{eq:InitialConfigCompatibility} and the Piola transformation,
\begin{align*}
    \langle\widetilde G(0),\varphi\rangle_{\Omega^\ast}
    =\langle G(0),\varphi\rangle_{\Omega^\ast}
    +\langle\mathbf{B}_{\eta_0}(\uu_0\circ\boldsymbol{\Psi}_{\eta_0}),\nabla\varphi\rangle_{\Omega^\ast}
    -\langle a_{\eta_0}\dot{\eta}_0,\varphi\rangle_{\partial\Omega^\ast}=0.
\end{align*}
By the same product and trace estimates as in Steps 1 and 2, recalling that the coefficients are independent of time,
\begin{align*}
    &\lVert\widetilde{\FF}-\FF\rVert_{\L^1(0,T;\B^{n/p-1}_{p,1}(\Omega^\ast))}+\lVert\widetilde\Gamma-\Gamma\rVert_{\L^1(0,T;\B^{(n-1)/p-1}_{p,1}(\partial\Omega^\ast))}+\lVert\widetilde G-G\rVert_{\L^1(0,T;\B^{n/p}_{p,1}(\Omega^\ast))}\\
    &\quad+\lVert\partial_t(\widetilde G-G)\rVert_{\L^1(0,T;\B^{n/p-2}_{p,1,0}(\Omega^\ast))}\lesssim_{p,n,\Omega^\ast,\eta_0}\lVert \mathfrak{v}^0\rVert_{\W^{1,1}(0,T;\B^{n/p-1}_{p,1}(\Omega^\ast))}+\lVert \mathfrak{v}^0\rVert_{\L^1(0,T;\B^{n/p+1}_{p,1}(\Omega^\ast))}\\
    &\quad+\lVert \mathfrak{r}^0\rVert_{\L^1(0,T;\B^{n/p}_{p,1}(\Omega^\ast))}+\lVert \zeta^0\rVert_{\W^{2,1}(0,T;\B^{(n-1)/p-1}_{p,1}(\partial\Omega^\ast))}+\lVert \zeta^0\rVert_{\L^1(0,T;\D^{(n-1)/p-1}_{p,1}(\Delta_{\partial\Omega^\ast}^2))}.
\end{align*}
Applying Step 4 to $(\widetilde{\FF},\widetilde G,\widetilde\Gamma)$ and taking advantage of \eqref{eq:InitialConfigLift}, we obtain existence and \eqref{eq:InitialConfigMaxReg} after changing variables back to $\Omega_{\eta_0}$. Uniqueness follows directly from \eqref{eq:InitialConfigZero} by linearity.
\end{proof}

\subsubsection{Proof of existence}

Let $(\uu_0,\eta_0,\dot{\eta}_0)\in\B^{n/p-1}_{p,1}(\Omega_{\eta_0})\times\B^{(n-1)/p+1}_{p,1}(\partial\Omega^\ast)\times\B^{(n-1)/p-1}_{p,1}(\partial\Omega^\ast)$ satisfy \eqref{eq:CompCdtnMainThmIntro}, with $\eta_0$ admissible in the sense of Corollary~\ref{cor:RegularizedHanzawaBesovsp1}. We first apply Proposition~\ref{prop:InitialConfigFSI} with $\ff=0$, $g=0$ and $\Gamma=0$, since in this case \eqref{eq:InitialConfigCompatibility} is precisely \eqref{eq:CompCdtnMainThmIntro}. Coming back to $\Omega^\ast$, we denote in what follows by $\underline{\boldsymbol{V}}_0=(\mathfrak{v}^0,\mathfrak{r}^0,\zeta^0)$ the solution of \eqref{eq:InitialConfigFixed} on $(0,T_0)$, with $\xi=\eta_0$, vanishing right-hand sides and initial data $(\uu_0\circ\boldsymbol{\Psi}_{\eta_0},\eta_0,\dot{\eta}_0)$. We may assume $T_0\leqslant 1$.

For $T\in(0,T_0]$, we denote by $\widetilde{\mathbb{X}}^p_{0,T}(R)$ the closed ball of radius $R$ centered at $0$ in the closed subspace of $\mathbb{X}^p_T$ given by
\begin{align*}
    \mathfrak{v}(0)=0,\qquad \zeta(0)=\partial_t\zeta(0)=0,\qquad \mathfrak{v}|_{\partial\Omega^\ast}=\partial_t\zeta\nn\quad\text{ on }(0,T)\times\partial\Omega^\ast.
\end{align*}
Here and below we endow $\mathbb{X}^p_T$ with the norm given by the left-hand side of \eqref{eq:InitialConfigZero}. For $\boldsymbol{V}=(\mathfrak{v},\mathfrak{r},\zeta)\in\widetilde{\mathbb{X}}^p_{0,T}(R)$, we set
\begin{align*}
    (\mathfrak{u},\mathfrak{p},\eta):=\underline{\boldsymbol{V}}_0+\boldsymbol{V}.
\end{align*}
In view of \eqref{eq:bigFnonLinFSIReduc2}--\eqref{eq:bigGammanonLinFSIReduc2}, we define, whenever it makes sense, $\boldsymbol{\mathcal{S}}_0\boldsymbol{V}$ as the solution of \eqref{eq:InitialConfigFixed} with $\xi=\eta_0$, vanishing initial data and
\begin{align}
    \FF&=(J_{\eta_0}-J_\eta)\partial_t\mathfrak{u}+(\nabla\mathfrak{u})\mathbf{B}_\eta(\boldsymbol{\Psi}_{\partial_t\eta}-\mathrm{Id}-\mathfrak{u})+\div(\nabla\mathfrak{u}[\mathbf{A}_\eta-\mathbf{A}_{\eta_0}])+(\mathbf{B}_{\eta_0}^\top-\mathbf{B}_\eta^\top)\nabla\mathfrak{p},\nonumber\\
    G&=\div([\mathbf{B}_{\eta_0}-\mathbf{B}_\eta]\mathfrak{u})=(\mathbf{B}_{\eta_0}^\top-\mathbf{B}_\eta^\top):\nabla\mathfrak{u},\label{eq:LocalFrozenRHS}\\
    \Gamma&=\nn^\top\big[\TT_{\eta_0}(\mathfrak{u},\mathfrak{p})\mathbf{B}_{\eta_0}^\top-\TT_\eta(\mathfrak{u},\mathfrak{p})\mathbf{B}_\eta^\top\big]|_{\partial\Omega^\ast}\nn.\nonumber
\end{align}
The second equality for $G$ follows from the Piola identity. Notice that we have kept the whole transport term in the right-hand side of the momentum equation.

\begin{proposition}\label{prop:LocalContraction}There exist $R>0$ and $T_\ast\in(0,T_0]$ such that, for all $T\in(0,T_\ast]$, $\boldsymbol{\mathcal{S}}_0$ restricts and co-restricts as
\begin{align*}
    \boldsymbol{\mathcal{S}}_0\,:\,\widetilde{\mathbb{X}}^p_{0,T}(R)\longrightarrow\widetilde{\mathbb{X}}^p_{0,T}(R)
\end{align*}
and is a strict contraction.
\end{proposition}

\begin{proof}Let $0<R<1$. In the following, the implicit constants may depend on $p$, $n$, $\Omega^\ast$, $\eta_0$ and the parameters of the regularized Hanzawa transform, and are independent of $R$ and $T$.

\medbreak
\noindent\textbf{Step 1:} Estimates for the reference profile and the perturbation. By \eqref{eq:BesovInterpolIneq1} and \eqref{eq:BesovInterpolIneq2} applied on $(0,T_0)$, we have
\begin{align*}
    \mathfrak{v}^0\in\L^2(0,T_0;\B^{n/p}_{p,1}(\Omega^\ast)),\qquad \partial_t\zeta^0\in\L^2(0,T_0;\B^{(n-1)/p}_{p,1}(\partial\Omega^\ast)).
\end{align*}
Hence, by absolute continuity of the integral, there exists $T_\ast\in(0,T_0]$ depending on $R$, $\uu_0$, $\eta_0$ and $\dot{\eta}_0$, such that for all $T\in(0,T_\ast]$,
\begin{align}
    &\lVert\mathfrak{v}^0\rVert_{\W^{1,1}(0,T;\B^{n/p-1}_{p,1}(\Omega^\ast))}+\lVert\mathfrak{v}^0\rVert_{\L^1(0,T;\B^{n/p+1}_{p,1}(\Omega^\ast))}\notag\\
    &\,\, +\lVert\mathfrak{r}^0\rVert_{\L^1(0,T;\B^{n/p}_{p,1}(\Omega^\ast))}+\lVert\zeta^0\rVert_{\W^{2,1}(0,T;\B^{(n-1)/p-1}_{p,1}(\partial\Omega^\ast))}\nonumber\\
    &\,\,+\lVert\zeta^0\rVert_{\L^1(0,T;\D^{(n-1)/p-1}_{p,1}(\Delta_{\partial\Omega^\ast}^2))}+\lVert\mathfrak{v}^0\rVert_{\L^2(0,T;\B^{n/p}_{p,1}(\Omega^\ast))}+\lVert\partial_t\zeta^0\rVert_{\L^2(0,T;\B^{(n-1)/p}_{p,1}(\partial\Omega^\ast))}\leqslant R.\label{eq:LocalSmallProfile}
\end{align}
Let now $\boldsymbol{V}\in\widetilde{\mathbb{X}}^p_{0,T}(R)$. Since $\mathfrak{v}(0)=0$ and $\partial_t\zeta(0)=0$, we have
\begin{align*}
    &\lVert\mathfrak{v}\rVert_{\L^\infty(0,T;\B^{n/p-1}_{p,1}(\Omega^\ast))}+\lVert\partial_t\zeta\rVert_{\L^\infty(0,T;\B^{(n-1)/p-1}_{p,1}(\partial\Omega^\ast))}\\
    &\leqslant\lVert\partial_t\mathfrak{v}\rVert_{\L^1(0,T;\B^{n/p-1}_{p,1}(\Omega^\ast))}+\lVert\partial_t^2\zeta\rVert_{\L^1(0,T;\B^{(n-1)/p-1}_{p,1}(\partial\Omega^\ast))}\leqslant R.
\end{align*}
On the other hand, by the boundary condition and the trace theorem,
\begin{align}
\begin{aligned}
    \lVert\eta-\eta_0\rVert_{\L^\infty(0,T;\B^{(n-1)/p+1}_{p,1}(\partial\Omega^\ast))}
    &\leqslant\lVert\partial_t\eta\rVert_{\L^1(0,T;\B^{(n-1)/p+1}_{p,1}(\partial\Omega^\ast))}\\&
    \lesssim\lVert\mathfrak{u}\rVert_{\L^1(0,T;\B^{n/p+1}_{p,1}(\Omega^\ast))}\lesssim R.\label{eq:LocalDisplacement}
\end{aligned}
\end{align}
The same trace estimate applies to $(\mathfrak{v},\partial_t\zeta)$. Thus, interpolating in space and using \eqref{eq:LocalSmallProfile}, we obtain
\begin{align}
    \lVert\mathfrak{u}\rVert_{\L^2(0,T;\B^{n/p}_{p,1}(\Omega^\ast))}+\lVert\partial_t\eta\rVert_{\L^2(0,T;\B^{(n-1)/p}_{p,1}(\partial\Omega^\ast))}\lesssim R.\label{eq:LocalTransport}
\end{align}
Notice that \eqref{eq:LocalDisplacement} only involves the time integral of the trace of $\mathfrak{u}$. In particular, we do not need $\eta_0\in\D^{(n-1)/p-1}_{p,1}(\Delta_{\partial\Omega^\ast}^2)$.

\medbreak
\noindent\textbf{Step 2:} Estimates for the coefficients. We fix once and for all the parameters in \eqref{eq:RegularizedHanzawa} corresponding to $\eta_0$. By the linearity of the lifting, as in the proof of Corollary~\ref{cor:RegularizedHanzawaBesovsp1}, and \eqref{eq:LocalDisplacement},
\begin{align*}
    \lVert\boldsymbol{\Psi}_\eta-\boldsymbol{\Psi}_{\eta_0}\rVert_{\L^\infty(0,T;\B^{n/p+1}_{p,1}(\hat{\Omega}_L))}
    \lesssim\lVert\eta-\eta_0\rVert_{\L^\infty(0,T;\B^{(n-1)/p+1}_{p,1}(\partial\Omega^\ast))}\lesssim R.
\end{align*}
Consequently, for $R$ small enough, $\boldsymbol{\Psi}_\eta$ is bi-Lipschitz uniformly on $[0,T]$. Indeed, extending both transformations by the identity outside $\hat{\Omega}_L$, $\boldsymbol{\Psi}_\eta\circ\boldsymbol{\Psi}_{\eta_0}^{-1}-\mathrm{Id}$ has Lipschitz constant less than $1/2$. This also applies when equality holds in either of the bounds of Corollary~\ref{cor:RegularizedHanzawaBesovsp1} at $t=0$.

Let $\boldsymbol{V}_j\in\widetilde{\mathbb{X}}^p_{0,T}(R)$, $(\mathfrak{u}_j,\mathfrak{p}_j,\eta_j)=\underline{\boldsymbol{V}}_0+\boldsymbol{V}_j$, $j=1,2$. We denote by $\rho$ the left-hand side of \eqref{eq:InitialConfigZero} evaluated at $\boldsymbol{V}_1-\boldsymbol{V}_2$. Since the initial traces coincide, applying Step 1 to the difference yields
\begin{align*}
    &\lVert\eta_1-\eta_2\rVert_{\L^\infty(0,T;\B^{(n-1)/p+1}_{p,1}(\partial\Omega^\ast))}\\
    &+\lVert\mathfrak{u}_1-\mathfrak{u}_2\rVert_{\L^2(0,T;\B^{n/p}_{p,1}(\Omega^\ast))}
    +\lVert\partial_t(\eta_1-\eta_2)\rVert_{\L^2(0,T;\B^{(n-1)/p}_{p,1}(\partial\Omega^\ast))}\lesssim\rho.
\end{align*}
Thus, for $C_\eta\in\{J_\eta,\mathbf{A}_\eta,\mathbf{B}_\eta,(\nabla\boldsymbol{\Psi}_\eta)^{-1}\}$, proceeding as for \eqref{eq:DiffIntermediateEstimate}, we obtain
\begin{align}
    \lVert C_\eta-C_{\eta_0}\rVert_{\L^\infty(0,T;\B^{n/p}_{p,1}(\Omega^\ast))}\lesssim R,\qquad
    \lVert C_{\eta_1}- C_{\eta_2}\rVert_{\L^\infty(0,T;\B^{n/p}_{p,1}(\Omega^\ast))}\lesssim\rho.\label{eq:LocalCoefficients}
\end{align}
Indeed, for the inverse one just uses the Neumann series centered at $\nabla\boldsymbol{\Psi}_{\eta_0}$ in the algebra $\B^{n/p}_{p,1}(\Omega^\ast)$ and the identity $A^{-1}-B^{-1}=A^{-1}(B-A)B^{-1}$. Moreover, since $\partial_t\boldsymbol{\Psi}_\eta=\boldsymbol{\Psi}_{\partial_t\eta}-\mathrm{Id}$, by \eqref{eq: derivative B}, \eqref{eq:besovmult2} and \eqref{eq:LocalTransport},
\begin{align*}
    \lVert\partial_t\mathbf{B}_\eta\rVert_{\L^2(0,T;\B^{n/p-1}_{p,1}(\Omega^\ast))}
    &\lesssim\lVert\partial_t\boldsymbol{\Psi}_\eta\rVert_{\L^2(0,T;\B^{n/p}_{p,1}(\Omega^\ast))}
    \lesssim\lVert\partial_t\eta\rVert_{\L^2(0,T;\B^{(n-1)/p}_{p,1}(\partial\Omega^\ast))}\lesssim R,\\
    \lVert\partial_t(\mathbf{B}_{\eta_1}-\mathbf{B}_{\eta_2})\rVert_{\L^2(0,T;\B^{n/p-1}_{p,1}(\Omega^\ast))}
    &\lesssim\rho+R\rho\lesssim\rho.
\end{align*}
Finally, recalling \eqref{eq:InitialConfigMinor} and using that $\nabla_{\partial\Omega^\ast}\nn\in\B^{(n-1)/p+\alpha}_{p,1}(\partial\Omega^\ast)$, we deduce
\begin{align*}
    \lVert a_\eta-a_{\eta_0}\rVert_{\L^\infty(0,T;\B^{(n-1)/p+\alpha}_{p,1}(\partial\Omega^\ast))}
    +\lVert\partial_t a_\eta\rVert_{\L^2(0,T;\B^{(n-1)/p}_{p,1}(\partial\Omega^\ast))}&\lesssim R,\\
    \lVert a_{\eta_1}-a_{\eta_2}\rVert_{\L^\infty(0,T;\B^{(n-1)/p+\alpha}_{p,1}(\partial\Omega^\ast))}
    +\lVert\partial_t(a_{\eta_1}-a_{\eta_2})\rVert_{\L^2(0,T;\B^{(n-1)/p}_{p,1}(\partial\Omega^\ast))}&\lesssim\rho.
\end{align*}
Indeed, differentiating the polynomial in \eqref{eq:InitialConfigMinor} leaves exactly one factor $\partial_t\eta$, and $\B^{(n-1)/p}_{p,1}(\partial\Omega^\ast)$ is an algebra.

\medbreak
\noindent\textbf{Step 3:} Estimates for the right-hand sides. We follow the proof of Proposition~\ref{prop:nonlinearLispchitzBounds}, keeping the estimates prior to interpolation in time. By Cauchy--Schwarz inequality and \eqref{eq:besovmult2},
\begin{align*}
    &\lVert(\nabla\mathfrak{u})\mathbf{B}_\eta(\partial_t\boldsymbol{\Psi}_\eta-\mathfrak{u})\rVert_{\L^1(0,T;\B^{n/p-1}_{p,1}(\Omega^\ast))}\\
    &\quad \lesssim\lVert\mathfrak{u}\rVert_{\L^2(0,T;\B^{n/p}_{p,1}(\Omega^\ast))}\big[\lVert\partial_t\eta\rVert_{\L^2(0,T;\B^{(n-1)/p}_{p,1}(\partial\Omega^\ast))}+\lVert\mathfrak{u}\rVert_{\L^2(0,T;\B^{n/p}_{p,1}(\Omega^\ast))}\big]\lesssim R^2.
\end{align*}
For the other terms in $\FF$ and for $G$ we use \eqref{eq:LocalCoefficients} and the algebra property of $\B^{n/p}_{p,1}(\Omega^\ast)$. As for $\Gamma$, we write
\begin{align*}
    \Gamma=\nn^\top\big[(\TT_{\eta_0}-\TT_\eta)(\mathfrak{u},\mathfrak{p})\mathbf{B}_{\eta_0}^\top
    +\TT_\eta(\mathfrak{u},\mathfrak{p})(\mathbf{B}_{\eta_0}^\top-\mathbf{B}_\eta^\top)\big]|_{\partial\Omega^\ast}\nn.
\end{align*}
Taking the trace after estimating the products in $\B^{n/p}_{p,1}(\Omega^\ast)$, we obtain altogether
\begin{align*}
    &\lVert\FF\rVert_{\L^1(0,T;\B^{n/p-1}_{p,1}(\Omega^\ast))}+\lVert G\rVert_{\L^1(0,T;\B^{n/p}_{p,1}(\Omega^\ast))}+\lVert\Gamma\rVert_{\L^1(0,T;\B^{(n-1)/p-1}_{p,1}(\partial\Omega^\ast))}\\
    &\quad\lesssim R^2+R\big[\lVert\partial_t\mathfrak{u}\rVert_{\L^1(0,T;\B^{n/p-1}_{p,1}(\Omega^\ast))}
    +\lVert\mathfrak{u}\rVert_{\L^1(0,T;\B^{n/p+1}_{p,1}(\Omega^\ast))}+\lVert\mathfrak{p}\rVert_{\L^1(0,T;\B^{n/p}_{p,1}(\Omega^\ast))}\big]\lesssim R^2.
\end{align*}

It remains to estimate $\partial_tG$. For $\varphi\in\Ccinfty(\RR^n)$, Green's formula and the boundary condition yield
\begin{align*}
    \langle G,\varphi\rangle_{\Omega^\ast}
    &=-\langle(\mathbf{B}_{\eta_0}-\mathbf{B}_\eta)\mathfrak{u},\nabla\varphi\rangle_{\Omega^\ast}
    +\langle(a_{\eta_0}-a_\eta)\partial_t\eta,\varphi\rangle_{\partial\Omega^\ast}.
\end{align*}
In particular, $G(0)=0$ since $\eta(0)=\eta_0$ and both $\mathfrak{u}$ and $\partial_t\eta$ are continuous in time with values in $\B^{n/p-1}_{p,1}(\Omega^\ast)$ and $\B^{(n-1)/p-1}_{p,1}(\partial\Omega^\ast)$, respectively. Differentiating in time, we obtain
\begin{align*}
    \langle\partial_tG,\varphi\rangle_{\Omega^\ast}
    &=-\langle(\mathbf{B}_{\eta_0}-\mathbf{B}_\eta)\partial_t\mathfrak{u}-(\partial_t\mathbf{B}_\eta)\mathfrak{u},\nabla\varphi\rangle_{\Omega^\ast}
    +\langle(a_{\eta_0}-a_\eta)\partial_t^2\eta-(\partial_t a_\eta)\partial_t\eta,\varphi\rangle_{\partial\Omega^\ast}.
\end{align*}
Since $1-(n-1)/p<\alpha$, multiplication by an element of $\B^{(n-1)/p+\alpha}_{p,1}(\partial\Omega^\ast)$ is bounded on $\B^{(n-1)/p-1}_{p,1}(\partial\Omega^\ast)$. Thus, using
\begin{align*}
    \lVert\nabla\varphi\rVert_{\B^{1-n/p}_{p',\infty}(\Omega^\ast)}+\lVert\varphi|_{\partial\Omega^\ast}\rVert_{\B^{1-(n-1)/p}_{p',\infty}(\partial\Omega^\ast)}\lesssim\lVert\varphi\rVert_{\B^{2-n/p}_{p',\infty}(\RR^n)}
\end{align*}
and Cauchy--Schwarz inequality for the second term in each bracket, we deduce by Step 2
\begin{align*}
    \lVert\partial_tG\rVert_{\L^1(0,T;\B^{n/p-2}_{p,1,0}(\Omega^\ast))}
    &\lesssim R\big[\lVert\partial_t\mathfrak{u}\rVert_{\L^1(0,T;\B^{n/p-1}_{p,1}(\Omega^\ast))}
    +\lVert\mathfrak{u}\rVert_{\L^2(0,T;\B^{n/p}_{p,1}(\Omega^\ast))}\\
    &\qquad+\lVert\partial_t^2\eta\rVert_{\L^1(0,T;\B^{(n-1)/p-1}_{p,1}(\partial\Omega^\ast))}
    +\lVert\partial_t\eta\rVert_{\L^2(0,T;\B^{(n-1)/p}_{p,1}(\partial\Omega^\ast))}\big]\lesssim R^2.
\end{align*}
This proves by Step 4 of the proof of Proposition~\ref{prop:InitialConfigFSI} that $\boldsymbol{\mathcal{S}}_0\boldsymbol{V}$ is well-defined and belongs to $\widetilde{\mathbb{X}}^p_{0,T}(CR^2)$.

\medbreak
\noindent\textbf{Step 4:} Contraction. Let $(\FF_j,G_j,\Gamma_j)$ be given by \eqref{eq:LocalFrozenRHS} for $\boldsymbol{V}_j$, $j=1,2$. For instance, for the boundary contribution to $\partial_t(G_1-G_2)$, one has
\begin{align*}
    &\partial_t\big[(a_{\eta_0}-a_{\eta_1})\partial_t\eta_1-(a_{\eta_0}-a_{\eta_2})\partial_t\eta_2\big]\\
    &\quad=(a_{\eta_0}-a_{\eta_1})\partial_t^2(\eta_1-\eta_2)+(a_{\eta_2}-a_{\eta_1})\partial_t^2\eta_2
    -(\partial_t a_{\eta_1})\partial_t(\eta_1-\eta_2)+\partial_t(a_{\eta_2}-a_{\eta_1})\partial_t\eta_2.
\end{align*}
By Step 2 the sum of the first two terms is bounded in $\L^1(0,T;\B^{(n-1)/p-1}_{p,1}(\partial\Omega^\ast))$ by a constant times $R\rho$, and the same holds for the last two in $\L^1(0,T;\B^{(n-1)/p}_{p,1}(\partial\Omega^\ast))$. The interior contribution is dealt with in the same way, replacing $a_{\eta_j}$ and $\partial_t\eta_j$ by $\mathbf{B}_{\eta_j}$ and $\mathfrak{u}_j$, respectively. For the transport term, taking the difference on either of the two factors estimated in $\L^2$ in Step 3 gives $R\rho$, whereas taking the difference on $\mathbf{B}_\eta$ gives $R^2\rho$. Finally, for the remaining terms, taking the difference on the coefficients in \eqref{eq:LocalCoefficients} gives $\rho R$ and taking the difference on $(\mathfrak{u},\mathfrak{p})$ gives $R\rho$. Hence
\begin{align*}
    &\lVert\FF_1-\FF_2\rVert_{\L^1(0,T;\B^{n/p-1}_{p,1}(\Omega^\ast))}+\lVert G_1-G_2\rVert_{\L^1(0,T;\B^{n/p}_{p,1}(\Omega^\ast))}\\
    &\qquad+\lVert\partial_t(G_1-G_2)\rVert_{\L^1(0,T;\B^{n/p-2}_{p,1,0}(\Omega^\ast))}
    +\lVert\Gamma_1-\Gamma_2\rVert_{\L^1(0,T;\B^{(n-1)/p-1}_{p,1}(\partial\Omega^\ast))}\lesssim R\rho.
\end{align*}
Applying \eqref{eq:InitialConfigZero} to the difference, we obtain that $\boldsymbol{\mathcal{S}}_0$ is Lipschitz continuous with Lipschitz constant less than or equal to $CR$, increasing $C$ if necessary. Choosing first $R>0$ small enough so that Step 2 applies and $CR\leqslant 1/2$, then $T_\ast$ according to \eqref{eq:LocalSmallProfile}, ends the proof.
\end{proof}

\begin{corollary}For any admissible initial data $(\uu_0,\eta_0,\dot{\eta}_0)\in\B^{n/p-1}_{p,1}(\Omega_{\eta_0})\times\B^{(n-1)/p+1}_{p,1}(\partial\Omega^\ast)\times\B^{(n-1)/p-1}_{p,1}(\partial\Omega^\ast)$ satisfying \eqref{eq:CompCdtnMainThmIntro}, there exists $T>0$ depending on $\uu_0$, $\eta_0$ and $\dot{\eta}_0$ such that \eqref{eq:FSITransformedSecWP} admits a solution $(\mathfrak{u},\mathfrak{p},\eta)\in\mathbb{X}^p_T$.
\end{corollary}

\begin{proof}Take $T=T_\ast$. By the preceding Proposition~\ref{prop:LocalContraction} and the Banach fixed point theorem, there exists a unique $\boldsymbol{V}\in\widetilde{\mathbb{X}}^p_{0,T}(R)$ such that $\boldsymbol{V}=\boldsymbol{\mathcal{S}}_0\boldsymbol{V}$. Adding the equations satisfied by $\underline{\boldsymbol{V}}_0$ and $\boldsymbol{V}$, and recalling \eqref{eq:LocalFrozenRHS}, we obtain that $(\mathfrak{u},\mathfrak{p},\eta)=\underline{\boldsymbol{V}}_0+\boldsymbol{V}$ solves \eqref{eq:FSITransformedSecWP}.

Coming back to $\Omega_{\eta(\cdot)}$, we set $(\uu,\pi)=(\mathfrak{u},\mathfrak{p})\circ\boldsymbol{\Psi}_\eta^{-1}$. By Step 2 above, the change of variables and the composition estimates in the proofs of Lemmas~\ref{lem:CompositionHanzawa} and~\ref{lem:CompositionHanzawaInitialData} apply, so that $(\uu,\pi,\eta)$ solves \eqref{eq:FSIFullIntro} with
\begin{align*}
    \uu&\in\W^{1,1}(0,T;\B^{n/p-1}_{p,1}(\Omega_{\eta(\cdot)}))\cap\L^1(0,T;\B^{n/p+1}_{p,1}(\Omega_{\eta(\cdot)})),\qquad
    \pi\in\L^1(0,T;\B^{n/p}_{p,1}(\Omega_{\eta(\cdot)})).
\end{align*}
Finally, by \eqref{eq:LocalDisplacement}, \eqref{eq:LocalTransport} and the Besov embeddings,
\begin{align*}
    \eta\in\C^0([0,T];\C^1(\partial\Omega^\ast))\cap\C^{1/2}([0,T];\C^0(\partial\Omega^\ast)).
\end{align*}
Moreover, $\eta\in\L^1(0,T;\D^{(n-1)/p-1}_{p,1}(\Delta_{\partial\Omega^\ast}^2))$ implies $(\I-\Delta_{\partial\Omega^\ast})\eta\in\L^1(0,T;\B^{(n-1)/p+1}_{p,1}(\partial\Omega^\ast))$. Hence, by the embedding into $\C^\alpha(\partial\Omega^\ast)$ and the classical Schauder estimates on the $\C^{2,\alpha}$-boundary $\partial\Omega^\ast$, $\eta\in\L^1(0,T;\C^{2,\alpha}(\partial\Omega^\ast))$. Since $\boldsymbol{\varphi}_\eta=\mathrm{Id}+\eta\nn$ and $\nn\in\C^{1,\alpha}(\partial\Omega^\ast)$, this yields the claimed regularity of the family of moving domains.
\end{proof}

\subsection{Uniqueness in finite time for arbitrary initial data}\label{sec:Uniqueness}

We now prove uniqueness in the whole class of solutions given in the statement of the local well-posedness theorem. We still assume \eqref{eq:assumptions}. One of the biggest advantage of this $\L^1$-in-time framework is that uniqueness is a straightforward consequence of Gr\"{o}nwall's inequality and interpolation estimates. 

\begin{proposition}Let $T\in(0,\infty)$ and let $(\uu_j,\pi_j,\eta_j)$, $j=1,2$, be two solutions of \eqref{eq:FSIFullIntro} on $(0,T)$ with the same initial data $(\uu_0,\eta_0,\dot{\eta}_0)$, $\eta_0$ being admissible in the sense of Corollary~\ref{cor:RegularizedHanzawaBesovsp1}. Assume that, for $j=1,2$,
\begin{align*}
    \uu_j&\in\W^{1,1}(0,T;\B^{n/p-1}_{p,1}(\Omega_{\eta_j(\cdot)}))\cap\L^1(0,T;\B^{n/p+1}_{p,1}(\Omega_{\eta_j(\cdot)})),\qquad \pi_j\in\L^1(0,T;\B^{n/p}_{p,1}(\Omega_{\eta_j(\cdot)})),\\
    \eta_j&\in\W^{2,1}(0,T;\B^{(n-1)/p-1}_{p,1}(\partial\Omega^\ast))\cap\L^1(0,T;\D^{(n-1)/p-1}_{p,1}(\Delta_{\partial\Omega^\ast}^2)).
\end{align*}
Then the two solutions coincide on the common interval of existence as long as $\eta_1$ remains admissible. In particular, the solution obtained in the preceding subsection is unique on its interval of construction, decreasing $T_\ast$ if necessary.
\end{proposition}

\begin{proof}\noindent\textbf{Step 1:} The system satisfied by the difference. \newline
By \eqref{eq:BesovInterpolIneq3}, $\eta_j\in\C^0([0,T];\B^{(n-1)/p+1}_{p,1}(\partial\Omega^\ast))$, $j=1,2$. Hence, keeping the parameters of \eqref{eq:RegularizedHanzawa} fixed, we may argue as in Step 2 of the proof of Proposition~\ref{prop:LocalContraction} and set, for $T_1\in(0,T]$ sufficiently small,
\begin{align*}
    (\mathfrak{u}_j,\mathfrak{p}_j):=(\uu_j,\pi_j)\circ\boldsymbol{\Psi}_{\eta_j},\qquad
    (\ww,q,\zeta):=(\mathfrak{u}_1-\mathfrak{u}_2,\mathfrak{p}_1-\mathfrak{p}_2,\eta_1-\eta_2).
\end{align*}
By the change of variables in Section~\ref{sec:Reformulated} and the proofs of Lemmas~\ref{lem:CompositionHanzawa} and~\ref{lem:CompositionHanzawaInitialData}, $(\mathfrak{u}_j,\mathfrak{p}_j,\eta_j)\in\mathbb{X}^p_{T_1}$ solves \eqref{eq:FSITransformedSecWP}. Thus, denoting by $(\FF_j,G_j,\Gamma_j)$ the right-hand sides of \eqref{eq:LocalFrozenRHS} evaluated at $(\mathfrak{u}_j,\mathfrak{p}_j,\eta_j)$, $(\ww,q,\zeta)$ solves \eqref{eq:InitialConfigFixed} with $\xi=\eta_0$, right-hand sides $(\FF_1-\FF_2,G_1-G_2,\Gamma_1-\Gamma_2)$ and vanishing initial data. In particular,
\begin{align*}
    \ww|_{\partial\Omega^\ast}=\partial_t\zeta\nn,\qquad
    \lVert\partial_t\zeta(t)\rVert_{\B^{(n-1)/p+1}_{p,1}(\partial\Omega^\ast)}\lesssim_{p,n,\Omega^\ast}\lVert\ww(t)\rVert_{\B^{n/p+1}_{p,1}(\Omega^\ast)}
\end{align*}
for almost every $t\in(0,T_1)$. We may assume that $T_1\leqslant T_0$, where $T_0$ is given by Proposition~\ref{prop:InitialConfigFSI}.

Since the initial traces vanish, integrating the preceding estimate and the time derivatives of $\ww$ and $\partial_t\zeta$ yields, for all $t\in[0,T_1]$,
\begin{align}
    &\lVert\ww(t)\rVert_{\B^{n/p-1}_{p,1}(\Omega^\ast)}+\lVert\partial_t\zeta(t)\rVert_{\B^{(n-1)/p-1}_{p,1}(\partial\Omega^\ast)}+\lVert\zeta(t)\rVert_{\B^{(n-1)/p+1}_{p,1}(\partial\Omega^\ast)}\nonumber\\
    &\quad\lesssim_{p,n,\Omega^\ast}\lVert\partial_t\ww\rVert_{\L^1(0,t;\B^{n/p-1}_{p,1}(\Omega^\ast))}+\lVert\partial_t^2\zeta\rVert_{\L^1(0,t;\B^{(n-1)/p-1}_{p,1}(\partial\Omega^\ast))}+\lVert\ww\rVert_{\L^1(0,t;\B^{n/p+1}_{p,1}(\Omega^\ast))}.\label{eq:UniquenessTraceFSI}
\end{align}
On the other hand, by \eqref{eq:BesovInterpolIneq1} and \eqref{eq:BesovInterpolIneq2}, we have, for $j=1,2$,
\begin{align*}
    \mathfrak{u}_j\in\L^2(0,T_1;\B^{n/p}_{p,1}(\Omega^\ast)),\qquad\partial_t\eta_j\in\L^2(0,T_1;\B^{(n-1)/p}_{p,1}(\partial\Omega^\ast)).
\end{align*}

\medbreak
\noindent\textbf{Step 2:} Estimates for the right-hand sides. Let $0<\varepsilon<1$. By continuity at $t=0$, decreasing $T_1$ if necessary, we have
\begin{align}
    \sup_{0\leqslant t\leqslant T_1}\lVert\eta_1(t)-\eta_0\rVert_{\B^{(n-1)/p+1}_{p,1}(\partial\Omega^\ast)}\leqslant\varepsilon.\label{eq:UniquenessGeometryFSI}
\end{align}
We may choose the neighbourhood of $\eta_0$ in Step 1 depending only on $p$, $n$, $\alpha$, $\Omega^\ast$, $\eta_0$ and the parameters $L$, $c_0$, $\mathfrak{M}$ of \eqref{eq:RegularizedHanzawa}. Indeed, by the lifting estimate and the embedding of $\B^{n/p}_{p,1}(\Omega^\ast)$ into $\L^\infty(\Omega^\ast)$, we may assume that
\begin{align*}
    \sup_{0\leqslant t\leqslant T_1}\lVert(\nabla\boldsymbol{\Psi}_{\eta_0})^{-1}(\nabla\boldsymbol{\Psi}_{\eta_j(t)}-\nabla\boldsymbol{\Psi}_{\eta_0})\rVert_{\L^\infty(\Omega^\ast)}\leqslant1/2,\qquad j=1,2.
\end{align*}
Decreasing this neighbourhood in $\B^{(n-1)/p+1}_{p,1}(\partial\Omega^\ast)$ as in the proof of \eqref{eq:LocalCoefficients}, the Neumann series converges uniformly in $\B^{n/p}_{p,1}(\Omega^\ast)$. Thus the dependence on $\eta_0$ in the coefficient estimates is through its $\B^{(n-1)/p+1}_{p,1}(\partial\Omega^\ast)$-norm and the $\B^{n/p}_{p,1}(\Omega^\ast)$-norm of $(\nabla\boldsymbol{\Psi}_{\eta_0})^{-1}$. The constants in the following estimates are independent of $t$, $T_1$ and $\varepsilon$.

Let us first deal with the transport term. By \eqref{eq:besovmult2} and the estimates for the lifting and the coefficients in Step 2 of the proof of Proposition~\ref{prop:LocalContraction}, applied pointwise in time, we obtain, omitting the time variable,
\begin{align*}
    &\lVert(\nabla\mathfrak{u}_1)\mathbf{B}_{\eta_1}(\partial_t\boldsymbol{\Psi}_{\eta_1}-\mathfrak{u}_1)-(\nabla\mathfrak{u}_2)\mathbf{B}_{\eta_2}(\partial_t\boldsymbol{\Psi}_{\eta_2}-\mathfrak{u}_2)\rVert_{\B^{n/p-1}_{p,1}(\Omega^\ast)}\\
    &\quad\lesssim_{p,n,\alpha,\Omega^\ast,\eta_0}^{L,c_0,\mathfrak{M}}\sum_{j=1,2}\big[\lVert\mathfrak{u}_j\rVert_{\B^{n/p}_{p,1}(\Omega^\ast)}+\lVert\partial_t\eta_j\rVert_{\B^{(n-1)/p}_{p,1}(\partial\Omega^\ast)}\big]\big[\lVert\ww\rVert_{\B^{n/p}_{p,1}(\Omega^\ast)}+\lVert\partial_t\zeta\rVert_{\B^{(n-1)/p}_{p,1}(\partial\Omega^\ast)}\big]\\
    &\qquad+\sum_{j=1,2}\big[\lVert\mathfrak{u}_j\rVert_{\B^{n/p}_{p,1}(\Omega^\ast)}^2+\lVert\partial_t\eta_j\rVert_{\B^{(n-1)/p}_{p,1}(\partial\Omega^\ast)}^2\big]\lVert\zeta\rVert_{\B^{(n-1)/p+1}_{p,1}(\partial\Omega^\ast)}.
\end{align*}
Indeed, the last sum comes from taking the difference on $\mathbf{B}_\eta$, whereas the first one follows from taking the difference on either of the other two factors. By interpolation, the trace estimate in Step 1 and Young's inequality, we have
\begin{align}
    &\sum_{j=1,2}\big[\lVert\mathfrak{u}_j\rVert_{\B^{n/p}_{p,1}(\Omega^\ast)}+\lVert\partial_t\eta_j\rVert_{\B^{(n-1)/p}_{p,1}(\partial\Omega^\ast)}\big]\big[\lVert\ww\rVert_{\B^{n/p}_{p,1}(\Omega^\ast)}+\lVert\partial_t\zeta\rVert_{\B^{(n-1)/p}_{p,1}(\partial\Omega^\ast)}\big]\nonumber\\
    &\quad\lesssim_{p,n,\Omega^\ast}\sum_{j=1,2}\big[\lVert\mathfrak{u}_j\rVert_{\B^{n/p}_{p,1}(\Omega^\ast)}+\lVert\partial_t\eta_j\rVert_{\B^{(n-1)/p}_{p,1}(\partial\Omega^\ast)}\big]\notag\\
    &\qquad \big[\lVert\ww\rVert_{\B^{n/p-1}_{p,1}(\Omega^\ast)}+\lVert\partial_t\zeta\rVert_{\B^{(n-1)/p-1}_{p,1}(\partial\Omega^\ast)}\big]^{1/2}\lVert\ww\rVert_{\B^{n/p+1}_{p,1}(\Omega^\ast)}^{1/2}\nonumber\\
    &\quad\lesssim_{p,n,\Omega^\ast}\varepsilon\lVert\ww\rVert_{\B^{n/p+1}_{p,1}(\Omega^\ast)}+\frac{1}{\varepsilon}\sum_{j=1,2}\big[\lVert\mathfrak{u}_j\rVert_{\B^{n/p}_{p,1}(\Omega^\ast)}^2+\lVert\partial_t\eta_j\rVert_{\B^{(n-1)/p}_{p,1}(\partial\Omega^\ast)}^2\big]\notag\\
    &\qquad \big[\lVert\ww\rVert_{\B^{n/p-1}_{p,1}(\Omega^\ast)}+\lVert\partial_t\zeta\rVert_{\B^{(n-1)/p-1}_{p,1}(\partial\Omega^\ast)}\big].\label{eq:UniquenessYoungFSI}
\end{align}

For the remaining terms, notice for instance that
\begin{align*}
    (J_{\eta_0}-J_{\eta_1})\partial_t\mathfrak{u}_1-(J_{\eta_0}-J_{\eta_2})\partial_t\mathfrak{u}_2
    =(J_{\eta_0}-J_{\eta_1})\partial_t\ww+(J_{\eta_2}-J_{\eta_1})\partial_t\mathfrak{u}_2.
\end{align*}
By \eqref{eq:LocalCoefficients}, \eqref{eq:UniquenessGeometryFSI} and \eqref{eq:besovmult2},
\begin{align*}
    &\lVert(J_{\eta_0}-J_{\eta_1})\partial_t\ww+(J_{\eta_2}-J_{\eta_1})\partial_t\mathfrak{u}_2\rVert_{\B^{n/p-1}_{p,1}(\Omega^\ast)}\\
    &\lesssim_{p,n,\alpha,\Omega^\ast,\eta_0}^{L,c_0,\mathfrak{M}}\varepsilon\lVert\partial_t\ww\rVert_{\B^{n/p-1}_{p,1}(\Omega^\ast)}+\lVert\zeta\rVert_{\B^{(n-1)/p+1}_{p,1}(\partial\Omega^\ast)}\lVert\partial_t\mathfrak{u}_2\rVert_{\B^{n/p-1}_{p,1}(\Omega^\ast)}.
\end{align*}
Proceeding similarly for $\mathbf{A}_\eta$, $\mathbf{B}_\eta$ and $(\nabla\boldsymbol{\Psi}_\eta)^{-1}$, using the algebra property of $\B^{n/p}_{p,1}(\Omega^\ast)$ before taking the trace in the estimate for $\Gamma_1-\Gamma_2$, we deduce, for $0<\varepsilon<1$,
\begin{align}
    &\lVert\FF_1-\FF_2\rVert_{\B^{n/p-1}_{p,1}(\Omega^\ast)}+\lVert G_1-G_2\rVert_{\B^{n/p}_{p,1}(\Omega^\ast)}+\lVert\Gamma_1-\Gamma_2\rVert_{\B^{(n-1)/p-1}_{p,1}(\partial\Omega^\ast)}\nonumber\\
    &\quad\lesssim_{p,n,\alpha,\Omega^\ast,\eta_0}^{L,c_0,\mathfrak{M}}\varepsilon\big[\lVert\partial_t\ww\rVert_{\B^{n/p-1}_{p,1}(\Omega^\ast)}+\lVert\ww\rVert_{\B^{n/p+1}_{p,1}(\Omega^\ast)}+\lVert q\rVert_{\B^{n/p}_{p,1}(\Omega^\ast)}\big]\nonumber\\
    &\qquad+\frac{1}{\varepsilon}\sum_{j=1,2}\Big[\lVert\partial_t\mathfrak{u}_j\rVert_{\B^{n/p-1}_{p,1}(\Omega^\ast)}+\lVert\mathfrak{u}_j\rVert_{\B^{n/p+1}_{p,1}(\Omega^\ast)}+\lVert\mathfrak{p}_j\rVert_{\B^{n/p}_{p,1}(\Omega^\ast)}+\lVert\partial_t^2\eta_j\rVert_{\B^{(n-1)/p-1}_{p,1}(\partial\Omega^\ast)}\nonumber\\
    &\qquad+\lVert\mathfrak{u}_j\rVert_{\B^{n/p}_{p,1}(\Omega^\ast)}^2+\lVert\partial_t\eta_j\rVert_{\B^{(n-1)/p}_{p,1}(\partial\Omega^\ast)}^2\Big]\notag\\
    &\qquad \big[\lVert\ww\rVert_{\B^{n/p-1}_{p,1}(\Omega^\ast)}+\lVert\partial_t\zeta\rVert_{\B^{(n-1)/p-1}_{p,1}(\partial\Omega^\ast)}+\lVert\zeta\rVert_{\B^{(n-1)/p+1}_{p,1}(\partial\Omega^\ast)}\big].\label{eq:UniquenessForcingFSI}
\end{align}

It remains to estimate $\partial_t(G_1-G_2)$. For all $\varphi\in\Ccinfty(\RR^n)$, as in Step 3 of the proof of Proposition~\ref{prop:LocalContraction}, we have
\begin{align*}
    \langle G_1-G_2,\varphi\rangle_{\Omega^\ast}&=-\langle(\mathbf{B}_{\eta_0}-\mathbf{B}_{\eta_1})\ww+(\mathbf{B}_{\eta_2}-\mathbf{B}_{\eta_1})\mathfrak{u}_2,\nabla\varphi\rangle_{\Omega^\ast}\\
    &\qquad +\langle(a_{\eta_0}-a_{\eta_1})\partial_t\zeta+(a_{\eta_2}-a_{\eta_1})\partial_t\eta_2,\varphi\rangle_{\partial\Omega^\ast}.
\end{align*}
In particular, $(G_1-G_2)(0)=0$. Differentiating the last bracket in time, we are led to estimate
\begin{align*}
    (a_{\eta_0}-a_{\eta_1})\partial_t^2\zeta+(a_{\eta_2}-a_{\eta_1})\partial_t^2\eta_2-(\partial_t a_{\eta_1})\partial_t\zeta+\partial_t(a_{\eta_2}-a_{\eta_1})\partial_t\eta_2.
\end{align*}
By \eqref{eq:InitialConfigMinor}, since $\B^{(n-1)/p+\alpha}_{p,1}(\partial\Omega^\ast)$ acts by multiplication on $\B^{(n-1)/p-1}_{p,1}(\partial\Omega^\ast)$ under \eqref{eq:assumptions}, we have
\begin{align*}
    &\lVert(a_{\eta_0}-a_{\eta_1})\partial_t^2\zeta+(a_{\eta_2}-a_{\eta_1})\partial_t^2\eta_2\rVert_{\B^{(n-1)/p-1}_{p,1}(\partial\Omega^\ast)}\\
    &\quad\lesssim_{p,n,\alpha,\Omega^\ast,\eta_0}\varepsilon\lVert\partial_t^2\zeta\rVert_{\B^{(n-1)/p-1}_{p,1}(\partial\Omega^\ast)}+\lVert\zeta\rVert_{\B^{(n-1)/p+1}_{p,1}(\partial\Omega^\ast)}\lVert\partial_t^2\eta_2\rVert_{\B^{(n-1)/p-1}_{p,1}(\partial\Omega^\ast)}.
\end{align*}
On the other hand, differentiating the polynomial in \eqref{eq:InitialConfigMinor} and using the algebra property of $\B^{(n-1)/p}_{p,1}(\partial\Omega^\ast)$,
\begin{align*}
    &\lVert\partial_t(a_{\eta_2}-a_{\eta_1})\rVert_{\B^{(n-1)/p}_{p,1}(\partial\Omega^\ast)}
\\
    &\qquad \lesssim_{p,n,\alpha,\Omega^\ast,\eta_0}\lVert\partial_t\zeta\rVert_{\B^{(n-1)/p}_{p,1}(\partial\Omega^\ast)}+\lVert\zeta\rVert_{\B^{(n-1)/p+1}_{p,1}(\partial\Omega^\ast)}\lVert\partial_t\eta_2\rVert_{\B^{(n-1)/p}_{p,1}(\partial\Omega^\ast)},\\
    &\lVert(\partial_t a_{\eta_1})\partial_t\zeta-\partial_t(a_{\eta_2}-a_{\eta_1})\partial_t\eta_2\rVert_{\B^{(n-1)/p}_{p,1}(\partial\Omega^\ast)}\\
    &\quad\lesssim_{p,n,\alpha,\Omega^\ast,\eta_0}\sum_{j=1,2}\big[\lVert\partial_t\eta_j\rVert_{\B^{(n-1)/p}_{p,1}(\partial\Omega^\ast)}\lVert\partial_t\zeta\rVert_{\B^{(n-1)/p}_{p,1}(\partial\Omega^\ast)}\\
    &\qquad +\lVert\partial_t\eta_j\rVert_{\B^{(n-1)/p}_{p,1}(\partial\Omega^\ast)}^2\lVert\zeta\rVert_{\B^{(n-1)/p+1}_{p,1}(\partial\Omega^\ast)}\big].
\end{align*}
For the first bracket, by \eqref{eq: derivative B} and \eqref{eq:besovmult2}, we have similarly
\begin{align*}
    &\lVert\partial_t(\mathbf{B}_{\eta_2}-\mathbf{B}_{\eta_1})\rVert_{\B^{n/p-1}_{p,1}(\Omega^\ast)}\\
    &\lesssim_{p,n,\alpha,\Omega^\ast,\eta_0}^{L,c_0,\mathfrak{M}}\lVert\partial_t\zeta\rVert_{\B^{(n-1)/p}_{p,1}(\partial\Omega^\ast)}+\lVert\zeta\rVert_{\B^{(n-1)/p+1}_{p,1}(\partial\Omega^\ast)}\lVert\partial_t\eta_2\rVert_{\B^{(n-1)/p}_{p,1}(\partial\Omega^\ast)},
\end{align*}
so that, taking advantage of \eqref{eq:UniquenessYoungFSI},
\begin{align*}
    &\lVert\partial_t\big[(\mathbf{B}_{\eta_0}-\mathbf{B}_{\eta_1})\ww+(\mathbf{B}_{\eta_2}-\mathbf{B}_{\eta_1})\mathfrak{u}_2\big]\rVert_{\B^{n/p-1}_{p,1}(\Omega^\ast)}\\
    &\quad\lesssim_{p,n,\alpha,\Omega^\ast,\eta_0}^{L,c_0,\mathfrak{M}}\varepsilon\big[\lVert\partial_t\ww\rVert_{\B^{n/p-1}_{p,1}(\Omega^\ast)}+\lVert\ww\rVert_{\B^{n/p+1}_{p,1}(\Omega^\ast)}\big]+\lVert\partial_t\mathfrak{u}_2\rVert_{\B^{n/p-1}_{p,1}(\Omega^\ast)}\lVert\zeta\rVert_{\B^{(n-1)/p+1}_{p,1}(\partial\Omega^\ast)}\\
    &\qquad+\frac{1}{\varepsilon}\sum_{j=1,2}\big[\lVert\mathfrak{u}_j\rVert_{\B^{n/p}_{p,1}(\Omega^\ast)}^2+\lVert\partial_t\eta_j\rVert_{\B^{(n-1)/p}_{p,1}(\partial\Omega^\ast)}^2\big]\\
    &\qquad \big[\lVert\ww\rVert_{\B^{n/p-1}_{p,1}(\Omega^\ast)}+\lVert\partial_t\zeta\rVert_{\B^{(n-1)/p-1}_{p,1}(\partial\Omega^\ast)}+\lVert\zeta\rVert_{\B^{(n-1)/p+1}_{p,1}(\partial\Omega^\ast)}\big].
\end{align*}
Consequently, by the trace theorem from $\B^{2-n/p}_{p',\infty}(\RR^n)$ into $\B^{1-(n-1)/p}_{p',\infty}(\partial\Omega^\ast)$, using once more \eqref{eq:UniquenessYoungFSI}, we obtain
\begin{align}
    &\lVert\partial_t(G_1-G_2)\rVert_{\B^{n/p-2}_{p,1,0}(\Omega^\ast)}\notag\\
    &\qquad \lesssim_{p,n,\alpha,\Omega^\ast,\eta_0}^{L,c_0,\mathfrak{M}}\varepsilon\big[\lVert\partial_t\ww\rVert_{\B^{n/p-1}_{p,1}(\Omega^\ast)}+\lVert\ww\rVert_{\B^{n/p+1}_{p,1}(\Omega^\ast)}+\lVert\partial_t^2\zeta\rVert_{\B^{(n-1)/p-1}_{p,1}(\partial\Omega^\ast)}\big]\nonumber\\
    &\quad+\frac{1}{\varepsilon}\sum_{j=1,2}\Big[\lVert\partial_t\mathfrak{u}_j\rVert_{\B^{n/p-1}_{p,1}(\Omega^\ast)}+\lVert\partial_t^2\eta_j\rVert_{\B^{(n-1)/p-1}_{p,1}(\partial\Omega^\ast)}+\lVert\mathfrak{u}_j\rVert_{\B^{n/p}_{p,1}(\Omega^\ast)}^2+\lVert\partial_t\eta_j\rVert_{\B^{(n-1)/p}_{p,1}(\partial\Omega^\ast)}^2\Big]\nonumber\\
    &\qquad\times\big[\lVert\ww\rVert_{\B^{n/p-1}_{p,1}(\Omega^\ast)}+\lVert\partial_t\zeta\rVert_{\B^{(n-1)/p-1}_{p,1}(\partial\Omega^\ast)}+\lVert\zeta\rVert_{\B^{(n-1)/p+1}_{p,1}(\partial\Omega^\ast)}\big].\label{eq:UniquenessDivergenceFSI}
\end{align}

\medbreak
\noindent\textbf{Step 3:} Conclusion. Now, we add \eqref{eq:UniquenessForcingFSI} and \eqref{eq:UniquenessDivergenceFSI}, integrate over $(0,t)$ and plug the resulting estimate into \eqref{eq:InitialConfigZero}. The terms multiplied by $\varepsilon$ are bounded by $C\varepsilon$ times the left-hand side of \eqref{eq:InitialConfigZero}, where $C=C(p,n,\alpha,\Omega^\ast,\eta_0,L,c_0,\mathfrak{M})$ is independent of $t$, $T_1$ and $\varepsilon$. The dependence on $\eta_0$ is now also through the constant in \eqref{eq:InitialConfigZero}. Choosing first $\varepsilon>0$ so that $C\varepsilon\leqslant1/2$, then $T_1$ according to \eqref{eq:UniquenessGeometryFSI}, we obtain for all $t\in(0,T_1]$,
\begin{align*}
    &\lVert\partial_t\ww\rVert_{\L^1(0,t;\B^{n/p-1}_{p,1}(\Omega^\ast))}+\lVert\ww\rVert_{\L^1(0,t;\B^{n/p+1}_{p,1}(\Omega^\ast))}+\lVert q\rVert_{\L^1(0,t;\B^{n/p}_{p,1}(\Omega^\ast))}\\
    &\quad+\lVert\partial_t^2\zeta\rVert_{\L^1(0,t;\B^{(n-1)/p-1}_{p,1}(\partial\Omega^\ast))}+\lVert\zeta\rVert_{\L^1(0,t;\D^{(n-1)/p-1}_{p,1}(\Delta_{\partial\Omega^\ast}^2))}\\
    &\quad\lesssim_{p,n,\alpha,\Omega^\ast,\eta_0}^{L,c_0,\mathfrak{M}}\int_0^t\phi(s)\big[\lVert\ww(s)\rVert_{\B^{n/p-1}_{p,1}(\Omega^\ast)}+\lVert\partial_t\zeta(s)\rVert_{\B^{(n-1)/p-1}_{p,1}(\partial\Omega^\ast)}+\lVert\zeta(s)\rVert_{\B^{(n-1)/p+1}_{p,1}(\partial\Omega^\ast)}\big]\,\d s,
\end{align*}
where
\begin{align*}
    \phi(s):=\sum_{j=1,2}\Big[&\lVert\partial_t\mathfrak{u}_j(s)\rVert_{\B^{n/p-1}_{p,1}(\Omega^\ast)}+\lVert\mathfrak{u}_j(s)\rVert_{\B^{n/p+1}_{p,1}(\Omega^\ast)}\\
    &\qquad +\lVert\mathfrak{p}_j(s)\rVert_{\B^{n/p}_{p,1}(\Omega^\ast)}+\lVert\partial_t^2\eta_j(s)\rVert_{\B^{(n-1)/p-1}_{p,1}(\partial\Omega^\ast)}\\
    &+\lVert\mathfrak{u}_j(s)\rVert_{\B^{n/p}_{p,1}(\Omega^\ast)}^2+\lVert\partial_t\eta_j(s)\rVert_{\B^{(n-1)/p}_{p,1}(\partial\Omega^\ast)}^2\Big].
\end{align*}
Notice that the first four terms in the sum belong to $\L^1(0,T_1)$ since $(\mathfrak{u}_j,\mathfrak{p}_j,\eta_j)\in\mathbb{X}^p_{T_1}$, whereas the integrability of the last two follows from Step 1. Hence $\phi\in\L^1(0,T_1)$. Finally, by \eqref{eq:UniquenessTraceFSI}, we have obtained, for all $t\in[0,T_1]$,
\begin{align*}
    &\lVert\ww(t)\rVert_{\B^{n/p-1}_{p,1}(\Omega^\ast)}+\lVert\partial_t\zeta(t)\rVert_{\B^{(n-1)/p-1}_{p,1}(\partial\Omega^\ast)}+\lVert\zeta(t)\rVert_{\B^{(n-1)/p+1}_{p,1}(\partial\Omega^\ast)}\\
    &\quad\lesssim_{p,n,\alpha,\Omega^\ast,\eta_0}^{L,c_0,\mathfrak{M}}\int_0^t\phi(s)\big[\lVert\ww(s)\rVert_{\B^{n/p-1}_{p,1}(\Omega^\ast)}+\lVert\partial_t\zeta(s)\rVert_{\B^{(n-1)/p-1}_{p,1}(\partial\Omega^\ast)}+\lVert\zeta(s)\rVert_{\B^{(n-1)/p+1}_{p,1}(\partial\Omega^\ast)}\big]\,\d s.
\end{align*}
This, by Gr\"onwall's inequality, implies $\ww(t)=0$ and $\zeta(t)=\partial_t\zeta(t)=0$ for all $t\in[0,T_1]$. Coming back to the preceding estimate, we also obtain $q=0$ almost everywhere on $(0,T_1)\times\Omega^\ast$. Since $\boldsymbol{\Psi}_{\eta_1}=\boldsymbol{\Psi}_{\eta_2}$, the conclusion follows on $(0,T_1)$.

Let us now prove that the two solutions coincide as long as $\eta_1$ remains admissible. Set
\begin{align*}
    \tau:=\sup\big\{t\in(0,T]\,:\,(\uu_1,\pi_1,\eta_1)=(\uu_2,\pi_2,\eta_2)\text{ on }(0,t)\big\}.
\end{align*}
By the preceding argument $\tau\geqslant T_1>0$. Taking an increasing sequence of times in the above set converging to $\tau$, we obtain that the two solutions coincide on $(0,\tau)$. Assume that $\tau<T$ and that $\eta_1(\tau)$ is admissible. Since, by \eqref{eq:BesovInterpolIneq3} and the time regularity of $\partial_t\eta_j$,
\begin{align*}
    \eta_j\in\C^0([0,T];\B^{(n-1)/p+1}_{p,1}(\partial\Omega^\ast)),\qquad \partial_t\eta_j\in\C^0([0,T];\B^{(n-1)/p-1}_{p,1}(\partial\Omega^\ast)),\qquad j=1,2,
\end{align*}
we have $\eta_1(\tau)=\eta_2(\tau)=:\xi$ and $\partial_t\eta_1(\tau)=\partial_t\eta_2(\tau)$.

We first check that the two velocities have the same initial trace when starting at time $\tau$. To do so, we fix the parameters of \eqref{eq:RegularizedHanzawa} corresponding to $\xi$, the same for both solutions. By the linearity of the lifting, for $j=1,2$ and $0<h<\min(\tau,T-\tau)$,
\begin{align*}
    \sup_{|t-\tau|\leqslant h}\lVert\boldsymbol{\Psi}_{\eta_j(t)}-\boldsymbol{\Psi}_{\xi}\rVert_{\B^{n/p+1}_{p,1}(\hat{\Omega}_L)}
    \lesssim_{p,n,\alpha,\Omega^\ast}^{L,c_0,\mathfrak{M}}\sup_{|t-\tau|\leqslant h}\lVert\eta_j(t)-\xi\rVert_{\B^{(n-1)/p+1}_{p,1}(\partial\Omega^\ast)}\xrightarrow[h\longrightarrow0]{}0.
\end{align*}
Hence, as in Step 2 of the proof of Proposition~\ref{prop:LocalContraction}, we may choose $h>0$ such that both changes of variables are uniformly bi-Lipschitz on $[\tau-h,\tau+h]$. We use again the notations of Step 1 for the corresponding transformed unknowns. By the proof of Lemma~\ref{lem:CompositionHanzawa},
\begin{align*}
    \mathfrak{u}_j\in\W^{1,1}(\tau-h,\tau+h;\B^{n/p-1}_{p,1}(\Omega^\ast))\hookrightarrow\C^0([\tau-h,\tau+h];\B^{n/p-1}_{p,1}(\Omega^\ast)).
\end{align*}
For almost every $t\in(\tau-h,\tau)$ we have both $\uu_1(t)=\uu_2(t)$ on $\Omega_{\eta_1(t)}$ and $\boldsymbol{\Psi}_{\eta_1(t)}=\boldsymbol{\Psi}_{\eta_2(t)}$. Thus $\mathfrak{u}_1=\mathfrak{u}_2$ almost everywhere on $(\tau-h,\tau)$, so that, by continuity from the left,
\begin{align*}
    \ww(\tau)=0\quad\text{ in }\Omega^\ast,\qquad \zeta(\tau)=\partial_t\zeta(\tau)=0\quad\text{ on }\partial\Omega^\ast.
\end{align*}
Notice that we have performed the change of variables on both sides of $\tau$ in order to identify the initial trace on $(\tau,\tau+h)$ with the one obtained from $(\tau-h,\tau)$.

Let now $(\FF_j,G_j,\Gamma_j)$ be given by \eqref{eq:LocalFrozenRHS}, replacing $\eta_0$ by $\xi$. Subtracting the two equations for the fluid and the two equations for the shell, we obtain \eqref{eq:InitialConfigFixed} for $(\ww,q,\zeta)$ on $(\tau,\tau+h)$ with right-hand sides $(\FF_1-\FF_2,G_1-G_2,\Gamma_1-\Gamma_2)$. In particular, for all $\varphi\in\Ccinfty(\RR^n)$, by the identity in Step 2,
\begin{align*}
    \langle(G_1-G_2)(\tau),\varphi\rangle_{\Omega^\ast}
    &=-\langle(\mathbf{B}_\xi-\mathbf{B}_{\eta_1(\tau)})\ww(\tau)+(\mathbf{B}_{\eta_2(\tau)}-\mathbf{B}_{\eta_1(\tau)})\mathfrak{u}_2(\tau),\nabla\varphi\rangle_{\Omega^\ast}\\
    &\quad+\langle(a_\xi-a_{\eta_1(\tau)})\partial_t\zeta(\tau)+(a_{\eta_2(\tau)}-a_{\eta_1(\tau)})\partial_t\eta_2(\tau),\varphi\rangle_{\partial\Omega^\ast}=0.
\end{align*}
Indeed, both brackets are continuous in time by the preceding trace properties and the multiplier estimates of Step 2. Thus the compatibility condition for vanishing initial data is satisfied. No initial trace of the pressure is involved.

Decreasing $h$ if necessary, we may assume that $h$ is less than the time given by Proposition~\ref{prop:InitialConfigFSI} for $\xi$. Applying \eqref{eq:InitialConfigZero} to $(\ww,q,\zeta)(\tau+\cdot)$ on $(0,t-\tau)$, $\tau<t\leqslant\tau+h$, we obtain the same estimate on $(\tau,t)$, with a constant depending only on $p$, $n$, $\alpha$, $\Omega^\ast$, $\xi$, $L$, $c_0$ and $\mathfrak{M}$, independently of $t-\tau$. We denote again by $\phi$ the function defined in Step 3 for the above choice of transformed unknowns. In particular, $\phi\in\L^1(\tau,\tau+h)$ by \eqref{eq:BesovInterpolIneq1} and \eqref{eq:BesovInterpolIneq2} applied on the whole interval $(\tau,\tau+h)$.

Let $0<\varepsilon<1$. Since $\eta_1(\tau)=\xi$, there exists $h_\varepsilon\in(0,h]$ such that
\begin{align*}
    \sup_{\tau\leqslant t\leqslant\tau+h_\varepsilon}\lVert\eta_1(t)-\xi\rVert_{\B^{(n-1)/p+1}_{p,1}(\partial\Omega^\ast)}\leqslant\varepsilon.
\end{align*}
This is precisely \eqref{eq:UniquenessGeometryFSI} with initial time $\tau$. Hence, integrating \eqref{eq:UniquenessForcingFSI} and \eqref{eq:UniquenessDivergenceFSI} over $(\tau,t)$ and using the preceding linear estimate, we obtain, for all $t\in(\tau,\tau+h_\varepsilon]$,
\begin{align*}
    &\lVert\partial_t\ww\rVert_{\L^1(\tau,t;\B^{n/p-1}_{p,1}(\Omega^\ast))}+\lVert\ww\rVert_{\L^1(\tau,t;\B^{n/p+1}_{p,1}(\Omega^\ast))}+\lVert q\rVert_{\L^1(\tau,t;\B^{n/p}_{p,1}(\Omega^\ast))}+\lVert\partial_t^2\zeta\rVert_{\L^1(\tau,t;\B^{(n-1)/p-1}_{p,1}(\partial\Omega^\ast))}\\
    &\quad\leqslant C\varepsilon\big[\lVert\partial_t\ww\rVert_{\L^1(\tau,t;\B^{n/p-1}_{p,1}(\Omega^\ast))}+\lVert\ww\rVert_{\L^1(\tau,t;\B^{n/p+1}_{p,1}(\Omega^\ast))}+\lVert q\rVert_{\L^1(\tau,t;\B^{n/p}_{p,1}(\Omega^\ast))}\\
    &\qquad+\lVert\partial_t^2\zeta\rVert_{\L^1(\tau,t;\B^{(n-1)/p-1}_{p,1}(\partial\Omega^\ast))}\big]\\
    &\quad+\frac{C}{\varepsilon}\int_\tau^t\phi(s)\big[\lVert\ww(s)\rVert_{\B^{n/p-1}_{p,1}(\Omega^\ast)}+\lVert\partial_t\zeta(s)\rVert_{\B^{(n-1)/p-1}_{p,1}(\partial\Omega^\ast)}+\lVert\zeta(s)\rVert_{\B^{(n-1)/p+1}_{p,1}(\partial\Omega^\ast)}\big]\,\d s.
\end{align*}
Here $C=C(p,n,\alpha,\Omega^\ast,\xi,L,c_0,\mathfrak{M})$ is independent of $t$, $h$, $h_\varepsilon$ and $\varepsilon$, by the uniformity of \eqref{eq:InitialConfigZero} and the pointwise estimates in Step 2. We do not need uniformity with respect to the common configuration $\xi=\eta_1(\tau)$. Choosing $\varepsilon$ so that $C\varepsilon\leqslant1/2$, we absorb the first bracket. Now, since $\zeta(\tau)=0$ and $\partial_t\zeta=\ww|_{\partial\Omega^\ast}\cdot\nn$, we have
\begin{align*}
    \lVert\zeta(t)\rVert_{\B^{(n-1)/p+1}_{p,1}(\partial\Omega^\ast)}\leqslant\int_\tau^t\lVert\partial_t\zeta(s)\rVert_{\B^{(n-1)/p+1}_{p,1}(\partial\Omega^\ast)}\,\d s
    \lesssim_{p,n,\Omega^\ast}\lVert\ww\rVert_{\L^1(\tau,t;\B^{n/p+1}_{p,1}(\Omega^\ast))}.
\end{align*}
Integrating also $\partial_t\ww$ and $\partial_t^2\zeta$ from $\tau$ to $t$, we deduce as in \eqref{eq:UniquenessTraceFSI} that
\begin{align*}
    &\lVert\ww(t)\rVert_{\B^{n/p-1}_{p,1}(\Omega^\ast)}+\lVert\partial_t\zeta(t)\rVert_{\B^{(n-1)/p-1}_{p,1}(\partial\Omega^\ast)}+\lVert\zeta(t)\rVert_{\B^{(n-1)/p+1}_{p,1}(\partial\Omega^\ast)}+\lVert q\rVert_{\L^1(\tau,t;\B^{n/p}_{p,1}(\Omega^\ast))}\\
    &\quad\lesssim_{p,n,\alpha,\Omega^\ast,\xi}^{L,c_0,\mathfrak{M}}\int_\tau^t\phi(s)\big[\lVert\ww(s)\rVert_{\B^{n/p-1}_{p,1}(\Omega^\ast)}+\lVert\partial_t\zeta(s)\rVert_{\B^{(n-1)/p-1}_{p,1}(\partial\Omega^\ast)}+\lVert\zeta(s)\rVert_{\B^{(n-1)/p+1}_{p,1}(\partial\Omega^\ast)}\big]\,\d s,\\
    &\qquad\forall t\in[\tau,\tau+h_\varepsilon].
\end{align*}
By Gr\"onwall's inequality $\ww=0$ and $\zeta=\partial_t\zeta=0$ on $[\tau,\tau+h_\varepsilon]$, hence $q=0$ almost everywhere on $(\tau,\tau+h_\varepsilon)\times\Omega^\ast$. In particular, $\eta_1=\eta_2$ on $[\tau,\tau+h_\varepsilon]$. Composing both transformed velocities and pressures with the same inverse change of variables, we obtain that the two solutions coincide on $(0,\tau+h_\varepsilon)$, contradicting the definition of $\tau$.

Finally, let $(\uu_1,\pi_1,\eta_1)$ be the solution obtained in the preceding subsection. We explain why the admissibility of $\eta_0$ alone suffices in this case. Indeed, the bounds of Corollary~\ref{cor:RegularizedHanzawaBesovsp1} need not be strict at $t=0$, so that continuity alone does not give the same bounds for $\eta_1(t)$ at positive times. We keep the parameters of \eqref{eq:RegularizedHanzawa} corresponding to $\eta_0$ and choose $\delta>0$ small enough so that Step 2 of the proof of Proposition~\ref{prop:LocalContraction} applies uniformly for
\begin{align*}
    \lVert\eta-\eta_0\rVert_{\B^{(n-1)/p+1}_{p,1}(\partial\Omega^\ast)}\leqslant 2\delta.
\end{align*}
With $\delta$ depending only on $p$, $n$, $\alpha$, $\Omega^\ast$, $\eta_0$, $L$, $c_0$ and $\mathfrak{M}$, we fix $\varepsilon>0$ as in Step 3 for the coefficients frozen at $\eta_0$. Since $\partial_t\eta_1=\mathfrak{u}_1|_{\partial\Omega^\ast}\cdot\nn$, by \eqref{eq:LocalDisplacement} and absolute continuity of the integral, we may decrease $T_\ast\leqslant T_0$ so that
\begin{align*}
    \sup_{0\leqslant t\leqslant T_\ast}\lVert\eta_1(t)-\eta_0\rVert_{\B^{(n-1)/p+1}_{p,1}(\partial\Omega^\ast)}
    \leqslant C_{p,n,\Omega^\ast}\lVert\mathfrak{u}_1\rVert_{\L^1(0,T_\ast;\B^{n/p+1}_{p,1}(\Omega^\ast))}\leqslant\min(\delta,\varepsilon).
\end{align*}
Notice that $T_\ast$ depends on $\uu_0$, $\eta_0$ and $\dot{\eta}_0$ through the solution constructed in the preceding subsection and is independent of the second solution.

Let now $(\uu_2,\pi_2,\eta_2)$ be any other solution in $(0,T)$ in the above class with the same initial data. Set
\begin{align*}
    \tau:=\sup\Big\{t\in(0,\min(T,T_\ast)]\,:\,\sup_{0\leqslant s\leqslant t}\lVert\eta_2(s)-\eta_0\rVert_{\B^{(n-1)/p+1}_{p,1}(\partial\Omega^\ast)}<2\delta\Big\}.
\end{align*}
We have $\tau>0$ by continuity of $\eta_2$ at $0$. For any $0<t<\tau$, both changes of variables are well-defined on $[0,t]$ with the above choice of parameters. Moreover, \eqref{eq:UniquenessGeometryFSI} holds on $[0,t]$ by the choice of $T_\ast$. Recall that in Step 2 only $\eta_1-\eta_0$ has to be small compared to $\varepsilon$. Indeed, the terms containing the highest order derivatives of the difference have as coefficients the differences between the coefficients at $\eta_1$ and at $\eta_0$, whereas the differences between the coefficients at $\eta_1$ and at $\eta_2$ are estimated by $\lVert\zeta\rVert_{\B^{(n-1)/p+1}_{p,1}(\partial\Omega^\ast)}$ up to the constant in \eqref{eq:LocalCoefficients}. Thus, applying Steps 1 to 3 on $(0,t)$ with $\xi=\eta_0$, we obtain for all $s\in[0,t]$,
\begin{align*}
    &\lVert\ww(s)\rVert_{\B^{n/p-1}_{p,1}(\Omega^\ast)}+\lVert\partial_t\zeta(s)\rVert_{\B^{(n-1)/p-1}_{p,1}(\partial\Omega^\ast)}+\lVert\zeta(s)\rVert_{\B^{(n-1)/p+1}_{p,1}(\partial\Omega^\ast)}+\lVert q\rVert_{\L^1(0,s;\B^{n/p}_{p,1}(\Omega^\ast))}\\
    &\quad\lesssim_{p,n,\alpha,\Omega^\ast,\eta_0}^{L,c_0,\mathfrak{M}}\int_0^s\phi(r)\big[\lVert\ww(r)\rVert_{\B^{n/p-1}_{p,1}(\Omega^\ast)}+\lVert\partial_t\zeta(r)\rVert_{\B^{(n-1)/p-1}_{p,1}(\partial\Omega^\ast)}+\lVert\zeta(r)\rVert_{\B^{(n-1)/p+1}_{p,1}(\partial\Omega^\ast)}\big]\,\d r.
\end{align*}
Since $\phi\in\L^1(0,t)$, Gr\"onwall's inequality yields $\eta_1=\eta_2$ on $[0,t]$ and $(\uu_1,\pi_1)=(\uu_2,\pi_2)$ on $(0,t)$. This holds for every $t<\tau$, hence, by continuity,
\begin{align*}
    \sup_{0\leqslant s\leqslant\tau}\lVert\eta_2(s)-\eta_0\rVert_{\B^{(n-1)/p+1}_{p,1}(\partial\Omega^\ast)}
    =\sup_{0\leqslant s\leqslant\tau}\lVert\eta_1(s)-\eta_0\rVert_{\B^{(n-1)/p+1}_{p,1}(\partial\Omega^\ast)}\leqslant\delta.
\end{align*}
If $\tau<\min(T,T_\ast)$, there exists $h\in(0,\min(T,T_\ast)-\tau)$ such that
\begin{align*}
    \sup_{\tau\leqslant s\leqslant\tau+h}\lVert\eta_2(s)-\eta_2(\tau)\rVert_{\B^{(n-1)/p+1}_{p,1}(\partial\Omega^\ast)}<\delta.
\end{align*}
By the triangle inequality, the supremum in the definition of $\tau$ is then strictly less than $2\delta$ up to time $\tau+h$, a contradiction. Consequently $\tau=\min(T,T_\ast)$, which ends the proof.
\end{proof}

\appendix

\section{About some domains with small multiplier norms}\label{sec:SmallMultiplierDomains}

\begin{proposition}\label{prop:SmallMultiplierdomainAlgebras} Let  $\Omega\subset\RR^n$ be a bounded Lipschitz domain. Let $p\in[1,\infty]$ and $s\geqslant \frac{n-1}{p}+1$. The following assertions are equivalent:
\begin{enumerate}
    \item $\Omega$ has $\B^{s}_{p,1}$ boundary regularity;
    \item $\Omega$ has $\mathcal{M}_\B^{s,p,1}$ boundary regularity;
    \item $\Omega$ has $\mathcal{M}_\B^{s,p,1}(\epsilon)$ boundary regularity  for an arbitrary given $\epsilon>0$;
    \item $[$ If $s\geqslant(n-1)/p+2$ $]$ $\Omega$ has $\widetilde{\mathcal{M}}_\B^{s,p,1}(\epsilon)$ boundary regularity  for an arbitrary given $\epsilon>0$.
\end{enumerate}
A similar result holds for the spaces $\B_{p,q}^{s}$, $s>(n-1)/p+1$, $1\leqslant q\leqslant p$.

\medbreak

\noindent Furthermore, if one of the previous condition is satisfied then $\Omega$ is a $\C^1$-domain.
\end{proposition}

The least trivial case is the case $s=(n-1)/p+1$ which is critical. This is mostly a consequence of the upcoming lemma.

\begin{lemma}[ {\cite[Prop~B.1]{DanchinTolksdorf2023}} ]\label{lem:LocalBesovApproxDanchinTolksdorf}Let $f\in\B^{s}_{p,q}(\RR^m)$, $1\leqslant p \leqslant \infty$, and either
\begin{align*}
    \left[ s\geqslant\frac{m}{p} \text{ and }q=1\right]\text{, or }\left[ s>\frac{m}{p} \text{ and }1\leqslant q <\infty\right],\text{ with } s<\frac{m}{p}+1.
\end{align*}
Let $\psi\in\Ccinfty(\B_1(0))$, and denote $\psi_{\delta,x_0}:=\psi(\delta^{-1}(\cdot-x_0))$ for $\delta>0$ and $x_0\in\RR^m$. Then
\begin{align*}
    \sup_{x_0\in\RR^m}\,\lVert \psi_{\delta,x_0}\cdot(f-f(x_0))\rVert_{\B^{s}_{p,q}(\RR^m)}\xrightarrow[\delta\rightarrow0]{}0.
\end{align*}
\end{lemma}

\begin{proof}[of Proposition~\ref{prop:SmallMultiplierdomainAlgebras}]Due to \eqref{eq:MultiplierAlgebraUnif}--\eqref{eq:MultiplierAlgebraUnifNorm} \textit{(iv)} $\implies$ \textit{(iii)} $\implies$ {\textit{(ii)}}$\implies${\textit{(i)}}. It remains to show {\textit{(i)}} $\implies$ \textit{(iii)}. We have $\B^{s}_{p,1}\hookrightarrow\C^1$, due to the assumption on $s$. For $\Omega\subset\RR^n$, let $x_0\in\partial\Omega$ and a ball $\B_\rho(x_0)\subset\RR^n$, $\rho>0$, such that there exists $\varphi\in\B^{s}_{p,1}(\RR^{n-1};\RR)$, such that up to a rotation and a translation $\mathrm{R}$
\begin{align*}
    \R(\Omega\cap\B_\rho(x_0)) &= \{ (x',x_n)\in\RR^{n-1}\times\RR\,:\, x_n>\varphi(x')\}\cap\R(\B_\rho(x_0))\\
    \R(\partial\Omega\cap\B_\rho(x_0)) &= \{ (x',\varphi(x'))\,:\, x'\in\RR^{n-1}\}\cap\R(\B_\rho(x_0)).
\end{align*}
Up to a rotation and translation we can assume $x_0=0$, $\varphi(0)=0$, and $\nabla'\varphi(0)=0$. We can rescale the graph function $\varphi$ writing for $r>0$ 
\begin{align*}
    \varphi_r(y):= \frac{1}{r}\varphi(ry)\quad \text{ so that }\quad \nabla'\varphi_r(y) = (\nabla'\varphi)(ry),\quad y\in\B_1(0).
\end{align*}
Up to multiply $\varphi_r$ by a smooth compactly supported function identically equal to $1$ on $\B_{1/2}(0)$ vanishing outside of $\B_1(0)$, we use $\varphi_r(0)=0$ and the embedding of $\B^{s-1}_{p,q}$ into $\L^\infty$ in the cases below. Thus $\lVert\varphi_r\rVert_{\L^p(\B_1(0))}\lesssim\lVert\nabla'\varphi_r\rVert_{\B^{s-1}_{p,q}(\B_1(0))}$, which also controls the term where the derivative falls on the cutoff. It holds
\begin{align}
    \lVert \varphi_r\rVert_{\mathcal{M}^{s,p,q}_{\B}(\RR^{n-1})} = \lVert \nabla'\varphi_r\rVert_{\mathcal{M}^{s-1,p,q}_{\B,\tt or}(\RR^{n-1})} \lesssim_{p,s,n} \lVert (\nabla'\varphi)(r\cdot)\rVert_{\B^{s-1}_{p,q}(\B_1(0))}.\label{eq:mutlipleirnormest} 
\end{align}
The goal is to show that one can make these multiplier norms arbitrary small 

\textbf{Case 1:} $s-1=(n-1)/p$, $q=1$. Consider  $\psi\in\Ccinfty(\B_2(0))$ such that $\psi|_{\B_1(0)}=1$,  it holds
\begin{align*}
    &\lVert (\nabla'\varphi)(r\cdot)\rVert_{\B^{(n-1)/p}_{p,1}(\B_1(0))}\\
    &\leqslant \lVert \psi_{1,0}(\nabla'\varphi)(r\cdot)\rVert_{\B^{(n-1)/p}_{p,1}(\RR^{n-1})}\\ &\lesssim_{p,s,n} \lVert \psi_{1,0}(\nabla'\varphi)(r\cdot)\rVert_{\L^p(\RR^{n-1})} +\lVert \psi_{1,0}(\nabla'\varphi)(r\cdot)\rVert_{\dot{\B}^{(n-1)/p}_{p,1}(\RR^{n-1})}\\& \lesssim_{p,s,n} r^{-(n-1)/p}\lVert \psi_{r,0}(\nabla'\varphi)\rVert_{\L^p(\RR^{n-1})} +\lVert \psi_{r,0}(\nabla'\varphi)\rVert_{\dot{\B}^{(n-1)/p}_{p,1}(\RR^{n-1})}\\& \lesssim_{p,s,n} r^{-(n-1)/p}|\B_{2r}(0)|^{1/p}\lVert \nabla' \varphi\rVert_{\L^\infty(\B_{2r}(0))} +\lVert \psi_{r,0}(\nabla'\varphi)\rVert_{{\B}^{(n-1)/p}_{p,1}(\RR^{n-1})} \\& \lesssim_{p,s,n}\lVert \nabla' \varphi\rVert_{\L^\infty(\B_{2r}(0))} +\lVert \psi_{r,0}(\nabla'\varphi)\rVert_{{\B}^{(n-1)/p}_{p,1}(\RR^{n-1})} \xrightarrow[r\longrightarrow0]{}0
\end{align*}
due to uniform continuity and Lemma~\ref{lem:LocalBesovApproxDanchinTolksdorf}.

\textbf{Case 2:} $s-1>(n-1)/p$. By a rescaling argument
\begin{align*}
     \lVert (\nabla'\varphi)(r\cdot)\rVert_{\B^{s-1}_{p,q}(\B_1(0))} &\lesssim_{p,s,n} \lVert (\nabla'\varphi)(r\cdot)\rVert_{\L^\infty(\B_1(0))} + \lVert (\nabla'\varphi)(r\cdot)\rVert_{\dot{\B}^{s-1}_{p,q}(\RR^{n-1})}\\&\lesssim_{p,s,n} \lVert \nabla'\varphi\rVert_{\L^\infty(\B_r(0))} + r^{s-1-(n-1)/p}\lVert \nabla'\varphi\rVert_{\dot{\B}^{s-1}_{p,q}(\RR^{n-1})}\xrightarrow[r\longrightarrow0]{}0,
\end{align*}
by uniform  continuity and since $r^{s-1-(n-1)/p}\xrightarrow[r\longrightarrow0]{}0$ due to $s-1-(n-1)/p>0$.

Finally, in any case \eqref{eq:mutlipleirnormest} becomes
\begin{align*}
    \lVert \varphi_r\rVert_{\mathcal{M}^{s,p,q}_{\B}(\RR^{n-1})} \lesssim_{p,s,n} \lVert (\nabla'\varphi)(r\cdot)\rVert_{\B^{s-1}_{p,q}(\B_1(0))} \xrightarrow[r\longrightarrow0]{}0.
\end{align*}
Hence, the multiplier norm can be made arbitrarily small up to increase the number of charts.

We conclude saying that if $s\geqslant (n-1)/p+2$ then $\textit{(i)}$ implies $\textit{(iv)}$, by applying the same argument to $\nabla'^2\varphi_r=r(\nabla'^2\varphi)(r\cdot)$, the additional factor $r$ taking care of the value at zero.
\end{proof}

\section{A generic anisotropic interpolation lemma}\label{sec:AnisotropicInterpolation}

\begin{lemma}\label{lem:InterpolationHybrid}Let $\X$ be Banach space and $(\D(A),A)$ a closed $\omega$-sectorial operator on $\X$, with $\omega\in[0,\pi/2)$. Let $\gamma,\theta_0,\theta_1\in(0,1)$ and $T\in(0,\infty]$. Then for $k\in\NN^\ast$, it holds as sets and with equivalence of norms
\begin{align}
    \big(\W^{k,1}\big(0,T;(\X,\D(A))_{\theta_0,1}\big),\L^{1}\big(0,T;(\X,\D(A))_{\theta_1,1}\big)\big)_{\gamma,1} = \B^{(1-\gamma) k}_{1,1}\big(0,T;(\X,\D(A))_{(1-\gamma)\theta_0+\gamma\theta_1,1})\big).\label{eq:AnisotropicBesovInterpolation}
\end{align}
In particular, for all $u\in \W^{k,1}\big(0,T;(\X,\D(A))_{\theta_0,1}\big)\cap\L^{1}\big(0,T;(\X,\D(A))_{\theta_1,1}\big)$, it holds that
\begin{align}
    &\lVert u\rVert_{\B^{(1-\gamma)k}_{1,1}(0,T;(\X,\D(A))_{(1-\gamma)\theta_0+\gamma\theta_1,1})}\notag\\
    &\qquad \lesssim_{k,\X,A}^{\gamma,\theta_0,\theta_1} \Big(1+\frac{1}{T}\Big)^{k(1-\gamma)}\lVert u\rVert_{\W^{k,1}(0,T;(\X,\D(A))_{\theta_0,1})}^{1-\gamma}\lVert u\rVert_{\L^{1}(0,T;(\X,\D(A))_{\theta_1,1})}^{\gamma}.\label{eq:InterpInequalityAnistropic}
\end{align}
\end{lemma}

\begin{proof}We start this proof to reduce the analysis to  the interpolation of (inner) parameter independent Bochner-Sobolev spaces. By \cite[Sec.~6,~Prop.~6.4.1,~Thm.~6.4.2,~Cor.~6.5.5]{bookHaase2006}, for $\psi(z):=ze^{-z}$, $z\in\CC$, it holds
\begin{align}
    \lVert u\rVert_{(\X,\D(A))_{\theta,1}}\sim_{\theta,A,\X} \int_{0}^{\infty} \lVert t^{-\theta}\psi(t(\I+A))u\rVert_{\X} \frac{\d t}{t}.\label{eq:realInterpCharacterization}
\end{align}
By M${}^{\text{c}}$Intosh's Theorem \cite[Thm.~5.2.6]{bookHaase2006},
\begin{align*}
    \int_{0}^{\infty}\psi(t(\I+A))u\, \frac{\d t}{t}=u,\qquad u\in\overline{\D(A)}.
\end{align*}
It is immediate from \eqref{eq:realInterpCharacterization} that
\begin{align*}
    \iota_A :=\psi(\cdot(\I+A))\,:\,(\X,\D(A))_{\theta,1}\longrightarrow \L^1(0,\infty,t^{-(1+\theta)}\d t;\X)=:\L^{1}_{\theta}(\RR_+;\X)
\end{align*}
is well-defined and bounded. Conversely, let $F\in\Ccinfty(0,\infty;\X)$, then if $\supp F \subset[a,b]\subset(0,\infty)$,
\begin{align*}
    \mathcal{T}_{A}F:=4\int_{0}^\infty \psi(\tau(\I+A))F(\tau) \frac{\d \tau}{\tau} &= 4\int_{a}^b \psi(\tau(\I+A))F(\tau) \frac{\d \tau}{\tau} \\
    &=4\int_{a}^b (\I+A)e^{-\tau(\I+A)}]F(\tau) {\d \tau}\\ 
    &=4\int_{a}^b -[\partial_{\tau}e^{-\tau(\I+A)}]F(\tau) {\d \tau} \in\D(A).
\end{align*}
The last membership follows from the (analytic) semigroup smoothing effect $e^{-t(\I+A)}\,:\,\X\longrightarrow\D(A)$, integration by parts, continuity,  and closedness of the Banach-valued Riemann integral for continuous functions. Thus
\begin{align*}
    \mathcal{T}_{A}F\in\D(A)\subset (\X,\D(A))_{\theta,1}.
\end{align*}
Additionally, 
\begin{align*}
    \lVert\mathcal{T}_{A}F\rVert_{(\X,\D(A))_{\theta,1}} \leqslant 4\int_{0}^{\infty}\int_{0}^\infty t^{-\theta}\lVert \psi(t(\I+A))\psi(\tau(\I+A))F(\tau)\rVert_\X \frac{\d \tau}{\tau} \frac{\d t}{t}\\
    \lesssim_{\X,A}4\int_{0}^{\infty}\int_{0}^\infty \frac{t^{1-\theta}\tau}{(t+\tau)^2}\lVert F(\tau)\rVert_\X \frac{\d \tau}{\tau} \frac{\d t}{t}.
\end{align*}
This last estimate follows from analyticity of the generated semigroup implying \[
    \lVert t\tau (\I+A)^2e^{-(\tau+t)(\I+A)}\rVert_{\mathcal{L}(\X)}\lesssim_{A,\X} \frac{t \tau}{(t+\tau)^2}.
\] Now, splitting at $\tau =t$, one can estimate
\begin{align*}
    &\int_{0}^{\infty}\int_{0}^\infty \frac{t^{1-\theta}\tau}{(t+\tau)^2}\lVert F(\tau)\rVert_\X \frac{\d \tau}{\tau} \frac{\d t}{t} \\
    &= \int_{0}^{\infty} t^{1-\theta}\int_{t}^\infty \frac{\tau}{(t+\tau)^2}\lVert F(\tau)\rVert_\X \frac{\d \tau}{\tau}\frac{\d t}{t} + \int_{0}^{\infty} t^{1-\theta}\int_{0}^t \frac{\tau}{(t+\tau)^2}\lVert F(\tau)\rVert_\X \frac{\d \tau}{\tau}\frac{\d t}{t} \\
    &\leqslant  \int_{0}^{\infty} t^{1-\theta}\int_{t}^\infty \frac{1}{\tau}\lVert F(\tau)\rVert_\X \frac{\d \tau}{\tau}\frac{\d t}{t} + \int_{0}^{\infty} t^{-\theta}\int_{0}^t \lVert F(\tau)\rVert_\X \frac{\d \tau}{\tau}\frac{\d t}{t} \\
    &\leqslant \Big(\frac{1}{\theta}+\frac{1}{(1-\theta)}\Big)\lVert F\rVert_{\L^{1}_{\theta}(\RR_+;\X)}
\end{align*}
The last estimate is obtained by Fubini. Therefore, the underlying linear operator extends uniquely and boundedly as a bounded map
\begin{align*}
    \mathcal{T}_A\,:\,\L^{1}_{\theta}(\RR_+;\X)\longrightarrow (\X,\D(A))_{\theta,1}.
\end{align*}
Furthermore, by M${}^{\text{c}}$Intosh's Theorem \cite[Thm.~5.2.6]{bookHaase2006}
\begin{align*}
    \mathcal{T}_{A} \iota_A = 4\int_{0}^{\infty}\psi(t(\I+A))^2 \, \frac{\d t}{t} =\mathrm{I},\quad \text{ on } \overline{\D(A)}\subset\X.
\end{align*}
Consequently, the couple $(\iota_A,\mathcal{T}_A)$ induces a common retraction and co-retraction between  the two spaces $(\X,\D(A))_{\theta,1}$ and $\L^{1}_{\theta}(\RR_+;\X)$ for any $\theta\in(0,1)$, see for instance \cite[Thm.~1.3.5]{EgertPhDThesis2015}. This retraction and co-retraction couple \newline
lift naturally as retraction co-retraction on $\W^{\ell,1}(0,T;(\X,\D(A))_{\theta,1})$ between  the two spaces \[
    \W^{\ell,1}(0,T;\L^{1}_{\theta}(\RR_+;\X))\simeq \L^{1}_{\theta}(\RR_+;\W^{\ell,1}(0,T;\X)),
\] for any $\theta\in(0,1)$ and any $\ell\in\NN$. By \cite[Thm.~1.3.5]{EgertPhDThesis2015}, $(\iota_A,\mathcal{T}_A)$, one has the canonical identification, up to equivalence of norms,
\begin{align*}
    &\big(\W^{k,1}\big(0,T;(\X,\D(A))_{\theta_0,1}\big),\L^{1}\big(0,T;(\X,\D(A))_{\theta_1,1}\big)\big)_{\gamma,1}\\
    &\qquad = \mathcal{T}_A \big( \L^{1}_{\theta_0}(\RR_+;\W^{k,1}(0,T;\X)),\L^{1}_{\theta_1}(\RR_+;\L^{1}(0,T;\X))\big)_{\gamma,1}.
\end{align*}
However, by \cite[Prop.~5.1]{LindemulderLorist2022}, it holds
\begin{align*}
    \big( \L^{1}_{\theta_0}(\RR_+;\Y_0),\L^{1}_{\theta_1}(\RR_+;\Y_1)\big)_{\gamma,1} = \L^{1}_{(1-\gamma)\theta_0+\gamma\theta_1}(\RR_+;(\Y_0,\Y_1)_{\gamma,1})
\end{align*}
which ends the proof of \eqref{eq:AnisotropicBesovInterpolation}, up to apply Fubini. The identity \eqref{eq:AnisotropicBesovInterpolation} implies directly \eqref{eq:InterpInequalityAnistropic} when $T=\infty$ hence, with uniform bound). The case $T<\infty$ follows from by using an extension operator by higher order reflection, see for instance \cite[Sec.~2.9.1,~p.166]{bookTriebel1983}\footnote{Extending first $\W^{k,1}(0,T;\Y)$ by a function $\W^{k,1}(0,2T;\Y)$, then multplying a smooth cutoff which vanishes on smoothly at $2T$ then identically on $[2T,\infty)$}, mapping $\W^{k,1}(0,T;\Y)$ to $\W^{k,1}(\RR_+;\Y)$, with bound $(1+1/T)^k$ which can be proved by induction.
\end{proof}

\section{Regularity results for the Robin Laplacian on the half space}\label{sec:RobinHalfSpace}

We provide collect here several results about the Robin Laplace (resolvent) problem on the half space. In the last two propositions, the divergence and the normal component on the right-hand side are taken jointly in the weak sense. More precisely, their contribution against $\varphi\in\Ccinfty(\overline{\RR^n_+})$ is $\langle\uu,\nabla\varphi\rangle_{\RR^n_+}$, and the boundary datum contributes $\langle h,\varphi|_{\partial\RR^n_+}\rangle_{\partial\RR^n_+}$.

\begin{proposition}\label{prop:ResolvHalfSpaceRobin}Let $p\in(1,\infty)$, and $s\in(-1+1/p,1/p)$. Let $\mu\in[0,\pi)$. For any $\lambda\in\Sigma_\mu$, $f\in\dot{\H}^{s,p}(\RR^n_+;\CC)$, and any $h\in\B^{s+1-1/p}_{p,p}(\partial\RR^n_+;\CC)$, the problem
\begin{equation*}\tag{R}
    \left\{ \begin{array}{rllr}
        \lambda \mathfrak{p} -\Delta \mathfrak{p} &= f \text{, }&&\text{ in } \RR^n_+\text{,}\\
        -\partial_{x_n}\mathfrak{p}+\mathfrak{p}{|_{\partial\RR^n_+}} &=h\text{, } &&\text{ on } \partial\RR^n_+\text{.}
    \end{array}\right.
\end{equation*}
admits a unique solution $\mathfrak{p}\in\dot{\H}^{s,p}\cap\dot{\H}^{s+2,p}(\RR^n_+;\CC)$ with the estimate
\begin{align}\label{eq:RobinhalfSpaceEst}
\begin{aligned}
    |\lambda|\lVert \mathfrak{p}\rVert_{\dot{\H}^{s,p}(\RR^n_+)}+\lVert \nabla^2\mathfrak{p}\rVert_{\dot{\H}^{s,p}(\RR^n_+)}& \lesssim_{p,s,n,\mu}\lVert f\rVert_{\dot{\H}^{s,p}(\RR^n_+)}+|\lambda|^{\frac{1}{2}-\frac{1}{2p}+\frac{s}{2}}\lVert h\rVert_{\L^p(\partial\RR^n_+)}\\&\qquad+ \lVert h\rVert_{\dot{\B}^{s+1-1/p}_{p,p}(\partial\RR^n_+)}.
\end{aligned}
\end{align}
A similar result holds for Besov spaces \newline
up to replace $(\dot{\H}^{s,p},\dot{\H}^{s+2,p},{\B}^{s+1-1/p}_{p,p})$ by $(\dot{\B}^{s}_{p,q},\dot{\B}^{s+2}_{p,q},{\B}^{s+1-1/p}_{p,q})$, $1\leqslant q\leqslant \infty$.
\end{proposition}

 \begin{proposition}\label{prop:RobinInhomWeakRn+}Let $p\in(1,\infty)$, and $s\in(-1+1/p,1/p)$. For any  $\uu\in\dot{\H}^{s,p}(\RR^n_+;\CC^n)$, and any $h\in\B^{s-1/p}_{p,p}(\partial\RR^n_+;\CC)$, the problem
\begin{equation*}\tag{R}
    \left\{ \begin{array}{rllr}
        -\Delta \mathfrak{p} &= -\div \uu\text{, }&&\text{ in } \RR^n_+\text{,}\\
        -\partial_{x_n}\mathfrak{p}+\mathfrak{p}{|_{\partial\RR^n_+}} &=-\uu_n|_{\partial\RR^n_+} + h\text{, } &&\text{ on } \partial\RR^n_+\text{.}
    \end{array}\right.
\end{equation*}
admits a unique solution $\mathfrak{p}\in\dot{\H}^{s+1,p}(\RR^n_+;\CC)$, satisfying moreover $\mathfrak{p}|_{\partial\RR^n_+}\in\B^{s+1-1/p}_{p,p}(\partial\RR^n_+;\CC)$ with the estimate
\begin{align}\label{eq:WeakRobinhalfSpaceEst}
   \lVert \nabla\mathfrak{p}\rVert_{\dot{\H}^{s,p}(\RR^n_+)} + \lVert \mathfrak{p}|_{\partial\RR^n_+}\rVert_{{\B}^{s+1-1/p}_{p,p}(\partial\RR^n_+)} \lesssim_{p,s,n}\lVert \uu \rVert_{\dot{\H}^{s,p}(\RR^n_+)} +\lVert h\rVert_{{\B}^{s-1/p}_{p,p}(\partial\RR^n_+)}.
\end{align}
A similar result holds for Besov spaces \newline
up to replace $(\dot{\H}^{s,p},\dot{\H}^{s+1,p},{\B}^{s-1/p}_{p,p})$ by $(\dot{\B}^{s}_{p,q},\dot{\B}^{s+1}_{p,q},{\B}^{s-1/p}_{p,q})$, $1\leqslant q\leqslant \infty$.
\end{proposition}


 \begin{proposition}\label{prop:RobinInhomWeakRn+Shifted}Let $p\in(1,\infty)$, and $s\in(-1+1/p,1/p)$. . For any $f\in{\H}^{s-1,p}_0(\RR^n_+;\CC)$, $\uu\in{\H}^{s,p}(\RR^n_+;\CC^n)$, and any $h\in\B^{s-1/p}_{p,p}(\partial\RR^n_+;\CC)$, the problem
\begin{equation*}\tag{R}
    \left\{ \begin{array}{rllr}
       \mathfrak{p} -\Delta \mathfrak{p} &= f -\div \uu\text{, }&&\text{ in } \RR^n_+\text{,}\\
        -\partial_{x_n}\mathfrak{p}+\mathfrak{p}{|_{\partial\RR^n_+}} &=-\uu_n|_{\partial\RR^n_+} + h\text{, } &&\text{ on } \partial\RR^n_+\text{.}
    \end{array}\right.
\end{equation*}
admits a unique solution $\mathfrak{p}\in{\H}^{s+1,p}(\RR^n_+;\CC)$, satisfying moreover $\mathfrak{p}|_{\partial\RR^n_+}\in\B^{s+1-1/p}_{p,p}(\partial\RR^n_+;\CC)$ with the estimate
\begin{align}\label{eq:WeakRobinhalfSpaceEstWeighted}
   \lVert\mathfrak{p}\rVert_{{\H}^{s+1,p}(\RR^n_+)} \lesssim_{p,s,n}\lVert f \rVert_{{\H}^{s-1,p}(\RR^n_+)} +\lVert \uu \rVert_{{\H}^{s,p}(\RR^n_+)} +\lVert h\rVert_{{\B}^{s-1/p}_{p,p}(\partial\RR^n_+)}.
\end{align}
A similar result holds for Besov spaces \newline
up to replace $({\H}^{s,p},{\H}^{s+1,p},{\B}^{s-1/p}_{p,p})$ by $({\B}^{s}_{p,q},{\B}^{s+1}_{p,q},{\B}^{s-1/p}_{p,q})$, $1\leqslant q\leqslant \infty$.
\end{proposition}

\smallskip
\par\noindent
{\bf Acknowledgement}.

\section*{Compliance with Ethical Standards}\label{conflicts}
\smallskip
\par\noindent
{\bf Conflict of Interest}. The authors declare that they have no conflict of interest.

\smallskip
\par\noindent
{\bf Data Availability}. Data sharing is not applicable to this article as no datasets were generated or analyzed during the current study.

\typeout{}                                
\bibliographystyle{alpha}

\end{document}